\documentclass[11pt,letterpaper]{article}
\usepackage[T1]{fontenc}
\usepackage{lmodern}
\usepackage{amsmath,amsthm,amssymb}
\usepackage{longtable,booktabs,array}
\usepackage[margin=1.05in]{geometry}
\usepackage{microtype}
\usepackage{xcolor}
\definecolor{paperlink}{RGB}{0,0,114}
\definecolor{figblue}{RGB}{25,85,155}
\definecolor{figred}{RGB}{175,45,45}
\definecolor{figteal}{RGB}{20,125,115}
\definecolor{figgray}{RGB}{95,105,115}
\usepackage{tikz}
\usetikzlibrary{arrows.meta,positioning,calc,shapes.geometric,fit,backgrounds}
\usepackage{hyperref}
\hypersetup{bookmarksdepth=2,pdftitle={The mean-field limit for the three-dimensional Coulomb system with independent initial data},pdfauthor={Zhen He, Zhiwu Lin},colorlinks=true,linktoc=all,
  linkcolor=paperlink,citecolor=paperlink,urlcolor=paperlink,pdfstartview=Fit}
\usepackage{enumitem}
\setlist[itemize]{leftmargin=2em,itemsep=0.25em,topsep=0.35em}
\setlist[enumerate]{leftmargin=2.25em,itemsep=0.25em,topsep=0.35em}
\usepackage{fancyhdr}
\numberwithin{equation}{section}
\newtheorem{theorem}{Theorem}

\newtheorem{proposition}{Proposition}[section]
\newtheorem{lemma}[proposition]{Lemma}
\newtheorem{remark}{Remark}
\newtheorem{example}{Example}
\newcommand{\R}{\mathbb R}
\newcommand{\dd}{\,d}
\newcommand{\kin}{\mathcal K}
\newcommand{\pot}{\mathcal U}
\newcommand{\pr}{\mathbb P}
\newcommand{\E}{\mathbb E}
\newcommand{\ind}{\mathbf 1}
\newcommand{\diam}{\operatorname{diam}}
\newcommand{\cG}{\mathcal G}
\newcommand{\cB}{\mathcal B}
\newcommand{\TV}{\operatorname{Var}}
\DeclareMathOperator{\osc}{osc}

\newcommand{\cA}{\mathcal A}
\newcommand{\cW}{\mathcal W}
\DeclareMathOperator{\dist}{dist}

\newcommand{\app}{\lesssim_{\log}}
\newcommand{\near}{\lesssim_*}
\newcommand{\supp}{\operatorname{supp}}
\newcommand{\smin}{\sigma_{\min}}
\newcommand{\ddt}{\,dt}
\newcommand{\cF}{\mathcal F}
\newcommand{\ellb}{\ell_{\rm b}}
\newcommand{\xtr}{\varpi}
\newcommand{\gam}{\vartheta}
\newcommand{\wt}{\mathsf w}
\newcommand{\hh}{\mathsf H}
\newcommand{\ssw}{\mathsf U}
\newcommand{\eqapp}{\asymp_{\log}}
\newcommand{\Om}{\Omega_*}
\newcommand{\calW}{\mathcal W}
\newcommand{\pair}{\mathfrak n}
\newcommand{\ra}{R_Q}
\newcommand{\dds}{\,ds}
\newcommand{\calB}{\mathcal B}
\newcommand{\norm}[1]{\lVert#1\rVert}
\newcommand{\brr}{\beta_r}
\newcommand{\gapd}{d_{\mathrm b}}
\newcommand{\cX}{\mathcal X}
\newcommand{\calV}{\mathcal V}
\newcommand{\calI}{\mathcal I}
\newcommand{\Lip}{\operatorname{Lip}}
\newcommand{\epss}{\epsilon_0}
\newcommand{\good}{\mathcal Z}
\newcommand{\ud}{u_*'}
\newcommand{\exph}{h_0}
\newcommand{\pp}{{p_{\mathrm f}}}
\newcommand{\pc}{{p_{\mathrm c}}}
\newcommand{\pz}{{p_{\mathrm z}}}
\newcommand{\Uin}{K_-}
\newcommand{\Umid}{K_0'}
\newcommand{\Uout}{K_+}
\newcommand{\Reg}{\mathcal I}

\usepackage{bookmark}
\makeatletter
\def\@part[#1]#2{%
  \refstepcounter{part}%
  \def\@currentlabelname{#1}%
  \addcontentsline{toc}{part}{Part \thepart\texorpdfstring{\quad}{\space}#1}%
  {\parindent\z@\raggedright\normalfont
   \large\scshape Part~\thepart\par\nobreak
   \vskip .4em
   \normalfont\LARGE\bfseries #2\par\nobreak}%
  \vskip .9em
  \@afterheading}
\makeatother

\begin{document}

\title{The mean-field limit for the three-dimensional Coulomb system with independent initial data}
\author{\small ZHEN HE AND ZHIWU LIN}
\date{}
\maketitle
\vspace{-2.5em}
\begin{abstract}
We study the three-dimensional repulsive Coulomb system without cutoff, with independent initial phases of common probability density $f_0\in C_c^{1,1}(\R^6)$. On a fixed classical interval we impose a weighted bound on the volume of pairs of Vlasov characteristics that return close to one another. The weights must have finite inverse moments under the initial law and must satisfy a compatibility condition under elastic scattering. They enter only the estimates. The particle dynamics and the product law are unchanged.

Under these hypotheses the empirical $W_2$ error is uniformly of order $N^{-1/6}$ with high probability. On the same event the average over labels of the squared uniform trajectory errors is at most $N^{-1+\varepsilon}$ for every fixed $0<\varepsilon<1/12$. We also estimate the two energies separately and obtain total variation bounds for growing marginals. Unit weights suffice on an explicit initial interval for every such density. For each prescribed finite duration we also construct nonsymmetric data for which unit weights work even though the directional constant is strictly negative.

Repulsion limits the duration of close encounters within finite groups. We use weighted graphs to control their cumulative effect. We estimate repeated encounters by integrating over both observation times and control elastic deflections using the weight of one outgoing trajectory.
\end{abstract}

\begingroup
\makeatletter
\renewcommand*\l@part[2]{%
  \addpenalty{-\@highpenalty}\addvspace{1em}%
  {\parindent\z@\rightskip\@pnumwidth\parfillskip-\@pnumwidth
   \normalfont\bfseries #1\hfil\nobreak\hb@xt@\@pnumwidth{\hss #2}\par}%
  \nobreak}
\renewcommand*\l@subsection{\@dottedtocline{2}{1.5em}{3.3em}}
\renewcommand*\l@section{\vspace{0.57em}\@dottedtocline{1}{0em}{2.25em}}
\makeatother
\tableofcontents
\endgroup
\clearpage

\section*{Introduction}
\addcontentsline{toc}{section}{Introduction}

Let \(K(x)=x/|x|^3\) for \(0\ne x\in\R^3\). We study the repulsive particle system without cutoff
\begin{equation*}\tag{A}\label{eq:introN}
 X_i'=V_i,\qquad
 V_i'=\frac1N\sum_{j\ne i} K(X_i-X_j),\qquad
 \mu_N(t)=\frac1N\sum_{i=1}^N\delta_{(X_i(t),V_i(t))},
\end{equation*}
The initial phases are independent with common probability density \(f_0\in C_c^{1,1}(\R^6)\). The limiting equation is
\begin{equation*}\tag{B}\label{eq:introVP}
 \partial_t f+v\cdot\nabla_x f+ E\cdot\nabla_v f=0,\qquad
 E=K*\rho,\qquad
 \rho_t(x)=\int_{\R^3}f_t(x,v)\dd v ,
\end{equation*}
with initial datum \(f_0\). We use classical solutions with compact phase support and uniformly Lipschitz first phase derivatives on the interval considered (Section~\ref{s:classical}). Each particle is coupled to the characteristic
\[
 Y_i'=U_i,\qquad U_i'=E(t,Y_i),\qquad
 (Y_i(0),U_i(0))=(X_i(0),V_i(0)).
\]
We denote by \(W_2\) the quadratic Wasserstein distance with respect to the Euclidean norm, by \(d_{\rm TV}\) the total variation distance normalized to take values in \([0,1]\), and by \(P_N^{(k)}(t)\) the marginal law of the first \(k\) phase-space coordinates of \eqref{eq:introN} at time \(t\).

Let $\Phi_{t,s}$ be the phase flow of~\eqref{eq:introVP}. For characteristics launched at time $s$ from the same position $x$, set
\begin{equation*}
 X_v(t)=\pi_x\Phi_{t,s}(x,v)\,,\qquad z_v=\Phi_{0,s}(x,v)\,,
 \qquad \Omega_d=\{(s,t)\in[0,T]^2:|t-s|\ge d\}\,.
\end{equation*}
The weights below are evaluated at the initial preimages $z_v$. Write $B_R$ for the ball of radius $R$ about zero in $\R^3$.

\begin{theorem}[Mean-field limit under weighted returns]\label{thm:main}
Let $f_0\in C_c^{1,1}(\R^6)$ be a probability density. Under the initial law $f_0^{\otimes N}$, system~\eqref{eq:introN} almost surely admits a global collision-free solution. Fix any finite classical interval $[0,T]$ of~\eqref{eq:introVP}. Suppose there are locally Lipschitz weights $0\le\theta\le\Gamma\le1$ on $\R^6$, independent of $N$, with the following properties.

\smallskip
\noindent\textup{Initial mass.} All inverse moments of $\theta$ are finite under the initial law,
\begin{equation*}\tag{M}\label{eq:weightmass}
             \int_{\R^6}\theta(z)^{-A} f_0(z)\dd z<\infty
                       \qquad\text{for every } A>0\,.
\end{equation*}
\noindent\textup{Elastic scattering.} On each bounded range of $x,v,w,u,u'$, including phases outside the transported support, there are $c>0$ and $b\ge1$ such that for every $s\in[0,T]$ and every change of velocities with $v+w=u+u'$ and $|v-w|=|u-u'|$,
\begin{equation*}\tag{E}\label{eq:weightelastic}
 \max\{\Gamma(z_u),\Gamma(z_{u'})\}
       \ge c\min\{\theta(z_v),\theta(z_w)\}^{b}\,.
\end{equation*}
\noindent\textup{Weighted average of returns.} For each $R,d,\eta>0$ there are $1\le k<\infty$ and $C<\infty$ such that for all $0<r<1$,
\begin{equation*}\tag{W}\label{eq:weightreturn}
 \int_{\Omega_d}\int_{B_R\times B_R\times B_R}
       [\Gamma(z_v)\Gamma(z_w)]^k
       \ind_{\{|X_v(t)-X_w(t)|\le r\}}\dd x\dd v\dd w\dd s\dd t
       \le C r^{3-\eta}\,.
\end{equation*}

Then, for every $0<\varepsilon<1/12$, there exist $d_*>0$, $c_1>0$ and $C<\infty$, independent of $N$, for which the following conclusions hold.
\begin{enumerate}[label=\textup{(\roman*)}]
 \item With probability at least \(1-C N^{-d_*}\), one has
 \begin{align*}
  \frac1N\sum_i\sup_{0\le t\le T}
    \big(|X_i(t)-Y_i(t)|+|V_i(t)-U_i(t)|\big)^2&\le N^{-1+\varepsilon},\\
 c_1 N^{-1/6}\le W_2(\mu_N(t),f_t)&\le C N^{-1/6}
                         \qquad(0\le t\le T).
 \end{align*}
 On the same event, all particle speeds are bounded above by \(C\), and every pairwise distance is bounded below by \(c_1/N\) throughout \([0,T]\).
 \item With \(\kin,\pot\) denoting the kinetic and potential energies per unit mass defined in Section~\ref{s:limits}, on the same event one has
 \[
 \sup_{0\le t\le T}\big(
   |\kin_N(t)-\kin_f(t)|+|\pot_N(t)-\pot_f(t)|\big)
     \le N^{-1/2+\varepsilon}.
 \]
 Furthermore, the time supremum of the sum of these two energy errors and \(W_2^2\) converges to zero in \(L^p\) for every \(1\le p<3\).
 \item For every \(1\le k\le N\),
 \[
 \sup_{0\le t\le T} d_{\rm TV}(P_N^{(k)}(t),f_t^{\otimes k})
      \le C N^{-d_*}+ C\sqrt{k N^{-1/2+\varepsilon/2}} .
 \]
 Moreover, for any fixed \(k\ge 1\), the first \(k\) particle trajectories converge in probability, in the uniform norm on \([0,T]\), to their corresponding independent characteristics.
\end{enumerate}
\end{theorem}

In particular,
\begin{equation*}
              \sup_{0\le t\le T} W_2(\mu_N(t),f_t)
                    \xrightarrow[N\to\infty]{\pr}0\,.
\end{equation*}
The constants may depend on $T,f_0,\varepsilon$ and the chosen weights and bounds. Both time orders enter~\eqref{eq:weightreturn}. The exponent $k$ in~\eqref{eq:weightreturn} is local to that condition and is independent of the marginal order in~\textup{(iii)}.

For fixed \(\varepsilon\) the total variation bound vanishes for \(k=o(N^{(1-\varepsilon)/2})\). The tagged path conclusion is in probability. In fact for \(N\ge2,T>0\) the one-label path laws have total variation one: following the characteristic from one's initial phase is a Borel event of probability one under the Vlasov law and particle probability zero. Equality would force equality of initial accelerations, which, conditional on all phases except label two, fixes at most one position of label two by injectivity of \(K\).

Here $C_c^{1,1}$ denotes compact support and globally Lipschitz first derivatives. We give two geometric criteria for applying the proof. Example~\ref{ex:negative} separates the weighted hypothesis from the directional criterion. Throughout the remarks $S$ is the length of the classical interval.

\begin{remark}[Condition D and its endpoint]\label{rem:D-endpoint}

Put

\[
 m(t,w)=\inf_{x\in\R^3}w\cdot\nabla E(t,x)w,\qquad
 \mathcal Q_I(z)=\int_I(|z'|^2+m(t,z))\dd t .
\]
The infimum is measurable by restriction to rational positions. The strict directional condition is
\begin{equation*}\tag{D}\label{eq:dir}
 c_S:=\inf_{0\ne z\in H^1_0((0,S);\R^3)}
 \frac{\mathcal Q_{[0,S]}(z)}{\int_0^S|z'|^2\dd t}>0 .
\end{equation*}

Condition~\eqref{eq:dir} controls the most adverse field derivative in each direction, even away from the support. To see its implication for individual flights, write $\mathcal X_{b,a}(x,v)$ for the position at time $b$ of the characteristic launched from $(x,v)$ at time $a$. For $0\le a<b\le S$, set $B_{b,a}(x,v)=D_v\mathcal X_{b,a}(x,v)$. If $B_{b,a}(x,v)\xi=0$, then $z(t)=B_{t,a}(x,v)\xi$ vanishes at both ends. The variational equation and integration by parts give
\begin{equation*}
 c_S\int_a^b |z'|^2\dd t
 \le \mathcal Q_{[a,b]}(z)
 \le \int_a^b\!\bigl(|z'|^2+z\cdot\nabla E(t,\mathcal X_{t,a}(x,v))z\bigr)\dd t=0\,,
\end{equation*}
where the first inequality uses zero extension. Thus $c_S>0$ forces $\xi=z'(a)=0$ on every flight.

The endpoint also suffices. If $c_S\ge0$, the quadratic form along each trajectory is nonnegative. Write $\Delta=S-|b-a|$ and restrict to $|b-a|\ge d$. The least singular value of $B_{b,a}$ is at least $c_d\Delta$. For~$\Delta=0$ this lower bound is automatic. Suppose~$\Delta>0$ and reverse time if necessary so that at least $\Delta/2$ is available past $b$ (the reverse block is the negative transpose by symplecticity). Put $h=\min(h_0,\Delta/2)>0$. If $z(a)=0$, $|z'(a)|=1$ and $|z(b)|\le\epsilon h$, then $q=z'(b)$ has norm bounded above and away from zero by phase stability. Add the affine correction from zero at $a$ to $-hq-z(b)$ at $b$, continue linearly to zero at $b+h$, and extend by zero. Integration by parts gives form value
\[
 q\cdot z(b)+2q\cdot(-hq-z(b))+h|q|^2+O_d(h^2)
 \le -h|q|^2+C\epsilon h+O_d(h^2)<0
\]
for small $\epsilon,h_0$, a contradiction.

The largest singular value stays bounded below on bounded phase ranges even at $\Delta=0$. Otherwise $B_{S,0}=0$ along one trajectory. Every field $B_{t,0}\xi$ would give equality in the spatial infimum defining the directional form, almost everywhere simultaneously for a countable dense set of $\xi$. Interior invertibility and continuity in $\xi$ imply that the field derivative there is below every spatial value in matrix order. At infinity the derivative tends to zero. A negative semidefinite matrix of trace $4\pi\rho\ge0$ vanishes. This gives $B_{S,0}=S I$, a contradiction. For $\Delta>0$ the velocity map is proper by bounded acceleration and hence globally invertible by the inverse function theorem and the covering property of a proper local diffeomorphism onto $\R^3$. Its Jacobian and the one-direction bound on finitely many charts give target volume $C_d\min(p,p^3/\Delta^2)$. Integrating both times gives $O_d(p^3(1+|\log p|))$ because $\{\Delta\le r\}$ has area $O(r^2)$. Thus the constant weights one satisfy~\eqref{eq:weightreturn}.

\end{remark}

\begin{remark}[Condition S and elastic returns]\label{rem:S}
A weaker requirement allows one velocity direction to focus. For every $0\le a<b\le S$ impose
\begin{equation*}\tag{S}\label{eq:shootingS}
 \operatorname{rank} B_{b,a}(x,v)\ge2
       \qquad\bigl((x,v)\in\operatorname{supp} f_a\bigr)\,.
\end{equation*}
An elastic deflection can send both particles outside this support. Accordingly, take $(x,v),(x,w)\in\operatorname{supp}f_a$ and distinct outgoing velocities $u,u'$ with $u+u'=v+w$ and $|u-u'|=|v-w|$. At a return $F=\mathcal X_{b,a}(x,u)-\mathcal X_{b,a}(x,u')=0$ the second rank condition is
\begin{equation*}\tag{T}\label{eq:elasticT}
                \operatorname{rank}D_{(x,u,u',b)}F\ge2\,.
\end{equation*}
The derivative is taken in the full ambient space. Condition~\eqref{eq:dir} implies both rank bounds by Remark~\ref{rem:D-endpoint}. If either outgoing phase is occupied, its velocity derivative already gives~\eqref{eq:elasticT} by~\eqref{eq:shootingS}.

Conditions~\eqref{eq:shootingS} and~\eqref{eq:elasticT} together also give the conclusions of Theorem~\ref{thm:main} on $[0,S]$.

Here we verify the two volume estimates used below. At separated lags,~\eqref{eq:shootingS} holds on a fixed neighbourhood of the transported support by compactness, also in reverse time by symplecticity. For $1/2\le|\xi|\le2$, the difference
$(X_{v+s\xi}(t)-X_v(t))/s$ converges with its $(\xi,t)$ derivatives to $B_{t,a}\xi$. At a zero the image of $B_{t,a}$ is two-dimensional and $B'_{t,a}\xi$ is nonzero and orthogonal to it, by uniqueness and $B^{\mathsf T}B'=(B')^{\mathsf T}B$. Freeze one coordinate and use the invertible three-coordinate minor on finitely many charts. The volume in $(w,t)$ for $|w-v|\asymp s$ and separation at most $p$ is $O(s^3\min(1,(p/s)^3))$ for small $s$. Sum dyadically inside each of finitely many small velocity balls. Cross terms between balls obey the same $O(p^3(1+|\log p|))$ bound by the convolution argument in Section~\ref{s:twoflight}. This proves~\eqref{avg:pair} with fixed neighbourhoods. For small $|v-w|$, each outgoing velocity is within $|v-w|$ of an incoming one, since all four velocities lie on a sphere of radius $|v-w|/2$. Choose this separation threshold small enough to put both outgoing preimages in the preceding neighbourhood. The two-flight estimate and persistence then suffice. Above that fixed threshold,~\eqref{eq:elasticT} gives two independent scalar coordinates on finitely many charts of the compact return set, including a neighbourhood of the eligible phases. The volume at tolerance $p$ is $O(p^2)$ with the observation time integrated, and $O(p)$ after persistence over a time of order $p$. The measure here is in the full space of the two outgoing velocities, position and launch time. In particular, no change of variables along an energy sphere is needed in this volume bound. All initial phases are retained and the small-weight losses in Section~\ref{weights:proof} are absent.

\end{remark}

\subsection*{An explicit time interval and warm initial data}

An explicit, conservative choice of \(T_0(f_0)\) in the units of \eqref{eq:introN} can be written directly in terms of the initial density. Set \(F=\|f_0\|_\infty\), \(D=\|\nabla_{x,v}f_0\|_\infty\) (using the Euclidean norm on \(\R^6\)), and \(V_0=\max\{|v|:(x,v)\in\operatorname{supp} f_0\}\), and define
\[
 A=\tfrac{4\pi}{3}(V_0+1)^3,\qquad
 M=1+4\pi AF,\qquad H=2+4\pi AF+8\pi AD .
\]
Then one may take
\begin{equation*}\tag{C}\label{eq:window}
 T_0(f_0)=\min\left\{\frac1{2M},\,
 \frac{\log 2}{2(1+H)},\,\frac1{8\sqrt H}\right\}.
\end{equation*}

On this interval Lemma~\ref{l:window} gives $\|\nabla E\|_\infty\le H$ and $HT_0^2\le 1/64$. For two flights from the same position, the integral equation on a lag of length $\ell$ bounds the supremum of the position difference by $\ell|v-w|$ plus $H\ell^2/2$ times that supremum. At the other endpoint their separation is therefore at least $\ell|v-w|/2$. At lags $\ell\ge d$ the admissible $w$ lie in a ball of radius $2r/d$, proving~\eqref{eq:weightreturn} with unit weights. Both other conditions are immediate.

Wherever \(\rho_0(x)>0\), the conditional velocity density is positive on an open ball. A warm example without axial symmetry is
\[
 f_0(x,v)=
 \begin{cases}
 C\exp(-1/(1-r))&r<1,\\
 0&r\ge1,
 \end{cases}
 \qquad
 r=\sum_{l=1}^3\left(\frac{x_l^2}{a_l^2}+
                        \frac{v_l^2}{b_l^2}\right),
\]
with positive scales, distinct \(a_l\), and \(C\) chosen for unit mass. Neither reflection symmetry nor independence of \(x\) and \(v\) is needed.

\begin{example}[Unit weights beyond the directional criterion]\label{ex:negative}
For each~$S>0$ there is a probability density~$f_0\in C_c^\infty(\R^6)$ whose solution on~$[0,S]$ satisfies
\begin{equation*}
 c_S<0,\qquad
 \inf_{\substack{0\le a<b\le S\\ (x,v)\in\R^6}}
 \sigma_2\left(\frac{B_{b,a}(x,v)}{b-a}\right)>0\,,
\end{equation*}
where~$\sigma_2$ is the second largest singular value. Theorem~\ref{thm:main} applies with~$\theta=\Gamma=1$. The initial position and velocity marginals can each have trivial Euclidean symmetry group.
\end{example}

\begin{proof}
The spatial infimum in Remark~\ref{rem:D-endpoint} can select a different point for each direction. For the field constructed below, all minimizing directions at a given point lie on a single line.

\emph{A radial solution.} Choose orthogonal unit vectors~$e_1,e_2$ and a smooth probability bump supported on a small closed ball about~$(e_1,e_2)$ and positive in its interior. At time zero take its average over simultaneous rotations in~$\mathrm{SO}(3)$. The support is connected as the image of the product of the ball with the rotation group, and~$|x\times v|\ge j_0>0$ there. By uniqueness the solution stays rotation invariant. With~$m_t(r)$ the mass inside radius~$r$, Gauss' law gives~$E(t,x)=m_t(r)x/r^3$. Along a characteristic in the support the angular momentum magnitude~$j$ is constant and
\begin{equation*}
 r''=\frac{j^2}{r^3}+\frac{m_t(r)}{r^2}>0,\qquad
 \frac{\dd}{\dd t}\frac{|V|^2}{2}=\frac{m_t(r)}{r^2}r'\,.
\end{equation*}
Until the radius starts increasing the speed cannot grow. At the start of the increasing part the radius is at least~$j_0/V_0$, where~$V_0$ bounds the initial speed. The subsequent gain in kinetic energy is at most~$\int_{j_0/V_0}^\infty r^{-2}\dd r$. The same argument applies after time reversal. Thus the velocity support stays bounded, and so does~$\rho$ by conservation of~$\|f_t\|_\infty$. The radial and tangential eigenvalues of~$\nabla E$ are~$4\pi\rho-2m_t(r)/r^3$ and~$m_t(r)/r^3$, respectively, so the field gradient stays bounded too. Proposition~\ref{p:classical} gives a smooth solution on every finite interval.

\emph{The critical interval.} The radial eigenvalue is negative at every radius beyond the spatial support. Its minimum~$-\kappa(t)<0$ is continuous in time by uniform decay at infinity on compact time intervals. Rotating the minimizing position gives~$m(t,w)=-\kappa(t)|w|^2$ in Remark~\ref{rem:D-endpoint}. On~$[-L,L]$ consider the lowest Dirichlet eigenvalue of~$-\partial_t^2-\kappa(t)$. It is positive for small~$L$ by Poincar\'e's inequality and negative for large~$L$ by testing with a function equal to one on~$[-1,1]$ and linear down to zero at both endpoints. The derivative term costs~$2/(L-1)$ while the negative term is at most~$-\int_{-1}^1\kappa(t)\dd t$. Rescaling to~$[-1,1]$ gives continuity in~$L$. The minimum decreases strictly under interval enlargement, since otherwise a zero-extended minimizer would solve the eigenvalue equation and vanish on an open interval. Let~$L_*$ be the zero of this eigenvalue.

For any flight in the critical interval and~$\xi\in\ker B_{b,a}$, extend~$z(t)=B_{t,a}\xi$ by zero outside~$[a,b]$. Integration by parts gives
\begin{equation*}
 0=\int_a^b\bigl(|z'|^2+z\cdot\nabla E(t,X(t))z\bigr)\dd t
 \ \ge\int_{-L_*}^{L_*}\bigl(|z'|^2-\kappa(t)|z|^2\bigr)\dd t\ \ge0\,.
\end{equation*}
Equality forces~$z=\phi e$ for a constant vector~$e$ and the positive scalar ground state~$\phi$, by simplicity of the first Dirichlet eigenvalue. Indeed, a scalar minimizer can be taken nonnegative by taking its absolute value, and ODE uniqueness excludes an interior zero and gives simplicity from the left boundary condition. Thus if~$\xi\ne0$, then~$[a,b]=[-L_*,L_*]$. Equality in the first comparison then puts~$e$ in the eigenspace of~$-\kappa(t)$ along the flight at every interior time. The tangential eigenvalues are nonnegative, so this space has dimension at most one. Since~$z'(a)=\xi$ on the flight, the kernel has dimension at most one.

\emph{Uniformity over all launches.} Write~$D_{b,a}=B_{b,a}/(b-a)$ and set~$D_{a,a}=I$ by continuity. On~$[-L_*-1,L_*+1]$ we have~$D_{b,a}\to I$ uniformly in the times as~$|x|+|v|\to\infty$. Indeed, outside a ball of large radius~$R$ containing the spatial support, the field gradient is~$O(R^{-3})$. For large~$|v|$, bounded acceleration makes the speed projected onto the initial velocity direction at least~$|v|/2$, so time in the ball is at most~$4R/|v|$. For bounded velocities and large~$|x|$ the flight misses the ball. Thus the integral of~$\|\nabla E(t,X(t))\|$ tends uniformly to zero. The claim follows from
\begin{equation*}
 D_{b,a}-I=\int_a^b\frac{(b-t)(t-a)}{b-a}\nabla E(t,X(t))D_{t,a}\dd t
\end{equation*}
and the uniform bound on~$D$ from Gronwall's inequality. On the remaining compact set of launches and times, continuity gives a positive minimum of~$\sigma_2(D)$ at~$L_*$ and preserves it for some~$L>L_*$. Translate~$[-L,L]$ to~$[0,2L]$. The negative eigenvalue gives~$c_{2L}<0$. Use the change of units following Lemma~\ref{l:window} with the factor~$\lambda=2L/S$. The identities
\begin{equation*}
 \nabla E^\lambda(t,x)=\lambda^2\nabla E(\lambda t,\lambda^{2/3}x),\qquad
 B^\lambda_{b,a}(x,v)=\lambda^{-1}B_{\lambda b,\lambda a}(\lambda^{2/3}x,\lambda^{-1/3}v)
\end{equation*}
preserve the directional quotient under~$z(t)\mapsto z(\lambda t)$ and preserve the normalized shooting matrix at corresponding arguments.

\emph{Removing symmetry.} Both inequalities persist under small smooth perturbations of the initial density in~$C^1$ supported in a fixed larger ball. To see this, write~$f$ for the translated and rescaled solution and~$g$ for the perturbed one. With~$u=g-f$, subtraction gives
\begin{equation*}
 (\partial_t+v\cdot\nabla_x+E[g]\cdot\nabla_v)u
   =-E[u]\cdot\nabla_v f\,.
\end{equation*}
While~$\|E[u]\|_{C^1}\le1$, bounded acceleration confines both supports to a fixed ball. Step~1 of Proposition~\ref{p:classical} gives~$\|E[u]\|_{C^1}\le C\|u\|_{C^1}$. Integrating this transport equation and its first derivatives along the flow of~$g$, using the bounded second derivatives of~$f$, yields~$\sup_t\|u_t\|_{C^1}\le C_S\|u_0\|_{C^1}$ by Gronwall. Small initial error and continuation close the estimate through~$S$. The same negative test function still works since the directional integrands change by at most~$\|\nabla E[u]\|_\infty |z|^2$. The two flows differ uniformly by~$O_S(\|u_0\|_{C^1})$ for identical launches. The bounded spatial Hessian of~$E[f]$ gives the same error for the field gradients along these trajectories. Subtracting the two integral equations for~$D$ and using Gronwall gives this error for~$D$ itself, uniformly down to zero lag. Singular values vary by at most the operator norm of the change.

Mix the initial density with four fixed smooth product densities with distinct small coefficients, reducing its coefficient by their sum. In each marginal choose four disjoint closed balls outside the original support, with affinely independent centres, as the bump supports. The original support remains connected under the flow, scaling and projection, and the mixture is arbitrarily close in~$C^1$ as the coefficients tend to zero. The mass of the original component and the four new masses are all distinct. An isometry preserving either marginal therefore fixes its four centres and is the identity. Finally the rank argument of Remark~\ref{rem:S} now applies on every bounded phase range, giving the return bound~$O_{R,d}(r^3(1+|\log r|))$ for unit weights. The mass and elastic conditions are immediate.
\end{proof}

\subsection*{Physical motivation}
\enlargethispage{\baselineskip}
One of the fundamental questions in kinetic theory is to understand how the collective motion of a large number of interacting particles gives rise to a deterministic continuum evolution. For systems of charged particles, this question is particularly subtle due to the coexistence of two characteristic features of the Coulomb interaction: its long-range nature and its strong singularity at short distances.

On the one hand, each particle experiences the cumulative influence of a large number of distant particles, suggesting that its motion should be well approximated by a self-consistent electric field generated by the macroscopic charge distribution. On the other hand, exceptionally close encounters between individual particles may produce arbitrarily large instantaneous accelerations and substantial velocity deflections. It is therefore far from evident that the collective dynamics should remain accurately described by a smooth mean field in the presence of such singular microscopic interactions.

The central physical question is whether these violent but localized interactions can accumulate and propagate through the particle system to produce a non-negligible macroscopic effect. This difficulty is particularly pronounced for the Coulomb interaction, since particles remain dynamically coupled at all times, and the perturbation generated by a single close encounter may influence the subsequent trajectories of many other particles.

In this paper, we address this question for the three-dimensional repulsive Coulomb system in the mean-field scaling. We establish a quantitative derivation of the Vlasov--Poisson equation directly from the Newtonian particle dynamics, without any regularization of the Coulomb force or symmetry assumption on the initial distribution. Our results show that, on the time intervals considered here, the collective motion is accurately captured by the Vlasov--Poisson evolution even in the presence of strong microscopic interactions.

The argument uses the repulsive sign throughout.

\subsection*{Previous results and the role of the hypotheses}

For smooth interactions the passage from individual characteristics to a stability estimate for measures goes back to Braun and Hepp~\cite{bh} and Dobrushin~\cite{dob}. See also Golse~\cite{golse}. For independent data, Hauray and Jabin~\cite[Theorem~2]{hj} treated singularities of order \(|x|^{-\alpha}\), \(\alpha<1\), under their force hypotheses. Boers and Pickl~\cite{bp} considered near-Coulomb forces with a cutoff. For the three-dimensional Coulomb force, Lazarovici and Pickl~\cite[Theorem~4.2]{lp} used cutoff radii \(N^{-\delta}\), \(0<\delta<1/3\), and Feistl-Held and Pickl~\cite[Theorem~2.1]{fp} reached \(N^{-5/12+\sigma}\) for small \(\sigma>0\). Lazarovici~\cite{laz} also obtained a combined mean-field and point-particle limit for extended charges.

Other results use structure in the data or the evolution. The monokinetic result of Serfaty and Duerinckx~\cite[Appendix~A, Theorem~2]{sd} compares the particles with a density and a single velocity field solving pressureless Euler--Poisson. In the stochastic setting, see Jabin and Wang~\cite{jw18} for relative entropy estimates with \(W^{-1,\infty}\) kernels, Nam and Nguyen~\cite[Theorem~1.1]{nn} for potential exponents below one with vanishing viscosity \(N^{-\delta}\), \(1/2<\delta<1\), and Feng and Wang~\cite[Theorem~1.3]{fw} for Vlasov--Poisson--Fokker--Planck in three dimensions. For comparison, Jiang, Qiao, Wu and Zhang~\cite[Theorem~2.1]{jqwz} give a uniform-in-time \(O_\varepsilon(kN^{-1+\varepsilon})\) marginal total variation estimate for repulsive three-dimensional Vlasov--Poisson--Fokker--Planck with velocity diffusion. The particle dynamics in \eqref{eq:introN} have neither diffusion nor a force cutoff; our path estimate concerns the original labels on fixed intervals.

Duerinckx and Jabin~\cite[Theorem~1.1]{dj} treat the two-dimensional Coulomb interaction without cutoff. To see the issue in applying that criterion here, in dimension three at zero noise the exponent \(6/(3+2\gamma)\), with \(0\le\gamma<(19-\sqrt{265})/16\), exceeds \(3/2\). The kernel in \eqref{eq:introN} is locally in \(L^p\) precisely for \(p<3/2\) among \(p\ge1\). More recently, Duerinckx and Jabin~\cite{dj2} introduced an approximate Liouville flow method controlling the likelihood ratio relative to the mean-field product law; for deterministic Newton dynamics this covers two-dimensional Coulomb and a wide range of three-dimensional sub-Coulomb interactions~\cite[Theorem~1.1]{dj2}, while three-dimensional Coulomb interactions are reached with velocity diffusion~\cite[Theorem~1.4]{dj2} or when the mean-field solution is a spatially homogeneous Maxwellian~\cite[Theorem~1.5]{dj2}.

\subsection*{A close passage and the scale of the error}
\enlargethispage{\baselineskip}

At distance \(N^{-1}\), acceleration of order \(N\) acting for time \(N^{-1}\) can change a velocity by order one. Taking a time supremum for each label before averaging its square records such a deflection at scale \(1/N\).

Why should the estimate for the labelled trajectories in Theorem~\ref{thm:main} be plausible at all? Even at time zero the force on a tagged particle has infinite second moment (for \(N\ge 2\)). Indeed, condition on its position \(x\) with \(\rho_0(x)>0\) and on all but one of the remaining particles. The unconditioned position has density bounded below near \(x\), and the singular part of the second moment contains
\[
 \frac1{N^2}\int_0^\epsilon r^{-4}r^2\dd r=\infty .
\]
We should therefore first ask how much velocity is transferred in a passage.

Consider a straight relative path \(p+tu\), where \(p\perp u\), \(b=|p|>0\) and \(|u|\asymp1\). Direct integration gives
\[
 \frac1N\int_{\R}K(p+tu)\dd t=\frac{2p}{N|u|b^2}.
\]
In a bounded time interval, with bounded phase density and velocities, the volume of starting positions giving a closest approach in the interior with impact parameter in \([b,2b]\) is \(O(b^2)\). Indeed the longitudinal coordinate ranges over an interval of bounded length and the transverse coordinates lie in an annulus. Thus the expected contribution for one label at a single dyadic scale is heuristically
\[
 \underbrace{N b^2}_{\text{number of partners}}
 \ \underbrace{(Nb)^{-2}}_{\text{squared impulse}}
 =N^{-1}.
\]
The range \(N^{-1}\lesssim b\lesssim1\) contributes a logarithm. At its lower end a single passage can change a velocity by order one, but the same count predicts only order one such pairs in the whole system. This explains both the placement of the supremum inside the label average and the small power loss in Theorem~\ref{thm:main}.

There are two gaps in this calculation. It adds squares of impulses, although a particle feels their sum. It also uses an incoming volume law for a straight line. For the true trajectories the other particles can change the incoming direction, and the next encounter can involve a particle already seen. We discuss the two issues separately.

\subsection*{What the earlier approaches control}

The following discussion includes some approaches we tried in working towards the trajectory error estimate \eqref{eq:strong} (established in Proposition~\ref{p:rates}). We specify the step at which each direct estimate loses information. These calculations leave open other uses of the same methods.

\paragraph{1. Comparing all trajectories at a common resolution.}
\enlargethispage{\baselineskip}
A Lipschitz comparison for the particle accelerations encounters the coefficient \(1/(Nr^3)\) at distance \(r\). Even replacing the particle sum by a bounded density leads to \(\int_b^1\dd r/r\) in an absolute derivative estimate near a point of positive density. At the scale of one passage there is a second problem. On the straight path above,
\[
 \int_{\R}\frac{\dd t}{N|p+tu|^3}=\frac{2}{N|u|b^2}.
\]
At \(b=N^{-1/2}\) the impulse is only \(O(N^{-1/2})\), whereas this stability coefficient is already of order one. At \(b=N^{-1}\) the coefficient is of order \(N\). Using the worst pair in a common Gronwall estimate would transmit this cost to all labels. In our proof the large pairs stay in the exact equations of small groups. The comparison with the smooth field is made for the force from outside each group.

\paragraph{2. Angular averaging, duality and second moments.}
For rotationally correlated polygonal data, the angular variable can be averaged within an orbit, whereas an independent sample from a warm density has no prescribed partners on such an orbit. There is a related issue if one moves the force onto a smooth test function. Symmetrizing the weak equation gives the pair factor
\[
 K(x-y)\cdot\big(\nabla_v\varphi(x,v)-\nabla_v\varphi(y,w)\big).
\]
A difference of smooth functions of position gains a factor \(|x-y|\). Here the two velocities may remain separated even as \(y\to x\). For example, take \(\varphi=|v|^2/2\) locally on a phase ball, so the difference there is \(v-w\). This particular observable admits a potential energy compensation. A general velocity test has no such radial identity.

One can also integrate along the transport before estimating the dual kernel. For the straight passage, even the transverse component remaining after the odd longitudinal component cancels has squared integral in the impact plane proportional to
\(\int_0^\epsilon b^{-2}b\dd b\).
Thus an unrestricted square-integrability estimate at this step still diverges. The logarithm in the preceding scale count is tolerable only after one has justified the range of scales and the cost of the exceptional passages. We use repulsion to obtain such bounds on the interacting paths.

\paragraph{3. Modulated energy, entropy and a moving pair correction.}
\enlargethispage{\baselineskip}
For a warm density the best single velocity field in mean square is the conditional mean \(\bar v(x)\). Already at time zero the irreducible error is
\[
 \inf_U\iint |v-U(x)|^2 f_0(x,v)\dd x\dd v
 =\iint |v-\bar v(x)|^2 f_0(x,v)\dd x\dd v>0 .
\]
The strict inequality follows from positivity on an open velocity ball wherever \(\rho_0>0\). This is why the labelled comparison uses the full characteristics. Energy conservation still plays a role in the proof of the separate energy estimates.

For a positive smooth comparison density \(g\) on a local phase patch, put \(a=\nabla_v\log g\). In differentiating a product comparison along the particle flow one encounters
\[
 \frac1N K(x-y)\cdot(a(x,v)-a(y,w)).
\]
When \(a(x,v)=-\beta v\), this is exactly
\(\frac{\beta}{N}\frac{\dd}{\dd t}|x-y|^{-1}\).
For a general score the residual need not be radial. If the limiting score difference at \(y=x\) is nonzero, one can choose a cone of relative positions on which the term is at least \(c/(Nr^2)\) for nearby velocities. A direct positive exponential moment on that patch then contains
\(\int_0^\epsilon \exp(c'/(Nr^2))r^2\dd r=\infty\),
even after inserting a factor \(\exp(-C/(Nr))\) for fixed \(N\). This local calculation does not require a global logarithmic derivative at the boundary of the support.

We also considered correcting only those pairs that are close and isolated. If \(A_{ij}\) is a pair primitive and \(\chi_{ij}\) selects the pair, then along the exact flow
\[
 \int_0^s\chi_{ij}\dot A_{ij}\dd t
 =[\chi_{ij} A_{ij}]_0^s-\int_0^s\dot\chi_{ij} A_{ij}\dd t .
\]
The last integral depends on entries and exits, including changes caused by a third particle. A bound on the number of selected pairs at each time alone gives no bound on this term. We retain the idea of isolating pairs, but on a given prefix we form the groups from accumulated weights and keep the groups fixed throughout the comparison on that prefix (Proposition~\ref{p:bulk}). Physically, decoupling a small fixed group~\(U\) from the remaining \(N-\#U\) particles naturally separates the exterior influence on each member \(i\in U\) into two components: the smooth electrostatic tidal field \(E(t,X_i)\) generated by the macroscopic background space charge, and the rapidly oscillating, weak plasma microfield fluctuations (granularity noise) \(\sum_{j\notin U}F_{ij}(t)-E(t,X_i(t))\) (with \(F_{ij}=N^{-1}K(X_i-X_j)\)) exerted by the discrete exterior particles. Because these distant fluctuations largely cancel in time, their accumulated net impulse \(g_i(t)=\int_0^t\bigl(\sum_{j\notin U}F_{ij}(u)-E(u,X_i(u))\bigr)\dd u\) remains well below \(N^{-1/3}\) and is therefore unable to overcome the local Coulomb repulsive barrier inside~\(U\).

\paragraph{4. First marginals and the BBGKY hierarchy.}
\enlargethispage{\baselineskip}
Passing to the first marginal avoids the need to follow an individual label. Its equation, however, tests the second marginal against the singular pair factor in paragraph~2. Even a small error in total variation need not be small in this pairing. To see this, denote that factor by \(H\), take a unit vector \(e\), and choose the local quadratic test above around \((0,e)\) and \((0,0)\). Let \(P_r\) give equal mass to
\[
 ((re,e),(0,0))\quad\text{and}\quad ((0,0),(re,e)).
\]
Then \(H=r^{-2}\) on both atoms. If \(P\) is a smooth compactly supported symmetric probability density and \(Q_r=(1-r^2)P+r^2P_r\), then
\[
 \|Q_r-P\|_{\rm TV}\le 2r^2,\qquad
 \int H\,\dd(Q_r-P)=1-r^2\int H\,\dd P.
\]
Smoothing the atoms on balls of radius \(o(r)\) preserves the limit. This example concerns the topology of the estimate alone. It makes no claim that \(Q_r\) occurs along the particle flow. To exploit the hierarchy one would need additional control near the diagonal or cancellation in time. Here we estimate the time spent near the diagonal together with the number of ways the same labels can return to it.

\paragraph{5. Counting contacts by following a tagged path.}
For a prescribed absolutely continuous curve \(\Gamma\) and an independent Vlasov characteristic \(Y\) with bounded speed and spatial density,
\[
 \pr\{\inf_{0\le t\le T}|Y(t)-\Gamma(t)|\le b\}
 \lesssim b^3+b^2\left(T+\int_0^T|\dot\Gamma|\dd t\right).
\]
Indeed partition time into intervals on which the integral of a speed bound for \(Y\) plus \(|\dot\Gamma|\) is at most \(b\), using equal increments except for the last interval. A hit implies distance at most \(2b\) at the left endpoint. The difficulty with iterating this estimate along a tree of actual contacts is already present at the first edge. After fixing the other initial phases, varying the new label changes the path of its prospective partner. Removing the label would require a separate control of the resulting displacement at the scale of the tube.

This observation suggests two different ways to use the independence at time zero. For the exterior sum we prove a simultaneous estimate over a deterministic family of test paths, so that the path may be chosen afterwards. For the large encounters we change variables in the initial sample, keeping the response to the new label in the Jacobian. The second procedure is the subject of the next discussion.

\subsection*{Measuring a tree at different times}

Our weighted graph approach is inspired in part by the
pioneering work of Deng, Hani, and Ma~\cite{DHM1,DHM2}
on Hilbert's sixth problem, particularly their use of
graphical structures to organize many-particle interactions
and estimate the associated phase-space volumes.

Consider first a chain of two encounters, \(12\) near time \(s\) and \(23\) near time \(t\). Write \(Z_i=(X_i,V_i)\). At fixed times consider the three measurements
\[
 Z_1(0),\qquad Z_2(s)-Z_1(s),\qquad Z_3(t)-Z_2(t).
\]
For independent characteristics one recovers the initial phases in order. Each step translates a known phase and reverses a volume-preserving flow, so the absolute Jacobian is one. For the interacting system the first relative phase can already depend on the third initial phase. Liouville's theorem at \(s\) and at \(t\) gives no formula for this mixed determinant. Even conditioning on the initial phases outside the chain leaves their subsequent motion coupled to the chain.

There is a useful distinction between changing a velocity and changing a position. An impulse at \(s\) changes velocity immediately, but its free contribution to position at \(t\) is proportional to \(t-s\). In the linearized equations each further force samples a position. For chronologically ordered insertions this gives the product
\[
 \prod_{j=1}^{l} k_{e_j}(t_j)
 \prod_{j=1}^{l-1}|t_{j+1}-t_j|
\]
of \eqref{eq:word} (introduced in Section~\ref{s:words}). Here \(k_e\) bounds the force derivative, or a secant matrix for two histories. The time gaps are especially valuable where two large interactions are nearly simultaneous. For instance, if the relative position on an edge is prescribed at \(s\), a variation preserving that measurement satisfies
\[
 \int k_e(t)|\delta X_i(t)-\delta X_j(t)|\dd t
 \le \|\delta V_i-\delta V_j\|_\infty
       \int |t-s|k_e(t)\dd t .
\]
This replaces the mass of the derivative by a time moment. The same vanishing of the instantaneous position response enters the trace formula \eqref{eq:detformula} (Section~\ref{s:jacobian}).

A third encounter, between \(1\) and \(3\), closes a triangle. At a common time its relative phase is the sum of the other two, up to orientation. Counting it as a third independent volume constraint would overcharge the initial sample. If the three times nearly coincide, we use the short gaps to compensate for the large weights on the cycle. If they are separated, the extra encounter restricts the evolution between measurements. Lemma~\ref{l:lags} controls the short gaps. Lemmas~\ref{l:lag} and~\ref{encounter:cycle} estimate the cycle integral at short and general spans, respectively. This distinction explains why both the rank of a graph and the time distribution of its edges enter the argument.

The actual construction selects a forest, groups certain slow pairs at a common anchor and treats deleted bridges by a separate volume estimate. Proposition~\ref{p:coordinates} gives injectivity and an absolute Jacobian at least \(1/2\) on the admissible set for fixed measurement times and discrete choices. We integrate the times afterwards, without differentiating a first hitting time. On a tree with \(n\) vertices the factor \(N^{-(n-1)}\) in \eqref{eq:vol} (Section~\ref{s:vol}) offsets all but one of the \(n\) powers of \(N\) from labelling. Controlling the remaining losses, in particular for trees with order \(\log N\) vertices, requires the weighted graph estimates below.

\subsection*{How the estimates fit together}
\enlargethispage{\baselineskip}

\begin{figure}[htbp]
\centering
\begin{tikzpicture}[
  box/.style={
    draw=figblue!80!black,
    fill=figblue!4,
    rounded corners=2pt,
    line width=0.7pt,
    text width=2.68cm,
    align=center,
    inner sep=4.5pt,
    font=\footnotesize
  },
  arr/.style={
    -{Stealth[length=5pt,width=4pt]},
    line width=0.8pt,
    draw=figgray!80!black
  },
  lbl/.style={
    font=\scriptsize,
    align=center,
    text=black!80
  }
]
\node[box] (b1) {\textbf{Microscopic system}\\[2pt] Exact $N$-particle\\ Coulomb dynamics\\ \eqref{eq:introN}};
\node[box, right=1.08cm of b1] (b2) {\textbf{Weighted graphs}\\[2pt] Marks, tests\\ and rank bounds\\ (Secs.~\ref{s:encounters}--\ref{sec:part2})};
\node[box, right=1.08cm of b2] (b3) {\textbf{Phase volume}\\[2pt] Pins, Jacobian\\ and stopping tests\\ (Secs.~\ref{sec:part3}--\ref{s:twocycles})};
\node[box, right=1.18cm of b3] (b4) {\textbf{Mean-field limit}\\[2pt] Trajectories, $W_2$,\\ $\kin,\pot$ \& $d_{\rm TV}$\\ (Sec.~\ref{sec:part4})};
\draw[arr] (b1) -- node[above=2pt,lbl] {Sec.~\ref{sec:part1}} node[below=2pt,lbl] {groups} (b2);
\draw[arr] (b2) -- node[above=2pt,lbl] {extract} node[below=2pt,lbl] {$H,D$} (b3);
\draw[arr] (b3) -- node[above=2pt,lbl] {$\pr(\text{stop})$} node[below=2pt,lbl] {$\le C N^{-d_*}$} (b4);
\end{tikzpicture}
\caption{Schematic overview of the proof of Theorem~\ref{thm:main}, from the unregularized $N$-particle Coulomb dynamics \eqref{eq:introN} to the Vlasov--Poisson limit \eqref{eq:introVP}.}
\label{fig:roadmap}
\end{figure}
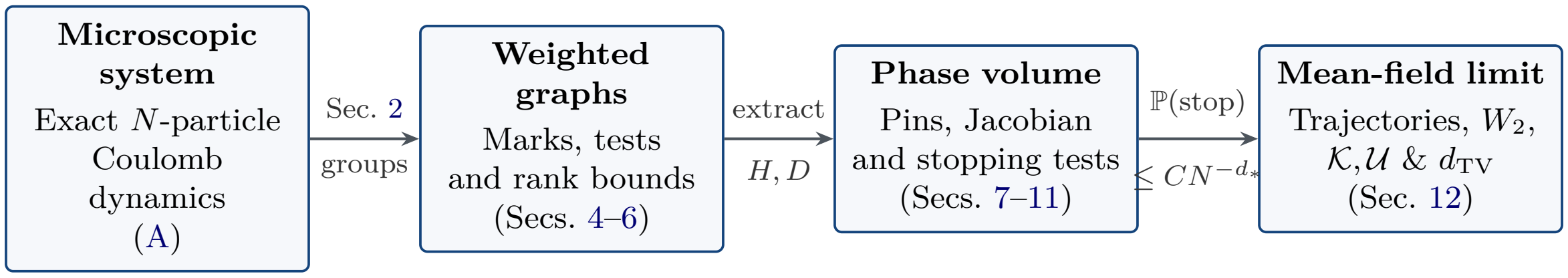

Write \(r_{ij}=|X_i-X_j|\) for the distance between particles \(i\) and \(j\). Up to logarithmic factors and endpoint terms, a natural quantity to monitor for a pair \((i,j)\) on a time interval \([0,s]\) is
\[
 \int_0^s\frac{\dd t}{N r_{ij}^3 q_{ij}},
 \qquad q_{ij}=\min\big(1,r_{ij}+|V_i-V_j|+(N r_{ij})^{-1/2}\big).
\]
At distance \(p\) for time \(p/q\), this integral scales as \(1/(Np^2q^2)\), or \(N\) times the squared impulse. Lemma~\ref{l:weight} makes this comparison precise. The full weight \eqref{eq:w} (defined in Section~\ref{s:weights}) also controls \(\sup r_{ij}^{-2}/(N\log N)\) and the integrals needed to compare forces. Figure~\ref{fig:roadmap} shows how the estimates fit together.

\paragraph{From pair weights to trajectories.}
Tree sums bound the component sizes in~$\{w_e>N^\beta\}$. Within each component we retain the exact forces. For its exterior, the path approximation of Section~\ref{s:net} gives a comparison with the Vlasov field even along sample-dependent paths. On the probe and initial-separation events, Proposition~\ref{p:bulk} requires control of bounded trees and of short arms from a single vertex. To average the remaining internal impulses over the labels we also sum the single-edge graphs. Their total weight is~$O(N^{1+\delta})$, giving an internal contribution of order at most~$(\log N)N^{-1+\delta}$ to the mean square error in Section~\ref{s:combine}.

\paragraph{From a first violation to a graph.}
Sections~\ref{s:returns} and~\ref{sec:flights} estimate the volume of repeated approaches. We use these estimates to identify pairs that need a separate graph weight $\wt_e$ and time measure $\Omega_e$. The physical weight $w_e$ still controls the force. Section~\ref{s:plain} defines one stopping time for the rank sums, the local and cycle tests, the tests on marked and unmarked pairs, and the two launch tests. In Section~\ref{s:weightedgraphs}, Theorem~\ref{thm:rank} propagates bounds from ranks \(K,\ldots,5K-1\) to higher ranks, and Theorem~\ref{thm:extract} bounds the mass lost in excluding large extension sums and small cyclic weights. In Sections~\ref{s:pressure}--\ref{s:reduce}, an exponential quadratic size penalty \(e^{-k^2/(c^2\log N)}\) further suppresses graphs with more than \(O(\log N)\) edges (while stamp variation tames tree enumeration), thereby selecting graphs of size \(O(\log N)\) and the relative phases to measure so that the combinatorial entropy of labelling is balanced by the \(O(1/N)\) phase-space volume gain per tree edge.

\paragraph{From measurements to probability.}
Each edge is measured at its own time, so volume preservation at one time does not give the required Jacobian. We group slow pairs, measure a forest and restore the remaining interactions. A velocity impulse has zero instantaneous position response. The intervening time gaps control repeated interactions, cycle weights and the logarithmic derivative of the determinant. The same response estimates applied to two histories give injectivity (Sections~\ref{s:words}--\ref{s:vol}).

\subsection*{Formal verification in Lean 4}
The complete proof of Theorem~\ref{thm:main}, together with the geometric criteria in Remarks~\ref{rem:D-endpoint} and~\ref{rem:S}, the explicit initial window~\eqref{eq:window} and warm anisotropic datum, the strict negative-criterion example (Example~\ref{ex:negative}), Theorems~\ref{thm:rank}--\ref{thm:extract}, and all supporting estimates across Sections~\ref{s:returns}--\ref{sec:part4}, has been formally verified in Lean~4 (\texttt{v4.37.0-rc2}) on top of \texttt{mathlib4}, with no \texttt{sorry} placeholders and no axioms beyond Lean's standard logical foundations (\texttt{propext}, \texttt{Classical.choice}, and \texttt{Quot.sound}). The expanded statement of Theorem~\ref{thm:main} (\texttt{CoulombR12/Manuscript.lean}), the 78-statement manuscript index (\texttt{paper-index.md}, \texttt{paper-index.tsv}), reproducible build and kernel-replay scripts (\texttt{scripts/verify\_r12.py}), and a standalone verification archive (\texttt{CoulombR12-checked.zip}) are publicly available in Release~2 (\texttt{v2.0.0}) at \href{https://github.com/d3c9dent/coulomb-r3-lean-}{\texttt{https://github.com/d3c9dent/coulomb-r3-lean-}}~\cite{coulomb-lean}. A full verification summary and an index of the principal Lean~4 declarations appear in the section \hyperref[sec:formalization]{\emph{Formal Verification in Lean~4}} following Section~\ref{sec:part4}.

\subsection*{Organization of the paper and notation}
\enlargethispage{\baselineskip}
After integration each tree edge costs \(O(1/N)\) up to explicit losses, leaving one power of \(N\) from labelling. Stamp variation controls large trees (Section~\ref{s:count}). At short lags we use local separation. To estimate long returns we integrate over both absolute times and preserve the restriction on the initial phases. Elastic encounters require a separate choice of the outgoing trajectory. Sections~\ref{s:combine}--\ref{s:tv} turn the resulting bounds on the physical impulses into the conclusions of Theorem~\ref{thm:main}.

Throughout the paper, subintervals \([0,s]\subset[0,T]\) are referred to as prefixes. Unless explicitly stated otherwise, all constants in estimates are independent of \(N\), though they may depend on fixed bounds for the classical Vlasov--Poisson solution and on previously chosen parameters. We write \(a\lesssim b\) to mean \(a\le C b\), and \(a\asymp b\) when both \(a\lesssim b\) and \(b\lesssim a\) hold. Setting \(L=\log N\), we write \(a\preceq b\) to allow polylogarithmic losses of the form \(a\le C L^C b\). All norms on \(\R^3\) are Euclidean.

The order of the parameter choices is given in Sections~\ref{encounter:tests} and~\ref{s:combine}. Appendix~\ref{app:notation} collects the notation.

\clearpage
\part{Dynamics and Deterministic Estimates}\label{part:dynamics}

A close encounter can produce a large force even when the change in velocity is small. We use repulsion to bound the time that particles in a finite group spend at short distances and hence the impulse of each pair. The resulting weights identify the groups within which we keep the exact Coulomb forces. Under the initial separation and concentration hypotheses of Proposition~\ref{p:bulk}, two bounds on the weighted graph suffice to control the cumulative error from the other particles. To estimate the probability of repeated approaches, we also need information about the limiting flow. Section~\ref{weights:proof} uses~\eqref{eq:weightmass} and~\eqref{eq:weightreturn} to bound the volume of returning pairs and~\eqref{eq:weightelastic} to obtain a lower bound on the weight of at least one outgoing trajectory after an elastic deflection. Section~\ref{s:encounters} introduces the marks and stopping tests that single out encounters requiring separate probability estimates.

\section{Classical flow and return volumes}\label{s:returns}

\subsection{Classical fields from the initial density}\label{s:classical}

For classical theory see~\cite{pfaff,knopf}, and for stability with bounded spatial density see~\cite{loeper,iacobelli}. We include the argument to make the constants explicit.

\begin{proposition}\label{p:classical}
For each probability density \(f_0\in C_c^{1,1}(\R^6)\)
there exists a classical solution with uniformly Lipschitz phase gradient and bounded, jointly continuous spatial field derivatives through order two of the Vlasov--Poisson equation
on an initial interval of positive length, which is unique among
classical solutions with compact phase support on that interval.
Moreover, it can be continued past any finite endpoint up to which
its phase support remains bounded and
\(\int\|\nabla_x E(t)\|_\infty\dd t\) remains finite.
The derivative \(\nabla_x E\) is symmetric.
\end{proposition}

\begin{proof}
We establish the regularity of the field map, construct the local solution via Picard iteration, and then upgrade to higher regularity and the continuation criterion.

\medskip
\noindent\emph{Step 1: Field regularity and symmetry.}
On any fixed compact phase support, the field map \(g\mapsto E[g]\) satisfies
\(\|E[g]\|_{C^m_x}\le C_m\|g\|_{C^m_{x,v}}\) for each integer \(m\ge0\). This follows by moving the spatial derivatives onto \(g\) and using the local integrability of \(K\) together with its boundedness away from zero. Moreover, \(\nabla_x E\) is symmetric: regularizing \(K_\epsilon(y)=y(|y|^2+\epsilon)^{-3/2}=-\nabla(|y|^2+\epsilon)^{-1/2}\), integrating by parts shows that \(\nabla_x(K_\epsilon*\rho)=-\nabla^2\bigl((|\cdot|^2+\epsilon)^{-1/2}*\rho\bigr)\) is symmetric, and letting \(\epsilon\downarrow 0\) via dominated convergence (using \(|K_\epsilon|\le |K|\in L^1_{\rm loc}(\R^3)\) and \(\nabla\rho\in C_c^0\)) yields symmetry of \(\nabla_x E\).

\medskip
\noindent\emph{Step 2: Picard iteration, \(C^1\) bounds, and uniqueness.}
Starting from \(f^0(t)=f_0\), define \(f^{n+1}\) by transporting \(f_0\) along the characteristic vector field \((v,E[f^n])\). On a sufficiently short time interval (whose length depends only on the initial support radius and \(C^1\) norm), these iterates remain in a common enlarged compact support and have uniformly bounded \(C^1\) norms: the field bound controls the velocity and hence the position support, while in the Euclidean norm on \(\R^6\) paired with the operator norm on \(\nabla_x E\) (so the Jacobian of \((v,E)\) has operator norm \(\max(1,\|\nabla E\|_{\rm op})\le 1+\|\nabla E\|_{\rm op}\)), the phase gradient satisfies
\[
 \|\nabla f^{n+1}(t)\|_\infty \le \|\nabla f_0\|_\infty\exp\int_0^t\big(1+\|\nabla E[f^n](s)\|_\infty\big)\dd s.
\]
Choosing the interval short enough preserves a one-unit enlargement of the support and twice the initial \(C^1\) bound. Subtracting successive iterates along characteristics bounds each sup-norm difference by \(C\) times the time integral of the preceding difference; iteration therefore gives uniform convergence to a continuous mild solution, and the same estimate yields uniqueness.

\noindent\emph{Step 3: Lipschitz gradients and continuation.}
On compact phase support the estimate in Step~1 holds in \(W^{2,\infty}\) by distributional differentiation. Moreover \(K*D^2\rho\) is continuous in space and time whenever the density in phase is continuous with uniform \(C^{1,1}\) phase bound. Remove \(|x|<h\) from the kernel with a smooth cutoff: the error costs at most \(Ch\|D^2\rho\|_\infty\). Move both derivatives back to the remaining smooth kernel, then pass to the uniform limit. This identifies the classical second field derivatives.

Let \(A_n(t)=1+\operatorname{Lip}(\nabla f^n(t))\). Inductively the flow transporting \(f^{n+1}\) is \(C^2\) in phase. Its inverse has bounded first derivative by Step~2; its second derivative is bounded by \(C\int_0^t A_n(s)\dd s\), by differentiating the backward characteristic equation twice (the source is \(D^2 E[f^n]\) on two first variations) and applying Gronwall. Composing with \(f_0\) gives \(A_{n+1}(t)\le C+C\int_0^t A_n(s)\dd s\). Finite maxima and Gronwall give uniform bounds. Uniform convergence implies uniform convergence of first phase derivatives: compare each derivative with a difference quotient of step \(h\) at cost \(O(h)\), then let \(h\downarrow0\). The limiting gradient retains the Lipschitz bound. The equations give uniform convergence of time derivatives. Smoothness for smooth data follows by induction on the order of the same flow estimates: the highest derivative occurs only linearly.

The lifespan in Step~2 depends only on support and the \(C^1\) norm. Under the continuation hypotheses that norm stays bounded by the gradient estimate. Restarting within half the uniform lifespan of the endpoint extends the solution, with agreement on the overlap by uniqueness.
\end{proof}

\begin{lemma}[Initial time bound]\label{l:window}
With the constants in \eqref{eq:window}, the classical solution
exists through \(T_0(f_0)\). On that interval we have
\(\|\nabla_x E(t)\|_\infty\le H\) in operator norm and
\[
 \int_0^{T_0(f_0)}t\|\nabla_x E(t)\|_\infty\dd t
 \le 1/128 .
\]
\end{lemma}

\begin{proof}
We close a short-time bootstrap for the velocity support and phase gradient.

\medskip
\noindent\emph{Step 1: Bootstrap hypotheses and field estimates.}
Assume on \([0,t]\) that \(\operatorname{supp}_v(f_\tau)\subset \overline{B}(0,V_0+1)\) and \(\|\nabla f_\tau\|_\infty\le 2D\). Since transport preserves \(\|f_\tau\|_\infty=\|f_0\|_\infty=F\) and \(\int\rho_\tau=1\), integrating over velocity gives \(\|\rho_\tau\|_\infty\le AF\) and \(\|\nabla\rho_\tau\|_\infty\le 2AD\). Splitting \(E=K*\rho_\tau\) at unit radius, placing \(\nabla_x\) on \(\rho_\tau\) inside \(B(0,1)\), and integrating by parts outside \(B(0,1)\) (where the outward unit normal to \(\{|y|>1\}\) is \(-n(y)\), with \(n(y)=y/|y|\) the outward unit normal to \(B(0,1)\)) yields
\begin{align*}
 \nabla_x E(\tau,x)
 &= \int_{|y|<1} K(y)\otimes\nabla\rho_\tau(x-y)\,\dd y
    + \int_{|y|=1} K(y)\otimes n(y)\,\rho_\tau(x-y)\,\dd\sigma(y) \\
 &\quad + \int_{|y|>1}\nabla K(y)\,\rho_\tau(x-y)\,\dd y.
\end{align*}
Using \(\int_{|y|<1}|K|=4\pi\), \(|K(y)|\le 1\) on \(|y|>1\), \(\int_{|y|=1}|K|=4\pi\), \(\|\nabla K\|_{\rm op}\le 2\) for \(|y|>1\), and \(\int\rho_\tau=1\), we obtain
\[
 \|E(\tau)\|_\infty\le 4\pi\|\rho_\tau\|_\infty+1\le M,\qquad
 \|\nabla_x E(\tau)\|_\infty
 \le 4\pi\|\nabla\rho_\tau\|_\infty + 4\pi\|\rho_\tau\|_\infty + 2
 \le H.
\]

\medskip
\noindent\emph{Step 2: Closing the bootstrap and time-window bound.}
Note that \(D>0\) (as \(f_0\in C_c^{1,1}(\R^6)\) is a compactly supported probability density, hence nonconstant), \(M\ge 1\), and \(H\ge 2\) (giving \(0<T_0\le 1/2\)). By~\eqref{eq:window}, for \(t\le T_0\) these bounds improve the closed bootstrap hypotheses strictly:
\[
 V_0 + M t \le V_0 + \frac12 < V_0+1,
 \qquad
 D e^{(1+H)t} \le \sqrt{2}D < 2D.
\]
Moreover, on any existence subinterval \([0,t]\subseteq[0,T_0]\), the velocity bound \(|v|\le V_0+1\) confines the spatial support along characteristics \(\dot X=V\) to \(\{|x|\le R_0+(V_0+1)T_0\}\) (where \(\operatorname{supp}_x(f_0)\subset B(0,R_0)\)), so the full phase support stays uniformly bounded and \(\int_0^t\|\nabla_x E(\tau)\|_\infty\,\dd\tau\le HT_0<\infty\). By continuity and the continuation criterion of Proposition~\ref{p:classical}, the classical solution exists through \(T_0\), with \(\|\nabla_x E(t)\|_\infty\le H\) and
\[
 \int_0^{T_0} t\|\nabla_x E(t)\|_\infty\,\dd t
 \le \frac{H T_0^2}{2} \le \frac{1}{128}. \qedhere
\]
\end{proof}

\paragraph{Choice of units.}

Let \(a=\max(1,S)\). The change
\[
 (X^a,V^a)(t)=(a^{-2/3}X(at),a^{1/3}V(at)),\qquad
 f_t^a(x,v)=a f_{at}(a^{2/3}x,a^{-1/3}v)
\]
preserves both systems and the product structure by homogeneity and change of variables. Write $P_a(x,v)=(a^{2/3}x,a^{-1/3}v)$ and compose both weights with $P_a$. Change of variables preserves~\eqref{eq:weightmass}. Velocities on a collision sphere are multiplied by the same scalar, so~\eqref{eq:weightelastic} is unchanged on corresponding boxes. In~\eqref{eq:weightreturn} the original lag is at least $ad$, the radius becomes $a^{2/3}r$ and all Jacobians are fixed. For $a^{2/3}r\ge1$ the full bounded volume suffices. Thus we may work with $T=S/a\le1$. On returning to physical variables squared trajectory errors increase by at most \(a^{4/3}\), integrated force discrepancies, absolute impulses and velocity variations acquire \(a^{-1/3}\), both energies are multiplied by \(a^{-2/3}\), \(W_2\) changes by bounded factors, and total variation is unchanged. Use accuracy \(\varepsilon/2\) in rescaled units to absorb fixed factors, increasing the probability constant for finitely many small \(N\).

\subsection{The initial mass and two return estimates}\label{weights:proof}

Choose a deterministic nonincreasing sequence $s_N\downarrow0$ with
\begin{equation}\label{weights:sn}
     s_N^{-1}=N^{o(1)},\qquad
                 \int_{\{\theta\le s_N\}} f_0\le N^{-20}
                         \quad\text{eventually}.
\end{equation}
For instance for each $j$ use~\eqref{eq:weightmass} at $A=22j$ to make the latter inequality valid at $N^{-1/j}$ for all $N\ge n_j$. Use increasing $n_j\ge\exp(j^2)$ and take the running minimum of $N^{-1/j}$ on the successive blocks $n_j\le N<n_{j+1}$. Earlier finitely many blocks give fixed constants and later ones have arbitrarily small inverse power, proving~\eqref{weights:sn}.

Discard the event that any initial phase has $\theta\le s_N$. Its original probability is at most $N^{-19}$. In the remaining estimates retain the restriction to the compact set
\[
                  K_N=\supp f_0\cap\{\theta\ge s_N\}
\]
on the initial phases of the relevant labels. The smooth field remains that of $f_0$ and the unrestricted product is used to integrate all upper bounds. In particular there is no change in the fluctuation estimate, which can simply discard its own failure event before this restriction. No assertion is needed about an independent launch with the restricted density.

Use nested compact neighbourhoods of $K_N$ with distances between their boundaries at least $c_0s_N$ and with $\theta\ge s_N/2$ throughout the largest. One may take closed metric enlargements by small integer multiples of $c_0s_N$, using the Lipschitz bound on a fixed large ball. Their phases have $\Gamma\ge s_N/2$.

At physical time $a$ set $X_v(t)=\pi_x\Phi_{t,a}(x,v)$ and $z_v=\Phi_{0,a}(x,v)$. Let $\mathcal V(a,x)$ consist of bounded velocities with $z_v$ in one of these enlargements. Restricting~\eqref{eq:weightreturn} gives, for each fixed $d,\epsilon>0$,

\begin{equation}\label{avg:pair}
 I_p:=\int_{\Omega_d}\int_{B_R}
 \int_{\mathcal V(a,x)^2}\ind_{\{|X_v(t)-X_w(t)|\le p\}}
 \dd v\dd w\dd x\dd a\dd t
 \le C_{d,R,\epsilon}(2/s_N)^{2k}p^{3-\epsilon}.
\end{equation}
Here $\Omega_d$ is taken in the physical interval and both time orders are included. At a fixed power scale $p\le N^{-\alpha}$, $\alpha>0$, one can absorb the subpower factor into an arbitrarily small extra loss in the exponent of $p$. On bounded specifications $\near$ allows an arbitrarily small fixed power loss in $N$ and $\app$ allows a fixed power of $\log N$.

Here $k$ is chosen at the indicated fixed lag and accuracy. For $p\ge N^{-C_1}$ the loss relative to $p^3$ in any fixed finite product can be made smaller than any prescribed power of $N$ by first choosing $\epsilon$ small. More precisely, for at most $B$ uses at radii $p\ge N^{-C_1}$ and finitely many fixed lower lags, let $m>0$ be the smallest remaining exponent margin. Choose $\epsilon$ with $BC_1\epsilon<m/4$, then take the finitely many exponents $k$ from~\eqref{eq:weightreturn}. For large $N$ the product of the factors $(2/s_N)^{2k}$ and the fixed constants is at most $N^{m/4}$. The total loss is at most $N^{m/2}$. We use this convention only with $B$ independent of $N$. In particular it gives no polylogarithmic bound and cannot be charged separately on every edge of a tree of logarithmic size.

\subsubsection{One good outgoing branch}

For phases at a common position with incoming preimages of weight $\theta\ge s_N/2$, at least one outgoing phase has $\Gamma\ge c(s_N/2)^b$ by~\eqref{eq:weightelastic}. Fix lags $d>0$. Even for the other phase ranging over an arbitrary bounded velocity set, the spacetime integral for the two outgoing velocities at tolerance $p$ is at most
\begin{equation}\label{weights:out}
             C_d s_N^{-C_d'} p^{(3-1/4)/2}.
\end{equation}
For fixed $(a,x,t)$ partition the terminal positions into cubes of side $p$. Let $m_j$ be the velocity volume in cube $j$ with $\Gamma\ge c(s_N/2)^b/2$ at its initial preimage, and $n_j$ the volume without restriction. Write $\int$ for integration in $(a,x,t)$ over the bounded range with $|t-a|\ge d/2$. Neighbouring cubes have bounded multiplicity, so
\[
 \int\sum_{j\sim l}m_j n_l
 \le C\left(\int\sum_j m_j^2\right)^{1/2}
       \left(\int\sum_l n_l^2\right)^{1/2}
 \le N^{o(1)}p^{11/8}.
\]
The first square uses~\eqref{eq:weightreturn} at $\epsilon=1/4$ and tolerance $\sqrt3 p$. The second is bounded by total velocity volume squared. Sum both orderings. The threshold tolerates perturbations by any fixed negative power of $N$ by Lipschitz continuity. A hit at some forward lag at least $d$ persists for time at least $c_dp$ at double radius and lag at least $d/2$, using one-sided persistence at the endpoint. Hence the elastic return bound costs at most
\begin{equation}\label{weights:elasticapp}
             C_d s_N^{-C_d'} p^{3/8}.
\end{equation}
In particular it has power $1/3$ at the polynomially small tolerances needed for a large deflection. This argument is uniform down to relative speed zero. There is no small-speed dependence of the constant in~\eqref{weights:elasticapp}.

A restriction from an admitting history means a necessary condition on the variables of integration obtained from a history satisfying the tests up to its first stopping time. It can be retained when the remaining variables are integrated out. No estimate presupposes a new product law at a positive time.

\subsection{Local separation and the two-position density}\label{s:seplocal}

Write \(D_0(t)=\|\nabla_x E(t)\|_\infty\) in operator norm. Work with \(0<T\le1\) in rescaled units. Extend \(E,D_0\) by zero to negative times, so \(f_t(x,v)=f_0(x-tv,v)\) there. Velocities are absolutely continuous across zero. Fix $0<\bar T\le T$ for the free extension. Choose $d_{\rm loc}>0$ sufficiently small in terms of the field bound. We call an interval of length at most $d_{\rm loc}$ a short interval.

\begin{lemma}\label{l:separation}
Let \(a,b\in[-\bar T,T]\) with $|a-b|\le d_{\rm loc}$, and let \(y\) have absolutely continuous derivative between them. Suppose
\[
 y(a)=0,\quad y'(a)=v,\quad y''(t)=A(t)y(t),\quad
 A(t)\in\overline{\operatorname{co}}\{\nabla E(t,x):x\in\R^3\}\quad\text{a.e.}
\]
For measurable \(A\) as above there is a uniform \(c_{\rm sep}>0\) such that
\begin{equation}\label{eq:lowerflow}
 |y(b)|\ge c_{\rm sep}|b-a|\,|v|.
\end{equation}
For $0<|t-t'|\le d_{\rm loc}$, the joint density of positions \(Y(t),Y(t')\) of an independent characteristic is bounded by
\begin{equation}\label{eq:twotime}
 C|t-t'|^{-3}.
\end{equation}
This holds also for the push-forward of any bounded phase density at a fixed time, including Lebesgue measure restricted to a bounded phase set.
\end{lemma}

\begin{proof}

Set $\ell=|b-a|$ and $H_1=\sup D_0$. The integral equation gives $\sup |y|\le\ell|v|+H_1\ell^2\sup |y|/2$. Choose $H_1d_{\rm loc}^2\le1/4$. Substituting back yields
\[
 |y(b)-(b-a)v|\le H_1\ell^3|v|.
\]

This proves \eqref{eq:lowerflow} in either direction. Differences of characteristics satisfy the hypothesis by averaging the spatial Jacobian on their joining segment.

By phase volume preservation the phase density at~$t$ is bounded by its original supremum. At fixed~$Y(t)=x$, the map from velocity to~$Y(t')$ has inverse on its image with Lipschitz constant at most~$(c_{\rm sep}|t-t'|)^{-1}$ by~\eqref{eq:lowerflow}. Thus the velocity volume mapping into any ball of radius~$h$ is~$O(h^3|t-t'|^{-3})$. This gives the density bound in the second position for the unnormalized velocity slice at almost every~$x$. Integration in~$x$ proves~\eqref{eq:twotime}.
\end{proof}

Note that the same lower bound on separation remains valid when both trajectories are subject to the same integrable additional force. Moreover, we may translate their phases by the same vector at finitely many fixed times in monotone order between \(a\) and \(b\), as both the position and velocity differences remain continuous (with absolutely continuous derivative) when spliced across these jump times, so Lemma~\ref{l:separation} applies verbatim. On steps of arbitrary direction, Gronwall's inequality implies that the phase map and its inverse are Lipschitz with constants at most \(G_{\rm flow}=\exp(C(1+L_0)(T+\bar T))\) (where \(L_0=\sup_{[-\bar T,T]}D_0\)), and more generally \(\exp(Cl)\) for a total step length \(l\). We emphasize that these facts concern only comparisons between trajectories and introduce no new force in~\eqref{eq:physical}.

\subsection{Two flights with integrated launch and observation times}\label{s:twoflight}

Let $h_i(a,x,t,y)$ denote the density obtained by pushing forward the restricted velocities to their observed positions and convolving with the normalized indicator of the ball of radius $2p$. For two positions at distance at most $p$, the two translated kernels have inner product at least $c p^{-3}$. For arbitrary positions that product is bounded by $C p^{-3}$ times the indicator of distance at most $4p$. Consequently the integral of the cross term is bounded by
\[
 C p^3\|h_1\|_{L^2(\dd a\dd x\ddt\dd y)}\|h_2\|_{L^2(\dd a\dd x\ddt\dd y)} .
\]
Let $N^{-C_1}\le p\le 1$ for a fixed $C_1$. In each square translate $x$ by the displacement of that launch, fixed for each $a$, keeping its own initial preimage restriction. The unforced square is bounded by $C p^{-3}I_{Cp}$. For a prescribed additional force of $L^1$ norm at most $A$ on the physical interval, smooth stability enlarges the second radius to $C(p+A)$. If $p+A<c_1s_N$ with $c_1$ small, changing to the unforced preimages stays within the next compact neighbourhood, so this square is at most $Cp^{-3}I_{C(p+A)}$. Otherwise bound the two velocity volumes by a constant, at most $C s_N^{-3}(p+A)^3$, before multiplying by $Cp^{-3}$. The same trivial estimate covers radii outside the range of~\eqref{avg:pair}. Taking square roots gives, for one forced flight,
\begin{equation}\label{integral:oneextra}
                \near p^3(1+A/p)^{3/2},
\end{equation}
and for a common force on both copies it is~$\near(p+A)^3$. In estimates using~\eqref{integral:oneextra}, the force is fixed by an independent pin before integrating the times of this pair. When reparametrizing by one of the two times the prescribed motion preserves phase volume at each fixed time.

In particular, with the relative phase of order at most~$Q$ and two radii~$N^{-C_1}\le p_1,p_2\lesssim Q$, the absolute phase volume of unforced pairs with both initial phases in the enlarged set of Section~\ref{weights:proof} visiting both balls at times separated by a fixed positive lag is
\begin{equation}\label{integral:twofree}
                         \near Q^2 p_1^2 p_2^2 .
\end{equation}
Here is the calculation, allowing also one prescribed impulse~$A\lesssim Q$ fixed in advance and taking initial preimages under the respective flows. At the first time~$a$ use phase volume to change to the two phases there. At the second time~$t$ use the convolution estimate above for each fixed displacement at~$a$. Integrating this displacement over its~$Cp_1$ ball gives
\begin{equation*}
 \near p_1^3 p_2^3 (1+A/p_2)^{3/2}
\end{equation*}
with both~$a,t$ still integrated and their lag bounded below. The relative speed is~$O(Q)$ by stability. Thus a visit supplies an interval of length~$\gtrsim p_i/Q$ at enlarged radius inside~$[0,T]$, one-sided at an endpoint. Take the constants small enough to preserve half the lag. Dividing by both durations proves~\eqref{integral:twofree} when~$A=0$ and gives the multiplier~$(1+A/p_2)^{3/2}$ otherwise. If the first time is already sampled with density~$C/(p_1^3 Q)$ we divide only by the second duration, as in~\eqref{integral:pin} below. Radii above~$C Q$ may be reduced to~$C Q$ by the phase bound, and when both are~$\gtrsim Q$ total volume~$O(Q^6)$ suffices.

\subsection{Free continuation to negative measuring times}\label{integral:negative}

The time law defined in Section~\ref{s:pulse} places the initial term of an edge at times~$-\min(\bar T,r(0)/q^0)\le a\le0$ and uses the free shear there. We keep these coordinates and measures for the graph sums, distances between stamps, determinants and all short-lag estimates. The following changes are only in the upper bounds for long-lag integrals. Choose~$\bar T$ less than a small fixed fraction of the lower lags used for these estimates. For the division into short and long cycles or paths one can first fix the finite lengths and a sufficiently small constant for the short intervals, then shorten~$\bar T$. The lower lags depending on~$N$ in moving-target estimates use the short-interval full-rank argument until the lag reaches a fixed constant.

\paragraph{Size of a negative time.}
At a negative measuring time~$a$, a test of radius~$p$ and velocity bound~$q$ retains
\begin{equation}\label{integral:shear}
                         |a|q\lesssim p .
\end{equation}
This holds with the true dyadic scales since the initial part uses~$\widehat r=r(0)$ and~$\widehat q=q^0$. Keep the true scale restriction on a restored bridge, as in the restoration bound \eqref{eq:bridgealternative}. Enlarging its spatial radius preserves~\eqref{integral:shear}. At a fixed positive span the replacement~$q'=q+P$, $p''=\max(p,D_1P)$ in Proposition~\ref{p:twolarge}, has~$D_1$ bounded below on the part in question. Thus~$|a|q'\lesssim p''$ there. The same argument works in Section~\ref{cycle:oldcycle}, with~$\max(p,P)$. An observation interval added by persistence can keep~\eqref{integral:shear} with a larger fixed constant, since its length is at most a fixed multiple of the new radius divided by the new speed bound. For positive-time-only witnesses one can always take the duration inside the original positive interval.

\paragraph{Two observations.}
For two copies of the same flight, or of the same prescribed-force flow, a test at~$a<0$ with phase difference bounded by~$C(p,q)$ implies the same test with enlarged constants at~$|a|$. Indeed the position difference during the change is~$O(p+|a|q)$ and the velocity difference~$O(q+p)$ by stability. The common force cancels. The change from~$a$ to~$|a|$ costs at most a factor two in a time integral. If the prescribed forces differ and the total added impulse is~$O(q)$, the same estimate holds. In particular one may also first undo the shear and then move the phase variables from zero to~$|a|$, with unit Jacobian at fixed~$a$. This proves the use of~\eqref{integral:pin} for a negative time. When the central comparison in Lemma~\ref{encounter:jump}(ii) starts at time zero with common position and two different velocities, it has no relative position volume at that time. Section~\ref{encounter:jumpsec} gives the corresponding change, which moves the absolute position as well.

\section{From groups to trajectory error estimates}\label{sec:part1}

In comparing solutions of the repulsive Coulomb system~\eqref{eq:introN} directly with independent Vlasov characteristics, a global stability argument fails: a single close encounter at distance \(O(1/N)\) creates a local stability factor of order \(N\), which would spread large errors to all labels. One way to avoid this difficulty is to isolate the strongly interacting pairs into small groups and retain their exact Coulomb forces. To this end, we view the \(N\) particle labels as vertices of a weighted graph whose edge weights \(w_{ij}(s)\) measure the cumulative close-encounter strength over a prefix \([0,s]\) (controlling pairwise impulses, minimal distances, and singular force-derivative integrals). On a fixed prefix \([0,s]\), the strong edges \(w_{ij}(s)>N^\beta\) partition the particles into small clusters that are kept fixed throughout \([0,s]\). Within each cluster we retain the exact repulsive equations, while the remaining particles enter only through the smooth mean electric field \(E\) and a small integrated remainder \(g_i\).

In this section we shall show that, on a high-probability probe event, the coupled dynamics closes by a bootstrap argument as soon as the weight graph satisfies two structural bounds on heavy trees and single-vertex arm sums (Proposition~\ref{p:bulk}). In Section~\ref{s:occupation} we use Coulomb repulsion to bound the time spent in close encounters by any finite group subject to a Lipschitz background field and small velocity perturbations. In Section~\ref{s:weights} we deduce a priori impulse bounds from this occupation estimate, introduce the block-decomposed weights~\eqref{eq:w}, prove a secant estimate for force differences, and record a first-moment Gronwall inequality~\eqref{eq:firstmoment}. In Section~\ref{s:probe} we obtain uniform concentration estimates along sample-dependent probe paths tested against independent Vlasov characteristics, using Bernstein's inequality together with a deterministic trajectory net of size \(\exp(O(L^2))\) (\(L=\log N\)); the construction of this net is given in Section~\ref{s:net} and relies only on Sections~\ref{s:occupation}--\ref{s:weights}. Using these probe bounds, we carry out the bootstrap comparison on prefixes of the exact system~\eqref{eq:physical} in Section~\ref{s:bulk}.

\subsection{Occupation times for a finite group}\label{s:occupation}

We begin with a deterministic estimate for a small group of repulsively interacting particles driven by a Lipschitz external field and small velocity perturbations. Because Coulomb repulsion prevents pairs from remaining at small separation when either their relative speed or their pairwise potential energy is large, the set of close-encounter times can be covered by a bounded number of short intervals.

Let \(J\) be a compact time interval (in later sections we shall specialize \(J\) to the equal time blocks \(J_l\), short concentration windows of length \(h\), or prefixes \([0,s]\)). Let \(x_i\in C^1(J;\R^3)\), \(1\le i\le k\), with \(v_i=x_i'\) and \(r_{ij}=|x_i-x_j|\). Partition the labels \(\{1,\ldots,k\}\) into equivalence classes; we write \(i\sim j\) for distinct members of the same class and require \(r_{ij}>0\) only for such pairs. We consider the system
\begin{equation}\label{eq:modified}
 v_i=u_i+g_i,\qquad
 u_i'=\frac1N\sum_{j\sim i} K(x_i-x_j)+F_i+B_i,\qquad
 |F_i-F_j|\le L_0 r_{ij}\quad(i,j=1,\ldots,k),
\end{equation}
where \(N>0\), each \(u_i\) is absolutely continuous, and the forces \(F_i,B_i\) are integrable (so that \(g_i=v_i-u_i\) is continuous). On a singleton interval we prescribe positions and velocities without differential conditions, retaining only the pointwise relations \(v_i=u_i+g_i\), \(|F_i-F_j|\le L_0 r_{ij}\), and \(r_{ij}>0\) for \(i\sim j\). Allowing a separate singleton class will let us compare a group with a noninteracting characteristic, even at coincidence.

\begin{remark}[Role of \(F_i\) and \(g_i\) in the \(N\)-particle system]
When we apply Proposition~\ref{p:occupation} to a small fixed cluster \(U\) of the full system~\eqref{eq:physical} in Section~\ref{s:bulk}, we take \(F_i=E(t,X_i)\) and \(B_i=0\). Here \(E(t,X_i)\) is the smooth macroscopic electric field (whose spatial Lipschitz bound \(L_0 r_{ij}\) controls the relative tidal force), while
\[
 g_i(t)=\int_0^t\left(\frac1N\sum_{j\notin U} K(X_i(u)-X_j(u))-E(u,X_i(u))\right)\dd u
\]
is the accumulated velocity discrepancy caused by the exterior particles. Time integration keeps \(|g_i|\) small (of order at most \(N^{-1/3}\)), so that neither the exterior fluctuations nor the background field can overcome the local Coulomb repulsion inside \(U\).
\end{remark}

\begin{proposition}\label{p:occupation}
Fix \(k_*,L_0,G_0,M\) and \(a>0\), where \(k_*\) is a positive integer and \(L_0,G_0,M\ge0\). Suppose \(k\le k_*\) and
\[
 |g_i|\le G_0 N^{-1/3},\qquad
 \int_J |B_i|\dd t\le M Q,\qquad
 Q\ge a N^{-1/3},\qquad p\ge\frac{a}{NQ^2}.
\]
Assume further that \(|J|\le 1\). Then there exists a constant \(C\), depending only on the fixed parameters, such that for every pair of distinct indices \(i,j\), the set
\begin{equation}\label{eq:visit}
 \{t\in J:\ r_{ij}\le p,\quad
 [\,|v_i-v_j|\ge Q\quad\textup{or}\quad
 (i\sim j\ \textup{and}\ N Q^2 r_{ij}\le 1)\,]\}
\end{equation}
can be covered by at most \(C\) intervals of length at most \(p/Q\). Moreover, when \(L_0=G_0=0\), the same conclusion holds for every compact interval \(J\) and every \(Q>0\), with the same lower bound on \(p\).
\end{proposition}

\begin{proof}
We prove the proposition by induction on the group size \(k\), simultaneously for all impulse bounds \(M\ge 0\). The case \(k=1\) is vacuous. Observe first that any subinterval of length \(O(p/Q)\) can be covered directly by a bounded number of intervals of length at most \(p/Q\). Moreover, on any closed subinterval we may split the labels into two nonempty groups whenever every cross distance exceeds \(p\) and every interacting cross pair satisfies \(\int (Nr_{ij}^2)^{-1}\dd t=O(Q)\). Indeed, under these conditions no cross pair visits~\eqref{eq:visit}, and the cross forces can be absorbed into the terms \(B_i\) of the two smaller systems at the cost of a fixed increase in \(M\); the induction hypothesis then applies to each group.

We shall use the same projection argument to construct splits in both position and velocity. Given a configuration of \(k\) points in \(\R^3\) of diameter \(D_{\max}>0\), project the points onto a direction attaining \(D_{\max}\). By the pigeonhole principle, the largest gap among the ordered projections has length at least \(D_{\max}/(k-1)\). Cutting at this gap partitions the labels into two nonempty sets whose cross projections are separated by at least \(D_{\max}/(k-1)\).

\medskip
\noindent\emph{Reduction to small external work.}
Set \(g=G_0 N^{-1/3}\), \(Y=\sup_{J,i,j}|u_i-u_j|\), and \(U=\max(Q,Y)\) on the interval under study. When \(L_0=G_0=0\) we keep the entire interval \(J\), regardless of its length. Otherwise, let \(\tau_0\in(0,1]\) be a small constant depending only on \(k_*\) and \(L_0\), to be chosen below; we partition \(J\) into a fixed number of closed subintervals of length at most \(\tau_0\), and recompute \(Y\) and \(U\) on each piece (again denoted by \(J\)). In this bounded-time case we may assume that \(p<\tau_0 Q\) and that \(NQ^3\) is larger than any prescribed fixed constant, since otherwise \(|J|Q/p\le \tau_0 NQ^3/a\) is bounded and \(J\) can be covered directly. Consequently, \(g/Q\) may be taken as small as needed, \(Ng^4|J|\le Q\), and \(|v_i-v_j|\le 2U\). When \(L_0=G_0=0\), these three bounds involving \(g\) and \(v\) hold automatically without any restriction on \(p/Q\) or \(NQ^3\).

In the bounded-time case, suppose that the position diameter exceeds \(10k\tau_0 U\) at some time in \(J\). Splitting the labels at that time by the projection argument separates all cross projections by more than \(10\tau_0 U\). Since \(|v_i-v_j|\le 2U\) and \(|J|\le\tau_0\), cross projections change by at most \(2\tau_0 U\) over \(J\), so every cross distance remains above \(8\tau_0 U>p\), and each cross impulse is at most \((N\tau_0 U^2)^{-1}\le Q/\tau_0\) (as \(NU^2 Q\ge NQ^3\ge 1\)). Because \(\tau_0\) depends only on \(k_*\) and \(L_0\), the induction hypothesis applies. In the remaining case the position diameter stays bounded by \(10k\tau_0 U\), which yields
\begin{equation}\label{eq:Fosc}
 \int_J\max_{i,j}|F_i-F_j|\dd t
 \le L_0\int_J\max_{i,j}r_{ij}\dd t
 \le 10kL_0 \tau_0^2 U .
\end{equation}
In the unrestricted case \(L_0=G_0=0\), the left-hand side of~\eqref{eq:Fosc} vanishes and we set \(\tau_0=1\).

\medskip
\noindent\emph{Impulse and relative energy.}
The following calculation holds on any compact interval satisfying~\eqref{eq:modified} with \(|g_i|\le g\), independently of the reduction above. Summing over unordered interacting pairs, we set
\begin{align*}
 S_\nu&=\sum_{i<j,\,i\sim j} r_{ij}^{-\nu},&
 A&=\int_J \frac{S_2}{N}\dd t,&
 \Phi&=\int_J\left(\max_{i,j}|F_i-F_j|+\sum_i|B_i|\right)\dd t,\\
 n_{ij}&=\frac{x_i-x_j}{r_{ij}},&
 D_i&=\sum_{j\sim i} n_{ij},&
 \mathcal H&=\tfrac12\sum_i|u_i-\bar u|^2+\frac{S_1}{N},
\end{align*}
where bars denote averages over the \(k\) labels. We differentiate \(P=\sum_i D_i\cdot u_i=\sum_{i<j,\,i\sim j}n_{ij}\cdot(u_i-u_j)\) almost everywhere; all terms are absolutely continuous since interacting distances remain positive on the compact interval \(J\).

For each interacting pair \(i\sim j\), the labels \(i\) and \(j\) share the same other neighbours \(\ell\sim i\). By convexity of \(|\cdot|\), the monotonicity of its gradient at \(x_i-x_\ell\) and \(x_j-x_\ell\) implies that each such neighbour \(\ell\) contributes a nonnegative term \((n_{i\ell}-n_{j\ell})\cdot n_{ij}\ge 0\) to \((D_i-D_j)\cdot n_{ij}\), while the mutual terms contribute \(2\). Hence the internal part of \(\sum_i D_i\cdot u_i'\) is at least \(2S_2/N\). For the external forces, rewriting \(\sum_i D_i\cdot F_i=\sum_{i<j,\,i\sim j}n_{ij}\cdot(F_i-F_j)\) shows that the external part of \(\sum_i D_i\cdot u_i'\) has integral bounded in absolute value by \(C_k\Phi\). To estimate the derivative of \(n_{ij}\), let \(w\) and \(e\) denote the projections of \(u_i-u_j\) and \(g_i-g_j\) onto \(n_{ij}^\perp\). Since \(|e|\le 2g\), we have
\[
 n_{ij}'\cdot(u_i-u_j)=\frac{(w+e)\cdot w}{r_{ij}}
 \ge -\frac{g^2}{r_{ij}}
 \ge -\frac{1}{Nr_{ij}^2}-\frac{Ng^4}{4}.
\]
Integrating \(P'\) over \(J\) and using \(|P|\le k^2 Y\) bounds \(A\). From~\eqref{eq:modified}, each difference \(u_i-u_j\) has total variation at most \(2A+\Phi\). Furthermore, in differentiating \(\mathcal H\), the internal pair forces cancel the derivative of \(S_1/N\) except for the velocity perturbations, leaving
\[
 \mathcal H'=-\frac1N\sum_{i<j,\,i\sim j}(g_i-g_j)\cdot K(x_i-x_j)
 +\sum_i (u_i-\bar u)\cdot(F_i-\bar F+B_i).
\]
Integrating \(|\mathcal H'|\) over \(J\), we obtain
\begin{equation}\label{eq:TVu}
 \begin{aligned}
 A+\sum_{i,j}\TV_J(u_i-u_j)&\le C_k(Y+\Phi+Ng^4|J|),\\
 \osc_J \mathcal{H}&\le C_k Y\Phi+2gA .
 \end{aligned}
\end{equation}

\medskip
\noindent\emph{Energy at a visit.}
By~\eqref{eq:Fosc}, we have \(\Phi\le 10kL_0\tau_0^2 U+kMQ\). Assuming \(L_0\tau_0^2\le 1\), the estimates~\eqref{eq:TVu} yield
\[
 A+\Phi\le C_k(1+M)U,\qquad
 \osc_J\mathcal H\le C_k\big(L_0\tau_0^2 U^2+(1+M)UQ\big).
\]
We now choose \(\tau_0\in(0,1]\) sufficiently small (depending only on \(k_*\) and \(L_0\), with \(\tau_0=1\) when \(L_0=0\)) so that \(C_k L_0\tau_0^2\le 1/16\), and then choose \(\mathcal H_0\ge 1\) sufficiently large (depending on \(k_*\) and \(M\)) so that \(C_k(1+M)/\mathcal H_0\le 1/16\). When \(U>\mathcal H_0 Q\), we have \(Y=U\), and since \(|u_i-u_j|^2\le 4\mathcal H\) it follows that
\begin{equation}\label{eq:relenergy}
 \inf_J \mathcal{H}=\sup_J \mathcal{H}-\osc_J \mathcal{H}
 \ge \frac{U^2}{4}-\left(\frac{1}{16}+\frac{1}{16}\right)U^2=\frac{U^2}{8}
 \qquad (U>\mathcal{H}_0Q).
\end{equation}
On the other hand, when \(U\le\mathcal H_0 Q\), any visit~\eqref{eq:visit} implies either \(|u_i-u_j|\ge Q-2g\ge Q/2\) or \(S_1/N\ge Q^2\). In both regimes, therefore, every visit satisfies \(\mathcal H\ge cU^2\) with \(c=1/(16\mathcal H_0^2)\).

\medskip
\noindent\emph{One partition for both alternatives.}
Choose \(\lambda>0\) so that \(\lambda+k_*\lambda^2/2<c\), and require \(2g\le \lambda Q/(4k_*)\) in the initial reduction. Partition \(J\) according to the cumulative integral defining \(A+\Phi\), making a cut after each increment of size \(\lambda U/(8k_*)\). Since \(A+\Phi\lesssim U\), absolute continuity gives \(O(1)\) closed subintervals \(I\). On each piece \(I\), using \(\TV_I(u_i-u_j)\le 2A(I)+\Phi(I)\) and \(|(S_1/N)'|\le 2U S_2/N\), we have
\[
 \osc_I(u_i-u_j)\le\frac{\lambda U}{4k_*},\qquad
 \osc_I(S_1/N)\le\frac{\lambda U^2}{2}.
\]

Consider any piece \(I\) that contains a visit, and pick one visit time in \(I\). If \(S_1/N\ge\lambda U^2\) at this visit, then \(S_1/N\ge\lambda U^2/2\) throughout \(I\). Since \(S_1^2\le k^2 S_2\), we obtain \(|I|NU^4\lesssim A\lesssim U\), and consequently \(|I|\lesssim (NU^3)^{-1}\lesssim p/Q\), so \(I\) can be covered directly.

Otherwise, the kinetic energy \(\tfrac12\sum_i|u_i-\bar u|^2\) at the visit exceeds \(k_*\lambda^2 U^2/2\), which implies that the diameter of \(\{u_1,\ldots,u_k\}\) exceeds \(\lambda U\) there. Projecting the velocities onto a diameter direction \(e\) yields a split such that, orienting every cross pair \((i,j)\) from lower to higher projection, the coordinate \(z=e\cdot(x_j-x_i)\) satisfies
\[
 z'\ge \frac{\lambda U}{k-1}-\frac{\lambda U}{4k_*}-2g\ge\frac{\lambda U}{2k_*}
\]
throughout \(I\). For each cross pair, the strip \(\{|z|\le 2p\}\) therefore occupies at most one subinterval of length \(O(p/U)\). Covering these \(O(1)\) subintervals directly leaves \(O(1)\) closed complementary subintervals \(I'\) on each of which every cross distance is at least \(2p\) and
\[
 \int_{I'}\frac{\dd t}{Nr_{ij}^2}
 \lesssim \frac1{NU}\int_{|z|\ge2p}\frac{\dd z}{z^2}
 \lesssim \frac1{NUp}\lesssim Q.
\]
The splitting rule therefore applies on each \(I'\), completing the induction.
\end{proof}

\subsection{Impulse and force differences}\label{s:weights}

We now specialize to \emph{test groups}, where \(B_i=0\) and \(F_i=E(t,x_i)\) for a bounded Lipschitz field \(E\). Using Proposition~\ref{p:occupation}, we first establish uniform a priori bounds and relate the integrated pair impulse to a weighted singular integral (Lemma~\ref{l:weight}). We then introduce the block-decomposed weights~\eqref{eq:w}, prove a secant estimate controlling force differences between two test groups (Lemma~\ref{l:secant}), and record a first-moment Gronwall inequality~\eqref{eq:firstmoment} that will be used repeatedly in the Jacobian analysis of Section~\ref{sec:part3}.

\subsubsection{Test groups and the weighted impulse estimate}

Throughout this section we assume \(N\ge 3\) and set \(L=\log N\). Let \(E(t,x)\) be a continuous, bounded vector field on \([0,T]\), \(0<T\le 1\), with spatial Lipschitz constant \(L_0\). We consider the system~\eqref{eq:modified} on \(J=[0,s]\), \(0\le s\le T\), with \(B_i=0\) and \(F_i=E(t,x_i)\), and assume that for fixed constants \(G_0\ge 0\) and \(C_0>0\),
\begin{equation}\label{eq:smallgroup}
 |g_i|\le G_0 N^{-1/3},\qquad
 |x_i(0)|+|v_i(0)|\le C_0,\qquad
 r_{ij}(0)\ge 1/(C_0N)\quad(i\sim j).
\end{equation}
A family of \(1\le k\le k_*\) such paths is called a \emph{test group}. Constants may depend on \(k_*,G_0,C_0,L_0,\|E\|_\infty\), and are independent of \(N\ge 3\), \(T\in(0,1]\), and \(s\in[0,T]\). When applying Proposition~\ref{p:occupation} to compare a test group with an external trajectory, we allow adjoining one extra singleton class (working with group size at most \(k_*+1\)).

For an interacting pair \(i\sim j\), we abbreviate \(r=r_{ij}\) and \(v=v_i-v_j\) (restoring subscripts when specifying the pair), and define
\[
 q=\min\{1,r+|v|+(Nr)^{-1/2}\},\qquad
 \mathcal{D}(J')=\frac1N\int_{J'}r^{-3}\dd t,\qquad
 I(J')=\frac1N\int_{J'}r^{-2}\dd t .
\]
For measurable \(J'\subset J\), we also set
\begin{equation}\label{eq:bweight}
 W(J')=\frac1N\int_{J'}\frac{(1+|\log q|)^2}{r^3 q}\dd t .
\end{equation}

\begin{lemma}\label{l:weight}
All test groups satisfy the uniform a priori bound
\begin{equation}\label{eq:gm}
 \max_i\big(\sup_J (|x_i|+|v_i|)+\TV_J u_i\big)
    +\sum_{i<j,\ i\sim j} \big(\sup_J (N r_{ij})^{-1}+I_{ij}(J)\big)
   \le C .
\end{equation}
Moreover, for every interacting pair and every measurable subset \(J'\subset J\), we have
\begin{equation}\label{eq:impulse}
 I(J')^2\le C W(J')/N,\qquad
 I(J')\le C (\mathcal{D}(J')/N)^{1/3}.
\end{equation}
\end{lemma}

\begin{proof}
We first establish the uniform bound~\eqref{eq:gm}. In view of~\eqref{eq:smallgroup} and the boundedness of \(E\), the quantities \(\mathcal H(0)\), \(\Phi\), and \(Ng^4|J|\) in the proof of Proposition~\ref{p:occupation} are uniformly bounded. Therefore~\eqref{eq:TVu} yields
\[
 \frac{Y^2}{4}\le\sup_J\mathcal H\lesssim 1+Y,\qquad A\lesssim 1+Y,
\]
which implies that \(Y\), \(\mathcal H\), and \(A\) are bounded. Since \(\TV_J u_i\le A+|J|\|E\|_\infty\), the initial bounds in~\eqref{eq:smallgroup} control all positions and speeds on \(J\). Each pairwise potential \((Nr_{ij})^{-1}\) and impulse \(I_{ij}(J)\) is bounded by \(\mathcal H\) and \(A\), respectively, and~\eqref{eq:gm} follows.

Next we estimate the occupation time on dyadic shells of \(q\). On any nonempty shell \(Q/2<q\le Q=2^{-n}\) (\(n\ge 0\)), we have \(Q\ge N^{-1/3}\) since \(\max(r,(Nr)^{-1/2})\ge N^{-1/3}\). Moreover, \(r\ge c_r/(NQ^2)\) by the definition of \(q\) when \(Q<1\), and by~\eqref{eq:gm} when \(Q=1\). We claim that for every \(p>0\),
\begin{equation}\label{eq:distfn}
 |\{t\in J:\ Q/2<q\le Q,\ r\le p\}|\le C p/Q .
\end{equation}
For \(p\ge Q/6\) this is immediate because \(|J|\le 1\). Otherwise, any time in the set satisfies \(p\ge c_r/(NQ^2)\) and \(\max(|v|,(Nr)^{-1/2})\ge Q/6\), so Proposition~\ref{p:occupation} applied at threshold \(Q/6\) with \(a=\min(1/6,c_r/36)\) yields~\eqref{eq:distfn}.

More generally, suppose \(r>0\) is measurable on a set \(B\) and satisfies \(|B\cap\{r\le p\}|\lesssim p/Q\) for all \(p>0\). Then for every \(d>0\) and \(\nu=2,3\),
\begin{equation*}\tag{OI}\label{eq:orderedimpulse}
 \int_{B\cap\{r\ge d\}}r^{-\nu}\dd t\lesssim \frac{d^{1-\nu}}{Q},
 \qquad
 \left(\int_B r^{-2}\dd t\right)^2\lesssim \frac{1}{Q}\int_B r^{-3}\dd t .
\end{equation*}
Indeed, the first estimate follows by summing \(C(2^j d)^{1-\nu}/Q\) over the shells \(2^j d\le r<2^{j+1}d\), \(j\ge 0\). For the second, ordering the two radii and applying the first estimate with the smaller radius as cutoff gives
\[
 \left(\int_B r^{-2}\dd t\right)^2
 =2\int_B r(t)^{-2}\left(\int_{B\cap\{r(u)\ge r(t)\}} r(u)^{-2}\dd u\right)\dd t
 \lesssim \frac{1}{Q}\int_B r^{-3}\dd t.
\]

Now set \(B_n=J'\cap\{Q_n/2<q\le Q_n\}\) with \(Q_n=2^{-n}\). Using~\eqref{eq:distfn} and both parts of~\eqref{eq:orderedimpulse} with lower cutoff \(d=c_r/(NQ_n^2)\), we obtain
\[
 I(B_n)\lesssim\min\left\{Q_n,\sqrt{\frac{\mathcal D(B_n)}{NQ_n}}\right\}.
\]
By the Cauchy--Schwarz inequality and \(\sum_{n\ge 0}(1+n)^{-2}<\infty\), we see that
\[
 I(J')^2\lesssim\sum_{n\ge 0}(1+n)^2 I(B_n)^2\lesssim \frac{W(J')}{N}.
\]
For the second bound in~\eqref{eq:impulse}, set \(Q_*=(\mathcal D(J')/N)^{1/3}\). Summing \(Q_n\) over \(Q_n<Q_*\) and \(Q_*^{3/2}Q_n^{-1/2}\) over \(Q_n\ge Q_*\) yields two geometric series of order \(O(Q_*)\), which proves~\eqref{eq:impulse}.
\end{proof}

\subsubsection{Block weights and the secant estimate}

Divide \([0,T]\) into \(m=\lceil L\rceil\) equal closed blocks \(J_l=[(l-1)\ell,l\ell]\) of length \(\ell=T/m\), \(1\le l\le m\). Writing \(J_l^s=J_l\cap[0,s]\), we define
\begin{equation}\label{eq:w}
 w_l(s)=\frac1{A_0 L}
 \left[\frac{\ind_{\{l=1\}}}{N r(0)^2 q(0)^2}
    +\ell^{-1} I(J_l^s)+ W(J_l^s)\right],\qquad
 w(s)=\sum_{l=1}^m w_l(s),
\end{equation}
where \(0<A_0\le1\) will be chosen later. The constants below and in~\eqref{eq:secant} are independent of \(A_0\). We have
\begin{equation}\label{eq:trace}
 (\sup_{[0,s]} r^{-1})^2\le C A_0 NL w(s),
 \qquad I([0,s])\le C\sqrt{A_0 Lw(s)/N}.
\end{equation}
With the conventions \(w_0=0\) and \(J_0^s=\varnothing\), the same two estimates hold locally on each pair of adjacent blocks \(J^*=J_{l-1}^s\cup J_l^s\) with \(J_l^s\ne\varnothing\), upon replacing \([0,s]\) and \(w(s)\) by \(J^*\) and \(w_{l-1}+w_l\).

To verify both the global estimate~\eqref{eq:trace} and its local counterpart at once, let \(J^*=[0,s]\) with \(w_{J^*}=w(s)\), or let \(J^*=J_{l-1}^s\cup J_l^s\) with \(w_{J^*}=w_{l-1}+w_l\) for any \(1\le l\le m\) such that \(J_l^s\ne\varnothing\). We first note that there exists \(t_*\in J^*\) with \(r(t_*)^{-2}\le A_0 N L w_{J^*}\): when \(0\in J^*\) we take \(t_*=0\) and use the initial term of~\eqref{eq:w} together with \(q(0)\le 1\), whereas for \(l\ge 2\) the preceding block \(J_{l-1}\) is complete and averaging \(r^{-2}\) over \(J_{l-1}\) gives the same inequality. Since \(|(r^{-1})'|\lesssim r^{-2}\) by~\eqref{eq:gm}, Lemma~\ref{l:weight} implies
\[
 N I(J^*)\lesssim\sqrt{NW(J^*)}\le\sqrt{A_0NL w_{J^*}},\qquad
 \sup_{J^*} r^{-1}\le\sqrt{A_0NL w_{J^*}}+C N I(J^*),
\]
which yields both versions of~\eqref{eq:trace}.

\begin{lemma}\label{l:secant}
Let two test groups be given on \([0,s]\) (sharing \(N\ge 3\), \(T\), \(A_0>0\), and the parameter bounds), and choose one interacting pair from each. Denote the quantities for the pair in the second group with tildes, set \(y=x_i-x_j\), and define
\[
 k(t)=\frac{C}{N r\tilde r}\left(\frac1r+\frac1{\tilde r}\right).
\]
Then \(|K(y)-K(\tilde y)|/N\le k(t)|y-\tilde y|\) for a universal choice of \(C\). Moreover, with the conventions \(w_0=\tilde w_0=0\) and \(J_0^s=\varnothing\), we have for every \(1\le l\le m\),
\begin{equation}\label{eq:secant}
 \int_{J_l^s} k(t)\dd t\le
 C' A_0 L \sqrt{(w_{l-1}+w_l)(\tilde w_{l-1}+\tilde w_l)} .
\end{equation}
\end{lemma}

\begin{proof}
Set \(n=y/r\), \(\tilde n=\tilde y/\tilde r\), and \(d=(y+\tilde y)/(r+\tilde r)\). We have the algebraic identities
\[
 r-\tilde r=d\cdot(y-\tilde y),\qquad
 (r+\tilde r)(n-\tilde n)=2(y-\tilde y)-(r-\tilde r)(n+\tilde n),
\]
and
\[
 r\tilde r\big(K(y)-K(\tilde y)\big)=n-\tilde n-(r-\tilde r)\left(\frac{n}{r}+\frac{\tilde n}{\tilde r}\right).
\]
Substituting the first two identities into the third gives \(N^{-1}(K(y)-K(\tilde y))=A(y,\tilde y)(y-\tilde y)\), where
\[
 A(y,\tilde y)=\frac1{Nr\tilde r}
 \left[\frac{2\,\mathrm{Id}}{r+\tilde r}
 -\left(\frac{n+\tilde n}{r+\tilde r}+\frac n r+\frac{\tilde n}{\tilde r}\right)\otimes d\right].
\]
For nonzero inputs, \(A(y,\tilde y)\) is continuous, unchanged by exchanging \(y\) and \(\tilde y\) or by simultaneous negation, and coincides with \(DK(y)/N\) on the diagonal \(y=\tilde y\). Since \(|d|\le 1\), its operator norm is bounded by \(k(t)\) for a universal constant \(C\). Finally, for any nonempty block \(J_l^s\),
\[
 \int_{J_l^s}k(t)\dd t\lesssim
 I(J_l^s)\sup_{J_l^s}\tilde r^{-1}+\tilde I(J_l^s)\sup_{J_l^s}r^{-1},
\]
and applying the local form of~\eqref{eq:trace} to each pair yields~\eqref{eq:secant}.
\end{proof}

\subsubsection{A first moment estimate}

Fix a time \(a\) in a compact interval of length at most one (the length bound is needed only for the second case below). Let \(x\) be an absolutely continuous vector-valued function with \(x'=v\) almost everywhere and
\[
 v(t)=v(a)+g(t)-g(a)+\int_a^t F(u)\dd u,\qquad |F|\le b|x|,
\]
holding pointwise on the interval, where \(b\ge 0\) is integrable, \(F\) is measurable, and \(g\) is bounded and measurable. (Since \(x\) is continuous on the compact interval, \(|F|\le b|x|\) implies \(F\in L^1\), hence \(v\in L^1\) and \(x(t)-x(s)=\int_s^t v\) coordinatewise.) Writing \(\osc g=\sup_{t,u}|g(t)-g(u)|\), set
\[
 E_0=|v(a)|+\osc g,\qquad B=\int b,\qquad M_c=\int |t-c|b(t)\dd t.
\]
Then, in either time direction from \(a\), with implicit constants depending only on the fixed moment bound \(C\), we have
\begin{equation}\label{eq:firstmoment}
 \sup |v|+\int |F|\lesssim
 \begin{cases}
 E_0+B|x(a)| & \text{if } M_a\le C,\\
 (1+B)(E_0+|x(a)|) & \text{if } M_c\le C\ \text{for some }c .
 \end{cases}
\end{equation}

\noindent\emph{Proof of~\eqref{eq:firstmoment}.}
We work on either side of \(a\), measuring time away from \(a\) and denoting the half-interval by \([a,b_1]\) in that orientation. Setting \(\phi(t)=\int_a^t|F|\), we have \(|v(t)|\le E_0+\phi(t)\) and therefore
\[
 \phi'(t)\le b(t)\big(|x(a)|+(t-a)(E_0+\phi(t))\big).
\]
By Gronwall's inequality, \(\phi\le(B|x(a)|+M_a E_0)e^{M_a}\), which yields the first line of~\eqref{eq:firstmoment}. For the second line, let \(c'\) be the projection of \(c\) onto \([a,b_1]\); this projection only decreases the first moment on \([a,b_1]\). On \([a,c']\), integrating twice and using \(t-u\le c'-u\) together with the unit length bound, we obtain
\[
 |x(t)|\le |x(a)|+E_0+\int_a^t(c'-u)b(u)|x(u)|\dd u .
\]
Gronwall's inequality gives \(\sup_{[a,c']}|x|\le(|x(a)|+E_0)e^{M_c}\), and hence \(\phi(c')\le B\sup_{[a,c']}|x|\). Applying the first line on \([c',b_1]\) with initial position \(x(c')\) and velocity bound \(|v(c')|+\osc g\le 2E_0+\phi(c')\) then completes the proof of~\eqref{eq:firstmoment}.

\subsection{Uniform tests against independent characteristics}\label{s:probe}

Suppose that \(f_t\), \(0\le t\le T\), is a classical solution of the Vlasov--Poisson system with self-consistent field
\[
 E(t,x)=\int_{\R^6} K(x-y)f_t(y,w)\dd y\dd w .
\]
We assume that the \(f_t\) are probability densities, uniformly bounded in \(C^1\) and supported in a common compact set, and we take \(T\) and the test-group parameters as in Section~\ref{s:weights}, choosing \(C_0\ge 1\) large enough that \(|x|+|v|\le C_0\) throughout \(\bigcup_{0\le t\le T}\supp f_t\). By the uniform \(C^1\) bound and common compact support of \(f_t\), the field \(E(t,x)\) is jointly continuous, uniformly bounded, and uniformly spatially Lipschitz on \([0,T]\times\R^3\). Let \((Y_j,U_j)\), \(1\le j\le N\), be independent characteristics solving \(Y_j'=U_j\) and \(U_j'=E(t,Y_j)\) with common initial law \(f_0\). The characteristic flow \(\Phi_{t,0}(z)\) is jointly continuous (hence measurable) and pushes \(f_0\) forward to \(f_t\) by Liouville's theorem, so at each fixed \(t\in[0,T]\) their common distribution has density \(f_t\).

We set \(h=L^{-4/5}\), fix \(0<\gamma<1/20\), and consider spatial scales \(R_{\mathrm{pr}}\) in the range
\begin{equation}\label{eq:scale}
 N^{-1/2+\gamma}\le R_{\mathrm{pr}}\le N^{-1/2+2\gamma}.
\end{equation}
In our applications we shall need only a deterministic list of at most \(N\) such scales. By a \emph{probe} at scale \(R_{\mathrm{pr}}\), we mean any member \(X\) of a test group on \([0,s]\) satisfying
\begin{equation}\label{eq:gscale}
 \max_i\sup_{[0,s]} |g_i|\le R_{\mathrm{pr}} L^2 .
\end{equation}
For sufficiently large \(N\) (depending on \(\gamma\)),~\eqref{eq:scale} and \(\gamma<1/20\) ensure that \(R_{\mathrm{pr}}\le 1\), \(L\ge 1\), \(h\le 1\), \(R_{\mathrm{pr}}L^2\le N^{-1/3}\), \(R_{\mathrm{pr}}L^2\ll\sqrt{R_{\mathrm{pr}}}\le h\), \(N R_{\mathrm{pr}}^{3/2}\ge 4\), \(2N^{-20}\le h\), and \(N^{-20}R_{\mathrm{pr}}^{-3}\ll R_{\mathrm{pr}}Lh\); in particular we take \(G_0=1\). The probe may depend on the full sample. We set
\[
 r_j=|X-Y_j|,\qquad
 b_j=\min(1,\max(\sqrt{R_{\mathrm{pr}}},|X'-U_j|)),\qquad
 d_j=R_{\mathrm{pr}}/b_j,
\]
so that \(R_{\mathrm{pr}}\le d_j\le\sqrt{R_{\mathrm{pr}}}\). This cutoff is used only in the independent sample integrals.

\begin{proposition}\label{p:test}
There exist Borel events of probability at least \(1-\exp(-N^\gamma)\) for all sufficiently large \(N\) (depending on \(\gamma\) and the test-group and \(f_t\) parameters) on which the following bounds hold simultaneously for all listed scales \(R_{\mathrm{pr}}\), all \(0\le s\le T\), all probes \(X\) at scale \(R_{\mathrm{pr}}\), and all intervals \(J'\subset[0,s]\) of length at most \(h\). Writing \(\cA=\{j:r_j(t)\le 10d_j(t)\textup{ for some }t\in J'\}\), we have
\begin{align}
 \#\cA &\le C N R_{\mathrm{pr}}^2 h, \label{eq:count}\\
 \frac1N\sum_j\int_{J'\cap\{r_j\ge d_j\}} r_j^{-\nu}\dd t
 &\le
 \begin{cases}
 C h &(\nu=2),\\
 C Lh &(\nu=3),
 \end{cases} \label{eq:abs}\\
 \left|\frac1N\sum_j\int_{J'\cap\{r_j\ge d_j\}} K(X-Y_j)\dd t
          -\int_{J'} E(t,X)\dd t\right|
 &\le C R_{\mathrm{pr}} L h , \label{eq:signed}
\end{align}
where \(C\) depends only on the test-group and \(f_t\) parameters (uniformly in \(N\), \(\gamma\), and the scale list). Moreover, unconditionally for every solution \((Y_j,U_j)\) of \(Y_j'=U_j\), \(U_j'=E(t,Y_j)\), we have the deterministic bounds
\begin{equation}\label{eq:single}
 \int_{[0,s]\cap\{r_j\ge d_j/2\}} r_j^{-2}\dd t\le C L/R_{\mathrm{pr}},\qquad
 \int_{[0,s]\cap\{r_j\ge d_j/2\}} r_j^{-3}\dd t\le C L/R_{\mathrm{pr}}^2 .
\end{equation}
\end{proposition}

\begin{proof}
Passing to closed intervals only enlarges the hitting set without changing the integrals. Writing \(R=R_{\mathrm{pr}}\) locally and fixing a deterministic probe, we first derive shellwise occupation and hitting estimates for a single characteristic (suppressing the sample index \(j\)), then apply Bernstein's inequality, and finally pass to all probes simultaneously via a deterministic net. Throughout, we decompose the speed range into dyadic shells \(Q/2<b\le Q\), written \(b\asymp Q\), with \(Q=2^{-n}\ge\sqrt R\) and \(n\ge 0\).

\medskip
\noindent\emph{Occupation.}
We first show that for every \(p\ge R/(2Q)\),
\begin{equation}\label{eq:duration}
 |\{t:\ b\asymp Q,\ r\le p\}|\le C p/Q .
\end{equation}
When \(Q\le 2\sqrt R\), we have \(p/Q\ge 1/8\) and~\eqref{eq:duration} is immediate since \(s\le 1\). Otherwise, \(b>Q/2>\sqrt R\) forces \(|X'-U|>Q/2\) on the shell. Adjoining \((Y,U)\) as a singleton class and applying Proposition~\ref{p:occupation} with threshold \(Q/2\) and \(a=1/2\) yields~\eqref{eq:duration}; the required scale bounds follow from \(NRQ\ge NR^{3/2}\ge 4\), and no restriction on the initial phase of \(Y\) is needed.

On \(B_Q=\{b\asymp Q,\ r\ge d/2\}\), we have \(r\ge R/(2Q)\), so~\eqref{eq:duration} provides the sublevel bound at all radii \(p>0\). Applying~\eqref{eq:orderedimpulse} gives
\[
 \int_{B_Q}r^{-\nu}\dd t\lesssim R^{1-\nu}Q^{\nu-2}\qquad(\nu=2,3).
\]
Since there are \(O(L)\) shells, summing over \(Q\) proves~\eqref{eq:single}.

\medskip
\noindent\emph{Hitting.}
Now sample \(Y\) from the given law. For any closed interval \(J'\) with \(|J'|\le 2h\) and any \(p>0\), we claim that
\begin{equation}\label{eq:grid}
 \pr\{\exists\, t\in J':\ b\asymp Q,\ r\le p\}
 \le C(1+Q^{-1}+hQ/p)Q^3p^3 .
\end{equation}
The event is Borel, as \(b>Q/2\) can be written as a countable union of closed conditions \(b\ge Q/2+1/m\) whose projections from the compact interval \(J'\) are closed. Starting at the left endpoint of \(J'\), we make a cut whenever the variation of the probe's \(u\) reaches \(Q\) or the elapsed time reaches \(\min(Q,p/Q)\), resetting both counters. By~\eqref{eq:gm}, this partitions \(J'\) into \(O(1+Q^{-1}+hQ/p)\) deterministic pieces. At any hit in a piece, the relative speed is \(O(Q)\) (using compact support when \(Q=1\)), and it remains \(O(Q)\) throughout the piece because of the variation bound on \(u\), the bound \(|g|\le RL^2\ll Q\), and the bounded acceleration of \(Y\). Consequently, at the left endpoint of the piece, the relative position and velocity lie in balls of radii \(Cp\) and \(CQ\), respectively. Since the phase density at that time is bounded, each piece has hitting probability \(O(p^3 Q^3)\). Summing over the pieces proves~\eqref{eq:grid} (and the same argument remains valid for \(h=1\)). Taking \(p=40R/Q\) and summing over the shells \(Q\ge\sqrt R\), we obtain
\[
 \pr\{\exists\, t\in J':\ r\le 20d\}
 \lesssim R^3\sum_Q(Q^{-1}+hQ^2/R)
 \lesssim R^{5/2}+R^2h\lesssim R^2h.
\]

\medskip
\noindent\emph{Concentration.}
Set \(D_a=J'\cap\{r\ge ad\}\) and \(A=\int_{D_{1/2}}r^{-2}\dd t\), and consider the sample averages of the vectors
\[
 Z_j=\left(R^{-1}\ind_{\{\exists\, t\in J':\,r_j\le 20d_j\}},\
       A_j,\ R\int_{D_{1/2}}r_j^{-3}\dd t,\
       \int_{D_1} K(X-Y_j)\dd t\right)\in\R^6.
\]
Denote by \(Z^{(4)}\) the last, \(\R^3\)-valued entry of a single sample. Each coordinate is Borel measurable by continuity and compactness for the hitting indicator and by integration of bounded Borel functions for the remaining entries. By the hitting bound, the first coordinate has mean \(O(Rh)\) and second moment \(O(h)\). On \(D_{1/2}\) we have \(R r^{-3}\le 2r^{-2}\) and \(|K(X-Y_j)|=r^{-2}\), so every remaining entry is bounded in norm by \(2A_j\); hence~\eqref{eq:single} bounds all coordinates by \(CL/R\), and \(\E A^2\) controls all remaining second moments.

To estimate \(\E A^2\), set \(A_Q=\int_{J'\cap B_Q}r^{-2}\dd t\) so that \(A=\sum_Q A_Q\). Applying the Cauchy--Schwarz inequality with \(\sum_Q Q\le 2\) and then~\eqref{eq:orderedimpulse}, we obtain
\[
 A^2\lesssim\sum_Q Q^{-1} A_Q^2
 \lesssim\sum_Q Q^{-2}\int_{J'\cap B_Q}r^{-3}\dd t
 \le\int_{D_{1/2}} b^{-2}r^{-3}\dd t.
\]
At each fixed time \(t\in J'\), the factor \(b^{-2}\le 1+|X'-w|^{-2}\) is integrable over the bounded velocity support, while the spatial integral of \(r^{-3}\) from \(R/2\) to the support diameter is \(O(L)\). Integrating over \(t\in J'\) gives \(\E A^2\lesssim hL\), and the same spatial bound shows that the third coordinate has mean \(O(RhL)\). Local integrability of \(r^{-2}\) yields \(\E A\lesssim h\). For the signed mean \(\E Z^{(4)}\), notice that the omitted ball \(\{|X-y|<d\}\) has radius \(d=R/b\) independent of the position variable \(y\). By oddness of \(K\), the constant term \(f_t(X,w)\) cancels on this ball, and the Lipschitz remainder contributes \(O(d^2)=O(R^2 b^{-2})\) per velocity. Integrating \(b^{-2}\) again yields
\[
 \left|\E Z^{(4)}-\int_{J'} E(t,X)\dd t\right|\lesssim hR^2.
\]
Applying Bernstein's inequality~\cite[Theorem~2.9.5]{vershynin} to the six scalar averages at deviation \(Rh\), we bound the total failure probability by
\[
 12\exp\left(-\frac{c N(Rh)^2}{hL+(L/R)Rh}\right)=12\exp(-c'NR^2h/L).
\]
This estimate also covers singleton intervals \(J'\), on which only the hitting coordinate can contribute.

\medskip
\noindent\emph{Simultaneous comparison.}
Introduce a time grid of step \(\Delta=N^{-20}\). On each grid prefix \([0,s_0]\) (including \(s_0=0\)), we apply Lemma~\ref{l:poly} with \(b_{\mathrm{net}}=RL^2\in[N^{-1},N^{-1/3}]\) and \(\delta=c_0L^{-2}\) for a sufficiently small fixed \(c_0\) (note that the proof of Lemma~\ref{l:poly} relies only on Sections~\ref{s:occupation}--\ref{s:weights}). Accounting for all group types and member indices yields at most \(\exp(CL^2)\) deterministic probes \(X_*\) per prefix and scale such that every probe \(X\) on \([0,s_0]\) admits a representative satisfying
\begin{equation}\label{eq:repr}
 \sup |X-X_*|\le R/10,\qquad \sup|X'-X_*'|\le C R L^2.
\end{equation}
We intersect the probability-one event that all samples start in \(\supp f_0\) with the concentration events over all listed scales, grid prefixes, representatives \(X_*\), and closed grid intervals of length at most \(2h\) in their prefixes. Since there are only polynomially many scales, prefixes, and grid intervals, a union bound gives a total failure probability of at most
\[
 \exp(CL^2-c'N^{2\gamma}h/L)\le\exp(-N^\gamma).
\]

Now let \(X\) be any probe on \([0,s]\) and let \(J'\subset[0,s]\) be nonempty with \(|J'|\le h\). Round \(s\) down to a grid point \(s_0\) and select a representative \(X_*\) of the restricted group on \([0,s_0]\). Project \(J'\) onto \([0,s_0]\) via \(t\mapsto t'=\min(t,s_0)\) and round outward to a closed grid interval \(J_*\) (possibly a singleton); then \(|J_*|\le 2h\) and \(|J'\mathbin{\triangle}J_*|\le 3\Delta\). Comparing unstarred quantities at \(t\) with starred ones at \(t'\), we recall from~\eqref{eq:gm} that speeds are bounded and \(|u'|\lesssim N\) almost everywhere, while \(|g(t)-g(t')|\le 2RL^2\). Using~\eqref{eq:repr}, the bounded acceleration of \(Y_j\), and the Lipschitz continuity of the speed cutoff, we obtain
\[
 |r_j-r_j^*|\le R/10+C\Delta\le R/5,\qquad
 |b_j-b_j^*|\lesssim RL^2+N\Delta=o(\sqrt R),
\]
and hence \(d_j^*/d_j=1+o(1)\) uniformly. In particular, a hit \(r_j\le 10d_j\) implies \(r_j^*\le 20d_j^*\), so~\eqref{eq:count} follows from the first coordinate. On the common interval \(J'\cap J_*\) we have \(t'=t\), and \(r_j\ge d_j\) implies \(r_j^*\ge d_j^*/2\) as well as \(r_j\asymp r_j^*\). The second and third coordinates therefore yield~\eqref{eq:abs}, because on the symmetric difference \(J'\mathbin{\triangle}J_*\) every retained radius is at least \(R/2\), contributing at most \(C\Delta R^{-3}=o(RLh)\).

Finally, to prove~\eqref{eq:signed}, we discard on both sides the \(O(NR^2h)\) labels hitting \(20d_j^*\) in \(J_*\); by~\eqref{eq:single}, their contribution to the averages is \(O(R^2h\cdot L/R)=O(RLh)\). For all remaining labels, both cutoffs are inactive on the common interval. The secant estimate of Lemma~\ref{l:secant} bounds the pointwise kernel difference by \(CR(r_j^*)^{-3}\), which averages to \(O(RLh)\) by the third coordinate, while the symmetric difference costs \(o(RLh)\) as above and the smooth field integral changes by \(O(Rh)\). The signed coordinate for \(X_*\) therefore implies~\eqref{eq:signed}.
\end{proof}

\subsection{A comparison on prefixes of the exact system}\label{s:bulk}

We now consider the exact repulsive system launched from the same initial sample:
\begin{equation}\label{eq:physical}
 X_i'=V_i,\quad V_i'=\sum_{j\ne i}F_{ij},\quad
 F_{ij}=\frac1N K(X_i-X_j),\quad
 (X_i,V_i)(0)=(Y_i,U_i)(0).
\end{equation}
For distinct initial positions, conservation of \(\tfrac12\sum_i |V_i|^2+N^{-1}\sum_{i<j}|X_i-X_j|^{-1}\) bounds all speeds and inverse distances for fixed \(N\), ensuring a global classical solution. We define \(w_{ij}(s)\) by~\eqref{eq:w} along~\eqref{eq:physical}, without assuming any test-group hypothesis.

Fix \(0<\beta<\gamma<1/20\) (retaining \(0<A_0\le 1\) and \(C_0\ge 1\) from Sections~\ref{s:weights}--\ref{s:probe}), and set \(K_0=\lceil 4/\beta\rceil\) and \(k_*=2K_0\). We work with test groups for this value of \(k_*\). Writing \(w=w(s)\) and letting \(C_*\) denote an arbitrary fixed positive constant, we introduce the following two structural conditions at time \(s\in[0,T]\):
\begin{enumerate}[label=(\roman*)]
 \item\label{it:tree}
 For every tree on distinct particle indices with \(K_0\) edges, the product of its edge weights is at most \(N^2\).
 \item\label{it:arms}
 Define an \emph{arm} from an index \(i\) to be a path \(ij\) or \(ijk\) on distinct indices starting at \(i\). For every index \(i\), the sum of the products of the edge weights over all unordered collections of at most \(\lfloor L\rfloor\) arms from \(i\) that are pairwise vertex-disjoint away from \(i\) is at most \(N^{C_*}\).
\end{enumerate}

\begin{proposition}\label{p:bulk}
Assume that the initial points lie in the prescribed compact support and have pairwise spatial distances at least \(1/N\). Work on the high-probability events of Proposition~\ref{p:test} for the scale list \(2^j N^{-1/2+\gamma}\), \(j\ge 0\) integral, subject to~\eqref{eq:scale}. Suppose that~\ref{it:tree} and~\ref{it:arms} hold at time \(s\in[0,T]\). Call an edge \(ij\) \emph{strong} at \(s\) if \(w_{ij}(s)>N^\beta\). Then the connected components of strong edges have size at most \(K_0\), and every union \(U\) of one or two such components (including isolated vertices as components) forms a test group on \([0,s]\) with a single interacting class, taking \(g_i\) to be the remainder integral in~\eqref{eq:remainder} with \(A=U\setminus\{i\}\) and \(u_i=V_i-g_i\). Moreover, for each \(i\) and every index set \(A\) containing the strong neighbours of \(i\) at \(s\) with \(i\notin A\) and \(\#A<2K_0\), we have
\begin{equation}\label{eq:remainder}
 \left|\int_0^t
 \left(\sum_{j\notin A\cup\{i\}}F_{ij}-E(u,X_i(u))\right)\dd u\right|
 \le C_1 L\sqrt h\,\rho(t),\qquad
 \rho(t)=N^{-1/2+\gamma}\exp(t/h),\quad 0\le t\le s .
\end{equation}
Uniformly in \(i\), we also have
\begin{equation}\label{eq:truebounds}
 \sup_{[0,s]}(|X_i|+|V_i|)+\TV_{[0,s]}V_i+
       \sum_{j\ne i}I_{ij}([0,s])+
       \max_{j\ne i}\sup_{[0,s]} (N r_{ij})^{-1}\le C ,
\end{equation}
where \(r_{ij}=|X_i-X_j|\). All conclusions hold for all sufficiently large \(N\) (depending on \(\beta,\gamma,C_*\) and the background); here \(C_1\) depends on \(C_*,\beta\) and the background, while \(C\) in~\eqref{eq:truebounds} depends only on \(\beta\) and the background (both independent of \(A_0\in(0,1]\)). Finally, by the boundedness and compact support of \(f_0\) (which imply boundedness of the initial spatial marginal density), the probability of failing the initial separation requirement alone is \(O(1/N)\).
\end{proposition}

\begin{proof}
Observe first that a strong component with more than \(K_0\) vertices would contain a tree of \(K_0\) strong edges, whose weight product exceeds \(N^{\beta K_0}\ge N^4\), contradicting~\ref{it:tree}. Thus every strong component has size at most \(K_0\). We fix the strong components and all admissible pairs \((i,A)\) at time \(s\).

\medskip
\noindent\emph{Two row bounds.}
Given any family of arms from \(i\) that are pairwise vertex-disjoint away from \(i\), clip each arm's weight product at one and let \(S\) be the sum of the clipped values. When forming an ordered tuple of \(m'=\lfloor L\rfloor\) distinct arms from this family, each already chosen arm contributes at most one, so the remaining sum at each step is at least \((S-m')_+\). By~\ref{it:arms} and \(m'!\le (m')^{m'}\), it follows that
\[
 (S-m')_+^{m'}\le m'!\,N^{C_*}\le (m')^{m'}N^{C_*},\qquad
 S\le m'(1+N^{C_*/m'})\lesssim L.
\]
Taking the single-edge arms \(ij\) yields
\begin{equation}\label{eq:row}
 \sum_{j\ne i}\min(1,w_{ij})\le C L .
\end{equation}
Next, set \(W_j=\max_{k\ne j}w_{jk}\) and fix a maximizer \(k(j)\). For each \(j\ne i\) with \(W_j>N^\beta\) and \(k(j)\ne i\), the vertices \(j\) and \(k(j)\) lie in the same strong component. Colouring each such \(j\) by its rank within its strong component yields at most \(K_0\) colour classes; indices \(j\) of the same colour belong to distinct strong components, so their two-edge arms \(ijk(j)\) are pairwise vertex-disjoint away from \(i\). Applying the preceding arm-sum bound to each colour class gives
\begin{equation}\label{eq:row2}
 \sum_{\substack{j\ne i,\ W_j>N^\beta\\ k(j)\ne i}}
       \min(1,w_{ij}W_j)\le C L .
\end{equation}

\medskip
\noindent\emph{Comparison on a prefix.}
Suppose now that~\eqref{eq:remainder} holds on \([0,s']\) for some \(s'\in[0,s]\), with a constant \(C_1\) to be chosen below independently of \(N\). For any union \(U\) of one or two strong components, apply~\eqref{eq:remainder} to each \(p\in U\) with \(A=U\setminus\{p\}\), and let \(g_p\) denote the resulting integral. Then \(u_p=V_p-g_p\) satisfies~\eqref{eq:modified} on \([0,s']\) with internal interactions, background field \(E\), and \(B_p=0\). Since \(C_1 L\sqrt h\,\rho(T)=o(N^{-1/3})\) and the initial hypotheses of~\eqref{eq:smallgroup} hold, \(U\) forms a test group on \([0,s']\). In particular, every pair \(\{i,j\}\) lies inside the union of the strong components of \(i\) and \(j\) and therefore satisfies~\eqref{eq:gm} and~\eqref{eq:trace} up to \(s'\) (using the larger time-\(s\) weights).

For a fixed label \(j\), take \(A\) to be the set of its strong neighbours at \(s\), subtract the equation for the independent characteristic \((Y_j,U_j)\), and integrate twice. Since \(T\le 1\) and \(\int_0^t\rho\le h\rho(t)\), we obtain
\[
 |X_j(t)-Y_j(t)|\le L_0\int_0^t|X_j-Y_j|\dd u
 +\sum_{k\in A} I_{jk}([0,t])+ C_1Lh^{3/2}\rho(t).
\]
Because \(\#A<K_0\) and every \(k\in A\) has \(w_{jk}\le W_j\),~\eqref{eq:trace} bounds \(e^{L_0 T}\sum_{k\in A}I_{jk}([0,t])\) by \(\Delta_j=C\sqrt{LW_j/N}\,\ind_{\{W_j>N^\beta\}}\). Applying Gronwall's inequality and using \(Lh^{3/2}=o(1)\), we conclude that
\begin{equation}\label{eq:shift}
 |X_j(t)-Y_j(t)|\le e^{L_0 T}C_1 L h^{3/2}\rho(t)+\Delta_j
  = o(\rho(t))+\Delta_j,\qquad t\le s'.
\end{equation}

\medskip
\noindent\emph{Force comparison on a short window.}
Return to any admissible pair \((i,A)\) and fix an interval \(J'\subset[0,s']\) of length at most \(h\) ending at \(\sigma\). Round \(\rho(\sigma)\) up to a listed scale \(R=R_{\mathrm{pr}}\le 2\rho(\sigma)\), which is possible because \(1/h+\log 2\le\gamma L\) for large \(N\). On \([0,\sigma]\), the strong component of \(i\) has perturbations bounded by \(C_1 L\sqrt h\,\rho(\sigma)\le RL^2\), so \(X_i\) is a probe at scale \(R\). Write \(r_j=|X_i-Y_j|\) and compare
\[
 G_j=\begin{cases}F_{ij}&j\notin A\cup\{i\},\\0&\text{otherwise},\end{cases}
 \qquad
 G_j^*=\frac1N\ind_{\{r_j\ge d_j\}}K(X_i-Y_j),
\]
where \(G_j^*\) is understood to vanish below the cutoff. We claim that
\[
 \sum_j\int_{J'}|G_j-G_j^*|\dd t\lesssim R L\sqrt h,
\]
with an implicit constant independent of \(C_1\) once \(N\) is sufficiently large.

To prove this, let \(S\) be the union of \(A\cup\{i\}\), the hit set \(\cA\) of Proposition~\ref{p:test}, and all \(j\ne i\) such that \(W_j>N^\beta\), \(k(j)\ne i\), and \(w_{ij}W_j\ge L^{-4}\). In view of~\eqref{eq:count} and~\eqref{eq:row2}, we have
\[
 \#S\lesssim K_0+NR^2h+L^5\lesssim NR^2h.
\]
On \(S\),~\eqref{eq:single} shows that the starred terms contribute \(O(\#S\cdot L/(NR))=O(RLh)\). For each nonzero \(G_j\) with \(j\in S\) we have \(w_{ij}\le N^\beta\). Splitting at \(w_{ij}=1\), applying~\eqref{eq:trace}, and using the Cauchy--Schwarz inequality together with~\eqref{eq:row} (which also bounds the number of indices with \(w_{ij}>1\) by \(CL\)), we obtain
\[
 \sum_{j\in S}\int_{J'}|G_j|\dd t
 \lesssim \sqrt{L/N}\left(\sqrt{L\,\#S}+LN^{\beta/2}\right)
 \lesssim RL\sqrt h,
\]
since \(\beta<\gamma\).

Off \(S\), we have \(r_j>10d_j\ge 10R\). Moreover, if \(\Delta_j>0\) then \(k(j)\ne i\) (otherwise \(w_{ij}=W_j>N^\beta\) would make \(j\) a strong neighbour of \(i\), contradicting \(j\notin A\)), and hence \(w_{ij}W_j<L^{-4}\); by~\eqref{eq:trace} this implies \(\Delta_j/r_{ij}\lesssim L\sqrt{w_{ij}W_j}\lesssim L^{-1}\). In either case,~\eqref{eq:shift} gives \(|r_{ij}-r_j|\le o(R)+O(r_{ij}/L)\), so \(r_{ij}\asymp r_j\), and the secant estimate of Lemma~\ref{l:secant} yields
\[
 |G_j-G_j^*|\lesssim\frac{o(R)}{Nr_j^3}+\frac{\Delta_j}{Nr_{ij}^3}.
\]
By~\eqref{eq:abs}, the first terms contribute \(o(R)Lh=o(RL\sqrt h)\), which is bounded by \(RL\sqrt h\) independently of \(C_1\) for sufficiently large \(N\). For the second terms, note from~\eqref{eq:w} that \(\mathcal D_{ij}(J')\le Lw_{ij}\). On the contributing indices we have \(W_j>N^\beta\), \(k(j)\ne i\), and \(w_{ij}W_j<1\), so~\eqref{eq:row2} gives
\[
 \sum_{j\notin S}\Delta_j\mathcal D_{ij}(J')
 \lesssim L^{3/2}N^{-(1+\beta)/2}
 \sum_{\substack{j\notin S\\\Delta_j>0}}w_{ij}W_j
 \lesssim L^{5/2}N^{-(1+\beta)/2}=o(RL\sqrt h).
\]
This establishes the claim.

\medskip
\noindent\emph{Closure of the bootstrap and uniform bounds.}
Combining the claim with~\eqref{eq:signed} bounds the remainder integral over \(J'\) by \(C_2 L\sqrt h\,\rho(\sigma)\), where \(C_2\) is independent of \(C_1\). For any \(t\in[0,s']\), partition \([0,t]\) backwards from \(t\) into subintervals of length \(h\), shortening only the earliest piece. The values of \(\rho\) at the right endpoints sum to at most \(\rho(t)/(1-e^{-1})\). Setting \(C_1=2C_2/(1-e^{-1})\) and taking \(N\) sufficiently large therefore improves the assumed bound~\eqref{eq:remainder} by a factor of \(1/2\). Since the finitely many remainder integrals are continuous and vanish at \(t=0\), no first time of equality can occur. This closes the bootstrap and proves~\eqref{eq:remainder} as well as the test-group assertion on all of \([0,s]\).

Taking \(A\) to be the strong neighbours of \(i\), the same force comparison and~\eqref{eq:abs} give
\[
 \sum_j\int_{J'}|G_j|\dd t\le Ch+O(RL\sqrt h)\le (C+1)h
\]
for sufficiently large \(N\), where the leading constant \(C\) depends only on \(\beta\) and the background (and is independent of \(C_*\) and \(A_0\)). Summing over at most \(1+T/h\) intervals of length at most \(h\) covering \([0,s]\) and restoring the fewer than \(K_0\) strong impulses by~\eqref{eq:gm} bounds \(\sum_{j\ne i}I_{ij}([0,s])\) and hence \(\TV_{[0,s]}V_i\) via~\eqref{eq:physical}. The remaining bounds in~\eqref{eq:truebounds} follow from~\eqref{eq:gm}. Finally, by a union bound and the boundedness of the initial spatial density, the probability that some initial pair has distance below \(1/N\) is \(O(N^2 N^{-3})=O(1/N)\).
\end{proof}

\subsection{A deterministic net of test groups}\label{s:net}

To complete Section~\ref{sec:part1}, we construct the deterministic net of representative test groups used in the union bound of Proposition~\ref{p:test}. We retain \(N\ge 3\) (so \(L\ge 1\)) and the test-group parameters of Section~\ref{s:weights}.

\begin{lemma}\label{l:poly}
Consider test groups with the same fixed field \(E\) on \([0,s]\), \(0\le s\le T\), on canonical index sets \(\{1,\dots,k\}\) with \(1\le k\le k_*\) (or subsets of \(\{1,\dots,N\}\) of size at most \(k_*\)), and assume additionally that \(\sup |g_i|\le b\), where \(N^{-1}\le b\le N^{-1/3}\), taking \(G_0=1\). Then for any \(N^{-1}\le\delta\le 1\) and fixed \(s,b\), there exists a family of at most \(\exp\bigl(C(L+\delta^{-1})\bigr)\) test groups in this class such that every test group in the class admits a representative with the same index set and equivalence classes satisfying
\begin{equation}\label{eq:polynet}
 \max_i\sup_{[0,s]}|x_i-x_i^*|\le C\delta b,\qquad
 \max_i\sup_{[0,s]}|v_i-v_i^*|\le C b .
\end{equation}
In particular, \(\delta=1\) yields a family of at most \(N^{C_2}\) representatives with error at most \(Cb\) in both position and velocity, while \(\delta=c_0 L^{-2}\) yields at most \(\exp(C' L^2)\) representatives as invoked in~\eqref{eq:repr}. The constants depend only on the test-group parameters in Section~\ref{s:weights}.
\end{lemma}

\begin{proof}
To each test group in the class we associate an adaptive binary tree of subintervals of \([0,s]\). Define the scale of a node \(I\) by \(a_I=\max(|I|,N^{-1})\). We shall record quantized states at both endpoints of every node; because the scales of a parent and its children differ by at most a factor of two, passing between grids will cost only a bounded number of choices.

\medskip
\noindent\emph{Size of the tree.}
By~\eqref{eq:gm}, the quantity
\begin{equation}\label{eq:steps}
 B(I):=1+L_0+\sup_{t\in I}\sum_{i<j,\ i\sim j}\frac1{N r_{ij}(t)^3}
\end{equation}
satisfies \(B(I)\le C_B N^2\) for a fixed constant \(C_B\ge 1\). Starting from the root \([0,s]\), we bisect a node \(I\) whenever \(|I|>\delta\) or \(|I|^2 B(I)>C_B\). Every interval with \(|I|\le N^{-1}\) (including the singleton when \(s=0\)) passes both tests. Consequently, the tree has depth \(O(L)\), and every leaf \(I\) satisfies both \(a_I\le\delta\) and \(a_I^2 B(I)\le C_B\) (when \(|I|<N^{-1}\), we have \(a_I=N^{-1}\le\delta\) and \(a_I^2 B(I)=N^{-2}B(I)\le C_B\)).

We now count the splits. By geometric summation, the length test \(|I|>\delta\) forces at most \(O(\delta^{-1})\) splits, and the levels on which \(|I|^2(1+L_0)>C_B/2\) contribute only \(O(1)\) splits altogether. On any remaining level of positive length \(\ell\), a split by the second test requires an interacting pair with
\[
 r_{ij}(t)\le p=(C\ell^2/N)^{1/3}
 \quad\text{for some }t\in I,
\]
where \(C\) depends only on the fixed parameters. Setting \(Q=(Np)^{-1/2}\), we have \(Q\gtrsim N^{-1/3}\), \(NQ^2p=1\), and \(p/Q=\sqrt C\,\ell\). By Proposition~\ref{p:occupation}, the set of all such times for a given pair is covered by a bounded number of intervals of length \(O(\ell)\), each meeting only a bounded number of nodes at level \(\ell\). Summing over pairs and over the \(O(L)\) levels shows that the tree has \(O(L+\delta^{-1})\) nodes in total.

\medskip
\noindent\emph{Stability on a leaf.}
At each endpoint of a node \(I\), we record the cells of \((x_i,u_i)\) on cubic grids of meshes \(a_I b\) (in position) and \(b\) (in velocity) for every label. Consider two realizations of the same leaf \(I\) with identical labels, equivalence classes, and left records. Setting \(a=a_I\) and \(W=\max_i(|\Delta x_i|/a+|\Delta u_i|)\), we deduce from~\eqref{eq:modified}, Lemma~\ref{l:secant}, and \(r^{-2}\tilde r^{-1}\le r^{-3}+\tilde r^{-3}\) that
\[
 \frac{|\Delta x_i'|}{a}\le\frac{W+2b}{a},\qquad
 |\Delta u_i'|\lesssim a\big(B(I)+\widetilde B(I)\big)W\lesssim\frac{W}{a}.
\]
Since \(W=O(b)\) at the left endpoint and \(|I|\le a\), Gronwall's inequality implies \(W\lesssim b\) throughout \(I\). As \(|\Delta g_i|\le 2b\) and \(a\le\delta\), this yields~\eqref{eq:polynet} on \(I\) and shows that the right record can take only a bounded number of values once the left record is fixed.

\medskip
\noindent\emph{Counting records.}
The choice of labels, equivalence classes, and root's left record costs at most \(N^{O(1)}\) possibilities by the initial bounds and \(a_I b\ge N^{-2}\). Encode the tree shape by one split bit per node in preorder. Given the tree shape and the left record of a split node, we pass that record to the left child, traverse its subtree, pass its right record to the right child's left endpoint, traverse the right subtree, and return the right child's right record to the parent. Each passage evaluates the same state on grids of comparable meshes and therefore costs \(O(1)\) choices, while a leaf determines its right record up to \(O(1)\) choices by the stability estimate. By induction on the subtree size, a tree of \(m\) nodes admits at most \(N^{O(1)}C^m\) realized full records. Any two test groups sharing the same full record have identical left records on every leaf and therefore satisfy~\eqref{eq:polynet} on all of \([0,s]\). Summing over \(m=O(L+\delta^{-1})\) and selecting one test group for each realized full record completes the proof.
\end{proof}

\section{Flights and paths between fixed endpoints}\label{sec:flights}

In this section we establish the geometric and phase-space estimates for classical Vlasov trajectories that will be used in the stopping tests and graph-integration arguments below. The section has two main parts. In Sections~\ref{H:local}--\ref{exception:measure} we work on a fixed time horizon \([0,S]\) (where \(S\) denotes the physical horizon) and show that, under the integrated return-volume bound~\eqref{avg:pair}, all launch curves outside a small Borel exceptional set \(B_p\) have small hitting mass simultaneously against every target path in a compact piecewise-unforced class \(\good(p,D)\) (Proposition~\ref{exception:exceptional}). In these estimates, the compact set of initial preimages for the varied velocity may depend on \(N\), and only an integrated bound at the radius under consideration and its fixed multiples will be used. Section~\ref{exception:application} then verifies that all target trajectories encountered in the stopping tests of Section~\ref{launch:stops} belong to \(\good(p,D)\).

In Section~\ref{s:kernels} we turn to short time intervals in \([-\bar T,T]\) and derive integration rules for chains of independent characteristics connecting fixed endpoints (Lemmas~\ref{l:two} and~\ref{l:path}), together with a free-time hitting bound~\eqref{eq:hitcost} for trajectories launched from a fixed position with varying velocity.

\subsection{Two local estimates}\label{H:local}

For \(a,t\in[0,S]\) and \((x,v)\in\R^6\), we write \(\mathcal X(t;a,x,v)=\pi_x\Phi_{t,a}(x,v)\) and abbreviate \(X_v(t)=\mathcal X(t;a,x,v)\).

\medskip
\noindent\emph{Times of small singular values.}
Write the phase derivative of the flow in block form as
\[
 D\Phi_{t,a}=\begin{pmatrix}A&B\\ C_1&P\end{pmatrix}.
\]
We give a common estimate that applies both to \(\Phi_{t,a}\) and to the translated trajectories of Section~\ref{launch:short}. Along any leg where the endpoint time \(t\) varies, the position and velocity derivatives with respect to the initial velocity satisfy the variational system
\[
 B'=P,\qquad P'=R B,
\]
where \(R(t)=D_x E(t,X_v(t))\) is bounded and symmetric by Proposition~\ref{p:classical}. Starting from \((B,P)=(0,I)\) at \(t=a\), Gronwall's inequality in both time directions and differentiation of \(B^{\mathsf T}P-P^{\mathsf T}B\) give, for bounded total elapsed time,
\[
 c_0 I\le B^{\mathsf T}B+P^{\mathsf T}P\le c_0^{-1} I,\qquad B^{\mathsf T}P=P^{\mathsf T}B.
\]
Note that fixed phase translations leave the derivatives unchanged, and a prescribed additive force (depending only on time) does not enter the variational equation; the same relations therefore hold for reversed legs and piecewise continuous coefficients.

Order the singular values of \(B(t)\) decreasingly as \(s_1(B)\ge s_2(B)\ge s_3(B)\ge 0\). We claim that on any sufficiently short interval \(J\), the set \(\{t\in J: s_2(B(t))\le r\}\) has diameter \(O(r)\) and the set \(\{t\in J: s_3(B(t))\le r\}\) has length \(O(r)\). It suffices to consider small \(r>0\). At each time \(t\in J\), let \(U_t\subset\R^3\) denote the span of the right singular directions of \(B(t)\) with singular values at most \(r\). For every unit vector \(\xi\in U_t\), we have \(|B(t)\xi|\le r\), and consequently \(|P(t)\xi|\asymp 1\) (in particular, \(P(t)\) is injective on \(U_t\)). For any \(s,t\in J\) and any unit vectors \(\xi\in U_t\) and \(\zeta\in U_s\), the symmetry \(B^{\mathsf T}P=P^{\mathsf T}B\) implies
\[
 |P(t)\xi\cdot B(t)\zeta|
 =|B(t)\xi\cdot P(t)\zeta|\lesssim r.
\]
Substituting the Taylor expansion \(B(t)=B(s)+(t-s)P(s)+O(|t-s|^2)\) and using \(|B(s)\zeta|\le r\), we obtain
\[
 |t-s|\,|P(t)\xi\cdot P(s)\zeta|\lesssim r+|t-s|^2.
\]
Dividing by \(|t-s|\) and normalizing \(P(t)\xi\) and \(P(s)\zeta\), we see that their inner product has absolute value at most \(C(r/|t-s|+|t-s|)\). Choose \(|J|\) small enough and \(K\) large enough that this bound is strictly below \(1/4\) whenever \(|t-s|>Kr\). Now suppose \(s,t\in J\) satisfy \(|t-s|>Kr\). Two subspaces of \(\R^3\) of dimension at least \(2\) must intersect nontrivially, so \(P(t)U_t\) and \(P(s)U_s\) cannot both have dimension at least \(2\); this proves that \(\{s_2(B)\le r\}\) has diameter at most \(Kr\). Similarly, no four times in \(J\) pairwise separated by more than \(Kr\) can all have nontrivial spaces \(U_t\), for otherwise choosing one unit vector from each \(P(t)U_t\) would produce four vectors in \(\R^3\) with a strictly diagonally dominant (hence nonsingular) \(4\times 4\) Gram matrix. A maximal \(Kr\)-separated subset of \(\{s_3(B)\le r\}\) therefore has at most three points, covering \(\{s_3(B)\le r\}\) by at most three intervals of radius \(Kr\). A fixed finite partition of \([0,S]\) suffices throughout.

\medskip
\noindent\emph{Time in a spacetime set \(H\).}
For any measurable set of positions and times \(H\) in the bounded range and any \(0<r<1\), the volume of initial phases (in a fixed bounded set) whose unforced flights spend time at least \(r\) in \(H\) is at most
\begin{equation}\label{local:twotime}
 C r^{-5}|H|^2 .
\end{equation}
To show~\eqref{local:twotime}, partition \([0,S]\) into a fixed number of short intervals \(J_k\) on each of which the normalized shooting map \(B_{t,t'}/(t-t')\) differs from the identity by at most \(1/4\) (as in Lemma~\ref{l:separation}). If a flight spends total time at least \(r\) in \(H\), then on some interval \(J_k\) the hitting time set \(E_k=\{t\in J_k:(t,X(t))\in H\}\) has measure at least \(cr\). The set of ordered pairs \((t,t')\in E_k^2\) with \(|t-t'|\ge (c/4)r\) then has measure at least \(\tfrac12 c^2 r^2\gtrsim r^2\). On the other hand, for any two fixed times \(t,t'\in J_k\) with \(|t-t'|\ge (c/4)r\), the local shooting bound and phase-volume preservation (Lemma~\ref{l:separation}) bound the joint density of \((X(t),X(t'))\) by \(O(r^{-3})\). Integrating the product of the two indicators over initial phases and over \(t,t'\in J_k\) yields a bound of \(O(r^{-3}|H|^2)\); dividing by \(r^2\) and summing over the bounded number of intervals \(J_k\) gives~\eqref{local:twotime}.

\medskip
Write \(\mathcal V(a,x)\) for the bounded velocity section at the chosen preimages. For fixed \((a,x)\) and a fixed lower lag \(d>0\), we set
\begin{equation}\label{local:density}
 I_p(a,x)=\int_{|t-a|\ge d/2}\int_{\calV(a,x)^2}
           \ind_{\{|X_v(t)-X_w(t)|\le C_0 p\}}\dd v\dd w\ddt ,
\end{equation}
where \(C_0\) is a fixed constant chosen sufficiently large in terms of the speed bounds.

\subsection{A restricted class of targets}\label{exception:class}

We work on fixed bounded phase sets. On \([0,S]\), the phase flow \(\Phi_{t,a}\) has bounded first derivatives with Lipschitz dependence on all variables used below. Indeed, this follows from the boundedness of the spatial second derivatives of \(E\) (Proposition~\ref{p:classical}), the variational equation, the identity \(\partial_a\Phi_{t,a}(x,v)=-D\Phi_{t,a}(x,v)(v,E(a,x))^{\mathsf T}\), and the boundedness of \(\partial_t E\) (obtained by convolving the bounded, compactly supported time derivative of the density with the locally integrable kernel \(K\)). Moreover, \(\Phi_{t,a}\) is symplectic since \(D_x E\) is symmetric.

Fix a large positive integer \(D\). For \(0<p<1\), let \(\good(p,D)\) denote the class of position paths \(Z:[0,S]\to\R^3\) with \(\|Z\|_\infty\le D\) and \(\Lip(Z)\le D\) having the following property: apart from a set of times of measure at most \(D p^{\lambda_0}\), the interval \([0,S]\) is covered by at most \(D\) closed subintervals \(I\) on each of which there exists an unforced flight \(Y\) (with initial phase in a fixed closed ball, enlarged as needed) satisfying
\begin{equation}\label{exception:approx}
 \sup_I|Z-Y|+\Lip_I(Z-Y)\le D p^{\lambda_0},
 \qquad \lambda_0=45/100 .
\end{equation}
Note that \(\good(p,D)\) is compact in \(C([0,S];\R^3)\): given any sequence in \(\good(p,D)\), passing to a subsequence along which the subintervals, the initial phases of the unforced flights, and the paths converge preserves~\eqref{exception:approx} on the interiors of the limiting intervals, and hence on their closures (as well as at limiting singletons) by continuity, while Fatou's lemma preserves the bound on the excluded time set. Moreover, \(\good(p,D)\) increases with \(p\), and any path defined only on a subinterval can be extended at each endpoint by an unforced flight with a bounded velocity, increasing \(D\) by a fixed amount. This formulation requires no differentiability of the target \(Z\).

Let \(K\) be a compact initial set inside the neighbourhood of~\eqref{avg:pair} for the varied flights, and write \(\calV_K(a,x)\) for its velocity sections. For a fixed lower lag \(d>0\), define
\begin{equation}\label{exception:mass}
 \calI_p(L,Z)=
 \int_0^S\int_{\calV_K(a,L(a))}
   \ind_{\{\exists\,t:\ |t-a|\ge d,\ 
       |\cX(t;a,L(a),v)-Z(t)|\le p\}}\dd v\dd a ,
\end{equation}
where \(L(a)=\pi_x\Phi_{a,0}(z)\) is the unforced launch curve. The initial phase \(z\) may range over an arbitrary fixed bounded set, independently of \(K\).

\begin{proposition}[Exceptional launches]\label{exception:exceptional}
If the integral \(I_{C_0p}\) of~\eqref{avg:pair} at the required fixed enlargements is \(O(p^{2.999})\), then for each sufficiently small \(p>0\) there exists a Borel set \(B_p\), independent of the target \(Z\), such that
\begin{equation}\label{exception:result}
 |B_p|\le C p^{2.03},\qquad
 \sup_{Z\in\good(p,D)}\calI_p(L,Z)\le C p^{10^{-6}}
 \quad(z\notin B_p).
\end{equation}
\end{proposition}

Fixed enlargements of the radius \(p\) are permitted with their corresponding exceptional sets. The proof of Proposition~\ref{exception:exceptional} consists of three steps, carried out in Sections~\ref{exception:rank}--\ref{exception:measure}: we first control hits where the relative-position derivative has two large singular values, next bound the set of launch velocities that share large hitting sets across distinct targets, and finally measure the resulting exceptional set of launch phases.

\subsection{Two large derivative directions}\label{exception:rank}

Set
\[
 D\Phi_{t,a}(x,v)=\begin{pmatrix}A&B\\ C_1&P\end{pmatrix},
 \qquad u=L'(a),\qquad V_v(t)=\partial_t X_v(t).
\]
Fix one subinterval \(I\) of~\eqref{exception:approx} together with its comparison flight \(Y\), and define the \(3\times 5\) matrix
\begin{equation}\label{exception:mat}
 M=[B,\ A(u-v)-B E(a,x),\ D_v^*],\qquad
 D_v^*=V_v(t)-Y'(t),\qquad x=L(a).
\end{equation}
Here the star denotes a velocity difference, unrelated to a graph weight. Note that \(M\) is precisely the derivative in \((v,a,t)\) of the relative position \(X_v(t)-Y(t)\). We write \(s_i\) for singular values in decreasing order, and fix the exponents
\begin{equation}\label{exception:exp}
 \kappa=1/1000,\qquad c=43/100,\qquad
 \sigma=1/40000,\qquad \epss=10^{-6}.
\end{equation}
On the region \(|v-u|\ge p^\kappa\) we have \(s_1(M)\gtrsim p^\kappa\). Indeed, symplecticity of \(D\Phi_{t,a}\) yields \(P^{\mathsf T}A-B^{\mathsf T}C_1=I\), so
\[
 u-v=P^{\mathsf T}A(u-v)-B^{\mathsf T}C_1(u-v).
\]
Writing \(A(u-v)=\bigl(A(u-v)-BE(a,x)\bigr)+BE(a,x)\) and using the boundedness of the blocks, field, and velocities, we see that both terms on the right-hand side are bounded by \(C\|M\|\). We first bound the contribution of hits for which \(s_2(M)\ge p^c\).

\begin{lemma}\label{exception:rankbound}
On any interval \(I\) of~\eqref{exception:approx} of length at least \(p\), hits in~\eqref{exception:mass} satisfying \(|v-u|\ge p^\kappa\) and \(s_2(M)\ge p^c\) contribute \(O(p^{1/10})\) to the integral in \(\dd a\dd v\).
\end{lemma}

\begin{proof}
Because \(X_v\) and \(Z\) have bounded speeds and \(|I|\ge p\), any hit persists at an enlarged radius \(C_2 p\) for a time interval of length \(\gtrsim p\) inside \(I\), while maintaining lag at least \(d/2\). Since \(M\) is Lipschitz in \(t\), the lower bounds \(s_1(M)\gtrsim p^\kappa\) and \(s_2(M)\gtrsim p^c\) persist up to constants on this time interval.

Choose an entry of \(M\) of largest modulus as pivot; its modulus is \(\gtrsim p^\kappa\). Eliminating its column via a rank-one matrix leaves a matrix whose norm is at least \(s_2(M)\gtrsim p^c\), so some remaining entry has modulus \(\gtrsim p^c\). Consequently, some \(2\times 2\) minor of \(M\) has absolute determinant \(\gtrsim p^{c+\kappa}\) and pivot of modulus \(\gtrsim p^\kappa\).

Fix the three remaining variables of \((v,a,t)\) and denote the two selected variables by \((r,s)\). Write \(F=(F_1,F_2)\) and \(G=(G_1,G_2)\) for the two selected components of \(X_v-Y\) and \(X_v-Z\), respectively, with pivot \(\partial_r F_1\). Then \(DF\) is uniformly bounded and Lipschitz, while \(G-F\) depends only on \(t\) and therefore satisfies \(\Lip(G-F)\lesssim p^{\lambda_0}\) by~\eqref{exception:approx}. We shall show that
\begin{equation}\label{exception:minor}
 \left|\{(r,s):\ |G|\le C_2p,\ |\partial_r F_1|\ge c_2p^\kappa,\
 |\det DF|\ge c_1p^{c+\kappa}\}\right|
 \lesssim p^{2-2c-10\kappa}.
\end{equation}
Tile the bounded \((r,s)\)-rectangle by \(O(p^{-2\kappa})\) squares of side \(c_3 p^\kappa\). Choosing \(c_3\) small enough, on each square meeting the set in~\eqref{exception:minor} the pivot \(\partial_r F_1\) maintains its sign and lower bound up to a constant. For any two points of the set in such a square, varying \(r\) first in \(G_1\) and using \(\Lip(G_1-F_1)\lesssim p^{\lambda_0}\ll p^\kappa\) yields
\[
 |\Delta r|\lesssim p^{-\kappa}(p+|\Delta s|).
\]
Now subdivide each square in \(s\) into strips of width \(p^{c+3\kappa}\). Within one strip, every contributing point lies within distance \(O(p^{c+2\kappa})\) of any fixed contributing point \(z\). Setting \(D_0=DF(z)\), we find that the displacement \(h\) to any other contributing point in the strip satisfies
\[
 |D_0 h|\lesssim p+(p^{c+2\kappa}+p^{\lambda_0})|h|.
\]
Since \(\|D_0\|\lesssim 1\) and \(|\det D_0|\gtrsim p^{c+\kappa}\), we have \(\smin(D_0)\gtrsim p^{c+\kappa}\). Because both \(c+2\kappa\) and \(\lambda_0\) strictly exceed \(c+\kappa\), the last term is absorbed into the left-hand side, leaving \(|D_0 h|\lesssim p\). This ellipse has area \(O(p^2/|\det D_0|)=O(p^{2-c-\kappa})\). Multiplying by \(O(p^{-2\kappa})\) squares and at most \(O(p^{-c-3\kappa})\) strips per square gives a total area of \(O(p^{2-2c-6\kappa})\), proving~\eqref{exception:minor}. Summing over the finitely many \(2\times 2\) minors, integrating over the bounded remaining variables, and dividing by the persistence time \(\gtrsim p\) gives \(O(p^{1-2c-10\kappa})=O(p^{0.13})\), which is \(O(p^{1/10})\).
\end{proof}

\subsection{Shared velocities and two possible targets}\label{exception:shared}

We use the function \(I_p(a,x)\) of~\eqref{local:density} with velocity domain \(\calV_K(a,x)\), lower lag \(d/2\), and a sufficiently large fixed radius \(C_0 p\). By the hypothesis of Proposition~\ref{exception:exceptional}, we have \(\int I_p\lesssim p^{3-1/1000}\). For any fixed \((a,x)\) and any single target path \(Z\), a hit at lag at least \(d\) within an observation interval of length \(l\) persists at an enlarged radius \(\tfrac12 C_0 p\) over a time interval of length \(\gtrsim p\) inside the \(O(p)\)-enlargement of that interval, while preserving lag at least \(d/2\). Since the square of the velocity volume hitting within \(\tfrac12 C_0 p\) of \(Z(t)\) is bounded by the integrand of \(I_p(a,x)\), applying the Cauchy--Schwarz inequality in time bounds the hitting velocity volume by \(C(l+p)^{1/2}p^{-1}I_p(a,x)^{1/2}\). In particular, whenever \(I_p(a,x)\le p^{2-1/50}\), the volume in \(v\) of hits against any single target within an interval of length \(l\) is at most
\begin{equation}\label{exception:spread}
 C (l+p)^{1/2}p^{-1/100} .
\end{equation}

Partition the observation time horizon \([0,S]\) into finitely many fixed short intervals \(J\) that satisfy both the local two-time inverse bound for unforced flights (Lemma~\ref{l:separation}) and the diameter bound of Section~\ref{H:local}. In particular, for fixed \((a,x,v)\), any two times in \(J\) at which \(s_2(B)\le p^c\) differ by \(O(p^c)\). Because \(M M^{\mathsf T}\ge B B^{\mathsf T}\), we have \(s_2(B)\le s_2(M)\), so the same diameter bound holds for times with \(s_2(M)\le p^c\).

For fixed \((a,x,J)\), a candidate launch velocity \(u\), and any triple \((Z,Y,I)\) satisfying~\eqref{exception:approx}, let \(\mathcal C(u;Z,Y,I)\) consist of those \(v\in\calV_K(a,x)\) admitting a hit in \(J\cap I\) with lag at least \(d\) and
\begin{equation}\label{exception:restr}
 s_2(M)\le p^c,\qquad |D_v^*|\ge p^\kappa ,
\end{equation}
where \(M\) is evaluated by~\eqref{exception:mat} with \(x,u\) as free arguments. Restricting to bounded \(u\), we set
\[
 U=\{u:\ |\mathcal C(u;Z,Y,I)|\ge p^\sigma
 \text{ for some admissible }Z,Y,I\}.
\]
In this definition it suffices to let \(Z\) range over all uniformly bounded Lipschitz curves satisfying~\eqref{exception:approx} on \(I\). The resulting parameter space is compact, and the volume \(|\mathcal C(u;Z,Y,I)|\) is upper semicontinuous in the parameters by compact projection in \(t\) and reverse Fatou's lemma; hence \(U\) is measurable also as \((a,x)\) vary.

\begin{lemma}\label{exception:sharedlemma}
If \(I_p(a,x)\le p^{2-1/50}\), then
\begin{equation}\label{exception:smallu}
 |U|\le C p^{1.08-2\sigma}.
\end{equation}
\end{lemma}

\begin{proof}
Consider any two candidate velocities \(u,\widetilde u\in U\) with \(|u-\widetilde u|\ge p^{0.36}\), together with one admissible choice of target and comparison piece for each. Denoting their corresponding velocity sets by \(\mathcal C\) and \(\widetilde{\mathcal C}\), we first show that
\begin{equation}\label{exception:overlap}
 |\mathcal C\cap\widetilde{\mathcal C}|\le C p^{1/100}.
\end{equation}
For each common velocity \(v\in\mathcal C\cap\widetilde{\mathcal C}\), choose witnessing times \(t,\widetilde t\in J\). By~\eqref{exception:restr} and the diameter bound for \(s_2(M)\le p^c\), we have \(|t-\widetilde t|\lesssim p^c\). Using~\eqref{exception:approx} on each piece at its own witnessing time, together with the bounded speeds of \(X_v\) and \(\widetilde Y\), we obtain
\begin{equation}\label{exception:nearY}
 |Y(t)-\widetilde Y(t)|\lesssim p^c .
\end{equation}
Here both comparison flights \(Y,\widetilde Y\) are continued as unforced flights throughout the short interval \(J\), even when their approximations to the targets hold only on smaller subintervals.

If the set of all witnessing times \(t\) for \(v\in\mathcal C\cap\widetilde{\mathcal C}\) has diameter at most \(p^{0.04}\), then~\eqref{exception:spread} directly gives~\eqref{exception:overlap}. Otherwise, there exist two such witnessing times in \(J\) separated by at least \(p^{0.04}\). At both times~\eqref{exception:nearY} holds for the same pair of flights \(Y,\widetilde Y\) (even if the corresponding velocities \(v\) differ). By the local two-time inverse bound and phase stability on \(J\), we deduce
\begin{equation}\label{exception:Ydiff}
 \sup_{s\in J}\left(|Y(s)-\widetilde Y(s)|
 +|Y'(s)-\widetilde Y'(s)|\right)
 \lesssim p^{c-0.04}=p^{0.39}.
\end{equation}

In view of~\eqref{exception:Ydiff} and \(|t-\widetilde t|\lesssim p^c\), the last columns \(D_v^*(t)\) and \(\widetilde D_v^*(\widetilde t)\) of the two matrices in~\eqref{exception:mat} differ by \(O(p^{0.39})\), and since both have length at least \(p^\kappa\), their unit directions differ by \(O(p^{0.39-\kappa})\). Let \(\Pi\) denote the orthogonal projection onto the plane perpendicular to \(D_v^*(t)\). In either matrix, every column forms a parallelogram of area at most \(s_1 s_2\lesssim p^c\) with the last column. Dividing by the length of the last column and using the direction comparison shows that every column of both matrices has \(\Pi\)-projection of size \(O(p^{0.39-\kappa})\). Since \(A\) and \(B\) change by \(O(p^c)\) between \(t\) and \(\widetilde t\), we obtain at time \(t\)
\[
 \|\Pi B\|+|\Pi A(u-v)|+|\Pi A(\widetilde u-v)|\lesssim p^{0.39-\kappa}.
\]
By phase stability, \(D\Phi_{t,a}\) has uniformly bounded inverse, so \(A A^{\mathsf T}+B B^{\mathsf T}\ge c_4 I\) for a constant \(c_4>0\). Consequently,
\begin{equation}\label{exception:ellipt}
 \Pi A A^{\mathsf T}\Pi\ge (c_4-\|\Pi B\|^2)\Pi\ge (c_4/2)\Pi.
\end{equation}
Thus \(\ker(\Pi A)\) is a one-dimensional line, and both \(u-v\) and \(\widetilde u-v\) lie within distance \(O(p^{0.39-\kappa})\) of this line. Because their difference \(u-\widetilde u\) has length at least \(p^{0.36}\), its direction makes an angle of \(O(p^{0.03-\kappa})\) with \(\ker(\Pi A)\). Every common velocity \(v\in\mathcal C\cap\widetilde{\mathcal C}\) therefore lies in a tube of radius \(O(p^{0.03-\kappa})\) about the fixed line through \(u\) and \(\widetilde u\). The bounded portion of this tube has volume \(O(p^{2(0.03-\kappa)})\), which proves~\eqref{exception:overlap}.

Finally, choose a maximal \(p^{0.36}\)-separated subset of \(U\) of cardinality \(m\), and associate to each member one velocity set of measure at least \(p^\sigma\). Applying the Cauchy--Schwarz inequality over the bounded range \(\calV_K(a,x)\) and using~\eqref{exception:overlap} yields
\[
 m^2 p^{2\sigma}\lesssim m+m^2 p^{1/100}.
\]
Since \(2\sigma<1/100\), absorbing the last term gives \(m\lesssim p^{-2\sigma}\). Covering \(U\) by \(m\) balls of radius \(p^{0.36}\) therefore proves~\eqref{exception:smallu}.
\end{proof}

\subsection{Measuring the exceptional flights}\label{exception:measure}

We now complete the proof of Proposition~\ref{exception:exceptional}. In the bounded time-position domain, define
\[
 H=\{I_p(a,x)\ge p^{2-1/50}\},\qquad
 F=\{I_p(a,x)\ge p^{2+1/100}\}.
\]
Since \(\int I_p\lesssim p^{2.999}\), Markov's inequality bounds their volumes by \(|H|\le C p^{1.019}\) and \(|F|\le C p^{0.989}\). We discard all launch initial phases \(z\) whose unforced flight spends time at least \(p^{\epss}\) in \(H\); by~\eqref{local:twotime}, the volume of these phases is at most \(C p^{2.038-5\epss}\). For each of the finitely many short intervals \(J\), we also discard all launch initial phases spending time at least \(p^{\epss}\) in the phase set
\[
 \{(a,x,u):\ (a,x)\in F\setminus H,\quad u\in U\}.
\]
By phase-volume preservation and Lemma~\ref{exception:sharedlemma}, this discards a set of volume at most
\[
 C p^{0.989+1.08-2\sigma-\epss}.
\]
Since both exponents exceed \(2.03\), the finite union of these discarded sets defines a Borel set \(B_p\), independent of \(Z\), of volume at most \(C p^{2.03}\).

Now fix \(z\notin B_p\) and any target \(Z\in\good(p,D)\). The launch times \(a\) falling in the discarded regions have total measure \(O(p^{\epss})\), contributing \(O(p^{\epss})\) to~\eqref{exception:mass}. At launch times with \((a,L(a))\notin F\), we have \(I_p(a,L(a))<p^{2+1/100}\), so the persistence and Cauchy--Schwarz bound preceding~\eqref{exception:spread} bounds the hitting velocity volume by \(C p^{-1}I_p^{1/2}=O(p^{1/200})\). At the remaining launch times, we have \((a,L(a))\in F\setminus H\) and \(L'(a)\notin U\) for every short interval \(J\), and we split the hits into three parts:
\begin{enumerate}
 \item Observation times in the complement of the intervals of~\eqref{exception:approx}, or in intervals of length below \(p\), lie in a bounded number of intervals of total length \(O(p^{\lambda_0})\). By~\eqref{exception:spread}, at each launch time the hitting velocity volume is \(O(p^{\lambda_0/2-1/100})\).
 \item At any fixed launch time \(a\), velocities with \(|v-u|\le p^\kappa\) have volume \(O(p^{3\kappa})\). Likewise, velocities producing a hit on a piece \(I\) with \(|D_v^*|\le p^\kappa\) have volume \(O(p^{3\kappa})\) per piece: at the hitting time \(t\in I\), the varied flight lies within \(O(p^\kappa)\) in phase of the \emph{same} comparison flight \(Y\), so inverse phase stability maps \((L(a),v)\) to within \(O(p^\kappa)\) of \((Y(a),Y'(a))\), confining \(v\) to a single ball of radius \(O(p^\kappa)\).
 \item Among the remaining hits (on intervals \(I\) of length at least \(p\), with \(|v-u|\ge p^\kappa\) and \(|D_v^*|\ge p^\kappa\)), those with \(s_2(M)\ge p^c\) contribute \(O(p^{1/10})\) to the integral in \(\dd a\dd v\) by Lemma~\ref{exception:rankbound}, while those with \(s_2(M)\le p^c\) have velocity volume at most \(p^\sigma\) at each retained launch time per piece \(I\) and short interval \(J\), since \(u\notin U\).
\end{enumerate}
Combining these bounds yields \(\calI_p(L,Z)\le C p^{\epss}=C p^{10^{-6}}\), which proves Proposition~\ref{exception:exceptional}. Note that only the varied flights in~\eqref{exception:mass} use the neighbourhood of~\eqref{avg:pair}; the launch flight \(L\) and the comparison pieces \(Y\) may be arbitrary unforced flights in the larger bounded ranges.

\subsection{Verification of the target class}\label{exception:application}

We now work in the rescaled variables and verify that the target trajectories appearing in the stopping tests belong to \(\good(p,D)\). Throughout, we take \(p\ge N^{-499/1000}\) for target membership, and the same or a larger radius when applying Proposition~\ref{exception:exceptional}. Since \(499\cdot 45/100000<1/4\), we have
\begin{equation}\label{exception:room}
 N^{-1/4}(1+\log N)^C=o(p^{\lambda_0})
\end{equation}
for every fixed \(C\). All tests use the same fixed range of constants as in Section~\ref{launch:stops}, where the target set in the two launch tests is taken to be \(\good(p,D)\); its compactness gives the exact measurability and continuity in the prefix required there. For \(\pp\le\pc\), monotonicity gives \(F_i(\pp,s)\le F_i(\pc,s)\) in the notation of Section~\ref{launch:stops}, while an upper bound at the coarse radius requires the separate test with its tree hypothesis. Note that transferring a launch curve within a smaller radius by stability only enlarges the radius in the target test, and we may choose the fixed target constant \(D\) sufficiently large once the finitely many comparison estimates below are established.

\subsubsection{An interacting group}

Consider a test group of Section~\ref{s:weights} on a time interval of length at most one, with positions \(x_i\) satisfying \(x_i'=u_i+g_i\), \(|g_i|\le G_0 N^{-1/3}\), and
\[
 u_i'= E(t,x_i)+\frac1N\sum_{j\sim i}K(x_i-x_j),
 \qquad K(y)=y/|y|^3 .
\]
Here \(K\) denotes the Coulomb kernel, while the group size and the speed and position bounds are fixed. For each interacting pair, write \(r=|x_i-x_j|\). Applying Proposition~\ref{p:occupation} with radius \(N^{-1/2}\) and speed parameter \(Q=N^{-1/4}\) (using the alternative \(NQ^2 r\le 1\)) covers the set \(\{r\le N^{-1/2}\}\) by a bounded number of intervals of length at most \(N^{-1/4}\). On each dyadic shell \(R/2<r\le R\) with \(N^{-1/2}\le R\le N^{-1/3}\), applying Proposition~\ref{p:occupation} with \(Q=(NR)^{-1/2}\ge N^{-1/3}\) bounds the occupation time by \(O(R/Q)\), so the total impulse from the shell is at most
\[
 \frac{C}{N R^2}\frac RQ\le C (NR)^{-1/2}.
\]
Summing dyadically downwards from \(R=N^{-1/3}\) to cover \(N^{-1/2}\le r\le N^{-1/3}\) (retaining the final shell with upper radius at least \(N^{-1/2}\)) gives a total impulse of \(O(N^{-1/4})\), while above \(N^{-1/3}\) the pointwise acceleration is at most \(N^{-1/3}\). Consequently, outside the union of these excluded intervals over the fixed number of pairs, the total internal impulse on each member is \(O(N^{-1/4})\).

On each complementary interval, compare \(x_i\) from one endpoint with the unforced flight \(Y\) initialized at the position \(x_i\) and corrected velocity \(u_i\) there. From the integral equations for \(u_i\) and \(Y'\), together with \(\sup|g_i|\lesssim N^{-1/3}\), Gronwall's inequality for the smooth field \(E\) yields
\[
 \sup |x_i-Y|+\Lip(x_i-Y)\lesssim N^{-1/4}.
\]
In view of~\eqref{exception:room}, bounded speed and the uniform number of intervals yield~\eqref{exception:approx} and hence membership in \(\good(p,D)\). In particular, the deterministic representatives of Proposition~\ref{p:fan} may be used directly as targets. For a shorter directory interval, we extend at each endpoint as in Section~\ref{exception:class} and retain the test only on the original interval. Whenever a comparison uses a position within a finer tolerance of a target, we transfer the hit to the target at an enlarged radius rather than differentiate a position error.

The same argument applies to an initialized pair evolving under its mutual repulsion and the smooth field in Section~\ref{s:pairanchor}: Proposition~\ref{p:occupation} applies directly since the velocity perturbation vanishes and \(E\) is Lipschitz, and the speed bound follows from the initial Kepler energy and bounded external work. For a comparison defined from an interior time, we treat the two time directions separately or apply the occupation estimate on the whole interval of bounded speeds.

\subsubsection{Prescribed forces and the list of uses}

The same conclusion holds immediately for any path subject to a prescribed additional force of bounded total impulse whose norm has tail integral \(O(N^{-1/4})\) outside an interval of length \(O(N^{-1/4})\), simply by comparing with the unforced motion on each complementary interval. This includes the rough Kepler force in the short-path argument as well as the force used in the terminal-velocity estimates of Section~\ref{encounter:unm}. For the latter, the truncated Kepler profile of Section~\ref{encounter:smoothcomp} has tail outside \(|t-\sigma_g|\le N^{-1/4}\) bounded by
\[
 C(N Q_g^2)^{-1}\int_{N^{-1/4}}^\infty s^{-2}\dds
 \le C N^{-3/4}Q_g^{-2}.
\]
Because this force is invoked only after \(Q_g>N^{-v_0/10}\) on a tree or \(Q_g\gtrsim N^{-32\mu_1}\) on a cycle, the tail is smaller than \(N^{-1/4}\). Finally, an instantaneous ideal jump in velocity between two unforced curves is covered by taking the two closed pieces sharing the common position at the jump.

For precision, we record all applications of Proposition~\ref{exception:exceptional} and of the restricted tests in Section~\ref{launch:stops}:
\begin{enumerate}
\item In Section~\ref{launch:marks}, the forecast estimates use an unforced target, even when extrapolating before the measuring time or beyond the prefix; the same holds for the initial representative of a forecast in the fan count.
\item In Section~\ref{launch:occ}, estimating the cost of either new stopping test requires the supremum in~\eqref{exception:mass} over the target class of the test itself (noting that the class at the smaller radius is contained in that at the larger radius). The two unforced launching curves for a very large weight use only the unforced field and the prescribed-force tail bounds above, and hold simultaneously for all targets in the restricted class.
\item In Section~\ref{launch:paths}, the opposite trajectories are either unforced flights or the deterministic test-group representatives just treated, while in Section~\ref{launch:sl:W} they are unforced; upper estimates on each member of a repeated path are carried out with the corresponding opposite path fixed.
\item In Sections~\ref{launch:short}--\ref{launch:hardlocal}, a rough comparison member follows the smooth field with at most one prescribed hard force by the matching property, and its specified phase at a pin introduces no additional force. In the fixed-pair estimates, the target is an unforced flight or one member of a comparison pair (either unforced, with a prescribed impulse as above, or the interacting pair treated above). The terminal-velocity variations use only unforced paths and the single prescribed force above. Whenever a path is defined only on an admitting prefix, the required observation is tested there and its bounded continuation may be taken unforced.
\end{enumerate}
This verifies that all targets entering the stopping tests belong to \(\good(p,D)\), with constants depending only on the fixed group sizes and graph parameters as in Section~\ref{launch:stops}. Note that the velocity variation bound used for fixed comparison paths in the short two-branch proof concerns their actual velocities, independently of the compact class \(\good(p,D)\), and is supplied by the impulse bounds there.

The remaining single-target applications rely on short lags or on the direct two-variable estimates of Section~\ref{launch:stops}. All derivative estimates in this section use only the Lipschitz bound on the first derivative of the flow and the symplectic identities.

\medskip
\noindent\emph{All observation radii.}
The fine and coarse radii are \(\pp=N^{-499/1000}\) and \(\pc=N^{-1/1000}\), while the intermediate bins in Section~\ref{launch:stops} use \(p=N^{-(499/1000)(1-x)}\) with \(10^{-4}<x\le 1-10^{-5}\). For all these radii and their fixed multiples, we take \(\epsilon=1/2000\) in~\eqref{avg:pair}. Since \(p\lesssim N^{-(499/1000)10^{-5}}\) and \(k\) is fixed at lag \(d/2\), we eventually have \((2/s_N)^{2k}\le p^{-1/2000}\) uniformly across all bins, so the integrated mass at tolerance \(C_0 p\) is \(O(p^{2.999})\). Proposition~\ref{exception:exceptional} therefore gives \(|B_p|\le C p^{2.03}\) and \(\sup_{Z\in\good(p,D)}\calI_p(L,Z)\le C p^{10^{-6}}=O(N^{-4.99\cdot 10^{-12}})=o(N^{-10^{-12}})\) for \(z\notin B_p\). The separate bin probabilities thus retain a fixed negative power margin even after summing \(O(\log N)\) terms.

\subsection{Integrals along paths in a graph}\label{s:kernels}

Until the end of this subsection, all observation intervals \(J\) and all intermediate times of a flight are assumed to lie inside a single short interval (of length at most \(d_{\rm loc}\), so that Lemma~\ref{l:separation} applies). Single-time estimates require no such restriction.

To integrate out intermediate vertices along a path of close encounters, we introduce two families of test functionals: \(\cW_{p,q}(X,Z)\), which measures the normalized time two trajectories spend within spatial scale \(p\) and velocity scale \(q\), and \(\cB_\lambda(X,Z)\), a smoothed spatial-proximity kernel that arises when an intermediate characteristic is integrated out between two \(\cW\)-tests. Let \(J\subset[-\bar T,T]\) be an interval, let \(0<b<1/2\), and let \(X,Z\) be fixed bounded Lipschitz paths. For a fixed constant \(C_3\), we define
\begin{align}
 \cW_{p,q}(X,Z)
 &=\int_J\frac{\ind_{\{|X-Z|\le C_3p,\ |X'-Z'|\le C_3 q\}}}
                 {p^3 q}\dd t ,\label{eq:Wtest}\\
 \cB_\lambda(X,Z)
 &=\frac{\lambda}{b}\int_J(\lambda+|X-Z|)^{-2}\dd t .
 \label{eq:Btest}
\end{align}
We restrict to the parameter ranges \(0<p,q\le1\) and \(b\le\lambda\le1\). Constant enlargements of \(C_3\) are permitted; in particular, the velocity restriction may be omitted when \(q=1\). Throughout this subsection, \(\E_Y\) denotes expectation with respect to an independent characteristic \(Y\) supported on \(\supp f_0\), with all other trajectories held fixed, and implicit constants may depend on the common trajectory bounds and on \(C_3\).

The following lemma gives the basic one-vertex integration rules for \(\cW_{p,q}\) and \(\cB_\lambda\).

\begin{lemma}\label{l:two}
For all scales in the ranges above, we have
\begin{align}
 \E_Y\cW_{p,q}(X,Y)&\le C q^2|J|,\label{eq:Wone}\\
 \E_Y\big[\cW_{p,q}(X,Y)\cB_\lambda(Y,Z)^2\big]
 &\le C b^{-2}|J| . \label{eq:WB2}
\end{align}
Moreover, given a second test with scales \(p',q'\), set \(l=\max(p/q',p'/q)\) and \(l_*=\min(1,l)\). If \(l\ge b\), then
\begin{equation}\label{eq:WW}
 \E_Y\big[\cW_{p,q}(X,Y)\cW_{p',q'}(Y,Z)\big]
 \le \frac{C b}{q q' l}\cB_{l_*}(X,Z).
\end{equation}
In particular, the coefficient on the right-hand side is bounded whenever either \(pq\ge b\) or \(p'q'\ge b\). Furthermore, \(\E_Y[\cB_\lambda(X,Y)\cW_{p',q'}(Y,Z)]\le C\cB_1(X,Z)\).
\end{lemma}

\begin{proof}
Write \(H_t\) and \(H'_{t'}\) for the two test integrands in~\eqref{eq:WW}, and set \(d=|t-t'|\). Because the phase test in \(H_t\) has volume \(O(p^3 q^3)\) and its spatial projection has volume \(O(p^3)\), boundedness of the phase density together with the two-time density bound~\eqref{eq:twotime} (dropping the velocity restriction) implies that for every nonnegative bounded Borel function \(F\) (allowing \(\|F\|_1=\infty\)),
\[
 \E_Y[H_t F(Y(t'))]\lesssim
 \min\big\{q^2\|F\|_\infty,\ (q d^3)^{-1}\|F\|_1\big\}\qquad(d>0).
\]
Setting \(F=1\) in the first bound and integrating over \(t\in J\) immediately gives~\eqref{eq:Wone}. Note that the same proof applies to bounded phase Lebesgue domains.

\medskip
\noindent\emph{Two tests.}
Bounding either integrand by its supremum, or dropping both velocity restrictions and applying~\eqref{eq:twotime}, we obtain
\[
 \E_Y[H_t H'_{t'}]\lesssim
 \frac{1}{qq'}\min\{(q/p')^3,\ (q'/p)^3,\ d^{-3}\}
 \lesssim \frac{1}{qq'(l+d)^3}.
\]
On the support of \(H_t H'_{t'}\), the Lipschitz bounds give \(r=|X(t)-Z(t)|\lesssim p+p'+d\lesssim l+d\). More generally, for any bound of the form \(C/(qq'(a+d)^3)\) supported on \(r\lesssim v(a+d)\), integrating in \(t'\) yields at most
\[
 \frac{C}{qq'}\int_0^\infty (a+r/v+s)^{-3}\dd s
 \lesssim \frac{v^2}{qq'(va+r)^2}.
\]
Taking \((a,v)=(l,1)\) and integrating over \(t\in J\) proves~\eqref{eq:WW}, since \(l/(l+r)^2\lesssim (1+r)^{-2}\) for \(l>1\) and bounded \(r\). The prefactor is bounded whenever \(qq'l=\max(pq,p'q')\ge b\).

\medskip
\noindent\emph{Squared kernel and mixed bound.}
Taking \(F(y)=(\lambda+|y-Z(t')|)^{-4}\), we have \(\|F\|_\infty=\lambda^{-4}\) and \(\|F\|_1\lesssim\lambda^{-1}\). Substituting into the first display above gives \(\E_Y[H_t F(Y(t'))]\lesssim q^2\lambda^{-4}(1+qd/\lambda)^{-3}\). By Minkowski's integral inequality,
\[
 \big(\E_Y[H_t\cB_\lambda(Y,Z)^2]\big)^{1/2}
 \lesssim \frac{1}{b}\int_J\frac{q}{\lambda}(1+qd/\lambda)^{-3/2}\dd t'
 \lesssim b^{-1}.
\]
Squaring and integrating over \(t\in J\) establishes~\eqref{eq:WB2}. Finally, by the Cauchy--Schwarz inequality combined with~\eqref{eq:Wone} and~\eqref{eq:WB2} (applied with the roles of \(X\) and \(Z\) exchanged), we obtain
\[
 \E_Y[\cB_\lambda(X,Y)\cW_{p',q'}(Y,Z)]
 \lesssim \frac{q'|J|}{b}\lesssim \cB_1(X,Z),
\]
since \(q'\le 1\) and the endpoints \(X,Z\) are bounded. Note that only the support estimate in the two-test step uses the Lipschitz regularity of \(X\) and \(Z\).
\end{proof}

Iterating Lemma~\ref{l:two} along a chain of independent characteristics bounds the expectation of a path of encounter tests between two fixed endpoints.

\begin{lemma}\label{l:path}
For fixed bounded Lipschitz endpoint paths \(X,Z\) and a fixed integer \(d\ge2\), let \(Z_0=X\), \(Z_d=Z\), and let \(Z_1,\ldots,Z_{d-1}\) be independent characteristics (integrated over \(\supp f_0\), where each characteristic is uniformly bounded and Lipschitz on \(J\)). Assign to each consecutive pair a test \(\cW_j=\cW_{p_j,q_j}\) with \(p_j q_j\ge b\). Then
\begin{equation}\label{eq:path}
 \E\prod_{j=1}^d\cW_j(Z_{j-1},Z_j)
 \le C_d\sup_{b\le\lambda\le1}\cB_\lambda(X,Z).
\end{equation}
Moreover, for \(d\ge3\) the right-hand side may be replaced by \(C_d/b\), even when \(Z=X\) (and for \(d\ge 4\), starting~\eqref{eq:WW} at an interior vertex avoids requiring Lipschitz regularity of \(X\) and \(Z\) beyond boundedness).
\end{lemma}

\begin{proof}
We first integrate out one internal vertex using~\eqref{eq:WW}. Its two adjacent edges merge into a single kernel \(\cB_\lambda\) with a bounded prefactor, since \(qq'l=\max(pq,p'q')\ge b\); this already proves~\eqref{eq:path} for \(d=2\). We then integrate out the remaining internal vertices one edge at a time in either direction using the mixed bound of Lemma~\ref{l:two}. After the first extension, the kernel radius is always one, and \(\cB_1(X,Z)\le |J|/b\) even when \(Z=X\). For \(d\ge 4\), starting at \(Z_2\) ensures that only independent characteristics enter the two-test step; the endpoint positions and velocity centres in all remaining tests may therefore be prescribed measurably with bounded positions.
\end{proof}

\medskip
\noindent\emph{A later encounter.}
We also need a bound in which the hitting time is left free. Specifically, fix a position and launch time \(a\), vary the velocity \(u\) over a bounded set \(\mathcal S\subset\R^3\), and test the resulting position \(X_u(t)\) against a fixed path \(Z(t)\). As after~\eqref{eq:twotime}, we allow fixed integrable additional forces, intermediate times, and phase translations, all chosen independently of \(u\) and \(t\). Only the observation time \(t\) varies along the final trajectory, whose speed (uniformly in \(u\in\mathcal S\)), together with that of \(Z\), is bounded by a constant \(V\). Steps from \(a\) to \(t\) are required to be monotone, except that after reaching a time \(b\) we allow one final return step satisfying \(|t-b|\le c|b-a|\) for a fixed \(c=c_{\rm rev}\in(0,1/2]\) with \(C_G c\le c_{\rm sep}/2\), where \(C_G\) bounds the relative velocity per unit initial velocity difference by Gronwall's inequality. If a measure \(\mu\) supported on \(\mathcal S\) assigns mass at most \(A r^2\) to every velocity ball of radius \(r\), then for all \(0<p\le D\),
\begin{equation}\label{eq:hitcost}
 \mu\{u\in\mathcal S:\ |X_u(t)-Z(t)|\le p,\ |t-a|\ge D
 \text{ for some such }t\}\lesssim A p/D .
\end{equation}

To verify~\eqref{eq:hitcost}, note that~\eqref{eq:lowerflow} yields separation at least \(c_{\rm sep}|t-a|\,|u_1-u_2|\) along monotone steps. On a return step from \(b\) to \(t\), we lose at most \(C_G|t-b|\,|u_1-u_2|\) from the separation at \(b\); since \(|t-a|\le(1+c)|b-a|\), the lower bound \(|X_{u_1}(t)-X_{u_2}(t)|\ge c_0|t-a|\,|u_1-u_2|\) persists throughout with \(c_0=c_{\rm sep}/(2(1+c))\). For each dyadic scale \(d=2^n D\) (\(n\ge 0\)), cover both sides \([a+d,a+2d]\) and \([a-2d,a-d]\) of \(\{t:d\le|t-a|\le 2d\}\) by \(O(d/p)\) subintervals \(I_m\) of length \(p\). If \(u_1,u_2\in\mathcal S\) both hit at times \(t_1,t_2\in I_m\), then by the uniform speed bound \(V\),
\[
 c_0 d|u_1-u_2|
 \le |X_{u_1}(t_1)-X_{u_2}(t_1)|
 \le 2p+2V|t_1-t_2|
 \le (2+2V)p,
\]
and hence \(|u_1-u_2|\lesssim p/d\). Consequently, all velocities hitting during \(I_m\) lie in a single ball of radius \(O(p/d)\), which has \(\mu\)-measure \(O(A(p/d)^2)\). Summing over \(I_m\) and \(d=2^n D\) yields
\[
 \mu\big\{u\in\mathcal S:\ \exists\, t,\ |t-a|\ge D,\ |X_u(t)-Z(t)|\le p\big\}
 \lesssim \sum_{n=0}^\infty \frac{2^n D}{p}\cdot A\!\left(\frac{p}{2^n D}\right)^2
 \lesssim \frac{Ap}{D}.
\]

\section{Physical encounters and stopping tests}\label{s:encounters}

In this section we analyze the time structure of individual pairwise encounters on prefixes of~\eqref{eq:physical} and formulate the stopping tests that govern our graph decomposition. In Sections~\ref{s:pulse}--\ref{pass:cell} we extend the physical edge weight to an atomless time measure \(\omega_e\) on \([-\bar T,s]\), introduce isolated pairs through individual velocity remainders, and derive the local radial profile and time-tail estimates of an encounter (Lemmas~\ref{pass:short} and~\ref{l:pulse}). Sections~\ref{s:local}--\ref{launch:stops} specify the five local physical tests, the parameter hierarchy, the initial marks \(\mathcal F\) and graph weights \(\wt_e\), the marked and unmarked stopping tests, and the two launch-curve tests. In Sections~\ref{s:class}--\ref{encounter:mixed} we deduce the resulting classification of edges up to the common first stopping time (Proposition~\ref{p:local}), establish a two-body Kepler prediction at hard encounters (Lemma~\ref{l:hardpredict}), and prove first-moment bounds for secant kernels comparing two physical prefixes (Lemmas~\ref{l:mixedpulse} and~\ref{transfer:mix}).

\subsection{Localization of an encounter}\label{s:pulse}

We begin by studying the time localization of a pairwise encounter. On a prefix \([0,s]\) satisfying the hypotheses of Proposition~\ref{p:bulk}, we invoke its conclusions for~\eqref{eq:physical}. By Section~\ref{s:weights}, summing the dyadic bounds \(I(B_n)\lesssim Q_n\) from the proof of Lemma~\ref{l:weight} shows that every pair satisfies \(I_{ij}([0,s])\le C\sup_{[0,s]}q_{ij}\). Note that the constants here and in the speed bounds are independent of \(A_0\) once \(N\) is sufficiently large depending on \(A_0\).

\medskip
\noindent\emph{Time measures.}
For a fixed pair \(e\), we suppress its subscript and write \(y=X_i-X_j\), \(v=V_i-V_j\), \(r=|y|\), and \(q^0=q(0)\). To endow the initial term of \(w\) with an integration variable, we extend all positions to \([-\bar T,0]\) with constant velocity and set
\[
 b_0=\min(\bar T,r(0)/q^0),\qquad
 \widehat q(t)=q(t_+),\qquad \widehat r(t)=r(t_+),\qquad
 t_+=\max(t,0).
\]
Let \(\omega\) denote the measure of total mass \(w(s)\) associated with~\eqref{eq:w}, taking its integrands as the density on \((0,s]\) and distributing the initial term uniformly over \([-b_0,0]\) (while still assigning all of this initial mass to the first block \(J_1\)). We also introduce the measure
\begin{equation}\label{eq:Dstar}
 \dd D^*(t)=
 \frac{\ind_{[-b_0,0]}(t)}{b_0 N r(0)^2 q^0}\dd t
 +\frac{\ind_{(0,s]}(t)}{N r(t)^3}\dd t ,
\end{equation}
and denote its total mass by \(D^*\) as well. Comparing densities directly gives \(\dd D^*\le A_0 L\widehat q\dd\omega\). Whenever we take dyadic restrictions of \(\omega\) or \(D^*\), we always restrict to \(Q/2<\widehat q\le Q\) with \(Q=2^{-n}\) and \(n\ge0\).

\begin{figure}[htbp]
\centering
\begin{tikzpicture}[>=Stealth, font=\footnotesize]
\begin{scope}[xshift=0cm]
  \node[font=\footnotesize\bfseries] at (0,2.25) {(a) Relative passage of an isolated pair};
  \fill[black] (0,0) circle (1.8pt) node[below left=1pt] {$0$};
  \draw[figblue, line width=1.1pt]
    plot[smooth, tension=0.85] coordinates {(-2.4,-0.85) (-1.1,-0.35) (-0.25,0.45) (0.75,1.05) (2.2,1.55)};
  \draw[->, figblue, line width=1.1pt] (-1.55,-0.55) -- (-1.15,-0.37);
  \draw[->, figblue, line width=1.1pt] (1.1,1.2) -- (1.55,1.35);
  \node[figblue] at (1.95,1.72) {$y(t)$};
  \draw[figred, dashed, line width=0.95pt]
    plot[smooth, tension=0.85] coordinates {(-2.3,-1.08) (-1.05,-0.45) (-0.25,0.45) (0.8,0.92) (2.25,1.25)};
  \node[figred] at (2.15,0.92) {$z(t)$};
  \draw[figgray, dotted, line width=0.8pt] (0,0) -- (-0.42,0.28);
  \fill[figblue] (-0.42,0.28) circle (1.8pt);
  \node[left=3pt, figgray!80!black] at (-0.20,0.06) {$p$};
  \node[above left=2pt, figblue] at (-0.48,0.26) {$y(\tau_e)$};
  \fill[figred] (-0.25,0.45) circle (2.0pt);
  \node[above=4pt, figred] at (-0.15,0.58) {pin $t_+$};
  \draw[->, figteal, line width=0.9pt] (-0.42,0.28) -- (0.32,0.88) node[midway, below right=0pt, font=\scriptsize, figteal] {$q$};
  \draw[figgray!60, densely dotted] (0,0) circle (0.50);
\end{scope}

\begin{scope}[xshift=7.4cm, yshift=-0.25cm]
  \node[font=\footnotesize\bfseries] at (0.3,2.5) {(b) Time-localized measure $\omega_e$ on $[-\bar T,s]$};
  \draw[->, line width=0.7pt] (-2.7,0) -- (3.3,0) node[right] {$t$};
  \draw[->, line width=0.7pt] (-1.0,-0.15) -- (-1.0,2.05);
  \draw (-2.4,0.08) -- (-2.4,-0.08) node[below] {$-\bar T$};
  \draw (-1.75,0.08) -- (-1.75,-0.08) node[below] {$-b_0$};
  \node[below left=1pt] at (-1.0,0) {$0$};
  \draw (2.8,0.08) -- (2.8,-0.08) node[below] {$s$};
  \fill[figteal!22] (-1.75,0) rectangle (-1.0,0.42);
  \draw[figteal, line width=0.9pt] (-1.75,0.42) -- (-1.0,0.42);
  \node[figteal, font=\scriptsize, align=center] at (-1.42,0.82) {initial\\ shear};
  \fill[figblue!18]
    (-1.0,0) -- (-1.0,0.08)
    plot[smooth, tension=0.7] coordinates {(-1.0,0.08) (0.1,0.12) (0.7,0.38) (1.05,1.55) (1.4,0.38) (2.0,0.12) (2.8,0.08)}
    -- (2.8,0) -- cycle;
  \draw[figblue, line width=1.0pt]
    plot[smooth, tension=0.7] coordinates {(-1.0,0.08) (0.1,0.12) (0.7,0.38) (1.05,1.55) (1.4,0.38) (2.0,0.12) (2.8,0.08)};
  \draw[figblue, dashed, line width=0.7pt] (1.05,0) -- (1.05,1.55);
  \draw (1.05,0.08) -- (1.05,-0.08) node[below] {$\tau_e$};
  \draw[<->, figred, line width=0.75pt] (0.68,1.76) -- (1.42,1.76) node[above=1pt, midway, font=\scriptsize] {$\sim h_e$};
  \node[figblue, font=\scriptsize] at (2.05,1.15) {$\dd\omega_e(t)$};
\end{scope}
\end{tikzpicture}
\caption{Illustration of a localized encounter (Section~\ref{s:pulse}). (a) The relative trajectory $y(t)$ of an isolated pair attains minimum separation $p$ at time $\tau_e$ with speed scale $q$, and is compared on $[0,s]$ with the two-body Kepler solution $z(t)$ matching $y$ at the pin time $t_+$. (b) The measure $\omega_e$ distributes the initial weight uniformly over $[-b_0,0]$ and concentrates its positive-time mass near $\tau_e$ on the timescale $h_e=p/q$.}
\label{fig:encounter}
\end{figure}
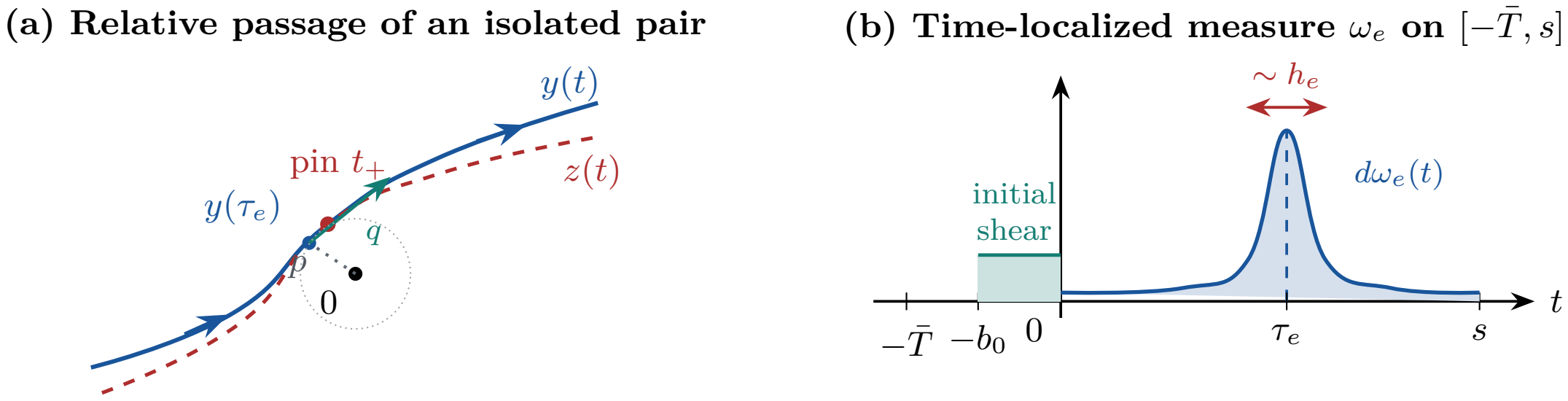

On the support of these measures, the uniform velocity bound implies \(|y(t)|\le C\widehat r(t)\), including when \(q^0=1\). Constants \(c_T,C_T\) below may depend on \(\bar T\) as well as on the fixed bounds for positions and velocities. We refer to a time together with the relative phase \((y(t),v(t))\) at that time as a \emph{pin}. For \(t<0\), this is simply a linear shear of the time-zero relative phase, whose Jacobian has absolute determinant one. Later we shall work with measures \(\nu_e\) on \((t,x,u)\), supported in fixed balls for \(x\) and \(u\), satisfying
\begin{equation}\label{eq:roughdensity}
 \|\nu_e\|\le C_6,\qquad
 \dd\nu_e(t,x,u)\le C_6 L^{C_6}\dd\mu_e(x)
                      \frac{\dd u}{|u|}\dd t ,
\end{equation}
for a constant \(C_6\) and a probability measure \(\mu_e\) in position, where \(\|\nu_e\|\) denotes total mass (see Figure~\ref{fig:encounter}).

Consider now the unrestricted measure obtained by integrating the density of \(\omega\) against the relative phase volume at the indicated time, subject only to
\[
 c/N\le\widehat r\le C,\qquad |v|\le C,
\]
and the negative-time convention \(\widehat r=|y-tv|\) for \(t<0\). Multiplying this measure on \((t,y,v)\) by \(N\) yields a measure satisfying~\eqref{eq:roughdensity} with \(x=y\) and \(u=v\), of total mass at most \(C/A_0\); more precisely, its mass in each block \(J_l\) (including the initial term for \(l=1\)) is at most \(C/(m A_0)\), with \(C\) independent of \(A_0\).

To verify this, consider a single block \(J_l\) of length \(\ell=T/m\) (\(m=\lceil L\rceil\)). Multiplying the three terms of~\eqref{eq:w} by \(N\) before dividing by \(A_0 L\), we have
\begin{align*}
 \int_{J_l}\!\iint_{\substack{c/N\le r\le C\\ |v|\le C}}\frac{(1+|\log q|)^2}{r^3q}\dd y\dd v\dd t
 &\lesssim \ell L\int_{|v|\le C}\!\left(1+\frac{(1+|\log|v||)^2}{|v|}\right)\dd v
 \lesssim \ell L,\\
 \ell^{-1}\int_{J_l}\!\iint_{\substack{c/N\le r\le C\\ |v|\le C}}r^{-2}\dd y\dd v\dd t
 &\lesssim 1,\\
 \int_{-b_0}^0\!\iint_{\substack{c/N\le r_0\le C\\ |v|\le C}}\frac{\dd y_0\dd v\dd t}{b_0 r_0^2(q^0)^2}
 &\lesssim \left(\int_{r_0\le C}r_0^{-2}\dd y_0\right)\!\left(\int_{|v|\le C}(1+|v|^{-2})\dd v\right)
 \lesssim 1,
\end{align*}
where the last line undoes the unit-Jacobian shear \((t,y,v)\mapsto(t,y-tv,v)\) and integrates \(t\in[-b_0,0]\). Dividing by \(A_0 L\) gives block mass \(O((\ell L+1)/(A_0 L))=O(1/(mA_0))\) and total mass \(O(1/A_0)\). For~\eqref{eq:roughdensity}, let \(R\ge 1\) bound \(|y_0|\) and \(|v|\), and take the probability measure \(\dd\mu_e(y)=Z^{-1}(N^{-1}+|y|)^{-3}\ind_{\{|y|\le C'\}}\dd y\) on the enlarged ball of radius \(C'=(1+R)R\), with \(Z=\int_{|y|\le C'}(N^{-1}+|y|)^{-3}\dd y\asymp L\) (the smoothed denominator accounts for the fact that \(y=y_0+tv\) may vanish under backward shear even when \(r_0\ge c/N\)). Since \(|y|=|y_0+tv|\le r_0+b_0|v|\lesssim r_0\) on \([-b_0,0]\), \(b_0\ge c_T r_0/q^0\), \(\widehat q\ge cN^{-1/3}\), and \(|v|\lesssim\widehat q\), multiplying~\eqref{eq:w} by \(N\) cancels the factor \(1/N\), and both positive-time and negative-time densities satisfy
\[
 \frac{1}{A_0 L}\left(\frac{(1+|\log\widehat q|)^2}{\widehat r^3\widehat q}+\frac{1}{\ell\widehat r^2}\right)
 \lesssim \frac{L}{A_0(N^{-1}+|y|)^3|v|},\qquad
 \frac{1}{A_0 L b_0 r_0^2(q^0)^2}
 \lesssim \frac{1}{A_0 L(N^{-1}+|y|)^3|v|}.
\]
Multiplying and dividing by \(Z\asymp L\) gives~\eqref{eq:roughdensity}, and all of these estimates persist under time restriction.

We also have the tail bound
\begin{equation}\label{eq:outreach}
 \omega\{\widehat r\widehat q>b\}\preceq 1/(N b^2)\qquad(b>0).
\end{equation}
Indeed, evaluating both factors at \(t_+\) in the second moment \(\int\widehat r^2\widehat q^2\dd\omega\), the part on \([-b_0,0]\) has constant product \(r(0)q^0\) and contributes \((A_0 LN)^{-1}\). For positive times, Proposition~\ref{p:bulk} shows that the union of the strong components containing the two labels forms a test group, so~\eqref{eq:distfn} bounds the time spent in each dyadic shell \(r\asymp p\), \(q\asymp Q\) by \(Cp/Q\). By~\eqref{eq:truebounds} and \(q\ge N^{-1/3}\), there are \(O(L^2)\) such shells, and the three terms of~\eqref{eq:w} yield
\[
 \int\widehat r^2\widehat q^2\dd\omega
 \le \frac{1}{A_0 L}\left(\frac{1}{N}+\frac{T}{\ell N}
      +\sum_{p,Q}\frac{C L^2 p^2 Q^2}{N p^3 Q}\frac{p}{Q}\right)
 \le \frac{C_T L^3}{A_0 N}.
\]
Markov's inequality then gives~\eqref{eq:outreach}, including when the prefix consists of time zero alone.

\subsection{Individual remainders and short passages}\label{pass:cell}

On a physical prefix \([0,s]\), we write
\[
 y=X_i-X_j,\qquad r=|y|,\qquad v=y',\qquad
 q=\min\{1,r+|v|+(Nr)^{-1/2}\},\qquad Q=\max_{[0,s]}q .
\]
We require the initial phases to belong to \(K_N\) and satisfy the stronger initial separation \(r(0)\ge N^{-5/6}\) for all pairs. By independence and boundedness of the initial spatial density, this separation fails with probability at most \(C N^2 (N^{-5/6})^3=C N^{-1/2}\), which is absorbed into our probability error, and ensures that every initial pair potential \((Nr(0))^{-1}\) tends uniformly to zero.

Define individual remainders \(g_i,g_j\), vanishing at \(t=0\), by decomposing the dynamics of \(i\) and \(j\) as
\begin{align}
 X_i'&=u_i+g_i,& u_i'&=E(t,X_i)+N^{-1}K(y),\notag\\
 X_j'&=u_j+g_j,& u_j'&=E(t,X_j)-N^{-1}K(y).\label{passage:eq:individual}
\end{align}
We call a pair \emph{isolated} if \(\|g_i\|_\infty+\|g_j\|_\infty\le\epsilon_0 q(0)\) on \([0,s]\) (which in particular implies the same bound with \(\epsilon_0 Q\), and controls the centre of mass in addition to the relative coordinate). Setting \(u=u_i-u_j\) and \(g=g_i-g_j\), we obtain
\begin{equation}\label{eq:iso}
 v=u+g,\qquad u'=\frac2N K(y)+E(t,X_i)-E(t,X_j).
\end{equation}

\begin{lemma}\label{pass:short}
There exists a fixed \(\ellb>0\) with \(4\ellb<T\) such that, for sufficiently small \(\epsilon_0\), every isolated pair satisfies \(q(t)\asymp q(0)\asymp Q\) on \([0,s]\) and
\begin{equation}\label{passage:eq:pair}
 Q(b-a)\lesssim r(a)+r(b)\qquad (0\le a<b\le s,\ b-a\le4\ellb).
\end{equation}
\end{lemma}

\begin{proof}
Consider the modified pair energy \(H=|u|^2/2+2/(Nr)+r^2\). When differentiating \(H\) along~\eqref{eq:iso}, the mutual force terms involving \(u\) cancel, leaving
\[
 |H'|\le C H+C\epsilon_0^2 Q^2+\frac{2\epsilon_0 Q}{Nr^2}.
\]
By the a priori bounds of Proposition~\ref{p:bulk}, we have \(q^2\le C(H+\epsilon_0^2 Q^2)\) and \(H\le C(q^2+\epsilon_0^2 Q^2)\), including when \(q=1\). Recall from Section~\ref{s:pulse} that \(I([0,s])\lesssim Q\), so the singular term integrates to \(O(\epsilon_0 Q^2)\). Applying Gronwall's inequality between any time \(t\in[0,s]\) and a time attaining \(Q\) gives \(Q^2\le C H(t)+C\epsilon_0 Q^2\). For sufficiently small \(\epsilon_0\), it follows that \(H\asymp Q^2\), \(q\asymp Q\), and \(|v|+r\le C Q\) throughout \([0,s]\).

\medskip
\noindent\emph{Short intervals.}
Set \(\ell=b-a\), \(P=r(a)+r(b)\), and \(L_0=\sup\|D_x E\|\). Integrating \((y\cdot u)'\) over \([a,b]\) and using \(r(t)\le P+\int_a^b|v|\) yield
\begin{align*}
 \int_a^b\left(|v|^2+\frac{2}{Nr}\right)\ddt
 &\le CQP+C\epsilon_0 Q^2\ell+L_0\int_a^b r^2\ddt,\\
 \int_a^b r^2\ddt&\le 2\ell P^2+2\ell^2\int_a^b|v|^2\ddt.
\end{align*}
For \(\ell\le\ell_0\) with \(2L_0\ell_0^2\le 1/2\), substituting the second inequality into the first absorbs the velocity integral. Since \(P\le CQ\), the resulting upper bound \(CQP+C\epsilon_0 Q^2\ell\) also controls \(\int_a^b H\ddt\). Combining this with the lower bound \(H\gtrsim Q^2\) and shrinking \(\epsilon_0\) further gives~\eqref{passage:eq:pair}. Finally, we choose \(4\ellb\le\ell_0\); note that \(\ellb\) depends only on \(T\) and \(L_0\), while the energy comparison constants enter only the subsequent smallness requirement on \(\epsilon_0\).
\end{proof}

Cover \([0,T]\) by at most \(J_0=\lceil T/\ellb\rceil+2\) common cells \(I\) of length at most \(\ellb\), and let \(\tau_I\in I\) attain the minimum distance \(p_I=r(\tau_I)\) on each cell. Combining~\eqref{passage:eq:pair} with the bounds \(|v|\lesssim Q\) and \((Np_I)^{-1}\lesssim H(\tau_I)\asymp Q^2\) yields
\begin{equation}\label{pass:profile}
 r(t)\asymp p_I+Q|t-\tau_I|,\qquad (Np_I Q^2)^{-1}\lesssim 1\qquad(t\in I).
\end{equation}
The same profile holds on any subinterval of length at most \(4\ellb\). From now on we set \(Q=q(0)\) for an isolated pair, which alters only fixed comparison constants.

Note that the proof of Lemma~\ref{pass:short} uses only the weaker inequality \(\|g_i\|_\infty+\|g_j\|_\infty\le\epsilon_0\sup_{[0,s]}q\), which already implies \(\sup_{[0,s]}q\asymp q(t_*)\) for every \(t_*\in[0,s]\). Consequently, an \(o(q(t_*))\) bound on \(\|g_i\|_\infty+\|g_j\|_\infty\) at any occupied time \(t_*\) implies isolation as defined above.

\begin{lemma}[Mass and time tails of a physical encounter]\label{l:pulse}
Set \(R_0=N^{-1/2}\). For an isolated pair, define
\begin{equation}\label{encounter:nres}
 \begin{gathered}
 \pair=N Q^3,\qquad \ra=\frac{R_0}{\sqrt Q}=\frac Q{\sqrt\pair},
 \qquad h(t)=\frac1{N Q r(t)^2},\\
 \hh=\max h,\qquad
 \ssw=\max_{|t-t'|\ge\ellb}\min(h(t),h(t')),
 \end{gathered}
\end{equation}
taking both maxima on \([0,s]\) (with the convention that a maximum over an empty set is zero). Write \(p\) for the minimum distance on \([0,s]\), \(\tau\) for its earliest time, \(h_e=p/Q\) for its duration, and \(\theta=(NpQ^2)^{-1}\). Then
\begin{equation}\label{encounter:nrel}
 p=\ra/\sqrt{\hh},\qquad h_e=(\pair\hh)^{-1/2},\qquad
 \theta=\sqrt{\hh/\pair},\qquad \hh\lesssim\pair.
\end{equation}
(In the rescaled variable \(y/Q\), the repulsive force is \(2K(y/Q)/\pair\), so single-passage bounds follow by this change of scale.) In single-edge notation we write \(\theta_e=\theta\) and \(A_e=(Np^2Q^2)^{-1}=\hh/Q\), where \(\theta_e\) denotes the deflection and is distinct from the initial weight \(\theta\).

On every subinterval \(I\) of length at most \(4\ellb\), we have \(q\asymp Q\) and \(r(t)\asymp p_I+Q|t-\tau_I|\) for its own minimum \(p_I\) and centre \(\tau_I\). On any subset of \([0,s]\) where \(h(t)\le A\), summing the cell estimates yields
\begin{equation}\label{encounter:cellmass}
 \int\frac{\ddt}{Nr^3}\lesssim A,\qquad
 \int\frac{\ddt}{Nr^2}\lesssim \ra\sqrt A,\qquad
 \sup r^{-1}\le\sqrt{NQA}.
\end{equation}
Moreover, the physical masses and time tails satisfy
\begin{equation}\label{encounter:physical}
 Qw\eqapp \hh,\qquad D^*\asymp\hh,\qquad I\lesssim Q\theta,
\end{equation}
\begin{align}
 \int_0^s \frac{|t-\tau|}{Nr^3}\ddt
     &\lesssim \theta+\ssw,\label{encounter:mnew}\\
 \omega_e\{|t-\tau|>M h_e\}
     &\le C M^{-2} w+C_T L p Q w+C_T L^C\ssw/Q
                 \qquad(M\ge1),\label{encounter:tailnew}
\end{align}
and the density satisfies \(\dd\omega_e/\dd t\le C_T L^2 w/h_e\).
\end{lemma}

\begin{proof}
The relations~\eqref{encounter:nrel} follow immediately from the definitions and~\eqref{pass:profile}. Integrating the cell profile~\eqref{pass:profile} above the lower radius \(\ra/\sqrt A\) on each of the at most \(J_0\) cells gives~\eqref{encounter:cellmass} directly. For~\eqref{encounter:physical}, the upper bounds follow from~\eqref{encounter:cellmass} with \(A=\hh\) together with \(r(0)\ge p\), while the lower bounds (with original constants \(c/(A_0 L)\) and \(CL/A_0\) for \(w\)) are supplied by the initial term when \(s<h_e\), and otherwise by integrating over a segment of length comparable to \(h_e\) next to \(\tau\) (if \(h_e\) exceeds \(\ellb\) by a large factor, then \(r(0)\le p+CQT\lesssim p\) and the initial term still suffices). Applying~\eqref{encounter:cellmass} with \(A=\ssw\) on the complement of the main interval \(\{|t-\tau|\le\ellb\}\) bounds the off-main contribution.

To prove~\eqref{encounter:mnew}, we apply~\eqref{pass:profile} with \(p_I=p\) on \(\{|t-\tau|\le\ellb\}\): integrating \(d/(N(p+Qd)^3)\) in \(d=|t-\tau|\) yields \(O(\theta)\), while the remaining cells contribute \(O(\ssw)\) by~\eqref{encounter:cellmass}.

Next, set \(x=|t-\tau|/h_e\), \(x_0=\tau/h_e\), and \(B=(1+|\log Q|)^2\). On the positive-time part of the main interval \(\{|t-\tau|\le\ellb\}\),~\eqref{pass:profile} implies
\[
 \frac{\dd D^*}{\dd t}\asymp \frac{Q A_e}{h_e(1+x)^3},\qquad
 \frac{\dd W}{\dd t}\asymp \frac{B A_e}{h_e(1+x)^3},\qquad
 \frac{1}{Nr(t)^2}\asymp \frac{pQ A_e}{h_e(1+x)^2}.
\]
For the initial term, if \(\tau\le\ellb\) then \(r(0)\asymp p(1+x_0)\) and \(b_0\lesssim h_e(1+x_0)\). Since \(p\lesssim Q\) gives \(h_e\lesssim 1\) and \(r(0)\ge p\) gives \(b_0=\min(\bar T,r(0)/Q)\gtrsim_T h_e\), the density of \(\omega_e\) on \([-b_0,0]\) is bounded by \(C_T A_e/(A_0 L h_e)\).

By \(I([0,s])\lesssim pQ A_e\) and~\eqref{encounter:physical}, the averaged term \(\ell^{-1}I([0,s])/(A_0 L)\) contributes at most \(C_T L p Q w\) to \(\omega_e\). For the positive-time \(W\)-term on the main interval, the tail \(\{|t-\tau|>M h_e\}\) is empty if \(s<h_e\) or \(M h_e\ge\ellb\). Otherwise, at least one side of \(\tau\) contains a segment of length \(h_e/2\) inside \([0,s]\cap\{|t-\tau|\le\ellb\}\), whose mass controls the integral over \(x\le 1\) up to a constant factor; hence
\[
 \int_{x>M}\frac{BA_e}{(1+x)^3}\dd x
 =\frac{BA_e}{2(1+M)^2}
 \le C M^{-2}\int_{x\le 1}\frac{BA_e}{(1+x)^3}\dd x
 \lesssim M^{-2}A_0 L w.
\]
For the initial interval \([-b_0,0]\), when \(\tau\le\ellb\) it can meet \(\{|t-\tau|>M h_e\}\) only if \(1+x_0\gtrsim M\), in which case its total mass is at most \(C A_e/(A_0 L(1+x_0)^2)\lesssim M^{-2}w\). When \(\tau>\ellb\), comparing \(t=0\) and \(t=\tau\) gives \(h(0)\le\ssw\), so the initial mass is at most \(\ssw/(A_0 L Q)\). Combining these bounds with the off-main contribution \(O_T(L^C\ssw/Q)\) establishes~\eqref{encounter:tailnew}. Finally, the density bound \(\dd\omega_e/\dd t\le C_T L^2 w/h_e\) follows on \([0,s]\) from \(r\ge p\) and on \([-b_0,0]\) from \(b_0\gtrsim_T h_e\). Note that the constants in~\eqref{encounter:cellmass}, \eqref{encounter:mnew}, and the first term of~\eqref{encounter:tailnew} are independent of \(A_0\).
\end{proof}

\subsection{Criteria on the physical masses}\label{s:local}

We fix positive constants satisfying
\[
 0<\lambda<10^{-8},\qquad 100\lambda\le\lambda_*<10^{-5},
 \quad \rho_*=\lambda_*/100,\quad
 \sigma=\lambda/100,\quad \rho=\sigma/100,\quad a=\rho/100 .
\]
Let \(0<\gamma<a/100\) and \(0<\beta<\gamma\) be the parameters in Proposition~\ref{p:bulk}. Throughout this subsection we assume the hypotheses of Proposition~\ref{p:bulk} together with the two-edge tree bound
\begin{equation}\label{eq:localtree}
 w_e w_f\le N^{1+\delta_*}\qquad(f\sim e),\quad 0<\delta_*<a/100 ,
\end{equation}
where \(f\sim e\) denotes that \(e\) and \(f\) are distinct edges sharing a vertex. Fix also a finite list of parameters \(0<\nu<a/100\), and for each \(\nu\) set \(\chi=\nu/1000\). Subscripts \(e\) and \(f\) refer to the corresponding pairs in the notation of Section~\ref{s:pulse}; in particular, \(w_e(Q)\) and \(D^*_e(Q)\) denote the dyadic masses of \(\omega_e\) and \(D^*_e\). With \(\Delta_0=N^{-3/100}\), we define
\[
 R_e=\inf_{t_0\in[-\bar T,T]}
       \omega_e\{|t-t_0|>\Delta_0\},
\]
noting that the infimum is attained by continuity. Extending the positive-time measures by zero beyond \([0,s]\), we write \(D_f(J)=N^{-1}\int_{J\cap[0,s]} r_f^{-3}\dd t\) for \(J\subset[-\bar T,T]\).

The five local tests below detect: (1)--(2) a large weight or slow inverse-cube integral \(D^*_e\) adjacent to a heavy edge \(f\); (3) an unlocalized encounter (large \(R_e\)) adjacent to a nearly maximal edge \(f\); (4) a large-deflection encounter adjacent to a moderately heavy edge; and (5) a concentrated angular encounter coinciding in time with heavy neighbouring inverse-cube integrals. Precisely, the five tests detect the simultaneous occurrence of the inequalities within any of the following lines, over all incident pairs \(e\sim f\), all applicable dyadic scales \(Q\), and, in the last line, all listed parameters \(\nu\) and all closed intervals \(J\subset[-\bar T,T]\) of length at most \(H_\nu=N^{-\nu}\):
\begin{align}
 &w_e(Q)\ge N^\lambda,\qquad
 w_f\ge N^{1-\rho} Q^2 ;\label{eq:Wtestloc}\\
 &D_e^*(Q)\ge N^{-a},\qquad
 w_f\ge N^{1-\rho} Q^2,\qquad Q\le N^{-\sigma} ;\label{eq:Dtestloc}\\
 &w_f\ge N^{1-3\sigma},\qquad
 D_e^*\ge N^{-a/2},\qquad R_e\ge N^{-1/1000};
 \label{eq:Rtestloc}\\
 &w_e\ge N^{1-\rho_*}(q_e^0)^2,\qquad
 w_f\ge N^{\lambda_*};\label{eq:Ptestloc}\\
 &\omega_e(J)\ge N^{1-4\chi}(q_e^0)^2,\qquad
 \sum_{f\sim e}D_f(J)\ge N^{-10\chi},\qquad
 q_e^0\ge N^{-1/3+\nu} .\label{eq:Itestloc}
\end{align}
By a \emph{strict occurrence} we mean that all mass inequalities hold strictly, while the conditions on \(Q\), \(q_e^0\), and \(|J|\) are unchanged. For fixed \(N\) and a fixed regular initial configuration, the partition \(J_l\) and the initial shear length \(b_0\) do not depend on \(s\), and \(\omega_e\) is atomless with a bounded piecewise continuous density (possibly jumping at zero). Because the dyadic indicators in the integrands are fixed functions of trajectory time, all masses above are continuous and nondecreasing in \(s\) (uniformly over \(J\)), and \((s,t_0)\mapsto\omega_e^{(s)}\{|t-t_0|>\Delta_0\}\) is jointly continuous on \([0,T]\times[-\bar T,T]\). Thus \(R_e(s)\) is attained on \([-\bar T,T]\) and is continuous and nondecreasing in \(s\). In particular, if none of these tests occurs at \(s=0\), then the first time \(s\) at which one or more tests occur satisfies \(s>0\), and taking left limits from \([0,s)\) rules out any strict occurrence at \(s\).

\subsection{Scales, marks and graph weights}\label{encounter:tests}

We now collect the exponents entering the stopping tests; the choices depending on graph rank are made in Section~\ref{s:combine}. First set
\begin{equation}\label{launch:parameters}
\begin{gathered}
 \exph=10^{-5},\qquad
 \pp=N^{-499/1000},\qquad \pz=N^{-4992/10000},\qquad \pc=N^{-1/1000},\\
 g_0'=10^{-12},\qquad \ud=10^{-15},\qquad
 \eta=10^{-18}.
\end{gathered}
\end{equation}
The initial rank exponent \(c_{\rm init}\) and the constant \(c\) used to bound graph sizes are chosen separately. We define the coarse exponents
\begin{equation}\label{cut:constants}
\begin{gathered}
 d_0=10^{-6}\eta,\qquad
 \gamma_0=10^{-7}\eta,\qquad \beta_0=\gamma_0/2,\qquad
 \alpha_0=10^{-5}\beta_0,\\
 \mu_0=d_0/100,\qquad \mu_1=10^{-6}\mu_0,\qquad
 \iota=\mu_0/100,\qquad c_{\rm init}=\eta/100 .
\end{gathered}
\end{equation}
For the marked edges, we set
\begin{equation}\label{encounter:hier}
 \Om=10\psi,\qquad \beta_r=100\psi,\qquad
 \gam=100(J_0+1)\beta_r,\qquad
 v_0=\psi/2,\qquad \xtr=\psi/1000,\qquad Q_0=N^{-1/3+\Om}.
\end{equation}
With \(G\) denoting the rank cutoff, we require
\begin{equation}\label{encounter:fine}
 10^8(G+1)^2\gam<\min(\alpha,\lambda,\alpha_0,\gamma_0,\mu_1),
 \qquad \delta_*,\nu_1<\xtr/10^5 .
\end{equation}
We choose \(\delta_*\) and \(\nu_1\) after \(\psi\) (using the strengthened list bound below), and decrease \(\delta_*,\delta\) so that \(0<\delta<\delta_*<\min(a,\varepsilon,\xtr)/10^5\). We also ensure \(100G b_+<\nu_1\) by reducing the first \(b_j\) of each list, take \(\tau_*<10^{-5}\nu_{G+2}\), and impose
\begin{equation}\label{encounter:loss}
 \delta_A+12dG+20\tau_*+100G\gam<\mu_1/100,\qquad
 \delta_A=500(G+1)^3\alpha,\qquad d=b_+\text{ or }2\lambda,
\end{equation}
together with \((\alpha+\zeta+24\lambda)G<d_0/100\) for the global summation. All these inequalities are satisfied by shrinking later parameters in order, with the small powers in~\eqref{encounter:hier} fixed before the coordinate lists, while retaining the local-test restrictions on \(\lambda_*,\rho,\sigma,a\).

\subsubsection{Initial marks and graph weights}

On the initial sample, we require that for every pair with \(Q>Q_0\), the ordinary phase gap satisfies \(|y(0)|+|v(0)|\ge Q/2\). An exception on a dyadic shell forces \(r(0)\lesssim 1/(NQ^2)\) and \(|v(0)|\lesssim Q\), which after summing over pairs has probability at most \(C/(NQ^3)\); for \(Q>Q_0\), this is summable over shells with a power saving. We also retain the initial separation \(r(0)\ge N^{-5/6}\) of Section~\ref{pass:cell}.

We declare an edge to be \emph{marked} if either
\begin{enumerate}[label=\textup{(\roman*)}]
 \item \(Q\le Q_0\), or
 \item \(Q>Q_0\) with ordinary phase gap at least \(Q/2\), and the two independent reference flights on \([0,T]\) have two visits at separation at most \(\ra N^\psi\) with time lag at least \(\ellb/2\).
\end{enumerate}
These two disjoint classes depend solely on the initial phases and independent flights. The slow alternative~(i) has probability \(O(Q_0^6)\) even with one phase fixed, while the second alternative is bounded by integrating both phases and visit times as in Section~\ref{s:twoflight} (conditional bounds given a launch curve are established in Section~\ref{launch:stops}).

Let \(\cF\) denote the set of marked edges; it serves as the distinguished edge set in the graph estimates. On a marked edge \(e\in\cF\), we assign the graph weight and time measure
\begin{equation}\label{encounter:marked}
 \wt_e=N^\gam/Q,\qquad
 \dd\Omega_e=\wt_e\,\ind_{[0,T]}\ddt/T.
\end{equation}
On unmarked edges we modify the weight only at weak values. Letting \(a_{\rm loc}\) denote the constant \(a\) of Section~\ref{s:local}, set \(\xi_0=10a_{\rm loc}\) and choose \(\kappa_0=\alpha_0/2\) with \(4/K_*<\kappa_0\). Define \(\xi(Q)=\kappa_0\) for \(Q\le N^{-\kappa_0}\) and \(\xi(Q)=\xi_0\) otherwise, and put
\begin{equation}\label{encounter:boost}
 \begin{split}
 M_Q&=\begin{cases}
  1+\lambda_e(\min(N^{1/7},1/Q)-1), & Q\le N^{-\zeta/4},\\
  1, & Q>N^{-\zeta/4},
 \end{cases}\\
 \wt_e&=\max\{w_e,\min(N^{-\xi(Q)},M_Q w_e)\},\qquad
 \dd\Omega_e=(\wt_e/w_e)\dd\omega_e .
 \end{split}
\end{equation}
Here \(\lambda_e\) increases linearly from \(0\) to \(1\) as the sum of the suprema of the two off-pair remainders rises from \(\epsilon_0 Q/2\) to \(\epsilon_0 Q\), and is clamped to \(0\) or \(1\) outside this range; in particular, \(\lambda_e=0\) initially and \(\lambda_e=1\) on any nonisolated edge. An edge modified by~\eqref{encounter:boost} is called an \emph{enlarged weak edge}. Since \(\min(\xi_0,\kappa_0)>4\alpha\), such edges cannot appear among the cyclic edges required to be present by the selection procedure outside a specified graph, and their normalized time law is unchanged. All graph tests (including individual stamps) use \(\wt\) and \(\Omega\), whereas the five physical tests, the remainders, and the particle dynamics always use the physical quantities. The role of~\eqref{encounter:boost} is explained in Section~\ref{encounter:mixed}, and its integration cost is checked in Section~\ref{encounter:integration}.

\subsubsection{Stopping tests for marked and unmarked pairs}

Write \(w_{\rm adj}(e)=\max_{f\sim e}w_f\). In addition to the five local physical tests~\eqref{eq:Wtestloc}--\eqref{eq:Itestloc}, we impose the following closed stopping conditions (evaluating~\eqref{encounter:nres} on the actual positive-time prefix \([0,s]\), whether or not isolation has already been verified):
\begin{align}
 \text{marked}:\quad&
 \max(Q w_e,w_{\rm adj}(e))\ge N^{\beta_r},
                                                    \tag{$C_1$}\label{encounter:C}\\
 \text{marked}:\quad&
 \hh_e\ge N^{2v},\quad \ssw_e\ge N^{-3v/2}
             \quad(v\text{ in the }\nu\text{-list}),\tag{$C_2$}\label{encounter:M}\\
 \text{unmarked}:\quad&
 \max(Q w_e,w_{\rm adj}(e))\ge N^{v_0},\quad
                    \ssw_e\ge N^{-v_0/20},          \tag{$U_1$}\label{encounter:U}\\
 \text{unmarked}:\quad&
 \hh_e\ssw_e\ge N^\xtr,                              \tag{$U_2$}\label{encounter:Pp}\\
 \text{unmarked}:\quad&
 w_{\rm adj}(e)\ge N^{v_0},\quad
              \hh_e\ssw_e\ge N^{-4\xtr}.             \tag{$U_3$}\label{encounter:Pm}
\end{align}
For the last three conditions we also require isolation as in Section~\ref{pass:cell}. On marked edges, the bound at~\eqref{encounter:C} automatically implies isolation, since the off-pair remainders are \(\app R_0 N^{\beta_r/2+\tau_*}=o(N^{-1/3})\). Indeed,~\eqref{encounter:C} is continuous in \(s\), so its nonstrict upper bound holds at the first occurrence, whence every marked graph weight \(\wt_e=N^\gam/Q\) dominates the corresponding physical weight \(w_e\) for large \(N\); together with~\eqref{encounter:boost}, this recovers the physical tree and bulk bounds before deducing isolation.

A jump in \(\ssw_e\) can occur at \(s=\ellb\). At this time,~\eqref{passage:eq:pair} implies \(\max(r(0),r(\ellb))\gtrsim Q\), and therefore \(\ssw_e=\min(h(0),h(\ellb))\lesssim 1/\pair\). Using \(\hh_e\lesssim\pair\) and \(\pair>N^{3\Om}\) on unmarked edges, we see that~\eqref{encounter:M}, \eqref{encounter:U}, and~\eqref{encounter:Pp} cannot first occur by a jump at \(s=\ellb\), whereas~\eqref{encounter:Pm} \emph{can} be attained at this jump. In the deterministic estimates below, the stronger product bound on edges with large neighbours is needed only when two encounter centres are separated by at least \(2\ellb\) on two prefixes; on a prefix of length exactly \(\ellb\), the set at lag at least \(\ellb\) from its centre has zero positive-time measure, so we may set the secondary bound to zero there when estimating that integral, while still including the jump itself in the probability bound. Away from \(s=\ellb\) we pass to left limits, with the marks, initial velocity cutoffs, and isolation conditions fixed or nested as required. For fixed initial data, all graph sums are continuous in the prefix length \(s\), including the factor \(\lambda_e\) in~\eqref{encounter:boost}.

On the stopped prefix, every unmarked isolated pair therefore satisfies
\begin{equation}\label{encounter:unmarked}
 \ssw_e\le N^{-v_0/20},\qquad \hh_e\ssw_e\le N^\xtr .
\end{equation}
Indeed, for the first inequality, if both local quantities in~\eqref{encounter:U} are at most \(N^{v_0}\), then the remainder and impulse bounds keep the true trajectories within \(\ra N^{v_0/2+\tau_*}\) of their independent flights, so a violation of \(\ssw_e\le N^{-v_0/20}\) would produce a mark; otherwise~\eqref{encounter:U} applies by a left limit. Under the endpoint convention just noted, the stricter bound \(\hh_e\ssw_e\le N^{-4\xtr}\) holds whenever \(w_{\rm adj}(e)>N^{v_0}\). On a marked edge, \(\hh_e>N^{2v}\) implies \(\ssw_e\le N^{-3v/2}\) for each listed \(v\). In all such implications we trigger only on strict inequalities.

Note that this comparison involves total masses only: on a marked edge the distribution among stamps is artificial, whereas any time drawn in a physical test comes from the original measure \(\omega_e\). We impose all local, launch, and graph tests up to their common first occurrence; any implication requiring the absence of a strict crossing holds on all strictly shorter prefixes and passes to the endpoint as above.

\subsection{Tests of the launch curve}\label{launch:stops}

As constructed in Section~\ref{weights:proof}, choose three successively larger compact neighbourhoods
\[
 K_N\subset\operatorname{int}\Uin,\qquad
 \Uin\subset\operatorname{int}\Umid,\qquad
 \Umid\subset\operatorname{int}\Uout
\]
with boundary gaps at least \(c_0 s_N\) and \(\theta\ge s_N/2\) throughout \(\Uout\), and apply~\eqref{avg:pair} on \(\Uout\). For a position curve \(L\), target \(Z\), compact phase set \(K\), lower lag \(d\), radius \(p\), and prefix length \(s\), define
\begin{equation}\label{launch:launch}
 \Reg_{p,s}(L,Z;K)=
 \int_0^s\int_{\{v:\,\Phi_{0,a}(L(a),v)\in K\}}
 \ind_{\{\exists\,t\in[0,T]:\, |t-a|\ge d,\ 
   |\cX(t;a,L(a),v)-Z(t)|\le p\}}\dd v\dd a .
\end{equation}
We take \(Z\) in the compact target class \(\mathcal Z(p,D)\) of~\eqref{exception:approx} (in rescaled units), fixing \(D\) large enough to cover all finitely many target types verified in Section~\ref{exception:application}. Recall that \(\mathcal Z(p,D)\) increases with \(p\), that a single unforced curve may serve as both launch and target, and that we replace the finitely many lower lags by their minimum.

Set \(F_i(p,s)=\sup_{Z\in\mathcal Z(p,D)}\Reg_{p,s}(X_i,Z;\Umid)\) using the actual particle trajectory \(X_i\). Each \(F_i(p,s)\) is continuous and nondecreasing in \(s\), with a uniform Lipschitz constant since the observation domain \([0,T]\) does not depend on \(s\). Moreover, \(F_i(p,s)\) is Borel measurable in the initial sample: for fixed \(N\) on the collision-free domain, the indicator with compact restrictions is upper semicontinuous in all parameters by compact projection (with bounded velocity range), and both integration (by reverse Fatou's lemma) and taking the supremum over the compact class \(\mathcal Z(p,D)\) preserve upper semicontinuity. We add the following two tests to the common first occurrence:
\begin{enumerate}[label=\textup{(\roman*)}]
 \item Stop if \(F_i(\pp,s)\ge N^{-g_0'}\) for some label \(i\).
 \item Stop if \(F_i(\pc,s)\ge N^{-g_0'}\) and there exists a tree with at most \(302\) edges containing \(i\) and an edge of physical weight at least \(N^{1-\exph}\), every other edge of which is either marked or has physical weight at least \(N^{-2\alpha_0}\).
\end{enumerate}
Neither test can occur at \(s=0\), and both have closed time sections. The graph-weight conditions follow the continuous prefix conventions of Section~\ref{encounter:tests}. Because we invoke the second bound at the first occurrence only when the weight inequalities have strict slack, taking left limits yields the fine bound unconditionally on the stopped prefix and the coarse bound under this strict tree condition. In particular, a path of at most \(300\) present edges together with an incident edge of weight \(w>N^{1-\exph}\) supplies the second bound at every vertex of the path (by taking a spanning tree containing that edge).

\medskip
\noindent\emph{Use on a projected section.}
Suppose a comparison launch curve is held fixed while a launch time \(a\) and a velocity are varied. If on every admitting history that comparison curve lies within \(o(p)\) in position of \(X_i\) on its prefix (where \(p\in\{\pp,\pc\}\) is a radius for which the corresponding test applies), then at any tolerance \(o(p)\) the integral~\eqref{launch:launch} with \(\Uin\) in place of \(\Umid\) is bounded by \(N^{-g_0'}\) over the admitted launch times. Indeed, taking the longest admitting prefix for the fixed data (using the compact restriction of Section~\ref{s:specified}), that history yields the bound on the entire prefix by the stopping tests and the gap between \(\Uin\) and \(\Umid\) (equivalently, one takes the supremum of lengths on which the fixed curve satisfies the restricted test at the smaller radius, using continuity in that length). This supplies a necessary restriction depending solely on the fixed curve for use in iterated integrations; any prescribed observation curve may be continued past the longest prefix by an unforced flight with bounded velocity, and when the fixed comparison already satisfies these bounds on \([0,T]\) we apply it directly. In all such estimates, the launch time \(a\) must remain integrated.

Finally, when integrating a velocity translation \(u\) against the density \(\dd u/|u|\), we split at \(|u|=N^{-\ud}\): the inner ball contributes \(O(N^{-2\ud})\), while outside the ball the density is bounded by \(N^{\ud}\). If the launch position differs from the comparison curve by \(o(p)\) (even via a velocity-dependent translation), smooth stability transfers it onto the comparison curve at an enlarged tolerance, while at fixed \(a\) the absolute velocity is simply a translate of \(u\). Integrating in \((a,u)\) therefore yields the overall bound
\begin{equation}\label{launch:vel}
 \app N^{-2\ud}+N^{\ud-g_0'}
\end{equation}
whenever the long-lag hit occurs within \(o(p)\). For short lags up to a fixed small constant, we instead apply~\eqref{eq:hitcost} with cost \(C P/D_1\) at tolerance \(P\) and lower lag \(D_1\), where fixed spatial translations need not be moved.

\subsection{Classification and large deflections}\label{s:class}

Through the end of this section we work up to the common first occurrence. We retain the hypotheses of Proposition~\ref{p:bulk} and~\eqref{eq:localtree}, the absence of a strict occurrence of any of~\eqref{eq:Wtestloc}--\eqref{eq:Itestloc}, the graph bounds, and the consequences of the marked and unmarked tests of Section~\ref{encounter:tests}, including~\eqref{encounter:unmarked} with its endpoint convention at \(s=\ellb\). When comparing two prefixes, these assumptions apply to each history separately. For an isolated pair \(e\), we set \(Q_e=q_e^0\) and evaluate \(h_e\), \(\theta_e\), and \(A_e\) with this value of \(Q_e\).

\begin{proposition}\label{p:local}
On such a prefix, for sufficiently large \(N\), the following conclusions hold.
\begin{enumerate}[label=\textup{(\alph*)}]
\item\label{it:large}
Every edge with \(w_e\ge N^{2\lambda}\) is isolated. Moreover, every edge is assigned to the first applicable class in the following list (in particular, the recent class consists only of nonisolated, hence unmarked, edges with \(D_e^*>N^{-a/2}\)):
\begin{enumerate}[label=\textup{(\roman*)}]
 \item\label{it:iso} it is isolated,
 \item\label{it:weakD} \(D_e^*\le N^{-a/2}\),
 \item\label{it:recent} \(w_e\le N^{4\sigma}\) and
                  \(R_e\le N^{-1/1000}\).
\end{enumerate}
Furthermore, whenever \(w_e>N^{7/10}\), one may take \(\sup|g|\le N^{-3/10}\) in~\eqref{eq:iso}.
\item\label{it:angle}
Fix a listed parameter \(\nu\). The isolated pairs with \(\theta_e\ge N^{-\chi}\) form a matching, and at each such pair we have \(w_f\le N^{\lambda_*}\) for all \(f\sim e\). If in addition \(Q_e\ge N^{-1/3+\nu}\), then
\begin{equation}\label{eq:angularwindow}
 h_e\le N^{-3\nu+\chi},\qquad
 \sum_{f\sim e}D_f\{|t-\tau_e|\le H_\nu/4\}\le N^{-10\chi}.
\end{equation}
Conversely, at an occurrence of~\eqref{eq:Itestloc}, the specified edge \(e\) is isolated, \(h_e\le N^{-3\nu+3\chi}\), and the interval \(J\) meets \(\{|t-\tau_e|\le H_\nu/10\}\).
\end{enumerate}
\end{proposition}

\begin{proof}
We fix the isolation threshold \(\epsilon_0\) of Lemma~\ref{pass:short} sufficiently small for the group bound of Proposition~\ref{p:bulk} (which leaves \(\ellb\) and \(J_0\) unchanged). For \(e=ij\), let \(C_i\) and \(C_j\) denote the strong components of \(i\) and \(j\). Since \(|C_i|\le K_0\), the set \(A_i=(C_i\setminus\{i\})\cup\{j\}\) has cardinality at most \(K_0\), and similarly \(|A_j|\le K_0\). Applying~\eqref{eq:remainder} to \(i\) with \(A=A_i\) and to \(j\) with \(A=A_j\), retaining their mutual force, and absorbing the impulses of the remaining neighbours in \(A_i\setminus\{j\}\) and \(A_j\setminus\{i\}\) via~\eqref{eq:trace}, we obtain
\begin{equation}\label{passage:eq:both}
 \|g_i\|_\infty+\|g_j\|_\infty
 \le C(\log N)^C\left(N^{-1/2+\gamma} e^{T/h}
 +\max_{f\sim ij}\sqrt{w_f/N}\right).
\end{equation}

\medskip
\noindent\emph{Proof of~\ref{it:large}.}
Note that \(e^{T/h}\) is subpolynomial in \(N\). If \(w_e>N^{7/10}\), then~\eqref{eq:localtree} and \(\delta_*<a/100\) yield \(\max_{f\sim e}w_f\le N^{1+\delta_*}/w_e<N^{3/10+\delta_*}\), and substituting into~\eqref{passage:eq:both} gives
\[
 \sup|g|\preceq N^{-1/2+\gamma+o(1)}+N^{-7/20+\delta_*/2}\le N^{-3/10}.
\]

Suppose now that \(e\) is \emph{not} isolated. If some occupied dyadic scale \(Q\) satisfied \(\max_{f\sim e}w_f\le N^{1-\rho}Q^2\), then~\eqref{passage:eq:both} (together with \(Q\gtrsim N^{-1/3}\) and \(\gamma<a/100\)) would give
\[
 \|g_i\|_\infty+\|g_j\|_\infty\preceq N^{-1/2+\gamma+o(1)}+N^{-\rho/2}Q=o(Q)\le\frac{\epsilon_0}{2}Q\le\epsilon_0 q(t_*),
\]
at any time \(t_*\) in the occupied shell \(Q/2<\widehat q(t_*)\le Q\) (taking \(t_*=0\) for a negative time), which implies isolation by the remark following Lemma~\ref{pass:short}. Consequently, \(\max_{f\sim e}w_f>N^{1-\rho}Q^2\) for every occupied scale \(Q\). The absence of strict occurrences of~\eqref{eq:Wtestloc} and~\eqref{eq:Dtestloc} therefore forces
\[
 w_e(Q)\le N^\lambda\quad(\forall\,Q),\qquad
 D_e^*(Q)\le N^{-a}\quad(\forall\,Q\le N^{-\sigma}).
\]
Summing over the \(O(L)\) dyadic scales yields
\[
 w_e=\sum_Q w_e(Q)\le CLN^\lambda<N^{2\lambda},\qquad
 \sum_{Q\le N^{-\sigma}}D_e^*(Q)\le CLN^{-a}<N^{-a/2}.
\]
In particular, \(w_e\ge N^{2\lambda}\) implies that \(e\) is isolated. If \(e\) is nonisolated and \(D_e^*>N^{-a/2}\), then some occupied scale satisfies \(Q>N^{-\sigma}\), whence some \(f\sim e\) obeys \(w_f>N^{1-\rho}Q^2>N^{1-\rho-2\sigma}>N^{1-3\sigma}\). By~\eqref{eq:localtree}, this forces
\[
 w_e\le\frac{N^{1+\delta_*}}{w_f}<N^{3\sigma+\delta_*}\le N^{4\sigma},
\]
and the absence of a strict occurrence of~\eqref{eq:Rtestloc} yields \(R_e\le N^{-1/1000}\), establishing~\ref{it:recent}.

\medskip
\noindent\emph{Proof of~\ref{it:angle}.}
For any isolated edge \(e\), Lemma~\ref{l:pulse} gives \(A_e=NQ_e^2\theta_e^2\) and \(h_e=(NQ_e^3\theta_e)^{-1}\). If \(\theta_e\ge N^{-\chi}\), then~\eqref{encounter:physical} and \(Q_e\gtrsim N^{-1/3}\) imply
\[
 w_e\ge\frac{cNQ_e^2\theta_e^2}{A_0 L}
 > N^{1-3\chi}Q_e^2
 > \max\!\big(N^{1-\rho_*}Q_e^2,\,N^{\lambda_*}\big)
\]
for large \(N\) (as \(3\chi<\rho_*\)), so the absence of strict~\eqref{eq:Ptestloc} forces \(w_f\le N^{\lambda_*}\) for every \(f\sim e\); hence these edges form a matching. Conversely, at an occurrence of~\eqref{eq:Itestloc}, we have
\[
 w_e\ge\omega_e(J)\ge N^{1-4\chi}(q_e^0)^2
 \ge N^{1/3+2\nu-4\chi}\ge\max(N^{2\lambda},N^{-1/10}),
\]
so part~\ref{it:large} guarantees that \(e\) is isolated. Applying~\eqref{encounter:physical} with \(Q_e=q_e^0\) then gives
\[
 \theta_e^2\ge\frac{A_0 w_e}{CLNQ_e^2}
 \ge\frac{A_0}{CL}N^{-4\chi}\ge N^{-6\chi},
 \qquad\text{whence}\qquad \theta_e\ge N^{-3\chi}.
\]

Whenever \(Q_e\ge N^{-1/3+\nu}\) and \(\theta_e\ge N^{-3\chi}\), we have \(\pair=NQ_e^3\ge N^{3\nu}\) and thus
\begin{equation}\label{encounter:ang}
 \hh=\pair\theta_e^2\ge N^{3\nu-6\chi}>N^{2\nu},
 \qquad \ssw\le N^{-3\nu/2},
\end{equation}
where the second bound follows from~\eqref{encounter:M} on a marked edge and from~\eqref{encounter:unmarked} on an unmarked edge (since \(v_0/20>3\nu/2\)). Because \(Q_e w_e\eqapp\hh\), the ratio of the third term in~\eqref{encounter:tailnew} to \(w_e\) is \(\app \ssw/\hh\le N^{-9\nu/2+6\chi}\).

Under \(Q_e\ge N^{-1/3+\nu}\), we have \(h_e=(NQ_e^3\theta_e)^{-1}\le N^{-3\nu}\theta_e^{-1}\), which gives \(h_e\le N^{-3\nu+\chi}\) when \(\theta_e\ge N^{-\chi}\) and \(h_e\le N^{-3\nu+3\chi}\) when \(\theta_e\ge N^{-3\chi}\). In either case, setting \(M=H_\nu/(10h_e)\ge\tfrac{1}{10}N^{2\nu-3\chi}\ge 1\) and noting that \(pQ_e=(N\theta_e Q_e)^{-1}\le N^{-2/3-\nu+3\chi}\) and \(w_e\lesssim (L/A_0)NQ_e^2\) (as \(\theta_e\lesssim 1\)), we deduce from~\eqref{encounter:tailnew} that for \(N\) sufficiently large depending on \(A_0\),
\[
\begin{aligned}
 \omega_e\{|t-\tau_e|>H_\nu/10\}
 &\lesssim (M^{-2}+C_T LpQ_e+L^C N^{-9\nu/2+6\chi})w_e\\
 &\lesssim L^2(N^{-4\nu+6\chi}+C_T N^{-2/3-\nu+3\chi})NQ_e^2\\
 &=o(N^{1-4\chi}Q_e^2).
\end{aligned}
\]
At an occurrence of~\eqref{eq:Itestloc}, this forces \(J\cap\{|t-\tau_e|\le H_\nu/10\}\ne\varnothing\), for otherwise \(\omega_e(J)\le\omega_e\{|t-\tau_e|>H_\nu/10\}<N^{1-4\chi}Q_e^2\). Conversely, when \(\theta_e\ge N^{-\chi}\), the window \(J_*=\{|t-\tau_e|\le H_\nu/4\}\cap[-\bar T,T]\) has length at most \(H_\nu\) and satisfies
\[
 \omega_e(J_*)\ge w_e-\omega_e\{|t-\tau_e|>H_\nu/10\}>N^{1-4\chi}Q_e^2
\]
(as \(\supp\omega_e\subset[-\bar T,T]\)), so the absence of strict~\eqref{eq:Itestloc} forces \(\sum_{f\sim e}D_f(J_*)\le N^{-10\chi}\), proving~\eqref{eq:angularwindow}.
\end{proof}

\subsection{Prediction at a hard encounter}\label{s:hardprediction}

By~\eqref{encounter:C}, \eqref{encounter:hier}, and \(Q\gtrsim N^{-1/3}\), a hard edge \(w>N^{7/10}\) can neither be marked nor share a vertex with a marked edge. From~\eqref{encounter:physical} we have \(Q^{-1}\app N^{3/20}\) and \(\hh\gtrsim N^{11/20}/L^C\). Off the main interval,~\eqref{encounter:cellmass} and~\eqref{encounter:unmarked} bound the true impulse by \(C\ra\sqrt{\ssw}=o(N^{-1/4})\).

\begin{lemma}\label{l:hardpredict}
On a prefix satisfying the hypotheses of Proposition~\ref{p:local}, suppose that an isolated pair with \(w>N^{7/10}\) satisfies \(r(t_+)\le C_7 p\) at a pin time \(t\in[-\bar T,s]\), where we assume \(t\in[-b_0,0]\) if \(t<0\). Suppose further that
\[
 \sup_{[0,s]} |g|\le N^{-3/10}.
\]
Let \(z\) be the solution of \(z''=2K(z)/N\) on \([0,T]\) with initial data \(z(t_+)=y(t)+(t_+-t)v(t)\) and \(z'(t_+)=v(t)\). Then
\begin{equation}\label{eq:hardimp}
 \int_0^T \frac{\dd u}{N|z(u)|^2}\lesssim Q,\qquad
 \frac1N\int_0^s |K(y(u))-K(z(u))|\dd u\le N^{-1/8},
\end{equation}
for fixed \(C_7\) and sufficiently large \(N\). Here \(Q=q^0\), which is comparable to \(\widehat q(t)=q(t_+)\) at the pin, and we have \(|y(t)|+|v(t)|\lesssim Q\). Moreover, setting \(t_1=t_+\) and \(H=N^{-1/4}\), whenever \(t_1\pm H\in[0,T]\) we have on the corresponding side
\begin{equation}\label{eq:keplerside}
 |z'(t_1\pm H)|\gtrsim Q,\qquad
 \int_{\{u\in[0,T]:\,\pm(u-t_1)\ge H\}}
      \frac{\dd u}{N |z(u)|^2}\le C H .
\end{equation}
\end{lemma}

\begin{proof}
We first establish scale bounds and the global properties of the two-body Kepler comparison \(z\), and then compare \(y\) with \(z\) on the core interval \(|\tau'-t_1|\le H\).

\medskip
\noindent\emph{Step 1: Scale bounds and properties of \(z\).}
Since \(w>N^{7/10}\), \eqref{encounter:physical} and~\eqref{pass:profile} give \(N^{7/10}<w\le CL(A_0 Np^2Q^2)^{-1}\) and \(NpQ^2=\theta_e^{-1}\gtrsim 1\), whence
\[
 pQ\preceq N^{-17/20},\qquad
 Q^{-1}=\frac{pQ}{pQ^2}\preceq N^{3/20},\qquad
 p=(pQ)Q^{-1}\preceq N^{-7/10}=o(HQ).
\]
At \(t_1=t_+\), we have \((z(t_1),z'(t_1))=(y(t_1),v(t_1))\) (including for \(t\in[-b_0,0]\) by constant-velocity extension). Moreover,~\eqref{encounter:physical} and the bound on \(Q^{-1}\) give \(\hh\eqapp Qw\gtrsim_{\log}N^{7/10-3/20}\), so \(\ssw=o(\hh)\) by~\eqref{encounter:M} on a marked edge and~\eqref{encounter:unmarked} otherwise. Since \(r(t_1)\le C_7 p\), the height \(h(t_1)\) is comparable to \(\hh\), so \(t_1\) lies in the main interval and~\eqref{pass:profile} yields \(|t_1-\tau|\lesssim p/Q\). Transferring the radial law from \(\tau\) to \(t_1\), we obtain \(|y(t)|+|v(t)|\lesssim Q\) and \(r(\tau')\asymp p+Qd\) for \(|\tau'-\tau|\le\ellb\), where \(d=|\tau'-t_1|\).

For the repulsive Kepler equation \(z''=2K(z)/N\), set \(\mathcal H_0=|z'(t_1)|^2/2+2/(N|z(t_1)|)\) and \(\rho_0=\min(|z(t_1)|/2,(N(\mathcal H_0+1))^{-1})>0\). Replacing \(2K(z)/N\) by a globally Lipschitz cutoff agreeing with it on \(\{|z|\ge\rho_0\}\) gives a global \(C^2\) solution \(z\) on \([0,T]\); up to any first exit from \(\{|z|>\rho_0\}\), conservation of \(\mathcal H_z=|z'|^2/2+2/(N|z|)=\mathcal H_0\) forces \(|z|\ge 2/(N\mathcal H_0)>\rho_0\), so \(z\) never reaches the cutoff and solves \(z''=2K(z)/N\) globally on \([0,T]\). Moreover, \(\mathcal H_z=\mathcal H_0\asymp Q^2\): since \(r(t_1)\le C_7 p=o(Q)\) and \(q(t_1)\asymp Q\), we have \(|v(t_1)|+(Nr(t_1))^{-1/2}\gtrsim Q\) and hence \(\mathcal H_z\gtrsim Q^2\), while \(|v(t_1)|\lesssim Q\) (including when \(q(t_1)=1\), by the uniform velocity bound) and \((Nr(t_1))^{-1}\le (Np)^{-1}=\theta_e Q^2\lesssim Q^2\) give \(\mathcal H_z\lesssim Q^2\). Thus
\[
 |z(\tau')|\ge\frac{2}{N\mathcal H_z}>0,\qquad |z'(\tau')|\le\sqrt{2\mathcal H_z}\lesssim Q
\]
throughout \([0,T]\). Differentiating \(|z|\) twice and using the Cauchy--Schwarz inequality yields
\[
 (|z|)''=\frac{|z'|^2|z|^2-(z\cdot z')^2}{|z|^3}+\frac{z\cdot z''}{|z|}\ge\frac{2}{N|z|^2},
\]
and integrating over \([0,T]\) gives the first inequality in~\eqref{eq:hardimp}: \(\int_0^T(N|z|^2)^{-1}\dd\tau'\le |z'(T)|+|z'(0)|\lesssim Q\). Furthermore, \((z\cdot z')'=|z'|^2+2/(N|z|)\ge\mathcal H_z\) and \(|z\cdot z'|(t_1)\lesssim pQ=o(HQ^2)\), so for \(d=|\tau'-t_1|\ge H\) on either side of \(t_1\),
\[
 |z(\tau')|\,|z'(\tau')|\ge |z(\tau')\cdot z'(\tau')|
 \ge \mathcal H_z d-|z(t_1)\cdot z'(t_1)|
 \gtrsim dQ^2.
\]
Since \(|z(\tau')|\lesssim p+dQ\lesssim dQ\), it follows that \(|z'(\tau')|\gtrsim Q\) and \(|z(\tau')|\gtrsim dQ\), whence
\[
 \int_{\{\tau'\in[0,T]:\,\pm(\tau'-t_1)\ge H\}}\frac{\dd\tau'}{N|z(\tau')|^2}
 \lesssim \int_H^\infty\frac{\dd d}{N(dQ)^2}
 = \frac{1}{NQ^2 H}\lesssim H,
\]
proving~\eqref{eq:keplerside}. For \(y\), integrating the same radial bound on the main interval outside \(|\tau'-t_1|<H\) and adding the \(o(H)\) impulse from the remaining cells yields the corresponding \(O(H)\) tail bound.

\medskip
\noindent\emph{Step 2: Comparison on the core interval \(|\tau'-t_1|\le H\).}
Set \(I_{\mathrm{core}}=[\max(0,t_1-H),\min(s,t_1+H)]\) and \(x=y-z\). On any closed subinterval \(J'\subseteq I_{\mathrm{core}}\) containing \(t_1\) on which \(|x|\le r/2\), we have \(|z|\ge r/2\). Applying~\eqref{eq:firstmoment} with \(a=t_1\) and \(F=2(K(y)-K(z))/N\), Lemma~\ref{l:secant} gives \(b\lesssim (Nr^3)^{-1}\), so by \(r(\tau')\asymp p+Qd\),
\[
 M_{t_1}\lesssim \int_0^H\frac{d\dd d}{N(p+Qd)^3}\lesssim \frac{1}{NpQ^2}=\theta_e\lesssim 1.
\]
Rebasing \(\tilde g(\tau')=g(\tau')-g(t_1)\) (so \(|\tilde g|\le 2\sup_{[0,s]}|g|\le 2N^{-3/10}\)) and writing \(x'=(u-z'+g(t_1))+\tilde g\) with \((u-z'+g(t_1))'=F+\Delta E\), the spatial Lipschitz bound \(L_0=\sup_{[0,T]}\|\nabla_x E(t)\|_\infty\) yields \(|\Delta E(\tau')|\le L_0 r(\tau')\lesssim p+Qd\). The velocity error in~\eqref{eq:firstmoment} therefore satisfies
\[
 E_0\lesssim \sup_{[0,s]}|g|+\int_{|\tau'-t_1|\le H}(p+Q|\tau'-t_1|)\dd\tau'
 \lesssim N^{-3/10}+Hp+QH^2\lesssim N^{-3/10}.
\]
Because \(x(t_1)=0\) and \(x'(t_1)=0\), the first line of~\eqref{eq:firstmoment} gives \(\sup_{J'}|x'|+\int_{J'}|F|\lesssim E_0\lesssim N^{-3/10}\). Integrating from \(t_1\), we obtain
\[
 |x(\tau')|\le\left|\int_{t_1}^{\tau'}|x'|\right|\lesssim N^{-3/10}d
 = o(Qd)\le\frac{r(\tau')}{4}
\]
for all \(\tau'\in J'\) (since \(Q^{-1}\preceq N^{3/20}\) implies \(N^{-3/10}=o(Q)\)). As \(|x(t_1)|=0<r(t_1)/2\), continuity implies that \(|x|\le r/2\) persists throughout \(I_{\mathrm{core}}\). Adding the core bound \(O(N^{-3/10})\) to the \(O(H)=O(N^{-1/4})\) tails establishes the second bound of~\eqref{eq:hardimp}.
\end{proof}

\subsection{Secants on two physical prefixes}\label{encounter:mixed}

\begin{lemma}\label{l:mixedpulse}
Consider the secant kernel \(k(t)\) of Lemma~\ref{l:secant} for a pair on two prefixes, integrated over their common subinterval \(J\), where the parameters and masses of each copy may be evaluated on its own full prefix. If the first copy is isolated and \(J\) lies in its main interval, then
\begin{align}
 \int_J \left(1+\frac{|t-\tau|}{h_e}\right) k(t)\dd t
       &\preceq\sqrt{w\widetilde w},\label{eq:widthmix}\\
 \int_J |t-\tau|k(t)\dd t
       &\lesssim\frac{\sqrt{I\widetilde I}+\widetilde I}{Q}
               .\label{eq:onetau}
\end{align}
If both copies are isolated and \(J\) lies in both main intervals, then we also have
\[
 \inf_{t_0\in\R}\int_J |t-t_0| k(t)\dd t
       \lesssim\min(\theta_e,\widetilde\theta_e)^{1/4}.
\]
\end{lemma}

\begin{proof}
By Lemma~\ref{l:secant} and \(r\asymp p+Q|t-\tau|\) from~\eqref{pass:profile}, the Cauchy--Schwarz inequality gives~\eqref{eq:onetau}:
\[
 Q\int_J |t-\tau|k(t)\dd t
 \lesssim \int_J r k\dd t
 \lesssim \frac1N\int_J\frac{\dd t}{r\widetilde r} + \widetilde I
 \le \sqrt{I\widetilde I}+\widetilde I .
\]
Similarly, bounding \(\widetilde r^{-1}\) by~\eqref{eq:trace}, using \(\int_J r^{-1}\dd t\lesssim L/Q\) (since \(r\asymp p+Q|t-\tau|\) and \(p\ge c/N\)), and dividing by \(p\), we obtain~\eqref{eq:widthmix}:
\[
 \int_J \left(1+\frac{|t-\tau|}{h_e}\right) k(t)\dd t
 \asymp \frac1p\int_J r k\dd t
 \lesssim \frac1p\left(\frac{\sup_J\widetilde r^{-1}}{N}\int_J\frac{\dd t}{r}+\widetilde I\right)
 \preceq \frac{\sqrt{\widetilde w/N}}{p Q}
 \preceq \sqrt{w\widetilde w}
\]
in view of~\eqref{eq:trace}, \eqref{encounter:physical}, and \(Q\le 1\).

When both copies are isolated, relabel so that \(I\le\widetilde I\). Taking the smaller of \(t_0\in\{\tau,\widetilde\tau\}\) in~\eqref{eq:onetau} and using~\eqref{encounter:physical} together with \(\theta_e,\widetilde\theta_e\le C\) from~\eqref{pass:profile}, we obtain
\begin{align*}
 \inf_{t_0\in\R}\int_J |t-t_0|k(t)\dd t
 &\lesssim \min\!\left\{\frac{\widetilde I}{Q},\,\frac{\sqrt{I\widetilde I}}{\widetilde Q}\right\}
 \le \left(\frac{\widetilde I}{Q}\right)^{1/3}\left(\frac{\sqrt{I\widetilde I}}{\widetilde Q}\right)^{2/3}\\
 &= \left(\frac{I}{Q}\right)^{1/3}\left(\frac{\widetilde I}{\widetilde Q}\right)^{2/3}
 \lesssim \theta_e^{1/3}\widetilde\theta_e^{2/3}
 \lesssim \min(\theta_e,\widetilde\theta_e)^{1/3}
 \lesssim \min(\theta_e,\widetilde\theta_e)^{1/4}. \qedhere
\end{align*}
\end{proof}

We now compare two prefixes \([0,s]\) and \([0,\widetilde s]\) satisfying the assumptions of Proposition~\ref{p:local} with the same constants and parameter list. On the common positive-time prefix \(J=[0,\min(s,\widetilde s)]\), define
\[
 m_e=\inf_{\tau\in\R}\int_J |t-\tau| k_e(t)\dd t,
\]
where \(k_e\) is the secant kernel of~\eqref{eq:secant}. Applying H\"older's inequality with exponents \((3/2,3)\) to \(k_e(t)\lesssim N^{-1}(r^{-2}\widetilde r^{-1}+r^{-1}\widetilde r^{-2})\) gives, for every measurable \(B\subset[-\bar T,T]\),
\begin{equation}\label{eq:mixholder}
\begin{aligned}
 \int_{J\cap B} k_e\dd t
 &\lesssim \left(\frac1N\int_{J\cap B}\frac{\dd t}{r^3}\right)^{2/3}
           \left(\frac1N\int_{J\cap B}\frac{\dd t}{\widetilde r^3}\right)^{1/3}
          +\left(\frac1N\int_{J\cap B}\frac{\dd t}{r^3}\right)^{1/3}
           \left(\frac1N\int_{J\cap B}\frac{\dd t}{\widetilde r^3}\right)^{2/3}\\
 &\le D_e(B)^{2/3}\widetilde D_e(B)^{1/3}+D_e(B)^{1/3}\widetilde D_e(B)^{2/3}.
\end{aligned}
\end{equation}

We first record the bounds when at least one copy is nonisolated, for any listed parameter \(\nu\). If both copies are of type~\ref{it:weakD}, setting \(B=J\) in~\eqref{eq:mixholder} with \(D_e(J)\le D_e^*\le N^{-a/2}\) gives \(m_e\lesssim\int_J k_e\dd t\lesssim N^{-a/2}\le N^{-\chi/5}\). Otherwise, at least one copy is of type~\ref{it:recent}; relabel so that it is the first copy and let \(\tau\in[-\bar T,T]\) attain \(R_e=\omega_e\{|t-\tau|>\Delta_0\}\). Using \(\dd D^*\le A_0 L\dd\omega\) and \(w_e\le N^{4\sigma}\), we have \(D_e(J)\le A_0 Lw_e\lesssim LN^{4\sigma}\), while on \(B=\{|t-\tau|>\Delta_0\}\) we have \(D_e(B)\le A_0 L R_e\le L N^{-1/1000}\). For the second copy, we likewise have \(\widetilde D_e(J)\lesssim LN^{4\sigma}\) in either class~\ref{it:recent} or~\ref{it:weakD}. Splitting \(J\) into \(J\setminus B\) and \(J\cap B\) (where \(|t-\tau|\le T+\bar T=O(1)\)) and applying~\eqref{eq:mixholder} yields
\begin{align*}
 \int_{J\setminus B}|t-\tau|k_e\dd t
 &\le \Delta_0\int_J k_e\dd t
 \lesssim \Delta_0 LN^{4\sigma},\\
 \int_{J\cap B}|t-\tau|k_e\dd t
 &\lesssim \int_{J\cap B}k_e\dd t
 \lesssim (LN^{-1/1000})^{2/3}(LN^{4\sigma})^{1/3}
         +(LN^{-1/1000})^{1/3}(LN^{4\sigma})^{2/3}\\
 &\lesssim LN^{-1/3000+8\sigma/3},
\end{align*}
and adding the two estimates gives \(m_e\lesssim L(\Delta_0 N^{4\sigma}+N^{-1/3000+8\sigma/3})=o(N^{-\chi/5})\).

When exactly one copy is isolated, let \(J_{\rm main}=J\cap\{|t-\tau|\le\ellb\}\) denote the part in its main interval. For the nonisolated copy, Proposition~\ref{p:local}\ref{it:large} gives
\[
 I'\lesssim
 \begin{cases}
  (D^*/N)^{1/3}\le N^{-1/3-a/6} & \text{by~\eqref{eq:impulse} in~\ref{it:weakD}},\\
  \sqrt{A_0Lw'/N}\preceq N^{-1/2+2\sigma} & \text{by~\eqref{eq:trace} in~\ref{it:recent}},
 \end{cases}
\]
so in either case \(I'\lesssim N^{-1/3-a/6}\). Combining this with \(I\lesssim Q\) and \(Q\gtrsim N^{-1/3}\) for the isolated copy in~\eqref{eq:onetau} yields
\[
 \int_{J_{\rm main}} |t-\tau| k_e(t)\ddt\lesssim\frac{\sqrt{II'}+I'}{Q}
 \lesssim\sqrt{\frac{I'}{Q}}+\frac{I'}{Q}
 \lesssim N^{-a/12}\le N^{-\chi/5}.
\]

\begin{lemma}\label{transfer:mix}
For an unmarked edge, the following estimates hold.
\begin{enumerate}[label=\textup{(\roman*)}]
 \item If both physical weights are at most \(N^{b_+}+N^{2\epsilon}\), then \(m_e\le N^{-\sigma_0}\), with no shared initial phases required.
 \item If both endpoints start with identical phases across the two copies, then \(m_e\le C\) uniformly (with \(C\) independent of \(A_0\)), and in fact \(m_e\le N^{-\sigma_0}\) except on the intersection of the two angular matchings at \(\nu_1\).
\end{enumerate}
\end{lemma}

\begin{proof}
Write \(k=k_e\) for the secant kernel on the common prefix and use tildes for the second copy. We prove both assertions with \(\sigma_0=\nu_1/5000\). On the main interval of an isolated copy, using \(Q|t-\tau|\lesssim r\) as in~\eqref{eq:onetau} gives
\begin{equation}\label{encounter:near}
 \int |t-\tau|\, k(t)\ddt
 \lesssim \frac{\sqrt{I\widetilde I}+\widetilde I}{Q},
\end{equation}
where the impulses on the right-hand side may be restricted to the domain of integration. Off the main interval, we bound the inverse-cube mass by \(O(\ssw)\) via~\eqref{encounter:cellmass} and apply the H\"older estimate~\eqref{eq:mixholder}.

\medskip
\noindent\emph{Proof of~\textup{(i)}.}
If both copies are nonisolated, the estimate above already gives \(m_e\le N^{-\sigma_0}\). Suppose at least one copy (say the first) is isolated. Since both weights are at most \(N^{b_+}+N^{2\epsilon}\),~\eqref{encounter:unmarked} bounds the inverse-cube mass of the isolated copy off its main interval by \(O(N^{-v_0/20})\), while the other copy has inverse-cube mass \(O(L(N^{b_+}+N^{2\epsilon}))\). By~\eqref{eq:mixholder}, the off-main contribution to the moment about \(\tau\) is
\[
 \app N^{-v_0/60+2\max(b_+,2\epsilon)/3}=o(N^{-\sigma_0}),
\]
since the time interval is bounded. On the main interval,~\eqref{encounter:near} with \(I,\widetilde I\app R_0 N^{b_+/2+\epsilon}\) (from~\eqref{eq:trace}) and \(Q\gtrsim N^{-1/3}\) yields \(o(N^{-\sigma_0})\) as well. No agreement of initial phases is needed.

\medskip
\noindent\emph{Proof of~\textup{(ii)}.}
Assume now that both endpoints have identical initial data across the two copies, so \(Q\) is shared. The case of two nonisolated copies has already been treated. If exactly one copy (say the first) is isolated, the estimate on \(J_{\rm main}\) above gives \(O(N^{-a_{\rm loc}/12})=o(N^{-\sigma_0})\). On \(J\setminus J_{\rm main}\), the H\"older bound~\eqref{eq:mixholder} with \(\ssw\le N^{-v_0/20}\) suffices immediately when \(\widetilde D^*\le N^{-a_{\rm loc}/2}\). In the remaining case, the second copy is of type~\ref{it:recent} (\(\widetilde w\le N^{4\sigma}\)). If \(\hh>N^{10\sigma}\), then~\eqref{encounter:unmarked} gives \(\ssw\le N^{\xtr-10\sigma}\), so~\eqref{eq:mixholder} again yields \(o(N^{-\sigma_0})\). Otherwise \(\hh\le N^{10\sigma}\), and we centre the entire moment at the centre of the recent window of the second copy: inside that window of radius \(\Delta_0=N^{-3/100}\), the contribution is \(\app N^{-3/100+10\sigma}\), while outside it the two inverse-cube masses are \(\app N^{10\sigma}\) and \(O(L^C N^{-1/1000})\), so~\eqref{eq:mixholder} bounds the exterior contribution by \(\app N^{-1/3000+20\sigma/3}=o(N^{-\sigma_0})\).

Finally, suppose both copies are isolated. If \(|\tau-\widetilde\tau|\le 2\ellb\), then the union of the two main intervals has length at most \(4\ellb\), so~\eqref{pass:profile} holds for both copies throughout this union. Applying Lemma~\ref{l:mixedpulse} on this union and using~\eqref{eq:mixholder} with \(\ssw,\widetilde\ssw\le N^{-v_0/20}\) on its complement gives \(m_e\le C\) (independent of \(A_0\)), and \(m_e\le N^{-\sigma_0}\) unless both copies belong to the angular matching at \(\nu_1\).

If instead \(|\tau-\widetilde\tau|>2\ellb\), then each main interval lies outside the other's main interval. Using \(Nk\lesssim r^{-2}\widetilde r^{-1}+r^{-1}\widetilde r^{-2}\),~\eqref{encounter:cellmass} on the two copies with the common scale \(Q\) (noting \(\ra\sqrt{NQ}=1\)) bounds the cross masses on the two respective main intervals by
\begin{equation}\label{encounter:cross}
 C\sqrt{\hh\widetilde\ssw},\qquad C\sqrt{\widetilde\hh\ssw}.
\end{equation}
If we centre \(m_e\) at the centre of the main interval attaining the larger bound in~\eqref{encounter:cross}, then on that main interval~\eqref{encounter:near} contributes \(o(N^{-\sigma_0})\) (as the other impulse divided by \(Q\) is \(O(\sqrt{\widetilde\ssw/\pair})\) or its untilde counterpart), on the complement of both main intervals~\eqref{eq:mixholder} contributes \(o(N^{-\sigma_0})\), and on the other main interval the contribution is bounded by the smaller quantity in~\eqref{encounter:cross}. It remains to bound this minimum:
\begin{itemize}
 \item If some neighbour in either copy has weight exceeding \(N^{v_0}\), taking the geometric mean of~\eqref{encounter:cross} and using~\eqref{encounter:Pp}--\eqref{encounter:Pm} (with the zero-measure convention at \(s=\ellb\)) bounds the smaller quantity by \(O(N^{-3\xtr/4})=o(N^{-\sigma_0})\).
 \item If \(\min(\hh,\widetilde\hh)\le N^{-\psi}\), then the smaller bound in~\eqref{encounter:cross} is directly \(o(N^{-\sigma_0})\).
 \item In the remaining case, both \(\hh,\widetilde\hh>N^{-\psi}\) and all adjacent weights in both copies are at most \(N^{v_0}\). Then both minima satisfy \(p,\widetilde p\le\ra N^{\psi/2}\). Before either minimum, the position displacement from the mutual impulse is at most
 \[
  C\left(\frac{L}{N Q^2}+\ra\sqrt{\ssw}\right)\lesssim \ra
 \]
 (since \(\pair>N^{3\Om}\)), while the off-pair remainders contribute at most \(\ra N^{v_0/2+\tau_*}\). By Gronwall's inequality, the shared independent reference flights must have two visits separated by more than \(\ellb/2\) at distance at most \(\ra N^\psi\), contradicting that the edge is unmarked.
\end{itemize}
Thus outside marked edges, the only exceptions to \(m_e\le N^{-\sigma_0}\) lie in the intersection of the angular matchings at \(\nu_1\), and the uniform bound \(m_e\le C\) is independent of \(A_0\).
\end{proof}

\clearpage
\part{Weighted Graphs and Combinatorial Reduction}\label{part:graphs}

On a tree, the phase of the root together with the relative phases along its edges determines all vertex phases at any common time. Adding a chord closes a cycle, so its relative phase is already fixed by the tree path; when the measurement times differ, the chord can impose a genuine geometric restriction. In Section~\ref{s:comparison} we use the geometry of trajectories and tree paths to bound the phase-space volume remaining under such restrictions. We then organize connected graphs by rank, counting both independent cycles and marked edges. Theorem~\ref{thm:rank} propagates decay from a finite band of ranks, and Theorem~\ref{thm:extract} bounds the mass lost when excluding graphs with large extension sums or weak edges on cycles. Finally, Proposition~\ref{p:reduce} extracts a rooted forest from each selected graph and records which omitted edges must be restored, specifying the relative phases to be integrated in Part~\ref{part:volume}.

\section{Paths, packing and comparison on a tree}\label{s:comparison}

In this section we develop the path-counting, combinatorial packing, and tree-comparison estimates needed to control cycles of weighted edges. In Section~\ref{launch:marks} we derive conditional mass bounds for forecast marks and impose the regularity event on independent flights. Section~\ref{s:paths} establishes a high-probability fan bound excluding too many internally vertex-disjoint short paths of present edges between any pair of vertices (Proposition~\ref{p:fan}). In Section~\ref{s:pack} we deduce a purely combinatorial packing lemma for chords of a rooted tree (Lemma~\ref{l:pack}). Section~\ref{s:rough} then proves the tree-comparison volume bounds for single and multiple tested chords (Proposition~\ref{p:rough}), treating short paths, phase-space cuts across four outward edges, and long paths in three successive stages.

\subsection{Marks on the first-occurrence prefix}\label{launch:marks}

We begin with the conditional mark bounds that will also be used in paying for the launch tests. Retain the definitions of Section~\ref{encounter:tests}: forecast marks have relative phase scale \(Q\gtrsim N^{-1/3}\), tolerance \(R_Q N^\psi\) with \(R_Q=R_0/\sqrt Q\) and \(R_0=N^{-1/2}\), and two independent hits separated by a fixed positive lag, while marks of the first, slow kind satisfy \(Q\le Q_0\). Recall that a pair of independent flights has relative phase of size \(O(Q)\) throughout \([0,T]\) whenever it has that size at one time.

\paragraph{A conditional mass calculation.}
Fix an independent parent trajectory and a tolerance \(P>0\). The phase-space volume of the other independent particle yielding two separated hits with relative phase of size \(O(Q)\) is at most
\begin{equation}\label{launch:cap}
 C P^2 Q^4.
\end{equation}
Indeed, one hit already suffices for~\eqref{launch:cap}: if \(P\ll Q\), the relative speed near the hit is of order \(Q\), so the hit persists for duration \(\gtrsim P/Q\); dividing the phase volume \(O(P^3 Q^3)\) by this duration yields \(O(P^2 Q^4)\). At larger radii \(P\gtrsim Q\), the full relative phase ball already has volume \(O(Q^6)\lesssim P^2 Q^4\).

If in addition \(Q>N^{-\ud}\), \(P=o(\pp)\), and the fixed independent parent satisfies the first integral bound of Section~\ref{launch:stops} on the \emph{whole} interval \([0,T]\) (at the requisite tolerance and with room for the compact phase sets), then~\eqref{launch:cap} improves to
\begin{equation}\label{launch:impcap}
 C P^2 Q\, N^{-g_0'} .
\end{equation}
To verify~\eqref{launch:impcap}, we retain the first hit time \(a\) as an integration variable. Paying the spatial volume \(O(P^3)\) and dividing by the hit duration \(\gtrsim P/Q\) leaves a factor \(O(P^2 Q)\). Setting the \(O(P)\) spatial translation at time \(a\) to zero perturbs the child trajectory by \(O(P)\) via smooth stability, so the second hit remains necessary for the varied velocity at enlarged tolerance \(O(P)=o(\pp)\) against the parent trajectory itself. Applying the launch integral bound of Section~\ref{launch:stops} yields a factor \(N^{-g_0'}\) and hence~\eqref{launch:impcap}. Both arguments use phase-volume preservation at each fixed first time and the same fixed-lag reductions as in Section~\ref{s:twoflight}.

\paragraph{Initial event.}
In addition to the previous initial events, we exclude the exceptional initial phases of Section~\ref{sec:flights} at tolerance \(100\pp\), with \(K=\Uout\) and the chosen lag (allowing any needed constant enlargement). A union bound over all \(N\) labels costs \(O(N^{-1/100})\). Consequently,~\eqref{launch:impcap} holds for every independent parent when \(N\) is large, and by smooth stability it also holds for any fixed independent representative staying within \(o(\pp)\) of one of them on \([0,T]\). Note that this event constrains only the \emph{independent} flights and is distinct from the two stopping tests imposed on actual particle trajectories.

Taking \(P=R_Q N^\psi\), the unconditional mark probability remains \(\near N^{-2+4\psi}\) by Section~\ref{s:twoflight}. With one parent fixed, applying~\eqref{launch:cap} for \(Q\le N^{-\ud}\) gives \(C N^{-1+2\psi} Q^3\), while~\eqref{launch:impcap} for \(Q>N^{-\ud}\) gives \(C N^{-1+2\psi-g_0'}\); slow marks have conditional mass \(O(Q_0^6)\). These estimates enter the triple count of Section~\ref{s:count} to exclude adjacent marks. In the initial tree expectation, each heavy forecast edge carries an additional factor \(N^{3c_{\rm init}+\vartheta}/Q\) with \(c_{\rm init}=\eta/100\) from~\eqref{cut:constants}; summing over dyadic scales \(Q\), the resulting conditional mass is at most
\[
 \app N^{-1+2\psi+3c_{\rm init}+\vartheta}
      (N^{-2\ud}+N^{\ud-g_0'})
 = o\big(1/(N\log N)\big).
\]
We retain the good-set restriction on each independent parent until the corresponding leaf integration has been performed; all other initial bounds rely only on the unconditional mass or ordinary leaf estimates and remain unchanged.

\subsection{Many short paths with the same endpoints}\label{s:paths}

We next show that, with high probability, no pair of vertices can be joined by too many internally vertex-disjoint short paths of present edges. Throughout this subsection we fix the parameters
\[
 \gamma_0=10^{-7}\eta,\qquad \beta_0=\gamma_0/2,\qquad
 \alpha_0=10^{-5}\beta_0,\qquad m_0=\lceil 12/\beta_0\rceil .
\]
We invoke Section~\ref{s:bulk} with \(\gamma=\gamma_0\) and \(\beta=\beta_0\), together with its associated parameter \(k_*\). Call an edge \emph{present} at time \(s\) if it is marked or its physical weight satisfies \(w_{ij}(s)\ge N^{-\alpha_0}\). All paths considered in Proposition~\ref{p:fan} are simple, except that the initial and final vertices may coincide, in which case we require a simple cycle; the length of a path is its number of edges.

\begin{proposition}\label{p:fan}
There exist a fixed integer \(M_0\) and Borel events of probability at least \(1-CN^{-c_{\rm fan}}\) for some \(c_{\rm fan}>0\) with the following property. Intersect these events with the independent good event of Section~\ref{launch:marks}, and consider any \(s\in[0,T]\) up to the first occurrence of the tests satisfying Section~\ref{s:bulk}\ref{it:arms} together with the extended tree bound
\begin{equation}\label{eq:largertree}
 \prod_{ij\in D}\wt_{ij}(s)\le N^2
 \quad\textup{for every tree }D\textup{ with at most }302m_0\textup{ edges}.
\end{equation}
Then between any two vertices (possibly equal), there are at most \(M_0\) internally vertex-disjoint paths of length between \(2\) and \(300\) composed of present edges. Moreover, \(M_0\) may be chosen independently of \(A_0\) and \(C_*\) for the fixed bounds in Section~\ref{s:weights}.
\end{proposition}

\begin{proof}
We work on the initial separation and probe events of Proposition~\ref{p:bulk}, whose tree hypothesis follows from~\eqref{eq:largertree}. Call a vertex \emph{exceptional} if some incident edge has physical weight exceeding \(N^{\beta_0}\).

\medskip
\noindent\emph{Step 1: Excluding exceptional internal vertices.}
Suppose for contradiction that \(m_0\) internally vertex-disjoint present paths of length at most \(300\) between two vertices each contain an exceptional internal vertex. Selecting one incident strong edge (\(w>N^{\beta_0}\)) per path covers at least \(m_0\) vertices, so a spanning forest of these strong edges contains at least \(m_0/2\) edges. Extending it to a spanning tree \(D\) of the union of the \(m_0\) paths and the selected strong edges uses at most \(301m_0\) edges, all of which are present. On this prefix we have \(\wt\ge w\) by~\eqref{encounter:C} and~\eqref{encounter:boost}, while every marked edge satisfies \(\wt=N^\gam/Q\ge 1\) even if its physical weight is small. Hence the selected strong edges retain the lower bound \(N^{\beta_0}\), and every remaining edge of \(D\) satisfies \(\wt\ge N^{-\alpha_0}\). It follows that
\[
 \prod_{ij\in D} \wt_{ij}(s)
 \ge (N^{\beta_0})^{m_0/2}(N^{-\alpha_0})^{301m_0}
 = N^{(\beta_0/2 - 301\alpha_0)m_0} \ge N^{5.96388}>N^2,
\]
contradicting~\eqref{eq:largertree}. Consequently, at most \(m_0-1\) of the paths can contain an exceptional internal vertex.

\medskip
\noindent\emph{Step 2: Deterministic endpoints and hit conditions.}
Set \(b_0=N^{-1/2+2\gamma_0}\) (distinct from the initial shear length of Section~\ref{s:pulse}) and \(b=N^{-1/2+3\gamma_0}\). By~\eqref{eq:remainder} with \(A=\varnothing\) and Gronwall's inequality, every nonexceptional vertex remains within \(O(b_0)\) in position and velocity (specifically \(|V_i-U_i|\le (1+L_0)b_0\)) of its independent characteristic, since \(L\sqrt h\exp(T/h)=N^{o(1)}\). Applying Proposition~\ref{p:bulk} to the union \(U\) of the strong components of the two endpoints (each of size at most \(K_0\), so \(|U\setminus\{l\}|\le 2K_0-1\) for each endpoint \(l\)) yields a single interacting test group with \(\max_i|g_i|\le b_0\). Round \(s\) down to a grid point \(s_0\in[0,s]\) of step \(N^{-20}\); on \([s_0,s]\), the minimal separation \(r\ge c/N\) in~\eqref{eq:truebounds} and~\eqref{eq:physical} bounds the pairwise acceleration by \(O(N^2)\), hence the phase change by \(O(N^2\cdot N^{-20})=O(N^{-18})\). Applying Lemma~\ref{l:poly} with \(\delta=1\) and approximation scale \(b_0\) to the joint endpoint test group on \(J=[0,s_0]\) (which includes the singleton \(s_0=0\), preserving interaction classes and endpoint identifications) and taking the union over all grid times and index pairs produces a deterministic directory of at most \(N^{C_4}\) endpoint pairs.

We claim that every unmarked present edge admits a time \(t\in[0,s]\) satisfying
\begin{equation}\label{eq:present}
 r q\le b_0 .
\end{equation}
Indeed, if~\eqref{eq:present} failed throughout \([0,s]\), then \(\widehat r(t)\widehat q(t)>b_0\) on the entire support of \(\omega\) (as the initial term is evaluated at \(t_+=0\)), and the second-moment bound behind~\eqref{eq:outreach} would give
\[
 w\le b_0^{-2}\int\widehat r^2\widehat q^2\dd\omega
 \le \frac{C_T L^3}{A_0 N b_0^2}<N^{-\alpha_0},
\]
contradicting presence.

For successive replacement trajectories \(Z,\widetilde Z\) along a path (using independent characteristics at internal vertices), set \(B=\min(1,\max(\sqrt b,|\dot Z-\dot{\widetilde Z}|))\). Evaluating at \(t_*=\min(t,s_0)\in[0,s_0]\), where \(t\) witnesses~\eqref{eq:present} and \(0\le t-t_*\le N^{-20}\), the \(O(b_0)+O(N^{-18})\) phase error is at most \(b/4\) for large \(N\), and \(r(t)q(t)\le b_0\le b/4\):
\begin{itemize}
 \item If \(q(t)=1\) (the clipped regime, where \(|v(t)|\) may exceed \(1\)), then \(B(t_*)\le 1\) and \(r(t)=r(t)q(t)\le b_0\le b/4\), so \(|Z(t_*)-\widetilde Z(t_*)|B(t_*)\le \frac12 b\le 4b\).
 \item If \(q(t)\le\sqrt b\), then \(r(t),|v(t)|\le q(t)\le\sqrt b\), so \(|Z(t_*)-\widetilde Z(t_*)|\le\frac32\sqrt b\) and \(B(t_*)\le\frac32\sqrt b\), whence \(|Z(t_*)-\widetilde Z(t_*)|B(t_*)\le\frac94 b\le 4b\).
 \item If \(\sqrt b<q(t)<1\), then \(|v(t)|\le q(t)\), so \(B(t_*)\le q(t)+\frac14 b\le 2q(t)\) and \(|Z(t_*)-\widetilde Z(t_*)|\le b_0/q(t)+\frac14 b\le 2b/q(t)\), whence \(|Z(t_*)-\widetilde Z(t_*)|B(t_*)\le 4b\).
\end{itemize}
In all three cases, every unmarked edge has a hit at some \(t_*\in[0,s_0]\) satisfying
\begin{equation}\label{eq:hit}
 |Z(t_*)-\widetilde Z(t_*)|\le\frac{4b}{B(t_*)} .
\end{equation}
Fix a directory endpoint pair and a length \(d\in[2,300]\) (\(d\ge 3\) if the endpoints coincide); there are at most \(N^{d-1}\) ordered lists of distinct internal labels.

\paragraph{Restrictions on the directory.}\label{launch:paths}
The internal phases are independent representatives of their initial labels. To bound events before the first occurrence, we retain only regular representatives as follows:
\begin{enumerate}
 \item For each internal label we retain the independent initial event of Section~\ref{launch:marks}, so its trajectory satisfies the launch bound on the full interval \([0,T]\).
 \item Every endpoint representative in the directory that can actually occur lies within \(O(N^{-1/2+2\gamma_0})=o(\pp)\) in position of the corresponding true particle on the directory interval \([0,s_0]\). By the projected-section argument of Section~\ref{launch:stops}, its position curve satisfies the first launch test at the required radii \(o(\pp)\) on the smaller phase set \(\Uin\); we enforce this deterministic condition in advance by discarding nonqualifying directory entries. Viewed as a target, each such curve (continued past \([0,s_0]\) by an unforced flight) belongs to \(\mathcal Z(p,D)\) by the interacting-group criterion of Section~\ref{exception:application}.
\end{enumerate}

\medskip
\noindent\emph{Step 3: Counting paths at the hit scales.}
For dyadic \(Q\in[\sqrt b,1]\) with \(Q/2<B\le Q\), set \(p=b/Q\) and \(a=p/Q\). For an independent characteristic \(Y\) tested against a fixed trajectory \(X\), we claim that
\[
 \pr_Y\{\text{hit at scale }Q,\ \cW_{p,Q}(X,Y)< b^{-2}\}
 \lesssim \frac{b^3}{Q} .
\]
Indeed, the corrected velocity \(u\) of \(X\) satisfies \(u'\in L^1(J)\) with \(\int_J|u'(\tau)|\dd\tau\lesssim 1\) (by~\eqref{eq:gm} or bounded acceleration). Define the strictly increasing continuous variation clock \(F(t)=t+\int_0^t|u'(\tau)|\dd\tau\) and pick deterministic cutpoints \(0=t_0<t_1<\dots<t_M=s_0\) with \(F(t_k)=\min(F(s_0),kQ)\) by the intermediate value theorem (taking the single degenerate cell \([0,0]\) if \(s_0=0\)). This partitions \(J\) into \(M=O(1/Q)\) deterministic intervals \(I=[t_-,t_+]\) on each of which \(|I|\le Q\) and \(\osc_I(u)\le\int_I|u'(\tau)|\dd\tau\le Q\). On any interval \(I\) containing a hit, \(b_0=o(\sqrt b)\) keeps the relative speed \(O(Q)\) throughout \(I\) (including in the top bin \(Q=1\), where the uniform velocity bound \(D\) gives \(|X'-Y'|\le D=DQ\) and taking \(C_3\ge 2(D+3+\|E\|_\infty)\) satisfies the velocity test automatically):
\begin{itemize}
 \item If \(|I|\ge a\), then a subinterval of length \(a\) containing the hit gives \(\cW_{p,Q}(X,Y)\ge a/(p^3Q)=b^{-2}\) for large \(C_3\).
 \item If \(|I|<a\), then \(|X(t_-)-Y(t_-)|=O(p)\) and \(|X'(t_-)-Y'(t_-)|=O(Q)\), an event of probability \(O(p^3Q^3)=O(b^3)\).
\end{itemize}
Summing over the \(O(1/Q)\) intervals proves the claim (including when \(s_0=0\)). Summing over dyadic \(Q\in[\sqrt b,1]\) and applying Markov's inequality with~\eqref{eq:Wone} then gives
\begin{align*}
 \pr_Y\big(\text{hit},\ \forall\, Q:\ \cW_{p,Q}(X,Y)<b^{-2}\big)
 &\lesssim \sum_{\sqrt b\le Q\le 1}\frac{b^3}{Q}\lesssim b^{5/2},\\
 \pr_Y(\text{hit})
 &\lesssim b^{5/2}+\sum_{\sqrt b\le Q\le 1}b^2\E_Y\cW_{p,Q}(X,Y)
 \lesssim b^{5/2}+b^2\sum_Q Q^2\lesssim b^2.
\end{align*}

\paragraph{Short spans.}
We first treat paths with no marked edges whose hit times lie in a single short interval. Choose a sufficiently small \(d_{\rm sep}>0\) and a finite cover of \([0,T]\) by short intervals so that any set of diameter at most \(300d_{\rm sep}\) lies inside a member of the cover with room to enlarge the hits; restricting the time integrals below to the enlarged member preserves the short-interval property and includes the short-interval exception in the one-edge bound.

We divide such paths into two classes:
\begin{itemize}
 \item \emph{Some edge \(j_0\in\{0,\dots,d-1\}\) has a hit with no large test.} Deleting the last edge if \(j_0<d-1\) (or deleting the first edge and reversing the path if \(j_0=d-1\), preserving whether the endpoints coincide) and integrating out leaves towards the fixed endpoints (or root for a broken cycle) yields probability at most \(C_d(b^2)^{d-1}\sqrt b\).
 \item \emph{Every edge satisfies \(\cW_{p_j,Q_j}\ge b^{-2}\) with \(p_jQ_j=b\).} For \(d=2\), the two distinct endpoint representatives belong to one interacting class, so AM--GM gives \(q_*=\min_J q\gtrsim N^{-1/3}\) and summing~\eqref{eq:distfn} over \(Q\ge q_*\) yields \(|\{t\in J:r(t)\le p\}|\lesssim p/q_*\). Splitting into \(\{r\le\lambda\}\) and dyadic shells \(\{2^m\lambda<r\le 2^{m+1}\lambda\}\), we obtain
 \begin{equation}\label{eq:BXZ}
  \cB_\lambda(X,Z)
  =\frac{\lambda}{b}\int_J(\lambda+r)^{-2}\dd t
  \lesssim \frac{\lambda}{b}\left(\frac{\lambda/q_*}{\lambda^2}
   +\sum_{m\ge0}\frac{2^{m+1}\lambda/q_*}{(2^m\lambda)^2}\right)
  \lesssim \frac{1}{bq_*}
  \le \frac{C N^{1/3}}{b}
 \end{equation}
 uniformly for \(b\le\lambda\le 1\). For \(d\ge 3\), Lemma~\ref{l:path} directly yields \(C_d/b\).
\end{itemize}
Applying Lemma~\ref{l:path} and summing over the \(O_d(L^d)\) scale choices, the expected number of short-span hit lists is at most
\[
 N^{d-1}\!\left(C_d b^{2(d-1)}\sqrt b
 +\sum_{\text{scales}} b^{2d}\E\prod_{j=1}^d\cW_j\right)
 \le C_d(Nb^2)^{d-1}\big(\sqrt b + L^d b N^{1/3}\big)
 \le N^{-1/7}
\]
for large \(N\), since \(Nb^2=N^{6\gamma_0}\) and \(d\le 300\).

\paragraph{Separated hits and marks.}
If a path without marks has span exceeding \(300d_{\rm sep}\), then some pair of consecutive hits is separated by a time lag of at least \(d_{\rm sep}\). Recall that \(b=N^{-1/2+3\gamma_0}\) and that unmarked replacement edges have hits at radii \(O(b/q)\) across speed scales \(\sqrt b\le q\le 1\). As above, holding either endpoint fixed gives a one-edge probability of \(O(b^2)\), while a hit at scale \(q\le N^{-\ud}\) costs at most \(\app b^{5/2}+b^2 N^{-2\ud}\) (by summing the short-interval bound \(O(b^3/q)\) and the single-test expectation \(O(b^2 q^2)\) over \(q\le N^{-\ud}\)). Whenever such a slow hit occurs, we delete another edge of the path and integrate out the remaining leaves first, retaining this extra small factor.

Suppose next that all unmarked hits occur at speeds \(q>N^{-\ud}\) and two consecutive hits have lag at least \(d_{\rm sep}\). Consider their shared free internal vertex. Both hit radii are bounded by \(C p'\) with \(p'=b N^{\ud}=o(\pp)\). At the first hit, bounded speeds ensure persistence for duration \(\gtrsim p'\) (contributing an inverse duration factor \(O(1/p')\) once we integrate in time), while the relative position occupies volume \(O((p')^3)\); if needed, a deterministic directory path is continued by its endpoint velocity, or the duration is kept inside the directory interval, whose length here is bounded below by \(d_{\rm sep}\). Moving the launch position onto the first outer path changes the trajectory by \(O(p')\) via smooth stability, so the second hit against the second outer path persists at radius \(O(p')\) with velocity in the smaller neighbourhood \(\Uin\). The resulting integral over the first hit time and velocity is bounded by~\eqref{launch:launch}, giving a conditional probability for the shared vertex of at most
\[
 C(p')^2 N^{-g_0'}=C b^2 N^{2\ud-g_0'} .
\]
This bound holds uniformly for fixed outer paths (whether endpoints or internal labels, and also when the two endpoints coincide), after which the remaining subpaths are integrated from their free ends using the ordinary one-edge bound \(O(b^2)\).

Finally, if the path contains a marked edge, we apply~\eqref{launch:cap} and~\eqref{launch:impcap} with \(P=b/\sqrt Q\) for a forecast mark. Here the deterministic endpoint representations of marks are the representatives of the \emph{initial} phases from Section~\ref{encounter:tests}, extended by the unforced flow; by smooth stability, any representative that can occur satisfies the independent initial event on \([0,T]\) at slightly smaller tolerances, and we retain this regularity condition in the directory. With one endpoint fixed, the conditional mark probability on the two speed ranges \(Q\le N^{-\ud}\) and \(Q>N^{-\ud}\) is therefore at most
\[
 C b^2 (N^{-3\ud}+N^{-g_0'}).
\]
For a slow mark (\(Q\le Q_0\)), the relative phase ball of radius \(O(Q_0)\) directly gives probability \(O(Q_0^6)\). Breaking the path at another edge and integrating the remaining leaves preserves this improved factor in the path count.

Combining the three cases and summing over internal labels on a path of length \(d\le 300\), the expected count is at most
\[
 \app (Nb^2)^{d-1}\big(\sqrt b+N^{-2\ud}+N^{2\ud-g_0'}\big)
 \le N^{-\eta/5},
\]
in addition to the stronger short-span bound above. Note that only conditions on deterministic directory entries and on individual independent phases have been used when multiplying probabilities across disjoint paths.

Summing over \(d\le 300\) and the finitely many cover intervals gives an expected count of at most \(N^{-\eta/6}\) per deterministic endpoint pair. Choosing an integer \(m>6(C_4+2)/\eta\), independence on disjoint sets of internal labels yields
\begin{align*}
 \E\big[\#\{\text{ordered internally disjoint }m\text{-tuples}\}\big]
 &\le \big(N^{-\eta/6}\big)^m=N^{-m\eta/6},\\
 \pr(\text{bad})&\le N^{C_4}\cdot N^{-m\eta/6}\le N^{-2}.
\end{align*}
For each edge, \(t\mapsto |Z(t)-\widetilde Z(t)|B(t)\) is continuous on the compact interval \([0,s_0]\) (including \(s_0=0\)) and measurable in the initial phases, so its minimum is Borel measurable and the excluded event is Borel. Combining this with Step~1 yields the proposition with \(M_0=m_0+m\).
\end{proof}

\subsection{Finding separated parts of a tree}\label{s:pack}

We now record a purely combinatorial packing lemma for chords of a rooted tree. Let \(D\) be a rooted tree, and assume all graphs considered here are simple. A \emph{chord} is an edge joining two vertices of \(D\) that is not itself a tree edge; its \emph{path} is the unique path in \(D\) connecting its endpoints, and its \emph{cycle} is the union of the chord and its path. Suppose that the edges of an ambient graph containing \(D\) are designated as \emph{present} or \emph{absent} so that the present edges obey the fan bound of Proposition~\ref{p:fan} (no other property of the ambient graph is used). Throughout this subsection, distances \(\dist_D\) are measured in \(D\) by counting edges; we denote by \(P_D(u,v)\) the unique path in \(D\) between \(u\) and \(v\), and by \(B_D(z,r)\) the closed ball of radius \(r\) centred at \(z\).

\begin{lemma}\label{l:pack}
For each positive integer \(n\), there exists an integer \(K(n,M_0)\) with the following property. Suppose there are at least \(K(n,M_0)\) chords whose cycles consist entirely of present edges. Then at least one of the following holds:
\begin{enumerate}[label=\textup{(\alph*)}]
\item\label{it:short} There exist \(n\) vertex-disjoint such cycles, each of length at most \(300\).
\item\label{it:long} There exists a list of \(m\ge 2n\) such chords \(z_i w_i\) with the following properties. The tree balls of radius \(32\) centred at the vertices \(z_i\) are pairwise disjoint and contain neither the root nor any \(w_j\). Moreover, in the subtree \(U\subseteq D\) spanned by the root and all endpoints \(z_i,w_i\), at least \(n\) of these balls satisfy the following additional condition: for some integer \(b_i\in[2,26]\), the part of \(U\) at distances \(b_i\) through \(b_i+4\) from \(z_i\) consists of between one and five disjoint paths of length four, all of whose vertices have degree two in \(U\), each joining the two boundary levels.
\end{enumerate}
\end{lemma}

\begin{proof}
\emph{Step 1: Counting simple present paths of bounded length.}
Set \(A=1+299^2M_0\). We prove by induction on \(j\in\{1,\ldots,300\}\) that between any two given vertices (possibly equal), the number of ordered vertex lists forming a simple present path of length at most \(j\) (or a simple cycle of length at least \(3\) if the endpoints coincide, counted in both orientations, which obeys the same bound \(M_0\) since opposite orientations share all internal vertices) is at most \(A^{j-1}\). For \(j=1\), there is at most one direct edge and no cycle of length \(1\), giving \(1=A^0\).

For \(j\ge 2\), let \(\mathcal P\) be a maximal internally vertex-disjoint family of present paths of lengths \(2,\ldots,j\) between the endpoints, and let \(V_0\) be the union of their internal vertices. By Proposition~\ref{p:fan}, \(\#\mathcal P\le M_0\) and each path of length at most \(j\) has at most \(j-1\le 299\) internal vertices, so \(\#V_0\le 299M_0\). Every nondirect path of length at most \(j\) meets \(V_0\) at some position \(i\in\{1,\ldots,j-1\}\), splitting into two simple present subpaths of lengths at most \(i\) and \(j-i\). By the induction hypothesis,
\begin{align*}
 \#\{\text{simple present paths of length }\le j\}
 &\le 1+\sum_{v\in V_0}\sum_{i=1}^{j-1} A^{i-1}A^{j-i-1}\\
 &\le 1+299^2 M_0\,A^{j-2}
 = 1+(A-1)A^{j-2}\le A^{j-1}.
\end{align*}

\medskip
\noindent\emph{Step 2: Extracting well-separated centres when~\ref{it:short} fails.}
Suppose~\ref{it:short} fails. A maximal vertex-disjoint family of short cycles (of length at most \(300\)) has at most \(n-1\) members, covering a vertex set \(W_0\) with \(\#W_0\le 300(n-1)<300n\). Every short chord's cycle meets some \(v\in W_0\) and is a simple present cycle through \(v\) of length at most \(300\) whose unique non-tree edge is that chord (uniquely determining it), so Step~1 bounds the number of short chords by \(\#W_0\cdot A^{299}\le 300nA^{299}\).

For the remaining (long) chords, let \(Z\) be a maximal set of endpoints with \(\dist_D(z,z')>64\) for distinct \(z,z'\in Z\), so every long-chord endpoint lies in \(\bigcup_{z\in Z}B_D(z,64)\). Whenever a long chord \(uv\) (\(\dist_D(u,v)\ge 300\)) joins \(u\in B_D(z_1,64)\) to \(v\in B_D(z_2,64)\), the triangle inequality gives
\[
 \dist_D(z_1,z_2)\ge \dist_D(u,v)-\dist_D(u,z_1)-\dist_D(v,z_2)\ge 300-64-64=172>128.
\]
For each unordered pair \(\{z_1,z_2\}\subset Z\) with \(\dist_D(z_1,z_2)\ge 172\), fix the ordered pair \((m_1,m_2)\) of vertices on \(P_D(z_1,z_2)\) at distance \(64\) from \(z_1\) and \(z_2\), respectively. By convexity of metric balls in \(D\), the paths \(P_D(u,m_1)\subseteq B_D(z_1,64)\) and \(P_D(m_2,v)\subseteq B_D(z_2,64)\) are vertex-disjoint, whereas all interior vertices of \(P_D(m_1,m_2)\) lie strictly outside both balls. Hence the concatenation \(P_D(u,m_1)\cdot P_D(m_1,m_2)\cdot P_D(m_2,v)\) is simple and coincides with \(P_D(u,v)\), so both \(P_D(u,m_1)\) and \(P_D(m_2,v)\) consist of present edges of length at most \(128\). Consequently, \(P_D(m_1,u)\cup\{uv\}\cup P_D(v,m_2)\) is a simple present path from \(m_1\) to \(m_2\) of length at most \(2\cdot 128+1=257\) whose unique non-tree edge is \(uv\), uniquely determining the unordered chord \(uv\). By Step~1, at most \(A^{256}\) long chords join any pair of balls. Taking
\[
 K(n,M_0) = 1 + 300n A^{299} + \binom{6n}{2}A^{256}
\]
therefore forces \(\#Z\ge 6n+1\).

\medskip
\noindent\emph{Step 3: Selecting an independent set of chords.}
Since \(\dist_D(z,z')>64\) for distinct \(z,z'\in Z\), the balls \(B_D(z,32)\) are pairwise disjoint, so at most one \(z\in Z\) lies in \(B_D(\mathrm{root},32)\). Deleting it leaves a subset \(Z_0\subset Z\) with \(\#Z_0\ge 6n\). For each \(z_i\in Z_0\), choose one incident long chord \(z_i w_i\), and draw a directed edge \(i\to j\) whenever \(w_i\in B_D(z_j,32)\). Disjointness of the balls \(B_D(z_j,32)\) and the separation \(\dist_D(z_i,w_i)\ge 300>32\) imply outdegree at most \(1\) and no self-loops. Hence every subset \(S\subseteq Z_0\) induces an undirected graph with \(\#E(S)\le\#S\), so
\[
 \min_{v\in S}\deg_S(v)\le\frac{2\#E(S)}{\#S}\le 2.
\]
Iteratively selecting a vertex of degree at most \(2\) and deleting it together with its at most \(2\) neighbours removes at most \(3\) vertices per step, producing an independent set \(I_0\subseteq Z_0\) of size \(m=\#I_0\ge 6n/3=2n\). By nonadjacency and \(\dist_D(z_i,w_i)>32\), the balls \(B_D(z_i,32)\) (\(i\in I_0\)) are pairwise disjoint and contain neither the root nor any \(w_j\) (\(j\in I_0\)).

\medskip
\noindent\emph{Step 4: Finding degree-two bands in the spanned subtree.}
Let \(U\subseteq D\) be the subtree spanned by \(S=\{\mathrm{root}\}\cup\{z_i,w_i:i\in I_0\}\); then \(\dist_U=\dist_D\) on \(U\), every leaf of \(U\) lies in \(S\), and \(|V(U)|\ge 2\) (as \(I_0\ne\varnothing\) and \(\mathrm{root}\notin I_0\)). For any finite tree \(T'\) with \(|V(T')|\ge 2\) and \(L(T')\) leaves (\(\deg_{T'} v=1\)),
\[
 2(|V(T')|-1)=\sum_{v\in T'}\deg_{T'} v
 \;\Longrightarrow\;
 \sum_{v\in T'}(\deg_{T'} v-2)_+
 =\sum_{v\in T'}(\deg_{T'} v-2)+L(T')=L(T')-2.
\]
Since every leaf of \(U\) lies in \(S\) (\(\#S\le 2m+1\)), we obtain \(\sum_{v\in U}(\deg_U v-2)_+\le 2m-1\). Put \(B_i=B_D(z_i,32)\) and \(k_{\mathrm{light}}=\#\{i\in I_0:\sum_{v\in B_i\cap U}(\deg_U v-2)_+\le 3\}\). By disjointness of the balls \(B_i\) and \(m\ge 2n\),
\[
 4(m-k_{\mathrm{light}})
 \le \sum_{i\in I_0}\sum_{v\in B_i\cap U}(\deg_U v-2)_+
 \le 2m-1
 \;\Longrightarrow\;
 k_{\mathrm{light}}\ge\frac{2m+1}{4}>\frac{m}{2}\ge n.
\]
On each of these at least \(n\) light balls \(B_i\), only \(z_i\) can be a leaf of \(U\) in \(B_i\), and
\[
 \#\{v\in B_i\cap U:\deg_U v\ge 3\}\le\sum_{v\in B_i\cap U}(\deg_U v-2)_+\le 3.
\]
Hence at least one of the four disjoint five-level bands \([b,b+4]\) (\(b\in\{2,7,12,17\}\)) avoids all vertices of degree at least \(3\) (as well as all leaves), so every vertex in levels \(b,\ldots,b+4\) has degree \(2\) in \(U\). Set \(U_b=\{v\in U:\dist_U(z_i,v)\le b\}\) and \(L_b=\{v\in U:\dist_U(z_i,v)=b\}\). Because the tree path in \(U\) from \(z_i\) to the root exits \(B_i\), we have \(|V(U_b)|\ge 2\) and \(L_b\ne\varnothing\); every vertex of \(L_b\) is a leaf of the subtree \(U_b\), and the leaf-excess identity on \(U_b\) yields
\[
 1\le \#L_b\le L(U_b)=2+\sum_{v\in U_b}(\deg_{U_b}v-2)_+\le 2+3=5.
\]
Finally, since \(U\) is a tree (hence bipartite, with no edges between vertices at equal distance from \(z_i\)), every vertex at level \(d\in[b,b+3]\) has a unique neighbour at level \(d-1\) and, since \(\deg_U=2\), a unique neighbour at level \(d+1\). Stepping inductively from each vertex of \(L_b\) across levels \(b,b+1,\ldots,b+4\) therefore yields \(\#L_b\in[1,5]\) pairwise vertex-disjoint paths of length \(4\) in \(U\) separating \(U_b\) from \(U\setminus B_U(z_i,b+4)\), proving~\ref{it:long}.
\end{proof}

\subsection{Volume estimates for a comparison on a tree}\label{s:rough}

We now establish volume estimates for configurations on a rooted tree with independent integration variables assigned to its edges. Formulating these geometric statements separately clarifies the exact regularity and precision required at this step. Fix constants \(C_5,C_6\ge 1\). On the time interval \([-\bar T,T]\), we assume that \(E\) is a vector field vanishing identically for negative times, bounded together with its first two spatial derivatives by \(C_5\), and having a symmetric spatial Jacobian \(\nabla E\); moreover, \(E\) and its spatial derivatives are continuous on each side of \(t=0\). Throughout this subsection, \(\eta\) and \(\delta\) denote local length scales (distinct from the global exponents of~\eqref{launch:parameters} and Section~\ref{encounter:tests}):
\[
 H=N^{-1/4},\qquad \eta=N^{-1/20},\qquad
 \delta=N^{-1/3000}.
\]

Let \(D\) be a rooted tree with \(k\) edges. To each edge \(e\) we associate a \emph{pin} \((t,x,u)\in[-\bar T,T]\times\R^3\times\R^3\), meaning geometrically that at time \(t\) the child's phase is obtained by translating the parent's phase by \((x,u)\). We integrate over the pins against a product of measures \(\nu_e\) satisfying~\eqref{eq:roughdensity} and supported in \(\{|x|,|u|\le C_6\}\).

Fix also a subset of edges of \(D\), called \emph{hard} edges in this subsection, which we assume form a matching. For each hard edge \(e\) with pin \((t_e,x_e,u_e)\), let \(B_e\) be an integrable vector-valued forcing and let \(Q_e\in(0,1]\), both Borel functions (the former into \(L^1([-\bar T,T];\R^3)\)) of \((t_e,x_e,u_e)\) alone. We assign the forcing \(B_i=B_e\) to the child vertex of \(e\) and \(B_i=-B_e\) to the parent vertex of \(e\), and set \(B_i=0\) at all vertices not incident to any hard edge. We assume that every hard edge satisfies
\begin{equation}\label{eq:harddata}
 t_e\ge-\delta,\qquad
 |x_e|+|u_e|+\int_{-\bar T}^T |B_e(t)|\dd t\le C_5 Q_e
 \qquad(e\text{ hard}),
\end{equation}
and, on the interior time range \(\delta\le t_e\le T-\delta\),
\begin{equation}\label{eq:kick}
 \int_{|t-t_e|\ge H}|B_e(t)|\dd t\le C_5 H,\qquad
 \left|V_e^\pm\right|\ge Q_e/C_5,\qquad
 V_e^\pm=u_e+2\int_{t_e}^{t_e\pm H} B_e(t)\dd t .
\end{equation}
On this interior range we assume in addition that the hard pin measure \(\nu_e\) is invariant under simultaneous rotations of \((x_e,u_e)\), that \(Q_e\) is rotationally invariant, and that \(B_e\) transforms equivariantly as a vector. Note that this rotational symmetry holds for the dominating measures used in our relative-phase integrations and imposes no symmetry requirement on the initial density.

Given a fixed root phase at time \(0\), we construct the comparison trajectories \((Z_i,P_i)\) inductively away from the root by solving
\[
 Z_i'=P_i,\qquad P_i'=E(t,Z_i)+B_i(t)
\]
forward and backward in time from the phase assigned at each vertex \(i\), and we restrict the integration to configurations satisfying \(\max_i\sup_{[-\bar T,T]}(|Z_i|+|P_i|)\le C_6\). The auxiliary forces \(B_i\) enter solely in this change-of-variables estimate, while the underlying particle dynamics remains~\eqref{eq:physical}.

On each tested chord joining endpoints \(z\) and \(w\), we impose the close-encounter condition
\begin{equation}\label{eq:roughclose}
 \min_{[0,T]}|Z_z-Z_w|\le C_6\eta
       \qquad\text{for its endpoints }z,w .
\end{equation}
In short-cycle tests, we also require \(\sup_{[-\bar T,T]}|P_i|\le C_5\) at every vertex \(i\) of the cycle, and retain the necessary restrictions coming from a history admitting these pins up to the common stopping time. In particular, the discrete edge classes are fixed and tested short paths avoid endpoints of marks. Before enlarging any integration domain, we retain the physical scale constraints, including \(|t_e|\widehat q_e\lesssim\widehat r_e\) for \(t_e<0\), the time-zero comparison within \(O(N^{-1/10})\) of \(K_N\), and the launch tests of Section~\ref{launch:stops} on the admitting prefix (invoking the coarse test only under the strict tree condition there). The two comparison bounds used below are verified in Section~\ref{s:treecompare}.

\begin{proposition}\label{p:rough}
For each chord to which Stage~I below is applied, assume the preceding history restrictions: namely, the chord and its path have physical weights at least \(N^{-\alpha_0}\), the path pins satisfy~\eqref{eq:pointscale} with physical radii \(\widehat r_e\lesssim N^{-1/5}\), and we retain the \(O(P_0)\) representative errors on restored bridges together with the two comparison bounds~\eqref{eq:roughaccurate} and~\eqref{launch:rough} in their respective regimes, as verified in Section~\ref{s:treecompare} and Stage~I. With \(d_0\) as in~\eqref{cut:constants}, the following estimates hold.
\begin{enumerate}[label=\textup{(\roman*)}]
\item\label{it:roughone}
For any single tested chord, the integral of the indicator of the above restrictions is at most \(C^k N^{-d_0}\). The same bound continues to hold when the root phase and the pins in any subtree containing the root are held fixed and the remaining pins are integrated against their original product measure, provided that either the chord path has no edge in that fixed subtree, or there are at least eight edges of the chord path outside that subtree. In particular, the root trajectory itself is recomputed if it depends on a remaining hard pin. Moreover, when there are at least eight exterior path edges,~\eqref{eq:roughclose} alone suffices without the additional short-cycle restrictions, and the fixed subtree may consist of the root alone.
\item\label{it:roughmany}
Given an integer \(r\ge 1\), suppose there are at least \(K(2r,M_0)\) tested chords with present cycles as in Lemma~\ref{l:pack}. Then the integral of the indicator is at most \(C^k N^{-d_0 r}\) for sufficiently large \(N\).
\end{enumerate}
Here the constant \(C\) may depend on \(C_5,C_6\), the time interval, and the field bounds, while the threshold for \(N\) may also depend on \(r\).
\end{proposition}

\begin{proof}
We establish the proposition in three stages: short paths (Stage~I), a local phase-space cut across four outward edges (Stage~II), and the resulting integration for one or more long paths (Stage~III).

\medskip
\noindent\textbf{Stage I. Paths of length at most 300.}\label{passage:s:trees}\label{launch:short}

Write \(x_e,u_e\) for the two translations at an edge \(e\) and \(B_e\) for the prescribed acceleration on the child of a hard pin. For a hard pin in the interior range \(\delta\le t_e\le T-\delta\),~\eqref{eq:harddata} and~\eqref{eq:kick} give
\begin{equation}\label{passage:eq:hard}
 \|B_e\|_1\le C,\qquad
 \int_{|t-t_e|\ge H}|B_e(t)|\ddt\le C H,\qquad
 \left|u_e+2\int_{t_e}^{t_e\pm H}B_e(t)\ddt\right|\ge Q_e/C .
\end{equation}

Orient the path of a tested chord away from its vertex \(o\) nearest the root; it has between \(2\) and \(300\) edges, and its pins are free whenever this short-path estimate is invoked. By hypothesis, \(|x_e|\le C\eta\) along the path, speeds are uniformly bounded, and the endpoints meet within distance \(C\eta\) at some time \(t\in[0,T]\).

\medskip
\noindent\emph{Two restrictions from the history.}
First, at most one hard edge (\(w>N^{7/10}\)) can be incident to the path vertices (including edges outside the path). Indeed, all such edges belong to the forest by Step~1 of Proposition~\ref{p:usecoarse}, and two of them together with the path would form a subtree of at most \(302\) edges whose weight product exceeds \(N^{14/10-300\alpha_0}>N^{1+\delta_*}\), contradicting the small-tree bound. Second, by the \(N^{-1/10}\) estimate of Step~2 of Proposition~\ref{p:usecoarse}, the time-zero phase of every comparison vertex on the path lies within \(O(N^{-1/10})=o(s_N)\) of \(K_N\); in particular, any path vertex with no incident hard edge follows an unforced flight starting in \(\Uin\). Both properties persist in the local estimate when all incident hard edges are retained.

Fixing all pins outside the path, we discard configurations in which two path pin times lie within \(\delta\) of each other, an ordinary velocity satisfies \(|u_e|<\delta\), or a hard path pin has \(Q_e<\delta\) or \(t_e\notin[\delta,T-\delta]\). By the density bound~\eqref{eq:roughdensity}, together with \(t_e\ge-\delta\) and \(|u_e|\le C Q_e\) on hard pins, the excluded mass costs at most \(CL^C\delta\) times the bounds for the remaining pins. In particular, spherical rearrangement yields
\begin{equation}\label{passage:eq:cap}
 \int_{B(w,r)} |u|^{-1}\dd u\le 2\pi r^2 .
\end{equation}

\medskip
\noindent\emph{Two ordinary edges on one branch.}
Suppose one branch contains two consecutive ordinary translations, with at most one fixed hard edge between them. Denote by \(M(b)\) the derivative of the parent position just before the second translation (at time \(b\)) with respect to the first velocity offset \(u_1\). The first launch initializes this derivative at \((0,I)\), and the final leg varies only in its endpoint \(b\). Applying the least singular value estimate of Section~\ref{H:local} on that leg gives
\begin{equation}\label{passage:eq:badtime}
 \big|\{b:\smin(M(b))\le\delta\}\big|\le C\delta ,
\end{equation}
holding all other pins fixed (the total elapsed time of the two legs is bounded even if their orientations differ). By~\eqref{eq:roughdensity}, the excluded times \(b\) cost \(CL^C\delta\). At any good time \(b\), we partition the bounded range of \(u_1\) into \(O(\delta^{-3})\) cubes of diameter \(c\delta\). Since the spatial Hessian of \(E\) is bounded, Gronwall's inequality on the two legs makes the derivative of the map from \(u_1\) to position uniformly Lipschitz; for sufficiently small \(c\), Taylor's inequality on each cube yields a lower Lipschitz bound \(\delta-Cc\delta\ge\delta/2\). Using \(|\det M|\ge\delta^3\) and \(|u_1|^{-1}\le\delta^{-1}\) and summing over cubes, the induced position density is at most \(CL^C\delta^{-7}\).

The second velocity \(u_2\) translates the remaining three coordinates; since \(|u_2|\ge\delta\), the resulting phase-space density is bounded by \(CL^C\delta^{-8}\), which is preserved by subsequent fixed flows and translations. At any fixed time, the phase volume within distance \(C\eta\) of the opposite position is \(O(\eta^3)\) by bounded speeds. Covering \([0,T]\) by a mesh of \(O(\eta^{-1})\) times with an enlarged radius therefore captures every hit at cost \(CL^C\delta^{-8}\eta^2\).

\subsubsection{Two ordinary branches}

We next establish a replacement for the single-target bound when both endpoints are free. Call a pin \emph{ordinary} here if it varies by translation and its child is unforced beyond the pin. We work with fixed spatial translations and product majorants \(\dd a\dd u/|u|\) for times and relative velocities (allowing logarithmic factors). Consider two such pins departing from two fixed parent trajectories (which may coincide) at nonnegative times, with parent velocities of bounded total variation. If the two children come within distance \(\rho\) at some time, then for sufficiently small \(\rho\) the integrated cost is
\begin{equation}\label{launch:fork}
 O(\rho^{1/100}),
\end{equation}
with constants depending only on the uniform field, speed, and variation bounds.

To prove~\eqref{launch:fork}, set \(r=\rho^{1/100}\) and discard either translation velocity of magnitude at most \(r\) at cost \(O(r^2)\) by~\eqref{passage:eq:cap}. At a fixed observation time \(t\), consider a single child launched from position \(L(a)+y\) with absolute velocity \(v\) along a parent curve \(L\). Its position derivative with respect to \((v,a)\) consists of the first four columns of~\eqref{exception:mat}, evaluated at position \(L(a)+y\) with \(u=L'(a)\). On the remaining set this matrix has norm at least \(cr\): indeed, \(|v-u|\ge r\), and phase stability gives \(A A^{\mathsf T}+B B^{\mathsf T}\ge c I\); if \(\|B\|\) is sufficiently small compared with \(r\), then \(A\) has a uniform lower bound and the time column has norm \(\gtrsim r\), while otherwise a velocity column does.

We claim that the mass of one child in any ball of radius \(C\rho\) at a fixed observation time \(t\) is at most \(C\rho r^{-3}\). Passing from relative to absolute velocity at each \(a\) leaves density at most \(1/r\). On the region where \(\|B\|>c_0 r\), select a velocity partial derivative of magnitude at least a fixed multiple of \(r\) and divide its coordinate line into \(O(1/r)\) intervals of length at most \(c_1 r\); for small \(c_1\), the uniform second-derivative bound keeps this scalar derivative of constant sign and size \(\gtrsim r\) throughout any contributing interval, yielding admissible length \(O(\rho/r)\) per interval.

On the complementary region \(\|B\|\le c_0 r\), hold the absolute velocity \(v\) fixed. As \(a\) varies, the blocks \(A,B\) have bounded variation (by the variational equation in \(a\) and bounded second derivatives of the flow in the initial position \(L(a)+y\)), and \(u=L'(a)\) has bounded variation by hypothesis. Divide the time axis into \(O(1/r)\) intervals on each of which \(A,B,u\) oscillate by at most \(\varepsilon_1 r\) (splitting at \(0\) and ignoring endpoints). At any contributing point, the lower bound on \(A A^{\mathsf T}+B B^{\mathsf T}\) forces some component of \(A(u-v)\) to have magnitude at least \(c_2 r\). Across the entire interval, this component changes by \(O(\varepsilon_1 r)\), while \(|BE|\le(c_0+\varepsilon_1)r\|E\|_\infty\). Choosing \(c_0\) and then \(\varepsilon_1\) sufficiently small, that component of the time derivative of position keeps constant sign and magnitude \(\gtrsim r\) almost everywhere on the interval. By absolute continuity in \(a\), the admissible time length is again \(O(\rho/r)\) per interval. Multiplying by the density \(1/r\) and integrating over the remaining bounded variables establishes the \(O(\rho r^{-3})\) mass bound.

Now set \(R_1=\rho^{1/10}\). Enlarging the hit radius by a constant factor ensures persistence of any hit for duration \(\gtrsim\rho\), so we integrate over observation time \(t\) and divide by \(\rho\). For the first branch at fixed launch time and velocity, the launch estimates of Section~\ref{sec:flights} bound the measure of observation times \(t\) where \(s_2(B)\le R_1\) by \(O(R_1)\); integrating the second branch at each such \(t\) via the mass bound \(O(\rho r^{-3})\) and dividing by \(\rho\) contributes \(O(R_1 r^{-3})\). On the complement \(s_2(B)>R_1\), fix the second position and the first launch and observation times, and partition the bounded first velocity space into \(O(R_1^{-3})\) cubes of diameter \(c_1 R_1\). On each contributing cube, projecting onto the two singular directions at that velocity gives a two-dimensional slice whose inverse has Lipschitz norm \(O(1/R_1)\) (by the uniform second-derivative bound), contributing area \(O((\rho/R_1)^2)\), while the remaining coordinate has length \(O(R_1)\). Multiplying by \(1/r\), summing over the \(O(R_1^{-3})\) cubes, and dividing by the hit duration \(\rho\) yields \(O(\rho r^{-1} R_1^{-4})\). Summing the three contributions gives
\[
 C\big(r^2+R_1 r^{-3}+\rho r^{-1}R_1^{-4}\big)
 \lesssim \rho^{1/100},
\]
which proves~\eqref{launch:fork}. Extending the free children yields the same bound for a hit on a prefix, since the observation integral runs over the full interval.

If two ordinary pins instead lie on the same branch with no fixed pair beyond them, the two-translation argument above applies directly without any single-target hypothesis: choosing bad-time cutoff \(\rho^{1/100}\) in~\eqref{passage:eq:badtime} yields density bound \(O(\rho^{-8/100})\) and total cost \(O(\rho^{1/100}+\rho^{2-8/100})\) (including small-velocity exclusions), even when a parent segment and the opposite endpoint are held fixed.

\subsubsection{Using an incident very large weight}

Call an edge \emph{very large} here if its physical weight exceeds \(N^{1-\exph}\). Consider the short paths of Proposition~\ref{p:usecoarse} in the setting of Stage~I, and suppose first that a very large edge is incident to the path vertices. By the small-tree bound above, it is the unique hard (\(w>N^{7/10}\)) incident edge. We therefore use the rough comparison with tolerance \(N^{-1/10}\) and the pin diameter bounds of that proof; every launch parent on the path satisfies the second test of Section~\ref{launch:stops}, so separated-lag moving-target estimates follow from~\eqref{launch:vel} at \(p=\pc\). We verify the details case by case.

Suppose first that the terminal ordinary pin has an unforced child. Vary its time and velocity together while holding the parent comparison path and the opposite path fixed. A chord hit in~\eqref{eq:roughclose} at tolerance \(O(N^{-1/20})\) lies within \(o(\pc)\) even after accounting for the spatial translation, and the child lies in \(\Uin\) by the time-zero rough comparison. Because the pin is ordinary and no incident force depends on it, all other comparison variables remain fixed independently of this pin. We apply~\eqref{launch:vel} at separated lags and the local estimate at short lags down to \(\delta_0^3\), where \(\delta_0=N^{-1/3000}\). Negative launch times are discarded at cost \(\app N^{-1/10}\) or smaller after excluding \(|u|\le N^{-\ud}\): indeed, \(|a|\widehat q\lesssim\widehat r\lesssim N^{-1/5}\) and the pin velocity differs from the physical relative velocity by at most the bridge error (here and below, the negative-time bound refers to the remaining velocities, while purely local estimates may keep the original signed variables).

If the opposite path involves a hard pin outside the path under consideration, its time is fixed in the conditional integral and may lie near \(0\) or \(T\). For the Kepler comparison, set \(\sigma=(t_e)_+\). On each side with \(\sigma\pm H\in[0,T]\),~\eqref{eq:keplerside} bounds the impulse tail by \(CH\), whereas a shorter side lies entirely inside \([\sigma-H,\sigma+H]\); hence the criterion of Section~\ref{exception:application} applies (including for a negative pin after undoing the shear). More generally, the history restriction in Proposition~\ref{p:rough} suffices: at fixed parent and opposite comparison paths, take a longest admitting prefix as in Section~\ref{launch:stops}. The true opposite particle of that witness belongs to a test group by Proposition~\ref{p:bulk} and stays within \(O(N^{-1/10})\) of the fixed target throughout the prefix by~\eqref{eq:roughaccurate}, so its continuation from Section~\ref{exception:application} furnishes a single admissible target for every shorter completion at an extra radius cost \(o(\pc)\), while the same witness supplies the parent's launch test (equivalently, one bounds the integral along an increasing sequence of prefixes and passes to the limit). Throughout, the required hit of any completion occurs on its own prefix.

We now verify the short-lag and terminal-hit estimates, as well as the configuration in which a hard pin follows an ordinary pin; here \(\delta_0\) plays the role of \(\delta\).

\medskip
\noindent\emph{An ordinary terminal edge with an unforced child.}
We may assume that each branch carries at most one ordinary edge. Suppose an ordinary terminal edge \(j\) has a child with no incident hard edge, and put \(a=t_j\). At short lags \(|t-a|>\delta^3\), varying \(u_j\) in~\eqref{eq:hitcost} (keeping the time-zero phase restriction on the child, with incoming phase and opposite endpoint fixed) yields cost \(CL^C\eta/\delta^3\) by~\eqref{passage:eq:cap}. When \(|t-a|\le\delta^3\), bounded speeds and the small spatial translation imply the snapshot condition
\begin{equation}\label{passage:eq:snapshot}
 |Z_{\rm parent}(a)-Z_{\rm opposite}(a)|\le C\delta^3,
\end{equation}
in which both trajectories are independent of the terminal pin.

If only a hard pin remains on the path, then for \(Q\ge\delta=N^{-1/3000}\) the set of times where the fixed comparison pair lies within \(C\delta^3\) has length \(O(\delta^3/Q)\le O(\delta^2)\): indeed, pass to the longest admitting prefix (which fixes the hard pair before integrating the ordinary terminal time) and apply~\eqref{encounter:cellmass} or the cell profile to the true trajectories, enlarging the tolerance by the \(N^{-1/10}\) comparison error. Negative ordinary snapshot times in the strip of length \(\delta\) cost \(O(\delta)\) at bounded time density. Otherwise, the remaining path contains an ordinary pin \(k\). Varying \(u_k\) moves exactly one of the two phases in~\eqref{passage:eq:snapshot}; at fixed \(a\), phase stability across the bounded number of forced flights and translations gives a uniformly Lipschitz inverse on its image, so the region where the relative speed at \(a\) is at most \(\delta\) costs \(CL^C\delta^2\) by~\eqref{passage:eq:cap}. On the remaining region, fix \(u_k\) and vary \(a\). Since the relative velocity has total variation \(O(1)\) by the impulse and field bounds, we partition the time interval into \(O(1/\delta)\) subintervals on which it oscillates by at most \(\delta/2\). On any subinterval containing a relative speed exceeding \(\delta\), projection along that velocity increases at rate at least \(\delta/2\), so the time spent in the ball of radius \(C\delta^3\) is \(O(\delta^2)\) per subinterval, for a total cost of \(CL^C\delta\). Both steps use the product domination of pin times and velocities.

\medskip
\noindent\emph{The remaining order of two edges.}
If the path has two branches with at most one ordinary edge each, then at least one branch terminates in an ordinary edge with an unforced child (since the unique possible hard incident edge can affect at most one terminal child, and a branch consisting solely of a hard edge leaves the other branch ordinary). For a single branch, the only untreated configuration is
\[
 o\xrightarrow{\ j\ {\rm ordinary}\ } i
  \xrightarrow{\ e\ {\rm hard}\ } k,
\]
as a path across two ordinary edges was already covered. Here \(Z_o\) is fixed while both pins vary. Put \(a=t_j\), \(\sigma=t_e\), and let \(Y\) be the unforced flight launched from the phase of \(i\) at time \(a\); thus \(Y\) depends on \(u_j\) through an initial velocity translation and is independent of the hard pin.

On the incoming leg to \(\sigma\), omitting the pulse changes the position by \(O(H)\), since the tail outside the core has \(L^1\) norm at most \(CH\) and the bounded core impulse acts for time at most \(H\) before \(\sigma\) (by integrating the position equation twice and applying Gronwall's inequality). For \(|t-\sigma|\le\delta^3\), the hit therefore implies \(|Y(\sigma)-Z_o(\sigma)|\le C\delta^3\), and the snapshot argument above applies verbatim with \((\sigma,u_j)\) in place of \((a,u_k)\).

For \(|t-\sigma|>\delta^3\), split according to the signs \(s_1,s_2\in\{\pm 1\}\) of \(a-\sigma\) and \(t-\sigma\). Starting from the state of \(Y\) at time \(\sigma\), apply the velocity jump
\begin{equation}\label{passage:eq:jump}
 J=u_e+\int_\sigma^{\sigma+s_1 H} B_e(\tau)\dd\tau
        +\int_\sigma^{\sigma+s_2 H} B_e(\tau)\dd\tau
\end{equation}
and evolve under \(E\) alone to the observation time \(t\) (the sign of the first integral reflects integrating the parent force \(-B_e\) \emph{towards} \(\sigma\)). Compared with the trajectory of \(k\) on the specified side outside the core, this approximation has phase error \(O(H+\eta)\): the velocity primitive of the omitted acceleration after subtracting the two half-jumps is bounded on the two core intervals of length \(H\) and \(O(H)\) outside, so a second integration and Gronwall's inequality give the position error (including the omitted translation \(x_e\)), while one integration of the field difference gives the velocity error outside the core. The same argument covers a reversal at the hard pin.

If \(|J|\le\delta^6\), then~\eqref{passage:eq:hard} forces \(s_1\ne s_2\). Dropping the jump \(J\) at error \(O(\delta^6)\) produces a hit by \(Y\) at lag \(|t-a|\ge\delta\). Moreover, the time-zero phase of \(Y\) lies in \(\Uin\): if \(a<\sigma\), then \(Y\) stays within \(O(H)\) of the incoming phase of \(i\) at time \(0\) by the pulse tail bound, while if \(t<\sigma\), the phase of \(Y\) at \(t\) stays within \(O(H+\eta+\delta^6)\) of that of \(k\), which experiences only a tail impulse between \(0\) and \(t\); in either case, phase stability places the time-zero phase within \(O(N^{-1/10}+H+\eta+\delta^6)=o(s_N)\) of \(K_N\). Applying~\eqref{eq:hitcost} at short lags and the launch bound of Section~\ref{launch:stops} at separated lags handles this case.

\medskip
\noindent\emph{A large jump.}
When \(|J|>\delta^6\), we make no shooting assumption after the jump. First apply~\eqref{passage:eq:badtime} to \(D_{u_j}Y(\sigma)\) using the hard time density; the excluded set costs \(CL^C\delta\). On the good set at fixed \(\sigma\), summing over inverse charts bounds the position density of \(Y(\sigma)\) by \(CL^C\delta^{-7}\) as before, with \(Y'(\sigma)\) determined on each chart as a function of \(Y(\sigma)\).

Now average the hard pin over simultaneous rotations with normalized Haar measure. This fixes \(Y\), \(Z_o\), \(\sigma\), and \(r=|J|\), and sends \(J\) to the uniform law on the sphere of radius \(r\) (we retain here only the necessary hit of the approximating trajectory and rotation-invariant restrictions). Increase the radius by an independent uniform shift in \([0,\eta]\) along the rotated direction; by phase stability, every hit of the approximating trajectory persists at tolerance \(C'\eta\) for every such shift. The enlarged jump law has three-dimensional density bounded by
\[
 (4\pi r^2\eta)^{-1}\le C\delta^{-12}\eta^{-1},
\]
so after integrating over \(u_j\) and these two auxiliary variables, the post-jump phase density is at most \(CL^C\delta^{-19}\eta^{-1}\). Multiplying by the phase volume \(O(\eta^3)\) and the time mesh \(O(\eta^{-1})\) yields the upper bound
\[
 CL^C\delta^{-19}\eta^{-1}\cdot\eta^3\cdot\eta^{-1}
 = CL^C\delta^{131}
\]
(since \(\eta=\delta^{150}\)). Note that the jump and all perturbed speeds remain uniformly bounded, and the artificial radial shift is used solely for this upper volume bound.

\medskip
\noindent\emph{Integration order.}
The short-lag and rotational bounds are each at most \(CL^C\delta\) per path, while the separated-lag bounds use the integrated launch estimates of Section~\ref{launch:stops}. On a prescribed subtree, the short-path estimate is invoked only when the path avoids its edges, and no hard pin leaving \(o\) is varied in the large-jump argument. Every retained condition involves only path vertices, their incident forces, and the path pins, and is Borel by continuous dependence of the flows on initial phases and \(L^1\) forces (or by taking maxima on closed time intervals after the fixed sign splits). If two branches each carry one ordinary pin and one terminal child experiences a hard force, we integrate the ordinary terminal pin of the other branch while any exterior hard pin stays fixed (and the snapshot time bound applies to that fixed comparison on the admitting prefix).

Altogether, each short path saves at least \(N^{-\ud}\) (including logarithmic factors) before taking the fifth root in the packing estimate of Section~\ref{s:plain}. Because the maximal-prefix argument of Section~\ref{launch:stops} imposes a necessary restriction depending only on the fixed parent curve, it is compatible with the integration order for several vertex-disjoint paths below.

\subsubsection{When there is no such incident weight}

For a short path with no incident very large edge, we use a rough comparison that ignores \emph{all} incident forces at the path vertices except the smooth field \(E\) (uniformly on the whole tree, we retain prescribed forces only on very large edges). Repeating Step~2 of Proposition~\ref{p:usecoarse} gives the comparison error
\begin{equation}\label{launch:rough}
 \app R_0 N^{(1-\exph)/2}+N^{-1/10}
 = o(N^{-\exph/4}).
\end{equation}
In this comparison only the bounded set of strong neighbours per vertex enters the primitive error, and each retained prescribed force agrees on the two trajectories being compared at a vertex; hence smooth propagation incurs at most an exponential in the elapsed time, while a translation at a common time preserves the phase difference up to its representative error. The path variation bound~\ref{it:pathvar} of Section~\ref{s:pins} controls the product of these factors (adding at most \(2T\) for each of the boundedly many block crossings), without altering the root or pin coordinates. On the path we set \(\rho=N^{-\exph/4}\), with all edges ordinary for this comparison, so either the two-translation bound on a single branch or the two-branch estimate~\eqref{launch:fork} suffices (in the latter case, excluding two ordinary edges on one branch leaves precisely two edges from a fixed unforced common parent). In either case the branch choice and all exterior pins remain fixed in the original order, and negative parts of varied times are discarded as before with the small-velocity cutoff appropriate to \(\rho\) or \(N^{-\ud}\). This again yields a gain strictly stronger than \(N^{-\ud}\) before taking the fifth root.

To combine the two comparisons in a multiple-path bound, we keep whichever of the two short-path types (with or without an incident very large edge) occurs at least as often, choosing that subset using the discrete specifications of large physical weights before integration so that a single comparison applies uniformly to the entire tree. The full hard comparison remains in place for long paths and on the H\"older side controlling enlarged weak factors. On the ordinary-measure side of the packing argument in Section~\ref{s:plain}, passing from a block translation to an initial comparison phase uses whichever prescribed forces were retained (all held fixed during that triangular change of variables), and all selected short paths avoid marked endpoints. In the fixed-subtree assertion, the conditional rough phase at time zero is fixed as in Section~\ref{s:treecompare} (any hard edge incident to a specified vertex is internal by growth); in an unrestricted integral, passing from the original absolute phase to its rough time-zero value at fixed pins has unit Jacobian. Thus a single short path saves \(\app N^{-\ud}\), and among \(2r\) vertex-disjoint short paths at least \(r\) deliver this gain each (the discrete subset choices being absorbed into the combinatorial factor \(C^k\)). These are the short-path gains used in Proposition~\ref{p:usecoarse} and in Section~\ref{s:plain}, where weight ratios are controlled separately by Lemma~\ref{encounter:inflate}.

To integrate the \(2r\) vertex-disjoint short paths furnished by Lemma~\ref{l:pack}, order them by nonincreasing depth of their top vertex \(o\). If a vertex of an earlier path were an ancestor of a vertex on a later path, then by disjointness and connectedness the entire later path would lie in the strict descendant subtree of that earlier vertex, contradicting the depth ordering. Because varying a path pin alters only its child and descendants (and, for a hard pin, its parent and that parent's descendants), integrating an earlier path leaves all later tests fixed; the same ordering therefore accommodates the separated-lag launch bounds of Section~\ref{launch:stops}. Long paths are handled by~\eqref{passage:eq:badtime} and phase volume in Stages~II and~III below.

\medskip
\noindent\textbf{Stage II. A phase-space cut across four outward edges.}

Among any four consecutive outward edges, the matching property of hard edges leaves at least two consecutive ordinary translations in the list of ordinary edges, say \(e_1,e_2\). We apply the two-translation construction of Stage~I, retaining the child phase after \(e_2\) as an output variable rather than testing it for a hit. With all other pins fixed, the parent of \(e_2\) is independent of the time \(t_2\), so~\eqref{passage:eq:badtime} applies to \(M(t_2)\) at fixed \(t_1,u_1\) and spatial offsets. Declare the cut \emph{bad} if \(\smin(M(t_2))\le\delta\) or \(\min(|u_1|,|u_2|)<\delta\). By~\eqref{eq:roughdensity} and~\eqref{passage:eq:cap}, the product mass of bad cuts is at most \(C L^{2C_6}(\delta+\delta^2)\). This event is Borel because the trajectory and its linear variation depend continuously on initial phases, times, and \(L^1\) forces, and the forces are Borel functions of the hard pins.

On the complement (a \emph{good} cut), the Jacobian of the phase just after the second translation with respect to \((u_1,u_2)\) has block form \(\bigl(\begin{smallmatrix}M & 0\\ P & I\end{smallmatrix}\bigr)\), where \(P\) is the velocity variation of the parent's velocity with respect to \(u_1\). Undoing the final flow to time zero has unit determinant. On each of the \(O(\delta^{-3})\) velocity cubes of Stage~I, the output phase uniquely determines \(u_1\) from position and then \(u_2\) from velocity. Relative to time-zero phase volume, the two pin times, and the spatial measures \(\mu_{e_1},\mu_{e_2}\), the induced density is therefore bounded by
\begin{equation}\label{eq:transfercost}
 C L^{2C_6}\underbrace{\delta^{-3}}_{\text{cubes}}
 \;\cdot\;\underbrace{\delta^{-3}}_{\text{Jacobian}}\;\cdot\;
 \underbrace{\delta^{-2}}_{\text{velocities}}
 =C L^{2C_6}\delta^{-8} .
\end{equation}

\medskip
\noindent\textbf{Stage III. One or more long paths.}\par\nobreak\smallskip

\noindent\emph{Step 1: Reduction to the spanned subtree and placement of cuts.}
Let \(U\subseteq D\) be the subtree spanned by \(\{\mathrm{root},z,w\}\) in~\ref{it:roughone}, and by \(\{\mathrm{root}\}\cup\{z_i,w_i:i\in I_0\}\) in~\ref{it:roughmany}. By Fubini's theorem, we first freeze all hard pins together with all pins in \(D\setminus U\) (costing at most \(\prod_{e\notin U}\|\nu_e\|\le C_6^{|D\setminus U|}\)): this leaves all trajectories on \(U\) unchanged while turning any hard edge crossing between \(U\) and \(D\setminus U\) into a fixed integrable external force on \(U\). We place cuts inside \(U\) as follows:
\begin{itemize}
 \item For a single chord path with at least eight exterior edges in~\ref{it:roughone}, split \(P_D(z,w)\) at the lowest common ancestor \(v_0\) of \(z\) and \(w\) into two outward branches. Since the fixed subtree contains the root, its vertices form a prefix of each branch, so at least one branch contains at least four exterior edges; taking the \emph{last four edges} of that branch gives four consecutive outward edges strictly below \(v_0\) whose interior vertices avoid the opposite branch and thus have degree \(2\) in \(U\). Place one cut on these four edges and designate the chord endpoint on its child side.
 \item For many chords in Lemma~\ref{l:pack}\ref{it:long} with \(n=2r\) in~\ref{it:roughmany}, select \(2r\) of the light balls and designate their centres \(z_i\). Inside each selected ball, place a cut on every length-four path of its degree-two band. Because all vertices of such a path have degree \(2\) in \(U\) and the root lies outside the ball, every band path is monotone in root-depth: the unique band path meeting the geodesic from \(z_i\) to the root runs towards the root as distance from \(z_i\) increases, while the remaining paths run away from it. Orienting each band path away from the root (reversing that unique geodesic path) produces one group of between \(1\) and \(5\) outward cuts for each designated endpoint.
\end{itemize}
By the pigeonhole principle, at least half of these groups either each contain at least one bad cut, or consist solely of good cuts. Fix a subset \(J\) of \(j\) groups of one type (relabelling so that \(J=\{1,\ldots,j\}\)), with \(j\ge 1\) for a single chord and \(j\ge r\) for many chords.

\medskip
\noindent\emph{Step 2: The bad-cut case.}
Retain one bad-cut restriction per selected group and discard all other tests. Ordering these vertex-disjoint outward cuts by nonincreasing root-depth of their entry vertex ensures that no earlier cut is an ancestor of a later cut, so upstream phases stay fixed as each cut is integrated. This gives the upper bound
\[
 C^k (L^{2C_6}\delta)^j.
\]

\medskip
\noindent\emph{Step 3: The good-cut case.}
Retain the \(j\) close-encounter conditions~\eqref{eq:roughclose} at the designated endpoints, and apply the change-of-variables bound~\eqref{eq:transfercost} in deepest-first order, uniformly in the upstream phases. Because every intervening vertex discarded inside a cut segment has degree \(2\) in \(U\) and cannot be any designated centre \(z_i\) or opposite endpoint \(w_i\) (as \(b_i\ge 2\), \(\dist_D(z_i,z_{i'})>64\), \(\dist_D(z_i,w_{i'})>32\), or \(\dist_D(z,w)\ge 8\) in~\ref{it:roughone}), dropping the trajectory restrictions on these intervening vertices and promoting the child of \(e_2\) to a new independent root with its time-zero phase leaves the trajectories of all retained vertices in \(U\) unchanged. By the uniform phase bound, each cut pushforward is supported in the bounded set \(\mathcal Q=\{|Z|+|P|\le C_6\}\), which has finite phase volume \(|\mathcal Q|<\infty\). Moreover, every designated endpoint \(z_i\) lies in its own detached component containing neither any other \(z_{i'}\) nor any opposite endpoint \(w_{i'}\) (\(i'\in J\)), since every path exiting \(B_U(z_i,b_i)\) crosses a cut and \(\dist_D(w_{i'},z_i)>32\) for all \(i,i'\) (while for a single chord, the single cut separates \(z\) and \(w\)).

Holding all other components, pins, and opposite trajectories \(Z_{w_1},\ldots,Z_{w_j}\) fixed, the map sending each designated detached component's new root phase to the phase \((Z_{z_i}(t_m),P_{z_i}(t_m))\) at any fixed time \(t_m\) is a composition of Hamiltonian flows and phase translations, hence injective with Jacobian determinant \(1\). Cover \([0,T]\) by the grid times \(t_m=m\eta\) (\(0\le m\le\lfloor T/\eta\rfloor\)). Under the uniform speed bound \(|P|\le C_6\), if~\eqref{eq:roughclose} holds at some \(t\in[0,T]\), choosing \(t_m\le t<t_m+\eta\) gives
\[
 |Z_{z_i}(t_m)-Z_{w_i}(t_m)|
 \le |Z_{z_i}(t)-Z_{w_i}(t)| + 2C_6(t-t_m)
 \le 3C_6\eta,
 \qquad
 |P_{z_i}(t_m)|\le C_6.
\]
By volume preservation at time \(t_m\), the preimage of \(B(Z_{w_i}(t_m),3C_6\eta)\times B(0,C_6)\) has phase-space volume \(O(\eta^3)\). Summing over the \(\lfloor T/\eta\rfloor+1=O(\eta^{-1})\) grid times yields
\[
 \sum_{m=0}^{\lfloor T/\eta\rfloor} O(\eta^3) \le C\eta^2.
\]
Each of the at most \(4j\) non-designated new roots contributes at most the finite volume \(|\mathcal Q|\). Since each group contains at most \(5\) cuts, integrating the \(j\) independent designated root phases simultaneously bounds the good-cut case by
\[
 C^k\big((L^{2C_6}\delta^{-8})^5\eta^2\big)^j
 = C^k\big(L^{10C_6}\delta^{-40}\eta^2\big)^j.
\]
Because \(\eta=\delta^{150}\), both the bad-cut and good-cut bounds are at most \(C^k\delta^{j/2}\). Summing over all combinatorial choices and integrating the unused pin masses incurs at most another factor \(C^k\), proving both~\ref{it:roughone} and~\ref{it:roughmany}.
\end{proof}

\section{Graph weights, ranks and the choice of a forest}\label{sec:part2}

In this section we develop the weighted-graph machinery that reduces the many-particle interaction sums to spanning-forest coordinates. Section~\ref{s:weightedgraphs} establishes two general finite-graph results: Theorem~\ref{thm:rank} propagates decay from an initial band of ranks via exact covers and discrete Loomis--Whitney projections, while Theorem~\ref{thm:extract} selects subgraphs with controlled extension weights and lower bounds on cyclic edges. In Section~\ref{s:pressure} we specialize these estimates to the particle system by introducing the stamp-variation penalty \(u(H)\), the cycle-capping factor \(b(H)\), the tail bound (Lemma~\ref{l:tails}), and the rank threshold propagation (Proposition~\ref{p:terminal}). Section~\ref{s:dominant} deduces small-tree, arm, and boundary-edge bounds from the resulting selection law (Proposition~\ref{p:selection}). Section~\ref{s:sync} introduces the cycle-span tests and relates the capping factor \(b(D)\) to successive time gaps (Lemmas~\ref{l:span} and~\ref{l:lags}). Finally, Section~\ref{s:reduce} enlarges a specified stopping-test seed (Lemma~\ref{l:grow}) and extracts a rooted spanning forest together with a restored spanning tree (Proposition~\ref{p:reduce}).

\subsection{Two theorems on weighted graphs}\label{s:weightedgraphs}

We begin with two general estimates on finite weighted graphs. Theorem~\ref{thm:rank} propagates decay from an initial band of ranks by exact covers and projection inequalities (cf.~\cite{mt}), while Theorem~\ref{thm:extract} selects graphs with controlled extension weights, optionally containing a prescribed subgraph.

\paragraph{Graphs and weights.}
Consider an arbitrary finite simple ambient graph equipped with a finite set of possible \emph{stamps} on each edge (an auxiliary label; for ordinary graphs, a single choice per edge suffices). Fix a distinguished subset \(\mathcal F\) of ambient edges. For any nonempty connected subgraph \(H\) with stamped edges, we define its edge count, its \emph{rank}, and the total weight at rank \(j\) by
\begin{equation}\label{eq:abstractrank}
 k(H)=|E(H)|,\qquad g(H)=k(H)-|V(H)|+1+|E(H)\cap\mathcal F|,\qquad
 \mathsf Z_j=\sum_{g(H)=j}\mathsf W(H)\,.
\end{equation}
Here \(\mathsf W\) is any nonnegative weight function, and each connected stamped subgraph is counted once, including single vertices. Subgraphs always inherit the stamps of their edges. We refer to \(g(H)\) as the \emph{rank} of \(H\) and to \(k(H)-|V(H)|+1\) as its \emph{cycle rank}; setting \(\mathcal F=\varnothing\) recovers the usual cycle rank throughout.

\paragraph{Rank bounds.}
Let \(H\) be a connected graph with at least one edge. An \emph{exact \(p\)-fold cover} of \(H\) is a list of connected subgraphs \(J_i\subseteq H\), each having at least one edge, such that every edge of \(H\) belongs to exactly \(p\) of the subgraphs \(J_i\). For a weight \(Q\), we consider the submultiplicativity condition over all exact covers with \(p\ge 1\):
\begin{equation}\label{eq:exactcover}
 Q(H)^p\le\prod_i Q(J_i)\,.
\end{equation}
Observe that products of edge weights satisfy~\eqref{eq:exactcover} with equality. Moreover, one may multiply such a product by a penalty factor \(e^{-F(H)}\) whenever, for each \(H\), there exist nonnegative numbers \(a_e\ge 0\) on its edges such that
\begin{equation}\label{eq:allocation}
 F(H)=\sum_{e\in H}a_e,\qquad F(J)\le\sum_{e\in J}a_e\quad(J\subseteq H)\,.
\end{equation}
Indeed, summing the second inequality over the cover counts each \(a_e\) exactly \(p\) times. Clearly one may add several such penalties, and one may also set \(Q=0\) above a size cutoff, since the class of graphs below the cutoff is closed under taking subgraphs.

\pdfbookmark[2]{Theorem B. Propagation of rank bounds}{bookmarkB}
\begin{theorem}[Propagation of bounds for weighted graph sums]\label{thm:rank}
Fix integers \(K\ge 1\) and \(R\ge 5K\), and let \(D\ge 1\) and \(\lambda_0\ge 0\). Assume that \(Q(H)=e^{\lambda_0 k(H)^2}\mathsf W(H)\) satisfies~\eqref{eq:exactcover}, and that either \(\lambda_0\ge 1/D\) or \(\mathsf W(H)=0\) whenever \(k(H)>D\).

Then there exist constants \(C_R<\infty\) and \(\eta_R>0\), depending only on \(R\), with the following property. Let \(\phi_j>0\) for \(K\le j\le R\) be a sequence such that \(\phi_j\) is nondecreasing and \(\phi_j/j^{1/3}\) is nonincreasing. If \(\phi_K\ge C_R\log(2+D)\), then
\begin{equation}\label{eq:propagate}
 \mathsf Z_j\le e^{-\phi_j}\quad(K\le j<5K)
 \quad\Longrightarrow\quad
 \mathsf Z_g\le e^{-(1+\eta_R)\phi_g}\quad(5K\le g\le R)\,.
\end{equation}
\end{theorem}

As an illustration, suppose that \(\log(2+D)=o(\log N)\) and that \(\mathsf Z_j\le N^{-a}\) for \(K\le j<5K\) and some fixed \(a>0\). Choosing \(\phi_j=a(j/(5K))^{1/3}\log N\), Theorem~\ref{thm:rank} yields
\begin{equation}\label{eq:cuberank}
 \mathsf Z_g\le N^{-a(g/(5K))^{1/3}}\qquad(5K\le g\le R)
\end{equation}
for any fixed \(R\) and all sufficiently large \(N\). Note that estimates below rank \(K\) play no role, and the ambient graph, edge weights, and stamp sets may all vary with \(N\).

\begin{proof}[Proof of Theorem~\ref{thm:rank}]
We proceed by induction on \(5K\le g\le R\), assuming \(\mathsf Z_j\le e^{-\phi_j}\) for all \(K\le j<g\). Consider a connected graph \(H\) of rank \(g\) with \(\mathsf W(H)>0\). Its \emph{blocks} \(B_1,\ldots,B_q\) are the connected components remaining after deleting all bridges of \(H\), so that
\[
 \sum_{a=1}^q g(B_a) + |\{\text{bridges of }H\}\cap\mathcal F| = g
\]
(see Figure~\ref{fig:blockcut}). In both cases below, we deterministically partition the stamped edges of \(H\) into \(p+1\) nonempty sets \(X_i\) such that deleting any single \(X_i\) leaves a connected graph \(J_i\) of rank \(j_i\in[K,g-1]\). Summing via the projections that forget one coordinate reduces the induction step to checking the single deficit inequality
\[
 \sum_i\left[1-(j_i/g)^{1/3}\right]<1,
\]
which ensures that the remaining ranks supply strictly more than \(p\) times the target exponent.

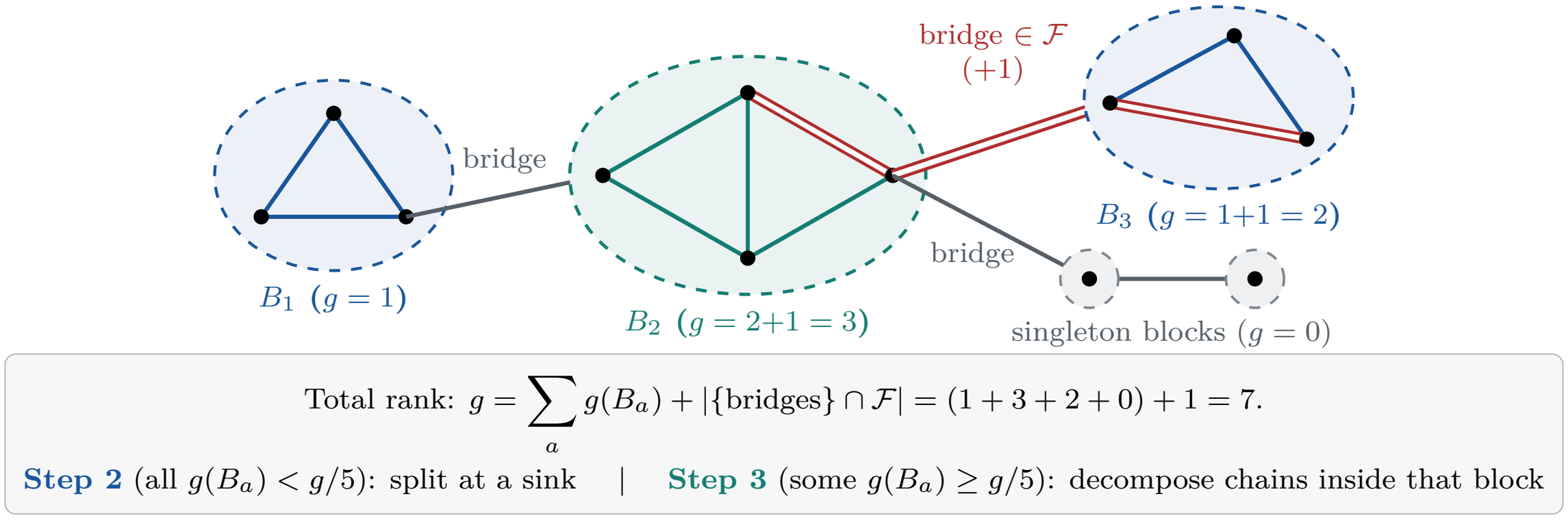
\begin{figure}[htbp]
\centering
\begin{tikzpicture}[>=Stealth, font=\footnotesize]
  \draw[figblue, fill=figblue!8, line width=0.8pt, dashed] (-4.45,0.45) ellipse (1.15cm and 0.92cm);
  \coordinate (b1a) at (-5.15,0.05);
  \coordinate (b1b) at (-4.45,1.05);
  \coordinate (b1c) at (-3.75,0.05);
  \draw[figblue, line width=1.15pt] (b1a) -- (b1b) -- (b1c) -- (b1a);
  \foreach \p in {b1a,b1b,b1c}{\fill[black] (\p) circle (2.1pt);}
  \node[figblue, font=\scriptsize\bfseries] at (-4.45,-0.75) {$B_1$ ($g=1$)};

  \coordinate (b2l) at (-1.85,0.45);
  \draw[figgray!90!black, line width=1.15pt] (b1c) -- node[above=2pt, font=\scriptsize, text=figgray!90!black] {bridge} (b2l);

  \draw[figteal, fill=figteal!9, line width=0.9pt, dashed] (-0.45,0.45) ellipse (1.72cm and 1.15cm);
  \coordinate (b2t) at (-0.45,1.25);
  \coordinate (b2r) at (0.95,0.45);
  \coordinate (b2b) at (-0.45,-0.35);
  \draw[figteal, line width=1.15pt] (b2l) -- (b2t) -- (b2r) -- (b2b) -- (b2l);
  \draw[figteal, line width=1.1pt] (b2t) -- (b2b);
  \draw[figred, double, line width=0.85pt, double distance=1.4pt] (b2t) -- (b2r);
  \foreach \p in {b2l,b2t,b2r,b2b}{\fill[black] (\p) circle (2.1pt);}
  \node[figteal, font=\scriptsize\bfseries] at (-0.45,-0.98) {$B_2$ ($g=2{+}1=3$)};

  \coordinate (b3l) at (3.05,1.15);
  \draw[figred, double, line width=0.9pt, double distance=1.5pt] (b2r) -- (b3l);

  \draw[figblue, fill=figblue!8, line width=0.8pt, dashed] (4.10,1.20) ellipse (1.30cm and 0.88cm);
  \node[figred, font=\scriptsize, align=center] at (1.92,1.62) {bridge $\in\mathcal F$\\ ($+1$)};
  \coordinate (b3t) at (4.25,1.80);
  \coordinate (b3r) at (4.95,0.80);
  \draw[figblue, line width=1.15pt] (b3l) -- (b3t) -- (b3r);
  \draw[figred, double, line width=0.85pt, double distance=1.4pt] (b3l) -- (b3r);
  \foreach \p in {b3l,b3t,b3r}{\fill[black] (\p) circle (2.1pt);}
  \node[figblue, font=\scriptsize\bfseries] at (4.10,0.05) {$B_3$ ($g=1{+}1=2$)};

  \coordinate (b4) at (2.85,-0.55);
  \coordinate (b5) at (4.45,-0.55);
  \draw[figgray!90!black, line width=1.15pt] (b2r) -- (b4) -- (b5);
  \node[figgray!90!black, font=\scriptsize] at (1.72,-0.32) {bridge};
  \draw[figgray!80, fill=figgray!10, line width=0.7pt, dashed] (b4) circle (0.28cm);
  \draw[figgray!80, fill=figgray!10, line width=0.7pt, dashed] (b5) circle (0.28cm);
  \fill[black] (b4) circle (2.1pt);
  \fill[black] (b5) circle (2.1pt);
  \node[figgray!90!black, font=\scriptsize] at (3.65,-1.08) {singleton blocks ($g=0$)};

  \node[draw=figgray!45, fill=figgray!5, rounded corners=3pt, inner sep=5pt, font=\scriptsize, align=center] at (-0.1,-2.05) {%
    Total rank: $\displaystyle g = \sum_{a} g(B_a) + |\{\text{bridges}\}\cap\mathcal F| = (1+3+2+0)+1 = 7$.\\[2pt]
    \textcolor{figblue}{\textbf{Step 2}} (all $g(B_a)<g/5$): split at a sink \quad $\vert$ \quad
    \textcolor{figteal}{\textbf{Step 3}} (some $g(B_a)\ge g/5$): decompose chains inside that block
  };
\end{tikzpicture}
\caption{Block--bridge skeleton of a connected graph~$H$ in Theorem~\ref{thm:rank}. Deleting all bridges (solid gray lines and double crimson lines for bridges in~$\mathcal F$) partitions~$H$ into $2$-edge-connected (bridgeless) blocks~$B_a$ (dashed ovals, including singletons) arranged in a tree. The total rank~$g$ is the sum of the block ranks plus the number of distinguished bridges.}
\label{fig:blockcut}
\end{figure}
\medskip
\noindent\emph{Step 1. Splitting a tree.}
Suppose the branches of a finite tree carry nonnegative masses \(m(v\to w)\) summing to at least \(4t\) at each vertex \(v\), with opposite masses on every edge satisfying \(m(v\to w)+m(w\to v)\le 6t\), where \(t>0\). Direct an edge from \(v\) to \(w\) whenever \(m(v\to w)>3t\). Because no two arrows can oppose each other on the same edge, this partial orientation on a finite tree admits a sink \(v\), at which every branch has mass at most \(3t\). We may then partition the branches at \(v\) into two groups of mass at least \(t\) each: take a single branch of mass at least \(t\) if one exists, and otherwise accumulate branches until their sum first reaches \(t\). In either case the first group has mass in \([t,3t]\), leaving at least \(t\) in the complement.

\medskip
\noindent\emph{Step 2. Small blocks.}
Assume first that every block of \(H\) has rank strictly below \(t=g/5\). Fix a spanning tree of \(H\), and for each tree edge \(vw\) define \(m(v\to w)\) to be the rank of the induced subgraph of \(H\) on the \(w\)-side of the cut \(vw\) together with the edge \(vw\). Every block is spanned internally by the tree (since no path can leave and re-enter a block across bridges), so the branches at \(v\) contain every block other than the block of \(v\) and all distinguished bridges, giving total branch mass at least \(g-t=4t\). Opposite branches intersect solely in the edge \(vw\) and its endpoints; removing the duplicate copy loses at most one unit of rank (when \(vw\in\mathcal F\)), so their sum is at most \(g+1\le 6t\) (as \(t=g/5\ge K\ge 1\)).

Grouping the branches at the sink via Step~1, take in each group the union of its induced branches, whose ranks add since they meet only at the sink, and assign each remaining edge of \(H\) to a part containing one of its endpoints, adjoining the other endpoint if needed (Figure~\ref{fig:treesplit}). The resulting two parts are connected and share the sink. By monotonicity each has rank at least \(t\), and their ranks sum to at most \(g\) by the vertex count in~\eqref{eq:abstractrank}. Taking these two parts as our coordinates gives \(p=1\) and \(K\le t\le j_i\le g-t\).

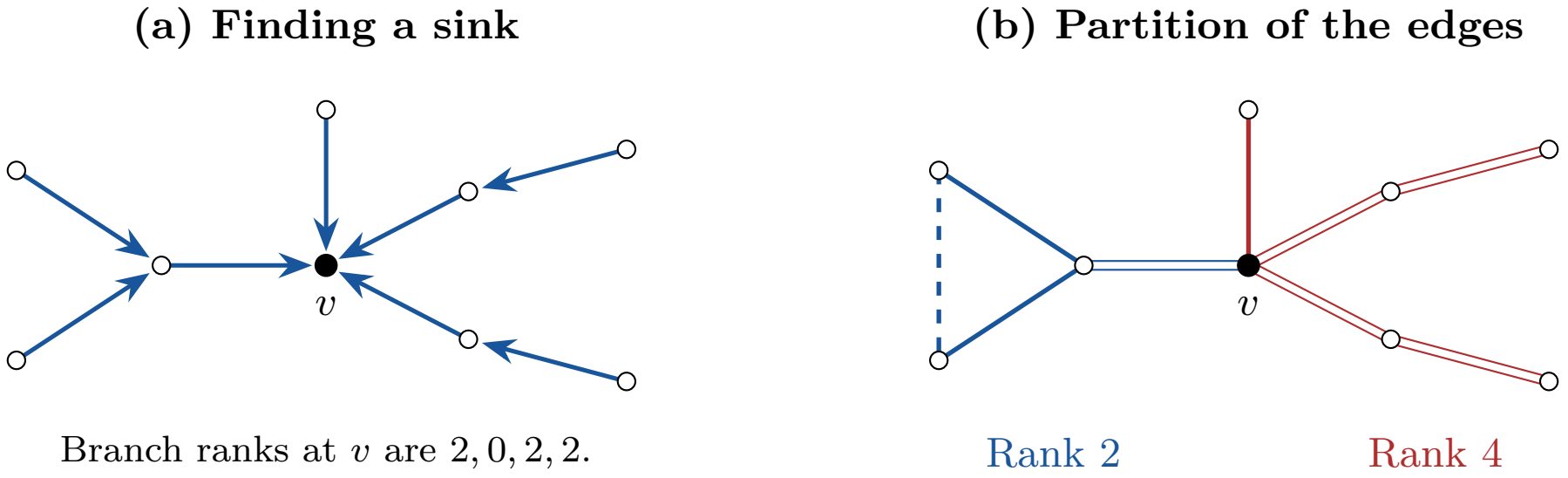
\begin{figure}[htbp]
\centering
\begin{tikzpicture}[>=Stealth,font=\footnotesize]
  \foreach \offset in {0,7}{
    \begin{scope}[xshift=\offset cm]
    \coordinate (v) at (0,0);
    \coordinate (l) at (-1.25,0);
    \coordinate (a) at (-2.35,0.72);
    \coordinate (b) at (-2.35,-0.72);
    \coordinate (t) at (0,1.18);
    \coordinate (r) at (1.08,0.56);
    \coordinate (s) at (2.28,0.88);
    \coordinate (u) at (1.08,-0.56);
    \coordinate (w) at (2.28,-0.88);
    \ifnum\offset=0
      \node[font=\footnotesize\bfseries] at (0,1.8) {(a) Finding a sink};
      \foreach \i/\j in {a/l,b/l,l/v,t/v,s/r,r/v,u/v,w/u}
        \draw[figblue,line width=0.95pt,->,shorten >=3pt] (\i)--(\j);
      \node[font=\scriptsize] at (0,-1.42) {Branch ranks at $v$ are $2,0,2,2$.};
    \else
      \node[font=\footnotesize\bfseries] at (0,1.8) {(b) Partition of the edges};
      \draw[figblue,line width=1pt] (a)--(l)--(b);
      \draw[figblue,dashed,line width=1pt] (a)--(b);
      \draw[figblue,double,double distance=1.5pt] (l)--(v);
      \draw[figred,line width=1pt] (v)--(t);
      \draw[figred,double,double distance=1.5pt] (s)--(r)--(v)--(u)--(w);
      \node[figblue] at (-1.48,-1.42) {Rank $2$};
      \node[figred] at (1.42,-1.42) {Rank $4$};
    \fi
    \foreach \i in {a,b,l,r,s,t,u,w}\draw[fill=white] (\i) circle (1.9pt);
    \fill (v) circle (2.5pt);
    \node[below=3pt] at (v) {$v$};
    \end{scope}
  }
\end{tikzpicture}
\caption{Tree splitting in Steps~1--2 of Theorem~\ref{thm:rank}. The graph in (b) has five distinguished bridges (double lines) and one cycle, so~$g=6$ and~$t=6/5$. Delete the dashed edge to obtain the spanning tree in (a). Branch ranks use the induced graphs in (b). Every arrow points to a branch of rank above~$3t$. At the sink~$v$ the left branch alone gives the first part.}
\label{fig:treesplit}
\end{figure}

\medskip
\noindent\emph{Step 3. A large block.}
Otherwise, \(H\) contains a block \(B\) of rank \(h=r+f\ge g/5\), where \(r\) is its cycle rank and \(f\) is the number of distinguished edges in \(B\). Since \(h\ge 1\), \(B\) is bridgeless with minimum degree at least two and \(r\ge 1\). Each exterior branch attaches to \(B\) by a bridge at a single vertex (counting the bridge as part of the branch), and their ranks sum to \(g-h\).

Mark all vertices of degree greater than two in \(B\), all endpoints of distinguished edges of \(B\), and all attachment vertices of positive-rank exterior branches. Since the degree excess in \(B\) sums to \(2r-2\), the mark set \(M\) satisfies \(|M|\le (2r-2)+2f+(g-h)=g+h-2\), which continues to hold if we adjoin vertices of \(B\) to ensure \(|M|\ge 2\). Suppressing all unmarked vertices of \(B\) produces a connected multigraph (possibly with loops) with one edge per chain and the same cycle rank \(r\); hence the number \(d\) of chains obeys
\[
 2\le d=|M|+r-1,\qquad d+f\le g+2h-3 .
\]
Because \(B\) is bridgeless, every chain lies on a cycle of this suppressed multigraph, and every distinguished edge of \(B\) forms a chain by itself.

For \(1\le i\le d\), let \(X_i\) consist of chain \(i\) together with all exterior (rank-zero) trees attached at its interior vertices. Collect all exterior branches attached at vertices of \(M\) into \(X_0\) if \(h<g\), and include them in \(X_1\) otherwise. Thus \(\beta=\ind_{\{h<g\}}\) indicates whether \(X_0\) is present, and \(p=d-1+\beta\). Deleting any chain \(X_i\) leaves the suppressed multigraph connected with all marks retained, reducing the cycle rank by one and deleting one distinguished edge if the chain belongs to \(\mathcal F\) (all trees removed with \(X_i\) have rank zero). Consequently, the deletion ranks \(j_i\) are
\[
 \underbrace{h}_{\text{if }\beta=1},\qquad
 \underbrace{g-1,\ldots,g-1}_{d-f},\qquad
 \underbrace{g-2,\ldots,g-2}_{f},
\]
as illustrated in Figure~\ref{fig:blockchain}, and every occurring rank lies in \([K,g-1]\).

\begin{figure}[htbp]
\centering
\begin{tikzpicture}[>=Stealth, font=\footnotesize]
\begin{scope}[xshift=0cm]
  \node[font=\footnotesize\bfseries] at (0,2.48) {(a) Decomposing $H$};
  \coordinate (a) at (-1.85,0);
  \coordinate (b) at (0,1.05);
  \coordinate (c) at (1.85,0);
  \coordinate (d) at (0,-1.05);
  \coordinate (m1) at (-0.92,0.53);
  \coordinate (t1) at (-1.45,1.25);
  \coordinate (t2) at (-0.90,1.65);
  \coordinate (t3) at (-2.05,1.45);
  \coordinate (u) at (0,-1.72);
  \coordinate (v) at (-0.68,-2.48);
  \coordinate (w) at (0.68,-2.48);

  \draw[figblue, line width=1.15pt] (a) -- (m1) -- (b);
  \draw[figblue, line width=1.0pt] (m1) -- (t1) -- (t2) (t1) -- (t3);
  \node[figblue, font=\scriptsize, above left=0pt and 2pt] at (-1.22,0.22) {$X_1$};
  \node[figblue, font=\scriptsize, align=center] at (-1.95,1.88) {rank-$0$ tree\\ in $X_1$};

  \draw[figred, double, line width=0.85pt, double distance=1.4pt] (b) -- node[above right=1pt, font=\scriptsize] {$X_2$} (c);
  \draw[figgray!90!black, line width=1.05pt] (a) -- node[above=1pt, font=\scriptsize] {$X_3$} (c);
  \draw[figgray!90!black, line width=1.05pt] (a) -- node[below left=1pt, font=\scriptsize] {$X_4$} (d) -- node[below right=1pt, font=\scriptsize] {$X_5$} (c);
  \draw[figteal, line width=1.05pt] (d) -- node[right=2pt, font=\scriptsize] {$X_0$} (u) -- (v) (u) -- (w);
  \draw[figteal, double, line width=0.85pt, double distance=1.4pt] (v) -- (w);

  \foreach \p in {a,b,c,d}{\fill[black] (\p) circle (2.5pt);}
  \foreach \p in {m1,t1,t2,t3}{\draw[figblue, fill=white, line width=0.8pt] (\p) circle (1.9pt);}
  \foreach \p in {u,v,w}{\draw[figteal, fill=white, line width=0.8pt] (\p) circle (1.9pt);}
\end{scope}

\begin{scope}[xshift=7.0cm]
  \node[font=\footnotesize\bfseries] at (0,2.48) {(b) Recovery from $J_3$};
  \coordinate (a) at (-1.85,0);
  \coordinate (b) at (0,1.05);
  \coordinate (c) at (1.85,0);
  \coordinate (d) at (0,-1.05);
  \coordinate (m1) at (-0.92,0.53);
  \coordinate (t1) at (-1.45,1.25);
  \coordinate (t2) at (-0.90,1.65);
  \coordinate (t3) at (-2.05,1.45);
  \coordinate (u) at (0,-1.72);
  \coordinate (v) at (-0.68,-2.48);
  \coordinate (w) at (0.68,-2.48);

  \draw[figgray!45, dotted, line width=0.9pt] (a) -- node[above=0pt, font=\scriptsize, text=figgray!70] {$X_3$ deleted} (c);

  \draw[figblue, line width=2.3pt] (a) -- node[above left=1pt, font=\scriptsize] {$\ell{=}1$} (m1);
  \draw[figblue, line width=1.05pt] (m1) -- (b);
  \draw[figblue, line width=1.0pt] (m1) -- (t1) -- (t2) (t1) -- (t3);
  \draw[figred, double, line width=1.0pt, double distance=1.4pt] (b) -- node[above right=1pt, font=\scriptsize] {$\ell{=}2$} (c);
  \draw[figgray!90!black, line width=2.0pt] (a) -- node[below left=1pt, font=\scriptsize] {$\ell{=}4$} (d);
  \draw[figgray!90!black, line width=2.0pt] (d) -- node[below right=1pt, font=\scriptsize] {$\ell{=}5$} (c);
  \draw[figteal, line width=1.05pt] (d) -- node[right=2pt, font=\scriptsize] {rem.\ $X_0$} (u) -- (v) (u) -- (w);
  \draw[figteal, double, line width=0.85pt, double distance=1.4pt] (v) -- (w);

  \foreach \p in {a,b,c,d}{\fill[black] (\p) circle (2.5pt);}
  \foreach \p in {m1,t1,t2,t3}{\draw[figblue, fill=white, line width=0.8pt] (\p) circle (1.9pt);}
  \foreach \p in {u,v,w}{\draw[figteal, fill=white, line width=0.8pt] (\p) circle (1.9pt);}

  \node[font=\scriptsize, align=center, text=black!80] at (-1.78,2.03) {joins outside $M$\\ recover all of $X_1$};
\end{scope}
\end{tikzpicture}
\caption{Chain decomposition and coordinate recovery in Steps~3--4 of Theorem~\ref{thm:rank} ($g=5$, $h=3$, $d=5$). Filled dots are marks~$M$, hollow dots are unmarked vertices, and double lines are distinguished edges. \textup{(a)}~An interior unmarked vertex on~$X_1$ may carry a rank-$0$ exterior tree (included in~$X_1$), while the ordinary bridge and rank-two triangle attached at a mark form~$X_0$. \textup{(b)}~In~$J_3=H\setminus X_3$, recording~$M$ and one labelled edge (thick) per retained chain~$\ell\ne 0$ recovers each~$E(X_\ell)$ as an equivalence class of joins at hollow vertices, leaving~$E(X_0)$ as the remainder.}
\label{fig:blockchain}
\end{figure}
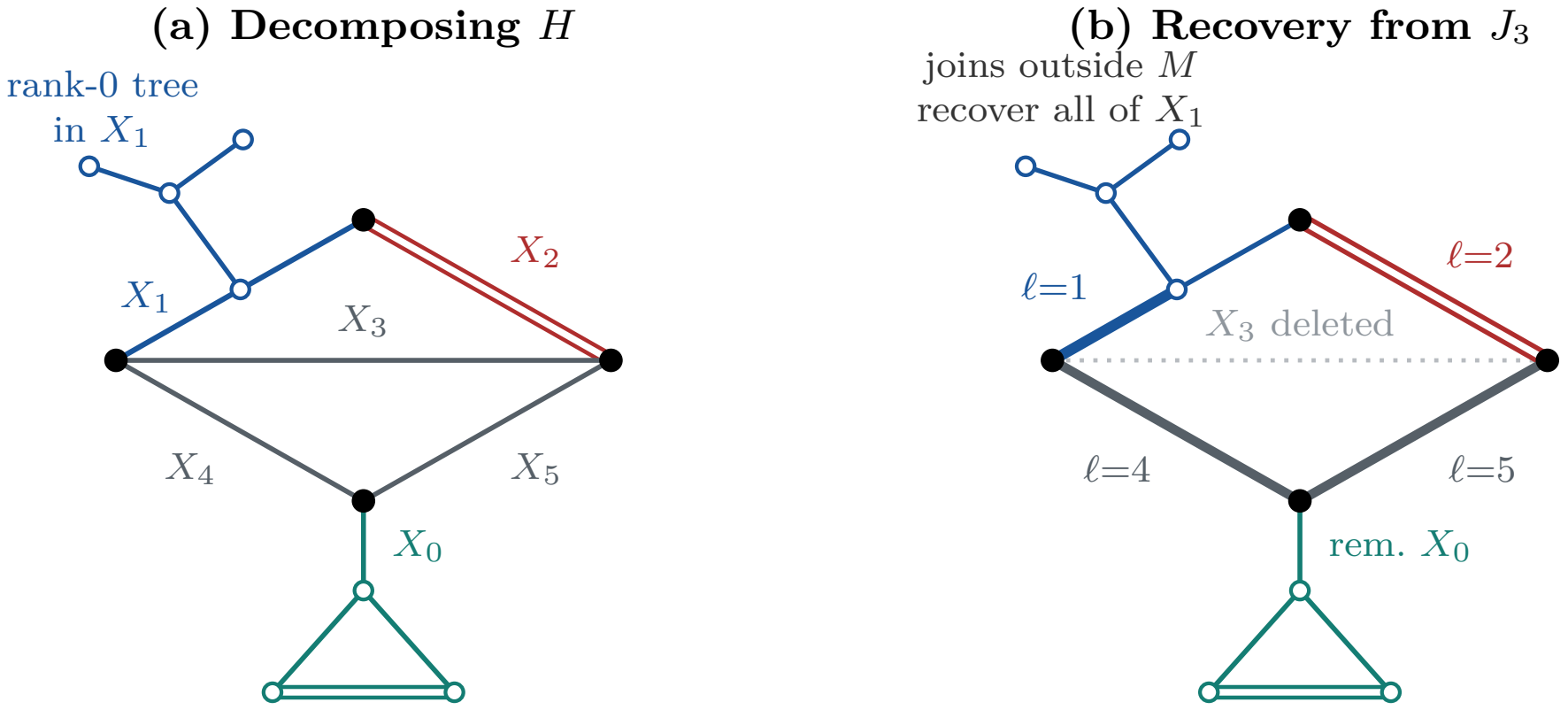

\medskip
\noindent\emph{Step 4. Summing over projections.}
Partition the graphs \(H\) into classes determined by which case occurs, the ordered list of deletion ranks, and (in Step~3) the data \(h,d,f\) and the indices of distinguished chains; there are \(O_R(1)\) such classes. Within a fixed class, set \(k=k(H)\), \(x_i=|X_i|\), and \(k_i=k(J_i)=k-x_i\ge 1\). Since each edge of \(H\) survives exactly \(p\) deletions, we have
\[
 pk^2-\sum_i k_i^2=\sum_i x_i k_i\ge k=p^{-1}\sum_i k_i ,
\]
so the exact-cover condition~\eqref{eq:exactcover} for \(Q(H)=e^{\lambda_0 k^2}\mathsf W(H)\) yields
\begin{equation}\label{eq:logdeletion}
 \mathsf W(H)^p\le\prod_i \left(e^{-\lambda_0 k(J_i)/p}\mathsf W(J_i)\right).
\end{equation}

We next bound the number of projected tuples mapping to a given stamped graph \(J_i\). In Step~2, the tuple is uniquely determined by \(J_i\). In Step~3, set \(a=1-\beta\) so that \(X_a\) carries the exterior branches at \(M\), and record the vertex set \(M\) together with one labelled edge from each retained chain other than \(a\). The equivalence relation \(\sim\) generated by joining edges at vertices outside \(M\) recovers the entire coordinate \(X_\ell\) from its recorded edge (including any attached interior trees), since no join can cross to another chain through an unmarked degree-two vertex of \(B\); the remaining edges form \(X_a\) whenever it is retained (Figure~\ref{fig:blockchain}(b)). Because all marks survive in \(J_i\), the bounds \(|V(J_i)|\le k_i+1\), \(|M|\le 2R\), and \(d\le 3R\) restrict the number of records to at most \((2R+1)(1+k_i)^{5R}\).

Define \(F_i\) to equal the \(i\)-th factor in~\eqref{eq:logdeletion} on valid projections and zero elsewhere. Whether \(k_i\le D\) on the support or \(\lambda_0\ge 1/D\) (in which case \(e^{-\lambda_0 k_i/p}\le e^{-k_i/(3RD)}\) absorbs the polynomial multiplicity \((2R+1)(1+k_i)^{5R}\)), we obtain
\[
 \|F_i\|_1\le C_R(2+D)^{C_R}\mathsf Z_{j_i} .
\]
Since the full tuple uniquely determines \(H\) by union, summing \(\prod_i F_i^{1/p}\) over all tuples and applying H\"older's inequality coordinate by coordinate on the \(p\) factors depending on each coordinate (the discrete Loomis--Whitney inequality; see~\cite{guth,finner} and Figure~\ref{fig:loomiswhitney}) yields
\begin{equation}\label{eq:conditionalentropy}
 \left(\sum_H\mathsf W(H)\right)^p
 \le\prod_i\|F_i\|_1
 \le C_R(2+D)^{C_R}\prod_i\mathsf Z_{j_i}
\end{equation}
for each class. In Step~3, the right-hand product equals \(\mathsf Z_h^\beta\mathsf Z_{g-1}^{d-f}\mathsf Z_{g-2}^{f}\), with any absent factor omitted.

\begin{figure}[htbp]
\centering
\begin{tikzpicture}[>=Stealth, font=\footnotesize]
\begin{scope}[xshift=-0.25cm]
  \node[font=\footnotesize\bfseries] at (0.35,2.75) {(a) 3D Loomis--Whitney ($p=2$)};

  \coordinate (O) at (0,0);
  \coordinate (X) at (-1.55,-0.95);
  \coordinate (Y) at (2.45,0);
  \coordinate (Z) at (0,2.25);
  \fill[figteal!6] (O) -- (X) -- ($(X)+(Y)$) -- (Y) -- cycle;
  \fill[figred!5] (O) -- (Y) -- ($(Y)+(Z)$) -- (Z) -- cycle;
  \fill[figgray!7] (O) -- (X) -- ($(X)+(Z)$) -- (Z) -- cycle;

  \draw[->, line width=0.8pt, black!75] (O) -- (X) node[below left=-1pt, font=\scriptsize] {$x$};
  \draw[->, line width=0.8pt, black!75] (O) -- (Y) node[right=1pt, font=\scriptsize] {$y$};
  \draw[->, line width=0.8pt, black!75] (O) -- (Z) node[above=1pt, font=\scriptsize] {$z$};

  \fill[figteal!25, draw=figteal, line width=0.9pt]
    plot[smooth cycle, tension=0.8] coordinates {(0.20,-0.45) (0.75,-0.32) (1.05,-0.55) (0.55,-0.75) (0.05,-0.62)};
  \node[figteal, font=\scriptsize] at (1.58,-0.58) {$\pi_{xy}(E)$};

  \fill[figred!20, draw=figred, line width=0.9pt]
    plot[smooth cycle, tension=0.8] coordinates {(1.05,1.05) (1.55,1.25) (1.75,1.65) (1.28,1.72) (0.95,1.38)};
  \node[figred, font=\scriptsize] at (1.65,1.98) {$\pi_{yz}(E)$};

  \fill[figgray!25, draw=figgray!90!black, line width=0.9pt]
    plot[smooth cycle, tension=0.8] coordinates {(-0.95,0.45) (-0.52,0.72) (-0.42,1.12) (-0.85,1.02) (-1.12,0.70)};
  \node[figgray!90!black, font=\scriptsize] at (-0.98,1.35) {$\pi_{zx}(E)$};

  \draw[dashed, figteal!80, line width=0.7pt] (0.48,0.68) -- (0.55,-0.52);
  \draw[dashed, figred!80, line width=0.7pt] (0.75,1.10) -- (1.32,1.40);
  \draw[dashed, figgray!80, line width=0.7pt] (0.15,0.92) -- (-0.75,0.82);

  \fill[figblue!28, draw=figblue, line width=1.15pt]
    plot[smooth cycle, tension=0.8] coordinates {(0.12,0.85) (0.45,1.25) (0.92,1.12) (0.85,0.68) (0.35,0.58)};
  \node[figblue, font=\footnotesize\bfseries] at (0.52,0.92) {$E$};

  \node[font=\scriptsize, align=center] at (0.45,-1.50) {%
    $|E|^2 \le |\pi_{xy}(E)|\,|\pi_{yz}(E)|\,|\pi_{zx}(E)|$
  };
\end{scope}

\begin{scope}[xshift=7.45cm]
  \node[font=\footnotesize\bfseries] at (0.15,2.75) {(b) Projections when $h<g$};

  \node[draw=figblue, fill=figblue!10, rounded corners=3pt, line width=1.0pt, inner sep=5pt, font=\scriptsize, align=center] (top) at (0.15,1.88) {%
    \textbf{Full tuple} $(X_0, X_1, \dots, X_p)$\\
    uniquely determines $H$ (each edge in $p$ shadows)
  };

  \node[draw=figteal, fill=figteal!10, rounded corners=2.5pt, line width=0.9pt, inner sep=3.5pt, font=\scriptsize, align=center] (j0) at (-2.30,0.22) {%
    $J_0 = H\setminus X_0$\\
    \textcolor{figteal}{rank $h$}
  };
  \node[draw=figred, fill=figred!10, rounded corners=2.5pt, line width=0.9pt, inner sep=3.5pt, font=\scriptsize, align=center] (j1) at (-0.10,0.22) {%
    $J_1 = H\setminus X_1$\\
    \textcolor{figred}{rank $g{-}1,\,g{-}2$}
  };
  \node[font=\footnotesize] at (1.18,0.22) {$\cdots$};
  \node[draw=figgray!90!black, fill=figgray!10, rounded corners=2.5pt, line width=0.9pt, inner sep=3.5pt, font=\scriptsize, align=center] (jp) at (2.48,0.22) {%
    $J_p = H\setminus X_p$\\
    \textcolor{figgray!90!black}{rank $g{-}1,\,g{-}2$}
  };

  \draw[->, figteal, line width=0.9pt] ($(top.south)+(-1.35,0)$) -- node[left=2pt, font=\scriptsize] {drop $X_0$} (j0.north);
  \draw[->, figred, line width=0.9pt] ($(top.south)+(-0.15,0)$) -- node[right=1pt, font=\scriptsize] {drop $X_1$} (j1.north);
  \draw[->, figgray!90!black, line width=0.9pt] ($(top.south)+(1.35,0)$) -- node[right=2pt, font=\scriptsize] {drop $X_p$} (jp.north);

  \node[draw=figgray!45, fill=figgray!5, rounded corners=2.5pt, inner sep=4.5pt, font=\scriptsize, align=center] at (0.15,-1.18) {%
At most $(2R{+}1)(1{+}k_i)^{5R}$ decompositions of $J_i$ into retained coordinates\\[2pt]
    $\displaystyle \Big(\sum_H \mathsf W(H)\Big)^p \le \prod_i \|F_i\|_1 \le C_R(2{+}D)^{C_R}\mathsf Z_h^\beta \mathsf Z_{g-1}^{d-f}\mathsf Z_{g-2}^{f}$
  };
\end{scope}
\end{tikzpicture}
\caption{Geometric intuition for Step~4 of Theorem~\ref{thm:rank}. \textup{(a)}~In~$\R^3$, the classical Loomis--Whitney inequality bounds~$|E|^2$ by the product of the areas of its three axis-aligned shadows. \textup{(b)}~For a large block with~$h<g$, each graph~$H$ is encoded as a grid point $(X_0,\dots,X_p)$ in a $(p{+}1)$-dimensional product space; deleting coordinate~$X_i$ projects~$H$ onto the shadow subgraph~$J_i=H\setminus X_i$; only decompositions of the retained shadow have polynomial multiplicity. Loomis--Whitney handles the deleted coordinate, giving~\eqref{eq:conditionalentropy}.}
\label{fig:loomiswhitney}
\end{figure}
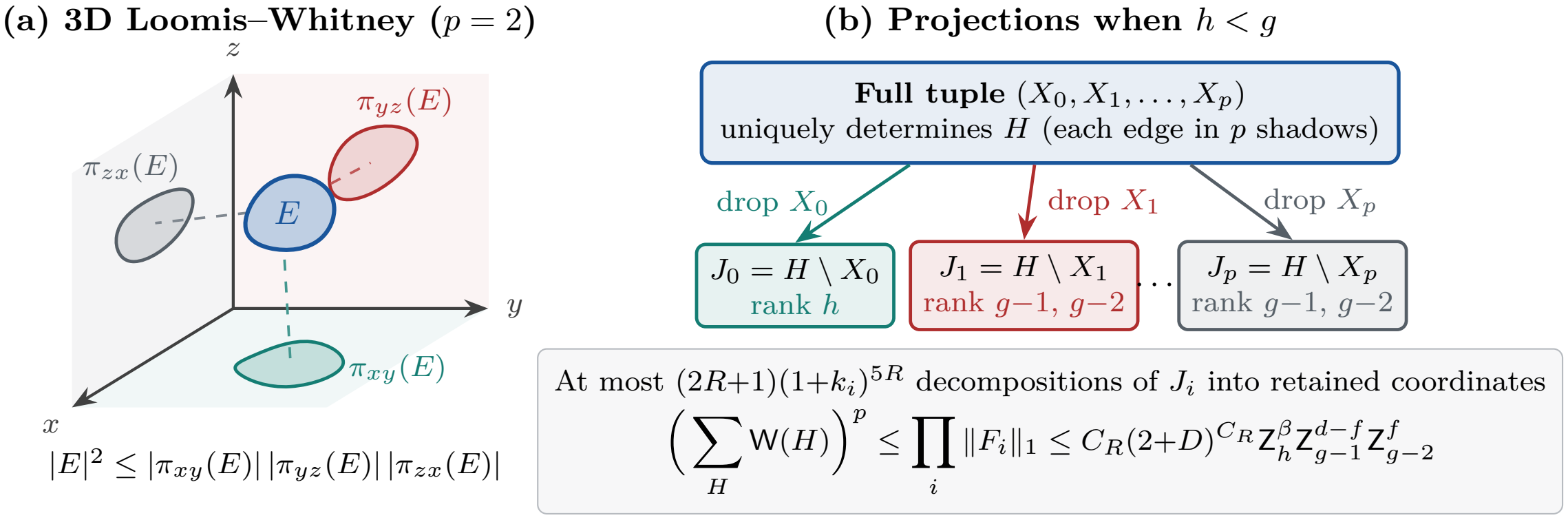
\medskip
\noindent\emph{Step 5. The rank inequality.}
In Step~2, both parts satisfy \(j_i/g\ge 1/5\), so the sum of deficits is at most \(2(1-5^{-1/3})<1\). In Step~3, set \(x=h/g\in[1/5,1]\). For \(i=1,2\), we have
\[
 1-(1-i/g)^{1/3}<\frac{i}{3g-3}.
\]
Indeed, setting \(a=i/(3g-3)<1/g\) (as \(g\ge 5\)) gives \(1-i/g-(1-a)^3=3a(1/g-a)+a^3>0\). Counting zero deficit for the absent coordinate when \(h=g\), and using \(d+f\le g+2h-3\le(1+2x)(g-1)\), we obtain
\[
 \sum_i\big[1-(j_i/g)^{1/3}\big]
 < 1-x^{1/3}+\frac{d+f}{3g-3}
 \le 1-x^{1/3}+\frac{1+2x}{3}\le 1,
\]
where the last inequality follows from the concavity of \(x\mapsto x^{1/3}\) upon checking the endpoints \(x=1/5\) and \(x=1\).

Because only finitely many integer rank lists occur for fixed \(R\), there exists \(\eta_R>0\) such that, using the nonincreasing property of \(\phi_j/j^{1/3}\),
\[
 \sum_i\phi_{j_i}\ge\phi_g\sum_i(j_i/g)^{1/3}\ge (1+2\eta_R)p\phi_g .
\]
Substituting the induction hypothesis into~\eqref{eq:conditionalentropy}, taking \(p\)-th roots, and summing over the \(O_R(1)\) classes yields \(\mathsf Z_g\le C_R'(2+D)^{C_R'}e^{-(1+2\eta_R)\phi_g}\). Choosing \(C_R\) in the lower bound \(\phi_K\ge C_R\log(2+D)\) sufficiently large makes \(C_R'(2+D)^{C_R'}\le e^{\eta_R\phi_g}\), which closes the induction.
\end{proof}

\paragraph{Selecting graphs by their extensions.}
We retain the finite graph setting of~\eqref{eq:abstractrank} and fix a nonnegative integer \(R\). Let \(A\) be either empty or a prescribed unstamped subgraph, with containment \(H\supseteq A\) ignoring stamps. Given nonnegative weights \(a_0,\ldots,a_R\), define a probability law \(\pi\) on connected stamped subgraphs \(H\supseteq A\) of rank at most \(R\) by
\begin{equation}\label{eq:selectlaw}
 z_g=\sum_{\substack{H\supseteq A\\g(H)=g}}\mathsf W(H),\qquad
 Z=\sum_{g=0}^R a_g z_g>0,\qquad
 \pi(H)=\frac{a_{g(H)}\mathsf W(H)}{Z}\,,
\end{equation}
setting \(z_g=0\) for \(g\notin[0,R]\) and \(\pi=0\) off this family. For an integer \(n\ge 1\) and any \(H\) with \(\mathsf W(H)>0\), we define its extension weight of rank increment \(j\) by
\begin{equation}\label{eq:extensionabstract}
 \mathcal E_j^{(n)}(H)=
 \sum_{\substack{J\supseteq H,\ k(J)\le n\\g(J)=g(H)+j}}
     \frac{\mathsf W(J)}{\mathsf W(H)}\,,
\end{equation}
where \(J\) retains the stamps of \(H\) and \(J=H\) is permitted. Write \(C_A(H)\) for the set of edges of \(H\) outside \(A\) that belong to at least one cycle of \(H\).

\pdfbookmark[2]{Theorem C. Selection by extension and deletion}{bookmarkC}
\begin{theorem}[Selection by extension and deletion]\label{thm:extract}
In the setting of~\eqref{eq:selectlaw}--\eqref{eq:extensionabstract}, let \(v_e>0\) be numbers satisfying
\begin{equation}\label{eq:delhyp}
 \sum_l\mathsf W(J+e_l)\le v_e\mathsf W(J)
\end{equation}
for every connected stamped subgraph \(J\) and every ambient edge \(e\notin E(J)\) joining two vertices of \(J\), where \(e_l\) denotes \(e\) equipped with stamp \(l\). For arbitrary thresholds \(T_{g,j}>0\) and \(s_g\ge 0\), consider the event that \(k(H)\le n\) and, setting \(g=g(H)\), either
\begin{itemize}
 \item \(\mathcal E_j^{(n)}(H)>T_{g,j}\) for some \(0\le j\le R-g\), or
 \item \(v_e<s_g\) for some \(e\in C_A(H)\).
\end{itemize}
Then the probability of this event under \(\pi\) is at most
\begin{equation}\label{eq:selectioncost}
 \frac1Z\sum_{g=0}^R a_g
 \left((n+1)2^n\sum_{j=0}^{R-g}\frac{z_{g+j}}{T_{g,j}}
       +(n+1)^2s_g(z_{g-1}+z_{g-2})\right)\,.
\end{equation}
Moreover, when \(s_g=0\) for all \(g\), the extension bound holds for arbitrary nonnegative weights without assuming~\eqref{eq:delhyp}.
\end{theorem}

\begin{proof}
Fix the rank \(g\) and sum unnormalized weights over graphs \(H\) with at most \(n\) edges; in each event we count how many original graphs \(H\) can produce a given resulting graph \(J\).

\medskip
\noindent\emph{Extensions.}
For every positive-weight graph \(H\), the identity
\[
 \mathsf W(H)\mathcal E_j^{(n)}(H)
 =\sum_{\substack{J\supseteq H,\ k(J)\le n\\g(J)=g+j}}\mathsf W(J)
\]
counts each connected stamped graph \(J\supseteq A\) at most \((2^n-1)+(n+1)\le (n+1)2^n\) times upon summing over \(H\): indeed, a connected subgraph \(H\subseteq J\) inherits its stamps and is uniquely determined either by a nonempty subset of the at most \(n\) edges of \(J\) or by a single vertex of \(J\). Dividing by \(T_{g,j}\) and summing over \(j\) yields the first term inside~\eqref{eq:selectioncost}.

\medskip
\noindent\emph{Deletions.}
Removing a qualifying cyclic edge \(e\in C_A(H)\) leaves a connected subgraph \(J\supseteq A\) of rank \(g-1-\ind_{\{e\in\mathcal F\}}\) with at most \(n+1\) vertices. Since both endpoints of \(e\) remain in \(J\), there are at most \((n+1)^2\) choices for \(e\), and for each choice~\eqref{eq:delhyp} bounds the sum over stamps by \(s_g\mathsf W(J)\). Summing over \(J\) produces the second term in~\eqref{eq:selectioncost} (with negative ranks contributing zero); when \(s_g=0\) the deletion event is empty and~\eqref{eq:delhyp} is not needed. Weighting by \(a_g/Z\) and summing over \(g\) completes the proof.
\end{proof}

\subsection{Weights and rank thresholds for the particle system}\label{s:pressure}\label{s:terminal}
\enlargethispage{\baselineskip}

We now specialize the setting of~\eqref{eq:abstractrank} to the complete graph on \(N\) labels with stamps \(1,\ldots,m\), setting \(L=\log N\). Throughout this subsection the edge weights \(\wt_{e,l}\ge 0\) (with \(\wt_e=\sum_l \wt_{e,l}>0\)) and the distinguished edge set \(\mathcal F\) may be arbitrary; in the particle-system application we take \(\mathcal F=\cF\) from Section~\ref{encounter:tests} and \(\wt_{e,l}=\Omega_e(J_l)\), with stamp \(1\) also carrying the negative-time mass.

The trees arising below may have up to \(O(\log N)\) edges, so summing freely over all time stamps would incur an unmanageable combinatorial factor. To suppress rapid stamp oscillations along long paths while leaving depth-two leaves unpenalized (matching the tree count of Lemma~\ref{l:treesum} in Section~\ref{s:count} and remaining compatible with exact-cover submultiplicativity via Lemma~\ref{l:join}), we introduce the double-pruned core \(H^{(2)}\) and its stamp variation \(u(H)\).

\begin{figure}[htbp]
\centering
\begin{tikzpicture}[>=Stealth, font=\footnotesize]
\begin{scope}[xshift=0cm]
  \node[font=\footnotesize\bfseries] at (0,2.55) {(a) Three layers of $H \to H^{(1)} \to H^{(2)}$};

  \coordinate (v0) at (-3.15,0.15);
  \coordinate (v1) at (-2.25,0.15);
  \coordinate (v2) at (-1.35,0.15);
  \coordinate (v3) at (-0.45,0.15);
  \coordinate (v4) at (0.45,0.15);
  \coordinate (v5) at (1.35,0.15);
  \coordinate (v6) at (2.25,0.15);
  \coordinate (v7) at (3.15,0.15);

  \coordinate (a1) at (-0.45,-0.65);
  \coordinate (a2) at (-1.05,-1.25);
  \coordinate (a3) at (0.15,-1.25);

  \coordinate (c1) at (0.85,-0.65);

  \coordinate (b1) at (0.45,0.92);
  \coordinate (b2) at (0.45,1.58);
  \coordinate (b3) at (0.45,2.18);

  \draw[figgray!55, line width=1.0pt] (v0) -- (v1) (v6) -- (v7);
  \draw[figgray!55, line width=1.0pt] (a1) -- (a2) (a1) -- (a3);
  \draw[figgray!55, line width=1.0pt] (v4) -- (c1);
  \draw[figgray!55, line width=1.0pt] (b2) -- (b3);

  \draw[figred, dashed, line width=1.2pt] (v1) -- (v2) (v5) -- (v6);
  \draw[figred, dashed, line width=1.2pt] (v3) -- (a1);
  \draw[figred, dashed, line width=1.2pt] (b1) -- (b2);

  \draw[figblue, line width=2.1pt] (v2) -- (v3) -- (v4) -- (v5);
  \draw[figblue, line width=2.1pt] (v4) -- (b1);

  \foreach \p in {v0,v7,a2,a3,c1,b3}{\draw[figgray!70, fill=white, line width=0.8pt] (\p) circle (1.9pt);}
  \foreach \p in {v1,v6,a1,b2}{\draw[figred, fill=white, line width=0.9pt] (\p) circle (2.0pt);}
  \foreach \p in {v2,v3,v4,v5,b1}{\fill[figblue] (\p) circle (2.5pt);}

  \node[figblue, font=\scriptsize, above left=3pt and -2pt] at (v3) {$d_v{=}2$: $|l_e{-}l_f|/m$};
  \node[figblue, font=\scriptsize, above right=2pt and 4pt] at (v4) {$d_v{=}3$: $+1$};
  \node[figred, font=\scriptsize, left=2pt] at (-0.52,-0.55) {depth-2 arm};
  \node[figgray!85, font=\scriptsize, right=2pt] at (c1) {depth-1};
  \node[figgray!85, font=\scriptsize, right=2pt] at (b3) {Round~1};
  \node[figred, font=\scriptsize, right=2pt] at (b2) {Round~2};
  \node[figblue, font=\scriptsize\bfseries, right=2pt] at (b1) {$H^{(2)}$};
\end{scope}

\begin{scope}[xshift=6.55cm]
  \node[font=\footnotesize\bfseries] at (0,2.55) {(b) Length-2 arms vanish ($u=0$)};

  \coordinate (r) at (0,0.55);
  \coordinate (w1) at (-1.05,1.30);
  \coordinate (w2) at (1.05,1.30);
  \coordinate (w3) at (0,-0.45);
  \coordinate (l1a) at (-1.85,1.80);
  \coordinate (l1b) at (-0.85,2.05);
  \coordinate (l2a) at (1.85,1.80);
  \coordinate (l2b) at (0.85,2.05);
  \coordinate (l3a) at (-0.75,-1.15);
  \coordinate (l3b) at (0.75,-1.15);

  \draw[figgray!55, line width=1.0pt] (w1) -- (l1a) (w1) -- (l1b) (w2) -- (l2a) (w2) -- (l2b) (w3) -- (l3a) (w3) -- (l3b);
  \draw[figred, dashed, line width=1.2pt] (r) -- (w1) (r) -- (w2) (r) -- (w3);

  \foreach \p in {l1a,l1b,l2a,l2b,l3a,l3b}{\draw[figgray!70, fill=white, line width=0.8pt] (\p) circle (1.9pt);}
  \foreach \p in {w1,w2,w3}{\draw[figred, fill=white, line width=0.9pt] (\p) circle (2.0pt);}
  \fill[black] (r) circle (2.4pt);
  \node[font=\scriptsize, above=3pt] at (r) {root};

  \node[font=\scriptsize, align=center, text=black!80] at (0,-1.58) {No edges survive in $H^{(2)}$ $\implies u(H)=0$};
\end{scope}

\begin{scope}[yshift=-2.25cm]
  \draw[figgray!55, line width=1.1pt] (-4.15,0) -- (-3.50,0);
  \node[font=\scriptsize, right=3pt, text=figgray!90!black] at (-3.50,0) {Round~1 pruned (leaves)};
  \draw[figred, dashed, line width=1.2pt] (0.55,0) -- (1.20,0);
  \node[font=\scriptsize, right=3pt, text=figred] at (1.20,0) {Round~2 pruned (depth-2)};
  \draw[figblue, line width=2.1pt] (5.25,0) -- (5.90,0);
  \node[font=\scriptsize, right=3pt, text=figblue] at (5.90,0) {Core $H^{(2)}$ (in $u(H)$)};
\end{scope}
\end{tikzpicture}
\caption{Double pruning $H \to H^{(1)} \to H^{(2)}$ in the definition~\eqref{eq:complex} of the stamp variation~$u(H)$. \textup{(a)}~Round~1 removes all outer leaves (gray), and Round~2 removes newly exposed degree-$\le 1$ vertices (red dashed), trimming at most two edges from each end of any simple path while retaining the core~$H^{(2)}$ (bold blue) on which $(d_v-2)_+$ and $|l_e-l_f|/m$ are evaluated. \textup{(b)}~A tree of depth at most two (such as the length-$2$ arms of Section~\ref{s:bulk}) loses all edges after two rounds and therefore incurs zero penalty ($u=0$).}
\label{fig:doubleprune}
\end{figure}
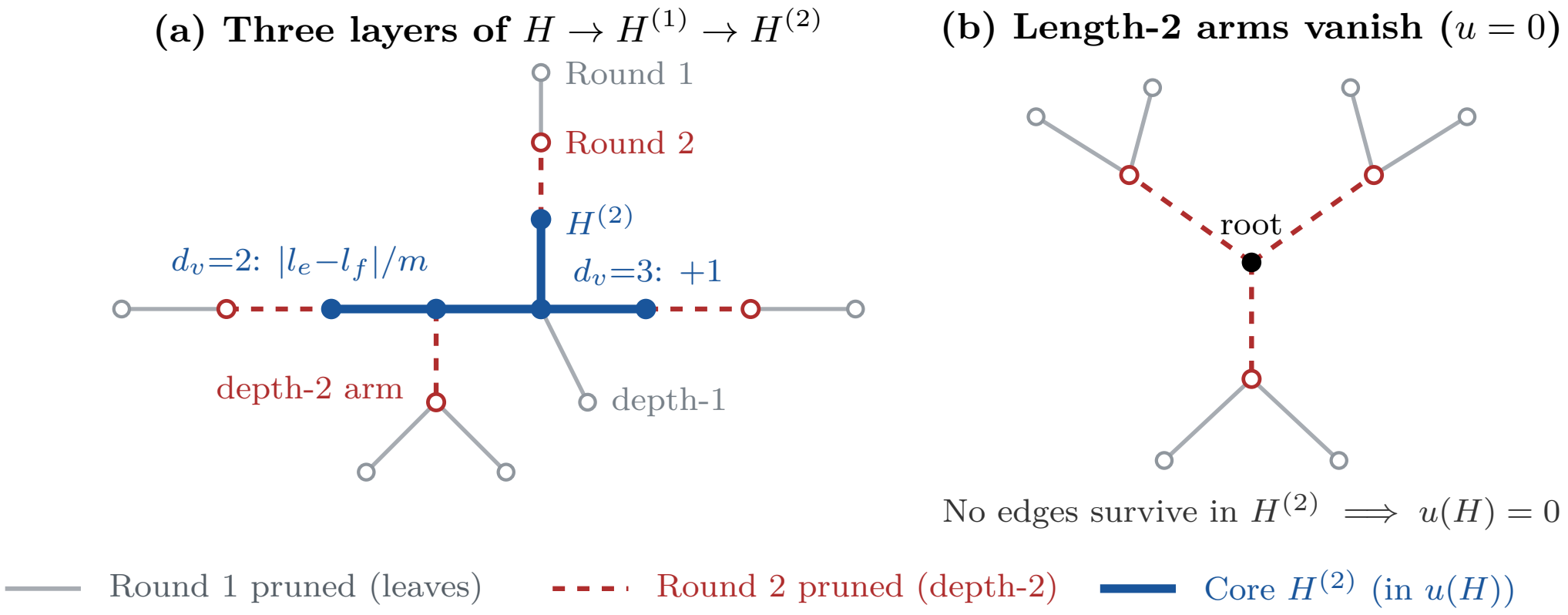

\paragraph{Variation of the stamps.}
Given a stamped graph \(H\), simultaneously delete all vertices of degree at most one, and repeat this pruning step once more; denote the resulting subgraph by \(H^{(2)}\). Writing \(d_v\) for the degree of a vertex \(v\) in \(H^{(2)}\), define
\begin{equation}\label{eq:complex}
 u(H)=\sum_{v\in H^{(2)}} \left((d_v-2)_+
      +\ind_{\{d_v=2\}}|l_e-l_f|/m\right),
\end{equation}
where \(e,f\) are the two edges incident to \(v\) when \(d_v=2\) (see Figure~\ref{fig:doubleprune}). Two rounds of pruning eliminate every edge of any tree of depth at most two. Along a simple path, at most the first two and last two edges can be pruned, accounting for at most four transitions; at every remaining interior vertex, the normalized stamp jump \(|l_e-l_f|/m\) is bounded by the local summand in~\eqref{eq:complex} (since the summand is at least \(1\) when \(d_v\ge 3\)). Consequently, normalized stamps along any simple path have total variation at most \(4+u(H)\), and times chosen within the stamp intervals have total variation at most \(T(4+u(H)+2k(H)/m)\) (using \(t_+\) for negative times in stamp \(1\)).

\begin{lemma}\label{l:join}
The quantity \(u\) is nondecreasing under graph inclusion. Moreover, if \(H\) is the edge-disjoint union of two graphs \(H_1\) and \(H_2\) sharing at most \(d\) vertices, then
\[
 |u(H)-u(H_1)-u(H_2)|\le C d .
\]
In fact, \(u(H)\) can be distributed in nonnegative amounts of size at most two among the edges of \(H\) so that the sum of the amounts on the edges of either part \(H_i\) differs from \(u(H_i)\) by at most \(C d\). For disconnected subgraphs, the formula for \(u\) is applied component by component.
\end{lemma}

\begin{proof}
\emph{Allocation.}
Work at each vertex of \(H^{(2)}\), normalizing stamps by \(1/m\). At a vertex of degree \(2\), split the normalized stamp difference equally between the two incident edges. At a vertex of degree \(q\ge 3\), pick any three incident edges, order their normalized stamps as \(s_1\le s_2\le s_3\), assign them the respective amounts
\[
 s_2-s_1,\qquad 0,\qquad 1-(s_2-s_1),
\]
and assign \(1\) to every remaining incidence (leaving all pruned incidences with \(0\)). Each amount lies in \([0,1]\), and their sum at the vertex equals its summand in~\eqref{eq:complex}. Since \(s_3-s_1\le 1\), any two surviving incidences at the vertex receive at least their normalized stamp difference in total; and because the total shortfall from \(1\) per incidence is \(2\), any subset of \(j\ge 3\) incidences receives at least \(j-2\).

Summing the two endpoint amounts on each edge yields \(a_e\in[0,2]\). Because both pruning rounds preserve graph inclusion, the subset bounds imply
\[
 u(H)=\sum_{e\in H}a_e,\qquad u(J)\le\sum_{e\in J}a_e\qquad(J\subseteq H),
\]
which establishes both~\eqref{eq:allocation} and monotonicity. In particular, for an edge-disjoint union \(H=H_1\cup H_2\), each part has nonnegative allocation excess \(\sum_{e\in H_i}a_e-u(H_i)\ge 0\), and their sum is \(u(H)-u(H_1)-u(H_2)\), so it suffices to bound this difference from above.

\medskip
\noindent\emph{Joining two graphs.}
For either part, let \(a_r'\) count its edges that survive \(r\) rounds of pruning in \(H\) but not in the part alone, with \(a_0'=0\). Any newly saved edge at round \(r+1\) must have an endpoint of degree \(1\) in the separately pruned part before that round, and that endpoint must either be one of the \(d\) shared vertices or be incident to a previously saved edge; since a degree-\(1\) vertex identifies its unique edge, we obtain
\[
 a_{r+1}'\le a_r'+d+2a_r',\qquad\text{whence}\qquad a_2'\le 4d .
\]
First identify the at most \(d\) shared vertices of the two separately pruned cores \(H_1^{(2)}\) and \(H_2^{(2)}\): merging degrees \(q_1,q_2\) increases \((q-2)_+\) by at most \(2\) (and when \(q_1=q_2=1\) creates a degree-\(2\) term of size at most \(1\)), adding at most \(2d\) in total. Next insert the at most \(8d\) saved edges across both parts; directly from~\eqref{eq:complex}, each insertion increases the local summand by at most \(1\) at each endpoint. The total excess is therefore at most \(18d\), completing the proof.
\end{proof}

\paragraph{Large weights on cycles.}
We next introduce the cycle-capping factor. Fix an exponent \(\zeta>0\) and set
\begin{equation}\label{eq:cap}
 b(H)=\prod_{e\notin D,\ e\in E(H)}\min(1,N^\zeta/\wt_e),
\end{equation}
where \(D\) is a maximum spanning tree of \(H\) with respect to the edge weights \(\wt_e\) (extending component by component to disconnected graphs). Writing \(r_x(H)\) for the cycle rank of the subgraph \(\{e\in E(H):\wt_e>x\}\) summed over connected components, we have the integral identity
\begin{equation}\label{eq:capintegral}
 -\log b(H)=\int_{N^\zeta}^{\infty} r_x(H)\,\frac{\dd x}{x}.
\end{equation}
Indeed, by the exchange property of maximum spanning trees, the edges of \(D\) with \(\wt_e>x\) form a spanning forest of \(\{e\in E(H):\wt_e>x\}\), so the number of chords of \(D\) with \(\wt_e>x\) is precisely \(r_x(H)\). Allocating \(\log^+(\wt_e/N^\zeta)\) to each chord \(e\notin D\) and \(0\) to each edge of \(D\), the inherited forest \(D\cap J\) on any subgraph \(J\subseteq H\) omits at least \(r_x(J)\) edges of \(J\) with \(\wt_e>x\); integrating over \(x>N^\zeta\) verifies~\eqref{eq:allocation} for \(-\log b\). In particular, \(b\) is submultiplicative on edge-disjoint unions. Moreover, for any pairwise disjoint edge subsets \(P_j\subseteq E(H)\),
\begin{equation}\label{eq:capdeletion}
 \sum_j\big(\log b(H)-\log b(H\setminus P_j)\big)
      \le \log b\left(\bigcup_j P_j\right),
\end{equation}
since deleting \(P_j\) removes at least the cost allocated to \(P_j\) from \(-\log b(H)\), while the total cost allocated to \(\bigcup_j P_j\) dominates \(-\log b\bigl(\bigcup_j P_j\bigr)\).

\paragraph{The sums.}
Fix constants \(c\in(0,1)\) and \(B>1\) independent of \(N\), and define
\begin{align}
 S(H)&=\frac{k(H)^2}{c^2 L}+\frac{L u(H)^2}{B^2},
 &P(H)&=e^{-S(H)} b(H)\prod_{e\in E(H)}\wt_{e,l_e},
 &Z_g&=\sum_{H:\,g(H)=g}P(H).\label{eq:sums}
\end{align}
Each connected stamped labelled graph is counted once (including the \(N\) singletons in \(Z_0\)), with no size cutoff. Put
\[
 d_{\rm size}(H)=\max\left(\frac{k(H)}{cL},\frac{u(H)}{B}\right).
\]

\begin{lemma}\label{l:tails}
Fix an integer \(R\), and let \(B\) be sufficiently large depending on \(R\). Suppose that \(Z_g\le N^2\) for all \(0\le g\le R\). Then, for every \(D\ge 100\) and all sufficiently large \(N\),
\begin{equation}\label{eq:tails}
 \sum_{\substack{g(H)\le R\\d_{\rm size}(H)\ge D}}P(H)
       \le (R+1)^2 N^{4-D^2/100}.
\end{equation}
\end{lemma}

\begin{proof}
Set \(z(H)=(k(H)/(cL),u(H)/B)\), so that \(S(H)=L|z(H)|^2\). Allocate the vector \((1/(cL),a_e/B)\) from Lemma~\ref{l:join} to each edge \(e\in E(H)\); for large \(B\) and \(N\), each coordinate is at most \(1\). Take as scalar edge mass the coordinate attaining \(d=\|z(H)\|_\infty\ge D\).

Form a tree from \(H\) by fixing a spanning tree and detaching one endpoint of each chord to a fresh leaf. In this tree, the branch masses at every vertex sum to \(d\), and the two opposite masses across each edge sum to at most \(d+1\le 3d/2\). Applying Step~1 of Theorem~\ref{thm:rank} with \(t=d/4\) yields a sink (which cannot be a leaf, as its sole branch has mass \(d>3t\)) splitting the tree into two connected parts of mass at least \(d/4\) each. Reattaching the detached endpoints produces two connected edge-disjoint subgraphs \(H_1,H_2\subseteq H\) of ranks at most \(R\), each carrying scalar mass at least \(d/4\).

Letting \(z_i\) denote the sum of the allocated vectors over \(E(H_i)\), we have \(z_1+z_2=z(H)\) and \(z(H_i)\le z_i\) coordinatewise. Consequently,
\[
 S(H)-S(H_1)-S(H_2)\ge 2L\,z_1\cdot z_2\ge \frac{LD^2}{8} .
\]
Since \(b\) is submultiplicative and the pair \((H_1,H_2)\) uniquely determines \(H=H_1\cup H_2\), the sum in~\eqref{eq:tails} is bounded by \(N^{-D^2/8}\bigl(\sum_{j=0}^R Z_j\bigr)^2\le (R+1)^2 N^{4-D^2/8}\le (R+1)^2 N^{4-D^2/100}\).
\end{proof}

\paragraph{The rank thresholds.}
Because \(u\) is nondecreasing, if \(a_e\) allocates \(u\) then \(u(H)a_e\) allocates \(u^2\). Combining this with the allocation for \(-\log b\) and the product of edge weights verifies~\eqref{eq:exactcover} for \(e^{\lambda_0 k^2}P\), with \(\lambda_0=1/(c^2 L)\ge 1/D\) and \(D=L\ge 1\).

Fix an integer \(K_*\ge 10\) and a parameter \(0<\delta<1/10\), and define the rank threshold exponents
\begin{equation}\label{eq:threshold}
 t_j=
 \begin{cases}
 1+\delta-(1+\delta+1/20)j/K_* , & 0\le j\le K_*,\\
 -1/20-\xi\log(j/K_*), & j\ge K_*,
 \end{cases}
 \qquad \xi=10^{-6}.
\end{equation}
Let \(G\) and \(R\) be the first indices satisfying \(t_G\le -30\) and \(t_R\le -64\), respectively; both are finite and independent of \(N\). Since \(t_{5K_*}>-1/10\), we have \(G>5K_*\), and because each step past \(K_*\) drops by at most \(\xi/K_*\), we have \(t_G>-31\) and \(t_{10G}=t_G-\xi\log 10>-64\), whence \(R>10G\).

\begin{proposition}\label{p:terminal}
Let \(B\) be sufficiently large depending on \(R\), and let \(N\) be sufficiently large. Suppose that
\[
 Z_j\le N^{t_j}\qquad(0\le j\le R).
\]
Then the strict inequality \(Z_j<N^{t_j}\) holds for all \(G\le j\le R\).
\end{proposition}

\begin{proof}
We apply Theorem~\ref{thm:rank} with \(K=K_*\), \(D=L\), and \(\phi_j=-L t_j\) for \(j\ge K_*\). The exact-cover hypothesis was verified above. The sequence \(\phi_j\) increases from \(\phi_{K_*}=L/20\ge C_R\log(2+L)\) for large \(N\), and on its continuous extension has logarithmic derivative
\[
 \frac{\dd\log\phi_j}{\dd\log j}=\frac{\xi}{1/20+\xi\log(j/K_*)}<\frac{1}{3},
\]
so \(\phi_j/j^{1/3}\) is nonincreasing. The assumed bounds on \(K_*\le j<5K_*\) therefore yield strict improvement for all \(5K_*\le j\le R\), and in particular for all \(G\le j\le R\).
\end{proof}

\subsection{Extracting graphs from large sums}\label{s:dominant}
\enlargethispage{\baselineskip}

Throughout this subsection we retain the setup of Section~\ref{s:pressure} and the rank thresholds~\eqref{eq:threshold}, and assume the rank-control bounds
\begin{equation}\label{eq:rankcontrol}
 Z_j\le N^{t_j}\qquad (0\le j\le R).
\end{equation}
Before the first occurrence, \(\wt_e\ge w_e\) holds for every edge by~\eqref{encounter:C} and~\eqref{encounter:boost}, so the bounds below for total weight products and arm sums immediately imply their physical counterparts (no comparison of individual marked time bins is needed).

\paragraph{Consequences for small trees and arms.}
We claim that for every fixed integer \(k_1\) and every \(\delta_*>\delta\), provided \(B\) is sufficiently large (depending also on \(k_1\) and \(\delta_*-\delta\)) and \(N\) is sufficiently large (depending on \(c,k_1,\delta_*-\delta,G\)),
\begin{equation}\label{eq:smalltree}
 \prod_{e\in D} \wt_e\le N^{1+\delta_*}
 \quad\text{for every tree \(D\) with at most \(k_1\) edges.}
\end{equation}
To prove~\eqref{eq:smalltree} and the arm bound of Section~\ref{s:bulk}\ref{it:arms}, root \(D\) and work upward from the leaves. At each vertex, combine the remainders from its children together with their attaching edges, setting aside a completed piece and restarting whenever the number of distinguished edges in the current piece reaches or exceeds \(G\). Since each incoming branch contributes at most \(G\) distinguished edges (at most \(G-1\) from the child remainder plus at most \(1\) from the attaching edge), every completed piece has rank in \([G,2G]\), while the final remainder at the root has rank strictly less than \(G\).

For the arms of Section~\ref{s:bulk}\ref{it:arms}, all grouping occurs at their common root. In either case, the pieces reconstruct the tree (and hence the unordered arms at a fixed root), and every piece is a tree so \(b=1\) on each piece. Summing products of the penalized piece weights \(P\) over all stampings and all ordered lists of pieces bounds the sum by
\[
 \left(1+\sum_{j<G}Z_j\right)\sum_{q\ge 0}
 \left(\sum_{G\le j\le 2G} Z_j\right)^q
 \le \big(1+G N^{1+\delta}\big)\sum_{q\ge 0}\big((G+1)N^{-30}\big)^q
 \le C_G N^{1+\delta},
\]
since \(2G\le R\) and \(Z_j\le N^{-30}\) for \(G\le j\le 2G\) by~\eqref{eq:rankcontrol}. To remove the penalties \(e^{-S}\) in~\eqref{eq:smalltree}, note that \(u\le 2k\), so across all pieces the total penalty exponent satisfies
\[
 \sum_{\text{pieces}} S
 \le \frac{k_1^2}{c^2L}+\frac{4Lk_1^2}{B^2}
 \le \frac{\delta_*-\delta}{2}\,L
\]
for \(B\) and then \(N\) sufficiently large. Multiplying \(C_G N^{1+\delta}\) by \(e^{\sum S}\le N^{(\delta_*-\delta)/2}\) and absorbing \(C_G\le N^{(\delta_*-\delta)/2}\) yields~\eqref{eq:smalltree}. For the arms, each piece has depth at most two and thus \(u=0\); with at most \(2L\) edges in total, \(\sum_{\text{pieces}} S\le (2L)^2/(c^2 L)=4L/c^2\), giving the arm bound with \(C_*=5+4/c^2\) (absorbing \(C_G\) into \(N^5\) for large \(N\)).

\paragraph{Two families of graphs.}
Fix an exponent \(\alpha\) satisfying
\[
 0<\alpha<\min\big\{R^{-1},\ 
         \min_{1\le j\le R}(t_{j-1}-t_j)\big\}.
\]
We consider either of the following two graph sums \(\mathcal Z\), denoting their summands by \(P_\circ(H)\):
\begin{enumerate}[label=\textup{(\roman*)}]
\item\label{it:plain}
For a rank \(0\le g_0\le R\) attaining \(Z_{g_0}=N^{t_{g_0}}\), set \(\mathcal Z=Z_{g_0}\) and \(P_\circ=P\).
\item\label{it:seed}
For a fixed unstamped connected graph \(A\) of bounded size with \(g(A)\le R\) satisfying
\[
 b(A)\prod_{e\in E(A)}\wt_e\ge N^{-2},
\]
sum over all connected stamped graphs \(H\supseteq A\) (including all stampings of \(A\)) of rank at most \(R\), with
\[
 P_\circ(H)=P(H)N^{\alpha(g(H)-g(A))},
 \qquad \mathcal Z=\sum_H P_\circ(H).
\]
We call \(A\) the \emph{specified subgraph}, and below require \(B\) to be sufficiently large also in terms of the fixed upper bound on \(k(A)\).
\end{enumerate}
In case~\ref{it:plain}, Proposition~\ref{p:terminal} automatically ensures \(g_0<G\). In case~\ref{it:seed}, for any fixed \(0<\epsilon<1\), choosing \(B\) sufficiently large and retaining only the stampings of \(A\) yields
\begin{equation}\label{eq:seedlower}
 \mathcal Z\ge N^{-\epsilon} b(A)\prod_{e\in E(A)}\wt_e
       \ge N^{-3}.
\end{equation}

For a stamped graph \(H\) of positive weight with \(d_{\rm size}(H)\le 100\) (so in particular \(k(H)\le 100cL\)), call a graph \(H'\) an \emph{extension} of \(H\) if \(H'\) is connected, contains \(H\) with its stamps, and satisfies \(k(H')\le 300cL\) (allowing \(H'=H\)). The cutoff \(300cL\) leaves ample room above \(100cL\) while keeping the combinatorial factor \(2^{300cL}\) absorbable once \(c\) is small. Define the extension sums
\begin{equation}\label{eq:ratio}
 \mathcal E_j(H)=
 \sum_{\substack{H'\ \mathrm{extension}\\g(H')=g(H)+j}}
       \frac{P(H')}{P(H)},\qquad 0\le j\le R-g(H).
\end{equation}

\begin{proposition}\label{p:selection}
Fix \(0<\epsilon<\alpha/10\), and allow on each edge \(e\) a set of exceptional times of measure at most \(N^{-d_1}\wt_e\) for a fixed constant \(d_1>0\) (where ``time measure'' denotes any measure assigning the prescribed masses \(\wt_{e,l}\) to the stamp classes; in our application we use \(\Omega_e\) with the negative-time convention of Section~\ref{s:pulse}). In each positive-mass term \(P_\circ(H)\), assign times to the edges independently according to these measures conditioned on the stamps.

Then, for \(B\) sufficiently large, \(c\) sufficiently small, and \(N\) sufficiently large (in that order), at least half of the total mass \(\mathcal Z\) remains under the following three restrictions:
\begin{enumerate}[label=\textup{(\alph*)}]
 \item\label{it:sized}
 \(g(H)<G\), \(d_{\rm size}(H)\le 100\), and \(\mathcal E_j(H)\le N^{\epsilon-\alpha j}\) for all indices \(j\) in~\eqref{eq:ratio}; moreover, if \(t_{g(H)+j}\le -60\), then \(\mathcal E_j(H)\le N^{-20}\).
 \item\label{it:present}
 Every edge belonging to a cycle of \(H\) and lying outside the specified subgraph (that is, every cyclic edge in case~\ref{it:plain}) satisfies \(\wt_e\ge N^{-4/K_*}\) in case~\ref{it:plain}, and \(\wt_e\ge N^{-4\alpha}\) in case~\ref{it:seed}.
 \item\label{it:assigned}
 No assigned edge time is exceptional.
\end{enumerate}
\end{proposition}

\begin{proof}
Consider the law~\eqref{eq:selectlaw} with \(\mathsf W=P\), \(Z=\mathcal Z\), and
\[
 (A,a_g,s_g)=
 \begin{cases}
 (\varnothing,\ind_{\{g=g_0\}},N^{-4/K_*}) &\text{in case~\ref{it:plain}},\\
 (A,N^{\alpha(g-g(A))},N^{-4\alpha}) &\text{in case~\ref{it:seed}}.
 \end{cases}
\]
In both cases we have \(a_g\le N\), \(z_g\le N^{t_g}\), and \(\mathcal Z>N^{-30}\) (by \(g_0<G\) or~\eqref{eq:seedlower}). Applying Lemma~\ref{l:tails} with \(D=100\) bounds the relative mass of graphs with \(d_{\rm size}(H)>100\) by \(O_R(N^{1+4-100+30})\). Ranks \(g\ge G\) occur only in case~\ref{it:seed}, where~\eqref{eq:seedlower} bounds their relative mass by \(O_R(N^{1-30+3})\).

\medskip
\noindent\emph{Rank shifts.}
Apply Theorem~\ref{thm:extract} with \(n=\lfloor 300cL\rfloor\) and \(v_e=\wt_e\); summing over the new stamp verifies~\eqref{eq:delhyp} by monotonicity of \(S\) and \(-\log b\). For every \(j\ge 0\) and \(i\in\{1,2\}\), we have
\[
 \sum_g a_g z_{g+j}\le N^{-\alpha j}\mathcal Z,\qquad
 \sum_g a_g s_g z_{g-i}\le N^{-\min(1/K_*,2\alpha)}\mathcal Z
\]
(with out-of-range terms vanishing): in case~\ref{it:seed}, shifting the index produces factors \(N^{-\alpha j}\) and \(N^{\alpha i-4\alpha}\le N^{-2\alpha}\); in case~\ref{it:plain}, equality holds at \(g_0\) and by~\eqref{eq:threshold} each rank step decreases \(t_g\) by strictly more than \(\alpha\) and strictly less than \(3/(2K_*)\).

Choose the smaller applicable threshold for \(T_{g,j}\) in~\ref{it:sized}. Whenever \(t_{g+j}\le -60\), the extra bound contributes at most \(a_g z_{g+j}N^{20}/\mathcal Z\le N^{-9}\) before the combinatorial factor. By~\eqref{eq:selectioncost}, the total relative cost of enforcing~\ref{it:sized} and~\ref{it:present} is at most
\[
 C_R\big((n+1)2^n(N^{-\epsilon}+N^{-9})+(n+1)^2 N^{-\min(1/K_*,2\alpha)}\big)=o(1)
\]
once \(300c\log 2<\epsilon/2\).

\medskip
\noindent\emph{Exceptional times.}
In the original sum, fix the unstamped graph \(H\) and all stamps except that on a single edge \(e\). Changing the stamp on \(e\) affects at most two degree-\(2\) terms in~\eqref{eq:complex}, changing \(u\) by at most \(2\). Hence whenever \(u(H_l)\le 100B\), every replacement stamp \(l'\) satisfies
\[
 S(H_{l'})-S(H_l)\le (4u(H_l)+4)L/B^2\le 404L/B .
\]
Consequently, the largest penalty factor \(e^{-S}\) among eligible stamps is at most \(N^{404/B}\) times the smallest among all stamps. Since the unpenalized time measure on \(e\) has total mass \(\wt_e\), integrating the exceptional times on \(e\) costs at most \(N^{404/B-d_1}\) times the unrestricted mass for these fixed data. Summing over the at most \(100cL\) edges of each eligible graph yields relative cost \(o(1)\) once \(404/B<d_1/2\). All discarded fractions together therefore remain below \(1/2\) for sufficiently large \(N\).
\end{proof}

\paragraph{One-edge extensions.}
\enlargethispage{\baselineskip}
As an immediate consequence of Proposition~\ref{p:selection}\ref{it:sized}, we obtain deterministic bounds on all missing edges incident to \(H\). Let \(H\) satisfy Proposition~\ref{p:selection}\ref{it:sized}, and classify each missing edge \(e\notin E(H)\) touching \(V(H)\) by its rank increment
\[
 j(e)=\ind_{\{e\subseteq V(H)\}}+\ind_{\{e\in\mathcal F\}} .
\]
Set \(v_e'=\wt_e\) if \(e\) connects \(V(H)\) to a new vertex, and \(v_e'=\min(\wt_e,N^\zeta)\) if both endpoints of \(e\) lie in \(V(H)\). Then for each \(j\in\{0,1,2\}\),
\begin{equation}\label{eq:boundarysum}
 \sum_{e:\,j(e)=j} v_e'\le N^\epsilon\mathcal E_j(H)\le N^{2\epsilon-\alpha j},
\end{equation}
where the sum runs over all missing edges touching \(V(H)\) with \(j(e)=j\). Indeed, since \(g(H)<G\) and \(d_{\rm size}(H)\le 100\), we have \(g(H)+2\le G+1\le R\) and \(k(H)+1\le\lfloor 300cL\rfloor\) once \(cL\ge 1\), so every one-edge extension \(H+e_l\) (with any stamp \(l\)) is admissible in~\eqref{eq:ratio}. Adding a new leaf leaves \(b\) unchanged, whereas adding an internal edge raises \(r_x\) by at most \(\ind_{\{x<\wt_e\}}\), so~\eqref{eq:capintegral} gives \(b(H+e)/b(H)\ge\min(1,N^\zeta/\wt_e)\). Moreover, by Lemma~\ref{l:join}, \(d_{\rm size}(H)\le 100\), \(cL\ge 1\), and \(B\ge 1\),
\[
 S(H+e)-S(H)
 \le \frac{2k(H)+1}{c^2L} + \frac{C L}{B}
 \le \frac{201}{c} + \frac{C L}{B}
 \le \epsilon L
\]
for \(B\) sufficiently large (depending on \(\epsilon\)) and then \(N\) sufficiently large at fixed \(c\). Thus \(\sum_l P(H+e_l)/P(H)\ge N^{-\epsilon}v_e'\), and summing over \(e\) with \(j(e)=j\) in~\eqref{eq:ratio} yields~\eqref{eq:boundarysum}.

In particular, every missing edge from \(H\) to a fresh vertex satisfies
\begin{equation}\label{eq:outside}
 \wt_e\le N^{2\epsilon},
\end{equation}
and every missing internal edge satisfies
\begin{equation}\label{eq:inside}
 \min(\wt_e,N^\zeta)\le N^{2\epsilon-\alpha}.
\end{equation}
Note that~\eqref{eq:outside} and~\eqref{eq:inside} hold deterministically for \(H\), even when \(H\) is selected after inspecting all edge weights.

\subsection{Times on cycles}\label{s:sync}
\enlargethispage{\baselineskip}

For \(0<p<r<1\), write \(I_e[p,r]\) for the interval between the \(p\)- and \(r\)-quantiles of the normalized time law \(\Omega_e/\wt_e\), and set \(I_e^0=I_e[1/4,3/4]\). On a marked edge these quantiles are fixed and \(\diam I_e^0=T/2\). On every unmarked edge the normalized law is \(\omega_e/w_e\), which has a strictly increasing continuous distribution function on \([-b_0,s]\); its quantiles therefore vary continuously with \(s\) by total-variation continuity. For a simple cycle \(C\), define
\begin{equation}\label{eq:span}
 \Delta(C)=\diam\bigcup_{e\in C} I_e^0,\qquad
 m(C)=\min_{e\in C}\wt_e .
\end{equation}

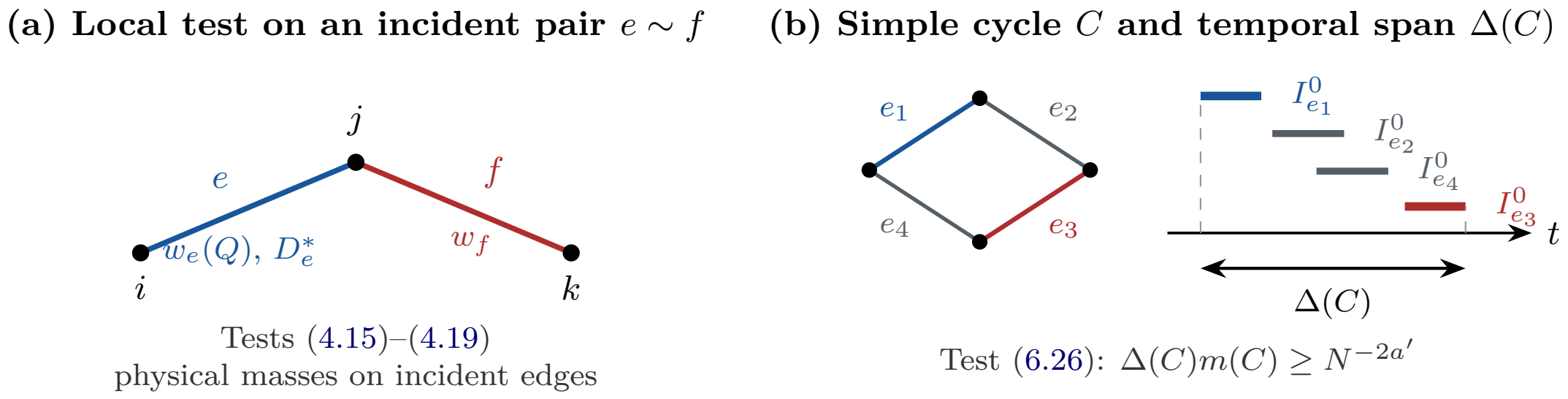
\begin{figure}[htbp]
\centering
\begin{tikzpicture}[>=Stealth, font=\footnotesize]
\begin{scope}[xshift=0cm]
  \node[font=\footnotesize\bfseries] at (0,2.15) {(a) Local test on an incident pair $e\sim f$};
  \coordinate (u) at (-1.95,0.1);
  \coordinate (v) at (0,0.92);
  \coordinate (w) at (1.95,0.1);
  \draw[figblue, line width=1.4pt] (u) -- node[above left=1pt] {$e$} (v);
  \draw[figred, line width=1.4pt] (v) -- node[above right=1pt] {$f$} (w);
  \node[figblue, font=\scriptsize] at (-1.05,0.12) {$w_e(Q),\, D_e^*$};
  \node[figred, font=\scriptsize] at (1.05,0.18) {$w_f$};
  \foreach \p in {u, v, w} {
    \fill[black] (\p) circle (2.2pt);
  }
  \node[below=2pt] at (u) {$i$};
  \node[above=3pt] at (v) {$j$};
  \node[below=2pt] at (w) {$k$};
  \node[font=\scriptsize, align=center, text=black!80] at (0,-0.85) {Tests \eqref{eq:Wtestloc}--\eqref{eq:Itestloc}\\ physical masses on incident edges};
\end{scope}

\begin{scope}[xshift=7.1cm]
  \node[font=\footnotesize\bfseries] at (0.2,2.15) {(b) Simple cycle $C$ and temporal span $\Delta(C)$};
  \coordinate (c1) at (-2.45,0.85);
  \coordinate (c2) at (-1.45,1.5);
  \coordinate (c3) at (-0.45,0.85);
  \coordinate (c4) at (-1.45,0.2);
  \draw[figblue, line width=1.2pt] (c1) -- node[above left=-1pt, font=\scriptsize] {$e_1$} (c2);
  \draw[figgray!90!black, line width=1.0pt] (c2) -- node[above right=-1pt, font=\scriptsize] {$e_2$} (c3);
  \draw[figred, line width=1.2pt] (c3) -- node[below right=-1pt, font=\scriptsize] {$e_3$} (c4);
  \draw[figgray!90!black, line width=1.0pt] (c4) -- node[below left=-1pt, font=\scriptsize] {$e_4$} (c1);
  \foreach \p in {c1,c2,c3,c4} {\fill[black] (\p) circle (2.0pt);}

  \draw[->, line width=0.7pt] (0.25,0.28) -- (3.55,0.28) node[right] {$t$};
  \draw[figblue, line width=2.2pt] (0.55,1.52) -- (1.10,1.52) node[right=3pt, font=\scriptsize] {$I_{e_1}^0$};
  \draw[figgray!90!black, line width=1.8pt] (1.20,1.18) -- (1.85,1.18) node[right=3pt, font=\scriptsize] {$I_{e_2}^0$};
  \draw[figgray!90!black, line width=1.8pt] (1.60,0.84) -- (2.25,0.84) node[right=3pt, font=\scriptsize] {$I_{e_4}^0$};
  \draw[figred, line width=2.2pt] (2.40,0.52) -- (2.95,0.52) node[right=3pt, font=\scriptsize] {$I_{e_3}^0$};
  \draw[dashed, figgray!70] (0.55,0.28) -- (0.55,1.52);
  \draw[dashed, figgray!70] (2.95,0.28) -- (2.95,0.52);
  \draw[<->, black, line width=0.8pt] (0.55,-0.04) -- node[below=1pt, font=\scriptsize] {$\Delta(C)$} (2.95,-0.04);
  \node[font=\scriptsize, text=black!80] at (0.35,-0.85) {Test \eqref{eq:span}: $\Delta(C)m(C)\ge N^{-2a'}$};
\end{scope}
\end{tikzpicture}
\caption{Two classes of forbidden configurations in Section~\ref{sec:part2}. (a) An incident pair $e\sim f$ governed by the local tests \eqref{eq:Wtestloc}--\eqref{eq:Itestloc} of Section~\ref{s:local}. (b) A simple cycle $C$ together with the interquartile intervals $I_e^0$ of its edge measures $\Omega_e/\wt_e$ and its temporal span $\Delta(C)$ in \eqref{eq:span}.}
\label{fig:localcycle}
\end{figure}

Throughout this subsection we assume~\eqref{eq:rankcontrol}, together with the local hypotheses and stopped-prefix bounds of Sections~\ref{encounter:tests} and~\ref{s:local} (including the secondary height bounds). Choose the capping exponent \(\zeta\) in the range
\[
 10\lambda\le\zeta<1/100 .
\]
For a finite collection of parameter pairs \(0<a'<b'<\lambda/10\), set \(k'=\lceil 10^4(G+1)^2/b'\rceil\) and assume \(a'k'\le 1/100\). For each pair, we test for the existence of a simple cycle \(C\) satisfying \(\Delta(C)m(C)\ge N^{-2a'}\) together with one of the following two properties:
\begin{enumerate}[label=\textup{(\roman*)}]
\item\label{it:syncsingle}
 the cycle \(C\) has at most \(k'\) edges and satisfies \(\wt_e\ge N^{b'}\) on every edge; or
\item\label{it:syncmulti}
 the cycle \(C\) lies inside a connected graph with at most \(k'\) edges, cycle rank at least two, and \(\wt_e\ge N^{-a'}\) on every edge.
\end{enumerate}
A \emph{strict occurrence} requires strict inequalities in all weight and span thresholds. Even though \(\Delta(C)\) need not be monotone in time, continuity excludes a strict occurrence at a first occurrence time \(t>0\), since every left neighbourhood meets \([0,t)\) (see Figure~\ref{fig:localcycle}).

\begin{lemma}\label{l:span}
At an occurrence of the cycle test, one can select two distinct edges \(e,f\) of \(C\) such that any times chosen from two designated quantile intervals on \(e\) and \(f\) are separated by at least \(\Delta(C)/3\). Specifically, on \(e\) this interval can be taken to be either \(I_e[1/10,1/5]\) or \(I_e[4/5,9/10]\), and on \(f\) either \(I_f[2/5,1/2]\) or \(I_f[1/2,3/5]\).

Moreover, for any unmarked isolated edge \(e\) with \(\wt_e\ge N^{-1/10}\), the second inequality below holds, and if in addition \(\hh_e\ge N^{-\psi/100}\), both hold:
\begin{equation}\label{eq:centralspan}
 I_e[1/10,9/10]\subset [\tau_e-C h_e,\tau_e+C h_e],
 \qquad h_e\preceq \diam I_e^0 .
\end{equation}
For a nonisolated unmarked edge of type~\ref{it:recent} in Proposition~\ref{p:local} with \(D_e^*>N^{-a/2}\), the interval \(I_e[1/10,9/10]\) is contained in a window of radius \(\Delta_0\) outside which the \(\omega_e\)-mass is at most \(N^{-1/1000}\).
\end{lemma}

\begin{proof}
Choose an edge attaining each endpoint of the union in~\eqref{eq:span} (these two edges may coincide), and select a further edge \(f\in C\) distinct from both choices. The median of \(f\) lies at distance at least \(\Delta(C)/2\) from one of these two extremes, attained on an edge \(e\ne f\). For the left extreme, pick \(I_e[1/10,1/5]\) on \(e\) and \(I_f[1/2,3/5]\) on \(f\); for the right extreme, reverse both choices. Quantile ordering preserves the full separation \(\Delta(C)/2\ge\Delta(C)/3\).

On an unmarked isolated edge, Lemma~\ref{l:pulse} bounds the normalized density by \(C_T L^2/h_e\), so its interquartile interval \(I_e^0\) has length \(\gtrsim h_e/L^2\). If \(\hh_e\ge N^{-\psi/100}\), then \(pQ_e=\sqrt{Q_e/(N\hh_e)}\le N^{-1/2+\psi/200}\) and \(\ssw_e/\hh_e\le N^{-3\psi/200}\) by~\eqref{encounter:unmarked}. Dividing~\eqref{encounter:tailnew} by \(w_e\) and using~\eqref{encounter:physical} shows that the mass fraction outside \([\tau_e-Mh_e,\tau_e+Mh_e]\) is at most \(CM^{-2}+o(1)\), hence strictly below \(1/10\) for large fixed \(M\), proving~\eqref{eq:centralspan}.

Finally, in case~\ref{it:recent}, we have \(A_0 L w_e\ge D_e^*>N^{-a/2}\), so the mass outside the window of radius \(\Delta_0\) is at most \(N^{-1/1000}=o(w_e)\) (as \(a/2<1/1000\)); since the normalized law is again \(\omega_e/w_e\), the interval \(I_e[1/10,9/10]\) lies inside this window.
\end{proof}

We now show that only the shortest successive gaps, up to the cycle rank, are needed to recover the factor \(b(D)\) of~\eqref{eq:cap}. For edges on cycles whose graph weights all exceed \(N^\zeta\) (which are unmarked and isolated under the hypotheses of Lemma~\ref{l:lags}), define the centre-displacement multiplier
\begin{equation}\label{encounter:clip}
 a_e(t)=
 \begin{cases}
 \min(1+|t-\tau_e|/h_e,w_e/N^\zeta),&
                        \hh_e\ge N^{-\psi/100},\\
 w_e/N^\zeta,&\hh_e<N^{-\psi/100},
 \end{cases}
\end{equation}
and set \(a_e(t)=1\) on all other edges.

\begin{lemma}\label{l:lags}
Suppose that there is no strict occurrence of the cycle test for one of the parameter choices above, and take the fixed tree size in~\eqref{eq:smalltree} to be at least \(k'\), with \(\delta_*<1/10\). Let \(D\) be any simple graph on the \(N\) labels of cycle rank at most \(R\) (possibly disconnected), and assign times \(s_e\in[0,s]\) to its \(n\ge 1\) edges. Let \(J\) be the index set of the \(\min(R,n-1)\) shortest successive gaps \(d_j\) in the sorted list of these times, and let \(U\) denote the set of edges in \(D\) belonging to some cycle of \(D\) whose edges all have weight greater than \(N^\zeta\). Then, for all sufficiently large \(N\) (depending on the parameter choices and background constants),
\begin{equation}\label{eq:lagcap}
 \prod_{j\in J}\min(1,N^\zeta d_j)
 \ \le\ b(D)\prod_{e\in U}
          a_e(s_e),\qquad |U|\le R k'.
\end{equation}
\end{lemma}

\begin{proof}
Every connected component of the subgraph \(\{\wt_e>N^\zeta\}\) has fewer than \(k'\) vertices, because a tree of \(k'-1\) such edges would violate~\eqref{eq:smalltree} (as \((k'-1)\zeta>1+\delta_*\)). Since the fundamental cycles of a spanning forest cover all cyclic edges, we obtain \(|U|\le Rk'\). For every simple cycle \(C\subseteq U\), the absence of a strict occurrence of test~\ref{it:syncsingle} gives
\[
 m(C)\Delta(C)\le N^{-2a'}.
\]
In particular, \(U\) contains no marked edge (which would force \(\Delta(C)\ge T/2\)), and no weight enlargement reaches \(N^\zeta\), so every edge \(e\in U\) is isolated by Proposition~\ref{p:local}\ref{it:large}.

\medskip
\noindent\emph{The highest cycle level of an edge.}
For each \(e\in U\), set \(b_e=\max_{C\ni e}m(C)\) over simple cycles \(C\subseteq U\). Applying~\eqref{eq:centralspan} to a maximizing cycle yields \(b_e h_e\preceq N^{-2a'}\). For any level \(x>N^\zeta\), the subgraph \(\{e\in U:b_e>x\}\) consists precisely of the cyclic edges with weight above \(x\), and therefore has cycle rank \(r_x(D)\).

Now replace each \(b_e\) by \(b_e/a_e(s_e)\). On any cycle \(C\) whose edges all satisfy \(b_e/a_e(s_e)>x\), we have \(a_e(s_e)<b_e/x<w_e/N^\zeta\) (since \(b_e\le\wt_e=w_e\)), which rules out both the second branch and the cap in~\eqref{encounter:clip}. Hence \(\hh_e\ge N^{-\psi/100}\) and \(a_e(s_e)=1+|s_e-\tau_e|/h_e\), giving
\[
 x\big(h_e+|s_e-\tau_e|\big)< b_e h_e\preceq N^{-2a'}=o(1).
\]
By~\eqref{eq:centralspan}, each median lies within \(O(h_e)=o(1/x)\) of \(\tau_e\), and since \(m(C)>x\), the medians on \(C\) lie within \(\Delta(C)\le N^{-2a'}/x=o(1/x)\) of one another. For large \(N\), all assigned times \(s_e\) on \(C\) therefore lie in an interval of length at most \(1/x\).

Cutting the sorted list of all \(n\) times at every gap strictly larger than \(1/x\) splits the edges into runs, and every cycle surviving above level \(x\) lies entirely inside a single run. Retaining only the earliest surviving edge in each run breaks all surviving cycles while removing at most one edge per uncut gap. Since the surviving cycle rank is also at most \(R\), accounting for the edges lowered across \(x\) yields
\[
 r_x(D)\le \#\{j\in J:d_j\le 1/x\}
       +\sum_{e\in U}\ind_{\{b_e/a_e(s_e)\le x<b_e\}} .
\]
If some gap \(d_j\) (\(j\in J\)) vanishes, then~\eqref{eq:lagcap} is trivial. Otherwise, integrating against \(\dd x/x\) over \((N^\zeta,\infty)\) and invoking~\eqref{eq:capintegral} gives
\[
 -\log b(D)\le -\sum_{j\in J}\log\min(1,N^\zeta d_j)
                    +\sum_{e\in U}\log a_e(s_e),
\]
and exponentiating establishes~\eqref{eq:lagcap}.
\end{proof}

\subsection{Choosing which relative phases to keep}\label{s:reduce}
\enlargethispage{\baselineskip}

In Section~\ref{sec:part3}, the edges of a spanning forest of \(H\) will supply our relative-phase coordinates, while the omitted edges are estimated with those coordinates fixed. This subsection carries out two deterministic graph constructions:
\begin{enumerate}[label=\textup{(\Roman*)}]
 \item \emph{Subgraph enlargement (Lemma~\ref{l:grow}):} in the specified case~\ref{it:seed}, grow a stopping-test seed \(A_0'\) into a maximal bounded subgraph \(A\) with \(k(A)\le k_{\rm lim}\) and \(g(A)<G\).
 \item \emph{Forest reduction (Proposition~\ref{p:reduce}):} contract chosen distinguished edges into blocks, collapse \(A\) (when present), and remove fewer than \(2G\) edges via a three-rule priority procedure to obtain a rooted spanning forest together with a restored spanning tree \(D\).
\end{enumerate}

\paragraph{Fixed parameter list.}
Assume throughout that the cycle tests of Section~\ref{s:sync} have no strict occurrences for a finite collection of parameter triples \((b',a',k')\), and fix from it an ordered list of \(4G+10\) triples \((b_j,a_j,k_j)\). Writing \(b_{\min}=\min b'\) and \(k_{\max}=\max k'\) over the whole collection, we require
\begin{equation}\label{eq:reducelist}
 b_{\min}\le b_j<\frac{\lambda}{10},\qquad
 a_j<\alpha<10^{-7}(G+1)^{-4},\qquad
 0<\eta_0<\frac{1}{100},\qquad
 \delta_*<\frac{a}{100}.
\end{equation}
We invoke~\eqref{eq:smalltree} for all trees of size up to
\[
 k_{\rm lim}=\lceil (G+4)(k_{\max}+2)+100/\eta_0\rceil,
\]
taking \(B\) sufficiently large in terms of \(k_{\rm lim}\).

\paragraph{Enlarging a specified subgraph.}
For any edge set \(E\), define its \emph{negative contribution} by
\[
 \nu^-(E):=\sum_{e\in E}(-\log_N \wt_e)_+.
\]
Given a stopping-test occurrence, we first form the initial seed subgraph \(A_0'\):
\begin{itemize}
 \item \emph{Local tests~\eqref{eq:Wtestloc}--\eqref{eq:Itestloc}:} take \(A_0'=\{e,f\}\) (choosing any \(f\sim e\) in~\eqref{eq:Itestloc}).
 \item \emph{Cycle tests (Section~\ref{s:sync}):} take \(A_0'\) to be the simple cycle \(C\) in~\ref{it:syncsingle} or the connected graph in~\ref{it:syncmulti}.
 \item \emph{Marked/unmarked tests~\eqref{encounter:C}--\eqref{encounter:Pm} and launch tests:} for~\eqref{encounter:C}--\eqref{encounter:Pm}, take \(A_0'\) to consist of the tested edge \(e\) together with a witnessing neighbour in~\eqref{encounter:Pm} or in the neighbour alternatives of~\eqref{encounter:C} and~\eqref{encounter:U}, using charge \(1\), graph weights, and no prescribed removal. The unmarked tested edge satisfies \(\hh_e\ge N^{-v_0/20}\) in~\eqref{encounter:U}, \(\hh_e\ge N^{\xtr/2}\) in~\eqref{encounter:Pp}, and \(\hh_e\ge N^{-2\xtr}\) in~\eqref{encounter:Pm}, so by~\eqref{encounter:physical} and~\eqref{encounter:boost} its graph weight equals its physical weight and is at least \(N^{-\psi}\); after enlargement, the total negative contribution is at most \(l:=\delta_A+\psi\), and on trees all added weights exceed \(1\) with \(n_A=0\). For the second launch test of Section~\ref{launch:stops}, take its tree as the seed, and for the first launch test specify a single maximal incident edge below (unless excluded directly); in either launch test, the seed has size at most \(302\) and negative contribution at most \(604\alpha_0\).
\end{itemize}
We claim that every seed obeys
\begin{equation}\label{eq:seedneg}
 \nu^-(E(A_0'))\le \frac{6}{5}\,.
\end{equation}
Indeed, for the local tests at most one edge can contribute: since \(Q,q^0\ge N^{-1/3}\) on occupied scales, the neighbour in~\eqref{eq:Wtestloc}--\eqref{eq:Rtestloc} and the tested edge in~\eqref{eq:Ptestloc}--\eqref{eq:Itestloc} have weight at least \(1\), while every edge satisfies \(\wt_e\ge w_e\gtrsim(NL)^{-1}\) by the initial term of~\eqref{eq:w} and compact support. For cycle tests we use \(a'k'\le 1/100\), and the remaining seeds satisfy the bounds just recorded.

Starting from \(A=A_0'\), iteratively enlarge \(A\) by applying either operation whenever possible:
\begin{enumerate}[label=\textup{(\arabic*)}]
 \item\label{it:growone}
  \emph{Heavy attachment:} adjoin a new edge \(e\) incident to \(V(A)\) with \(\wt_e>N^{\eta_0}\).
 \item\label{it:growcycle}
  \emph{Cycle-rank extension:} adjoin at most \(k_{\max}\) new edges so that the union is connected with strictly larger cycle rank, with every new edge obeying \(\wt_e\ge N^{-4\alpha}\) and all but at most \(100(G+1)^2\) of them obeying \(\wt_e\ge N^{b_{\min}}\).
\end{enumerate}

\enlargethispage{\baselineskip}
\begin{lemma}\label{l:grow}
For sufficiently large \(N\) (depending on \(c,k_{\rm lim}\)), the enlargement procedure terminates, and the resulting graph \(A\) satisfies
\[
 k(A)\le k_{\rm lim},\qquad g(A)<G,\qquad
 b(A)\prod_{e\in E(A)}\wt_e\ge N^{-2}.
\]
Moreover, the total negative contribution added during the enlargement obeys \(\nu^-(E(A)\setminus E(A_0'))\le 400(G+1)^3\alpha\).
\end{lemma}

\begin{proof}
Expose the seed and each subsequent addition one edge at a time, preserving connectivity. Write \(J\) for the current graph and \(h\) for the number of new vertices introduced by~\ref{it:growone}, and stop if \(g(J)\ge G\) or \(h=\lceil 100/\eta_0\rceil\). Up to the first stop, we have \(g(J)\le G+1\) since each edge increases rank by at most \(2\). Every completed operation other than these \(h\) attachments raises the cycle rank, so at most \(G+1\) such operations have started (including a possible unfinished one), giving
\[
 k(J)\le k_{\max}+2+(G+1)k_{\max}+h\le k_{\rm lim}-k_{\max}.
\]
Only operations of type~\ref{it:growcycle} can add negative contributions, each at most \(100(G+1)^2\cdot 4\alpha\); their total is at most \(400(G+1)^3\alpha\), whence \(\nu^-(E(J))<3/2\) by~\eqref{eq:seedneg} and~\eqref{eq:reducelist}.

The \(h\) attachment edges form a forest above weight \(N^{\eta_0}\), so a maximum spanning tree of \(J\) spans every component above this threshold and therefore contains at least \(h\) edges of weight exceeding \(N^{\eta_0}\), while every remaining edge and every capped chord still contributes at least \(\min(1,\wt_e)\). Since \(u(J)\le 2k_{\rm lim}\), choosing \(B\) and then \(N\) sufficiently large gives \(S(J)\le L/2\) for every stamping. Summing over stampings in~\eqref{eq:rankcontrol} yields
\[
 N^{t_{g(J)}}\ge Z_{g(J)}\ge N^{-1/2} b(J)\prod_{e\in J}\wt_e
 \ge N^{\eta_0 h-2}.
\]
Consequently, \(t_{g(J)}\ge -2>-30\) and \(\eta_0 h\le 3+\delta<100\), excluding both stopping conditions. Because each step adds at least one edge, the procedure terminates, and the same lower bound gives \(b(A)\prod_{e\in E(A)}\wt_e\ge N^{-2}\).
\end{proof}

\paragraph{Reduction to a forest.}
\enlargethispage{\baselineskip}
Take a graph \(H\) satisfying Proposition~\ref{p:selection}\ref{it:sized}--\ref{it:present}, using the enlarged subgraph \(A\) of Lemma~\ref{l:grow} in case~\ref{it:seed}, and assume \(2\epsilon<\min(\eta_0,\zeta,1/10)\). We carry out the reduction on the associated multigraph.

\paragraph{Marks in the forest.}\label{s:markforest}
Every marked edge touching \(H\) belongs to \(H\) by~\eqref{eq:outside} and~\eqref{eq:inside}, and every marked edge touching \(A\) belongs to \(A\) by~\ref{it:growone}, since \(\gam>\max(2\epsilon,\eta_0,b_+)\). On the initial event of Section~\ref{s:count}, the marks form a matching. By~\eqref{encounter:C} and~\eqref{encounter:boost}, every marked edge strictly outweighs every incident edge; hence a mark can neither be weak, nor eligible for degree-two deletion, nor prescribed for removal, nor minimal on a cycle. All marks therefore remain in the forest, and none can belong to a synchronized cycle because their interquartile span is \(T/2\).

\begin{figure}[htbp]
\centering
\begin{tikzpicture}[>=Stealth, font=\footnotesize]
\begin{scope}[xshift=-4.05cm]
  \node[font=\footnotesize\bfseries] at (0,3.00) {(a) Two-phase pipeline in case~\ref{it:seed}};

  \node[draw=figgray!80, fill=figgray!6, rounded corners=3pt, line width=0.85pt,
        minimum width=5.8cm, inner sep=4pt, align=center] (s1) at (0,2.10) {%
    \textbf{Setup:} contract chosen \(\mathcal F\)-edges into blocks;\\
    collapse \(A\) to retained root \(r_A\)
  };

  \node[draw=figblue, fill=figblue!8, rounded corners=3pt, line width=0.95pt,
        minimum width=5.8cm, inner sep=4pt, align=center] (s2) at (0,0.52) {%
    \textbf{Phase 1 (Exterior \(H/A\)):}\\
    prune non-root leaves; apply \ref{it:unweak}\(\to\)\ref{it:unord}\(\to\)\ref{it:unsync}\\
    until \((H/A)\setminus X\) is acyclic {\scriptsize(budget \(2d(H/A)\))}
  };

  \node[draw=figteal, fill=figteal!9, rounded corners=3pt, line width=0.95pt,
        minimum width=5.8cm, inner sep=4pt, align=center] (s3) at (0,-1.12) {%
    \textbf{Phase 2 (Interior \(A\)):}\\
    expand \(r_A\) and apply any prescribed deletion\\
    run unrooted \ref{it:unweak}\(\to\)\ref{it:unord}\(\to\)\ref{it:unsync} {\scriptsize(budget \((2d(A)-1)_+\))}
  };

  \node[draw=figred!85, fill=figred!7, rounded corners=3pt, line width=0.95pt,
        minimum width=5.8cm, inner sep=4pt, align=center] (s4) at (0,-2.58) {%
    \textbf{Output} rooted spanning forest\\
    \(+\) restore deleted bridges \(\Rightarrow\) tree \(D\) (\(D\cap A\) spans \(A\))
  };

  \draw[->, line width=0.9pt, figgray!90!black] (s1.south) -- (s2.north);
  \draw[->, line width=0.9pt, figblue] (s2.south) -- (s3.north);
  \draw[->, line width=0.9pt, figteal] (s3.south) -- (s4.north);
\end{scope}

\begin{scope}[xshift=3.80cm]
  \node[font=\footnotesize\bfseries] at (0.05,3.00) {(b) Priority rules \ref{it:unweak} \(\to\) \ref{it:unord} \(\to\) \ref{it:unsync} at stage \(j\)};

  \draw[figgray!45, rounded corners=3pt, fill=figgray!4] (-3.75,1.40) rectangle (3.85,2.58);
  \node[anchor=west, font=\scriptsize\bfseries, text=figblue] at (-3.55,2.32) {\ref{it:unweak} Weak edge};
  \node[anchor=west, font=\scriptsize] at (-3.55,1.94) {Delete any \(e\) with \(\wt_e\le N^{-a_j}\)};
  \node[anchor=west, font=\scriptsize, text=figgray!85!black] at (-3.55,1.62) {(highest priority; any core edge)};
  \coordinate (aL) at (1.80,1.98);
  \coordinate (aR) at (3.40,1.98);
  \draw[figred, dashed, line width=1.1pt] (aL) -- node[above=2pt, font=\scriptsize] {$e$} (aR);
  \fill[black] (aL) circle (2.0pt);
  \fill[black] (aR) circle (2.0pt);

  \draw[figgray!45, rounded corners=3pt, fill=figgray!4] (-3.75,-0.45) rectangle (3.85,1.20);
  \node[anchor=west, font=\scriptsize\bfseries, text=figteal] at (-3.55,0.92) {\ref{it:unord} Degree-\(2\) edge};
  \node[anchor=west, font=\scriptsize] at (-3.55,0.54) {\(\wt_e\le N^{b_j}\) joining two \(\deg 2\)};
  \node[anchor=west, font=\scriptsize] at (-3.55,0.20) {non-root blocks \(\Rightarrow\) prune};
  \node[anchor=west, font=\scriptsize, text=figgray!85!black] at (-3.55,-0.14) {ends first or lock a common edge};
  \coordinate (b0) at (1.45,0.40);
  \coordinate (b1) at (2.10,0.40);
  \coordinate (b2) at (2.92,0.40);
  \coordinate (b3) at (3.57,0.40);
  \draw[figblue, line width=1.05pt, ->] (b0) -- (b1);
  \draw[figred, dashed, line width=1.1pt] (b1) -- node[above=2pt, font=\scriptsize] {$e$} (b2);
  \draw[figblue, line width=1.05pt, ->] (b3) -- (b2);
  \fill[black] (b0) circle (1.8pt);
  \fill[figteal] (b1) circle (2.3pt);
  \fill[figteal] (b2) circle (2.3pt);
  \fill[black] (b3) circle (1.8pt);
  \node[below=3pt, font=\scriptsize, figteal] at (b1) {$\deg 2$};
  \node[below=3pt, font=\scriptsize, figteal] at (b2) {$\deg 2$};

  \draw[figgray!45, rounded corners=3pt, fill=figgray!4] (-3.75,-3.02) rectangle (3.85,-0.65);
  \node[anchor=west, font=\scriptsize\bfseries, text=figred!90!black] at (-3.55,-0.94) {\ref{it:unsync} Synchronized MST chords};
  \node[anchor=west, font=\scriptsize] at (-3.55,-1.32) {If \ref{it:unweak}, \ref{it:unord} fail: unrooted core,};
  \node[anchor=west, font=\scriptsize] at (-3.55,-1.66) {\(|E|<k_j\); keep MST (\(\wt_f\ge \wt_e\)),};
  \node[anchor=west, font=\scriptsize] at (-3.55,-2.00) {omit all chords simultaneously:};
  \node[anchor=west, font=\scriptsize, text=figred!90!black] at (-3.55,-2.42) {$\Delta(C_e)\,\wt_e\le N^{-2a_j}$};
  \coordinate (c1) at (1.78,-1.44);
  \coordinate (c2) at (2.60,-1.04);
  \coordinate (c3) at (3.42,-1.44);
  \coordinate (c4) at (3.06,-2.32);
  \coordinate (c5) at (2.14,-2.32);
  \draw[figblue, line width=1.15pt] (c1) -- (c2) -- (c3) -- (c4) -- (c5);
  \draw[figred, dashed, line width=1.05pt] (c5) -- (c1);
  \draw[figred, dashed, line width=1.05pt] (c2) -- (c4);
  \foreach \p in {c1,c2,c3,c4,c5}{\fill[black] (\p) circle (1.9pt);}
  \node[anchor=east, font=\scriptsize, figblue] at (3.68,-2.72) {MST solid / chords dashed};
\end{scope}
\end{tikzpicture}
\caption{Overview of the forest reduction in Proposition~\ref{p:reduce}. \textup{(a)}~In case~\ref{it:seed}, exterior reductions on the collapsed graph~\(H/A\) run first so that \((H/A)\setminus X\) becomes acyclic before expanding~\(A\) and reducing internally. \textup{(b)}~On each nonempty core, rules~\ref{it:unweak}--\ref{it:unsync} fire in decreasing priority; failure of~\ref{it:unweak} and~\ref{it:unord} forces the core to be unrooted and bounded by~\(k_j\), enabling simultaneous MST chord removal.}
\label{fig:reduce}
\end{figure}
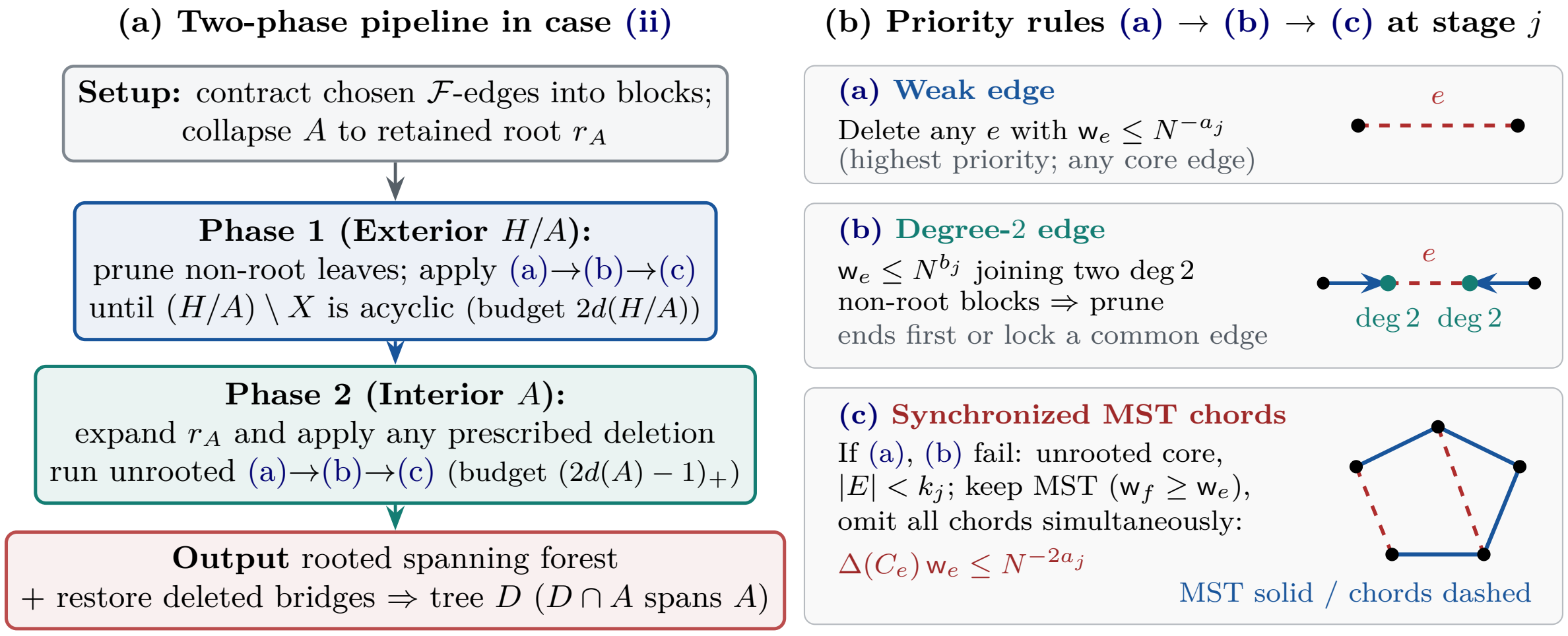

Contract any chosen subset of marks into two-vertex blocks, leaving all other vertices as singletons; simplicity of \(H\) allows parallel edges but no loops after contraction. In the exterior phase of case~\ref{it:seed}, collapse \(A\) to a retained root \(r_A\) (allowing loops at \(r_A\)). Count vertex degrees with multiplicity (twice for a loop), and recursively prune vertices of degree at most \(1\) to form the \emph{core}, always retaining \(r_A\) and forbidding it as an endpoint in a degree-two deletion (see Figure~\ref{fig:reduce}).

\begin{proposition}\label{p:reduce}
There exists a spanning forest on \(V(H)\), equipped with a root in each component, such that every contracted edge belongs to the forest, fewer than \(2G\) edges of \(H\) are omitted, and the omitted edges are removed sequentially by applying the first applicable rule below (advancing the single list index \(j\) once per rule application):
\begin{enumerate}[label=\textup{(\alph*)}]
 \item\label{it:unweak} \emph{Weak edge:} remove an edge with \(\wt_e\le N^{-a_j}\).
 \item\label{it:unord} \emph{Degree-two edge:} remove an edge with \(\wt_e\le N^{b_j}\) joining two degree-\(2\) blocks in the current core. The other edge incident to each block stays in the forest and enters that block (oriented away from the root); if those two edges coincide, one block is the root and that common edge enters the other block.
 \item\label{it:unsync} \emph{Synchronized chords:} in a remaining connected core, simultaneously omit all chords of a maximum spanning tree. For each chord \(e\), its lifted tree path in \(H\) uses forest edges (including any contracted edges) with \(\wt_f\ge \wt_e\), and its lifted simple cycle \(C_e\) obeys
 \begin{equation}\label{eq:syncchord}
   \Delta(C_e)\,\wt_e\le N^{-2a_j}.
 \end{equation}
\end{enumerate}
Furthermore:
\begin{enumerate}[label=\textup{(\roman*)}]
 \item \emph{Optional prescribed removal and restored tree \(D\):} prior to the reductions internal to \(A\), one may prescribe the removal of a single unmarked edge \(e\) on a cycle of \(A\) satisfying either \(\wt_e\le N^{2\lambda}\) or the outer-quantile exception of Section~\ref{s:outer}. Restoring precisely those removed edges that were bridges at the moment of removal produces a spanning tree \(D\) of \(H\) (whose restriction \(D\cap A\) spans \(A\) in case~\ref{it:seed}). Excluding the prescribed edge in both assertions, every edge outside \(D\) with \(\wt_e>N^{2\lambda}\) (and indeed every such edge with \(\wt_e>N^{\max b_j}\)) is removed by~\ref{it:unsync}. The exceptional outer-quantile deletion is estimated separately in Section~\ref{s:outer} and in the cycle estimates below.
 \item \emph{Hierarchy in the specified case~\ref{it:seed}:}
 \begin{itemize}
  \item all reductions outside \(A\) precede all reductions inside \(A\);
  \item every forest component meeting \(A\) is rooted in \(A\), and every forest path between vertices of \(A\) stays inside \(A\);
  \item for any edge \(e\notin E(D)\cup E(A)\), its \(D\)-path either uses no edge of \(A\) or contains at least \(8\) edges outside \(A\);
  \item if \(d(A)=1\) and no removal is prescribed, we may omit a least-weight edge of the unique cycle of \(A\).
 \end{itemize}
\end{enumerate}
\end{proposition}

\enlargethispage{\baselineskip}
\begin{proof}
We retain all pruned edges in the forest. In case~\ref{it:seed}, we first reduce the collapsed graph \(H/A\), then execute any prescribed cycle deletion in \(A\), and finally reduce \(A\) internally; only the component containing \(r_A\) has a retained root. On each nonempty core, we apply the first applicable rule among~\ref{it:unweak}--\ref{it:unsync} and prune again with the orientation priorities of Step~5 below. A single common index \(j\) advances once per rule application, counting a simultaneous chord batch in~\ref{it:unsync} once and counting neither pruning nor a prescribed deletion.

\medskip
\noindent\emph{Step 1. Counting omissions.}
For any component \(C\), define the potential \(\Phi(C)=2d(C)\) if \(C\) contains \(r_A\) and \(\Phi(C)=(2d(C)-1)_+\) otherwise. In the sum of potentials over components, pruning leaves \(\Phi\) unchanged. Each nonbridge deletion decreases the cycle rank by \(1\) and therefore lowers the potential sum by at least \(1\) (counting every chord of a batch separately). A bridge deletion preserves total cycle rank while creating one additional unrooted component of positive cycle rank (any unrooted tree side would already have been pruned away), and thus also lowers the potential sum by \(1\). Since \(d(H/A)+d(A)=d(H)\), the initial potential is at most \(2d(H)\le 2g(H)<2G\) in both cases, bounding the total number of omitted edges and ensuring that the parameter list suffices.

\medskip
\noindent\emph{Step 2. Restoring bridges.}
Reversing the deletions in order maintains a spanning tree in each component, since only a bridge merges two components. In the exterior phase, collapsing the connected subgraph \(A\) preserves bridge status. Once the exterior deletions \(X\) are complete, \((H/A)\setminus X\) is acyclic, so no exterior path joins distinct vertices of \(A\); internal bridge status is therefore determined within \(A\) alone, and \(D\cap A\) spans \(A\).

\medskip
\noindent\emph{Step 3. Size of a core left for~\ref{it:unsync}.}
Suppose a connected core \(K\) with \(v\) blocks and cycle rank \(d\) reaches rule~\ref{it:unsync}. Because only \(r_A\) may have degree \(1\), we have \(1\le d<G\) and \(\sum_{x\in K}(\deg_K x-2)_+\le 2d-1\). Hence at most \(3(2d-1)+2\le 6d\) edges of \(K\) meet either \(r_A\) or a block of degree at least \(3\). By failure of rules~\ref{it:unweak} and~\ref{it:unord}, every edge of \(K\) has weight exceeding \(N^{-a_j}\), and every edge outside these at most \(6d\) edges has weight exceeding \(N^{b_j}\).

We claim that \(v\le m':=\lceil 4/b_j\rceil+6d\). Otherwise, choose a subtree of \(m'\) edges in \(K\) (starting at \(r_A\) if present), lift each paired block by its contracted edge (of weight exceeding \(1\)), and expand \(r_A\), if present, by a spanning tree of \(A\). By the proof of Lemma~\ref{l:grow}, expanding \(A\) uses at most \(k_{\rm lim}-k_{\max}\) edges of weight product at least \(N^{-3/2}\). Since \(2m'+1<k_j\le k_{\max}\), the lifted tree falls within the size limit of~\eqref{eq:smalltree}, yet its weight product exceeds
\[
 N^{(m'-6d)b_j-6d a_j-3/2}>N^2,
\]
contradicting~\eqref{eq:smalltree}. This establishes \(v\le m'\). Lifting all of \(K\) therefore uses at most \(2m'+d-1<k_j\) edges outside \(A\). If \(r_A\) were present in \(K\), adjoining these edges to \(A\) would raise its cycle rank by \(d\ge 1\), with all added weights at least \(N^{-4\alpha}\) and all but at most \(6d\) above \(N^{b_{\min}}\), contradicting maximality of \(A\) under~\ref{it:growcycle}. Thus \(K\) is necessarily unrooted.

\medskip
\noindent\emph{Step 4. Synchronization.}
On this unrooted core \(K\), we keep a maximum spanning tree permanently and delete all its chords simultaneously. By the exchange property of maximum spanning trees, and because every contracted edge strictly outweighs its uncontracted neighbours, each omitted chord is minimal on its lifted fundamental cycle. If \(d=1\), every block of \(K\) has degree \(2\) and there are no loops; failure of~\ref{it:unord} then forces every edge weight above \(N^{b_j}\) (including for a parallel pair), so cycle test~\ref{it:syncsingle} applies. When \(d\ge 2\), cycle test~\ref{it:syncmulti} applies to the lifted core. Absence of strict occurrences yields~\eqref{eq:syncchord} in both cases.

\medskip
\noindent\emph{Step 5. Orientations and expansion of \(A\).}
\begin{itemize}
 \item \emph{After rule~\ref{it:unord}:} each active block carries a rooted tree consisting of itself and all branches previously stripped onto it; stripping a leaf attaches its entire carried tree to its surviving neighbour. If the remaining incident edges at the two degree-\(2\) end blocks are distinct, we strip both end blocks immediately, retaining their other incident edges as entering edges. Their carried trees are disjoint, neither parent lies in either tree, and both become complete descendant subtrees in the final forest (even if they share a parent or the deleted edge disconnects the core). If the remaining incident edge \(g\) is common to both end blocks, then the active component consists solely of these two blocks; we freeze it, designate one block as root, and orient \(g\) into the other, so the two pre-join trees are disjoint and together exhaust the frozen component. In either case, no later deletion (including any simultaneous chord batch) touches these trees.
 \item \emph{General pruning and reattachment:} all other non-root leaves are pruned inward towards the surviving core or \(r_A\) (designating a final surviving vertex as root whenever an unrooted component reduces to a tree). Reattaching pruned leaves in reverse order preserves all edge orientations.
 \item \emph{Expanding \(A\):} because \((H/A)\setminus X\) is acyclic, each exterior branch remaining after deleting \(r_A\) attaches at a unique vertex \(a_0\in A\). When Phase~2 decomposes \(A\) into forest components \(A_1,\ldots,A_t\) with roots \(r_i\in A_i\), replacing \(r_A\) by the root \(r_i\) of the component containing \(a_0\) preserves all exterior pruned-edge and rule~\ref{it:unord} orientations, keeps every component meeting \(A\) rooted in \(A\), and keeps every forest path between vertices of \(A\) inside \(A\). Neither exterior end block in rule~\ref{it:unord} can be \(r_A\), nor can its stripped tree contain \(r_A\); hence all later prescribed and internal deletions miss both trees, and expansion attaches the branches outward from \(A\). For an internal deletion, the attached exterior branches are included in its carried trees, and all exterior and prescribed deletions occurred earlier, proving exclusion of later endpoints in the expanded forest as well.
\end{itemize}

\medskip
\noindent\emph{Step 6. Exterior chords and the rank-one choice.}
If the \(D\)-path of an edge \(e\notin E(D)\cup E(A)\) uses an edge of \(A\), then its intersection with \(A\) is connected because \(D\cap A\) spans \(A\). Adjoining \(e\) and the exterior edges of its \(D\)-path to \(A\) increases the cycle rank, and every added edge has weight at least \(N^{-4\alpha}\) by Proposition~\ref{p:selection}\ref{it:present}; seven or fewer exterior path edges would therefore allow~\ref{it:growcycle}, contradicting maximality of \(A\).

Finally, if \(d(A)=1\) with no prescribed removal, the unrooted block core of \(A\) is a single cycle (possibly a parallel pair), which lifts to the unique cycle of \(A\). A least-weight cycle edge is uncontracted by the strict neighbour inequality for marks. We delete it under~\ref{it:unweak} if its weight is at most \(N^{-a_j}\); otherwise every block has degree \(2\), so we delete it under~\ref{it:unord} if its weight is at most \(N^{b_j}\), while above \(N^{b_j}\) its complement in the core is a maximum spanning tree and it is omitted under~\ref{it:unsync}.
\end{proof}

\clearpage
\part{Phase-Space Coordinates and Probability Estimates}\label{part:volume}

Because each edge of the forest is measured at its own time, Liouville's theorem does not control the phase-space volume directly, and we must estimate the Jacobian of the full measurement map. A velocity impulse leaves positions unchanged at the instant it acts, so every transfer from a velocity change to a later position change gains a factor of the intervening time. With the exterior initial phases, discrete choices, and measurement times held fixed, Proposition~\ref{p:coordinates} uses these time-weighted bounds to establish injectivity and an absolute Jacobian lower bound of \(1/2\). We then restore the deleted bridges and integrate over the tree variables: Proposition~\ref{p:plain} bounds the probability that a graph sum reaches its threshold at the stopping time, while Proposition~\ref{p:seedprob} reduces the probability of a test involving a specified subgraph to an integral over its root phase and relative measurements.

\section{Transfer estimates and measurement coordinates}\label{sec:part3}

In this section we develop the linearized transfer estimates and construct the measurement coordinate system on a selected graph \(H\). Section~\ref{s:words} sums repeated force insertions along chronological walks and proves the fixed-support integral bound (Lemmas~\ref{l:walkshape} and~\ref{l:walkintegral}). Section~\ref{s:external} uses these bounds to control the response and feedback from the exterior \(V^c\) (Proposition~\ref{p:outside}), and Section~\ref{s:diagonal} estimates phase propagation along selected paths and paired blocks (Proposition~\ref{p:diag}). In Section~\ref{s:pins} we specify the block contraction, outer-quantile convention, and admissible measurement times (Lemma~\ref{l:goodtimes}), and in Section~\ref{s:pinmoments} we record the resulting secant moment bounds at the measurements (Lemma~\ref{l:pinmoments}). Finally, Section~\ref{s:jacobian} establishes injectivity and the Jacobian lower bound \(1/2\) for the measurement map (Proposition~\ref{p:coordinates}), and Section~\ref{s:restore} bounds the phase difference upon restoring deleted bridges at the coarser scale \(P_0\) (Proposition~\ref{p:restore}).

\subsection{Chronological products of force differences}\label{s:words}

Each force insertion involves a single edge. By summing all repeated insertions before summing over distinct edges, we ensure that only one time per edge enters the graph estimate.

Compare two prefixes on the same labels and with the same parameters over their common interval \([0,s_*]\), where \(s_*\) is the shorter prefix length. Assume both prefixes satisfy~\eqref{eq:rankcontrol} and the hypotheses of Proposition~\ref{p:local}, with no strict local or cycle test, and let \(k_e\) denote the secant kernels of Lemma~\ref{l:secant} (which also bound the derivatives when the two copies coincide). Set
\[
 \sigma_0=\chi_1/5,\qquad \chi_1=\nu_1/1000 .
\]
Call an edge \(e\) \emph{regular} if it is unmarked and satisfies
\[
 m_e=\min_{\tau}\int_0^{s_*}|t-\tau|k_e(t)\dd t\le N^{-\sigma_0}.
\]
In the exterior comparison, the initial phases agree on \(V^c\) and crossing weights obey~\eqref{eq:outside} in both histories, so all crossing edges are regular by Lemma~\ref{transfer:mix}(i). Every remaining unmarked exterior edge satisfies \(m_e\le C\) independently of \(A_0\), with any exception to regularity lying in both angular matchings by Lemma~\ref{transfer:mix}(ii); together with the exterior marks, these nonregular edges form a matching by~\eqref{encounter:C} and Section~\ref{s:markforest}.

A \emph{walk} consists of \(l\ge 1\) steps \(i_{j-1},i_j\in e_j\) (allowing stays \(i_j=i_{j-1}\)); its connected support \(D\) is the graph formed by its \(n\ge 1\) distinct edges, and its weight is the integral over ordered times in \([0,s_*]\) (increasing or decreasing, the latter reducing to the former by reversing the step list) of
\begin{equation}\label{eq:word}
 \prod_{j=1}^l k_{e_j}(t_j)
 \prod_{j=1}^{l-1}|t_{j+1}-t_j|,
\end{equation}
where further domain restrictions only decrease the integral and the time gaps convert velocity impulses into position displacements.

\paragraph{Summing repeats.}
Assign one interval to each unmarked edge, centred at a minimizer \(\tau_e^*\) of its first moment. For a marked edge, treat each occupied common cell of~\eqref{pass:profile} separately as its own interval during this step. Within each interval, retain the occurrence nearest to its centre \(\tau_e^*\). If \(d_1,\ldots,d_{n'-1}\) denote the successive gaps between the \(n'\) retained times, then
\begin{equation}\label{eq:lagword}
 \prod_{j=1}^{l-1}|t_{j+1}-t_j|
 \le \prod_{p=1}^{n'-1} d_p
       \prod_{j\ \mathrm{not\ kept}}2|t_j-\tau_{e_j}^*|.
\end{equation}
Indeed, when deleting any non-retained time \(t_j\), the distance to its retained occurrence is at most \(2|t_j-\tau_{e_j}^*|\), so the adjacent gap on the side of the retained occurrence is also at most \(2|t_j-\tau_{e_j}^*|\); at an endpoint this pays directly for the lost gap, while in the interior \(ab\le(a+b)\min(a,b)\) merges the two adjacent gaps at that cost.

With the retained times fixed, order the extra occurrences within each interval; merging these ordered lists recovers the walk's edge sequence and retained indices up to null ties. Each step has at most two orientations, two starting vertices, and two endpoint choices. Hence on an interval \(I\) with moment \(m_I=\int_I|t-\tau_e^*|k_e(t)\dd t\), even weighting each extra occurrence by a multiplier \(z\ge 1\) and dropping the nearest-time constraint yields a factor at most
\[
 \sum_{r\ge 0}\frac{(4zm_I)^r}{r!}=\exp(4zm_I).
\]
We take \(z=N^{\sigma_0}\) on regular edges and \(z=1\) otherwise; any fixed factor per insertion merely adjusts the constant in the exponent, and translating or reflecting onto an elapsed-time axis preserves the estimate.

\paragraph{Marked edges.}
On each common cell of a marked edge, take as centre \(\tau_e^*\) the minimum-distance time of the copy with the larger initial scale \(Q\). Its radial profile gives \(Q|t-\tau_e^*|\lesssim r(t)\), so~\eqref{encounter:near} and~\eqref{encounter:physical} yield \(m_I\lesssim 1\). Among the occupied cell representatives of a mark, retain only the earliest one, merging the remaining gaps by the same deletion rule with the time horizon \(T\) replacing the distance bound. There are at most \(2^{J_0}\) choices of occupied cells, and by~\eqref{eq:mixholder}, \eqref{encounter:physical}, and~\eqref{encounter:C} the integrated kernel per cell is \(O(L^C N^{\beta_r})\). Thus, even within a prescribed stamp bin for the retained time, the total cost per exterior mark is at most
\[
 (C L^C N^{\beta_r})^{J_0}\le \frac{A_0 L N^\gam}{\lceil L\rceil}
\]
for large \(N\) by~\eqref{encounter:hier}, matching the artificial bin mass times \(A_0 L\) in either history. For a joint transfer on a mark with both heights at most \(N^{4\nu'}\),~\eqref{encounter:cellmass} and~\eqref{eq:mixholder} bound each cell mass by \(O(N^{4\nu'})\), so even on two ordered subintervals split at a fixed anchor the total cost is at most \(N^{8(J_0+1)\nu'}\).

\begin{lemma}\label{l:walkshape}
Suppose that \(D\) has \(n\ge 1\) edges and cycle rank at most \(R\), that at most \(M\) regular edges occur more than once, and (as above) that repeated nonregular edges form a matching. Assign to each edge the stamp of the time interval containing its kept occurrence, or the preceding stamp when available. If \(n\le 200c L\), then \(u(D)\le C_{R,M}\).
\end{lemma}

\begin{proof}
Contract all repeated edges of \(D\) into blocks, keeping parallel edges and loops. Suppressing consecutive duplicates in the walk produces \(q\) successive visits to \(v\) distinct blocks, joined by \(q-1\) distinct transition edges. Every unvisited block is a singleton attached by stays; retain one attachment edge per unvisited singleton. If \(a\) further uncontracted edges remain besides these attachments and transitions, the quotient multigraph has cycle rank
\[
 q-v+a\le R,
\]
because each unvisited singleton cancels its attachment in the count and contraction does not increase cycle rank. Set aside those \(a\) edges; restoring them later changes \(u\) by at most \(O(R)\) via Lemma~\ref{l:join}.

Flag the initial and terminal blocks, every revisited block, and every block containing a repeated regular edge. Since \(r\le 2(r-1)\) at any block visited \(r\ge 2\) times, flagged blocks account for at most \(2+2(q-v)+M\) visits. Inside the blocks, all repeated edges other than the at most \(M\) regular ones form a matching: at most \(2M\) of them meet regular edges inside their blocks, while each remaining matching edge forms a block by itself. Once the stay-leaves are pruned away, the total degree across all flagged blocks is therefore \(O(1+R+M)\).

Every unflagged visited block is visited exactly once, linking its entrance to its exit either directly or across a single matching edge (if entrance and exit coincide, the unused end of that matching edge is removed by the second pruning round). Consequently, every surviving contribution to~\eqref{eq:complex} outside the flagged blocks compares two consecutive edges in the chronological sequence of transitions and intervening joins. Since their kept times are monotone (even when an intervening join was repeated) and each step uses either the exact or preceding stamp bin, the normalized stamp variation is at most \(1+2n/\lceil L\rceil\le 401\), proving the lemma.
\end{proof}

\paragraph{Fixed supports.}
For walks satisfying Lemma~\ref{l:walkshape}, set
\[
 F(D)=b(D)
       \sum_{\substack{\text{stamps on }D\\u(D)\le C_*'}}
                         \prod_{e\in D} \wt_{e,l_e} ,
\]
with \(C_*'\) sufficiently large in terms of the fixed parameters, and define \(\widetilde F(D)\) analogously in the second copy. Put
\[
 J_n=\max(0,n-1-R),\qquad
 L_n(t)=\left(\frac{t}{J_n}\right)^{J_n},
\]
with the convention \(L_n(t)=1\) when \(J_n=0\).

\begin{lemma}\label{l:walkintegral}
Consider exterior walks under the two-history hypotheses at the start of this section: the initial phases agree on \(V^c\), every edge of \(D\) has at least one endpoint in \(V^c\), and crossings of the boundary of \(V\) obey~\eqref{eq:outside} in both histories (in particular, every edge wholly in \(V^c\) shares a common initial scale \(Q\)). Assume that the hypotheses of Lemma~\ref{l:walkshape} hold and that at least \(m_1\) regular edges occur more than once, where \(0\le m_1\le M\) is an integer. Then for fixed \(D\), the sum of the weights of all such walks over all lengths is bounded by
\begin{equation}\label{eq:wordbound}
 C_T L^{C'} (C A_0 L)^n L_n(T)\,
        N^{-m_1\sigma_0}\sqrt{F(D)\widetilde F(D)} .
\end{equation}
Here \(C_T,C'\) may depend on the fixed parameters (including \(A_0,R,M\) and the cycle tests), whereas the base constant \(C\) multiplying \(A_0 L\) can be taken independent of \(A_0\) for all sufficiently large \(N\) depending on \(A_0\). (This independence is used later when choosing \(A_0\) in the path estimates, whereas the separate fixed-parameter summation in Section~\ref{s:count} permits constants depending on the already chosen \(A_0\).)
\end{lemma}

\begin{proof}
Summing repeats as above leaves one time \(t_e\) per edge and extracts a factor \(N^{-m_1\sigma_0}\) upon dropping the multipliers \(z=N^{\sigma_0}\) on the at least \(m_1\) repeated regular edges. For the \(\min(R,n-1)\) shortest successive gaps, apply Lemma~\ref{l:lags} in each history using \(d_p\le\min(1,N^\zeta d_p)\); the remaining \(J_n\) gaps sum to at most \(T\) and thus have product at most \(L_n(T)\) by the arithmetic--geometric mean inequality. Taking the geometric mean of the bounds in the two histories gives
\[
 \prod_{p=1}^{n-1} d_p\le L_n(T)\sqrt{b(D)\widetilde b(D)}
     \prod_{e\in U\cup\widetilde U}\sqrt{a_e(t_e)\widetilde a_e(t_e)},
\]
where \(U,\widetilde U\) are the cyclic edge sets of Lemma~\ref{l:lags} and each multiplier equals \(1\) outside its own set.

\medskip
\noindent\emph{Edges on high-weight cycles.}
The union \(U\cup\widetilde U\) contains at most \(2Rk'\) edges; by~\eqref{eq:outside} every such edge lies wholly in \(V^c\) and hence shares the same initial scale \(Q\) across both copies. We claim that on each \(e\in U\cup\widetilde U\), integrating over the common prefix yields
\begin{equation}\label{encounter:mixgoal}
 \int k(t)\sqrt{a_e(t)\widetilde a_e(t)}\ddt
       \app\sqrt{\wt_e\widetilde{\wt}_e} .
\end{equation}
Suppress \(e\) and assume without loss of generality that the first copy lies in \(U\) (so it is isolated and unmarked with \(w=\wt>N^\zeta\)). When \(\hh\ge N^{-\psi/100}\), the contribution of the first copy's main interval is controlled directly by~\eqref{eq:widthmix}. On the remaining domain (off the main interval if \(\hh\ge N^{-\psi/100}\), and the entire prefix otherwise), put \(A=\ssw\) in the first case and \(A=\hh\) in the second, so that \(h(t)\le A\le 1\) and \(\hh A\le N^\xtr\) by~\eqref{encounter:unmarked}.

If both copies are isolated, bound \(\sqrt{a_e\widetilde a_e}\le\max(a_e,\widetilde a_e)\) and treat each active multiplier separately. For the first copy,~\eqref{encounter:cellmass} bounds the integral of \(k\) over the remaining domain by \(C\sqrt{A\widetilde\hh}\) (as in~\eqref{encounter:cross}); multiplying by \(w/N^\zeta\) and dividing by \(\sqrt{w\widetilde w}\) yields cost \(\app\sqrt{\hh A}/N^\zeta\lesssim 1\) via~\eqref{encounter:physical} and the shared scale \(Q\).

If instead the second copy is nonisolated, then it lies outside \(\widetilde U\), so \(\widetilde a_e\equiv 1\) and the multiplier on the remaining domain is at most \(\sqrt{w/N^\zeta}\). Splitting \(k(t)\lesssim N^{-1}(r^{-1}\widetilde r^{-2}+r^{-2}\widetilde r^{-1})\), the first term satisfies \(N^{-1}\int r^{-1}\widetilde r^{-2}\ddt\app\sqrt{\widetilde w}\) by~\eqref{encounter:cellmass} and~\eqref{eq:trace}. For the second term \(J=N^{-1}\int r^{-2}\widetilde r^{-1}\ddt\), bounding \(J\) first by \(I\sup\widetilde r^{-1}\) and then by \((\sup r^{-1})\sqrt{I\widetilde I}\) (using \(I\lesssim\ra\sqrt A\le\ra\), \(\sup r^{-1}\le\sqrt{NQA}\), and \(\widetilde I\app\sqrt{\widetilde w/N}\)) gives
\begin{equation}\label{encounter:costweak}
 J^2\app\min\!\left(\widetilde w_e/Q,\sqrt{Q\widetilde w_e}\right).
\end{equation}
Since \(r(0)\lesssim Q\), the initial term of~\eqref{eq:w} implies \(\widetilde w\gtrsim (NLQ^4)^{-1}\); interpolating the two bounds in~\eqref{encounter:costweak} with weights \(5/7\) and \(2/7\) gives
\[
 J^2\app \widetilde w\,(\widetilde w Q^4)^{-1/7}\app N^{1/7}\widetilde w.
\]
If \(Q>N^{-\zeta/4}\), the first bound in~\eqref{encounter:costweak} already gives \(J^2\app N^{\zeta/4}\widetilde w\), which is absorbed by \(N^{-\zeta}\). Otherwise \(Q\le N^{-\zeta/4}\), so \(M_Q=\min(N^{1/7},1/Q)\) in the nonisolated copy and \(Q\le N^{-\xi(Q)}\) (since \(\xi_0<\zeta/4\)); hence by~\eqref{encounter:boost},
\[
 J^2\app\min\{M_Q\widetilde w,\max(Q,\widetilde w)\}
 \le\widetilde{\wt}.
\]
Multiplying by \(\sqrt{w/N^\zeta}\) establishes~\eqref{encounter:mixgoal} in both cases.

\medskip
\noindent\emph{Stamp summation.}
On every edge outside \(U\cup\widetilde U\), integrating over stamp bin \(l\) via~\eqref{eq:secant} costs at most
\[
 C A_0L\sqrt{(\wt_{e,l-1}+\wt_{e,l})(\widetilde\wt_{e,l-1}+\widetilde\wt_{e,l})}
\]
(for unmarked edges, we extend each physical bin to the full prefix of its copy and multiply by \(\wt_e/w_e\ge 1\); for marked edges, the cell bound above already gives this estimate). Summing over all realizable bin assignments outside \(U\cup\widetilde U\) and separating the two histories by the Cauchy--Schwarz inequality, we expand the two bin choices per edge together with \(\wt_e=\sum_l\wt_{e,l}\) on \(U\cup\widetilde U\). Each stamp list on \(D\) occurs at most \(2^n\) times, and by Lemma~\ref{l:walkshape} its variation is at most \(C_{R,M}+4Rk'\) (since changing any stamp alters at most two degree-\(2\) terms in~\eqref{eq:complex}). Including the cycle factors, the two sums are therefore bounded by \(2^n F(D)\) and \(2^n\widetilde F(D)\), with only the bounded set \(U\cup\widetilde U\) contributing extra logarithmic factors. Since \(A_0 L\ge 1\) for large \(N\), this proves~\eqref{eq:wordbound} with the stated uniform base constant \(C\).
\end{proof}

\subsection{Response from the exterior}\label{s:external}

Assume both histories share the same marks incident to \(V(H)\); marks lying wholly in the exterior agree automatically because they depend only on the shared exterior initial phases. Fix
\[
 0<\epsilon<\min(\sigma_0,\alpha,\eta_0)/100,\qquad
 M=\lceil 40/\sigma_0\rceil,\qquad n_*=\lceil c L\rceil .
\]
With the interval of Section~\ref{s:kernels}, the exponents, the parameter lists, and the group sizes fixed, we choose \(B\) large, \(c\) small, \(A_0\) small, and finally \(N\) large (only the edge weights in our estimates depend on \(A_0\), while prefactors outside powers may depend on it). Let \(H\) satisfy Proposition~\ref{p:selection}\ref{it:sized} in both histories (possibly with different witnessing stamps), and write \(V=V(H)\).

\begin{proposition}\label{p:outside}
Prescribe nonnegative measurable position signals \(X_i(t)\le 1\) for \(i\in V\), and on \(V^c\) solve for nonnegative signals satisfying
\begin{equation}\label{eq:exterior}
 X_i(t)=\int_0^t (t-u)
       \sum_{j\ne i} k_{ij}(u)(X_i(u)+X_j(u))\dd u,
 \qquad i\in V^c .
\end{equation}
Then on the common prefix \([0,s_*]\), we have
\begin{equation}\label{eq:return}
 \sup_{i,t} X_i(t)\le N^2,\qquad
 \int_0^{s_*}\sum_{i\in V,\ j\in V^c}
              k_{ij}(u) X_j(u)\dd u
       \le N^{-\min(\alpha,\sigma_0)/2}.
\end{equation}
Moreover, the same upper bounds apply when taking absolute values term by term in integral equations with measurable matrix coefficients of norm at most the respective \(k_{ij}\), and hence control both force differences and derivatives with fixed exterior initial phases. Note that the second estimate in~\eqref{eq:return} includes only the part transmitted back by the exterior signals.
\end{proposition}

\begin{proof}
For fixed \(N\), the kernels \(k_{ij}\) are bounded, so the Volterra series for~\eqref{eq:exterior} converges absolutely and uniformly by the simplex bound, furnishing a unique bounded solution and dominating the corresponding matrix integral equation term by term. We organize this series by the number of distinct edges.

\medskip
\noindent\emph{Two support sums.}
Fix \(n\le n_*\) (so \(n\le 2cL\)). For connected supports \(D\) of rank \(j\le R\), removing the penalty \(S(D)\) in~\eqref{eq:rankcontrol} yields, for sufficiently large \(B\),
\begin{equation}\label{eq:abswords}
 \sum_D F(D)
 \le e^{n^2/(c^2L)+L(C_*')^2/B^2}Z_j
 \le e^{2n/c}N^{\epsilon+t_j}.
\end{equation}

For extensions of \(H\), the following argument also allows disconnected added edge sets. Fix witnessing stamps on \(H\), and consider an added set \(D\) of \(n\) new edges (with no isolated vertices) such that \(H\cup D\) is connected of rank \(g(H)+j\le R\). Suppose that on the stamp lists summed on \(D\),
\[
 b(H\cup D)=b(H)b(D),\qquad u(H\cup D)\le u(H)+O(1),
\]
where the implicit constant is fixed before \(B\). Since \(k(H)\le 100cL\) and \(u(H)\le 100B\), the union has at most \(102cL\) edges and
\[
 S(H\cup D)-S(H)\le\frac{(2k(H)+n)n}{c^2L}+O(L/B)
 \le \frac{203n}{c}+\epsilon L .
\]
Because the stamped union recovers \(D\) and its stamps, writing \(F(D)\) here for \(b(D)\) times the sum of stamp products over the allowed lists,~\eqref{eq:ratio} and Proposition~\ref{p:selection}\ref{it:sized} give
\begin{equation}\label{eq:relwords}
 \sum_D F(D)
 \le e^{203n/c}N^\epsilon\mathcal E_j(H)
 \le e^{203n/c}N^{2\epsilon-\alpha j},
\end{equation}
improving to \(e^{203n/c}N^{\epsilon-20}\) whenever \(t_{g(H)+j}\le -60\). By the Cauchy--Schwarz inequality, both~\eqref{eq:abswords} and~\eqref{eq:relwords} apply equally to \(\sqrt{F(D)\widetilde F(D)}\), even when the two histories have different witnessing stamps.

For a return walk, both extension hypotheses hold: since \(D\) is connected and edge-disjoint from \(H\), we have
\[
 j=g(D)+\#(V(D)\cap V)-1,
\]
so Lemma~\ref{l:join} adds at most \(O(R+1)\) to \(u(D)\le C_*'\), while above threshold \(N^\zeta\) the two graphs are vertex-disjoint by~\eqref{eq:outside}, so~\eqref{eq:capintegral} gives \(b(H\cup D)=b(H)b(D)\).

\medskip
\noindent\emph{Size summation.}
For constants \(C_8,C_9\ge 1\) fixed before \(A_0\), set \(B_n=(C_8A_0L)^n e^{203n/c}L_n(C_9T)\). Taking \(A_0\) sufficiently small yields
\begin{equation}\label{eq:factorials}
 \sum_{n=1}^{n_*}B_n\le\sum_{n=1}^{n_*}e^{41n/c}B_n\le N^\epsilon,
 \qquad B_{n_*}\le N^{-40}.
\end{equation}
Indeed, since \(J_n!\le J_n^{J_n}\) gives \(L_n(t)\le t^{J_n}/J_n!\), putting \(x=C_8 A_0 L e^{244/c}\) bounds the tilted sum by
\[
 \sum_{n=1}^R x^n+x^{R+1}e^{C_9Tx}\le N^\epsilon
\]
once \(C_9 T x\le\epsilon L/2\) and \(N\) is large; removing the tilt \(e^{41n_*/c}\ge N^{41}\) at \(n_*\) gives \(B_{n_*}\le N^{-40}\).

\medskip
\noindent\emph{Stopping the series.}
Read each term of the Volterra series backwards from the observation (starting the return integral with its boundary crossing into \(V^c\)), and stop upon reaching \(V\) or upon first hitting any of the following limits (giving the limits priority on ties):
\begin{enumerate}[label=\textup{(\arabic*)}]
 \item\label{it:nstop} \(n_*\) distinct edges,
 \item\label{it:mstop} \(M\) distinct repeated regular edges,
 \item\label{it:gstop} \(g(D)\ge G\) in the position expansion, or \(t_{g(H\cup D)}\le -60\) in the return expansion.
\end{enumerate}
Because a single step increases rank by at most \(2\), all ranks remain bounded by \(R\) (since \(G+2\le R\), adjacent thresholds in~\eqref{eq:threshold} differ by at most \(1\), and \(t_R\le -64\)). Grouping the absolutely convergent series according to its stopped portion leaves a remaining factor of at most
\[
 Y=\max\big(1,\sup_{i\in V^c,t}X_i(t)\big)
\]
at a limit and at most \(1\) on reaching \(V\) (with the initial position gap contributing at most \(1\)).

By~\eqref{eq:wordbound} and~\eqref{eq:abswords}--\eqref{eq:relwords}, stopped portions with parameters \(n,j\) and at least \(m_1\) repeated regular edges have total weight at most
\[
 C_T L^{C'} B_n N^{\epsilon-m_1\sigma_0}
 \begin{cases}
 N^{t_j} &\text{for positions},\\
 N^{\epsilon-\alpha j} &\text{for returns}.
 \end{cases}
\]
Stopping rule~\ref{it:nstop} or~\ref{it:mstop} supplies a saving of \(N^{-40}\) from \(B_{n_*}\) or \(N^{-M\sigma_0}\), while~\ref{it:gstop} makes the last factor at most \(N^{-30}\) or \(N^{-20}\), respectively (using the strengthened extension bound). Summing via~\eqref{eq:factorials}, all stopped-at-limit contributions together cost at most \(N^{-15}Y\) in each expansion.

Consequently, \(Y\le 1+N^{1+\delta+3\epsilon}+N^{-15}Y\), which implies \(Y\le N^2\). For a completed return, if \(j\ge 1\) we gain \(N^{-\alpha}\); otherwise \(j=0\), so the support \(D\) is a tree meeting \(V\) solely at the starting vertex and must therefore repeat its initial crossing edge (which is regular), gaining \(N^{-\sigma_0}\). Thus the return integral is bounded by \(N^{4\epsilon-\min(\alpha,\sigma_0)}+N^{-13}\), establishing~\eqref{eq:return}.
\end{proof}

\subsection{Propagation along selected paths}\label{s:diagonal}

Under the hypotheses of Section~\ref{s:external}, let \(A_{ij}\in\R^{3\times 3}\) be measurable matrices with \(\|A_{ij}(t)\|\le k_{ij}(t)\). At each vertex \(i\in V\), consider the linear phase transfer in either time direction governed by
\begin{equation}\label{eq:diagonal}
 z_i''=\sum_{j\in V^c} A_{ij}(t) z_i .
\end{equation}
For a marked edge \(ii'\in E(H)\cap\mathcal F\), the \emph{joint transfer} also includes the mutual coupling \(A_{ii'}(z_i-z_{i'})\) at \(i\) and \(A_{i'i}(z_{i'}-z_i)\) at \(i'\) (whose coupling block has operator norm at most \(2k_{ii'}\)). Because the coefficients \(A_{ij}(t)\) are bounded and measurable on \([0,s_*]\), these Carath\'eodory systems admit unique absolutely continuous fundamental matrices by Picard iteration, and every transfer has determinant \(1\) by Liouville's formula since the corresponding first-order system is traceless almost everywhere.

\begin{proposition}\label{p:diag}
Let \(C_9\ge 1\) be fixed before choosing \(A_0\), possibly depending on \(B\). Along a simple path in \(H\), consider one transfer~\eqref{eq:diagonal} at each successive vertex, on time intervals in \([0,s_*]\) with arbitrary directions and endpoints whose lengths sum to at most \(C_9 T\). Then the ordered product of these transfers has operator norm at most \(N^{6\epsilon}\) (including the case of a single vertex).

For a joint transfer on a marked edge satisfying \(\hh\le N^{4\nu'}\) in both copies (with \(\nu'\) in the parameter list), the corresponding bound in either direction is \(N^{6\epsilon+8(J_0+1)\nu'}\).
\end{proposition}

\begin{proof}
Concatenate the successive time intervals onto a single elapsed-time axis, and let \(\sigma(t)=\pm 1\) record the direction of traversal. Between insertions at elapsed times \(u<t\), the free velocity-to-position kernel \(\int_u^t\sigma(v)\dd v\) has magnitude at most \(t-u\), while the two end transfers contribute at most \(C(1+C_9 T)^2\); hence we again recover the chronological product structure~\eqref{eq:word} up to a fixed factor per insertion.

Let \(D'\) denote the set of \(n\) distinct exterior edges appearing in a term. By simplicity of the path, each edge of \(D'\) belongs to a single vertex interval. Sum repeated insertions as in Section~\ref{s:words} with \(z=1\). For a joint transfer, integrate out the mutual edge via the marked cell estimate of Section~\ref{s:words}, merging its final representative into the adjacent gaps at cost at most \(1+C_9 T\). Put \(P=1\) for a singleton path and \(P=N^{8(J_0+1)\nu'}\) for a joint transfer. Summing~\eqref{eq:secant} over stamp bins via the Cauchy--Schwarz inequality counts each bin at most twice; bounding the \(J_n\) remaining gaps by their arithmetic mean and the at most \(R\) other gaps by \(1+C_9 T\) yields, for fixed \(D'\) with \(n\ge 1\),
\[
 C_{R,C_9,T} P(C A_0L)^n L_n(C_9T)
       \prod_{e\in D'}\sqrt{\wt_e\widetilde\wt_e},
\]
with base constant \(C\) independent of \(A_0\) (and bound \(C_{R,C_9,T}P\) for \(n=0\)).

Since every edge of \(D'\) crosses the boundary of \(V\), the union \(H\cup D'\) is connected and obeys \(b(H\cup D')=b(H)\) by~\eqref{eq:outside}. Writing \(j=g(H\cup D')-g(H)\), we claim that for arbitrary stamps on \(D'\),
\begin{equation}\label{eq:stays}
 u(H\cup D')\le u(H)+C(1+j)\,.
\end{equation}
Indeed, retain one attachment edge in \(D'\) per new vertex; the remaining edges of \(D'\) number at most \(j\) and contribute \(O(j)\) by Lemma~\ref{l:join}. The retained leaves are removed in the first pruning round, so only the two endpoints of the simple path in \(H\) (since every interior path vertex already has degree at least \(2\)) can save old edges in round \(1\); this saves at most two edges, hence \(O(1)\) after the second pruning round by the degree-one count of Lemma~\ref{l:join}. This establishes~\eqref{eq:stays} and permits~\eqref{eq:relwords} with \(F(D')=\prod_{e\in D'}\wt_e\) whenever \(g(H)+j\le R\).

Applying stopping rules~\ref{it:nstop} and~\ref{it:gstop} of the return expansion in Proposition~\ref{p:outside} (counting only exterior edges), let \(Y\) denote the supremum of phase norms over all partial products (including partial intervals) for unit initial phase, which is finite for fixed \(N\). By~\eqref{eq:relwords} and~\eqref{eq:factorials}, the complete and stopped portions satisfy
\[
 Y\le P\big(N^{5\epsilon}+N^{-14}Y\big),
\]
where the same factor \(P\) accounts for mutual insertions in either portion. Since \(P N^{-14}\le 1/2\) for large \(N\) by~\eqref{eq:coordpowers} below, it follows that \(Y\le 2P N^{5\epsilon}\le P N^{6\epsilon}\).
\end{proof}

\subsection{Coordinates and their times}\label{s:pins}

\paragraph{Scales and blocks.}
Retain the hypotheses of Sections~\ref{s:reduce}--\ref{s:diagonal}. Choose \(\nu_1>\cdots>\nu_{G+2}>0\) with \(\nu_1<\alpha/100\) for Section~\ref{s:local}, and between each consecutive pair \(\nu,\nu'\) select a list \((b_j,a_j,k_j)_{1\le j\le J_*}\) as in Section~\ref{s:reduce} with \(J_*=4G+10\), requiring
\begin{align}
 b_1&<\chi/10^4,\qquad
 b_{j+1}<a_j/10^4,\qquad \chi=\nu/1000,\notag\\
 10^7(J_0+1)(G+1)(\epsilon+\nu')&<a_{J_*}/1000 .
 \label{eq:coordpowers}
\end{align}
Picking \(\nu_1,\ldots,\nu_{G+2}\) and each intervening list \((b_j,a_j,k_j)\) successively in accordance with Section~\ref{s:sync}, and choosing \(\epsilon\) last, guarantees that admissible lists exist; we impose the cycle tests over the union of all lists. Prior to selecting \((\nu,\nu')\), fix for each edge \(e\) the \(\nu\)-independent centre \(\tau_e\) (the earliest minimizer of \(r_e\) on \([0,s]\)).

Take a graph \(H\) satisfying Proposition~\ref{p:selection}\ref{it:sized}--\ref{it:present}. Because \(H\) has fewer than \(G\) marked edges, there exists a consecutive pair \(\nu,\nu'\) such that no mark of \(H\) has height \(\hh\) in \((N^{4\nu'},N^{4\nu}]\). Contract into paired blocks precisely those marks with \(\hh\le N^{4\nu'}\), and call all other marks \emph{separate}. By~\eqref{encounter:nrel} and~\eqref{encounter:M}, every separate mark satisfies
\begin{equation}\label{encounter:separate}
 \hh>N^{4\nu},\qquad Q>N^{-1/3+\nu},\qquad
 \ssw\le N^{-3\nu/2}.
\end{equation}
All slow pairs with \(Q<N^{-1/3+\nu'}\) are automatically paired into blocks. Every mark strictly outweighs its neighbours and therefore remains in the forest, while its uniform time law prevents synchronization across it. Every angular edge outside the blocks obeys \(Q\ge N^{-1/3+\nu}\) (by~\eqref{encounter:separate} if marked and by \(Q>Q_0\) if unmarked), and~\eqref{encounter:C} rules out any angular edge meeting a marked block without being its internal edge.

Call the contracted marks \emph{paired edges}, and apply Proposition~\ref{p:reduce} using the intervening list and its rooting convention: within each component, complete pruning before the next removal, stripping degree-two deletion endpoints first (as in Step~5 of Proposition~\ref{p:reduce}), breaking remaining leaf ties deterministically, and applying rules~\ref{it:unweak}, \ref{it:unord}, \ref{it:unsync} in decreasing priority. Aside from the low-height deletion described next, any optional prescribed removal must also satisfy
\begin{equation}\label{eq:prescribedD}
 D_e^*\le N^{-a/2}.
\end{equation}

\paragraph{Outer quantiles.}\label{s:outer}
In Section~\ref{s:spread}, the proof of a temporal spread requires prescribing an \emph{outer} quantile interval on one edge \(f\) of the cycle \(C_0\) (via Lemma~\ref{l:span}). On a synchronized path, prescribing an interval outside \(I_f^0\) cannot in general be justified solely by smallness of \(D_f^*\), because a chord whose difference is estimated along that path may carry large mass. We therefore record a supplementary rule (used only for a cycle test without a mark in \(A\)) alongside the interquartile convention for admissible times below.

The only case requiring care is an isolated edge \(f\) with \(\hh_f<N^{-\psi/100}\). Since the cycle threshold \(\wt_f\ge N^{-a'}\) exceeds both caps in~\eqref{encounter:boost} (where \((b',a',k')\) is the triple of the occurrence), we have \(w_f=\wt_f\). Writing \(Q=Q_f\), \(p_f^0=\min r_f\), and \(h_f=p_f^0/Q\), Lemma~\ref{l:pulse} and Lemma~\ref{l:span} give
\[
 h_f\app \diam I_f^0,\qquad
 D_f^*\lesssim N^{-\psi/100},\qquad
 w_f\app N^{1/3-\psi/100},
\]
where the first bound uses only the density upper bound without a tail estimate. If \(h_f\ge c_1\ellb\) for a sufficiently small fixed \(c_1\), then all times lie within \(C h_f\) of \(\tau_f\). For \(h_f<c_1\ellb\), suppose first that less than \(1/25\) of the physical time law lies outside \(\{|t-\tau_f|\le\ellb/4\}\). Applying the main-cell tail calculation on \(\{|t-\tau_f|\le\ellb/4\}\) (including the initial term when this region meets negative times, and noting that the averaged impulse contributes \(O_T(L p_f^0 Q)=o(1)\) of the mass while the constant in the first tail term can be made small) places \(I_f[1/10,9/10]\) inside \(\{|t-\tau_f|\le C h_f\}\). In either of these two cases we retain the prescribed outer interval \(J_f\) of Lemma~\ref{l:span} as the sole exception to the interquartile rule on a synchronized path; denoting by \(q_f\) the quantile function of the absolutely continuous law \(\omega_f/w_f\), we obtain
\[
 \sup_{t\in J_f}|t-q_f(1/2)|
 \lesssim h_f\app\diam I_f^0,
 \qquad \omega_f(J_f)/w_f=\frac{1}{10} .
\]
Note that the other prescribed interval of Lemma~\ref{l:span} already lies inside the interquartile interval of its edge.

In the remaining case, the law assigns mass at least \(1/25\) outside \(\{|t-\tau_f|\le\ellb/4\}\), and at least \(c L^{-2}\) inside \(\{|t-\tau_f|\le\ellb/16\}\) (by the central-passage lower bound of Section~\ref{encounter:shift} for small \(c_1\), including the initial interval when \(s<h_f\)). We then designate \(f\) as the single prescribed removal prior to the internal reduction of \(A\); it lies on an intact cycle and is unpaired. The necessary adjustments hold even if \(w_f>N^{2\lambda}\):
\begin{itemize}
 \item Apply the internal reduction to \(A\setminus\{f\}\) after the exterior stage. The prescribed deletion lowers the cycle rank by \(1\) and never yields a restored bridge, leaving all counting, pruning, and rooting conventions unchanged; the spanning-threshold property inside \(A\) applies to the remaining graph (in particular, we do not infer an inverse weight factor on a measured edge from \(w_f\)).
 \item Keep this removal type fixed across the two copies. The secant integral \(\int k_f\ddt\) is \(O(N^{-\psi/100})\) by the sum of the two inverse-cube masses, replacing \(N^{-a_{\rm loc}/2}\) in the prescribed insertion of Proposition~\ref{p:coordinates}; since the response immediately prior to this insertion is at most \(N^{\chi/1000}\) with \(\chi\le\nu_1/1000\ll\psi/100\), the trace still vanishes asymptotically and the response at most doubles. In bridge restoration (Section~\ref{s:restore}), we retain this force difference directly at cost \(O(N^{-\psi/100}Y)\), which is absorbed by \(N^{-a_*}Y\) in~\eqref{encounter:diam}, allowing \(d=b_+\) even when \(w_f>N^{2\lambda}\) (the absolute impulse of \(f\) is not bounded by \(R_0 N^{b_+}\) here, and since \(f\) is non-hard, the rough error and exterior integral are unchanged).
 \item If \(A\) has cycle rank at least \(2\) and \(w_f\le N^{2\lambda}\), retain the original outer quantile on \(f\) as an omitted time; all weight conclusions above \(N^{2\lambda}\) still apply to \(A\) itself, the rank-two and two-large-weight arguments proceed with the adjustments above, and no synchronized-path restriction acts on this omitted edge.
\end{itemize}

\paragraph{Measurements.}
Assign to each edge \(e\) a time \(t_e\in[-\bar T,s]\) in its physical support (using a dummy time \(0\) on a paired block), and set \(p_e=(t_e)_+\). On every forest edge joining blocks, measure the relative phase at \(t_e\) (for equality and Jacobians one may evaluate at \(p_e\), as negative time contributes only a unit-Jacobian shear by Section~\ref{s:pulse}). The entering edge defines the child block's \emph{anchor time} \(p_e\). Root anchors are arbitrary fixed times in \([0,s]\), except that when rule~\ref{it:unord} leaves a common edge \(e\) between two blocks, the root also uses \(p_e\).

\begin{figure}[htbp]
\centering
\begin{tikzpicture}[>=Stealth, font=\footnotesize]
\begin{scope}[xshift=0cm]
  \node[font=\footnotesize\bfseries] at (-0.45,2.25) {(a) Reduced forest and pin times};
  \node[draw=black, fill=white, minimum size=6pt, inner sep=0pt] (r1) at (-2.0,1.25) {};
  \node[above=3pt, font=\scriptsize] at (r1) {root $1$};

  \coordinate (p1a) at (-2.3,-0.15);
  \coordinate (p1b) at (-1.5,-0.15);
  \draw[figteal, fill=figteal!10, line width=0.8pt] (-1.9,-0.15) ellipse (0.78cm and 0.36cm);
  \draw[figteal, line width=1.2pt] (p1a) -- (p1b);
  \fill[black] (p1a) circle (2.0pt);
  \fill[black] (p1b) circle (2.0pt);
  \node[below=7pt, figteal, font=\scriptsize] at (-1.9,-0.15) {paired block};

  \coordinate (l1) at (-0.65,-0.95);
  \fill[black] (l1) circle (2.0pt);

  \draw[figblue, line width=1.05pt, ->] (r1) -- node[left=1pt, font=\scriptsize] {$p_{e_1}$} (p1a);
  \draw[figblue, line width=1.05pt, ->] (p1b) -- node[above right=-1pt, font=\scriptsize] {$p_{e_2}$} (l1);

  \node[draw=black, fill=white, minimum size=6pt, inner sep=0pt] (r2) at (1.35,1.25) {};
  \node[above=3pt, font=\scriptsize] at (r2) {root $2$};
  \coordinate (c2) at (1.35,-0.15);
  \fill[black] (c2) circle (2.0pt);
  \draw[figblue, line width=1.05pt, ->] (r2) -- node[right=2pt, font=\scriptsize] {$p_{e_3}$} (c2);

  \draw[figred!65, dashed, line width=0.95pt] (p1b) .. controls (-0.1,0.55) and (0.55,0.55) .. (c2);
  \node[figred!80, font=\scriptsize] at (0.15,0.68) {deleted bridge};
\end{scope}

\draw[->, line width=1.0pt, figgray!80!black] (2.25,0.35) -- node[above=2pt, font=\scriptsize] {Sec.~\ref{s:restore}} node[below=2pt, font=\scriptsize] {restore} (3.65,0.35);

\begin{scope}[xshift=7.25cm]
  \node[font=\footnotesize\bfseries] at (-0.3,2.25) {(b) Restored spanning tree $D$ at scale $P_0$};
  \node[draw=black, fill=white, minimum size=6pt, inner sep=0pt] (r1b) at (-2.0,1.25) {};
  \node[above=3pt, font=\scriptsize] at (r1b) {single root};

  \coordinate (p1ab) at (-2.3,-0.15);
  \coordinate (p1bb) at (-1.5,-0.15);
  \draw[figteal, fill=figteal!10, line width=0.8pt] (-1.9,-0.15) ellipse (0.78cm and 0.36cm);
  \draw[figteal, line width=1.2pt] (p1ab) -- (p1bb);
  \fill[black] (p1ab) circle (2.0pt);
  \fill[black] (p1bb) circle (2.0pt);

  \coordinate (l1b) at (-0.65,-0.95);
  \fill[black] (l1b) circle (2.0pt);

  \draw[figblue, line width=1.05pt] (r1b) -- (p1ab);
  \draw[figblue, line width=1.05pt] (p1bb) -- (l1b);

  \coordinate (r2b) at (1.35,1.25);
  \coordinate (c2b) at (1.35,-0.15);
  \fill[black] (r2b) circle (2.0pt);
  \fill[black] (c2b) circle (2.0pt);
  \draw[figblue, line width=1.05pt] (r2b) -- (c2b);

  \draw[figred, line width=1.35pt] (p1bb) .. controls (-0.1,0.55) and (0.55,0.55) .. (c2b);
  \node[figred, font=\scriptsize, align=center] at (0.1,0.72) {restored\\ bridge};
  \node[font=\scriptsize, text=black!75] at (-0.1,-1.35) {replaces surplus root phase};
\end{scope}
\end{tikzpicture}
\caption{Coordinates, paired blocks, and bridge restoration in Section~\ref{sec:part3}. (a) In Section~\ref{s:pins}, slow paired edges are contracted into blocks (shaded ellipses), each forest edge $e$ carries a measurement time $p_e=(t_e)_+$ serving as the child block's anchor time, and each component carries a root phase (squares). (b) In Section~\ref{s:restore}, restoring a deleted bridge reconnects the components into the spanning tree $D$ and trades a surplus root phase for a coarse relative-phase comparison at scale $P_0$.}
\label{fig:bridgepin}
\end{figure}
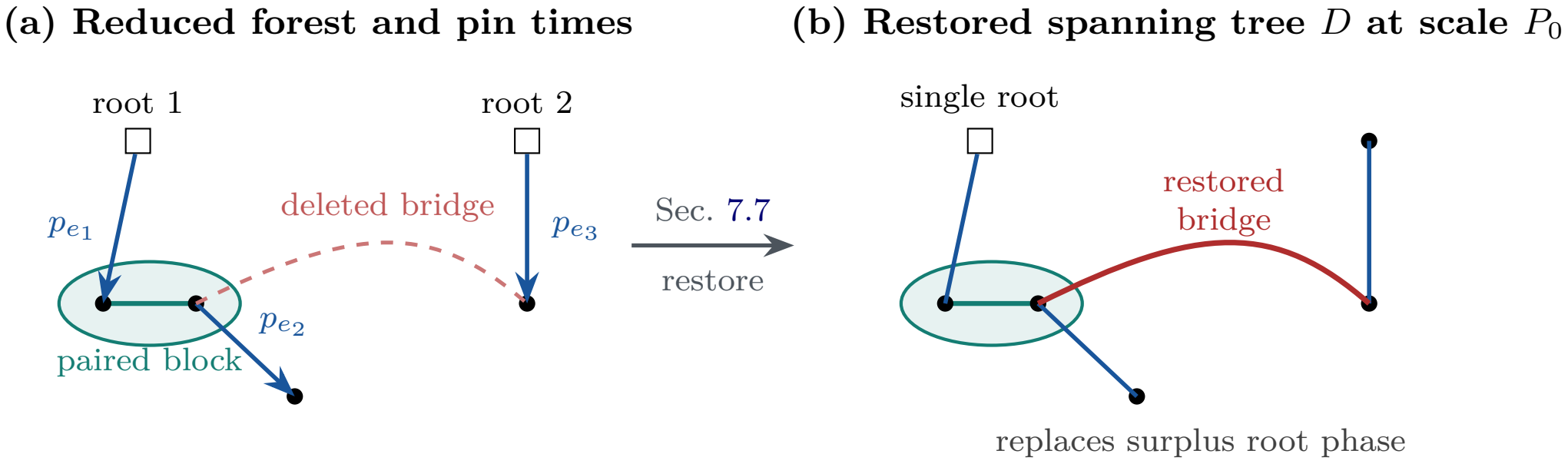

At the block anchors, measure the absolute phase of one designated member in each root block and the relative phase within every paired block, giving \(6\#V\) scalar coordinates (with all choices and times fixed prior to comparisons). Zero measurements fix each root block to zero at its anchor and copy the parent member's phase to the child member at the child's anchor (see Figure~\ref{fig:bridgepin}).

\paragraph{Admissible times.}
Fix an exponent \(0<d_2<\nu_{G+2}/10^5\), and call a collection of times \(\{t_e\}_{e\in E(H)}\) \emph{admissible} if it satisfies the following three conditions:
\begin{enumerate}[label=\textup{(\roman*)}]
\item\label{it:pathvar}
Along every simple path in \(H\), the sum of the absolute differences of successive positive-prefix times is at most \(C_{10}T\), where \(C_{10}\) may depend on \(B\) but is fixed before choosing \(A_0\) (we take \(C_9\ge C_{10}+4\) in Proposition~\ref{p:diag}).
\item\label{it:centretime}
On every isolated edge outside a block with \(\hh_e\ge N^{-\psi/100}\) and \(\wt_e\ge N^{-1/10}\), we have \(|t_e-\tau_e|\le N^{d_2} h_e\); moreover, if \(w_e>N^{7/10}\) or \(\theta_e\ge N^{-\chi}\), we require the stronger bound \(|t_e-\tau_e|\le C_{11}h_e\) for a sufficiently large fixed constant \(C_{11}\).
\item\label{it:recenttime}
For every nonisolated edge of type~\ref{it:recent} in Proposition~\ref{p:local}\ref{it:large} with \(D_e^*>N^{-a/2}\), we choose a window as in Lemma~\ref{l:span} and require \(t_e\) to lie in that window.
\end{enumerate}
In addition, for rule~\ref{it:unsync} of Proposition~\ref{p:reduce}, we require that on its forest paths every isolated edge with \(\hh_e<N^{-\psi/100}\) and every nonisolated edge of type~\ref{it:weakD} in Proposition~\ref{p:local}\ref{it:large} be measured in \(I_e^0\), with one exception: on the retained low-height edge \(f\) of the outer-quantile rule above, we take \(t_f\in J_f\) in place of \(t_f\in I_f^0\) (in the nonconcentrated case \(f\) was removed before reduction and lies on no such path). No causality ordering is imposed on the measurement times.

Denote by \(\dd\Omega'_e\) the resulting time measure of total mass \(\wt_e\): on unmarked edges its normalized law is unchanged; on a paired block it is the point mass at \(0\) (with internal measurements taken at the block anchor); and on a separate mark it is the physical law conditioned on \(\{|t_e-\tau_e|\le C_{11}h_e\}\). All pointwise scale tests are evaluated on physical quantities.

\begin{lemma}\label{l:goodtimes}
In Proposition~\ref{p:selection}, we may drop the factor \(e^{-S(H)}\) from the retained sum and restrict to admissible times at a cost of at most \(C^k\) on graphs with \(k\) edges, in the following precise sense. Sum over unstamped graphs \(H\) that satisfy Proposition~\ref{p:selection}\ref{it:sized}--\ref{it:present} for some witnessing stamps, choosing the reduction of each \(H\) as above independently of the integrated times. Integrate against \(\prod_e\dd\Omega'_e\) over admissible times, weighting by \(b(H)\) and by the additional factor of Section~\ref{s:dominant} if present; multiplied by \(C^k\), the resulting sum is at least \(\mathcal Z/2\).

Moreover, we may simultaneously require
\begin{equation}\label{eq:pointscale}
 \widehat r_e(t_e)\widehat q_e(t_e)
       \le N^{-1/2+d_2}w_e^{-1/2}
\end{equation}
on every edge with a physical measurement time, and restrict the times on a bounded number of unmarked edges to prescribed measurable sets (one per edge, chosen for the given graph and history independently of all time draws) each of probability at least \(1/20\) under \(\omega_e/w_e\). On a synchronized path, any prescription subject to the preceding interval rule must lie in \(I_e^0\), except that the retained outer interval \(J_f\) is permitted on \(f\); for prescribed edges subject to~\ref{it:centretime}, take \(C_{11}\) sufficiently large. Here the bound on the number of prescribed edges is fixed before \(B,c,A_0,N\), and the constant \(C\) in \(C^k\) may be taken absolute. Finally, we may also require that with respect to the stamps of the \emph{new} time list,
\begin{equation}\label{eq:retainu}
 u(H)\le U_*
\end{equation}
for a constant \(U_*\) independent of \(N\) (note that~\eqref{eq:retainu} does not require the extension bounds to hold for the new stamps, which continue to rely on the original witnessing stamps).
\end{lemma}

\begin{proof}
\emph{Discarding rare failures.}
Apply Proposition~\ref{p:selection} once, with no exclusions on marked edges. On each unmarked edge, exclude failures of~\eqref{eq:pointscale}, of the \(N^{d_2}h_e\) bound where required, and of~\ref{it:recenttime}. By~\eqref{eq:outreach}, failure of~\eqref{eq:pointscale} has probability \(\app N^{-2d_2}\); by Lemma~\ref{l:span}, the normalized tail in~\eqref{encounter:tailnew} at \(M=N^{d_2}\) is bounded up to logarithms by
\[
 N^{-2d_2}+N^{-1/2+\psi/200}+N^{-3\psi/200};
\]
and the recent window misses at most \(N^{-1/1000}/w_e\) with \(w_e\ge N^{-a/2}/(A_0 L)\). The total excluded probability per unmarked edge is therefore at most \(N^{-d_2}\), leaving at least \(\mathcal Z/2\) of the mass.

\medskip
\noindent\emph{Replacing coordinates before summing boxes.}
Fix an unstamped graph \(H\), its reduction, and all prescriptions. Under the original product of normalized laws, keep the old time draws except on the following edges, which we redraw independently:
\begin{itemize}
 \item On marked edges, draw from the new laws \(\dd\Omega'_e/\wt_e\), conditioning additionally on~\eqref{eq:pointscale} on separate marks. By~\eqref{encounter:tailnew} and~\eqref{encounter:separate}, the central interval has physical probability at least \(1/2\), and~\eqref{eq:pointscale} removes \(o(1)\) by~\eqref{eq:outreach}.
 \item On unmarked edges carrying a prescription, a stronger centre bound, or a synchronized-path interquartile or outer-interval requirement, condition on all applicable restrictions together with the exclusions above. A prescription has probability at least \(1/20\) and respects the interval rule (with \(J_f\) replacing \(I_f^0\) where permitted), an unprescribed interquartile interval costs a factor of \(2\), and the stronger centre bound removes at most \(1/100\) by~\eqref{encounter:tailnew} for large \(C_{11}\). Every conditioning event thus has probability at least \(1/40\).
\end{itemize}
Before restricting the old draws, the new marginal is therefore bounded above by \(40^k\prod_e(\dd\Omega'_e/\wt_e)\). Restricting to the union of retained old stamp boxes (with their exclusions) and weighting by \(e^{-S(H)}\le 1\) only lowers this marginal, counting each old stamp list once without needing to select an old completion for each new list.

\medskip
\noindent\emph{Stamp variation.}
Marks, prescriptions, and synchronized cycles affect only \(O(1)\) edges (fewer than \(G\) marks and fewer than \(2G\) omitted chords, each with path length at most \(k_{\max}\)), and each arbitrary stamp change alters~\eqref{eq:complex} by at most \(2\). Every other redrawn edge is an unmarked edge with \(w_e>N^{7/10}\) or \(\theta_e\ge N^{-\chi}\), and therefore obeys \(h_e\le N^{-2\nu}\) (using~\eqref{eq:angularwindow} with \(Q_e>Q_0\) in the angular case, and \(pQ_e\preceq N^{-17/20}\), \(Q_e^{-1}\preceq N^{3/20}\) as in Lemma~\ref{l:hardpredict} in the hard case). Since the old centre bound applies in both cases by~\eqref{encounter:physical} and~\eqref{encounter:ang}, the time shifts by at most \((N^{d_2}+C_{11})h_e=o(T/m)\) even after projection to positive times, moving its stamp by at most \(1\). Consequently,
\[
 u(H)_{\rm new}\le 100B+O(1)+\frac{2k}{m}\le U_*.
\]
By Section~\ref{s:pressure}, this implies~\ref{it:pathvar} with \(C_{10}\) fixed before \(A_0\), passes to subtrees by Lemma~\ref{l:join}, and accommodates boundedly many further stamp changes upon enlarging \(U_*\). Restoring \(\prod_e\wt_e\) and the common graph factors completes the proof.
\end{proof}

\subsection{Moment bounds at the measurements}\label{s:pinmoments}

With the measurement times chosen, we next record the first-moment and total-mass bounds for the secant kernels \(k_e\) relative to the pin times \(p_e\); these drive both the Jacobian perturbation estimate in Section~\ref{s:jacobian} and the bridge-restoration comparison in Section~\ref{s:restore}.

Assume that the two prefixes share \(H\), \(E(H)\cap\mathcal F\), the scales \(\nu,\nu'\), the paired edges, the reduction rules and order, the roots, and the admissible times and anchors, valid in both copies. Define separately in each copy
\[
 \mathcal M_{\rm all}=\{e\in E(H): e\text{ is isolated and }\theta_e\ge N^{-\chi}\},\qquad
 \mathcal M=\mathcal M_{\rm all}\cap\{\text{nonpaired forest edges}\},
\]
requiring only the restriction \(\mathcal M\) to coincide across the two copies; by Proposition~\ref{p:local}, \(\mathcal M\) is a matching. For each \(e\in\mathcal M\), put
\[
 U_e=\{t\in[0,s_*]: |t-p_e|\le H_\nu/8\}.
\]
Unless restricted further, all integrals of \(k_e\) below are taken over the common prefix \([0,s_*]\).

\begin{lemma}\label{l:pinmoments}
For all sufficiently large \(N\), the following bounds hold.
\begin{enumerate}[label=\textup{(\alph*)}]
\item\label{it:pinsmall}
For every nonpaired forest edge \(e\notin\mathcal M\),
\[
 \int |t-p_e| k_e(t)\dd t\le N^{-\chi/2}.
\]
For every edge \(e\in\mathcal M\),
\begin{equation}\label{eq:matchpin}
 \int |t-p_e| k_e(t)\dd t\le C,\qquad
 \int_{[0,s_*]\setminus U_e}|t-p_e| k_e(t)\dd t\le N^{-\nu},
 \qquad
 \sum_{f\sim e}\int_{U_e} k_f\le C N^{-10\chi}.
\end{equation}
\item\label{it:pinremoved}
For an edge \(e\) removed by Proposition~\ref{p:reduce}\ref{it:unweak} or~\ref{it:unord} at stage \(j\), the total integral of \(k_e\) is at most \(C L N^{-a_j}\) or \(C L N^{b_j}\), respectively (with \(C\) depending linearly on \(A_0\), whereas the constants in~\eqref{eq:matchpin} and for the extra prescribed removal are independent of \(A_0\)). Moreover, under rule~\ref{it:unord} of Proposition~\ref{p:reduce}, we have \(m_e\le N^{-\sigma_0}\) (where \(m_e\) is the two-copy minimal first moment of Section~\ref{s:words} at \(\nu_1\)). For the extra prescribed removal, the total integral of \(k_e\) is at most \(C N^{-a/2}\), except that the outer-quantile deletion of Section~\ref{s:outer} obeys the bound \(C N^{-\psi/100}\).
\item\label{it:pinsync}
For a chord \(e\) removed by Proposition~\ref{p:reduce}\ref{it:unsync} at stage \(j\), the forest path \(P_e\) contains no paired edge, and
\begin{equation}\label{eq:syncmoment}
 \int\sum_{f\in P_e}|t-p_f| k_e(t)\dd t\le N^{-3a_j/2}.
\end{equation}
\end{enumerate}
\end{lemma}

\begin{proof}
The pointwise bound \(k_e(t)\ddt\le C(\dd D_e+\dd\widetilde D_e)\) allows us to bound each copy separately. The total-mass bounds in~\ref{it:pinremoved} follow immediately from \(D_e^*\le A_0 L w_e\), \eqref{eq:prescribedD}, and (for the outer-quantile exception) \(D_e^*\lesssim\hh_e\le N^{-\psi/100}\); under rule~\ref{it:unord}, both weights are at most \(N^{b_j}\), so Lemma~\ref{transfer:mix}(i) gives \(m_e\le N^{-\sigma_0}\) directly.

\medskip
\noindent\emph{One estimate for pins and medians.}
On a nonpaired edge, write \(t_*\) for either the projected physical median \(\bar m_e=(q_e(1/2))_+\) or the forest anchor \(p_e\) when present, and estimate \(\int |t-t_*|\dd D_e\). If \(w_e<N^{-1/10}\), if \(e\) is of type~\ref{it:weakD}, or if \(e\) is isolated with \(\hh_e<N^{-\psi/100}\), total mass alone yields at most
\[
 C\big(LN^{-1/10}+N^{-a/2}+N^{-\psi/100}\big).
\]
In the recent case~\ref{it:recent}, both \(\bar m_e\) and \(p_e\) lie inside the projected window by Lemma~\ref{l:span} and Section~\ref{s:pins}\ref{it:recenttime}, so splitting into the window and its complement gives \(O(L(\Delta_0 N^{4\sigma}+N^{-1/1000}))\) by~\eqref{eq:Dstar}.

In the remaining isolated case,~\ref{it:centretime} and~\eqref{eq:centralspan} give \(|t_*-\tau_e|\lesssim N^{d_2}h_e\) (for a separate mark, the same median estimate follows from~\eqref{encounter:tailnew} since~\eqref{encounter:separate} gives \(\ssw_e/\hh_e\le N^{-11\nu/2}\) and \(pQ_e\le N^{-1/2-2\nu}\), and projection to \([0,s]\) can only decrease the distance to \(\tau_e\)). Using~\eqref{encounter:mnew} and \(h_e D_e^*\asymp\theta_e\), we obtain
\[
 \int |t-t_*|\dd D_e\lesssim\theta_e+\ssw_e+|t_*-\tau_e|D_e^*
       \lesssim N^{d_2}\theta_e+\ssw_e ,
\]
where the factor \(N^{d_2}\) drops out for medians and for angular edges. Outside \(\mathcal M_{\rm all}\), every case above is therefore \(o(N^{-\chi/2})\) by~\eqref{encounter:unmarked} and~\eqref{encounter:separate}.

For \(e\in\mathcal M_{\rm all}\) outside a block, we have \(Q_e\ge N^{-1/3+\nu}\), so~\eqref{encounter:ang} applies, and~\eqref{encounter:physical} gives \(w_e\eqapp NQ_e^2\theta_e^2>N^{1/3-4\chi}\) for large \(N\). When \(e\in\mathcal M\), the estimate above yields \(\int|t-p_e|\dd D_e\le C\), and \(|p_e-\tau_e|\le C_{11}h_e\lesssim N^{-3\nu+\chi}\le H_\nu/16\), so~\eqref{eq:angularwindow} controls the neighbouring integrals on \(U_e\). Outside \(U_e\), we have \(|t-\tau_e|\ge|t-p_e|/2>H_\nu/16\); integrating~\eqref{pass:profile} on the main interval and applying~\eqref{encounter:cellmass} elsewhere yields
\[
 \int_{[0,s_*]\setminus U_e}|t-p_e|\dd D_e
 \lesssim \frac{\theta_e h_e}{H_\nu}+\ssw_e=o(N^{-\nu})
\]
by~\eqref{encounter:ang}, proving~\ref{it:pinsmall}.

\medskip
\noindent\emph{Synchronized chords.}
Write \(\Delta=\Delta(C_e)\). By~\eqref{eq:syncchord} and failure of the weak-edge rule~\ref{it:unweak}, we have \(\Delta\le N^{-a_j}\), which excludes every marked (hence paired) edge from \(C_e\). Since \(\wt_f\ge\wt_e>N^{-a_j}\) exceeds both caps in~\eqref{encounter:boost}, graph and physical weights coincide throughout \(C_e\). Moreover, \(e\) cannot be angular in either history, for otherwise its first neighbour on \(P_e\) would have weight at least \(w_e>N^{1/3-4\chi}\), contradicting Proposition~\ref{p:local}\ref{it:angle}.

In either copy, the chord median \(\bar m_e\) therefore satisfies the small-moment bound proved above, and \(|\bar m_e-\bar m_f|\le\Delta\) for every \(f\in P_e\). Away from class~\ref{it:recent}, we also have \(|\bar m_f-p_f|\preceq N^{d_2}\Delta\) (directly when \(t_f\in I_f^0\), from Section~\ref{s:outer} when \(t_f\in J_f\) on the retained low-height edge, and from~\eqref{eq:centralspan} and~\ref{it:centretime} on the remaining isolated edges); in class~\ref{it:recent}, we instead bound \(|\bar m_f-p_f|\le 2\Delta_0\) with \(w_e\le w_f\le N^{4\sigma}\). Consequently,
\[
 \int |t-p_f|\dd D_e\preceq
 N^{-\chi/2}+N^{d_2}w_e\Delta+N^{4\sigma}\Delta_0 .
\]
Since \(w_e\Delta\le N^{-2a_j}\), \(d_2<a_j/10\), and \(a_j<\chi/10^4\) by~\eqref{eq:coordpowers}, summing over both copies and the at most \(k_{\max}\) edges of \(P_e\) gives~\eqref{eq:syncmoment}.
\end{proof}

\subsection{The Jacobian of the measurements}\label{s:jacobian}

Retain the hypotheses of Sections~\ref{s:words}--\ref{s:pinmoments} and exclude initial coincidences. For fixed \(N\), conservation of positive energy bounds all speeds and inverse separations, so the exact flow~\eqref{eq:physical} is smooth in the initial phases on every compact time interval.

\begin{proposition}\label{p:coordinates}
Fix the initial phases on \(V^c\), the underlying graph \(H\), the discrete choices of Section~\ref{s:pinmoments} (including the matching \(\mathcal M\)), and all measurement times and orientations. Then, on the set of initial phases of \(V\) admitting a prefix and witnesses as in those sections, the map to the coordinates of Section~\ref{s:pins} is one-to-one, with absolute Jacobian at least \(1/2\) for all sufficiently large \(N\). Here the map is understood as the restriction of the smooth map obtained by evaluating these measurements at the fixed times; in particular, derivatives are computed without differentiating an endpoint of a prefix.
\end{proposition}

\begin{proof}
We compare the full measurement matrix with a block-triangular reference matrix by inserting the omitted forces in stages; at each stage, a single estimate controls both the inverse response and the change in determinant.

\medskip
\noindent\emph{Reference matrix.}
By Lemma~\ref{l:secant}, both differences of two histories and derivatives along a single history satisfy the linear system
\begin{equation}\label{eq:fullvar}
 z_i''=\sum_{j\ne i}A_{ij}(t)(z_i-z_j),
 \qquad z_j(0)=z_j'(0)=0\quad(j\in V^c),
 \qquad \|A_{ij}\|\le k_{ij},
\end{equation}
on the common prefix \([0,s_*]\), which contains all fixed measurement times after undoing the unit-Jacobian negative-time shears. All discrete choices agree on \(H\), including all incident marks by Section~\ref{s:markforest}. When \(s_*=0\), successive addition along the forest and within paired blocks recovers the initial phases with absolute determinant \(1\).

For \(s_*>0\), keep the exterior equations throughout, initially without feedback to \(V\), and on \(V\) begin with the singleton and joint systems of Section~\ref{s:diagonal}. Ordered from the roots outward, this reference measurement map is block triangular: each diagonal block transfers to its anchor with determinant \(1\) by Liouville's formula (and takes a within-pair difference if paired), while parent subtractions involve only earlier blocks. Hence \(|\det D_{\rm ref}|=1\).

For any invertible measurement matrix, let \(\cG(u)\) denote the phase response to a unit velocity impulse on \(V\) at time \(u\) (one column per input direction), with initial phases on \(V\) adjusted so that all measurements vanish; we take positions continuous and velocities right-continuous, excluding the finitely many measurement times as inputs, and let \(\|\cG\|\) be the supremum of absolute entries on \(V\) over all input and observation times (including one-sided limits). For the reference system,
\begin{equation}\label{eq:Gzero}
 \|\cG_{\rm ref}\|\le N^{100(J_0+1)(G+1)(\epsilon+\nu')}\,.
\end{equation}
Indeed, the block receiving the impulse starts at zero at its anchor and picks up the impulse upon crossing \(u\) (with opposite sign moving backwards), and only its descendants can inherit a nonzero response (by copying at entry). Every descendant path lifts to a simple path in \(H\); omitting intermediate times can only decrease variation, so~\ref{it:pathvar} bounds the total elapsed length by \((C_{10}+4)T\). Applying Proposition~\ref{p:diag} across at most \(G+1\) singleton runs and \(G\) paired blocks bounds the response by \(C_G N^{6\epsilon(2G+1)+8G(J_0+1)\nu'}\), yielding~\eqref{eq:Gzero}.

\medskip
\noindent\emph{A common estimate for one insertion.}
At each perturbation stage, insert accelerations \(r\cB(t)z(t)\) on \(V\) for \(0\le r\le 1\), where \(z\) lists all particle positions; the terms to be added at \(i\in V\) are
\begin{equation}\label{eq:pertterms}
 A_{ij}(z_i-z_j)\quad(j\in V,\ ij\text{ not paired}),\qquad
 -\sum_{j\in V^c} A_{ij} z_j\,.
\end{equation}
Denote by \(D_r\) the measurement matrix and by \(Z_r(t,u)\) the position rows of \(\cG_r\) on all labels. As long as \(D_r\) remains invertible,
\begin{equation}\label{eq:detformula}
 \frac{\dd}{\dd r}\log|\det D_r|=-\int_0^{s_*}\operatorname{tr}\big(\cB(t)Z_r(t,t)\big)\dd t\,.
\end{equation}
To verify~\eqref{eq:detformula}, let \(F_r(t)\) map initial phases on \(V\) to all positions at time \(t\), and let \(J_r(t)\) map velocity impulses at time \(t\) to measurements under zero initial data. Variation of constants and the initial-data adjustment for zero measurements give
\[
 D_r'=\int_0^{s_*} J_r(t)\cB(t)F_r(t)\ddt,\qquad
 Z_r(t,t)=-F_r(t)D_r^{-1}J_r(t)\quad\text{a.e.},
\]
since a direct impulse produces zero position at its own instant; Jacobi's formula and cyclicity of the trace then yield~\eqref{eq:detformula}.

Set \(A=\max(1,\|\cG_0\|)\) and \(Y=\max(1,\|\cG_r\|)\). Each column of \(\cG_r\) solves the unperturbed zero-measurement problem driven by its original impulse together with the inserted acceleration; by superposition, writing \(z(t)\) for the corresponding column of \(Z_r(t,u)\),
\begin{equation}\label{eq:resformula}
 Y\le A\left(1+\sup_{u,\text{ column}}\int_0^{s_*}|\cB(t)z(t)|_1\dd t\right)\,.
\end{equation}
For each scalar force row \(i\) and input column \(l\), suppose we have nonnegative bounds
\[
\begin{gathered}
 |(\cB(t)Z_r(t,u))_{il}|\le p_{il}(t,u)+Y h_i(t),\qquad p_{ii}(t,t)=0,\\
 \sup_{l,u}\int\sum_i p_{il}(t,u)\ddt\le P,\qquad
 \int\sum_i h_i(t)\ddt\le\eta .
\end{gathered}
\]
Then~\eqref{eq:resformula} gives \(Y\le A(1+P+\eta Y)\), while the trace in~\eqref{eq:detformula} has magnitude at most \(\eta Y\) (because the rowwise bound \(Y h_i(t)\) is independent of the column \(l\), summing the diagonal incurs no dimension factor; see Figure~\ref{fig:jacobi}). Whenever \(A(1+P)\eta=o(1)\) uniformly in \(r\), it follows that
\[
 Y\le 2A(1+P),\qquad
 \left|\log\frac{|\det D_r|}{|\det D_0|}\right|\le 2A(1+P)\eta=o(1),
\]
and continuity rules out any first zero of \(\det D_r\) on \([0,1]\).

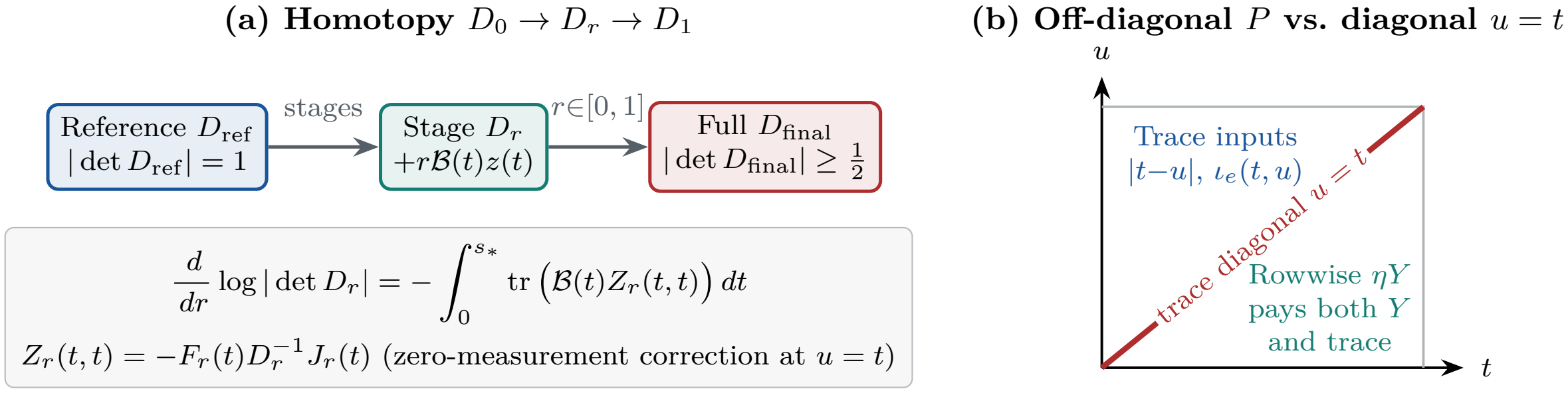
\begin{figure}[htbp]
\centering
\begin{tikzpicture}[>=Stealth, font=\footnotesize]
\begin{scope}[xshift=-0.45cm]
  \node[font=\footnotesize\bfseries] at (0.05,2.30) {(a) Homotopy $D_0 \to D_r \to D_1$};

  \node[draw=figblue, fill=figblue!10, rounded corners=3pt, line width=0.95pt, inner sep=3.5pt, font=\scriptsize, align=center] (d0) at (-2.95,1.05) {Reference $D_{\rm ref}$\\ $|\det D_{\rm ref}|=1$};
  \node[draw=figteal, fill=figteal!10, rounded corners=3pt, line width=0.95pt, inner sep=3.5pt, font=\scriptsize, align=center] (dr) at (0.10,1.05) {Stage $D_r$\\ $+r\cB(t)z(t)$};
  \node[draw=figred, fill=figred!10, rounded corners=3pt, line width=0.95pt, inner sep=3.5pt, font=\scriptsize, align=center] (d1) at (3.10,1.05) {Full $D_{\rm final}$\\ $|\det D_{\rm final}|\ge \frac12$};

  \draw[->, line width=0.95pt, figgray!90!black] (d0.east) -- node[above=3pt, font=\scriptsize] {stages} (dr.west);
  \draw[->, line width=0.95pt, figgray!90!black] (dr.east) -- node[above=3pt, font=\scriptsize] {$r{\in}[0,1]$} (d1.west);

  \node[draw=figgray!45, fill=figgray!5, rounded corners=2.5pt, inner sep=4.5pt, font=\scriptsize, align=center] at (0.05,-0.55) {%
    $\displaystyle \frac{\dd}{\dd r}\log|\det D_r| = -\int_0^{s_*}\operatorname{tr}\big(\cB(t)Z_r(t,t)\big)\dd t$\\[3pt]
    $Z_r(t,t) = -F_r(t)D_r^{-1}J_r(t)$ (zero-measurement correction at $u=t$)
  };
\end{scope}
\begin{scope}[xshift=7.55cm]
  \node[font=\footnotesize\bfseries] at (0.10,2.30) {(b) Off-diagonal $P$ vs.\ diagonal $u=t$};
  \draw[->, line width=0.75pt] (-1.55,-1.15) -- (2.05,-1.15) node[right=1pt, font=\scriptsize] {$t$};
  \draw[->, line width=0.75pt] (-1.55,-1.15) -- (-1.55,1.75) node[above=1pt, font=\scriptsize] {$u$};
  \draw[figgray!50, line width=0.7pt] (-1.55,1.45) -- (1.65,1.45) -- (1.65,-1.15);
  \draw[figred, line width=1.6pt] (-1.55,-1.15) -- (1.65,1.45);
  \node[figred, font=\scriptsize, fill=white, inner sep=1.2pt, rotate=39] at (0.05,0.15) {trace diagonal $u=t$};
  \node[figblue, font=\scriptsize, align=center] at (-0.42,0.96) {Trace inputs\\ $|t{-}u|,\,\iota_e(t,u)$};
  \node[figteal, font=\scriptsize, align=center] at (0.72,-0.55) {Rowwise $\eta Y$\\ pays both $Y$\\ and trace};
\end{scope}
\end{tikzpicture}
\caption{Structure of the Jacobian perturbation argument in Proposition~\ref{p:coordinates}. \textup{(a)}~Interpolating from the unit-determinant reference map~$D_{\rm ref}$ to the full variational system~\eqref{eq:fullvar} via~\eqref{eq:detformula} bounds each stage by $\exp(O(A(1+P)\eta))=1+o(1)$. \textup{(b)}~Separating the response bound into terms charged to~$P$ (whose diagonal entries vanish at~$u=t$) and a uniform rowwise envelope~$\eta Y$ prevents any dimension-factor loss in the trace integral.}
\label{fig:jacobi}
\end{figure}
\medskip
\noindent\emph{Omitted edges.}
We insert the omitted edges in reverse deletion order (including bridges to be restored), keeping each simultaneous chord batch together and placing any optional prescribed insertion between the internal and exterior stages. At numbered stage \(j\), we induct on the bound
\[
 A\le 2\max\big\{N^{100(J_0+1)(G+1)(\epsilon+\nu')},\,N^{2b_{j+1}}\big\}
 \le N^{a_j/100}
\]
(omitting the second entry if there is no higher stage):~\eqref{eq:Gzero} initiates the induction, each numbered stage below returns \(Y\le N^{2b_j}\), and the optional prescribed insertion at most doubles the bound (immediately before which the response is at most \(N^{\chi/1000}\) by~\eqref{eq:coordpowers}).

For weak edges, synchronized chord batches, and the optional prescribed edge, take \(P=0\). By Lemma~\ref{l:pinmoments}, we may take \(\eta\) to be a constant multiple of
\[
 L N^{-a_j},\qquad G N^{-3a_j/2},\qquad
 N^{-a/2}+N^{-\psi/200},
\]
respectively: the first and last follow from total mass (including the outer-quantile exception of Section~\ref{s:outer}), while for each of the fewer than \(2G\) synchronized chords we telescope along its forest path, where each relative position vanishes at \(p_f\) and hence has size at most \(CY|t-p_f|\), giving the middle bound via~\eqref{eq:syncmoment}. In all three cases \(A\eta=o(1)\) and \(Y\le 2A\).

For a degree-two removal \(e=ij\), write \(z_e=z_i-z_j\) and \(K_e=\int k_e\lesssim L N^{b_j}\). We claim that the old response to a velocity impulse at either endpoint obeys
\begin{equation}\label{eq:ordlarge}
 |z_e^{\rm old}(t)|\le C A |t-u|\,.
\end{equation}
Indeed, consider the two carried trees of Step~5 of Proposition~\ref{p:reduce}. In the reference system, all blocks of \(V\) outside these two trees remain identically zero; both end blocks have zero anchor phases (copied from zero parents in the distinct-edge case, or fixed by the common root and child anchor in the common-edge case), and within-pair differences vanish there as well. Thus the unforced end block stays identically zero while the forced one stays zero up to the impulse from its anchor side, so both endpoint positions vanish at \(u\). Because all previously inserted edges miss both carried trees by the pruning order and exterior feedback has not yet been inserted, this reference response also solves the unperturbed problem at stage \(j\); uniqueness and integrating its bounded velocity from \(u\) yield~\eqref{eq:ordlarge}.

Now split the inserted force on \(e\) into the contribution of the old response and that of its correction. The old-response contribution costs \(P=CA K_e\) for arbitrary input and vanishes on the trace diagonal \(u=t\) by~\eqref{eq:ordlarge}. Since only endpoint forces drive the correction,~\eqref{eq:ordlarge} yields a common bound for its six force rows,
\[
 CAY k_e(t)\int |t-v|k_e(v)\dd v .
\]
Splitting \(|t-v|\le|t-\tau_e^*|+|v-\tau_e^*|\) through a minimizing centre gives double integral at most \(2K_e m_e\) after factoring out \(CAY\), so \(\eta=CA K_e m_e\) suffices. By Lemma~\ref{l:pinmoments}\ref{it:pinremoved} and~\eqref{eq:coordpowers}, we have \(m_e\le N^{-\sigma_0}\) and \(a_j<b_j<\sigma_0/2000\), whence
\[
 A(1+P)\eta\lesssim L^2 N^{3a_j/100+2b_j-\sigma_0}=o(1),
 \qquad 2A(1+P)\lesssim L N^{2a_j/100+b_j}\le N^{2b_j}
\]
for large \(N\), closing the induction and yielding
\begin{equation}\label{eq:respbefore}
 \|\cG_{\rm old}\|\le N^{\chi/1000}\,.
\end{equation}

\medskip
\noindent\emph{Final insertion.}
We insert all remaining terms simultaneously. Set \(\rho_f=N^{-\min(\alpha,\sigma_0)/2}\le N^{-\chi/10}\) (since \(\chi\le 5\sigma_0<\alpha\)). Each group of terms admits a rowwise bound independent of the input column:
\begin{itemize}
 \item \emph{Exterior feedback:} scaling the unit-signal solution of~\eqref{eq:exterior} by \(CY\) dominates the exterior position rows, so feedback contributes at most \(C\rho_f Y\) by~\eqref{eq:return}.
 \item \emph{Missing internal edges:} by~\eqref{eq:boundarysum} with \(j=1,2\) (with no binding cap), these obey \(\sum w_e\lesssim N^{2\epsilon-\alpha}\) in each copy, contributing \(O(LN^{2\epsilon-\alpha}Y)=O(N^{-\alpha/2}Y)\) via~\eqref{eq:secant}, the Cauchy--Schwarz inequality, and \(2\epsilon\le\alpha/2\).
 \item \emph{Nonpaired forest edges off \(\mathcal M\):} vanishing relative position at \(p_e\) yields \(|z_e(t)|\le C Y|t-p_e|\), contributing \(C k(H) N^{-\chi/2}Y\) by Lemma~\ref{l:pinmoments}\ref{it:pinsmall}.
 \item \emph{Matching edges \(e=ij\in\mathcal M\):} here the full relative phase vanishes at \(p_e\). Define
 \begin{equation}\label{eq:freeimp}
  \iota_e(t,u)=\ind_{\{\text{input at }i\text{ or }j,\ \min(p_e,t)<u<\max(p_e,t)\}}.
 \end{equation}
 Between \(p_e\) and \(t\in U_e\), apply the first line of~\eqref{eq:firstmoment} (with \(T\le 1\)) taking \(b=2k_e\) on times \(v\) strictly between \(p_e\) and \(t\) (excluding any endpoint velocity jump at \(u=t\)). By~\eqref{eq:matchpin}, the moment is \(O(1)\) and all other incident forces besides exterior feedback have primitives \(O(N^{-10\chi}Y)\). Integrating velocity up to \(t\) (taking the one-sided limit from inside the segment when \(u=t\), as an endpoint velocity jump leaves position continuous) yields
 \begin{equation}\label{eq:freeresp}
  |z_e(t)|\le C |t-p_e|\big(\iota_e(t,u)+(N^{-10\chi}+\rho_f)Y\big)\qquad(t\in U_e)\,.
 \end{equation}
 Outside \(U_e\), we use \(|z_e(t)|\le CY|t-p_e|\) together with the tail bound in~\eqref{eq:matchpin}. Because \(\mathcal M\) is a matching, each input meets at most one edge in \(\mathcal M\), so \(\iota_e\) contributes \(P=C\) by~\eqref{eq:matchpin} and vanishes on the trace diagonal \(u=t\).
\end{itemize}
Combining these four bounds yields \(\eta=C(1+k(H))N^{-\chi/10}\) (as \(\chi/5\le\min(\alpha,\sigma_0)\) absorbs all logarithmic factors). By~\eqref{eq:respbefore}, we have \(A(1+P)\eta\lesssim L N^{\chi/1000-\chi/10}=o(1)\) and \(Y\le N^{\chi/500}\). Since there are only boundedly many perturbation stages and each changes \(|\det D|\) by a factor \(1+o(1)\), the final measurement matrix satisfies \(|\det D|\ge 1/2\).

Applying this lower bound to the secant system~\eqref{eq:fullvar} for two histories sharing the same measurements shows that the difference of their initial phases on \(V\) lies in the kernel of an invertible matrix and therefore vanishes, establishing injectivity on the admissible set. Applying the same bound to identical copies yields the asserted Jacobian lower bound for the fixed-time measurement map.
\end{proof}

\subsection{Restoring a deleted bridge}\label{s:restore}

The \emph{restored bridges} are the edges of the spanning tree \(D\) of Proposition~\ref{p:reduce} that do not belong to the spanning forest (they need not be bridges of \(H\)). Their relative phases replace the surplus root measurements at a coarser scale, using the bounded first two spatial derivatives of \(E\). Set
\[
 R_0=N^{-1/2},\qquad b_+=\max b_j
\]
over all parameter lists of Section~\ref{s:pins}, with \(\epsilon,\gamma<b_{\min}/100\) (which in particular enforces \(\gamma<b_+\) as needed in Proposition~\ref{p:restore}). Take \(d=b_+\) when there is no prescribed removal or under the low-height outer-quantile deletion of Section~\ref{s:pins}, and \(d=2\lambda\) for an ordinary prescribed removal. Define
\begin{equation}\label{eq:boxscale}
 P_0=R_0 N^{3d}.
\end{equation}
Retain the discrete choices and measurement times of Section~\ref{s:pinmoments}, now permitting arbitrary changes to exterior initial data and to distinguished edges disjoint from \(V\): the estimates of Section~\ref{s:pinmoments} depend only on individual edge weights and the pair bounds of Sections~\ref{s:pulse}--\ref{s:local}, and hence remain valid. Assume Proposition~\ref{p:bulk} holds in each history.

\begin{proposition}\label{p:restore}
Fix a root block of one component of the forest. Suppose that the two copies agree in all measurements except possibly the absolute phases at the remaining roots, and that the relative phases of every restored bridge at its assigned time agree to within \(C_{12}P_0\). Then on the common prefix \([0,s_*]\),
\begin{equation}\label{eq:compareroot}
 Y:=\max_{i\in V}\sup_{[0,s_*]}
      \big(|X_i-\widetilde X_i|+|V_i-\widetilde V_i|\big)
       \le C P_0 ,
\end{equation}
where \(C\) may depend on \(C_{12}\), \(C_{10}\), the background bounds on \(E\) and~\eqref{eq:truebounds}, and the fixed graph parameters.
\end{proposition}

\begin{proof}
\emph{Step 1: Force-primitive bounds off paired blocks and \(\mathcal M\).}
Retain all forest edges, all synchronized chords, and any low-height edge removed by the outer-quantile rule of Section~\ref{s:outer}. In each copy, the remaining acceleration minus \(E(t,X_i)\) has time primitive from \(0\) of size \(\preceq R_0 N^d\) at every \(i\in V\): apply~\eqref{eq:remainder} with strong neighbours and~\eqref{eq:trace} to the omitted strong and retained weak terms, noting that by~\eqref{eq:outside}, \eqref{eq:inside}, and the removal rules there are \(O(L)\) corrections of weight at most \(N^d\), while \(N^\gamma\exp(T/h)=o(N^d)\).

Away from paired blocks and \(\mathcal M\), every nonpaired forest pin agrees across the two copies, giving \(|\delta(X_i-X_j)(t)|\le 2Y|t-p_f|\) (and summing along \(P_e\) for synchronized chords). By Lemma~\ref{l:pinmoments}\ref{it:pinsmall} and~\ref{it:pinsync}, these retained force differences have \(L^1\) norm per vertex at most \(CL N^{-a_{J_*}}Y\). For an extra low-height edge,~\ref{it:pinremoved} bounds its force difference directly by \(CY\int k_e\ddt\lesssim N^{-\psi/100}Y\), which is absorbed since \(a_{J_*}<\psi/100\). By~\eqref{encounter:C} and Proposition~\ref{p:local}\ref{it:angle}, only a matching of edges remains, with primitive errors bounded by
\[
 M_1=C L^C\big(R_0N^d+N^{-a_{J_*}}Y\big).
\]

\medskip
\noindent\emph{Step 2: Force-primitive bounds on \(\mathcal M\) and paired edges.}
For \(e\in\mathcal M\), starting from zero relative phase difference at \(p_e\),~\eqref{eq:firstmoment} with \(b=2k_e\) and~\eqref{eq:matchpin} bound the integrated force difference on \(U_e\) by \(O(M_1+H_\nu Y)\) (including the smooth field error), while outside \(U_e\) using \(2Y|t-p_e|\) and the tail in~\eqref{eq:matchpin} yields \(O(N^{-\nu}Y)\).

We treat paired blocks carefully because the absolute impulse on a block of low relative speed can exceed \(R_0 N^d\). Write \(a_*=a_{J_*}\) for the final scale of the chosen list, and let \(P\) bound the primitives of differences of accelerations after subtracting the respective fields \(E\). On a paired block with common anchor time \(t_B\) and initial scales \(Q,\widetilde Q\), the measured relative phases agree at \(t_B\) (after undoing any shear), so isolation and Lemma~\ref{pass:short} imply \(Q\asymp q(t_B)=\widetilde q(t_B)\asymp\widetilde Q\); we may thus split using \(Q\). When \(Q\ge N^{-a_*}\),~\eqref{encounter:cellmass} bounds the mutual impulse itself in either copy by \(C R_0 N^{2\nu'+a_*/2}=O(R_0 N^d)\). When \(Q<N^{-a_*}\), the relative phase difference vanishes at \(t_B\), and by the bounded spatial second derivative of \(E\) and the segment formula, the difference of relative smooth-field terms is bounded by
\[
 C|\delta y|+C Q Y .
\]
By the marked cell estimate of Section~\ref{s:words}, the internal secant transfer (including the bounded linear field coefficient) has norm at most \(N^{8(J_0+1)\nu'}\). For an off-block primitive input of size \(P_{\rm out}\), integrating the relative equation (starting the Volterra iteration with the bounded primitive, which requires no total-variation bound) therefore gives a relative phase error at most \(C N^{8(J_0+1)\nu'}(P_{\rm out}+N^{-a_*}Y)\), and multiplying by the total secant mass \(O(N^{4\nu'})\) bounds the additional mutual primitive. Because every exterior angular matching edge is disjoint from paired blocks and \(P_{\rm out}\) is bounded by the off-block errors just estimated, we obtain
\begin{equation}\label{encounter:diam}
 P\app N^{20(J_0+1)\nu'}(R_0 N^d+N^{-a_*}Y),\qquad
 Y\lesssim L P+G R_0N^{3d}.
\end{equation}

\medskip
\noindent\emph{Step 3: Gronwall propagation along \(D\) and absorption.}
For later use in Section~\ref{s:treecompare}, any primitive bound \(P\) yields, by Gronwall's inequality in either time direction, the transfer bound
\[
 y(t_2)\le e^{C|t_2-t_1|}\big(y(t_1)+2P\big),
\]
where \(y(t)=|X_i(t)-\widetilde X_i(t)|+|V_i(t)-\widetilde V_i(t)|\). Iterating across \(m'\) transfers of total elapsed time \(l\) with crossing errors \(b_1,\ldots,b_{m'}\) gives
\[
 y_{\rm final}\le e^{Cl}\left(y_{\rm initial}+2m'P+\sum_{r=1}^{m'} b_r\right).
\]
Follow the spanning tree \(D\) from the fixed root member (\(y_{\rm initial}=0\)) to any vertex and time, crossing at positive-prefix times (or at block anchors on paired blocks). Since at most \(G\) paired edges are crossed at block anchors rather than \(p_e\) (changing at most two adjacent time gaps per pair by at most \(T\) each),~\ref{it:pathvar} gives \(l\le(C_{10}+2G+4)T\) and \(m'=O(L)\). Only the at most \(G\) restored bridges incur nonzero crossing errors \(b_r=O(P_0)\) (undoing a negative-time shear \((x,u)\mapsto(x-t_e u,u)\) enlarges the error by at most \(1+\bar T\le 3\)). Combining this with~\eqref{encounter:diam} and~\eqref{eq:coordpowers} gives
\[
 Y \le e^{Cl}\big(2m'P + C G P_0\big) = o(1)Y + C P_0
 \quad\Longrightarrow\quad
 Y \le C P_0,
\]
proving~\eqref{eq:compareroot}.
\end{proof}

Finally, to obtain a preliminary diameter bound under simultaneous cuts at marked edges, discard the entire mutual impulse of each cut mark on the retained side; its size is \(\app\ra N^{\beta_r/2}\) by~\eqref{encounter:C} and~\eqref{encounter:physical}. If a cut removes a separate angular edge, that whole interaction enters the primitive error (no other matched edge meets it). Replacing \(R_0 N^d\) in~\eqref{encounter:diam} by \(R_0 N^d+R_0 N^{\beta_r/2}/\sqrt{Q_{\min}}\), where \(Q_{\min}\) is the smallest speed scale among the cut marks, and absorbing yields the diameter bound
\begin{equation}\label{encounter:cutdiam}
 \frac{R_0}{\sqrt{Q_{\min}}} N^{2\beta_r+4d}
\end{equation}
on the retained root component. These bounds hold at fixed tree times and measured pins on that component with the same bridge representatives, and remain valid under the enlargement alone with the remaining initial phases left free (in particular, the uniform cut estimate may use \(Q_{\min}\gtrsim N^{-1/3}\)).

\section{Tree integrals and first occurrences}\label{sec:volume}

In this section we combine the coordinate maps of Section~\ref{sec:part3} with the combinatorial reductions of Part~\ref{part:graphs} to bound tree integrals and rule out premature occurrences of the stopping tests. We begin in Section~\ref{s:vol} by introducing the upper pin measures, controlling the weight ratios on enlarged weak edges, and proving the basic tree-volume inequality (Proposition~\ref{p:vol}). Section~\ref{s:cuts} then develops a successive-cut comparison along marked and enlarged edges and derives the conditional and one-root pair estimates. In Sections~\ref{s:treecompare} and~\ref{s:count} we apply the rough tree comparison of Section~\ref{s:rough} to tested chords (Proposition~\ref{p:usecoarse}), establish the large-tree summation rule (Lemma~\ref{l:treesum}), and verify the initial-time bounds (Proposition~\ref{p:start}). Finally, Section~\ref{s:plain} rules out first attainment of the graph-sum thresholds \(Z_g=N^{t_g}\) (Proposition~\ref{p:plain}), and Section~\ref{s:specified} reduces all remaining first occurrences to bounded-dimensional integrals over a specified subgraph~\(A\) (Proposition~\ref{p:seedprob}).

\subsection{Integration in tree variables}\label{s:vol}

For independent initial data, fix a Borel prefix~\(s\) of the whole sample together with the graph and discrete choices of Proposition~\ref{p:coordinates}. We root~\(D\) at the member of the root block in Proposition~\ref{p:restore} used for the absolute measurement~\(z\), and prescribe anchor times as Borel functions of the integrated times \((t_e)_{e\in D}\) alone, such as~\(0\) or \((t_e)_+\), always respecting the common-edge locking convention of Section~\ref{s:pins} (so that a root locked by Proposition~\ref{p:reduce}\ref{it:unord} uses its common edge's~\(p_g\) rather than~\(0\)). We require only that the assigned tree times extend to an admissible assignment on~\(H\). Neither proposition involves omitted times, since~\eqref{eq:syncmoment} uses measured path times and Section~\ref{s:pins}\ref{it:pathvar} is invoked only along forest or tree paths (equivalently, assigning any fixed dummy time in \([0,s]\) to omitted chords would add at most \(4GT\) and is never needed).

Orient~\(D\) away from its root. Its pins \((t_e,x_e,u_e)\) record child-minus-parent differences according to the following rules:
\begin{enumerate}[label=\textup{(\roman*)}]
 \item For a nonpaired forest edge, \(x_e\) and~\(u_e\) are the relative position and velocity at the assigned time, child minus parent, including the linear shear at negative times.
 \item For a paired edge, they are the relative position and velocity at the block anchor; we allow a shear to the assigned time when the anchor is \((t_e)_+\), applying that shear only at negative times.
 \item For a restored bridge, the true relative phase at~\(t_e\) and the representative \((x_e,u_e)\) lie in the same cube of a fixed six-dimensional grid of side~\(P_0\).
\end{enumerate}
Reversing the orientation of any forest edge has unit absolute Jacobian. We restrict \(z,x_e,u_e\) to fixed balls centred at the origin that are large enough to contain~\eqref{eq:truebounds} and the sheared phases, and restrict all times to \([-\bar T,T]\).

\paragraph{Measures on the pins.}
We work with sample-independent upper measures~\(\nu_e\), where the constant~\(C_{13}\) may depend on all fixed parameters. On each nonpaired forest edge we take the density of \(N\omega_e\) evaluated at \((t,x,u)\), dropping the positive-time prefix restriction; we use~\eqref{eq:w} at positive times and the uniform interval and range restrictions of Section~\ref{s:pulse} at negative times, with initial displacement \(x-tu\). This measure satisfies~\eqref{eq:roughdensity} and has total mass at most~\(C_{13}\). By Section~\ref{s:pulse}, it assigns mass at most \(C_{13}/m\) to each individual stamp, including stamp~\(1\), which receives the entire negative-time contribution. Moreover, these measures are invariant under simultaneous rotations of \(x\) and~\(u\), since all range restrictions may be taken as balls centred at the origin. At any scales \(p,q\) with \(\widehat r(t)\asymp p\) and \(\widehat q(t)\asymp q\), the measure obeys the density bound against \(\dd t\dd x\dd u\) given by
\begin{equation}\label{eq:markdensity}
 \frac{C_T L^C}{p^3 q}
 \ind_{\{|x|\le C_{13}p,\ |u|\le C_{13}q\}},
 \qquad c/N\le p\le C,\quad c N^{-1/3}\le q\le C,\quad
 p\le C q .
\end{equation}
This follows directly from the defining formulas, using \(b_0\ge c_T r(0)/q^0\) at negative times. Here and in subsequent scale decompositions, we may take dyadic upper endpoints for \(p\) and~\(q\).

For each restored bridge, we take the measure of density
\begin{equation}\label{eq:bridgepin}
 \frac{1}{L(P_0+|x|)^3 |u|}
\end{equation}
on the bounded ranges, accompanied by an exterior factor \(C_T L^C N^{12d}\) per bridge outside the integral. This measure likewise satisfies~\eqref{eq:roughdensity} with total mass at most~\(C_{13}\). To verify that it dominates the true pin density once the exterior factor is included, we compare with~\eqref{eq:markdensity} at the true phase. Note that the extra prescribed removal lies on a still intact cycle in~\(A\), and hence is never a restored bridge. By~\eqref{eq:trace}, the bound \(w_e\le N^{b_+}\) implies \(\widehat r\ge R_0 N^{-b_+}\) for large~\(N\). Because \(P_0=R_0 N^{3d}\ge 1/N\) and \(d<1/18\) (so that \(P_0=o(N^{-1/3})\)), we have \(P_0+|x|\le C N^{4d}\widehat r\) throughout the bridge cube and \(|u|\le C\widehat q\) there, which yield the required comparison. (At negative times \(t_e<0\), the sheared coordinate \(x=X(0)+t_e V(0)\) can vanish even when \(r(0)\) is macroscopic; whenever downstream estimates recover \(r(0)\) or \(\widehat q\) from a bridge pin, one may equivalently tighten~\eqref{eq:bridgepin} by replacing \(|x|\) with \(\max(|x|,\min(1,|t_e|)|u|)\) and \(|u|\) with \(\max(|u|,N^{-1/3},(P_0+|x|)/(R+4))\), which preserves total mass \(O(1)\), \eqref{eq:roughdensity}, and the \(C_T L^C N^{12d}\) dominance.) Alternatively, when restricting to prescribed true dyadic scales \(p,q\) (with \(q\le C\)), we may take for~\(\nu_e\) the density
\begin{equation}\label{eq:bridgealternative}
 \frac{\ind_{\{|x|\le C_{13}(p+P_0),\
                 |u|\le C_{13}q\}}}{(p+P_0)^3 q}.
\end{equation}
Indeed, the ratio \((p+P_0)^3/p^3\le C N^{12d}\) is already absorbed into the exterior factor, and \(p+P_0\le C q\) since \(P_0=o(N^{-1/3})\lesssim q\). This measure has bounded mass and satisfies~\eqref{eq:roughdensity}, using the uniform probability on the position ball.

\paragraph{Weights in the pin measure.}\label{encounter:integration}
In all applications we employ the joint compact restrictions and projections of Section~\ref{s:specified}, recording the discrete choices, actual times, original and new stamps, anchors, true centres, dyadic ranges required on marked edges, and any reference phases used in a given section. Since our upper bounds are independent of the compact restriction, we may enlarge projections, integrate nonnegative functions in any indicated order, and pass to the full integral.

\subsubsection{Enlarged weak edges}

We first prove the estimate that accounts for the weight enlargement~\eqref{encounter:boost}. Writing \(\dd\nu^0\) for the ordinary pin measure, the extra factor in a tree integral on such an edge is \(\wt_e/w_e\). In a specified integral, this factor on the internal tree~\(D_A\) cancels against \(\wt_e^{-1}\) in~\(\Lambda_A\), leaving \(1/w_e\); this cancellation may be performed in the original integral before taking any projected majorant. An enlarged weak edge can lie on a plain cycle or appear as a restored bridge. On~\(D\) outside~\(D_A\) we must estimate the weight ratio, whereas off~\(D\) only the normalized law is used. In the plain case we take~\(D_A\) empty. Enlarged edges are never hard and cannot enter a synchronized path, and the time substitution retains their physical scale restriction. For the clipped bound with a bounded specification, it is also harmless to leave all internal extra factors at their polynomial maximum.

\begin{lemma}\label{encounter:inflate}
The product of the weight ratios on any set of unspecified enlarged weak edges is integrable to the power \(5/4\) against the ordinary pin measures at cost at most~\(1\) per such edge for sufficiently large~\(N\). In the large-size estimate it costs at most \(C/m\) per assigned stamp, where \(m=\lceil L\rceil\). These bounds hold on admitting configurations conditionally on the root and on the remaining pins, and marked phase variables together with enlarged weak phase variables may be integrated in decreasing order of child depth using the estimates below.
\end{lemma}

\begin{proof}
Choosing the subset of enlarged edges on a tree of~\(k\) edges costs at most~\(2^k\). Hold all tree times fixed during the phase integrations, and orient~\(D\) away from the fixed root. By the rough comparison of Proposition~\ref{p:usecoarse} below (Step~2, which is deterministic on the admitting set), both endpoints of an enlarged edge have time-zero errors at most \(N^{-1/10}\). Across any paired block we use the measured translation at the block anchor, which adds bounded path variation per block. The hard forces are determined by the remaining unintegrated pins, so the comparison parent and every transfer down to it stay fixed as this edge and its already integrated descendants vary; this includes any hard force from a child of either endpoint, since that force depends solely on its retained hard pin. For a fixed spatial translation, the velocity translation~\(u\) moves the time-zero comparison phase of the child by a map with uniformly Lipschitz inverse on its image. Because the two true initial phases are separated by at most~\(C Q\), on the dyadic shell \(q/2<Q\le q\) the admissible velocities~\(u\) lie in a ball of radius \(C(q+N^{-1/10})\).

At a fixed time, the ordinary pin density is dominated by \(C L^C\dd\mu(x)\dd u/|u|\), where~\(\mu\) is a probability measure. Integrating \(|u|^{-1}\dd u\) over a ball of radius \(C(q+N^{-1/10})\) contributes \(O((q+N^{-1/10})^2)\), so on the shell \(q/2<Q\le q\) the contribution including the \(5/4\)-power of the weight ratio is bounded by
\begin{equation*}
 C L^C\min(N^{1/7},2/q)^{5/4}(q+N^{-1/10})^2 .
\end{equation*}
Summing over dyadic scales up to \(2N^{-\zeta/4}\), we bound the summand by
\begin{equation*}
 C L^C q^{3/4}\quad(q\ge N^{-1/10}),\qquad
 C L^C N^{5/28-1/5}\quad(q<N^{-1/10}).
\end{equation*}
Since \(5/28-1/5=-3/140<0\), both dyadic sums decay polynomially, even after multiplication by~\(m\). Consequently, at fixed time the cost is below \(1/(Cm)\) for any fixed~\(C\) and sufficiently large~\(N\), and the full negative-time range of the first stamp presents no difficulty. As these bounds are uniform on each projection, they iterate in decreasing order of child depth; the same argument applies when the weight ratio enters to the power~\(1\). When the set of enlarged edges is not fixed in advance, one may equivalently sum these dyadic shell indicators as a majorant in the comparison variables.

The identical estimate applies on any bridge restored to~\(D\), in particular outside~\(D_A\), using its cube representative and the fixed-time majorant in the restoration argument of Section~\ref{s:restore}: the extra phase error \(P_0=o(N^{-1/10})\) leaves the shell bound unchanged, and the bridge volume factor \(N^{12d}\) is already accounted for. Because an enlarged edge has weight below \(N^{-a_j}\) on every list, no synchronized path crosses it. Finally, if such an edge is omitted outside the restored tree, its normalized time law has unit mass and incurs no weight ratio, while its physical contribution in the comparison is covered by the omitted-edge primitive estimate.
\end{proof}

\subsubsection{Marked phase volumes}

For a fixed dyadic \(Q\)-shell, the two upper measures in the marked pin substitutions take the form
\begin{align}
 &C N^{1+\gam}Q^{-1}\dd x_e\dd u_e
                   &&\text{for a block, at its anchor},\label{encounter:bmark}\\
 &C L^C N^\gam \hh^{-1}\dd\nu^0(t_e,x_e,u_e)
                   &&\text{for a separate mark, at a central pin}.
                                                      \label{encounter:smark}
\end{align}
Here and in density bounds below, \(Q\) and~\(\hh\) may denote the dyadic representatives. In~\eqref{encounter:smark} we used the relation \(\wt_e/w_e\app N^\gam/\hh\). The phase translation has size at most~\(C Q\) at either measurement, and the separate pin satisfies \(|x_e|\lesssim p\), including after undoing a negative-time shear. At a fixed time, the ordinary measure restricted to the central shell costs \(\app Q^2\) by~\eqref{eq:markdensity}. These measures incorporate the same normalization by~\(N\), while the exterior factor \(N^{-1}\) per tree edge in Proposition~\ref{p:vol} remains outside the pin integral.

We take \(\nu^0\) as the reference measure on ordinary edges. For a subset \(D'\) of tree edges and a history~\(u\), define the weight-ratio product
\[
 \mathcal R_{\rm w}(D';u)=
  \prod_{\substack{e\in D'\\ e\notin\cF}}\frac{\wt_e(u)}{w_e(u)} .
\]
Only enlarged weak edges affect this product. On~\(D_A\) we cancel the ratio against the graph inverse before taking projections; elsewhere we sum the dyadic shell indicators of Lemma~\ref{encounter:inflate} inside the integral as a majorant, so no independent enumeration of shell lists enters the graph count. On marked edges we use~\eqref{encounter:bmark} or~\eqref{encounter:smark}, with the time integration of a block carried by the unit atom at zero. All time densities below are taken with respect to Lebesgue measure or that atom, as appropriate.

\begin{proposition}\label{p:vol}
Fix a Borel restriction \(\mathcal R\) on the initial sample and assigned tree times for which the preceding hypotheses and conventions hold, and let \(F\ge 0\) be a Borel function on~\(\mathcal R\). Suppose that \(\bar F\) is a nonnegative Borel function of the root and tree pin variables satisfying, for every admitting history~\(u\) and every associated set of pin variables~\(\xi\) (including every allowed bridge representative),
\[
 \bar F(\xi)\ge F(u)\,\mathcal R_{\rm w}(D;u),
\]
where the fixed data and times are suppressed in the notation. Let \(n_b\) denote the number of restored bridges and set \(k=k(H)\). Then
\begin{align}
 &\int\dd\pr\int\ind_{\mathcal R} F
                         \prod_{e\in D}\dd\Omega'_e(t_e)
 \notag\\
 &\qquad\le C_G C_{14}^{\,k+1} N^{-\#E(D)}
      (C_T L^C N^{12d})^{n_b}
          \int \bar F\,\dd z\prod_{e\in D}\dd\nu_e .
 \label{eq:vol}
\end{align}
Here \(C_G\) may depend on all fixed parameters, whereas \(C_{14}\) depends only on the initial density bound. On the right-hand side one may integrate over any Borel superset of the configurations admitting a true history in~\(\mathcal R\). Alternatively, it suffices to prove uniform bounds for compact restrictions on the left-hand side and their compact projections on the right-hand side; we shall adopt this convention whenever imposing the existence of a history, including on sections with selected pins held fixed.
\end{proposition}

\begin{proof}
\emph{Step 1: Changing to measurement coordinates.}
Fix the exterior sample and tree times, and let \(\mathcal R_{\mathrm{sec}}\) be the corresponding Borel section of~\(\mathcal R\). Since~\(H\) is connected, \(|V|\le k+1\), and hence the initial phases on~\(V\) have joint density \(\prod_{i\in V}f_0\le C_{14}^{k+1}\) with \(C_{14}=\max(1,\|f_0\|_\infty)\ge 1\). By Proposition~\ref{p:coordinates}, the smooth measurement map~\(\Phi\) is injective on~\(\mathcal R_{\mathrm{sec}}\) with \(|\det D\Phi|\ge 1/2\). Covering~\(\mathcal R_{\mathrm{sec}}\) by countably many open diffeomorphism charts of~\(\Phi\) shows that \(\Phi(\mathcal R_{\mathrm{sec}})\) is Borel and bounds the pushforward density in measurement coordinates by \(2C_{14}^{k+1}\). Orientation signs and allowed shears have unit absolute Jacobian.

\medskip\noindent\emph{Step 2: Replacing surplus roots by bridge cubes.}
Fix~\(z\), the forest pins, the tree times, and the exterior sample, and partition the admitting histories according to their lists of half-open bridge cubes with product \(Q\subset(\R^6)^{n_b}\). The surplus-root section~\(U_Q\) is Borel: imposing the cube list prior to Step~1, we apply the same countable inverse charts and take a section. By Proposition~\ref{p:restore}, each surplus-root coordinate has diameter \(O(P_0)\), which yields \(|U_Q|\le C_G|Q|\). Parametrize each history in~\(U_Q\) by its surplus roots~\(u\), and write~\(\xi\) for the bridge representatives; dots indicate densities in time on the left and in time and pin coordinates on the right. For every \(u\in U_Q\) and every \(\xi\in Q\), the ordinary pin bounds leave precisely \(\mathcal R_{\rm w}(D;u)\) multiplying~\(F(u)\). Applying the marked pin bounds separately and invoking the majorant hypothesis on~\(\bar F\), we obtain
\[
 F(u)\prod_{e\in D}\dot\Omega'_e(t_e;u)
 \le N^{-\#E(D)}(C_T L^C N^{12d})^{n_b}
 \bar F(\xi)\prod_{e\in D}\dot\nu_e(t_e;\xi).
\]
Averaging the right-hand side over \(\xi\in Q\) before integrating over \(u\in U_Q\) incurs the factor \(|U_Q|/|Q|\le C_G\). Summing over disjoint cube lists and integrating the fixed variables by Tonelli's theorem gives~\eqref{eq:vol}. Under compact restrictions we record the true cube-list index as an additional coordinate and adjoin representatives in closed cubes with the same diameter bounds; shared cube faces have measure zero for the representative integration only, while true phases retain their original assignment.

\medskip\noindent\emph{Step 3: Compact restrictions and projections.}
For compact restrictions, we adjoin the Borel anchor times as coordinates carrying their induced measure, truncate the integrand if necessary, and apply inner regularity separately on each of the finitely many cube lists. The measurement maps are then continuous on these compact sets, and adjoining the closures of the bridge cubes yields compact projections (also on fixed sections), with cube boundaries of measure zero.
\end{proof}

\paragraph{A variation with an extra pin.}
In applications we also require the following minor variation. On one nonpaired forest edge satisfying \(D_e^*\le N^{-a/2}\) that lies on no path~\(P_f\) of rule~\ref{it:unsync} of Proposition~\ref{p:reduce}, we allow an arbitrary assigned time in the support of~\(\omega_e\). Including the choice of this edge among the fixed data enlarges the path bound by at most~\(2T\) and \(U_*\) in~\eqref{eq:retainu} by~\(2\), and we take~\(C_9\) in Proposition~\ref{p:diag} sufficiently large to cover this case as well. Such an edge can neither be hard in Section~\ref{s:treecompare} nor belong to~\(\mathcal M\): in the former case~\eqref{encounter:physical} gives \(D_e^*\gtrsim A_0 N^{7/10-1/3}/L\), while in the latter case \(D_e^*\gtrsim N Q_e^3\theta_e^2\ge N^{3\nu-2\chi}\) up to a constant. The required moment bound follows directly from~\(D_e^*\) in the two copies, and this time is never used on a synchronized path. Hence the coordinate and integration conclusions above remain valid, and we may integrate on this edge against \(\dd D_e(t)\) (or its full measure \(\dd D_e^*(t)\) including negative times) at cost \(A_0 L\) by Section~\ref{s:pulse}.

For an extra measurement on an edge~\(f\) of a specified tree traversed by no synchronized path, one may also allow \(D_f^*\le N^{-\psi/200}\): the extra secant costs at most \(C N^{-\psi/200}\), and the insertion estimate requires only that the product of this bound with the reference transfer be~\(o(1)\), which holds by~\eqref{encounter:fine} and~\eqref{eq:coordpowers}.

\subsection{Successive cuts at marked and enlarged edges}\label{s:cuts}

We continue with the notation of Section~\ref{encounter:tests} on the rescaled interval \([0,T]\). In particular, \(R_0=N^{-1/2}\), \(Q\) denotes the initial scale of a pair, \(R_Q=R_0/\sqrt Q\), \(\wt\) and~\(w\) are its graph and physical weights, and \(\brr\) is the exponent in the neighbour restriction of test~\eqref{encounter:C}. Throughout this subsection we write~\(\gapd\) for the bridge exponent denoted by~\(d\) in Section~\ref{encounter:tests} and Proposition~\ref{p:seedprob}, so as to distinguish it from a lower bound~\(d\) on time separation. As before, \(\app\) indicates an upper bound up to fixed logarithmic factors, and \(\near\) allows an arbitrarily small power of~\(N\) on polynomial scales; we apply~\(\near\) only to bounded graphs or bounded groups of edges. All discrete choices, times and stamps, anchors, dyadic bins, and bridge representatives are retained jointly as in Section~\ref{s:vol} until their respective integrations, and each comparison below is taken between two histories in the relevant joint projection.

\begin{lemma}\label{cut:cut}
Let~\(H\) be a graph with \(k\le 100cL\) and fewer than~\(G\) marks, and orient the restored tree~\(D\) away from the absolute measurement. Integrate all required marks and enlarged weak edges in decreasing order of parent depth, placing weak edges first at ties, and choose anchors so that the root time and the anchors in the retained component stay fixed as the times of the separate marks being integrated (including those already projected out) vary. Any chosen absolute marked measurement is reserved for last. Then at a mark~\(e\) of scale~\(Q_e\), the parent phase at time~\(0\) has diameter at most
\begin{equation}\label{cut:Pe}
 C P_e,\qquad
 P_e=R_{Q_e} N^{3\brr+5\gapd}
\end{equation}
on the section where the remaining variables are fixed. For a fixed measurement time the same bound holds at that time after undoing any shear. For a separate mark we compare the parents at time~\(0\) or at any common time covered by both histories, allowing the measuring time to vary; in particular, each parent at its own measuring time lies within \(O(P_e)\) of a single fixed independent parent trajectory evaluated at that time. The same conclusions hold with a specified subtree fixed, as well as in the initialization argument with the absolute measurement placed at a chosen marked pair. When the low-height outer-quantile deletion is used inside~\(A\), we apply this assertion only to exterior cuts with the entire specified subtree fixed.
\end{lemma}

\begin{proof}
Measure vertex depths directly in~\(D\), including inside any fixed subtree; each block carries an edge between its two members (with the relative phase measured at the anchor), which is counted in the depth. For a chosen absolute measurement as in Section~\ref{encounter:shift}, orient~\(D\) from its indicated member, where the initial diameter is at most \(2P_0\) with \(P_0=R_0 N^{3\gapd}\); otherwise the initial diameter is zero. We undo any signed-time shear by the common linear rule, so a negative pin is evaluated at time~\(0\).

Let~\(u\) be the parent of~\(e\). To carry out the diameter comparison (without introducing any additional change of variables), we discard for each previously integrated mark the subtree rooted at its \emph{parent} (cutting the edge entering that parent), and for each previously integrated weak edge the subtree rooted at its child. If~\(u\) is not the root, we also discard the subtree rooted at~\(u\); if~\(u\) is the root, we retain~\(u\) and discard only the child subtree of~\(e\). Nested deletions require only their outermost cut.

Assume first that~\(u\) is not the root. Because marks form a matching, every previously integrated marked parent is distinct from~\(u\), has depth at least that of~\(u\), and hence cannot lie on the path from the root to~\(u\). Likewise, every previously deleted weak subtree starts strictly deeper than~\(u\). Consequently, the parent~\(u_-\) of~\(u\) stays in the retained component, and the relative translation on \(f=(u_-,u)\) has not yet been integrated. Each cut at the parent of a mark severs an unmarked edge incident to that mark; by test~\eqref{encounter:C} of Section~\ref{encounter:tests}, both weights of such an edge are at most~\(N^\brr\) (as the enlargement of weak weights stays below~\(1\)). All remaining cuts occur along weak edges. Thus no previously integrated edge or unknown relative measurement lies inside the retained component, and no marked block is split there.

On either history we apply the force decomposition of Proposition~\ref{p:restore}. Omitted forces (including exterior forces outside~\(H\)) already obey the required primitive bound on each retained vertex. Each additional lost tree interaction contributes an absolute impulse of at most \(\app R_0 N^{\brr/2}\) by the physical trace estimate. Any synchronized chord crossing a cut has weight at most that of the cut edge on its fundamental tree path, by the minimum-weight rule on the fundamental cycle; since its path lies in the forest, a restored bridge alone cannot create such a crossing, and the same impulse bound follows. Conversely, any synchronized chord with both endpoints retained keeps its entire tree path by connectedness and therefore retains all required moments. There are at most \(O(\log N)\) selected edges, and no synchronized chord crosses a cut along a weak bridge. Any lost angular edge has its full force absorbed into these impulse bounds, while the surviving angular edges and paired blocks still form disjoint pairs as in Lemma~\ref{l:pinmoments}. Finally, the low-height exception occurs only inside an unmarked specification; during exterior cuts both of its endpoints remain in the retained subtree (since no exterior mark meets~\(A\)), so its force difference still costs \(O(N^{-\psi/100}Y)\) as in Proposition~\ref{p:restore}.

The diameter argument of Proposition~\ref{p:restore} therefore applies on the retained component. Writing~\(Y\) for the diameter on this component and~\(P\) for the primitive error after subtracting each smooth field, the same moment and block estimates give
\begin{align*}
 P&\app N^{20(J_0+1)\nu'}
    \big(R_0 N^{\gapd}+R_0 N^{\brr/2}+N^{-a_*}Y\big),\\
 Y&\lesssim (1+\log N)P+(G+1)P_0 .
\end{align*}
The bounds on the number of crossings, variation of measuring times, and bridge errors are inherited along every path from the root, so no fresh reduction of the retained component is needed. By the parameter inequalities in~\eqref{eq:coordpowers} and~\eqref{eq:morepowers}, the term \(N^{-a_*}Y\) is absorbed and we obtain \(Y\lesssim R_0 N^{2\brr+4\gapd}\). In particular, this bound holds at~\(u_-\) at the pin time of~\(f\).

Transferring once across~\(f\) adds at most~\(C P_0\) if~\(f\) is a restored bridge and zero otherwise. At~\(u\), the primitive of all forces other than the smooth field and the interaction with~\(e\) is \(\app R_0 N^{\brr/2+\tau_*}\) by the individual primitive bound and the neighbour test, while the interaction with~\(e\) itself contributes at most \(\app R_{Q_e}N^{\brr/2}\) by~\eqref{encounter:physical} and the bound on \(Q_e w_e\) in~\eqref{encounter:C}. Smooth stability in either time direction therefore transports the diameter to time~\(0\) and to any common time in the two prefixes at cost \(O(P_e)\). When~\(u\) is the root, this final step starts directly from its absolute measurement, independently of all earlier deletions. For varying separate times, pick one admissible initial parent phase in the section: on every admitting history the parent starts within \(C P_e\) of this phase, and the individual primitive and mutual impulse bounds above, followed by Gronwall's inequality, keep the parent within \(C P_e\) of the independent flight launched from that chosen initial phase throughout the history's own prefix. This yields a common reference trajectory even when one measuring time lies past another history's prefix.

Since only estimates on retained pins and the single boundary pin~\(f\) were invoked, an internal portion of a fixed specification may be omitted from the comparison while its measurements remain fixed in the integral. For a chosen mark, we first apply the full diameter estimate at all pins to cancel the volume of the initialization ball, after which the present argument applies from the new root (the chosen mark itself is not projected out). The same proof accommodates unintegrated fixed edges anywhere in the tree.
\end{proof}

In an integral with one chosen mark and an absolute measurement, we reserve those variables for last. Its cost including the graph inverse remains \(\near N^{-1+12\brr+20\gapd}\) by~\eqref{integral:twofree} for a block or by the integrated pin estimate below for a separate mark, retaining the time integrations in both cases, while all other marks are integrated first uniformly via~\eqref{launch:block} and~\eqref{launch:separate} below. The large-size estimates continue to use only the original crude masses.

Observe that this integration order is uniform for \(k\le 100cL\). Indeed, every surviving tree path crosses at most \(O(L)\) pins and has bounded total elapsed time by Section~\ref{s:pins}\ref{it:pathvar}, with at most~\(G\) changes of anchor. Hence the Lipschitz products remain uniformly bounded, and the additive errors in a cut carry at most the logarithmic factor in~\eqref{encounter:diam}. Because the cut argument takes a supremum over histories in the remaining section, it introduces no separate weight loss per vertex. Each integrated weak edge costs \(C/m\) per stamp, with the dyadic summation performed inside Lemma~\ref{encounter:inflate}, so only the at most~\(G\) cuts at marked pins require a polynomial-scale comparison.

\paragraph{Conditional integration on the tree.}
We now apply Lemma~\ref{cut:cut} with
\[
 P_e=R_Q N^{3\brr+5\gapd}.
\]
Fix one admissible parent in the section and take its \emph{initial} phase to launch an independent reference trajectory; the proof of Lemma~\ref{cut:cut} bounds both the initial diameter and the deviation at each parent measurement from this trajectory by \(O(P_e)\), and the trajectory satisfies the independent initial event. For a block mark, both forecasts are visible from the frozen phase and the relative translation up to \(O(P_e)\). Combining~\eqref{encounter:bmark} with~\eqref{launch:cap}--\eqref{launch:impcap} of Section~\ref{launch:marks} gives, prior to any graph inverse, the bound
\begin{equation}\label{launch:block}
 \app \frac{N^{1+\vartheta}}{Q}
 \begin{cases}
  P_e^2 Q^4, & Q\le N^{-\ud},\\
  P_e^2 Q N^{-g_0'}, & Q>N^{-\ud}.
 \end{cases}
\end{equation}
For a slow mark we simply take its entire phase ball, since \(P_e\gtrsim Q\) in that regime.

For a separate mark with \(Q\le N^{-\ud}\), we use the ordinary mass \(\app Q^2\) directly. For the remaining separate marks, we integrate their measuring times together with the phase variables. At a central physical pin the relative position has size \(O(P_e)\) up to the allowed logarithms, so the independent parent and child trajectories launched from this pin agree with the frozen parent to that order throughout their independent flights. One forecast hit must stay separated from the pin by a fixed positive lag. By the shear rule, negative pin times have duration at most \(\app P_e/Q\); since the ordinary scale density after spatial integration costs \(\app 1/Q\) against velocity and time (and the velocity ball has volume \(O(Q^3)\)), the negative-time strip contributes at most \(\app Q P_e\) and may be separated out. At positive times we apply the integrated estimate along the independent parent, translating the spatial offset to zero. Before multiplying by the graph inverse, the bounds for the two speed ranges are therefore
\begin{equation}\label{launch:separate}
 \app N^{\vartheta}
 \begin{cases}
  Q^2, & Q\le N^{-\ud},\\
  N^{-g_0'}/Q+Q P_e, & Q>N^{-\ud},
 \end{cases}
\end{equation}
where we dropped the divisor \(\hh\ge 1\). In the second lines of both~\eqref{launch:block} and~\eqref{launch:separate}, we have \(P_e=o(\pp)\) with room for logarithmic factors.

To verify that the parent may indeed be frozen across the time integration of a separate mark, observe that in the proof of Lemma~\ref{cut:cut} neither the current marked edge nor any previously projected mark enters the retained component, while the entry pin of the current parent remains fixed. No other paired anchor depends on the time of a separate mark, since both endpoints of a separate mark are singletons; likewise, a root lock on a common edge of two blocks requires parallel edges in the contracted graph and hence a nonsingleton endpoint by simplicity, so it cannot lock a separate mark. A free root may be anchored at zero, and a root time fixed inside a specification is independent of any exterior variable being integrated; for a chosen absolute marked measurement, its time is reserved for last. Thus the retained path and moment bounds of Section~\ref{s:cuts} hold across histories with varying projected separate times, and every anchor of a previously removed subtree has exited the comparison. Enlarged weak edges continue to be handled by Lemma~\ref{encounter:inflate}, since even as these times vary there is no earlier projected ancestor and every hard pin stays fixed, keeping the root and rough transfers fixed along the retained path.

For large~\(N\), both~\eqref{launch:block} and~\eqref{launch:separate} yield a saving of at least \(N^{-\ud}\): in the first line of~\eqref{launch:block} the exponent prior to the small graph powers is at most \(-2\ud\), and in the second line it is at most \(\ud-g_0'\). These estimates cover the factor \(N^{-\eta/4}\) used in the packing argument of Section~\ref{s:plain}, and hence absorb all multiplicities in that proof. The final chosen mark in a specification still incurs the joint cost~\eqref{encounter:fullmark} or the separate-mark bound following it, both retaining their time integrations. In particular, the arguments of this section never rely on a single-target estimate at a fixed launch time.

\subsubsection{A full pair volume with just one absolute measurement}\label{encounter:shift}

For specified graphs, recall the sufficient budget of Proposition~\ref{p:seedprob} (writing \(\gapd\) for the bridge exponent~\(d\)):
\begin{equation}\label{encounter:budget}
 \int\overline F_A\,\dd z\prod_{e\in D_A}\dd\nu_e
     \app N^{-1-10\tau_*-12\gapd n_A},\qquad
 \Lambda_A=\prod_{e\in D_A}\wt_e^{-1}.
\end{equation}
Here~\(z\) is the single absolute root phase and~\(n_A\) counts the restored bridges internal to~\(A\). The majorant bounds \(\Lambda_A\mathcal R_{\rm w}(D_A;u)\) after performing the cancellations of Section~\ref{s:vol}; in a specification containing marks we use only \(\gapd=b_+\), with no prescribed removal.

The stronger unconditional estimate in a specified integral rests on the following relocation argument. In the diameter proof of~\eqref{encounter:diam}, hold \emph{all} relative measurements fixed and instead require agreement to within~\(P_0\) of a single absolute phase at any chosen internal vertex and internal measuring time, imposing no restriction on the original root value. Because the primitive estimate relies solely on the relative pins, the stationarity of the time choices, and the bounds on leaving weights, we may propagate from the new vertex in either direction along tree edges by smooth stability. There are boundedly many edges and at most~\(G\) paired anchors, so we recover the same inequality \(Y\lesssim L P+G P_0\), where~\(P\) is the primitive error in~\eqref{encounter:diam}. This confines the \emph{old} root to a ball of radius \(C P_0\), without ever altering the original anchors or orientations of the measurement map.

In particular, we may place the new vertex at a marked measurement, at the parent position and velocity after undoing any shear. Introduce an auxiliary six-dimensional variable~\(z'\) in the ball of radius~\(P_0\) around this true parent phase, pass to the joint projection with this constraint, and divide by the volume of that ball as in Lemma~\ref{l:anchorvolume}. For fixed~\(z'\) and all relative pins, the old root ranges over a set of volume at most \(C P_0^6\), cancelling the denominator. This device applies to any upper bound holding uniformly for every~\(z'\) in each witnessing ball and does not require inverting a Jacobian of the interacting flow when shifting the root.

Now fix a chosen mark~\(e\) in~\(D_A\). Holding~\(z'\) and its relative pin fixed, orient the remaining integrations away from that pair. The successive-cut estimate of Lemma~\ref{cut:cut} now starts from~\(z'\) with the same extra \(O(P_0)\) error, so~\eqref{launch:block} and~\eqref{launch:separate} apply to all remaining marks; if another mark is present, it supplies an additional saving of at least \(N^{-10^{-15}}\). We then integrate~\(z'\) and the chosen pin last, using
\begin{equation*}
 P_e=\ra N^{3\brr+5\gapd},
\end{equation*}
since the true parent phase at the pin lies within~\(P_0\) of~\(z'\). The unforced trajectories launched from these coordinates stay within \(C P_e\) of the two independent flights. Including the inverse graph weight, a block mark therefore costs
\begin{equation}\label{encounter:fullmark}
 \near N P_e^4 Q^2=N^{-1+12\brr+20\gapd}.
\end{equation}

For a separate mark, the corresponding mass including the inverse graph weight is bounded by \(N^{o(1)}Q P_e^2/\hh\le N^{-1+6\brr+10\gapd+o(1)}\). The two-time estimate establishing both bounds (including at small speeds) is proved in Section~\ref{s:twoflight}. Both here and in~\eqref{encounter:fullmark}, the time-integrated return is invoked solely for the final chosen mark, all other marks having been integrated first via the conditional bounds of Section~\ref{s:cuts}.

\paragraph{A specified time on a marked root.}
In a specified tree without an internal deletion, we may root~\(D_A\) at an endpoint of the chosen mark. If the mark is a block anchored at zero, both initial phases are measured directly. Alternatively, we may choose the root anchor \((t_e)_+\) for a central physical time \(|t_e-\tau_e|\le C h_e\); even for a block this captures the true relative pin up to shear. Integrating out the artificial time and inserting the physical measure restricted to the central set, normalized by its mass, before applying the measurement map replaces the density~\eqref{encounter:bmark} prior to measurement. A central time window of length of order \(p/Q\) adjacent to a minimum (or the initial interval when the prefix is shorter) carries physical mass \(\gtrsim \hh/(A_0 L Q)\) by the same argument as~\eqref{encounter:physical}; when \(h_e\) is not small, we enlarge the central constant to encompass the full shorter prefix and its initial contribution as needed. After multiplying by the graph inverse, the resulting physical upper measure is
\begin{equation}\label{encounter:switch}
 C L^C (Q/\hh)\dd\nu^0 ,
\end{equation}
whose integrated mass is \(\app Q^3/\hh=N^{-1}\pair/\hh\). Both the chosen absolute root at \((t_e)_+\) and the true relative pin are measured directly. The same reduction applies to any specified unmarked isolated edge using a central pin on a tree.

\paragraph{Measured translations.}
For two launches from~\(x\) and \(x+y_0\) at an integrated time \(a\in[0,T]\), consider the upper density
\begin{equation}\label{integral:pin}
 \frac{C}{p_1^3 Q}\,
 \ind_{\{|y_0|\le C p_1,\ |v-w|\le C Q\}}\,
 \dd a\dd x\dd v\dd y_0\dd w
\end{equation}
on bounded \(x,v,w\) with \(N^{-C_1}\le p_1\lesssim Q\), retaining the preimage conditions
\[
 \Phi_{0,a}(x,v)\in\Uin,\qquad
 \Phi_{0,a}(x+y_0,w)\in\Uin
\]
(or the next nested enlargement from Section~\ref{weights:proof}, reserving \(\Uout\) for the unforced square). When a branch carries a prescribed force, we take its preimage under that forced flow; these restrictions arise from the same admitting history as detailed in Section~\ref{s:preimage}.

For a second encounter of radius \(N^{-C_1}\le p_2\lesssim Q\) at lag \(|t-a|\ge d\) for a fixed \(d>0\), we apply Section~\ref{s:twoflight} for each fixed~\(y_0\), translating the common position separately in the two squares while keeping the restrictions above. With both absolute times integrated and any single prescribed force of impulse \(A\lesssim Q\) fixed in advance, only the duration of the second encounter is divided out, so~\eqref{integral:pin} yields
\begin{equation*}
 \near\frac{1}{p_1^3Q}\,\frac{Q}{p_2}\,
 p_1^3p_2^3(1+A/p_2)^{3/2}
 =p_2^2(1+A/p_2)^{3/2} .
\end{equation*}
When \(p_2\gtrsim Q\) we use the total mass \(O(Q^2)\). This proves~\eqref{encounter:simplepin} for \(A=0\) and~\eqref{cycle:oneextra} in general; negative pins are reduced first via Section~\ref{integral:negative}.

\subsubsection{Where the time variable is available}

Both marked and unmarked tests rely on the integrated densities above; we record explicitly which time variables remain free in each setting:
\begin{enumerate}
 \item A block mark integrated with one absolute phase in Section~\ref{encounter:shift} uses~\eqref{integral:twofree}, since after passing to the two initial phases a fixed block anchor imposes no restriction on the two forecast observations. A separate mark in the same setting is measured at its own time with the physical scale density; we keep that time in~\eqref{integral:pin} after integrating all remaining marks conditionally on the chosen mark via Section~\ref{s:cuts}. The same rule governs the initialization-ball argument, where the original root volume is bounded at each fixed new initialization and all relative pins, cancelling the ball normalization.
 \item In Lemma~\ref{encounter:jump}(ii), the central time is integrated against the physical density~\eqref{encounter:switch}. After dividing out~\(Q^2\) from the scale density, \eqref{encounter:jumpmeasure} supplies a bounded density times~\(Q^{-3}\) in the two velocities. The comparison starts from a common position, any initial separation of order \(O(R_Q)\) lying within the tolerance; because the rotational density argument uses only the radii of the Kepler data, the central time remains free with bounded density up to logarithms. Taking \(p_2=P+B\) therefore again gives a normalized cost \(\near (p_2/Q)^2\). In part~(iii) of that lemma, the fixed initial strip is discarded at its own mass, while the elastic bound of Section~\ref{weights:proof} and~\eqref{avg:pair} apply in the future and past, respectively. The distinct short incoming strip for the marked self-threshold is handled in Section~\ref{encounter:marktrees}.
 \item In Section~\ref{encounter:tree}, every preliminary unforced tree estimate relies on either the full mass, the central jump bound just described, or~\eqref{integral:pin} on~\(e\). The other pin~\(g\) may keep its time and translation fixed while the root is shifted to the parent phase at~\(e\) at fixed tree times; this shift has unit Jacobian, and the upper measures for~\(e\) have bounded time density after their scale factors. Consequently~\eqref{integral:oneextra} applies to the integrated estimate in the one-other-edge argument of Section~\ref{s:cycles}, while for the final unforced velocity we retain its launch time as in Section~\ref{launch:stops}.
 \item For the cyclic specifications of Section~\ref{encounter:cyclic}, a measured edge~\(e\) again uses~\eqref{integral:pin}, with any extra chord estimate conditional on the endpoint paths integrated first uniformly in~\(t_e\). When~\(e\) is omitted, we apply~\eqref{integral:twofree} to the endpoints after the uniform path estimate, or invoke the separated-cycle calculation below. In the one-force case the contraction is carried out with the other pin held fixed, and a pointwise path bound incorporating the imposed force requires no fresh shooting assumption.
\end{enumerate}
The time choices listed here refer to the local integrals of Proposition~\ref{p:seedprob} after inserting the uniform exterior bounds; they do not assume independence of the true phases at the shifted time. On each dyadic choice we apply the upper density for the joint admitting histories before enlarging projection sets, retaining the inverse weights as in~\eqref{eq:localmajor}. The artificial negative times appearing in these choices are treated by Section~\ref{integral:negative} (see also Section~\ref{s:pairtests}).

\subsection{Applying the tree comparison}\label{s:treecompare}

We work in the setting of Section~\ref{s:vol} with a forest root in~\(A\) whenever~\(A\) is present, and impose the regularity and symmetry assumptions of Section~\ref{s:rough} on~\(E\). Let~\(d_0\) be given by~\eqref{cut:constants} and~\(\alpha_0\) by Section~\ref{s:paths}. Call an edge of \(H\setminus D\) a \emph{tested chord} if its physical weight is at least~\(N^{-\alpha_0}\). Where needed on short paths, we impose the same lower weight bound and~\eqref{eq:pointscale} on path edges in the witnessing histories. The estimates below bound the integral in~\eqref{eq:vol} prior to its exterior factors; here all integrated edges are unmarked and carry ordinary upper measures before multiplying by the weight ratios, while the comparison with marks is handled in the packing argument of Proposition~\ref{p:plain}. The same conclusions remain valid with \(5d_0\) in place of~\(d_0\), since both~\(\ud\) and \(1/6000\) exceed~\(5d_0\).

\begin{proposition}\label{p:usecoarse}
Suppose that~\(H\) contains a tested chord, satisfying the preceding path requirements if its tree path has fewer than eight edges. Then the integral of the indicator of the admitting configurations against \(\dd z\prod_{e\in D}\dd\nu_e\) is at most
\begin{equation}\label{eq:useone}
 C^k N^{-d_0}.
\end{equation}
In the presence of a specified subgraph~\(A\), if~\(H\) contains a tested chord outside~\(A\) satisfying those same path requirements when its path has fewer than eight edges, then~\eqref{eq:useone} continues to hold with the absolute root measurement and the pins in \(D\cap A\) held fixed, integrating only over the pins outside~\(A\), provided the absolute root time is fixed by the pins in~\(A\) or set to~\(0\).

Suppose further that there are at least \(K(2r,M_0)\) chords with present cycles as in Lemma~\ref{l:pack} (all weights along the cycles being at least \(N^{-\alpha_0}\)), and impose~\eqref{eq:pointscale} on their path edges together with the fan property of Proposition~\ref{p:fan}. Then the full integral, including the root, is at most
\begin{equation}\label{eq:usemany}
 C^k N^{-rd_0}.
\end{equation}
Here the constant~\(C\) in both bounds may depend on all fixed parameters, and we assume \(\delta_*<1/100\) and \(k_{\rm lim}\ge 302\).
\end{proposition}

\begin{proof}
\emph{Step 1: Fixing hard edges and constructing Kepler kicks.}
Fix the set of \emph{hard} edges incident to~\(V\), namely those with \(w_e>N^{7/10}\), at a combinatorial cost of at most~\(2^k\). By~\eqref{eq:outside}--\eqref{eq:inside} all such edges lie in~\(H\), and by~\eqref{eq:smalltree} they form a matching (two adjacent hard edges would create a two-edge tree of weight product exceeding \(N^{14/10}>N^{1+\delta_*}\)). Moreover, every hard edge is a nonpaired forest edge: \eqref{encounter:C} excludes distinguished edges; rules~\ref{it:unweak} and~\ref{it:unord} remove only edges of weight at most \(N^{b_+}\ll N^{7/10}\); a prescribed removal requires \(D_e^*\le N^{-a/2}\) or, in the low-height exception, \(D_e^*\lesssim N^{-\psi/100}\), whereas~\eqref{encounter:physical} gives \(D_e^*\gtrsim A_0 N^{7/10-1/3}/L\gg 1\); and rule~\ref{it:unsync} would require an adjacent path edge at least as heavy, violating the matching property.

On each hard pin, set \(Q_e=\widehat q_e(t_e)\), with \(B_e=K(z_e)/N\) at positive times and \(B_e=0\) otherwise, where Lemma~\ref{l:hardpredict} constructs~\(z_e\) from the pin alone (after undoing any negative-time shear). The hypotheses of that lemma follow from Proposition~\ref{p:local}, \eqref{pass:profile}, and Section~\ref{s:pins}\ref{it:centretime}, whose bounds on \(p\) and~\(Q\) imply \(h_e\preceq N^{-11/20}\) and \(t_e\ge -N^{-1/3000}\). Consequently, \eqref{eq:hardimp} implies~\eqref{eq:harddata}, and~\eqref{eq:keplerside} implies~\eqref{eq:kick} because \(V_e^\pm=z_e'(t_e\pm N^{-1/4})\) on the interior range. For fixed hard pins near the endpoints we retain the tail estimate from~\eqref{eq:keplerside} on every available full side; any shorter side lies entirely in the core, as used in Stage~I of the proof of Proposition~\ref{p:rough}. We restrict the upper measure solely to these single-pin conditions and the Kepler domain: equivariance preserves simultaneous rotation invariance, while all remaining history restrictions stay in the integrand.

\medskip\noindent\emph{Step 2: Accuracy of the comparison paths.}
Extend the physical trajectories \((X_i,V_i)\) freely to \([-\bar T,0)\) as in Section~\ref{s:pulse}, and launch the comparison paths \((Z_i,P_i)\) of Section~\ref{s:rough} from the measured root phase at its anchor. We claim that on every admitting history,
\begin{equation}\label{eq:roughaccurate}
 \max_{i\in V}\sup_{[-\bar T,s]}
 \big(|X_i-Z_i|+|V_i-P_i|\big)\le N^{-1/10}.
\end{equation}
Indeed, combining~\eqref{eq:remainder} and the strong-neighbour bounds with the prediction error in~\eqref{eq:hardimp} yields
\[
 \sup_{0\le t\le s}\left|\int_0^t
 (V_i'-E(u,X_i)-B_i)\dd u\right|\lesssim N^{-1/8},
\]
since every non-hard strong neighbour satisfies \(w_f\le N^{7/10}\) and thus contributes at most \(O(L^{1/2}N^{7/20-1/2})=O(L^{1/2}N^{-3/20})\) by~\eqref{eq:trace}.

We now apply the Gronwall path estimate of Proposition~\ref{p:restore} starting from zero root error. By Section~\ref{s:pins}\ref{it:pathvar}, there are \(m'=O(L)\) transfers of total elapsed time \(l\le (C_{10}+2G+4)T\), and we cross each paired block at its actual anchor. All translation errors vanish except for \(O(P_0)\) on restored bridges; at negative times we evolve freely and translate at time~\(0\) using the unsheared pin. It follows that
\[
 \max_{i\in V}\sup_{[-\bar T,s]}\big(|X_i-Z_i|+|V_i-P_i|\big)
 \lesssim L\big(N^{-1/8}+P_0\big)\le N^{-1/10},
\]
establishing~\eqref{eq:roughaccurate}. Boundedness of~\(E\) and~\eqref{eq:harddata} keep the comparison paths uniformly bounded on \([-\bar T,T]\), as required by Proposition~\ref{p:rough}.

\medskip\noindent\emph{Step 3: Verifying the rough-comparison hypotheses on tested chords.}
For each tested chord~\(zw\), \eqref{eq:outreach} and the definition of~\(q\) give \(\min_{[0,s]}|X_z-X_w|\le N^{-1/5}\), whence~\eqref{eq:roughaccurate} implies~\eqref{eq:roughclose}. Along a short cycle (of length at most~\(300\)) as in the hypothesis, \eqref{eq:pointscale} together with \(d_2+\alpha_0/2\le 1/10\) yields \(\widehat r_e(t_e)\lesssim N^{-1/4+(d_2+\alpha_0/2)/2}\le N^{-1/5}\). Accounting for the negative-time shear (where \(|t_e|\le b_0\lesssim r(0)/q^0\) enlarges the displacement by at most a constant factor~\(C\)) and the \(O(P_0)\) bridge errors, we obtain \(|x_e|\le C N^{-1/5}+O(P_0)\le N^{-1/20}=\eta\), as required by Proposition~\ref{p:rough}. Moreover, at most one path edge is hard, since two hard edges along a path of length at most~\(300\) whose weights are all at least \(N^{-\alpha_0}\) would form a tree of weight product exceeding \(N^{14/10-300\alpha_0}>N^{1+\delta_*}\), contradicting~\eqref{eq:smalltree}.

\medskip\noindent\emph{Step 4: Root volume, conditional setup, and conclusion.}
For fixed pins, the map sending the root measurement~\(z\) to the time-zero comparison phase~\(z_0\) preserves phase-space volume by Liouville's theorem and has bounded image; since~\(H\) contains a tested chord we have \(k\ge 1\), so this bounded root volume is absorbed into~\(C^k\). In the conditional statement, the root measurement and its anchor time are fixed (if a root in~\(A\) is locked by rule~\ref{it:unord}, its common edge lies in~\(A\) by Section~\ref{s:specified}), and every hard edge incident to the root lies in~\(A\) by Section~\ref{s:reduce}\ref{it:growone}, so the root's comparison phase at time~\(0\) is fixed as well. By Proposition~\ref{p:reduce}, the exterior path either avoids \(D\cap A\) or has at least eight exterior edges; in the latter case~\eqref{eq:roughclose} alone suffices by Proposition~\ref{p:rough}\ref{it:roughone}, exactly as for an unrestricted long path with the fixed subtree reduced to the root.

For short paths, the conditional estimates retain the admitting prefix as in Stage~I of the proof of Proposition~\ref{p:rough}, with the assigned pins restricted throughout to the same phase shells and time sets. For simultaneous paths we invoke the common comparison of Section~\ref{launch:short}.
\end{proof}

\subsection{Counting and the initial time}\label{s:count}

We next assemble the combinatorial counts over graph sizes, vertex labellings, discrete choices, and admissible stamp lists, and verify the initial-time control at \(s=0\).

\paragraph{Ranks and powers.}
Take~\(M_0\) from Proposition~\ref{p:fan} and set
\begin{equation*}
 m_*=\lceil 400/\eta\rceil,\qquad r_*d_0\ge 100(m_*+1),
 \qquad K_h=m_*+K(2r_*+3m_*,M_0).
\end{equation*}
At least~\(m_*\) marks supply a saving of \(N^{-100}\) by~\eqref{launch:block}--\eqref{launch:separate}. When fewer marks are present, we discard the cycles or balls meeting their endpoints as in Proposition~\ref{p:plain}; the remaining~\(r_*\) gains (even after taking the fifth root) cover~\(m_*\) crude mark costs of \(N^{1.35}\) together with the required factor \(N^{-40}\). A single integrated mark already saves more than \(N^{-d_0}\), and a second mark in a specified integral supplies the needed margin beyond the cost of the chosen mark. Before fixing the global rank bounds \(G\) and~\(R\), we impose \(K_*\ge 2/c_{\rm init}\) together with the inequalities
\[
 K_*>10^4K_h/d_0,\qquad 4/K_*<\alpha_0/2,\qquad \zeta<c_{\rm init}.
\]

The integers \(G\) and~\(R\) in~\eqref{eq:threshold} are chosen independently of~\(\delta\), and the restriction on~\(\alpha\) in Section~\ref{s:dominant} is uniform in \(0<\delta<1/10\). We also require
\begin{equation}\label{eq:costsmall}
 G(\zeta+24\lambda+\alpha)<d_0/100,\qquad
 4\alpha<\alpha_0,\qquad
 \delta_*<a/100,\qquad 0<\delta<\delta_* .
\end{equation}
The fixed tree sizes in~\eqref{eq:smalltree} are taken large enough to cover all preceding arguments, including~\eqref{eq:largertree} and Proposition~\ref{p:bulk}; any further smallness conditions needed below will be recorded in order of choice at the end.

\paragraph{Counting conventions.}
For a graph with~\(k\) edges, \(n\) vertices, and rank below~\(G\), the number of discrete choices (including the data of Proposition~\ref{p:coordinates} and an optional bounded subgraph with boundedly many marks) is at most
\begin{equation}\label{eq:countchoices}
 C'(1+k)^{C'}(1+L)^{2G}C^k N^n .
\end{equation}
Indeed, a rooted ordered spanning tree has at most \(4^{n-1}\) traversal codes and~\(N^n\) vertex labellings. Given a labelled tree, specifying the chords, the at most~\(2G\) removals with their rules, ordering, and stages, as well as the roots, marks, distinguished edges, and pairings, contributes only a polynomial factor depending on the fixed bounds and lists. For each of at most~\(G\) marks we also record two dyadic indices, for speed and height; each has \(O(1+L)\) possibilities since \(N^{-1/3}\le Q\lesssim 1\), \(c/N\le p\lesssim 1\), and \(\hh=(NQp^2)^{-1}\). Any further subdivisions on a specified graph of bounded size are charged separately as fixed powers of~\(L\). On ordinary weak edges the dyadic sum is executed inside Lemma~\ref{encounter:inflate}, avoiding any logarithmic factor per tree edge. Pruning is canonical, and the choice of~\(\mathcal M\) and edge orientations contributes at most an absolute constant per edge, so~\(C\) is absolute. Once Lemma~\ref{l:goodtimes} is applied, old stamps witness selection existentially and carry no multiplicity, while the variation bound on the integrated tree involves only the new edge times.

\paragraph{The count for large trees.}
Given an unstamped tree~\(D\), assign to its edges independent uniform stamps in \(\{1,\ldots,m\}\) and let \(\pi(D)\) denote the probability that \(u(D)\le U_*\). Notice that we may always enlarge~\(U_*\) by any fixed constant.

\begin{lemma}\label{l:treesum}
For every fixed \(z>0\) there exists a finite constant \(C(z,U_*)\), independent of~\(N\), such that
\begin{equation}\label{eq:treesum}
 \sum_{1\le n\le 1+100c L}\frac{z^n}{n!}
       \sum_{D\textup{ tree on }\{1,\ldots,n\}}\pi(D)
       \le C(z,U_*) .
\end{equation}
\end{lemma}

\begin{proof}
Take the twice-pruned tree as the core of~\(D\); if it is empty, take a single vertex of the first pruning, or any vertex of~\(D\) if that too is empty. Every vertex of~\(D\) then lies at distance at most~\(2\) from this core. Let~\(h\) denote the number of vertices of the core and~\(r\) its number of degree-two vertices. Whenever \(\pi(D)>0\), counting vertex degrees in the core gives
\[
 h-r\le 2+2\sum_v(d_v-2)_+\le 2+2U_*,
\]
which holds for a singleton core as well.

The~\(r\) comparisons between successive edge stamps along the core decompose into disjoint paths on the core edges. Specify one initial stamp on each path (including isolated edges); every remaining stamp is then fixed by its signed difference from the preceding one. Since the absolute differences are nonnegative integers summing to at most \(\lfloor mU_*\rfloor\), counting their signs and applying stars and bars yields
\[
 \pi(D)\le \frac{2^r}{m^r}\binom{\lfloor mU_*\rfloor+r}{r}
 \le\frac{[2(U_*+101)]^r}{r!}\le\frac{C(U_*)^h}{h!},
\]
because \(r\le h\le 101m\) and \(h!/r!\le h^{2+2U_*}\); this bound holds also when \(r=0\).

There are at most \(4^h\) rooted ordered core shapes. If~\(j\) vertices lie at distance~\(1\) from the core and~\(l\) vertices lie at distance~\(2\), then labelling the ordered core together with these two layers costs \(n!/(j!\,l!)\), and choosing their parents costs at most \(h^j j^l\). Hence the left-hand side of~\eqref{eq:treesum} is bounded by
\[
 \sum_{h\ge 1}\frac{(4Cz)^h}{h!}
     \sum_{j,l\ge 0}\frac{(zh)^j(zj)^l}{j!\,l!}
 =\exp\!\big(4Cz\exp(z e^z)\big)-1,
\]
obtained by summing successively in~\(l\), \(j\), and~\(h\), with the convention \(0^0=1\).
\end{proof}

\paragraph{Summing over all sizes.}
Let~\(I_n\) denote the total nonnegative contribution at size~\(n\) in~\eqref{eq:vol}, summed over all discrete choices. Suppose that \(k\le 100cL\), \(g<G\), and \(u(D)\le U_*\), and that the integrand costs at most \(N^{C'}C^k\) beyond \(N^{1-n}\dd z\prod_{e\in D}\dd\nu_e\). Each ordinary pin contributes at most \(C/m\) per stamp; for the at most~\(2G\) distinguished edges and restored bridges, together with any bounded number of further polynomial-mass measures, we extract a factor \(1/m\) at the expense of multiplying the full mass by~\(m\). Summing over admissible stamps then yields~\(\pi(D)\). Given a labelled tree, the remaining discrete choices and bounded root volume cost at most \(N^{C''}C^n\) by~\eqref{eq:countchoices} (absorbing \((1+L)^{2G}\) into the fixed polynomial in~\(N\)), since \(n-1\le k\le n-1+G\).

Because there are at most \(N^n/n!\) vertex sets of size~\(n\), applying Lemma~\ref{l:treesum} at~\(Cz\) gives \(\sum_n z^n I_n\le C_z N^M\) for every \(z>1\), with~\(M\) independent of~\(z\). For any fixed \(\kappa,P>0\), choosing~\(z\) so that \((\kappa/2)\log z>M+P\) yields the large-tree tail estimate
\begin{equation}\label{eq:bigtreetail}
 \sum_{n\ge\kappa L/2}I_n=O(N^{-P}),
\end{equation}
which covers \(k>\kappa L\) for large~\(N\). If in addition \(I_n\le C^n N^b\) at every size~\(n\) (even without retaining the stamp restriction), then selecting \(0<\kappa<1\) with \(\kappa\log(1+C)<\tau\) and taking \(P>|b|+1\) gives
\[
 \sum_n I_n\le (1+L)N^{b+\tau/2}+O(N^{-P})=O_\tau(N^{b+\tau}),
\]
where the slack~\(\tau\) also absorbs fixed powers of~\(L\). We apply this \emph{summation rule} together with the uniform exterior estimates of Section~\ref{s:cuts}.

\begin{proposition}\label{p:start}
With probability tending to~\(1\) as \(N\to\infty\), no local or cycle test occurs at \(s=0\), and \(Z_g(0)<N^{t_g}\) holds for every \(0\le g\le R\).
\end{proposition}

\begin{proof}
\emph{One conditional moment.}
At time~\(0\), set \(w=w(0)\), \(Y=NLw\), \(b=b_{\min}\), and \(p=(3-b)/2\). With either endpoint fixed in the compact support of~\(f_0\), \eqref{eq:w} gives
\[
 \E Y^p\le C\int_{|x|,|v|\le C}|x|^{-2p}|v|^{-2p}\dd x\dd v<\infty,
\]
since \(q^0\gtrsim |v|\) on the bounded relative velocity range and \(2p<3\). Call a physical edge \emph{heavy} if \(w\ge N^{-1/100}\). Integrating leaves successively shows that the probability of finding a fixed tree shape with~\(j\) edges all satisfying \(w\ge N^x\) is at most
\[
 C_j N^{1+j-pj(1+x)}.
\]
Evaluating this bound at \((j,x)=(2,b)\), \((1,1-3\sigma)\), and \((3,-1/100)\) gives strictly negative exponents in all three cases (the first being \(-2b+b^2\)). Outside a polynomially small event, therefore, the edges of weight at least~\(N^b\) form a matching, every weight lies below \(N^{1-3\sigma}\), and every heavy component has at most three vertices.

\medskip\noindent\emph{Initial marks.}
Intersect with the initial restrictions of Sections~\ref{weights:proof}, \ref{pass:cell}, \ref{encounter:tests}, and~\ref{launch:marks}. We also exclude any mark adjacent to a heavy physical edge or to another mark. Integrating the adjacent leaf first while keeping its parent's independent flight regular, the moment bound above and Section~\ref{launch:marks} show that summing over triples costs at most
\[
 N^3 N^{-2+6\Om+o(1)}
 \left(C N^{-99p/100}+ C Q_0^6
      +C L N^{-1+2\psi}(N^{-3\ud}+N^{-g_0'})\right),
\]
where the first mark is integrated last at its unconditional cost; this saves a fixed power of~\(N\) because \(6\Om+2\psi\ll\ud\). On slow marks, \eqref{eq:w} gives \(Qw(0)\app NQ^3\le N^{3\Om}\). On a forecast mark, the condition \(Qw(0)\ge N^{\brr}\) forces \(r(0)\lesssim R_Q N^{-\brr/2}\), while one forecast hit lies at distance at least \(\ellb/4\) from time~\(0\). Taking time~\(0\) as the first visit in~\eqref{integral:twofree} (with its one-sided duration) and summing over labels costs, per dyadic shell,
\[
 C N^2 Q^2 (R_Q N^{-\brr/2})^2 (R_Q N^\psi)^2
 \near N^{-\brr+2\psi},
\]
which remains polynomially small after summation over shells. Let~\(\mathcal E\) denote the resulting good event. On~\(\mathcal E\) neither alternative of~\eqref{encounter:C} occurs, and all secondary heights and launch functionals vanish at time~\(0\).

Because the weight enlargement is initially inactive, every mark is an isolated edge among heavy graph edges. Consequently, any cycle in the heavy graph contains no mark, and every heavy component has at most three vertices. Since \(a'\le 1/100\), this rules out cycle test~\ref{it:syncmulti} (which requires at least four vertices), while test~\ref{it:syncsingle} would contradict the physical matching. That same matching rules out~\eqref{eq:Wtestloc} and~\eqref{eq:Ptestloc}, because occupied initial scales satisfy \(Q\ge q^0\ge N^{-1/3}\). In~\eqref{eq:Dtestloc}, the slow edge would satisfy \(w_e\ge N^{-a}/(A_0 LQ)\ge N^{\sigma/2}\ge N^b\), which is again incompatible with the required heavy neighbour. Finally, the maximum-weight bound excludes~\eqref{eq:Rtestloc}, and \(D_f(J)=0\) excludes~\eqref{eq:Itestloc}.

\medskip\noindent\emph{Initial graph sums.}
Weight each term of~\(Z_g(0)\) by \(N^{c_{\rm init}g}\), drop \(e^{-S}\), and sum over stamps. Choose a maximum spanning tree with respect to graph weights; its heavy edges span the heavy components. If this tree has~\(h\) heavy edges, then there are at most~\(h\) marks and (as every heavy component has at most three vertices) at most~\(h/2\) heavy chords. Each light chord absorbs its own rank factor, while each heavy chord costs at most \(N^{\zeta+c_{\rm init}}\) by~\eqref{eq:cap}; hence all extra costs are bounded by \(N^{3c_{\rm init}h}\).

Including this allowance on heavy edges, the conditional integral per tree edge is \(O(1/(NL))\). For ordinary edges this follows from the moment bound above, because
\[
 N^{3c_{\rm init}}\E[Y\ind_{\{Y\ge LN^{99/100}\}}]
 \lesssim N^{3c_{\rm init}-(99/100)(p-1)}=o(1).
\]
For forecast marks the weighted bound is given by Section~\ref{launch:marks}, while for a slow mark the corresponding integral is at most \(C Q_0^6 N^{1/3+\gam+3c_{\rm init}}\). Retaining each parent's individual regularity until its leaves are integrated, and noting that there are at most \(4^{n-1}N^n\) labelled trees and \(C_R n^{2R}\) ways to adjoin the chords (including the singleton term), we obtain
\[
 \E\left[\ind_{\mathcal E}\sum_{g=0}^R N^{c_{\rm init}g}Z_g(0)\right]
 \le C_R N\sum_{n\ge 1} n^{2R}\left(\frac{C(A_0,b)}{L}\right)^{n-1}
 \le C'_R N.
\]

By~\eqref{eq:threshold}, the inequalities \(c_{\rm init}K_*\ge 2\) and \(\log x\le x-1\) (for \(x\ge 1\)) imply \(t_g+c_{\rm init}g\ge 1+\delta\) for all \(0\le g\le R\). Applying Markov's inequality therefore gives
\[
 \pr\left(\mathcal E\cap\{\exists\,g\le R: Z_g(0)\ge N^{t_g}\}\right)
 \le \frac{C'_R N}{N^{1+\delta}} = O(N^{-\delta}),
\]
which completes the proof.
\end{proof}

\subsection{First equality for the graph sums}\label{s:plain}

Intersect the initial events of Propositions~\ref{p:start}, \ref{p:fan}, and~\ref{p:bulk} at the required parameters, including the compact bounds, separation, and fine tests at~\(\beta\) and~\(\gamma\); they hold jointly with probability \(1-o(1)\). Define~\(s\) to be the first time in \([0,T]\) at which any of the following occurs:
\begin{enumerate}[label=\textup{(\roman*)}]
 \item \(Z_g=N^{t_g}\) for some \(0\le g<5K_*\),
 \item a local test~\eqref{eq:Wtestloc}--\eqref{eq:Itestloc} occurs,
 \item a cycle test of Section~\ref{s:sync} occurs, or
 \item one of~\eqref{encounter:C}--\eqref{encounter:Pm} or either launch test of Section~\ref{launch:stops} occurs.
\end{enumerate}
We record a separate indicator for the attainment of any monitored test on \([0,T]\), which defines the bad event (including ties and hits at~\(T\)); on nonattainment we set \(s=T\) with indicator zero. By continuity and the proof of Proposition~\ref{p:terminal} (applying Theorem~\ref{thm:rank} starting from rank~\(5K_*\)), the rank bound~\eqref{eq:rankcontrol} holds through~\(s\) and strictly for \(5K_*\le g\le R\), so monitoring all ranks yields the same stopping time. No local or cycle test holds strictly through~\(s\), and thus the local conclusions together with the hypotheses of Propositions~\ref{p:bulk} and~\ref{p:fan} hold by Section~\ref{s:dominant}.

These selections are Borel as required in Section~\ref{s:vol}. For fixed regular data the graph and physical tests depend continuously on the prefix length: distinguished edges are fixed, \(b(H)\) is the maximum in~\eqref{eq:cap} over spanning trees, and because \(q_e(t)\ge N^{-1/3}\) restricts occupied dyadic velocity shells to finitely many indices \(n\le\lceil\log_2 N\rceil\), the local tests~\eqref{eq:Wtestloc}--\eqref{eq:Dtestloc} are finite maxima of continuous integrals whose dyadic integrands remain fixed along the flow. For~\eqref{eq:Itestloc}, we maximize the smaller of the two threshold excesses over the compact set of admissible endpoints, using continuity of the integrals in the endpoints. All quantities are Borel in the data by integration and evaluation of extrema over countable dense subsets. Evaluating maxima on closed intervals via rationals and endpoints gives Borel first attainment, and the same applies to the earliest minimizer~\(\tau_e\) and earliest maximizing centre in Section~\ref{s:pins}\ref{it:recenttime}. Isolation is the closed nested constraint on both individual primitive norms. We apply the jump convention of Section~\ref{encounter:tests}, test the date~\(\ellb\) separately, note that the launch functionals are continuous in the prefix endpoint, and break ties in a fixed order.

\begin{lemma}\label{l:chordfactor}
For any reduction without a heavy prescribed omission as in Section~\ref{s:pins},
\[
 b(H)\prod_{e\in H\setminus D}\wt_e\le N^{\zeta\,\#(E(H)\setminus E(D))}.
\]
In the presence of a specified subgraph~\(A\), set \(D_A=D\cap A\). Then in all cases, including a heavy prescribed omission inside~\(A\),
\begin{equation}\label{eq:cancelA}
 \frac{b(H)\prod_{e\in H\setminus D}\wt_e}
      {b(A)\prod_{e\in A}\wt_e}
 =
 \prod_{e\in H\setminus(D\cup A)}\min(\wt_e,N^\zeta)
 \prod_{e\in D_A} \wt_e^{-1}.
\end{equation}
\end{lemma}

\begin{proof}
Set \(B=D\) for the first claim and \(B=D\cup A\) for the second, and fix \(x>N^\zeta\). Every edge outside~\(B\) of weight exceeding~\(x\) was removed by rule~\ref{it:unsync} (as the only heavier prescribed deletion lies in~\(A\) in the second claim), and by Proposition~\ref{p:reduce} its entire tree path has weight above~\(x\). Consequently,
\[
 r_x(H)-r_x(B)=\#\{e\in H\setminus B:\wt_e>x\}.
\]
In the first case \(r_x(B)=0\), while in the second \(r_x(B)=r_x(A)\) because~\(D_A\) spans~\(A\) and the remaining tree edges form branches attached at single vertices. Integrating via~\eqref{eq:capintegral} gives
\[
 \frac{b(H)}{b(B)}\prod_{e\in H\setminus B}\wt_e
 =\prod_{e\in H\setminus B}\min(\wt_e,N^\zeta).
\]
This directly yields the first estimate for \(B=D\) and, after cancelling the weights on \(A\setminus D_A\), the identity~\eqref{eq:cancelA} for \(B=D\cup A\).
\end{proof}

\paragraph{Reduction to tree times.}
For both types of graph sums in Section~\ref{s:dominant}, we apply Lemma~\ref{l:goodtimes} together with~\eqref{eq:pointscale}, rewrite each omitted time measure as \(\wt_e(\dd\Omega_e/\wt_e)\), and invoke Lemma~\ref{l:chordfactor}. We then integrate out the omitted probability measures at unit cost, except for restrictions retained inside a specified subgraph~\(A\). On~\(D\), we retain the three path-time conditions of Section~\ref{s:pins}, the synchronized path convention, and~\eqref{eq:pointscale}, which suffice for Sections~\ref{s:jacobian}--\ref{s:treecompare}; we also retain \(u(D)\le U_*\) via~\eqref{eq:retainu} and Lemma~\ref{l:join}.

We then apply the summation rule of Section~\ref{s:count} to the resulting expectations. By the potential-function bound in the proof of Proposition~\ref{p:reduce}, the number of omitted edges is at most \((2d(H)-1)_+\) in the plain case and at most \(2d(H/A)+(2d(A)-1)_+\) in the specified case (including any prescribed cycle deletion). Because \(d(H)=d(H/A)+d(A)\) and precisely \(d(H)\) omitted edges lie outside the restored tree, we have \(n_b\le d(H)<G\) in both cases (including when~\(H\) is a tree). With the original tree times, the chord factors, rank tilts, and fewer than~\(G\) restored bridges cost only fixed powers of~\(N\). Hence, once the remaining factors are polynomially bounded, we may bound each size~\(n\) without the stamp restriction, allowing a factor~\(C^n\) and an arbitrarily small final power of~\(N\) (which also absorbs \((1+L)^{2G}\)). After applying~\eqref{eq:vol}, the vertex-labelling factor in~\eqref{eq:countchoices} contributes only~\(N\).

\begin{proposition}\label{p:plain}
On the stated initial events, the probability that \(Z_g=N^{t_g}\) holds at time~\(s\) for some~\(g\) is~\(o(1)\).
\end{proposition}

\begin{proof}
\emph{Step 1: Reduction to tree integrals.}
If \(Z_g(s)=N^{t_g}\) for some \(0\le g<5K_*\), then the retained sum of Lemma~\ref{l:goodtimes} is at least \(N^{t_g}/2\). With no specified subgraph or extra removal, and with zero root times subject to the common-edge locking convention, the tree-time reduction above leaves at most
\[
 C^k N^{\zeta g}\prod_{e\in D}\dd\Omega'_e .
\]
Moreover, all cycles are present by Proposition~\ref{p:selection}\ref{it:present} and the inequality \(4/K_*<\alpha_0\).

\medskip\noindent\emph{Step 2: Pin-integral bounds by rank regime.}
At rank \(g=0\), the graph~\(H\) is a tree, so there are no chords, distinguished pins, or restored bridges (\(n_b=0\)); bounded pin masses, the summation rule (with loss at most \(N^{\delta/2}\)), and vertex labelling (factor~\(N\)) yield expectation \(O(N^{1+\delta/2})\).

\paragraph{Packing by rank.}\label{encounter:count}
Call an edge \emph{present for packing} if it is marked or if its physical weight is at least~\(N^{-\alpha_0}\).

Let \(K_h,m_*,r_*\) be as in Section~\ref{s:count}. On a plain cyclic edge, the graph-weight lower bound \(N^{-4/K_*}\) already guarantees physical presence: if its weight was enlarged then \(Q>N^{-\kappa_0}\) (as the other cap lies strictly below \(N^{-4/K_*}\)), so the enlargement multiplier is at most \(N^{\kappa_0}\) and the physical weight is at least \(N^{-4/K_*-\kappa_0}\ge N^{-\alpha_0}\). In a specified exterior, the lower bound \(N^{-4\alpha}\) rules out enlargement altogether. We bound the selected graph according to four cases:
\begin{enumerate}[label=\textup{(\roman*)}]
 \item For large sizes, each of the at most~\(G\) marks costs at most~\(N^{1.35}\), with the same stamp allowance as for distinguished edges, while enlarged weak edges cost \(C/m\) per stamp by Lemma~\ref{encounter:inflate} (absorbing the choice of their subset into the exponential constant). This uses the clipped charge on a specification, so any exceptional substitution inside a fixed-size specification costs at most an extra fixed power of~\(N\); hence Lemma~\ref{l:treesum} and the large-size tail bound~\eqref{eq:bigtreetail} apply.
 \item At every size up to~\(100cL\), whenever a saving of~\(N^{-d_0}\) is required and at least one integrated mark is present, we invoke~\eqref{launch:block} and~\eqref{launch:separate}; when at least~\(m_*\) marks are present, these also provide a saving of~\(N^{-40}\). When a specified subgraph is held fixed, we apply the one-cut bound of Section~\ref{s:cuts} retaining that entire subgraph, integrating all external marked and enlarged weak edges together and using ordinary pin masses on the rest.
 \item In the absence of integrated marks, to test a chord as in Proposition~\ref{p:usecoarse} we apply H\"older's inequality with exponents \((5/4,5)\) on the admitting set. The integral of the product of weight ratios raised to the power~\(5/4\) is bounded by Lemma~\ref{encounter:inflate} and the remaining pin masses, while the second factor retains the indicator against ordinary product measures. The ordered path argument of Propositions~\ref{p:rough} and~\ref{p:usecoarse}, combined with Section~\ref{launch:stops}, supplies the required saving~\(N^{-d_0}\) after taking the fifth root (via the short-path gain \(N^{-\ud}\) or the long-path gain \(\delta^{1/2}\)), including conditionally with the internal root and pins fixed.
 \item When the rank is at least~\(K_h\) and fewer than~\(m_*\) marks occur, we charge the crude mark masses on both sides of H\"older's inequality and apply Lemma~\ref{l:pack} together with the packing argument of Proposition~\ref{p:rough}, discarding any cycles or balls meeting marked endpoints so that at least~\(2r_*\) remain. On the ordinary-measure side we perform the unit-Jacobian substitutions on block translations described below, decomposing the comparison into rooted components with all four-edge bands intact, while keeping separate marks under the dominating density~\eqref{encounter:smark} (bounded by \(C L^C N^\gam\dd\nu^0\) since \(\hh\ge 1\)). The short paths, or at least~\(r_*\) good or bad long cuts, yield a saving of at least \(N^{-r_*d_0}\) prior to the fifth root; the resulting factor \(N^{-r_*d_0/5}\) absorbs even~\(m_*\) crude mark masses along with the required \(N^{-40}\). No splitting of the comparison is needed on the Lemma~\ref{encounter:inflate} side.
\end{enumerate}

Let us make precise the splitting used in the many-chord estimate of case~(iv). In the rough comparison we traverse each block mark at its measurement time with its measured translation, adding at most~\(2T\) per mark to the variation. The approximation in Step~2 of Proposition~\ref{p:usecoarse} still achieves phase error \(O(N^{-1/10})\), because no marked endpoint has an incident hard edge and no translation error arises when crossing at the actual anchor. Holding the remaining variables fixed, we replace the six-dimensional translation on each block mark by the time-zero comparison phase of its child; by tree order and Liouville volume preservation, this substitution has unit absolute Jacobian even when the anchor depends on other pin times. Dropping the old translation constraints and integrating the new phase over a fixed bounded ball costs at most \(C N^{1+\gam}/Q\le N^{1.35}\), and the same initial change is made on the main root if its measurement is not at time~\(0\). This splits the comparison into independent rooted components whose trajectories depend only on their own variables. Each separate mark simply keeps its physical translation at cost at most \(C N^\gam\) times an ordinary pin measure, and no such mark lies on a selected short path or inside a retained ball.

\medskip\noindent\emph{Step 3: Exponent bookkeeping and conclusion.}
Vertex labelling contributes~\(N\). For \(g>0\), all remaining losses (including \(N^{G(\zeta+12b_+)}\), fixed logarithmic powers, and the summation-rule loss) lie below \(N^{d_0/10}\) by~\eqref{eq:costsmall}. Hence the expectation of the retained sum satisfies
\[
 \E[\text{retained sum at rank }g]
 \lesssim
 \begin{cases}
  N^{1+\delta/2}, & g=0,\\
  N^{1-d_0/2}, & 0<g<K_h,\\
  N^{-35}, & K_h\le g<5K_*.
 \end{cases}
\]
Comparing with \(t_0=1+\delta\), with \(t_g\ge 1-2K_h/K_*>1-d_0/4\) for \(0<g<K_h\) (using \(K_h\le K_*\) and \(K_*>10^4K_h/d_0\)), and with \(t_g>-1/10\) for \(K_h\le g<5K_*\) (using \(1+\delta+1/20\le 2\)), Markov's inequality yields
\[
 \pr(Z_g(s)=N^{t_g})
 \lesssim
 \begin{cases}
  N^{-\delta/2}, & g=0,\\
  N^{-d_0/4}, & 0<g<K_h,\\
  N^{-34}, & K_h\le g<5K_*.
 \end{cases}
\]
A finite union bound over \(0\le g<5K_*\) completes the proof.
\end{proof}

\subsection{Probability estimates with a specified subgraph}\label{s:specified}

We now reduce the remaining first occurrences to bounded-dimensional integrals, retaining throughout the initial events and the stopping time~\(s\) of Section~\ref{s:plain}. Recall from~\eqref{cut:constants} that
\begin{equation}\label{eq:mus}
 \mu_0=d_0/100,\qquad \mu_1=10^{-6}\mu_0,\qquad \iota=\mu_0/100,
\end{equation}
and, in addition to~\eqref{eq:costsmall}, impose the parameter inequalities
\begin{align}
 &10^6(G+1)^2\max(\zeta,\lambda_*)<\min(\mu_1,\alpha_0),
     \qquad 10^8(G+1)^4\alpha<a,\qquad
     \nu_1<\alpha/10^4,\notag\\
 &a_j k_j\le\alpha \ \text{on all lists},\qquad
 0<\tau_*<10^{-5}\min(b_{\min},\nu_{G+2}),\qquad
 0<\eta_0<\tau_*/100,\notag\\
 &\epsilon,\gamma,d_2<\eta_0/100 .
 \label{eq:morepowers}
\end{align}
In particular, the growth bound in Section~\ref{s:reduce}\ref{it:growone} uses a threshold strictly below every~\(b_j\). The size cutoff~\(k_{\rm lim}\) of Section~\ref{s:reduce} is fixed for this choice of~\(\eta_0\).

At an occurrence, we construct the enlargement~\(A\) according to Section~\ref{s:reduce} (for~\eqref{eq:Itestloc}, we will sum over \(f\sim e\) below). By Lemma~\ref{l:grow}, every graph produced in this way admits the specified sum of Section~\ref{s:dominant}\ref{it:seed}. We apply Lemma~\ref{l:goodtimes} to this sum together with~\eqref{eq:pointscale}, prescribing the reduction and any extra time restrictions as needed; these choices may depend on~\(H\) and on the history. In the forest we place the root for the absolute measurement of Section~\ref{s:vol} inside~\(A\), and take its anchor time to be a preassigned Borel function of the times in~\(D_A\) alone (for instance, \(0\) or \((t_e)_+\)), subject to the common-edge locking convention of Section~\ref{s:pins}. This is consistent because during the exterior reduction of Proposition~\ref{p:reduce} the collapsed root~\(A\) is barred from serving as an endpoint of rule~\ref{it:unord}; consequently, whenever the common-edge convention locks this root, the lock arose during internal reduction and its common edge belongs to~\(A\). For all remaining roots we use either~\(0\) or the common-edge convention. Define
\[
 \Lambda_A=\prod_{e\in D_A} \wt_e^{-1},\qquad
 n_A=\#\{\text{restored bridges in }A\}.
\]
Observe that \(n_A=0\) whenever~\(A\) has cycle rank at most~\(1\): any pruning inside~\(A\) of positive cycle rank leaves a single cycle, and the extra prescribed removal, if employed, lies on that cycle.

\begin{proposition}\label{p:seedprob}
The following procedure bounds the probability of a specified type of occurrence by \(O(L^{C'}N^{-9\tau_*+\epsilon})\) for some fixed~\(C'\). We allow finitely many types and a fixed power of~\(L\) choices of numerical scales. At each occurrence, bound its indicator by a sum of nonnegative weights~\(B_0\) over its possible specifications (with \(B_0=1\) permitted), where the specifications record the labels of the indicated edges and the enlargement~\(A\), and their count for a given labelled graph containing~\(A\) is covered by~\eqref{eq:countchoices} together with the allowed numerical scales.

For each such specification and each retained graph~\(H\) with its fixed discrete choices (with the rules for forming the majorants~\(\bar F_A\) fixed a priori before Markov's inequality), consider the integral over the root measurement and the pins of~\(D_A\) given by
\begin{equation}\label{eq:localcost}
 \int \bar F_A\,\dd z\prod_{e\in D_A}\dd\nu_e,
\end{equation}
where \(\bar F_A\) is a nonnegative Borel majorant depending solely on these variables, uniformly over all exterior realizations, for
\begin{equation}\label{eq:localmajor}
 B_0\,\Lambda_A\,\mathcal R_{\rm w}(D_A;u)
\end{equation}
on the admitting configurations of Section~\ref{s:vol} with the assigned times and all specified restrictions. In particular,
\[
 \Lambda_A\,\mathcal R_{\rm w}(D_A;u)
 =\prod_{e\in D_A\setminus\cF} w_e^{-1}
  \prod_{e\in D_A\cap\cF}\wt_e^{-1},
\]
an identity holding pointwise on each history prior to taking any upper bound uniform over representatives, while the exterior factors \(\mathcal R_{\rm w}(D\setminus D_A;u)\) are handled by Lemma~\ref{encounter:inflate}. Taking \(\bar F_A\) to vanish off those configurations (under the compact restriction convention of Proposition~\ref{p:vol}), a sufficient bound on~\eqref{eq:localcost} is
\begin{equation}\label{eq:targetcost}
 C_T L^{C'} N^{-1-10\tau_* -12d n_A},
\end{equation}
where the constants may depend on the fixed size bounds for~\(A\).

Moreover, one may integrate conditions on any omitted edges of~\(A\) against their own probability laws \(\dd\Omega_e/\wt_e\) before forming the majorant~\(\bar F_A\), substituting the resulting upper bound on the restricted integral of~\eqref{eq:localmajor} in its place. Likewise, a factor in~\(B_0\) given by a time integral may be merged with the integration along an edge of~\(D_A\), provided the new time preserves the root-time convention, the coordinate and volume bounds, and the exterior hypotheses of Proposition~\ref{p:usecoarse}.
\end{proposition}

\begin{proof}
\emph{Step 1: Inserting the specified sum and verifying the summation rule.}
Clip each~\(B_0\) at~\(1\), which preserves the indicator bound. Fix the specification and a discrete term \((H,A,D)\), choosing reductions and prescriptions prior to drawing times. Write~\(\xi\) for the initial sample, \(O=E(H)\setminus E(D)\), \(t=t_D\), \(r=t_O\), and set
\[
 \dd\Omega_D^\xi=\prod_{e\in D}\dd{\Omega'_e}^{\,\xi}(t_e),\qquad
 \dd\mu_O^\xi=\prod_{e\in O}\frac{\dd\Omega_e^\xi(r_e)}{\wt_e}.
\]
Working on positive weights, let \(\mathcal R(\xi,t,r)\) encode the joint post-replacement restrictions: selection by some old stamp list as in Lemma~\ref{l:goodtimes}, admissibility of the new assignment, the occurrence, the specification, and the discrete choices (counting old lists once by union). Put \(j=g(H)-g(A)\). Inserting the retained sum multiplied by \(2N^\epsilon/(b(A)\prod_{e\in A}\wt_e)\) incurs no loss by~\eqref{eq:seedlower}. Including the rank tilt, the resulting contribution to the expectation is bounded by
\begin{align*}
 &2C^kN^{\epsilon+\alpha j}
 \int \min(B_0,1)\ind_{\mathcal R}
 \frac{b(H)\prod_{e\in O}\wt_e}{b(A)\prod_{e\in A}\wt_e}
 \,\dd\pr(\xi)\dd\Omega_D^\xi\dd\mu_O^\xi\\
 &\quad\le 2C^kN^{\epsilon+(\alpha+\zeta)j}
 \int \min(B_0,1)\Lambda_A\,p_{\mathcal R}(\xi,t)
 \,\dd\pr(\xi)\dd\Omega_D^\xi,\qquad
 p_{\mathcal R}(\xi,t)=\int\ind_{\mathcal R}(\xi,t,r)\dd\mu_O^\xi,
\end{align*}
where~\eqref{eq:cancelA} leaves at most~\(j\) exterior chord factors (using~\(B_0\) prior to introducing any auxiliary integration times). Because~\(A\) has bounded size and \(\wt_e\gtrsim 1/(NL)\) by~\eqref{eq:w}, the clipped integrand is polynomially bounded for the original tree times, as required for the summation rule of Section~\ref{s:count}.

\medskip\noindent\emph{Step 2: Integrating the exterior pins at fixed size.}
For the separate fixed-size estimate we drop the clipping and perform any permitted combination of times in the original integral before applying the measurement map; since both bounds apply to the same discrete term, their minimum may be entered into the summation rule. First adjoin the Borel data (prefix, anchors, measurements, true centres, and grid indices) via their graphs, which are finite-dimensional for fixed~\(N\), and select a compact subset~\(K\) of this joint graph for the full weighted measure including auxiliary times (truncating densities first if needed). Because all bounds below are independent of~\(K\), inner regularity on this joint space followed by monotone convergence in the truncation passes to the full integral.

With the original times, \(p_K\) is Borel (by integration against a Borel probability kernel) and vanishes off the compact projection \(K_0=\pi_{\xi,t}K\). After integrating out~\(r\), we apply Proposition~\ref{p:vol} on~\(K_0\), discarding an omitted probability only by bounding it by~\(1\) or by an explicit conditional estimate prior to replacing pins. Adjoin all allowed cube representatives to the joint compact set and project onto the root and tree pins. For fixed \(x_A=(z,\text{pins of }D_A)\), we integrate over the exterior section of this same projection, retaining all admitting histories together; the majorant rule is prescribed in advance (though its support may depend on~\(K\)) and must dominate at every representative. We claim that the exterior integration in this section costs at most
\begin{equation}\label{eq:outsidepay}
 C^k N^{-(d_0/2)\ind_{\{j>0\}}}.
\end{equation}

When \(j=0\), the exterior is a forest of trees with neither marks nor restored bridges, and we simply integrate ordinary and enlarged leaves in order. When \(j>0\) and an exterior mark is present, we retain the entire specified subgraph in the cut bound of Lemma~\ref{cut:cut} and apply~\eqref{launch:block} or~\eqref{launch:separate}. Otherwise, an exterior chord exists. If its cycle touches~\(A\) and contains at most eight exterior edges (including the chord), those edges would form an admissible cycle extension in Section~\ref{s:reduce}\ref{it:growcycle} by the presence threshold on exterior cyclic edges; hence any path with fewer than eight exterior edges avoids~\(A\) and thus avoids all marked endpoints in this case. The conditional path estimate of Proposition~\ref{p:usecoarse} then supplies the saving after the fifth root. These bounds hold uniformly for \(k\le 100cL\) and accommodate the fixed logarithmic factors on special pins.

\medskip\noindent\emph{Step 3: Exponent bookkeeping.}
Let \(n_b-n_A\) be the number of exterior restored bridges. By the exterior potential \(\Phi(H/A)=2d(H/A)\) in Step~1 of the proof of Proposition~\ref{p:reduce}, there are at most \(2d(H/A)\) exterior removals, of which \(d(H/A)\) are exterior chords, whence \(n_b-n_A\le d(H/A)\le j<G\) (with \(n_b=n_A\) when \(j=0\)). Once~\eqref{eq:targetcost} cancels the internal bridge factor \(N^{12d n_A}\), the exponent beyond vertex labelling (\(N\)), \(N^\epsilon\), and the summation-rule loss (\(N^{\tau_*}\)) satisfies
\[
 (\alpha+\zeta)j + 12d(n_b-n_A) - \frac{d_0}{2}\ind_{\{j>0\}} - 1 - 10\tau_*
 \le -1 - 10\tau_*,
\]
since \((\alpha+\zeta)G+12dG<d_0/4\) by~\eqref{eq:costsmall} and~\eqref{eq:morepowers}. Accounting for~\(N\), \(N^{\tau_*}\), \((C_T L^C)^{n_b}\), and the fixed logarithmic cost of scale choices (including \((1+L)^{2G}\) from~\eqref{eq:countchoices}), we bound the occurrence probability by \(O(L^{C'}N^{-9\tau_*+\epsilon})=o(1)\).
\end{proof}

From this point onward we work directly with~\eqref{eq:localcost}. In Sections~\ref{s:spread} and~\ref{s:twomarks} we decompose the true dyadic scales on~\(D_A\) before invoking~\eqref{eq:vol}, using~\eqref{eq:bridgealternative} on restored bridges; because~\(A\) has bounded size, this introduces only a fixed power of~\(L\) choices. When bounding~\eqref{eq:localcost}, all fixed powers of~\(L\) and constants depending on the fixed parameters are absorbed into~\(\preceq\). We shall make repeated use of three observations:
\begin{enumerate}[label=\textup{(\alph*)}]
 \item\label{it:neg}
 By Lemma~\ref{l:grow}, the sum of \((-\log_N \wt_f)_+\) over all edges adjoined to the initial specified graph is at most \(400(G+1)^3\alpha\), and for cycle tests the initial graph adds at most~\(\alpha\) by~\eqref{eq:morepowers}. Every added unmarked edge satisfies \(\wt_f=w_f\), as its threshold is at least \(N^{-4\alpha}\), above both enlargement caps, whereas a marked edge contributes zero to this sum and is integrated against its own graph inverse. We therefore define
 \[
  \delta_A=500(G+1)^3\alpha<a/10^4
 \]
 as a common upper bound for these losses.
 \item\label{it:thresholdtree}
 In the case of the heavy outer-quantile deletion, replace~\(A\) in this item by \(A\setminus\{f\}\). For any \(x>N^{2\lambda}\), the edges of~\(D_A\) of weight above~\(x\) connect each component of~\(A\) above~\(x\) by Proposition~\ref{p:reduce}, and the same holds with weak inequalities upon lowering the threshold slightly. When no extra prescribed removal is used, this property holds for all \(x>N^{b_+}\). In particular, since~\(A\) is simple, the presence of two distinct edges above such a threshold implies the existence of at least two such tree edges in~\(D_A\).
 \item\label{it:localrough}
 On~\(A\) itself, a single tested chord meeting the path hypotheses of Proposition~\ref{p:usecoarse} yields a bound \(\preceq N^{-d_0}\) on the measure of the admitting configurations in~\eqref{eq:localcost} before inserting~\eqref{eq:localmajor}. Indeed, the comparison along~\(D_A\) uses only the root and these pins, because every hard edge incident to~\(A\) belongs to~\(A\) by Section~\ref{s:reduce}\ref{it:growone}, so the proof of~\eqref{eq:useone} applies directly on that subtree.
\end{enumerate}

\clearpage
\part{Repeated Encounters and the Mean-Field Limit}\label{part:limit}

For each tree edge, the phase-space volume gain offsets the choice of a new vertex label, up to the small losses controlled in Part~\ref{part:volume}; the choice of the root, however, still costs a factor of~\(N\). To obtain probabilities tending to zero, we exploit the additional geometric restrictions imposed by each stopping test. For a repeated approach at separated times, the return estimate averages over both observation times; when two cycles share a path, we must therefore track which times remain free after the shared measurements are fixed. Sections~\ref{s:pairtests}--\ref{s:twocycles} carry out these local integrations for the launch, pair, and cycle tests. Combining the resulting probability bounds with the trajectory comparison of Part~\ref{part:dynamics} yields the mean-squared path error with the original labels in Proposition~\ref{p:rates}, and Section~\ref{sec:part4} then deduces the bounds on~\(W_2\), the two energies, and the marginals to complete the proof of Theorem~\ref{thm:main}.

\section{Launch and pair tests on a specified graph}\label{s:pairtests}

In this section we begin evaluating the bounded-dimensional local integrals~\eqref{eq:localcost} produced by Proposition~\ref{p:seedprob}, ruling out the two launch tests, all tests involving a marked pair, and four of the five local stopping tests. Section~\ref{launch:occ} bounds the probabilities of the two launch tests of Section~\ref{launch:stops}, while Section~\ref{s:preimage} records the preimage-enlargement conventions for comparison phases used throughout Part~\ref{part:limit}. Section~\ref{encounter:jumpsec} establishes the central-speed encounter estimate (Lemma~\ref{encounter:jump}), which serves both for the marked tests of Section~\ref{s:marks} and for the unmarked returns and cycle tests of Section~\ref{s:cycles}. Finally, Section~\ref{s:velocity} rules out the three velocity-based local tests~\eqref{eq:Wtestloc}, \eqref{eq:Dtestloc}, and~\eqref{eq:Ptestloc} (Proposition~\ref{p:velocitytests}) as well as the repeated-approach test~\eqref{eq:Rtestloc} (Proposition~\ref{p:repeatloc}).

\subsection{Probability of the two launch tests}\label{launch:occ}

We take unit charge (\(B_0=1\)) and apply the enlargement of Lemma~\ref{l:grow} with graph weights, no prescribed removal, and \(\gapd=b_+\). For the second launch test, the seed is its tree; for the first test, we specify a single maximal incident edge below whenever the occurrence is not excluded directly. Each seed has size at most~\(302\) and negative weight contribution at most~\(604\alpha_0\). Since the connected-exposure proof of Lemma~\ref{l:grow} requires only that this contribution stay below~\(6/5\) and that the seed lie below the fixed size cutoff (enlarging that cutoff if necessary to include these trees), the choice of the tested vertex and its seed admits only boundedly many possibilities within the fixed enlargement. The total negative contribution is therefore bounded by
\[
 l_0=604\alpha_0+\delta_A .
\]
Whenever a graph weight in the enlargement reaches \(W>N^{2\lambda}\), the threshold property (Section~\ref{s:specified}\ref{it:thresholdtree}) supplies a tree edge in~\(D_A\) with inverse weight at most~\(W^{-1}\). The identity following~\eqref{eq:localmajor} in Proposition~\ref{p:seedprob} cancels every weak-edge multiplier against the graph inverse, leaving the physical inverse on that edge. Because the caps in~\eqref{encounter:boost} lie below \(N^{-4\alpha}\), no enlarged weak edge is added during growth, while any such edge in the second seed has physical weight at least \(N^{-2\alpha_0}\); hence \(\Lambda_A\mathcal R_{\rm w}(D_A;u)\le N^{l_0}/W\). Extracting this factor, we integrate the internal marks via~\eqref{launch:block} and~\eqref{launch:separate} before applying ordinary mass bounds to the remaining pins. By Proposition~\ref{p:seedprob}, the sufficient budget is
\begin{equation}\label{launch:budget}
 \app N^{-1-10\tau_*-12\gapd n_A},
\end{equation}
where \(n_A\le G\). We now detail the absolute-phase integration for these specifications.

\paragraph{One initialization at the tested label.}
After carrying out the exterior integration in Step~2 of Proposition~\ref{p:seedprob}, we apply the relocation argument of Section~\ref{encounter:shift} inside~\(A\) at the tested label~\(i\) and time~\(0\) (including when~\(i\) belongs to a paired block). Holding all relative measurements fixed, we average over a ball of radius \(P_0=R_0 N^{3\gapd}\) around this initial phase: for each fixed point~\(z'\) of the ball, the diameter bound of~\eqref{encounter:diam} started at label~\(i\) at time~\(0\) confines the original root to a set of volume at most \(C P_0^6\), cancelling the normalization of the ball (the growth rule controls the weights leaving~\(A\)). With the old root integrated out, we orient the cuts of Lemma~\ref{cut:cut} away from~\(i\). Two histories in the section then start within \(2P_0\) of each other at~\(i\), and a separate mark incident to~\(i\) keeps its own measuring time free. All required restrictions on~\(z'\) and the ordinary pins hold for every point in the witnessing ball.

\paragraph{The first test at moderate weights.}
Let \(w_{\max}\) denote the largest physical weight incident to~\(i\). When \(w_{\max}\le N^{1/10000}\), adding the strong neighbours back into the physical primitive bound yields, uniformly on the prefix,
\begin{equation}\label{launch:individual}
 \sup_{a\le s}|X_i(a)-\pi_x\Phi_{a,0}(Z_i(0))|
 \app R_0 N^{\tau_*}\max(1,\sqrt{w_{\max}}),
\end{equation}
where \(Z_i(0)\) is the initial phase of particle~\(i\); this follows from the individual bound of Section~\ref{pass:cell}, or from Step~2 of Proposition~\ref{p:usecoarse} without retaining any prescribed force. For \(w_{\max}\le N^{1/10000}\), the right-hand side is \(o(\pp)\), so the independent initial event of Section~\ref{launch:marks} rules out the occurrence directly (Section~\ref{sec:flights} supplies the bound \(C\pp^{10^{-6}}<N^{-g_0'}\)).

Suppose next that \(N^{1/10000}<w_{\max}\le N^{1-\exph}\). Localize \(w_{\max}\) to a dyadic bin \(N^x/2\le w_{\max}\le N^x\) with \(x\le 1-\exph\) (starting the dyadic grid at the upper endpoint \(1-\exph\)), and specify the maximizing edge; its graph weight is at least its physical weight on the first-occurrence prefix. Set
\[
 r=N^{-(499/1000)(1-x)} .
\]
Because \(\tau_*<(1-x)/2000\), the error in~\eqref{launch:individual} together with the \(O(P_0)\) offset from~\(z'\) is \(o(r)\), and \(\pp=o(r)\) as well. Applying Section~\ref{sec:flights} to the independent trajectory launched from~\(z'\) at tolerance~\(r\) with \(K=\Uout\) gives an asserted bound \(C r^{10^{-6}}=o(N^{-g_0'})\) even at \(1-x=\exph\). By stability, the first occurrence forces \(z'\in B_r\) (in the notation of Section~\ref{sec:flights}) for every point of the averaging ball. Taking \(W=N^x/2\), the entire integral is bounded by
\begin{equation}\label{launch:medium}
 \app N^{-x+l_0}r^{2.03}
 =N^{-1-0.01297(1-x)+l_0},
\end{equation}
which meets~\eqref{launch:budget}. Because the calibrated inverse is extracted prior to the integrations, this argument applies equally when the maximizing edge is marked, and it requires no lower bound on the speed.

\paragraph{The second test and the remaining large weights.}
It remains to treat the second launch test when an edge~\(e\) of physical weight at least \(N^{1-\exph}\) belongs to its seed; indeed, any remaining instance of the first test with \(w_{\max}>N^{1-\exph}\) implies the second by monotonicity of~\eqref{launch:launch} in the radius. Take \(W=N^{1-\exph}\). If any other edge incident to~\(i\) had physical weight exceeding \(N^{7/10}\), it would belong to the enlargement (or be adjoined by growth); if distinct from~\(e\), these two heavy edges connected by the seed would yield a small tree of weight product exceeding \(N^{1+\delta_*}\) (charging \(604\alpha_0\) for the seed losses), which is impossible. The same argument excludes any second hard edge meeting the seed (if attaching a new edge creates a short cycle, simplicity allows breaking the cycle at another edge).

If~\(i\) carries no hard incident edge, then its independent trajectory from~\(z'\) remains within \(o(\pc)\) by~\eqref{launch:individual}. If it carries one, that edge must be~\(e\). Retaining its relative pin as in Step~1 of Proposition~\ref{p:usecoarse}, we evolve the comparison from~\(z'\) under the corresponding signed prescribed Kepler force, which depends only on that relative pin. In Step~2 of Proposition~\ref{p:usecoarse} the initial error at time~\(0\) is now at most~\(P_0\), and since the prescribed force is unchanged, Gronwall's inequality adds at most \(C P_0=o(N^{-1/10})\) to~\eqref{eq:roughaccurate} on the prefix. The prescribed force has bounded \(L^1\) norm and tail integral \(O(N^{-1/4})\) outside the interval of radius \(N^{-1/4}\) around its pin time (for a pin near zero we use the one-sided prescription of Section~\ref{s:treecompare}, so the variation bound holds over the full positive comparison interval).

Excise this central interval of length at most \(2N^{-1/4}\) from the set of \emph{launch} times. On each of the remaining intervals, the trajectory stays within \(o(\pc)\) of a smooth unforced comparison launched from the phase of the prescribed-force trajectory at one endpoint of that interval. For each fixed pin, those endpoint phases depend on~\(z'\) through a volume-preserving map (the force being a fixed function of time), and pulling them back to time~\(0\) under the smooth flow preserves volume as well. Applying Section~\ref{sec:flights} at tolerance \(2\pc\) with \(K=\Uout\) therefore rules out the second test outside a set of~\(z'\) of volume \(O(\pc^{2.03})\) at each fixed pin, while the excised launch-time interval contributes \(O(N^{-1/4})\) by bounded velocity volume. The same volume bound holds directly when no hard edge is incident to~\(i\). Combining with \(W=N^{1-\exph}\) yields
\begin{equation}\label{launch:large}
 \app N^{-1+\exph+l_0}\pc^{2.03},
\end{equation}
which again satisfies~\eqref{launch:budget}. Note that only a free launch curve on each of the two subintervals was used, while the target in the test remains free to range over the entire target class.

\subsection{Restrictions on comparison phases}\label{s:preimage}

Whenever a vertex label is varied, we retain its original initial-phase restriction until it has been transferred to the comparison trajectory, before enlarging any integration domain. For example, at fixed pins a change of variables to the initial phases of a comparison does not place their preimages exactly in~\(K_N\); however, whenever a true history lies in the projected section, backward stability along the admitting prefix forces the time-zero comparison phases into the enlargement of~\(K_N\) by the uniform comparison error. This necessary condition on the projected variables allows us to integrate over the enlarged neighbourhood; the same principle applies to all finitely many retained vertices in a trace bound before squaring the associated kernels.

We record the quantitative size checks required for this procedure:
\begin{enumerate}
 \item For ordinary incidences, every error of the unforced representatives in Sections~\ref{launch:stops} and~\ref{s:cuts} entering the velocity tests and mark bounds decays as a fixed negative power of~\(N\) (for instance, \(R_Q=1/\sqrt{NQ}\lesssim N^{-1/3}\) on forecast marks). The powers entering the enlarged tolerances, bridge shifts, and initial diameters of Section~\ref{s:cuts} preserve a fixed negative power. For the variable tolerance \(P_x=R_0 N^{x/2+v_0/10}\) of Section~\ref{encounter:smoothcomp} (with \(R_0=N^{-1/2}\)), the phase error from impulses is at most
 \[
  C(\log N)^C P_x N^{\tau_*-v_0/10},
 \]
 which is \(o(s_N)\) whenever \(P_x\le 1\), and the remaining bridge errors likewise carry a fixed negative power of~\(N\).
 \item At positive times we apply~\eqref{integral:twofree} for two visits and~\eqref{integral:pin} when the first time is sampled, both of which retain the two absolute times and the preimage restrictions inside each square. Imposing the same restriction prior to squaring in~\eqref{encounter:HS} leaves the short-gap and speed estimates unaffected.
 \item When a prescribed force is fixed by another pin, we apply the split at \(p+A=c_1 s_N\) of Section~\ref{s:twoflight} before taking square roots: one forced branch yields~\eqref{integral:oneextra}, while two copies sharing a common force yield \(\near(p+A)^3\). In Lemma~\ref{cycle:isolated}, we first fix the time differences determining~\(L_p\) and keep the alternative mass bound \(C Q^2\). Above the split \(1-\eta/6\) of Section~\ref{launch:hardlocal}, the varied terminal vertex evolves without a prescribed force, so this argument needs no lower weight bound on a strongly deflected individual phase.
 \item For negative times we invoke Section~\ref{integral:negative}, retaining the velocity overlap inside each squared kernel until reflection. A negative common pin introduces a relative shift \(O(|a|Q)\), at most a constant multiple of the central radius; the detailed change of variables is carried out in Section~\ref{encounter:jumpsec}. For the short incoming side at the self threshold, Section~\ref{encounter:marktrees} bounds the small-\(\pair\) strip by its length and uses a corrected initial error \(O(R_Q+B)\) elsewhere. None of these arguments applies~\eqref{eq:weightreturn} outside \([0,T]\).
\end{enumerate}

\subsection{An encounter measured at its natural speed}\label{encounter:jumpsec}

Fix a central physical pin on an isolated edge with \(\hh\in[N^a,2N^a]\), where \(a>0\) is bounded below by a fixed positive exponent, and put \(\sigma=(t_e)_+\). Denote by \(y_0,u_0\) the true relative position and velocity at~\(\sigma\) (after undoing any negative-time shear), by~\(x\) the parent position, and by~\(v_c\) the mean velocity. Then \(|y_0|\asymp p\), \(|\sigma-\tau|\lesssim p/Q\), and \(\pair=NQ^3\gtrsim N^a\). Assume that the two individual off-pair primitives are bounded by \(B=o(Q)\). Define the asymptotic Kepler velocities by
\begin{equation*}
 \begin{gathered}
 z''=2K(z)/N,\qquad (z,z')(\sigma)=(y_0,u_0),\qquad
 W^\pm=\lim_{t\to\pm\infty}z'(t),\\
 v_1^\pm=v_c+W^\pm/2,\qquad v_2^\pm=v_c-W^\pm/2 .
 \end{gathered}
\end{equation*}
Let \(F^\pm(t)\) denote the difference between the two unforced positions launched from \((\sigma,x)\) with velocities \(v_1^\pm,v_2^\pm\), and set \(H=\pair^{-1/4}\).

\begin{lemma}\label{encounter:jump}
Suppose the actual pair experiences a second encounter to distance at most~\(P\) at lag at least \(\ellb/3\) from~\(\sigma\), where \(\ra\le P=o(Q)\).
\begin{enumerate}[label=\textup{(\roman*)}]
 \item On the corresponding side there is an observation at lag at least \(\ellb/4\) from~\(\sigma\) satisfying \(|F^\pm(t)|\le C(P+B)\). If moreover \(\sigma\ge H\) and \(\ssw\le 1\), then the two incoming flights extended to the full interval remain within \(C(\ra+B)\) of the two initial independent flights.
 \item With thresholds \(q_*=c_2 s_N^2\) and \(c_*=c_2 s_N^4\) for a fixed sufficiently small \(c_2>0\) as in Section~\ref{weights:proof}, if either \(\hh\le c_*\pair\) or \(Q\le q_*\), then the integrated cost of the observation in~(i), including the root phase and~\eqref{encounter:switch}, is at most
 \begin{equation}\label{encounter:costjump}
  N^{-1+o(1)}\frac{\pair}{N^a}
  \left(\frac{P+B}{Q}\right)^2 .
 \end{equation}
 The same bound holds for an independent hit of tolerance~\(P\) at a distant lag from~\(\sigma\) under the additional hypotheses for the incoming extrapolation in~(i).
 \item For an unmarked pair with \(Q>q_*\) and \(\hh>c_*\pair\), the occurrence of any of~\eqref{encounter:U}, \eqref{encounter:Pp}, or~\eqref{encounter:Pm} costs at most \(N^{-1-\xtr/6+o(1)}\) on a tree carrying a central pin as in~\eqref{encounter:switch}.
\end{enumerate}
\end{lemma}

\begin{proof}
\emph{Proof of~(i) and the transformed velocity density.}
Rescale relative positions and velocities by~\(Q\); both the rescaled motion and its Kepler approximation then feel the mutual force \(2K/\pair\). Conservation of energy gives
\begin{equation}\label{encounter:speed}
 |W^\pm|/Q=\left(|u_0/Q|^2+\frac{4}{\pair |y_0/Q|}\right)^{1/2}\asymp 1,
\end{equation}
since the positional term in the definition of~\(q\) is negligible at this pin. On each available half-core of length at most~\(H\), direct comparison yields
\begin{equation}\label{encounter:Kerror}
 \sup |y'-z'|+\frac{1}{N}\int |K(y)-K(z)|\ddt
 \lesssim B+Hp+QH^2\lesssim B+\ra .
\end{equation}
To check~\eqref{encounter:Kerror}, note that the relative smooth-field difference is \(O(p+Q|t-\sigma|)\) and the primitive of the remaining off-pair error is \(O(B)\), while on this half-core we have the moment bound \(\int |t-\sigma|/(Nr^3)\ddt=O(1)\). Under the bootstrap hypothesis \(|y-z|\le r/2\), Gronwall's inequality with this moment as integral coefficient yields the supremum bound on \(|y'-z'|\), and multiplying by \(|t-\sigma|\) gives the position error and closes the bootstrap via the short profile together with \((B+\ra)/Q=o(1)\). By the Kepler virial lower bound, the tail beyond either full half-core has mass \(O(Q/(\pair H))\) and the core has first absolute moment \(O(QL/\pair)\). Indeed, in rescaled units \(|z/Q|^2\) has second derivative bounded below by a positive constant from energy conservation, and the centre of this convex profile lies within \(O(p/Q)\) of~\(\sigma\). Along the available core, the bootstrap and \(|\tau-\sigma|\lesssim p/Q\) give \(|z|\gtrsim p+Q|t-\sigma|\), so the moment bound follows by integrating \(s/(N(p+Qs)^2)\) over \(0\le s\le H\); no comparison of an unobserved continuation of the Kepler minimum with~\(p\) is needed.

Retaining the individual smooth field over the entire interval, on any side admitting a full half-core the replacement of the Kepler impulse by the instantaneous asymptotic velocity jump at~\(\sigma\) introduces a position error of at most \(C(QL/\pair+Q/(\pair H))\) by the moment bound above. In either time direction, follow the pair until its first entry into the \(P\)-ball after lag~\(\ellb/4\). At lag~\(\ellb/4\) the separation is \(\gtrsim Q\) by the local profile, and up to this first entry the intervening true impulse off the core has mass at most
\begin{equation*}
 C\left(\frac{Q}{\pair H}+\frac{1}{NQP}\right)\lesssim \ra
\end{equation*}
by the main profile and~\eqref{encounter:cellmass}, while the initial position offset \(O(p)\) is likewise at most~\(C\ra\). Smooth stability therefore gives the first assertion of~(i). When \(\ssw\le 1\), the same calculation bounds the entire incoming true impulse off the core by~\(C\ra\), so a full incoming half-core yields position and velocity errors \(O(\ra+B)\) at time~\(0\), proving the second assertion of~(i).

To compute the density in the asymptotic velocities, set \(y_0=p_* y_*\) with \(p_*=\ra N^{-a/2}\) and \(u_0=Q u_*\). At a fixed time, after pulling out a factor~\(Q^2\) from the ordinary pin measure and including the root, the upper density is dominated by
\begin{equation}\label{encounter:jumpmeasure}
 C L^C \ind_{\{c\le |y_*|\le C,\ |u_*|\le C\}}
 \dd x\dd v_c\dd y_*\frac{\dd u_*}{|u_*|}.
\end{equation}
We fix the dyadic representatives before dropping noninvariant restrictions. The upper measure~\eqref{encounter:jumpmeasure} (obtained after undoing any negative-time shear in \(N\omega_e\)) is invariant under simultaneous rotations of \(y_*\) and~\(u_*\). Since the Kepler flow commutes with simultaneous rotations, the direction of~\(W^\pm\) is uniform conditional on its length under this majorant. Fixing \(|y_*|\) and writing \(r_{\rm v}=|u_*|\) and \(s_{\rm v}=|W^\pm|/Q\), relation~\eqref{encounter:speed} becomes
\[
 s_{\rm v}^2=r_{\rm v}^2+\frac{4Q}{\pair p_*|y_*|},
 \qquad r_{\rm v}\dd r_{\rm v}=s_{\rm v}\dd s_{\rm v} .
\]
Because the radial part of \(\dd u_*/|u_*|\) is \(r_{\rm v}\dd r_{\rm v}\) times spherical measure, on \(s_{\rm v}\asymp 1\) this produces a bounded three-dimensional density for \(W^\pm/Q\), even near \(r_{\rm v}=0\). Restoring the scale~\(Q\) and combining with the mean velocity~\(v_c\), we obtain the majorant \(C L^C Q^{-3}\dd v_1^\pm\dd v_2^\pm\) (where only the majorant is rotationally averaged), on which we then impose the necessary restrictions on the initial preimages.

For parts~(ii) and~(iii) we keep the absolute time of the central pin integrated and treat the two deflection regimes separately.

\medskip\noindent\emph{A common launch point at a negative pin.}
In part~(ii) with a negative physical pin \(t_e<0\), the comparison velocities after the Kepler shift are \(v_1,v_2\) with \(|v_1-v_2|\lesssim Q\), launched at time~\(0\) from the same position~\(x\); after extracting the scale factor, their density is \(\app Q^{-3}\dd x\dd v_1\dd v_2\dd t_e\). Evolve both phases to \(\tau=|t_e|\). Their positions then differ by \(O(\tau Q)=O(p_*)\), which is at most a constant times the tested tolerance, so replacing the second position by the first at time~\(\tau\) changes the tolerance only by a constant factor. Passing from \((x,v_1,v_2)\) to the first phase and the second velocity at time~\(\tau\) has uniformly bounded inverse Jacobian: the first flow map preserves volume, and for fixed~\(x\) the derivative of the second velocity with respect to~\(v_2\) is \(I+O(\tau^2)\), giving a global lower Lipschitz bound for small~\(\bar T\). The smaller occupied neighbourhood and its allowed enlargement accommodate the position shift, so~\(\tau\) serves as an integrated nonnegative launch time in~\eqref{avg:pair} with no \(O(\tau)\) absolute error. Large fixed radii are handled directly by bounded masses, or by selecting the neighbourhood after first restricting to a sufficiently small tolerance.

\medskip\noindent\emph{Proof of~(ii): small speed or small deflection.}
Assume now that \(Q\le q_*\) or \(\hh/\pair\le c_*\). By the impulse bound and the Kepler comparison on the observed side in part~(i), the velocity change of each particle is \(O(Q)\) in the first case and \(O(Q\sqrt{c_*})\) in the second, up to the error \(O(\ra+B)\). For a distant encounter of tolerance \(P\ge\ra\), we use the enlarged neighbourhood at time~\(0\) whenever \(P+B<c_1 s_N\) (with \(c_1>0\) small); for an independent incoming comparison, we use the incoming extrapolation of part~(i) under its stated hypotheses. Larger tolerances admit the same subpower loss directly from total mass.

The velocity density bound derived from~\eqref{encounter:jumpmeasure} applies in both cases. Applying~\eqref{avg:pair} with encounter duration \(c(P+B)/Q\) when \(P+B\ll Q\) (together with the negative-time reduction just verified) and restoring the inverse factor from~\eqref{encounter:switch} on \(\hh\in[N^a,2N^a]\), we obtain a total cost of at most
\[
 N^{-1+o(1)}\frac{\pair}{N^a}
 \left(\frac{P+B}{Q}\right)^2 .
\]
When \(P+B\gtrsim Q\) this follows directly from the total mass, and when \(P+B\ge c_1 s_N\) it likewise follows up to a factor \(C s_N^{-2}\) since~\(Q\) is bounded. This proves~\eqref{encounter:costjump}.

\medskip\noindent\emph{Proof of~(iii): large speed and large deflection.}
Suppose finally that both thresholds are exceeded, i.e., \(Q>q_*\) and \(\hh>c_*\pair\). Then
\[
 Q\ge N^{-o(1)},\qquad
 \pair=N^{1+o(1)},\qquad \hh=N^{1+o(1)},\qquad
 w_e=N^{1+o(1)},
\]
where lower bounds written with \(o(1)\) allow constants and the bound on~\(w_e\) uses \(Q w_e\eqapp\hh\). A marked edge is excluded in this regime by test~\eqref{encounter:C} at first occurrence. For an unmarked edge, the two-edge bound forces all other incident weights to be at most \(N^{\delta_*+o(1)}\), ruling out~\eqref{encounter:Pm}. Writing~\(\ssw\) for its secondary height, the prefix bound \(\hh\ssw\le N^{\xtr}\) implies \(\ssw\le N^{-1+\xtr+o(1)}\), ruling out~\eqref{encounter:U}. Hence the triggered test must be~\eqref{encounter:Pp}, which forces a second hit to distance at most \(N^{-\xtr/2+o(1)}\) at a fixed positive lag (since the required height there is at least \(N^{\xtr}/\hh\), using the two separated times in~\(\ssw\), at least one of which is distant from the central pin).

A negative central pin here would produce an initial separation \(N^{-1+o(1)}\), already ruled out by the initial lower bound \(N^{-5/6}\). We discard only the fixed initial strip \(0\le\sigma<N^{-1/3000}\) for the central time; by~\eqref{encounter:switch}, its contribution satisfies
\[
 \mathrm{Cost}_{\rm strip}\app N^{-1/3000}Q^3/\hh
 =N^{-1-1/3000}\pair/\hh=N^{-1-1/3000+o(1)},
\]
which requires no density bound conditional on the stopping time (at the terminal endpoint we use one-sided persistence for a later hit). Off this strip, the core length is \(\pair^{-1/4}=N^{-1/4+o(1)}\), so a full incoming half-core is available. The central pin and off-pair bounds give
\[
 \ra+B\le N^{-1/2+\delta_*/2+O(\tau_*)+o(1)}=o(s_N),
\]
so the incoming flights of part~(i) have initial separation \(\theta\ge s_N/2\) quantitatively on every admitting history (passing merely to a limit in the closed support would lose this lower bound). Because the Kepler energy formula preserves the sum and relative length of the outgoing velocities exactly, the future side is bounded by~\eqref{weights:elasticapp} and the past side by~\eqref{avg:pair} with persistence, keeping the central time integrated in each case. The factors \(Q^{-1}\), \(c_*^{-1}\), and the central inverse relative to \(N^{-1}\) are all \(N^{o(1)}\), so off the initial strip the exponent~\(1/3\) in~\eqref{weights:elasticapp} yields a saving of at least \(N^{-\xtr/6+o(1)}\) (with \(100\tau_*<\xtr/3\) as in Section~\ref{s:cycles}), completing the proof.
\end{proof}

Note that~\eqref{encounter:costjump} also holds trivially when \(P+B\gtrsim Q\) by the total mass of~\eqref{encounter:switch}. In applications of the proof with \(P+B\le cQ\) for a sufficiently small fixed~\(c>0\), the comparison errors and first-entry argument rely only on this fixed smallness; below we invoke either the trivial bound or a polynomially small ratio.

\subsection{Tests involving a marked pair}\label{s:marks}

\subsubsection{A mark in the specification}\label{encounter:markA}

We make no prescribed deletion here, and in a cycle occurrence containing a mark we do not request special time separation; every mark remains in the forest, with the dummy time law of~\eqref{encounter:marked} governing the graph span. Whenever at least two marks are present, or when an unmarked edge reaches weight at least~\(N^{\mu_1}\), the pair estimate~\eqref{encounter:fullmark} already suffices, subject to the following checks:
\begin{itemize}
 \item If two marks are present, we retain the extra saving \(N^{-10^{-15}}\) from Section~\ref{encounter:shift}. If one mark and a large unmarked edge are present, the threshold property supplies an additional tree inverse at most~\(N^{-\mu_1}\) (either the mark lies below~\(N^{\mu_1}\), or two distinct edges reach it), and any large unmarked edge carries its unaltered weight.
 \item For~\eqref{eq:Wtestloc}--\eqref{eq:Ptestloc}, an unmarked edge of weight exceeding~\(N^{3/10}\) is always available. In the first and fourth tests, neither the large edge nor its neighbour can be marked by~\eqref{encounter:C}; in~\eqref{eq:Dtestloc}, the small-speed mass implies \(w_e\gtrsim N^{\sigma-a_{\rm loc}}/(A_0 L)\), giving the same exclusion; and in~\eqref{eq:Rtestloc}, the near-maximal edge cannot be marked by~\eqref{encounter:C} and \(Q\gtrsim N^{-1/3}\), while its inverse covers any additional loss~\(N^{a_{\rm loc}}\).
 \item For~\eqref{eq:Itestloc}, we keep the charge of Section~\ref{s:localinterval}. Here the central edge~\(e\) may be marked, whereas~\(f\) cannot since \(w_e>N^{3/10}\). The charge cancels the inverse on~\(f\) if~\(f\) is retained, and otherwise costs at most \(A_0 L N^{\lambda_*}\) beyond~\(N^{10\chi}\) (using \(\lambda_*<\mu_1/100\), which we may strengthen in the initial parameter choice; in particular, the additional large inverse above is never carried by~\(f\)). If~\(f\) lies on a cycle with \(w_f<N^{-\alpha_0}\), we omit it first as in Section~\ref{s:localinterval} and use the saving~\(N^{-\alpha_0}\), which suffices even on its own.
\end{itemize}
These deductions use~\eqref{encounter:loss} together with the smallness of the negative contribution~\(\delta_A\) in a cycle test; for~\eqref{eq:Itestloc} we also impose \(\delta_A+12b_+ G+100G\gam<\alpha_0/100\), which enters only when a small edge~\(f\) is omitted.

Suppose now that precisely one mark is present and that every unmarked edge has weight below~\(N^{\mu_1}\). For a tree in~\eqref{eq:Itestloc}, the central edge must be the mark itself. Applying~\eqref{encounter:switch} at this pair yields a cost \(\app Q^3/\hh\app N^{-1+4\chi}\) from the occurrence, while the angular-window bound~\eqref{encounter:ang} and the integration on~\(f\) in Section~\ref{s:localinterval} contribute an additional factor \(\app N^{10\chi-\nu}\), establishing~\eqref{encounter:budget} in that case.

On a cycle, or on a tree testing a return of an unmarked edge~\(e\), we invoke the root-averaging argument of Section~\ref{encounter:shift}. Once the marked measuring time is fixed, at fixed~\(z'\) and relative translation the two marked comparison trajectories may be chosen independently of all remaining \emph{phase and time} variables (we address anchor dependence on ordinary times immediately below). If \(Q\ge N^{-8\mu_1}\), we evolve the pair without mutual force: the impulse bound \(\app\ra N^{\brr/2}\) together with the remaining primitives yields accuracy \(O(R_0 N^{6\mu_1})\). Otherwise, when \(Q<N^{-8\mu_1}\), we evolve the pair under its mutual force and~\(E\) from the two phases at the measuring time. Since
\begin{equation*}
 r_{\min}\gtrsim\ra N^{-\brr/2}/L^C\gg R_0 N^{2\mu_1},
\end{equation*}
under the bootstrap hypothesis that the error stays below half the true separation, each cell has bounded first moment around its minimum and mass \(\app N^{\brr}\). The block transfer factor of Section~\ref{encounter:mixed} is therefore at most \(N^{4(J_0+1)\brr}\); with an input error of \(O(R_0 N^{\mu_1})\) (including the root shift~\(P_0\)), the bootstrap closes with error below \(R_0 N^{2\mu_1}\). In both regimes, all remaining trajectories are generated by ordinary pins and unforced motion with error \(O(R_0 N^{8\mu_1})\) by stability, and their initial phases lie in the neighbourhood of Section~\ref{s:returns}.

For a separate mark, the measuring time is its own pin time. For a block mark whose anchor depends on another pin time, we introduce a second comparison through time-zero phases as follows. Since a block satisfies \(\hh\le N^{4\nu'}\), holding all other pins fixed we replace the twelve variables given by~\(z'\) and the marked translation by the two time-zero phases of the comparison pair (using the unforced or interacting comparison just constructed). By uniqueness and phase-volume preservation for the two-body flow off the diagonal, this change of variables has unit absolute Jacobian, and the repulsive energy bound allows continuing both comparisons over the bounded time interval on the nonsingular set (with the anchor depending solely on the fixed times). We retain the restriction to a bounded time-zero set together with either the two independent encounters at tolerance~\(C P_e\) or, for slow marks, the phase ball of radius~\(CQ\) (using the true relative bound \(O(Q)\), the comparison error, and \(P_0=o(N^{-1/3})\)). Since the comparison trajectories remain within~\(C P_e\) of the independent flights through their time-zero phases, this substitution preserves the cost~\eqref{encounter:fullmark} without modifying the root measurement on the true histories.

With the comparison pair now held fixed as all ordinary times and phases vary, we treat cycles and unmarked return trees in turn. On a cycle, pick any chord and apply the fixed-pair estimate of Lemma~\ref{l:onechord} with comparison error \(O(R_0 N^{8\mu_1})=o(N^{-48/100})\). Every ordinary edge of the fundamental cycle is present (for~\eqref{eq:Itestloc}, any cyclic auxiliary edge~\(f\) with \(w_f<N^{-\alpha_0}\) was already omitted first with its weak-edge saving, and a restored bridge cannot lie on a fundamental cycle). Retaining the history restrictions of Lemma~\ref{l:onechord} (in particular the initial restrictions of Section~\ref{s:preimage} and the fine launch test of Section~\ref{launch:stops}), the constructed fixed pair satisfies the target property of Section~\ref{exception:application}, and the cell bound applies on a longest admitting prefix (the time exclusion around \((t_g)_+\) may be dropped by applying the cell bound directly), yielding a saving \(\app N^{-\eta/1000}\).

For a tree testing an unmarked edge~\(e\), its height and weight imply \(Q_e\gtrsim N^{-2\mu_1}\) by~\eqref{encounter:physical}. At either visit in~\eqref{encounter:U}, \eqref{encounter:Pp}, or~\eqref{encounter:Pm}, the encounter radius is at most \(C R_{Q_e}N^{j/2}\) with~\(j\) as in~\eqref{encounter:table}, since those bounds involve only this unmarked pair and its neighbours. Because \(\hh_e\app Q_e w_e\app N^{\mu_1}\), we have \(j\le\mu_1+4\xtr+o(1)\); hence both radii are \(O(R_0 N^{2\mu_1})\), and even after incorporating the comparison error the tolerance remains \(O(R_0 N^{8\mu_1})=o(\pz)\). One of the two visits lies at a fixed positive lag from the ordinary pin on~\(e\). Orienting away from the marked pair, we vary the velocity of the child of~\(e\) while also integrating its pin time. On \(|u|\ge N^{-\ud}\), the translation is \(o(\pz)\) by~\eqref{eq:pointscale} and \(w_e\ge N^{-\psi}\) (as in~\eqref{launch:pinrad}); smaller velocities cost \(\app N^{-2\ud}\), and negative pin times are bounded as in Section~\ref{launch:short}. Consequently, \eqref{launch:vel} at~\(\pp\) yields a saving of at least \(N^{-\eta/4}\). Combining either saving with~\eqref{encounter:fullmark} verifies~\eqref{encounter:budget}, leaving only the tree cases of~\eqref{encounter:C} and~\eqref{encounter:M} testing the mark itself.

\subsubsection{Trees testing the mark itself}\label{encounter:marktrees}

Let~\(N^b\) denote the largest other weight in~\(A\), truncated below at~\(1\) and localized up to a bounded dyadic factor; by Section~\ref{encounter:markA} we may assume \(b\le\mu_1\). The remaining inverse factors contribute at most \(C N^{-b}\), and the individual off-pair primitives are bounded by \(B=R_0 N^{b/2+2\tau_*}\), where here and below the slack~\(2\tau_*\) absorbs possible leaving weights at most~\(N^{\eta_0}\) and subpower losses in the primitive estimate.

For~\eqref{encounter:M}, we have \(N^a\gtrsim N^{2v}\) and take \(P=C\ra N^{3v/4}\), so that \(P/Q\lesssim N^{-v/4}\). Lemma~\ref{encounter:jump}(ii) applies because \(B=o(Q)\) and \(\hh\app N^{\brr}\) (whence either~\(Q\) is small or \(\hh/\pair\) is small), yielding the total cost
\begin{equation*}
 \near N^{-1-a-b+\max(3v/2,\,b+4\tau_*)}.
\end{equation*}
Since \(a\ge 2v-O(1/\log N)\) and \(b\ge 0\), the gain beyond~\(N^{-1}\) prior to the return loss is at least \(\min(v/2,2v-4\tau_*)\) up to the dyadic endpoint error; as the list is finite and \(v\gg\tau_*\), this covers the required \(10\tau_*\) and the loss in~\(\near\).

For~\eqref{encounter:C} with a neighbour of weight at least~\(N^{\brr}\), if the mark is a block we measure both phases directly at time~\(0\). After multiplying by the mark inverse, the initial volumes times~\(N\) give at most \(\app N^{-1+6\Om}\) for slow marks and \(\near N^{-1+4\psi}\) for forecast marks, while the heavy neighbour supplies~\(N^{-\brr}\), yielding a saving of at least \(\brr-\max(6\Om,4\psi)\) before losses. If the mark is separate, we take the central root and use~\eqref{encounter:switch}. When \(Q\le Q_0\), the bound \(\pair\le N^{3\Om}\) suffices directly. Otherwise, by~\eqref{encounter:C} the independent forecasts observed from the true pin have error at most \(\ra N^{\brr/2+2\tau_*}\), and one hit of the mark lies at a distant lag from that pin. The unconditional pin bound of Section~\ref{encounter:shift} at this tolerance yields
\begin{equation}\label{encounter:crudeC}
 \near N^{-1+\brr+4\tau_*-a-b},
\end{equation}
which remains valid by total pin mass when the tolerance exceeds~\(Q\). Since \(b\ge\brr-o(1)\) and \(a\ge 4\nu-o(1)\) on a separate mark, the resulting gain \(4\nu-4\tau_*\) leaves strict room.

Finally, at the self threshold \(Qw=N^{\brr}\) we have \(\hh\eqapp N^{\brr}\), so the mark is separate and satisfies \(\pair\gtrsim N^{\brr}/L^C>N^{3\Om}\).

\paragraph{The self threshold and the short incoming side.}\label{integral:early}
At the self threshold \(Qw=N^{\brr}\), the averaged estimate alone gives no extra saving from restricting \(\sigma=(t_e)_+\) to the initial strip \(\sigma<H\), so we treat this strip separately. Recall
\begin{equation*}
 R_0=N^{-1/2},\quad R_Q=R_0/\sqrt Q,\quad
 \pair=NQ^3,\quad H=\pair^{-1/4},\quad
 \hh\eqapp N^{\brr},\quad p_*\eqapp R_Q N^{-\brr/2},
\end{equation*}
where \(\eqapp\) denotes two-sided comparison up to logarithmic factors. We may assume that the largest other weight~\(N^b\) satisfies \(b<\psi\) (up to constants) with \(\brr=100\psi\): in the complementary regime \(b\ge\psi\), the integrated version of~\eqref{encounter:crudeC} already supplies a saving of at least \(\psi-4\tau_*\) (up to logarithms and the arbitrarily small power loss) without restricting~\(\sigma\). For \(b<\psi\), the off-pair primitive bound satisfies \(B=R_0 N^{b/2+2\tau_*}=o(R_Q N^\psi)\).

If \(\pair\le N^{9\brr/8}\), we integrate the full mass of~\eqref{encounter:switch} over the strip; including negative pin times (which satisfy \(|t_e|\lesssim p_*/Q\)), its length is \(O(H)\) up to logarithms, so together with the inverse weight the cost is
\begin{equation*}
 \app N^{-1-\brr}\pair^{3/4}
 \le N^{-1-5\brr/32}.
\end{equation*}
In the remaining range \(\pair>N^{9\brr/8}\), the deflection is small throughout the entire parameter ball of the regularized comparison of Section~\ref{s:cycles}, since
\begin{equation*}
 (N p_* Q^2)^{-1}\app
 (N^{\brr}/\pair)^{1/2}
 \le N^{-\brr/16}.
\end{equation*}
Holding the relative position at~\(\sigma\) fixed (after undoing any shear), we apply the smooth cutoff~\eqref{cycle:clamp} in the comparison only, at the current dyadic scales, and denote the two opposite prescribed mutual accelerations by~\(B_i(t)\). The integral bounds~\eqref{cycle:force} give
\begin{equation}\label{integral:partial}
 \int \norm{D_{u}B_i(t)}\ddt=o(1),\qquad
 \int |t-\sigma|\,|B_i(t)|\ddt
 \lesssim L/(N Q^2)=O(R_Q),
\end{equation}
where~\(u\) is the relative velocity at the pin, \(L=1+\log N\), and the final estimate uses \(\pair\ge N^{9\brr/8}\).

For \(0\le\sigma<H\), the entire incoming segment \([0,\sigma]\) lies within the available part of the core in~\eqref{encounter:Kerror}, whose proof gives an integrated error \(O(R_Q+B)\) between the true mutual force and~\(B_i\) (on \([0,\sigma]\) the physical lower profile keeps the cutoff inactive on the bootstrapped comparison, with no extension to an unobserved negative portion of the core). Holding the pin positions and time fixed, we replace the two velocities at~\(\sigma\) by
\begin{equation}\label{integral:backward}
 v_i^{\,0}=v_i-\int_0^\sigma B_i(t)\ddt .
\end{equation}
By the first bound in~\eqref{integral:partial}, this velocity substitution has a uniformly Lipschitz inverse and bounded inverse Jacobian on the enlarged velocity ball. The unforced backward trajectories launched from these corrected phases reach time~\(0\) within \(O(R_Q+B)\) of the true positions and velocities: the velocity correction cancels the full integrated prescribed force at time~\(0\), while the position error at intermediate times is controlled by the first moment about~\(\sigma\) together with the off-pair and comparison primitives and the smooth-field difference, so Gronwall's inequality followed by a velocity integration yields the claim via~\eqref{integral:partial} (equivalently, this is the endpoint calculation for~\eqref{cycle:eff} at time~\(0\) on a partial core).

Consequently, the unforced flights launched from the corrected phases stay within \(O(R_Q+B)\) of the original forecasts over the whole interval, maintain a relative velocity of \(O(Q)\), and have initial phases in the enlarged occupied neighbourhood (a negative measuring time gives \(\sigma=0\) with no correction). Since one of the mark's two forecast hits lies at a distant lag from the pin, applying~\eqref{integral:pin} at tolerance \(C R_Q N^\psi\) with the pin time integrated (undoing the negative shear as above), and multiplying by the inverse factor \(\app Q N^{-\brr}\) from~\eqref{encounter:switch} and the other inverses \(\app N^{-b}\), yields
\begin{equation*}
 \near Q N^{-\brr-b} R_Q^2 N^{2\psi}
 =N^{-1-\brr-b+2\psi}.
\end{equation*}
On \(\sigma\ge H\), the same bound follows from the incoming extrapolation and the time-integrated jump estimate of Lemma~\ref{encounter:jump}. All gains satisfy the parameter hierarchy, completing the only case requiring a separate initial-strip estimate beyond the averaged return bound.

\subsection{Three velocity tests and a repeated approach}\label{s:velocity}

We now apply Proposition~\ref{p:seedprob} to rule out the local stopping events~\eqref{eq:Wtestloc}, \eqref{eq:Dtestloc}, \eqref{eq:Ptestloc}, and~\eqref{eq:Rtestloc}, deferring the interval test~\eqref{eq:Itestloc} to Section~\ref{s:localinterval}. The first three tests are controlled by a velocity-perturbation argument along smooth comparison trajectories, while the repeated-approach test~\eqref{eq:Rtestloc} relies on the hitting-time bound~\eqref{eq:hitcost} and the coarse launch test. Throughout this subsection we consider specifications without marks, specifications containing a mark having already been treated in Section~\ref{encounter:markA}.

We use the seeds of Section~\ref{s:reduce}. On any internal retained enlarged weak edge, the extra factor cancels against the graph inverse. The only enlarged weak edge that can appear in a seed is the auxiliary edge~\(f\) in the interval charge \(N^{10\chi}D_f(U)\) of Proposition~\ref{p:interval}, since all other seed weights either exceed \(N^{-2a_{\rm loc}}\) up to logarithms or are selected at larger thresholds. For such an edge~\(f\) we retain the original physical charge: on a cycle with \(w_f<N^{-\alpha_0}\), it may still be omitted first by the weak-edge rule (since \(\wt_f<N^{-a_j}\) and \(D_f^*\le N^{-a_{\rm loc}/2}\)), charging \(D_f(U)\le A_0 L w_f\); on a tree, its graph inverse cancels the full graph time mass in the alternative time substitution.

We begin with a simple consequence of Section~\ref{s:kernels}. Along any bounded sequence of smooth flow steps and fixed translations in either time direction, perturbing a single velocity translation by~\(v\) shifts the final phase by
\begin{equation}\label{eq:velocitychange}
 |\Delta z|\ge c|v|,
\end{equation}
since the subsequent maps admit uniformly Lipschitz inverses (also in the presence of fixed additional forces). The same lower bound holds for the change in the difference of the time-zero endpoint phases of a tree path, as only one endpoint lies below the perturbed edge.

\paragraph{Smooth comparison on \(D_A\).}
When~\(A\) contains no distinguished edge and all incident weights are at most \(2N^M\) with \(M\ge 0\), start from the measured root phase and evolve along~\(D_A\) using~\(E\) and the pin translations. The resulting phase error on \([-\bar T,s]\) is at most
\[
 C\min\big(1,R_0 N^{M/2+2\gamma}+P_0\ind_{\{n_A>0\}}\big).
\]
Indeed, for~\(N\) sufficiently large depending on \(A_0,\gamma\) (so that \(L^{1/2}\exp(T/h)\le N^\gamma\)), \eqref{eq:remainder} provides a primitive of size \(R_0 N^{\gamma+o(1)}\), while the bounded number of strong neighbours contributes \(O(R_0 L^{1/2}N^{M/2})\) by~\eqref{eq:trace}. Propagating these primitives together with the \(O(P_0)\) bridge errors as in~\eqref{eq:roughaccurate}, and combining with the uniform phase bounds, yields the stated estimate.

\begin{proposition}\label{p:velocitytests}
On the initial events of Section~\ref{s:plain}, the probability that any of~\eqref{eq:Wtestloc}, \eqref{eq:Dtestloc}, or~\eqref{eq:Ptestloc} occurs at time~\(s\) is~\(o(1)\).
\end{proposition}

\begin{proof}
\emph{Step 1: Unified setup and dyadic localization.}
Apply Proposition~\ref{p:seedprob} with \(B_0=1\) and no prescribed removal. In each of the three tests, the phase difference across~\(e\) is \(O(Q)\) at some time, and the two weights on \(e,f\) (in some order) are at least \(N^{1-\varrho}Q^2\) and~\(N^h\), with parameters
\[
\begin{array}{c|ccc}
 & Q & \varrho & h\\ \hline
 \eqref{eq:Wtestloc} & Q & \rho & \lambda\\
 \eqref{eq:Dtestloc} & Q & \rho & \sigma/2\\
 \eqref{eq:Ptestloc} & q_e^0 & \rho_* & \lambda_* .
\end{array}
\]
Here we take any time in the occupied bin in the first two rows (replacing negative times by~\(0\)) and time~\(0\) in the third row; in the second row we also use \(w_e\ge N^{-a}/(A_0 LQ)\ge N^{\sigma/2}\).

Localize \(\max_A w\in[N^M,2N^M]\) at a cost of \(O(L)\) choices by~\eqref{eq:smalltree}. Setting \(S=R_0 N^{(M+\varrho)/2}\), we obtain
\[
 N^{1-\varrho}Q^2 \le 2N^M
 \quad\Longrightarrow\quad
 Q \lesssim R_0 N^{(M+\varrho)/2} = S,
\]
and since \(Q\gtrsim N^{-1/3}\), it follows that \(M+\varrho\ge 1/3-o(1)\), whence \(M>3/10\).

\medskip\noindent\emph{Step 2: Tree-weight factor and velocity-perturbation gain.}
In every row we have \(h>b_+\) (by~\eqref{eq:morepowers} in rows~\(1\) and~\(3\), and by~\eqref{eq:coordpowers}, \(b_+<\chi_1/10^4\ll\sigma/2\), in row~\(2\)), and both initial edges have weights exceeding~\(1\), so negative weight losses in~\(\Lambda_A\) arise solely from enlargement edges and sum to at most~\(\delta_A\). Because \(M>3/10>b_+\), Section~\ref{s:specified}\ref{it:thresholdtree} provides two distinct tree edges in~\(D_A\) of weights at least~\(N^M\) and~\(N^h\), giving
\[
 \Lambda_A \le N^{-M-h+\delta_A}.
\]
We claim that prior to inserting~\(\Lambda_A\), the local integral satisfies
\begin{equation}\label{eq:velocitygain}
 \int_{\text{admissible}}\dd z\prod_{e\in D_A}\dd\nu_e
 \preceq S^2 N^{15\nu_1} = N^{-1+M+\varrho+15\nu_1}.
\end{equation}
If \(S\ge 1\) (in particular whenever \(M\ge 1\)), the trivial total-mass bound \(O(1)\le S^2\) yields~\eqref{eq:velocitygain} directly. Assume therefore that \(S<1\). By rule~\ref{it:growone}, all weights incident to~\(A\) are at most \(2N^M\); since \(P_0\le R_0 N^{M/2}\) and \(4\gamma<\varrho\), the smooth comparison bound above gives an error of \(O(S)\). Evolving back to time~\(0\) under~\(E\) keeps the two comparison endpoint phases of~\(e\) within \(O(S)\). Holding all variables fixed except the velocity translation~\(u\) on the parent edge of the deeper endpoint of~\(e\) along the path connecting its endpoints in~\(D_A\) preserves all pin times (including any locked root anchor time) and the shallower endpoint's comparison path. Hence~\eqref{eq:velocitychange} confines~\(u\) to a ball of diameter \(O(S)\), whose measure under~\eqref{eq:roughdensity} or~\eqref{eq:bridgepin} satisfies
\[
 \int_{B(u_0,CS)}\frac{\dd u}{|u|} \lesssim S^2,
\]
proving~\eqref{eq:velocitygain}.

\medskip\noindent\emph{Step 3: Exponent check.}
Replacing~\(\Lambda_A\) by its deterministic upper bound on this scale before integrating and applying~\eqref{eq:velocitygain}, we bound the local integral by
\[
 N^{-M-h+\delta_A} N^{-1+M+\varrho+15\nu_1}
 =N^{-1-(h-\varrho)+\delta_A+15\nu_1}.
\]
Since~\eqref{eq:coordpowers} and~\eqref{eq:morepowers} ensure \(12b_+ G+10\tau_*+15\nu_1+\delta_A<h-\varrho\) in each row, this verifies~\eqref{eq:targetcost} and proves the proposition.
\end{proof}

\begin{proposition}\label{p:repeatloc}
On the same initial events, the probability that~\eqref{eq:Rtestloc} occurs at time~\(s\) is~\(o(1)\).
\end{proposition}

\begin{proof}
\emph{Step 1: Tree-weight factor and the cyclic case.}
Apply Proposition~\ref{p:seedprob} with \(B_0=1\) and no prescribed removal. From~\eqref{eq:Rtestloc} we have \(w_f\ge N^{1-3\sigma}\) and \(D_e^*\ge N^{-a/2}\), so \(w_e\ge D_e^*/(A_0 L)\ge N^{-a}\) for large~\(N\) (as \(A_0 L\le N^{a/2}\)). The edge~\(f\) is hard and belongs to the forest, which yields
\[
 \Lambda_A \le N^{-1+3\sigma+a+\delta_A}.
\]
If~\(A\) contains a cycle, then \(a+\delta_A\le 2a<\alpha_0\) (by~\eqref{eq:morepowers}) and enlargement guarantee that every edge of~\(A\) is present, so Section~\ref{s:specified}\ref{it:localrough} (covered in the rough proof by Section~\ref{launch:short}) supplies an additional factor \(\preceq N^{-d_0}\). Since \(3\sigma+a+\delta_A+10\tau_*+12b_+ n_A\le d_0\), this directly satisfies~\eqref{eq:targetcost}.

\medskip\noindent\emph{Step 2: Repeated close approach in the tree case.}
Assume now that~\(A\) is a tree, so \(n_A=0\) and there are no internal removals. Root~\(A\) at time~\(0\) at the endpoint of the repeated edge~\(e\) shared with the hard edge~\(f\). The other endpoint of~\(e\) cannot carry a second hard edge~\(g\): since hard edges form a matching, \(f,e,g\) would form a three-edge tree of weight product exceeding \(N^{14/10-a}\), contradicting the small-tree bound \(N^{1+\delta_*}\) of Section~\ref{s:dominant}. Consequently, varying~\(u_e\) produces an unforced flight to the repeated observation whose initial phase lies in~\(\Uin\) by the \(O(N^{-1/10})=o(s_N)\) comparison error, while the root may still carry its fixed Kepler force.

By~\eqref{eq:localtree}, we have \(w_e\le N^{4\sigma}\), so~\(e\) is neither distinguished nor hard, and its distance at~\(t_e\) is at most \(N^{-1/5}\) by~\eqref{eq:pointscale}. Because~\(R_e\) assigns mass at least \(N^{-1/1000}\) outside \(\{|t-t_e|\le\Delta_0\}\), \eqref{eq:outreach} provides a time \(t\in[-b_0,s]\subseteq[-\bar T,s]\) (in the support of~\(\omega_e\)) with \(|t-t_e|>\Delta_0\) at which
\[
 \widehat r_e(t)\widehat q_e(t) \le R_0 N^{1/1000}
 \quad\Longrightarrow\quad
 \widehat r_e(t) \lesssim R_0^{1/2} N^{1/2000} \le N^{-1/5},
\]
using \(\widehat r_e\lesssim\widehat q_e\) and the negative-time convention.

\medskip\noindent\emph{Step 3: Applying the hitting-time and launch bounds.}
At lags \(|t-t_e|\le d_{\rm loc}\), \eqref{eq:roughaccurate} ensures that the comparison paths remain uniformly bounded in speed and approach within \(O(N^{-1/10})\) at time~\(t\). Holding the hard set and all variables except~\(u_e\) fixed fixes the root trajectory and all prescribed Kepler forces~\(B_i\) (as~\(e\) is non-hard and~\(A\) is rooted at an endpoint of~\(e\)). Since \(C N^{-1/10}\le\Delta_0\), combining~\eqref{eq:hitcost} with~\eqref{eq:roughdensity} yields
\[
 N^{-1+3\sigma+a+\delta_A}\cdot \frac{N^{-1/10}}{\Delta_0}
 \preceq N^{-1+3\sigma+a+\delta_A - 7/100}.
\]

For lags \(|t-t_e|>d_{\rm loc}\), the bounds \(w_f\ge N^{1-3\sigma}>N^{1-\exph}\) and \(w_e\ge N^{-a}>N^{-2\alpha_0}\) supply the strict tree condition for the coarse test. Applying~\eqref{launch:vel} at~\(\pc\) with the pin time of~\(e\) integrated (together with the short-lag bound \(O(N^{-7/100})\) where applicable) gives a saving exceeding \(N^{-d_0}\); here any negative observation time may be replaced by~\(0\) (since the bound on~\(\widehat r_e\) controls the physical separation there), and negative launch times are discarded as in Section~\ref{launch:short}. In both lag regimes this verifies~\eqref{eq:targetcost} and completes the proof.
\end{proof}

\section{Cycle integrals and repeated encounters}\label{s:cycles}

In this section we develop the cycle-integral estimates and apply them to rule out rank-one and two-large-weight cycles, large-deflection cycles, the local interval test, and all unmarked return tests. Sections~\ref{s:lag}--\ref{cycle:improve} establish the unforced cycle bounds for short and fixed positive spans (Lemmas~\ref{l:lag} and~\ref{encounter:cycle}) together with the short-path, speed-gain, and isolated-time estimates (Lemmas~\ref{cycle:shortpath}--\ref{cycle:isolated}). Section~\ref{s:spread} rules out cycle tests of rank one or carrying at least two large weights (Proposition~\ref{p:twolarge}). Sections~\ref{s:pairanchor} and~\ref{s:onechord} construct the interacting anchor-pair comparison (Lemmas~\ref{l:anchoraccurate} and~\ref{l:anchorvolume}) and prove the fixed-pair chord saving (Lemma~\ref{l:onechord}), yielding both the large-deflection cycle exclusion (Proposition~\ref{p:nearanglecycle}) and the local interval test~\eqref{eq:Itestloc} in Section~\ref{s:localinterval} (Proposition~\ref{p:interval}). Finally, Sections~\ref{launch:hardlocal} and~\ref{encounter:unm} treat the prescribed terminal-velocity regime and complete all unmarked return tests on trees and cyclic specifications.

\subsection{Cycles with a short time span}\label{s:lag}

We integrate independent smooth characteristics of~\(E\) over bounded initial phase volumes, continuing freely to negative times.

\begin{lemma}\label{l:lag}
Consider a simple cycle of bounded length \(n\ge 3\) with edge scales \(0<p_i\le C q_i\) and \(0<q_i\le C\). On each edge with endpoints \(X,Y\), set
\[
 W_i(t_i)=\frac{\ind_{\{|X-Y|(t_i)\le C p_i,\
                     |X'-Y'|(t_i)\le C q_i\}}}{p_i^3 q_i}.
\]
For \(0<D_1\le 1\), integrate over all vertex phases and all times \(t_i\in[-\bar T,T]\) subject to the span constraint
\[
 D_1\le\max_i t_i-\min_i t_i\le C D_1 .
\]
If \(C D_1\le d_{\rm loc}\), then the integral of \(\prod_i W_i(t_i)\) is at most \(C_n D_1^{n-4}\), and in particular at most \(C_n/D_1\).
\end{lemma}

We prove Lemma~\ref{l:lag} jointly with Lemma~\ref{encounter:cycle} below. Both estimates rely on two gaps in the cyclic ordering of the test times; for short spans each gap is controlled pointwise at fixed times, so neither a preimage restriction nor a subpower loss in~\(N\) enters Lemma~\ref{l:lag}.

\subsection{Cycles with a fixed positive span}\label{encounter:cyc}

For larger spans we retain the notation
\begin{equation*}
 W_{p,q}(X,Y;t)=
 \frac{\ind_{\{|X(t)-Y(t)|\le Cp,\ |X'(t)-Y'(t)|\le Cq\}}}{p^3 q},
 \qquad
 \calB_\lambda(X,Y)=\frac{\lambda}{b}\int_J
              (\lambda+|X(t)-Y(t)|)^{-2}\ddt,
\end{equation*}
writing \(\calW_{p,q}\) for the integral of~\(W_{p,q}\) over~\(J\). Upper scales may be capped at~\(1\) by enlarging fixed constants; in applications we have \(p\lesssim q\), and all scales are bounded below by fixed inverse powers of~\(N\). Here~\(b\) denotes the lower product scale (unrelated to an observation time in Section~\ref{s:returns}).

\begin{lemma}\label{encounter:cycle}
On a simple cycle of bounded length \(n\ge 3\), consider the tests \(W_i=W_{p_i,q_i}\) of Lemma~\ref{l:lag}, where each vertex evolves along an independent comparison flight with initial phase in the enlarged set~\(K_N\) of Section~\ref{weights:proof}. Let \(0<D\le 1\) be a lower bound on the span of all test times, with upper bound~\(CD\). Assume that \(p_i\ge N^{-C_1}\) for a fixed~\(C_1\), take~\(\bar T\) sufficiently small relative to the fixed long-gap cutoffs, and retain \(|t_i|q_i\lesssim p_i\) at every negative measuring time before passing to an upper measure. Then
\begin{equation}\label{encounter:cybound}
 \int \prod_i W_i(t_i)\prod_i\dd t_i
 \prod_j\dd Z_j(0)_{\rm ph}\near D^{n-4}.
\end{equation}
If a particular gap between two consecutive tests, one of which is~\(e\), is bounded below by a positive constant and neither test is~\(g\), then the integral without the span constraint, multiplied by~\(q_e^2\), is \(\near\sqrt{q_g}\). For two vertices joined by two parallel tests at a fixed positive time separation, the corresponding bound without the multiplier is \(\near(q_1 q_2)^{-1}\).
\end{lemma}

\begin{proof}[Proof of Lemmas~\ref{l:lag} and~\ref{encounter:cycle}]
Write \(D=D_1\) in the short-span regime. Whenever \(CD\le d_{\rm loc}\), we rely exclusively on~\eqref{eq:twotime} (including at negative times); otherwise~\(D\) is bounded below by a fixed positive constant and we impose the hypotheses of Lemma~\ref{encounter:cycle} (taking \(D=1\) for the additional assertions, with constants depending on the prescribed lower gap). Throughout the proof, bounds hold up to constants in the short-span regime and up to the subpower loss~\(\near\) in the positive-span regime.

\medskip\noindent\emph{Smoothing each test.}
Let~\(A_{i,j}\) map a phase function at vertex~\(j\) (incident to edge~\(i\)) to its transported density at time~\(t_i\), convolved with the normalized indicator of a product ball of radii \(2Cp_i\) and \(2Cq_i\), with the input restricted to the bounded phase domain of the lemma under consideration. By volume preservation, \(A_{i,j}\) has \(L^2\) operator norm at most~\(1\). By overlap of the two product balls, the inner-product kernel of the two maps on edge~\(i\), multiplied by \(C' q_i^2\), dominates~\(W_i\) pointwise. Factoring out \(C_n\prod_i q_i^2\), it therefore suffices to bound the trace of the cyclic product of vertex transition operators \(A_{i,j}A_{i+1,j}^*\) (the trace identity following directly by integrating the nonnegative kernels). By Cauchy--Schwarz for the trace, we bound two transitions in Hilbert--Schmidt norm and the remaining transitions in operator norm.

Write~\(H_i\) for the Hilbert--Schmidt norm at the vertex between edges~\(i\) and \(i+1\), and set \(d_i=|t_i-t_{i+1}|\). Squaring the kernel and integrating over the two observation variables yields
\begin{equation}\label{encounter:HS}
 H_i^2 \le
 \frac{C}{(p_i p_{i+1}q_i q_{i+1})^3}
 \int\!\!\int
 \ind_{\{|X(t_i)-Y(t_i)|\le C' p_i,\
          |X(t_{i+1})-Y(t_{i+1})|\le C' p_{i+1}\}}
          \dd X(0)_{\rm ph}\dd Y(0)_{\rm ph},
\end{equation}
where we also retain the velocity overlaps \(|\dot X(t_j)-\dot Y(t_j)|\le C'q_j\) for \(j=i,i+1\). At short lag, applying~\eqref{eq:twotime} to one copy gives \(H_i^2\lesssim (d_i q_i q_{i+1})^{-3}\). For a fixed positive lower lag \(d_i\ge c\), we claim that
\begin{equation}\label{encounter:HSlong}
 \int_{d_i\ge c} H_i^2\dd t_i\dd t_{i+1}\near(q_i q_{i+1})^{-3}.
\end{equation}
Indeed, form the square at the signed times and reflect any negative time in its two overlap tests via Section~\ref{integral:negative}, keeping the original time variables elsewhere; the lag remains at least~\(c/2\). Evolving both phases to the first reflected time and integrating the first displacement last, its volume \(O(p_i^3)\) and the translated two-flight bound \(\near p_{i+1}^3\) of Section~\ref{s:twoflight} cancel the spatial denominator \((p_i p_{i+1})^3\), while both velocity preimages are retained. (A common prescribed force on the two copies uses the corresponding enlarged square there, as detailed in Section~\ref{cycle:adjacent}.)

\medskip\noindent\emph{Integrating two transitions.}
Applying Cauchy--Schwarz over the full time domain~\(\mathcal T\) bounds \(\int_{\mathcal T} H_i H_j\) by the product of the two \(L^2(\mathcal T)\) norms, with each square keeping both of its absolute times even when the two transitions share an edge. For two parallel tests, \eqref{encounter:HSlong} immediately yields \(\near(q_1 q_2)^{-1}\) upon restoring \(q_1^2 q_2^2\).

For \(n\ge 3\), choose two cyclic gaps of length \(\gtrsim D\), one on each arc joining the extreme times (if a gap is prescribed, choose it together with one on its complementary arc); there are boundedly many choices. When a third gap~\(d_k\) is localized to \([dD,2dD]\), fixing one time and parametrizing by time differences gives a time volume of \(O(D^{n-1}d)\). For either selected large gap~\(i\), we obtain
\begin{equation*}
 \int_{\mathcal T} H_i^2\dd\mathbf t
 \lesssim D^{n-4} d\,(q_i q_{i+1})^{-3}
\end{equation*}
with the stated convention on losses (omitting~\(d\) when no extra localization is imposed): for short spans this holds pointwise, while for fixed positive spans one of the two times of gap~\(k\) does not appear in~\(H_i\) and contributes \(O(d)\) prior to applying~\eqref{encounter:HSlong}. For~\(H_k^2\) itself, the same estimate holds with~\(d\) replaced by~\(d^{-2}\), by the short-lag bound when \(dD\) is small and by~\eqref{encounter:HSlong} otherwise.

\medskip\noindent\emph{Speed factors.}
Factor out~\(D^{n-4}\) throughout. If the two large gaps share no common edge, each speed in \(\prod_i q_i^2\) loses at most a power~\(3/2\), leaving at least a square root of every speed and establishing both assertions. Otherwise, let~\(u\) be the speed on their shared edge, \(r,s\) the speeds on the two adjacent edges, and~\(P\) the product of all remaining squared speeds, and select a gap~\(k\) not incident to the shared edge, with adjacent speeds \(h,j\). On the dyadic bin \(d_k\in[dD,2dD]\), we take the smaller of the bound using both large gaps and the bound using the large gap containing \(\max(r,s)\) together with gap~\(k\), which gives
\begin{equation*}
 C\,d\,\frac{\sqrt{rs}\,P}{u}
 \min\left\{1,\left(\frac{u\min(r,s)}{d h j}\right)^{3/2}\right\}.
\end{equation*}
Summing geometrically over dyadic \(d\lesssim 1\) on the two sides of \(u\min(r,s)/(hj)\) (with the long-lag subpower loss uniform across bins) yields
\begin{equation}\label{encounter:adj}
 \lesssim \sqrt{rs}\,P\min\!\left(\frac{1}{u},\frac{\min(r,s)}{hj}\right).
\end{equation}
For \(n\ge 4\), at most one of \(h,j\) is a neighbour speed, which is cancelled by \(\min(r,s)\), while any other denominator is absorbed into~\(P\), leaving at least a square root of every speed except possibly~\(u\); since the prescribed gap avoids~\(g\), the speed~\(q_g\) belongs to an edge distinct from that of~\(u\). For a triangle (\(n=3\)), the second alternative in~\eqref{encounter:adj} equals \(\sqrt{\min(r,s)/\max(r,s)}\le 1\): if~\(e\) is the shared edge, multiplying the first alternative by~\(u^2\) gives \(O(\sqrt{q_g})\); otherwise \(q_e,q_g\) are \(r,s\) in some order, and multiplying the second alternative by~\(q_e^2\) again gives \(O(\sqrt{q_g})\). Restoring~\(D^{n-4}\) proves both span estimates with the claimed precision.
\end{proof}

\paragraph{Turning a visit into a cycle.}
In the smooth comparison with measured translations on a bounded tree, we change the root and all translations to time-zero phases at fixed times, as in Step~4 of Proposition~\ref{p:twolarge}, while retaining their individual neighbourhood restrictions. If the endpoints of an additional edge~\(e\) approach within~\(p\) at relative velocity at most~\(Cq\) (with \(p\lesssim q\)), then on an unforced comparison the encounter persists with enlarged constants over a time interval of length \(\gtrsim p/q\), so testing the visit costs at most \(C(pq)^2\int W_{p,q}\ddt\). When two visits are separated by a fixed lag, we use one that stays distant from a specified path time, shrinking the persistence window by a fixed factor if needed. If~\(e\) itself is measured at speed scale~\(Q\), this yields a parallel test of cost \(\near p^2 q/Q\) including the pin integration on~\(e\) (if \(p\gtrsim Q\), we instead use the pin mass \(\app Q^2\); in particular, for \(q\lesssim Q+p\) the cost is \(\near p^2\)). For an omitted edge, pruning off-path leaves and applying~\eqref{encounter:cybound} at fixed positive span gives cost \(\near (pq)^2\). The comparison uses no true time beyond the witnessing prefix, while the unforced trajectories used for the upper bound extend over the full fixed interval.

\paragraph{Use inside a bounded low-weight graph.}
When all weights are at most~\(N^{\mu_0}\) and the growth rule has been applied, every unmarked test edge in the bounded graph is isolated: the off-pair primitive is \(\app R_0 N^{\mu_0/2+\tau_*}=o(N^{-1/3})\), and the initial term in the physical weight gives
\begin{equation*}
 (q^0)^2\gtrsim r(0)q^0\gtrsim R_0 N^{-\mu_0/2} L^{-1/2}.
\end{equation*}
Consequently \(q(t)\asymp q^0\) (including the pin scale under the negative-time shear of Section~\ref{s:pulse}), and \((\min r)q^0\gtrsim R_0 N^{-\mu_0/2}L^{-1/2}\) by~\eqref{encounter:physical} and the weight lower bound. In particular, all tree products and the products of the two enlarged chords in Lemma~\ref{l:twoint} are bounded below by
\begin{equation}\label{cycle:lowb}
 b_L=R_0 N^{-2\mu_0},
\end{equation}
where \(R_0=N^{-1/2}\) and \(L=\log N\) (a restored bridge uses its original scale in the denominator comparison and an enlarged spatial radius as in Section~\ref{s:treecompare}). In this regime, the short-lag two-edge bound for distinct endpoints costs \(\lesssim N^{1/3}/b_L\): the unforced endpoint comparisons maintain an initial phase gap comparable to \(q^0\gtrsim N^{-1/3}\) by the initial term (which applies to nontest pairs among these vertices as well) together with the \(O(R_0 N^{2\mu_0})\) comparison errors (alternatively, one may apply the occupation argument on the admitting prefix with radius increased to the error scale in the two-chord proof). For two unforced trajectories whose phase gap is bounded below by~\(c q^0\), the time spent inside a ball of radius~\(r\) is uniformly \(O(r/q^0)\): when \(r\ll q^0\), their relative speed there is \(\gtrsim q^0\) while their relative acceleration is \(O(q^0)\) by stability, so a bounded partition and projection along the velocity difference yields the duration bound over the entire interval.

\subsection{A short path and a separated cycle}\label{cycle:improve}

The cycle argument splits according to whether the times remaining after deleting the heaviest edge have small diameter. We begin by bounding the integral of a path whose test times lie in a short interval.

\begin{lemma}\label{cycle:shortpath}
Let \(m\ge 2\) be bounded. Consider an unforced path of~\(m\) tests with prescribed endpoint trajectories whose test times~\(t_j\) lie in an interval of length at most~\(D_*\), with~\(D_*\) sufficiently small depending on~\(m\) and the field bounds. Fix an index~\(*\) attaining \(q_*=\max_j q_j\), and define
\begin{equation}\label{cycle:L}
 L_p=\max_{1\le j\le m}\max\{p_j,\ |t_j-t_*|q_j\},\qquad
 R_p=\frac{\prod_j q_j^2}{q_*^3}.
\end{equation}
Then at fixed times, the integral over the \(m-1\) interior phases is at most
\begin{equation}\label{cycle:shortpathest}
 C_m R_p L_p^{-3}\,\ind_{\{|X(t_*)-Z(t_*)|\le C_m L_p\}}.
\end{equation}
\end{lemma}

\begin{proof}
Propagate each relative phase from~\(t_j\) to~\(t_*\) under the smooth field~\(E\); by stability and integration of the velocity difference, its position magnitude is \(O(p_j+|t_j-t_*|q_j)\), and summing along the path gives the indicator in~\eqref{cycle:shortpathest}.

Leave the star edge unmeasured and replace the \(m-1\) interior phases by the relative translations \((y_j,u_j)\) across the remaining edges, oriented from the two prescribed endpoints. This change of variables has unit absolute Jacobian, and each translation ranges over a product of balls of radii \(C p_j\) and \(C q_j\) carrying the test density \(1/(p_j^3 q_j)\), of mass \(O(q_j^2)\). If \(L_p=p_*\), the pointwise upper bound \((p_*^3 q_*)^{-1}\) on the star edge already yields~\eqref{cycle:shortpathest}.

Otherwise, express the action of edge~\(j\) in phase coordinates at time~\(t_*\) by
\begin{equation*}
 T_j=\Phi_{t_*,t_j}\circ\tau_{(y_j,u_j)}\circ\Phi_{t_j,t_*},
\end{equation*}
where~\(\tau\) denotes translation (absorbing edge orientation into the sign), and put \(d_j=|t_j-t_*|\). We claim that uniformly,
\begin{equation}\label{cycle:conjugate}
 \norm{D T_j-I}\le C d_j(p_j+d_j q_j)\le C D_* L_p .
\end{equation}
Indeed, along the return leg the trajectories with and without the translation differ in position by \(O(p_j+d_j q_j)\), and by boundedness of the second derivative of~\(E\) the field gradients obey the same bound; subtracting the variational equations and composing with the bounded initial derivative (noting that the untranslated composition is the identity) gives~\eqref{cycle:conjugate}. Furthermore, by the short-time variational equation, the position derivatives of~\(T_j\) with respect to \(y_j\) and~\(u_j\) are \(I+O(d_j^2)\) and \((t_*-t_j)I+O(d_j^3)\), respectively, while the full phase derivatives in those parameters are bounded.

Now choose a nonstar index~\(j\) attaining~\(L_p\). Composing with the subsequent maps along its branch alters each position derivative by \(O_m(D_* L_p)\) via~\eqref{cycle:conjugate}. Vary~\(y_j\) if \(L_p=p_j\), or~\(u_j\) if \(L_p=d_j q_j\), holding all other variables fixed. In the second case \(D_* L_p\lesssim D_* d_j\), so in both cases the derivative of the star position difference with respect to the chosen variable is uniformly close on the whole translation ball to a fixed sign times~\(I\) or \(d_j I\), and integrating along segments yields a lower Lipschitz bound with constant \(1/2\) or \(d_j/2\). The star constraint therefore cuts the integration volume of that variable by at most \(C(p_*/L_p)^3\); combining with the star density \((p_*^3 q_*)^{-1}\) and the remaining edge masses gives~\eqref{cycle:shortpathest}.
\end{proof}

\begin{lemma}\label{cycle:gain}
On a simple cycle of bounded length \(n\ge 3\) with unforced tests as in Lemma~\ref{encounter:cycle} and occupied vertex restrictions, let \(f,h\) be two distinct designated edges. Then on the region where the times obtained by deleting~\(h\) have diameter at least a fixed constant \(c>0\),
\begin{equation}\label{cycle:speedgain}
 q_f^2
 \int_{\operatorname{span}(t_i:i\ne h)\ge c}
 \prod_i W_i(t_i)\prod_i\dd t_i\prod_j\dd Z_j(0)_{\rm ph}
 \near \sqrt{q_h}.
\end{equation}
Here the phase subscript includes both position and velocity, and the scales lie between fixed inverse powers of~\(N\) and constants (with dyadic choices allowed).
\end{lemma}

\begin{proof}
Deleting~\(h\) leaves a chain containing a gap of length at least \(c/(n-2)\) between consecutive tests. When \(n=3\), this gap contains~\(f\) and avoids~\(h\), so the additional assertion of Lemma~\ref{encounter:cycle} applies directly. When \(n\ge 4\), the same proof (via~\eqref{encounter:adj} and the disjoint-gap estimate preceding it) retains at least a square root of every speed except possibly the speed shared by the two large gaps; since the designated gap avoids~\(h\), the factor~\(\sqrt{q_h}\) survives and~\(q_f^2\) is bounded.
\end{proof}

\begin{lemma}[One isolated time]\label{cycle:isolated}
Assign to edge~\(h\) a time~\(t_h\), spatial radius~\(p_h\), and speed~\(Q\), with a bounded absolute phase at~\(t_h\) and a relative phase of density at most
\begin{equation*}
 C(p_h^3 Q)^{-1}\ind_{\{|y|\le C p_h,\ |u|\le C Q\}},
\end{equation*}
such that both unforced flights launched from these phases lie in the allowed set. Suppose the remaining edges form the short path of Lemma~\ref{cycle:shortpath}, with \(b_0\le p_j\lesssim q_j\) and \(|t_*-t_h|\ge c>0\), where the two prescribed endpoint trajectories of the path need only lie within~\(CA\) in phase of their respective unforced flights at their incident tests (and may otherwise depend arbitrarily on the \(h\)-data and their own test times), while the interior phases remain free. Assume polynomial scales \(p_h,b_0\ge N^{-C_1}\) with \(p_h\lesssim Q\), take \(\bar T<c/4\) for signed times, and retain the shear bounds
\[
 |t_h|Q\lesssim p_h\quad(t_h<0),\qquad
 |t_j|q_j\lesssim p_j\quad(t_j<0)
\]
on~\(h\) and on the path, respectively. Then, provided \(A\lesssim Q\) (under the same bounded-speed convention as above), the integral of the path together with the \(h\)-density, both absolute and relative phases, and all times satisfies
\begin{equation}\label{cycle:nearstar}
 \near 1+\frac{A^3}{Q b_0^2}.
\end{equation}
\end{lemma}

\begin{proof}
At fixed times, propagate the two prescribed endpoint phases from their incident test times to~\(t_*\) under the unforced flow. By phase stability, these propagated phases lie within~\(CA\) of the unforced flights at~\(t_*\), forcing a position gap of at most \(C(L_p+A)\) at~\(t_*\) between the unforced flights. The remainder of the proof of Lemma~\ref{cycle:shortpath} applies verbatim for the fixed endpoint phases (if defined only on an admitting prefix, we retain the necessary conditions and enlarge domains as usual).

Holding the path time differences relative to~\(t_*\) fixed, we integrate jointly over \(t_h\) and~\(t_*\), applying the smaller of the total mass bound \(CQ^2\) and the averaged estimate \(\near (L_p+A)^3/Q\) of Section~\ref{s:twoflight} (the position restriction costs \(O(p_h^3)\) and both absolute velocities are integrated together). For negative~\(t_h\) we use~\eqref{integral:shear} on the relative pin. For negative~\(t_*\), propagating the phase differences of the path tests to~\(t_*\) under~\(E\) and summing along the short path (adding \(O(A)\) from the two endpoints) shows that the unforced endpoint flights have relative speed \(O_m(q_*+L_p+A)\) at~\(t_*\), where~\(q_*\) is the maximal path speed in~\eqref{cycle:L}. Since \(|t_*|q_*\lesssim p_*\le L_p\) by~\eqref{integral:shear} on the star edge, the position bound \(O_m(L_p+A)\) persists at~\(|t_*|\), while~\(L_p\) itself depends only on the fixed time differences and remains fixed during the \((t_h,t_*)\) integration. Time reflections have bounded multiplicity and preserve a lag of at least~\(c/2\). Integrating over the short path therefore gives
\begin{equation*}
 \near R_p\left(\min\{Q^2 L_p^{-3},\,Q^{-1}\}+
 \frac{A^3}{Q L_p^3}\right).
\end{equation*}
Select any nonstar edge~\(i\) of the path; then \(L_p\ge\max(b_0,q_i|t_i-t_*|)\), and \(R_p\lesssim q_i\) since the path has at least two edges and \(q_i\le q_*\). Integrating in \(t_i-t_*\), the first term (before multiplying by~\(R_p\)) is bounded by
\begin{equation*}
 \frac{2}{q_i}\int_0^\infty\min\{Q^2 r^{-3},Q^{-1}\}\dd r
 \lesssim \frac{1}{q_i},
\end{equation*}
while the second uses \(\int_0^\infty\max(b_0,r)^{-3}\dd r\lesssim b_0^{-2}\). All remaining time differences range over bounded intervals, yielding~\eqref{cycle:nearstar}.
\end{proof}

For a triangle, only one nonstar time difference is available, so the first term in~\eqref{cycle:nearstar} yields no positive power of~\(Q\); in particle applications, the needed saving instead comes from the inverse weight on~\(h\) and the smallness of its deflection angle.

\subsection{A cycle with two large weights}\label{s:spread}

We now turn to ruling out the cycle stopping tests of Section~\ref{s:sync}. In this subsection we treat the case where the enlargement~\(A\) contains no distinguished edge and either has cycle rank~\(1\) or carries at least two large weights, extracting the required saving directly from the time separation of the cycle via Lemma~\ref{encounter:cycle}.

Fix the parameter triple \((b',a',k')\) of the cycle occurrence in Section~\ref{s:sync} together with the indicated cycle~\(C_0\). Its enlargement~\(A\) is independent of the reduction list, and~\(b'\) may be much smaller than~\(b_+\).

\paragraph{Assigning the times.}
Take the two intervals given by Lemma~\ref{l:span} on~\(C_0\), denoting by~\(f\) the edge assigned the outer interval. If~\(f\) is nonisolated of type~\ref{it:weakD}, we prescribe its removal in~\(A\) as in Section~\ref{s:pins}; Proposition~\ref{p:local}\ref{it:large} then yields \(w_f<N^{2\lambda}\) and~\eqref{eq:prescribedD}. If~\(f\) is isolated of low height, we apply the outer-quantile rule of Section~\ref{s:pins}, retaining~\(J_f\) or prescribing removal as specified there. In all remaining cases we keep the outer interval for~\(f\) assigned by Lemma~\ref{l:span}, while the other designated edge stays in its own interquartile interval. On all edges of~\(A\) with neither prescription we use interquartile intervals (including for omitted times) via Lemma~\ref{l:goodtimes}. Consequently, every isolated cycle edge of height at least \(N^{-\psi/100}\) satisfies \(|t_e-\tau_e|\le C h_e\) by~\eqref{eq:centralspan} and the weight lower bound.

We first settle the exceptional low-height deletion from Section~\ref{s:outer}. For a light prescribed deletion at cycle rank at least~\(2\), the ordinary reduction applies; the following direct argument covers the remaining cases (cycle rank~\(1\) or \(w_f>N^{2\lambda}\)) without using any tree inverse on the omitted edge. Keeping~\(f\) omitted, all retained cycle times may use~\(I^0\). Holding the other times fixed, we restrict the normalized omitted time of~\(f\) so that the span on its fundamental cycle is at least~\(\ellb/16\). This restriction costs at most~\(C L^2\), since relative to any path time at least one of the two located portions of its time law lies at that distance; it may be imposed after integrating out the old time of~\(f\) (retaining existence of the old completion), because~\(f\) sets no anchor and lies on no synchronized path (equivalently, we insert the restricted probability multiplied by~\(C L^2\) prior to the coordinate change in the fixed-size estimate). We may also discard the old position-scale exceptional mass \(\le N^{-d_2}\), which involves a single arbitrary stamp change and a bounded shift in path variation, while the large-size estimate retains the original times.

In dyadic notation, write \(w_f\asymp N^y\) and let~\(N^x\) be the maximum of~\(1\) and all remaining weights (with dyadic endpoint errors of \(O(1/\log N)\) in exponents). In cycle rank~\(1\) we have \(y\ge b'-o(1)\), and the inverse product is \(\lesssim N^{-x-b'}\) since the remaining tree contains at least two edges of~\(C_0\) and all added weights exceed~\(1\). In the case \(w_f>N^{2\lambda}\), we have \(y\ge 2\lambda-O(1/\log N)\) and the inverse product is at most \(C N^{-x+b_++\delta_A}\) by the reduced threshold property. In both cases \(y\le 1/3+o(1)\). If \(x\ge 1-8\lambda\), the local rough estimate on~\(f\) gives \(\app N^{-d_0}\), which suffices with either inverse product (all path edges are present and every hard edge remains measured).

Otherwise \(x<1-8\lambda\), and we use the unforced comparison with error bounded by
\[
 P=R_0 N^{\max(x,y)/2+\tau_*}=o(1),
\]
which includes the omitted impulse and all bridge errors (since either \(n_A=0\) or \(\max(x,y)\ge 2\lambda-O(1/\log N)\)). At true scales \(p,q\) of~\(f\), isolation gives \(q\asymp Q\) and \(p\gtrsim p_f^0\). If \(p\ge P\), the normalized chord time with its position and velocity restrictions is bounded by the comparison test at scales \(p,q\) times \(C L^C N^{-1-y}\) (using \(p\lesssim q\)). If \(p<P\), set \(q'=q+P\): a single hit forces the comparison test at scales \(P,q'\) over a duration of order~\(P/q'\) (preserving at least half the fixed span for a small constant), so the normalized probability is bounded by the integrated test times \(C(Pq')^2\). These are the two cases of Proposition~\ref{p:twolarge} below, now at fixed positive span; integrating the tree and extra test via Lemma~\ref{encounter:cycle} after changing variables costs \(\near 1\) before multiplying by these factors and the inverse weights.

When \(p\ge P\), multiplying by the inverse weights yields \(\near N^{-1-b'}\) in rank~\(1\) and \(\near N^{-1-2\lambda+b_++\delta_A}\) otherwise (using \(x\ge 0\) and \(y\ge 2\lambda-O(1/\log N)\)). When \(p<P\), we must have \(x\ge y\), because
\[
 \frac{R_0 N^{y/2+\tau_*}}{p_f^0}
 \app N^{\tau_*} Q w_f
 \app N^{\tau_*-\psi/100}=o(1).
\]
Hence for \(p<P\), the rank-one cost is \(\near N^{-1-b'+2\tau_*}\) (with \(n_A=0\)), while in the other case \(Q\app N^{-y-\psi/100}\) and \(P\lesssim N^{-4\lambda+\tau_*}\) give \(q'\app N^{-2\lambda}\) and cost \(\near N^{-1-4\lambda+b_++\delta_A+2\tau_*}\). Taking \(d=b_+\) in both branches and choosing the subpower loss smaller than
\[
 \min\{b'-12\tau_*,\ 2\lambda-b_+-\delta_A-12Gb_+-12\tau_*\},
\]
both entries are strictly positive (as \(b'>10^5\tau_*\) and \(12Gb_++\delta_A+20\tau_*<\lambda/10\)), proving~\eqref{encounter:budget} in these exceptional cases.

In all remaining cases, for each chord~\(f\) of~\(D_A\) in~\(A\), denote by~\(C_f\) its fundamental cycle and by~\(D(f)\) the span of the assigned times on~\(C_f\). We claim that there exists \(f\in C_0\setminus D_A\) satisfying
\begin{equation}\label{eq:fundgap}
 D(f)\ge\frac{\Delta(C_0)}{3G},\qquad
 D(f)w_f\ge \frac{N^{-2a'}}{3G}.
\end{equation}
Indeed, the fundamental cycles of the chords in \(C_0\setminus D_A\) sum to~\(C_0\) modulo~\(2\) (as their symmetric difference with~\(C_0\) is even and lies in a tree), and they form a connected graph under edge overlaps (otherwise an overlap component would sum to a nonempty proper even subgraph of~\(C_0\), since each chord appears once). Hence the closed intervals \([\min_{C_f} t,\max_{C_f} t]\) form a connected overlapping cover of \([\min_{C_0} t,\max_{C_0} t]\), so their lengths sum to at least the span of~\(C_0\), which is at least \(\Delta(C_0)/3\). Since \(\#(C_0\setminus D_A)\le d(A)<G\) and \(w_f\ge m(C_0)\), \eqref{eq:fundgap} follows. We sum over~\(f\) and over dyadic bins \(D_1\le D(f)\le 2D_1\) and \(N^M\le\max_A w\le 2N^M\), incurring \(O(L)\) choices per scale by~\eqref{eq:smalltree}.

\begin{proposition}\label{p:twolarge}
On the initial events of Section~\ref{s:plain}, the probability of a cycle occurrence at~\(s\) for which~\(A\) contains no distinguished edge is~\(o(1)\) under either of the following hypotheses:
\begin{enumerate}[label=\textup{(\alph*)}]
 \item\label{it:onecycle} \(A\) has cycle rank one;
 \item\label{it:twoweights} at least two distinct edges of~\(A\) have weights at least~\(N^{\mu_1}\).
\end{enumerate}
\end{proposition}

\begin{proof}
We apply Proposition~\ref{p:seedprob} with \(B_0=1\).

\medskip\noindent\emph{Step 1: Bounding the tree-weight factor~\(\Lambda_A\) and the very large regime.}
We first establish that
\[
 \Lambda_A\le N^{-M}
 \begin{cases}
  N^{-b'} & \text{in~\ref{it:onecycle}},\\
  N^{-\mu_1+\delta_A} & \text{in~\ref{it:twoweights} of rank at least two}.
 \end{cases}
\]
Under hypothesis~\ref{it:twoweights} of rank at least~\(2\), this follows immediately from Section~\ref{s:specified}\ref{it:thresholdtree}. Under hypothesis~\ref{it:onecycle} (cycle rank~\(1\)), the test is of type~\ref{it:syncsingle} with only bridge additions above~\(N^{\eta_0}\). If no removal was prescribed, we delete a least-weight cycle edge; if a removal was prescribed, the rank-one low-height deletion has already been handled above, so the prescribed edge is nonisolated and therefore admits an incident edge of weight exceeding~\(N^{3/10}\) (otherwise~\eqref{passage:eq:both} gives \(o(N^{-1/3})\) and forces isolation), which lies in~\(A\) by rule~\ref{it:growone}, whereas the removed weight is at most~\(N^{2\lambda}\). In either case~\(D_A\) retains both a maximum-weight edge and another edge of weight at least~\(N^{b'}\), with all tree weights at least~\(1\), giving \(\Lambda_A\le N^{-M-b'}\).

When \(M\ge 1-3\tau_*\), we bypass Lemma~\ref{encounter:cycle} altogether: the tree-weight bound just established already gives
\begin{equation*}
 \Lambda_A\le N^{-1+3\tau_*-b'}
 \qquad\text{or}\qquad
 \Lambda_A\le N^{-1+3\tau_*-\mu_1+\delta_A},
\end{equation*}
respectively. In the first case \(n_A=0\) and \(b'\ge b_{\min}>10^5\tau_*\); in the second, \(n_A\le G\) and \(\delta_A+12dG+13\tau_*<\mu_1\) by Section~\ref{s:specified}. Both therefore satisfy~\eqref{eq:targetcost} using only bounded root volume, bounded pin masses on the fixed-size tree, and omitted probabilities bounded by~\(1\) (if the maximum lies at a dyadic endpoint, the same check applies to the chosen dyadic lower bound).

\medskip\noindent\emph{Step 2: Position tolerance for the closing chord~\(f\).}
Assume hereafter that \(M<1-3\tau_*\), and set \(P=\min(1,R_0 N^{M/2+\tau_*})\). By rule~\ref{it:growone} and \(2\gamma<\tau_*\), the smooth comparison of Section~\ref{s:velocity} has error \(O(P)\) (restored bridges arise only in~\ref{it:twoweights} of rank at least~\(2\), where \(2N^M\ge\max_A w\ge N^{\mu_1}\) gives \(M\ge\mu_1/2\) for large~\(N\), and hence \(P_0=o(P)\)). For the chord~\(f\) of~\eqref{eq:fundgap}, we claim that the relative position error satisfies
\begin{equation}\label{eq:closespread}
 |\Delta y_f(t_f)|\le Cp',\qquad p'=D_1 P .
\end{equation}
Indeed, summing along the tree path of~\(C_f\) integrates each velocity error \(O(P)\) over an interval of length at most~\(2D_1\) (including negative times), and every relative position is exact at its pin except on restored bridges. If the path traverses a restored bridge, Proposition~\ref{p:reduce}\ref{it:unsync} implies \(w_f\le N^{2\lambda}\), so~\eqref{eq:fundgap} yields \(D_1\gtrsim N^{-2\lambda-2a'}\). Since \(P\ge R_0 N^{\mu_1/4}\) in that case and \(3d+2\lambda+2a'<\mu_1/4\) by~\eqref{eq:morepowers}, the bridge error satisfies \(O(P_0)=o(D_1 P)\), proving~\eqref{eq:closespread}.

\medskip\noindent\emph{Step 3: Integrating the chord probability.}
Because \(D_1\le D(f)\le T+\bar T\le 2\), the lower span parameter satisfies \(D_1/2\le 1\) (with upper ratio~\(6\) for \([D_1/2,3D_1]\)), and \(p'=D_1 P\le 2P\le 2q'\) satisfies the scale ratio \(p'\le C q'\) of Lemma~\ref{l:lag}. Retaining only \(\dd\omega_f/w_f\) among the omitted probabilities and localizing its true scales to \(p,q\) as in~\eqref{eq:markdensity}, set \(q'=q+P\) and let~\(\mathcal J_f\) integrate the comparison test of Lemma~\ref{l:lag} at scales \(\max(p,p')\) and~\(q'\) over \([-\bar T,T]\) with span in \([D_1/2,3D_1]\) (with enlarged test constants). We claim that
\begin{equation}\label{eq:spreadone}
 \int_{\text{admissible}}\frac{\dd\omega_f}{w_f}
 \le C_T L^C\mathcal J_f
 \left[N^{-1+2a'}D_1\,\frac{q'}{q}+(p'q')^2\right].
\end{equation}
\begin{itemize}
 \item \emph{Case 1: \(p\ge p'\).} Combining~\eqref{eq:markdensity}, \eqref{eq:closespread}, and the bound \(w_f^{-1}\le 6G N^{2a'}D_1\) from~\eqref{eq:fundgap} gives
 \[
  \frac{\dd\omega_f}{w_f\,\dd t_f}
  \le \frac{C_T L^C}{N w_f p^3 q}
  \le C_T L^C N^{-1+2a'}D_1\,\frac{q'}{q}\cdot\frac{1}{p^3 q'},
 \]
 which yields the first term of~\eqref{eq:spreadone}.
 \item \emph{Case 2: \(p<p'\).} By smooth flow stability, a single hit forces the enlarged comparison test to hold on a one-sided time interval of length \(c p'/q'\). Since \(p'/q'\le D_1\le T+\bar T\), taking \(c\le 1/4\) ensures that this interval lies inside \([-\bar T,T]\) on at least one side of~\(t_f\) while preserving the enlarged span \([D_1/2,3D_1]\). Hence \(\mathcal J_f\gtrsim (p'/q')(p'^3 q')^{-1}=(p'q')^{-2}\), so the probability (at most~\(1\)) is bounded by \(C(p'q')^2\mathcal J_f\), giving the second term of~\eqref{eq:spreadone}.
\end{itemize}

\medskip\noindent\emph{Step 4: Passing to comparison phases and applying Lemma~\ref{encounter:cycle}.}
The majorant~\eqref{eq:spreadone} is uniform over bridge representatives. At fixed times, change variables from the root and tree pins to initial comparison phases (unit absolute Jacobian by tree order and Liouville volume preservation). By~\eqref{eq:markdensity} and~\eqref{eq:bridgealternative}, each tree density is bounded by \(C_T L^C W_i(t_i)\) (the bridge powers having already been extracted in~\eqref{eq:vol}). Pruning leaves off~\(C_f\) via~\eqref{eq:Wone}, retaining the enlarged preimage restrictions on the cycle, and integrating its times via Lemma~\ref{encounter:cycle} at cost \(\near 1/D_1\), we use \(q'/q=1+P/q\lesssim 1+N^{1/3}P\) and \((p'q')^2/D_1\lesssim D_1 P^2\) to bound the majorant~\(\bar F_A^\circ\) from~\eqref{eq:spreadone} (prior to multiplying by~\(\Lambda_A\)) by
\begin{equation}\label{eq:spreadtwo}
 \int_{\text{admissible}} \bar F_A^\circ\,\dd z\prod_{e\in D_A}\dd\nu_e
 \near N^{-1+2a'}(1+N^{1/3}P)+D_1 P^2
 \lesssim N^{-1+M+2a'+2\tau_*}.
\end{equation}

\medskip\noindent\emph{Step 5: Exponent bookkeeping and conclusion.}
Multiplying~\eqref{eq:spreadtwo} by~\(\Lambda_A\) from Step~1 gives
\[
 \int \bar F_A\,\dd z\prod_{e\in D_A}\dd\nu_e
 \near
 \begin{cases}
  N^{-1-b'+2a'+2\tau_*}, & \text{in~\ref{it:onecycle} (\(n_A=0\))},\\
  N^{-1-\mu_1+\delta_A+2a'+2\tau_*}, & \text{in~\ref{it:twoweights}}.
 \end{cases}
\]
Because \(2a'+12\tau_*<b'\) in rank~\(1\) and \(\delta_A+2a'+12\tau_*+12dG<\mu_1\) in rank at least~\(2\), choosing the subpower loss in~\(\near\) smaller than both strict margins verifies~\eqref{eq:targetcost} and completes the proof.
\end{proof}

\subsection{A single unmarked pair as anchor}\label{s:pairanchor}\label{encounter:paircomp}

Throughout this subsection the specified subgraph~\(A\) contains no mark. Assume that an edge~\(h\) of~\(A\) satisfies \(w_h\ge N^{\mu_0}\) while every other weight in~\(A\) is at most~\(N^{\mu_1}\); by rule~\ref{it:growone}, the latter bound extends to all other edges incident to~\(A\). Since \(\mu_0>\mu_1>2\lambda\) by~\eqref{eq:mus}--\eqref{eq:morepowers}, the edge~\(h\) is isolated (Proposition~\ref{p:local}\ref{it:large}), lies in~\(D_A\) (Section~\ref{s:specified}\ref{it:thresholdtree}), and belongs to the forest (as restored bridges have weight at most~\(N^{b_+}\)). When \(\hh_h\ge N^{-\psi/100}\), we require \(|t_h-\tau_h|\le C h_h\) as in Section~\ref{s:spread} or via Lemma~\ref{l:goodtimes}; at lower heights any pin suffices. Localize \(Q/2<q_h^0\le Q\) and set
\[
 B_1=R_0 N^{2\mu_1},\qquad B_2=R_0 N^{4\mu_1}.
\]

\paragraph{Comparison trajectories.}
We evolve the two endpoints of~\(h\) under their mutual repulsive force from~\eqref{eq:physical} together with the smooth field~\(E\) acting on each particle, omitting all other interactions and continuing freely to negative times as before. At the initialization time \((t_h)_+\), we prescribe the measured relative phase (undoing the negative-time shear when necessary) and take the absolute phase of the first endpoint within~\(B_1\) of its true phase. Starting from this comparison pair on~\(h\), we propagate outward along the two connected components of \(D_A\setminus\{h\}\) by applying the relative pin translations (reversing signs as required) and evolving each further vertex under~\(E\) alone. Because~\(A\) contains no other distinguished edge, all remaining pins obey either the ordinary or the restored-bridge measurement convention.

\begin{lemma}\label{l:anchoraccurate}
On \([-\bar T,s]\), the phase errors of these comparison trajectories relative to the true histories on~\(A\) are bounded by~\(C B_1\), which is strictly smaller than~\(B_2\) for sufficiently large~\(N\). Moreover, the comparison paths remain uniformly bounded in phase on \([-\bar T,T]\).
\end{lemma}

\begin{proof}
\emph{Step 1: Acceleration remainders and uniform phase bounds for the pair~\(h\).}
Once~\(E\) and the mutual interaction on~\(h\) are retained, every true acceleration remainder on~\(A\) has primitive at most \(R_0 N^{\mu_1}\) by~\eqref{eq:remainder}, \eqref{eq:trace}, and~\eqref{eq:morepowers}.

At the nonnegative initialization time \((t_h)_+\), velocities are bounded and the relative phase coincides with the true one (after undoing any shear), so the potential energy is bounded by~\eqref{eq:truebounds}. On \([0,T]\), smoothly regularize the repulsive force below a cutoff radius \(\rho_N>0\). Prior to reaching radius~\(\rho_N\) in either time direction from \((t_h)_+\), the two-body energy
\[
 \mathcal H=\tfrac{1}{2}(|V_1|^2+|V_2|^2)+\frac{1}{N|X_1-X_2|}
\]
satisfies \(|\dot{\mathcal H}|=|V_1\cdot E(t,X_1)+V_2\cdot E(t,X_2)|\le C(1+\mathcal H)\). Gronwall's inequality gives a cutoff-independent bound on~\(\mathcal H\) and hence a lower bound \(c'/N\) on the separation; taking \(\rho_N<c'/N\) rules out first exit, and integration yields uniform position bounds. On \([-\bar T,0)\) we continue by free shear only, so velocities stay constant and positions remain bounded (with no potential-energy or separation claim there).

\medskip\noindent\emph{Step 2: Error bounds on the anchor pair~\(h\).}
Starting from the initialization time \(a=(t_h)_+\), work on any subinterval around~\(a\) inside \([0,s]\) on which the relative position error on~\(h\) stays at most \(r_h/2\). Subtracting the initial common position shift first leaves the mutual force unchanged and adds only \(O(B_1)\) to the smooth-field primitive.

Apply~\eqref{eq:firstmoment} with \(E_0\lesssim B_1\) and \(b=C(1+1/(Nr_h^3))\). If \(\hh_h\ge N^{-\psi/100}\), the mass moment at the central pin is bounded by~\eqref{encounter:mnew} and~\eqref{encounter:unmarked}; the latter also gives
\begin{equation}\label{encounter:offstrong}
 r_h(t)\gtrsim \ra\sqrt{\hh_h/N^{\xtr}}
 \eqapp R_0\sqrt{w_h/N^{\xtr}}\gg B_1
 \qquad (|t-\tau_h|>\ellb),
\end{equation}
using the first inequality with a possible logarithmic loss at the weight substitution, while on the main interval~\eqref{pass:profile} applies. If \(\hh_h<N^{-\psi/100}\), the mass moment at any pin suffices and \(r_h(t)\ge\ra/\sqrt{\hh_h}\eqapp R_0\sqrt{w_h}/\hh_h\gg B_1\) everywhere. Throughout the bootstrap, the relative position error \(O(B_1|t-(t_h)_+|)\) therefore remains strictly below half the true separation; integrating the force difference against the bounded moment then yields a phase error of \(O(B_1)\) on~\(h\), closing the bootstrap.

\medskip\noindent\emph{Step 3: Propagation along \(D_A\setminus\{h\}\).}
Propagating outward along the bounded tree \(D_A\setminus\{h\}\) adds \(O(R_0 N^{\mu_1}+P_0)=O(B_1)\) per edge and preserves uniform phase bounds. Since \(C B_1\le C N^{3\nu_1}B_1=o(R_0 N^{3\mu_1})=o(B_2)\) (as needed in Lemma~\ref{l:twoint}), all errors remain strictly below~\(B_2\) for large~\(N\).
\end{proof}

\paragraph{Replacing the integration variables.}

\begin{lemma}\label{l:anchorvolume}
Suppose that a nonnegative factor to be estimated in~\eqref{eq:localmajor} is bounded above by a nonnegative Borel function of the comparison pair and the remaining pins, for every initialization above associated with a true history (the function may also depend on~\(t_h\) and on the relative pin of~\(h\)). Assume further that its integral over the remaining pins against the measures~\(\nu_e\), restricted to configurations admitting a witnessing history, is bounded by~\(J\) uniformly in the comparison initialization, \(t_h\), and any retained pin of~\(h\). Then for this factor there exists a majorant~\(\bar F_A\) whose integral in~\eqref{eq:localcost} satisfies
\begin{equation}\label{eq:anchorpayment}
 \int \bar F_A\,\dd z\prod_{e\in D_A}\dd\nu_e
 \preceq Q^2 J,
\end{equation}
under the compact restriction convention of Section~\ref{s:vol}.
\end{lemma}

\begin{proof}
\emph{Step 1: Majorization via initialization balls.}
Let~\(x\) denote the old root together with the internal tree variables, and let~\(\pi x\) omit only the old root. Set \(m=6\), let \(y\in\R^6\), and denote by \(c(h')\) the true first-endpoint phase at \((t_h)_+\) in a compatible history~\(h'\). Writing \(G(y,\pi x)\) for the stated upper bound, define
\[
 \Gamma=\{(x,y):\exists\,h'\text{ compatible with }x,\ |y-c(h')|\le B_1\},\qquad
 \bar F_A(x)=\frac{\int\ind_\Gamma(x,y)G(y,\pi x)\dd y}{|B_m(0,B_1)|}.
\]
Because the centre is recorded as a coordinate prior to compact restriction, \(\Gamma\) is compact by projection and the integral is Borel. For every admissible history, its entire \(B_1\)-ball lies in the section and the integrand there dominates its factor; nonnegativity then gives simultaneous domination (dividing by the volume of a single ball, not of the union). We apply Tonelli's theorem at fixed \((y,\pi x)\), noting that the bound~\(J\) holds over the union admitting any witness with these fixed initialization and retained pair data.

\medskip\noindent\emph{Step 2: Volume comparison for the old variables.}
Hold the new initialization variables and the remaining pins fixed, and invoke Lemma~\ref{l:anchoraccurate} to locate the old root. It lies inside a \(CB_1\)-ball around its comparison value, so the six-dimensional volume ratio is \((CB_1/B_1)^6=C^6\). The new absolute phase ranges over a bounded set, while integrating the retained pin of~\(h\) together with~\(t_h\) contributes \(\preceq Q^2\) by~\eqref{eq:roughdensity} and \(|u_h|\lesssim Q\).

\medskip\noindent\emph{Step 3: Conclusion.}
Integrating out the remaining pins via the uniform bound~\(J\) and applying Fubini's theorem yields~\eqref{eq:anchorpayment}.
\end{proof}

\subsection{A further encounter with the large pair fixed}\label{s:onechord}

For an additional chord we first hold the two absolute trajectories of the comparison pair fixed; the resulting bound is uniform in those trajectories.

\begin{lemma}\label{l:onechord}
Under the hypotheses of Section~\ref{s:pairanchor}, suppose that~\(A\) contains a chord of~\(D_A\) of weight at least~\(N^{-\alpha_0}\), and that every edge on its tree path other than~\(h\) likewise has weight at least~\(N^{-\alpha_0}\) and satisfies~\eqref{eq:pointscale}. Then in Lemma~\ref{l:anchorvolume}, the integral~\(J\) of the indicator of admitting configurations satisfies \(J\preceq N^{-\eta/1000}\). The same conclusion holds for the fixed marked pair of Section~\ref{encounter:markA} and for the low-weight comparison of Section~\ref{encounter:cyclic}. In all three applications we retain the witnessing histories throughout the projection: the two fixed paths are independent of all ordinary pin variables, have bounded speed and velocity variation, and admit comparison errors \(o(\pz)\) and \(o(Q\delta)\) with \(\delta=N^{-1/100}\); moreover, on a longest admitting prefix their time spent at distance at most \(CQ\delta\) is \(O(\delta)\) (which follows for the isolated pairs used here from~\eqref{pass:profile} on the finitely many cells, with tolerance enlarged by the comparison error).

For the single-ordinary-pin estimate below, the parent and opposite paths must be fixed independently of that pin's time and velocity, retaining the initial-phase restrictions of Section~\ref{s:preimage} on the unforced child, the fine test of Section~\ref{launch:stops} on the true parent, and the comparison errors on each admitting prefix, with the opposite path on a longest admitting prefix admitting a continuation in \(\good(\pp,D)\). These properties hold for all three comparisons specified above.
\end{lemma}

\begin{proof}
Hold the initialized comparison pair fixed and integrate only over the ordinary pins (performing first the twelve-dimensional substitution of Section~\ref{encounter:markA} whenever a dependent block anchor is present). In all three settings the comparison errors are \(O(R_0 N^{8\mu_1})\) or \(O(R_0 N^{2\mu_0})\), and in particular \(o(\pz)\) with \(\pz=N^{-4992/10000}\). The fixed paths are smooth unforced flights, flights with a prescribed force, or two-body comparisons under~\(E\) from Section~\ref{s:pairanchor}; each has uniformly bounded velocity variation on the relevant prefix (for a repulsive two-body pair with bounded position, velocity, and external acceleration, the radial inequality
\[
 r''\ge 2/(Nr^2)-C
\]
bounds the total impulse by the endpoint radial speeds and interval length, with bounded velocities from the two-body energy bound or termination at the longest prefix; prescribed-force paths have bounded variation directly from their impulse bound).

With the comparison pair on~\(h\) fixed, \eqref{eq:outreach} provides a chord encounter at some time \(t\in[0,s]\) satisfying
\begin{equation}\label{eq:closeb}
 r(t)q(t)\le R_0 N^{\alpha_0},\qquad
 r(t)\le N^{-1/5}.
\end{equation}
Call the tree edges on the chord's fundamental cycle other than~\(h\) \emph{ordinary}; by simplicity of~\(A\), at least one ordinary edge exists. Set
\[
 \delta=N^{-1/100},\qquad u_*=N^{-\ud},\qquad p_*=N^{-48/100}.
\]

\medskip\noindent\emph{Step 1: Excising near-coincident times and small velocities.}
Discard configurations in which two ordinary pin times satisfy \(|t_j-t_{j'}|\le\delta\), any ordinary pin time lies within~\(\delta\) of~\(0\) or \((t_h)_+\), or any ordinary pin velocity obeys \(|u_j|\le u_*\). By~\eqref{eq:roughdensity}, this exceptional contribution satisfies
\[
 J_{\mathrm{exc}}\preceq \delta+u_*^2.
\]
On the remaining set, every ordinary pin satisfies \(\widehat q_j\gtrsim |u_j|>u_*\) and \(P_0=o(p_*)\), so~\eqref{eq:pointscale} yields
\[
 \widehat r_j(t_j)
 \le \frac{N^{-1/2+d_2}}{w_j^{1/2}\widehat q_j}
 \lesssim N^{-1/2+d_2+\alpha_0/2}u_*^{-1}\ll p_*.
\]
In particular, every ordinary pin time is strictly positive: \(t_j\) lies in the support \([-b_0,s]\) of~\(\omega_j\), whereas a negative pin time would obey \(|t_j|\le b_0\lesssim \widehat r_j/\widehat q_j=o(\delta)\).

\medskip\noindent\emph{Step 2: Two or more ordinary pins.}
When at least two ordinary pins lie on the chord path, root at the fixed pair; if~\(h\) does not lie on the chord path, orient from the path vertex nearest this root, while if~\(h\) lies on the path, take the two branches emerging from its two members (so only these two fixed member trajectories need be distinguished). A branch with at least two ordinary pins is bounded by the two-translation argument at tolerance \(O(N^{-1/5})\) (using \(r(t)\le N^{-1/5}\) from~\eqref{eq:closeb}), while two branches of length~\(1\) are bounded by~\eqref{launch:fork} at that tolerance, with negative times estimated as in Section~\ref{launch:short}. Both regimes yield more than the required saving.

\medskip\noindent\emph{Step 3: A single ordinary pin.}
When only one ordinary pin~\(j\) is present, the fundamental cycle is a triangle sharing one side with the fixed pair. After the exclusions of Step~1, the pointwise scale bound gives
\begin{equation}\label{launch:pinrad}
 |x_j|\app N^{-1/2+d_2+\alpha_0/2+\ud}+P_0=o(\pz).
\end{equation}
At the chord encounter time~\(t\) of~\eqref{eq:closeb}, if the relative velocity is at most~\(N^{-10\ud}\), then the unforced child and the fixed opposite member must match in full phase to within \(C N^{-10\ud}\) at some time. At fixed pin time~\(t_j\), the curve obtained by transporting the opposite member backward to~\(t_j\) under the unforced flow has bounded length (by its bounded position and velocity variation); covering it by \(O(N^{10\ud})\) balls of radius \(C N^{-10\ud}\) and applying \(\int_{B(z,r)}\dd u/|u|\lesssim r^2\) gives a cost \(\app N^{-10\ud}\). For higher relative velocities, \eqref{eq:closeb} forces the chord separation to be at most \(R_0 N^{\alpha_0+10\ud}=o(\pz)\).

In this higher-velocity regime, consider first long lags \(|t-t_j|\ge d\), where~\(d\) is the fixed lower lag of Section~\ref{launch:stops}. Write \(a=t_j\), denote the comparison parent position and velocity by \(Y_{\rm p},V_{\rm p}\), and denote the opposite member's position by~\(Z\). Hold the fixed pair and all other pins fixed (having applied the twelve-dimensional change of Section~\ref{encounter:markA} first for any dependent block anchor). At fixed spatial translation in~\eqref{eq:roughdensity}, take the longest prefix over the joint set of admissible \((a,u_j)\) and completions; empty sections contribute zero, and compact restriction (Section~\ref{s:specified}) produces a maximizing witness whose target curve (unforced, prescribed-force, or interacting) admits the continuation required by Section~\ref{exception:application} (using the force-tail bounds or the finite decomposition of an interacting path together with bounded velocity variation).

For each contributing launch, set \(v=V_{\rm p}(a)+u_j\). Shifting the child's launch position to \(Y_{\rm p}(a)\) costs \(o(\pz)\) by~\eqref{launch:pinrad} and smooth stability, while keeping its unforced preimage in~\(\Uin\) by the time-zero comparison and the gap from~\(K_N\); this gives a hit within \(o(\pp)\) from \(Y_{\rm p}(a)\) against the single target~\(Z\). Since the maximizing witness has a true parent within \(o(\pp)\) of~\(Y_{\rm p}\) throughout its prefix, shifting the launch once more to that true parent keeps the preimage in~\(\Umid\) and the hit within~\(\pp\) (an inclusion valid for every shorter completion, whose observation time lies on its own prefix). The fine stopping test of the witness therefore bounds the joint integral in \((a,v)\) by~\(N^{-g_0'}\) (equivalently, take increasing prefix lengths approaching the supremum and use continuity of the restricted integral in its upper limit). Because the shift from~\(u_j\) to~\(v\) has unit Jacobian at fixed~\(a\) and the spatial measure has unit mass, restoring the velocity density and the excised small-velocity ball via~\eqref{launch:vel} yields a cost of at most
\[
 C L^C\bigl(N^{-2\ud}+N^{\ud-g_0'}\bigr)
 \lesssim N^{-\eta/1000},
\]
with the launch time kept integrated throughout.

For short lags \(|t-t_j|<d\), we work on the same maximal prefix with the pair fixed. Among positive ordinary pin times~\(t_j\), discard those at which the fixed pair has separation at most \(C Q\delta\) (where~\(Q\) is the speed scale of~\(h\) in its fixed dyadic bin); by the cell profiles of the maximizing witness and the \(o(Q\delta)\) comparison error, this costs \(\app\delta\) under the product upper density. On all remaining admitting histories we have \(r_h(t_j)\gtrsim Q\delta\). We apply~\eqref{eq:hitcost} down to lag~\(\delta_1^2\) with \(\delta_1=N^{-1/100}\) (using the snapshot restriction just proved with \(\delta_1=\delta\) and velocity cutoff~\(N^{-\ud}\) on the clustered triangle; in the unforced low-weight case the two fixed comparison phases maintain a gap \(\gtrsim Q\) throughout, giving the same time bound via bounded relative acceleration \(O(Q)\)). On the remaining clustered portion,
\[
 Q\delta_1\lesssim r_h(t_j)\lesssim N^{-48/100}+|t-t_j|,
\]
since the higher-velocity chord radius is \(o(\pz)\) and~\eqref{launch:pinrad} is smaller still. Because \(Q\gtrsim N^{-1/3}\), this forces \(|t-t_j|\gtrsim N^{-1/3}\delta_1\), where the local hitting-time estimate~\eqref{eq:hitcost} at tolerance \(O(N^{-48/100})\) applies and yields more than the required saving \(\app N^{-\eta/1000}\). This completes the proof.
\end{proof}

\begin{proposition}\label{p:nearanglecycle}
For an unmarked specification, the probability of a cycle occurrence at the common stopping time~\(s\) for which some edge~\(h\) of~\(A\) satisfies \(w_h\ge N^{\mu_0}\) and \(\theta_h\ge N^{-2\iota}\) is~\(o(1)\).
\end{proposition}

\begin{proof}
Adopt the time assignment of Section~\ref{s:spread} with \(B_0=1\). If another edge of~\(A\) has weight at least~\(N^{\mu_1}\), the result follows from Proposition~\ref{p:twolarge}. Otherwise, since \(a'<\alpha\) and \(4\alpha<\alpha_0\) by~\eqref{eq:morepowers}, every cycle and enlargement edge is present. On the fixed dyadic scale, replace~\(w_h^{-1}\) \emph{before} taking the majorant by the reciprocal of the deterministic lower bound \(W_*=c N^{1-4\iota}Q^2/L\) supplied by~\eqref{encounter:physical} and the angle threshold. Lemmas~\ref{l:anchorvolume} and~\ref{l:onechord} then give
\[
 \int \bar F_A\,\dd z\prod_{e\in D_A}\dd\nu_e
 \preceq N^{\delta_A-\eta/1000}\,\frac{Q^2}{W_*}
 \lesssim L N^{-1+\delta_A+4\iota-\eta/1000},
\]
which satisfies~\eqref{eq:targetcost} by~\eqref{cut:constants}.
\end{proof}

\subsection{The interval test}\label{s:localinterval}

We next rule out the local interval test~\eqref{eq:Itestloc}. Depending on whether the enlarged graph~\(A\) is a tree or contains a cycle, the proof splits into two mechanisms: for trees we exploit the concentration of the charge \(D_f(U)\) within a short time window of width~\(H_\nu\), whereas for cyclic graphs we apply the anchor-pair saving of Lemmas~\ref{l:anchorvolume} and~\ref{l:onechord} with \(h=e\).

\begin{proposition}\label{p:interval}
On the initial events of Section~\ref{s:plain}, the probability that~\eqref{eq:Itestloc} occurs at time~\(s\) is~\(o(1)\).
\end{proposition}

\begin{proof}
\emph{Step 1: Setup and charge localization.}
Fix the listed~\(\nu\) of the occurrence independently of the forest list, and set \(\chi=\nu/1000\). By Proposition~\ref{p:local}, \(e\) is isolated with \(h_e\le N^{-3\nu+3\chi}\). Combining~\eqref{encounter:physical} with the absence of strict~\eqref{eq:Ptestloc} gives
\begin{equation}\label{eq:intervalweight}
 w_e\ge N^{1-4\chi}(q_e^0)^2,\qquad
 \theta_e\ge N^{-3\chi},\qquad w_f\le N^{\lambda_*}\quad(f\sim e).
\end{equation}

Because the witnessing interval has length at most~\(H_\nu\) and meets the \(H_\nu/10\)-window around~\(\tau_e\), the charges
\begin{equation}\label{eq:intervalcharge}
 B_0=N^{10\chi}D_f(U),\qquad
 U=\{|t-\tau_e|\le 2H_\nu\},
\end{equation}
sum to at least~\(1\) over \(f\sim e\). Take \(\{e,f\}\) as the seed without prescribed removal. Since \(w_e>N^{3/10}\) and adjacent weights are small, \(e\) lies in the forest. For unmarked specifications we impose \(t_e\in I_e^0\), while in the marked tree case of Section~\ref{encounter:markA} we instead take the central physical time of~\eqref{encounter:switch} (including when~\(e\) is a block); in both cases \(|t_e-\tau_e|\lesssim h_e=o(H_\nu)\). Impose ordinary admissibility including~\eqref{eq:pointscale} elsewhere and localize \(Q/2<q_e^0\le Q\) (all other marked cases were already handled in Section~\ref{encounter:markA}).

\medskip\noindent\emph{Case 1: \(A\) is a tree.}
Since~\(A\) is a tree, no internal rule~\ref{it:unord} lock occurs, so we may root~\(A\) at an endpoint of~\(e\) at time \((t_e)_+\) even if~\(e\) is a paired edge, obtaining its true relative pin up to shear. On an unmarked edge, the ordinary pin restricted to \(|u_e|\le CQ\) costs \(\preceq Q^2\), so~\(w_e^{-1}\) and~\eqref{eq:intervalweight} give \(\preceq N^{-1+4\chi}\); on a mark, \eqref{encounter:switch} has total mass (including the graph inverse) \(\app Q^3/\hh_e\app Q^2/w_e\), yielding the same bound. Moreover, \(n_A=0\), every added weight exceeds~\(1\) by rule~\ref{it:growone}, and~\(f\) is not distinguished (hence nonpaired) by~\eqref{eq:intervalweight}.

We claim that integrating \(D_f(U)/w_f\) together with the pin on~\(f\) contributes \(\preceq H_\nu\). We consider two subcases according to the size of~\(D_f^*\).

\medskip\noindent\emph{Subcase 1a: Small \(D_f^*\le N^{-\psi/200}\).}
Before invoking Proposition~\ref{p:vol}, integrate out the original assigned time on~\(f\) against its total graph mass~\(\wt_f\), cancelling~\(\wt_f^{-1}\) prior to inserting the physical charge~\(\dd D_f\). Because \(f\neq e\) is nonpaired, taking the integration time inside \(D_f(U)\) as the new assigned time~\(t_f\) (with \(|t_f-t_e|\le 3H_\nu\)) leaves the root anchor \((t_e)_+\) unchanged. Specifically, in the unclipped fixed-size integral we bound the old restricted \(t_f\)-integration by its full mass while retaining existence of the old completion in the joint projection, and only then substitute the new variable (dropping old restrictions not needed for the measurement bound); in the large-size estimate we keep the original times and the clipped factor, as in Proposition~\ref{p:seedprob}.

To justify this replacement, note that the path variation bound increases by at most~\(2T\), and no path of Proposition~\ref{p:reduce}\ref{it:unsync} crosses~\(f\) (the exterior component containing the collapsed graph~\(A\) is resolved by the first two rules, and~\(A\) is a tree). The variation at the end of Section~\ref{s:vol} therefore applies, defining anchors of other blocks via this new time whenever it enters their definition. The exterior bounds persist because short exterior paths avoid~\(A\) while long ones do not require~\eqref{eq:pointscale} inside~\(A\). Since all rule choices and witnessing stamps are independent of~\(t_f\), combining \(\dd D_f\le A_0 L\,\dd\omega_f\) with~\eqref{eq:roughdensity} gives a cost \(\preceq H_\nu\) for~\(f\) (and because~\(D_f\) integrates over positive times only, no endpoint boundary mass is needed).

\medskip\noindent\emph{Subcase 1b: Large \(D_f^*>N^{-\psi/200}\).}
Here we retain the original assigned time~\(t_f\) and claim that
\begin{equation*}
 \frac{D_f(U)}{w_f}\le A_0 L\ind_{\{|t_f-t_e|\le 5H_\nu\}}+H_\nu .
\end{equation*}
Only the separated regime \(|t_f-t_e|>5H_\nu\) requires proof:
\begin{itemize}
 \item If~\(f\) is isolated, then \(A_0 L\le N^{\psi/200}\) gives \(w_f\ge D_f^*/(A_0 L)\ge N^{-\psi/100}\ge N^{-1/10}\). Combining this with \(q_f^0\le 1\), \eqref{encounter:physical}, and~\eqref{eq:intervalweight} yields \(q_f^0\ge N^{-\lambda_*-\psi/100}\) and \(h_f\le N^{-2/5}\), since \(D_f^*\lesssim L w_f q_f^0\) and the minimum distance~\(p\) obeys \(p q_f^0\preceq (N w_f)^{-1/2}\). By Section~\ref{s:pins}\ref{it:centretime} (with \(d_2\le\nu\) from~\eqref{eq:morepowers}), \(|t_f-\tau_f|\le N^{d_2}h_f=o(H_\nu)\). Applying~\eqref{pass:profile} on the main interval and~\eqref{encounter:cellmass} off it yields
 \[
  \frac{D_f(U)}{w_f}\lesssim L^C\Bigl(\frac{h_f}{H_\nu}\Bigr)^2+\frac{\ssw_f}{w_f}=o(H_\nu),
 \]
 where~\(f\) is unmarked even when~\(e\) is marked, so~\eqref{encounter:unmarked} and \(v_0/20=\psi/40\) imply \(\ssw_f/w_f\le N^{-3\psi/200}=o(H_\nu)\).
 \item If~\(f\) is nonisolated, then Proposition~\ref{p:local}\ref{it:large} places~\(f\) in type~\ref{it:recent}. Its window of radius \(\Delta_0=o(H_\nu)\) contains~\(t_f\) and is disjoint from~\(U\), giving
 \[
  \frac{D_f(U)}{w_f}\le A_0 L N^{-1/1000+a}\le H_\nu .
 \]
\end{itemize}
This proves the claim.

In both subcases, \eqref{eq:roughdensity} bounds the \(t_f\)-integral by \(\preceq H_\nu\). Multiplying by~\(N^{10\chi}\) from~\eqref{eq:intervalcharge} and the remaining pin masses yields a total cost \(\preceq N^{-1+14\chi-\nu}\), which satisfies~\eqref{eq:targetcost}.

\medskip\noindent\emph{Case 2: \(A\) is cyclic and unmarked.}
Bounding \(D_f(U)\le A_0 L w_f\) cancels~\(w_f^{-1}\) if \(f\in D_A\), while otherwise \(w_f\le N^{\lambda_*}\) by~\eqref{eq:intervalweight}; in both cases,
\[
 B_0\Lambda_A\mathcal R_{\rm w}(D_A;u)\preceq N^{10\chi+\lambda_*+\delta_A}w_e^{-1}.
\]
We split into two subcases:
\begin{itemize}
 \item \emph{Subcase 2a: \(f\) lies on a cycle with \(w_f<N^{-\alpha_0}\), or another edge besides~\(e\) has weight at least~\(N^{\mu_1}\).}
 If \(f\) lies on a cycle with \(w_f<N^{-\alpha_0}\), then~\(f\) belongs to the cyclic core of~\(A\) with \(\wt_f\le\max(w_f,N^{-\xi(Q_f)})<N^{-a_j}\) by~\eqref{encounter:boost} and \(a_j<\min(\alpha_0,4\alpha)\) (and \(D_f^*\le A_0 L w_f\le N^{-a/2}\)), so we may omit~\(f\) first internally via rule~\ref{it:unweak} (valid since \(a_j<\alpha_0\) by~\eqref{eq:morepowers} and~\(f\) is unpaired), replacing~\(N^{\lambda_*}\) by~\(N^{-\alpha_0}\). If instead another edge besides~\(e\) reaches~\(N^{\mu_1}\), Section~\ref{s:specified}\ref{it:thresholdtree} supplies a factor~\(N^{-\mu_1}\) on a tree edge distinct from \(e,f\) (as \(w_f\le N^{\lambda_*}<N^{\mu_1}\) by~\eqref{eq:morepowers}). Either gain suffices: the pin on~\(e\) contributes \(\preceq Q^2\) by~\eqref{eq:roughdensity}, so~\eqref{eq:intervalweight} gives
 \[
  \int \bar F_A\,\dd z\prod_{e\in D_A}\dd\nu_e
  \preceq N^{-1+14\chi+\lambda_*+\delta_A+15\nu_1-\min(\alpha_0,\mu_1)} .
 \]
 \item \emph{Subcase 2b: Neither condition holds.}
 Then every edge of~\(A\) other than~\(f\) has weight at least \(N^{-4\alpha}>N^{-\alpha_0}\) (by Lemma~\ref{l:grow} and \(w_e>N^{3/10}\)), while~\(f\), if absent, must be a bridge; thus every fundamental cycle of~\(A\) is present and all weights besides~\(w_e\) are at most~\(N^{\mu_1}\). Applying Lemmas~\ref{l:anchorvolume} and~\ref{l:onechord} with \(h=e\) then yields
 \[
  \int \bar F_A\,\dd z\prod_{e\in D_A}\dd\nu_e
  \preceq N^{-1+14\chi+\lambda_*+\delta_A+60\nu_1-\eta/1000}.
 \]
\end{itemize}
Both bounds satisfy~\eqref{eq:targetcost} by~\eqref{eq:morepowers}, completing the proof.
\end{proof}

\subsection{Estimates for a prescribed terminal velocity}\label{launch:hardlocal}

The terminal-velocity argument of Section~\ref{encounter:markA} invoked the fine launch radius~\(\pp\) after bounding the encounter tolerance by \(o(\pz)\). We now record the corresponding estimate when a separate large edge~\(g\) is present.

This estimate is applied above the threshold \(1-\eta/6\) in the single-other-large-edge regimes of Sections~\ref{encounter:tree} and~\ref{encounter:cyclic}, where the two tolerances are \(R_0 N^{v_0/5}\) and \(R_0 N^{24\mu_1}\), both \(o(\pz)\). Holding the data on the large edge~\(g\) fixed, we orient away from~\(g\) and vary a terminal ordinary pin generating one endpoint of the tested edge~\(e\) while keeping the other endpoint fixed (this remains possible when~\(e\) is omitted, since the two endpoints stay distinct after contracting~\(g\)). In the unmarked tree case, we may place the absolute measurement at~\(g\) at time~\(0\) or at its own pin time; in the cyclic comparison, we work in the prescribed-force variables and shift the comparison root at fixed pins to the phase of one member of~\(g\) with unit Jacobian. In both settings, the branch up to the parent and the opposite trajectory remain fixed independently of the terminal pin time. Because all path edges carry the lower weight bound \(N^{-4\alpha}\) or~\(N^{-\psi}\), on \(|u|\ge N^{-\ud}\) their spatial translations are \(o(\pz)\) by the pointwise scale bound (including bridge errors), while a central substitution at~\(e\) has radius directly bounded by the tolerances above; negative pin times are handled by the length bound as before. One encounter is separated from the terminal pin by a fixed lag. Keeping the initial phase of the varied unforced particle in the enlargement of Section~\ref{s:preimage}, shifting its launch onto the parent leaves the preimage in~\(\Uin\), while the opposite trajectory is either unforced or carries the fixed prescribed force with the tail bound of Section~\ref{exception:application}. Just as in Lemma~\ref{l:onechord}, on the joint section the longest witness transfers the fine stopping test from the true parent to this launch trajectory with the pin time kept integrated, so~\eqref{launch:vel} supplies more than the saving~\(N^{-\eta/4}\) needed alongside the large inverse (below the split \(1-\eta/6\), we retain the paired bound and the one-force multiplier of~\eqref{integral:oneextra}).

Below the split, the prescribed impulse is at most \(\app N^{-\eta/12}\), hence \(o(Q)\) by the preliminary speed cutoffs in both proofs, so the translated two-flight bound carries the multiplier \((1+A/P)^{3/2}\). Above the split, the terminal-velocity bound~\eqref{launch:vel} at \(P=R_0 N^{v_0/5}\) or \(R_0 N^{24\mu_1}\) combined with the large inverse gives an exponent of at most
\[
 -1+\eta/6-\eta/4=-1-\eta/12,
\]
which easily absorbs the remaining losses \(\delta_A+\psi+v_0/20\) and the bridge budget (totalling less than \(\eta/100\)).

\subsection{Unmarked returns}\label{encounter:unm}

Throughout this subsection the specification contains no mark; in particular, \(\pair>N^{3\Om}\) for every tested edge. Writing \(N^a\le\hh_e\le 2N^a\) and letting~\(N^b\) denote the largest other weight (truncated below at~\(1\), up to a factor of~\(2\)), with these exponents local to this subsection, we summarize in the table below a common upper bound \(C\ra N^{j/2}\) on the encounter radii at two visits separated by lag at least~\(\ellb\):
\begin{equation}\label{encounter:table}
 \begin{array}{c|c|l}
 \text{test} & j & \text{other information, up to logarithms}\\ \hline
 \eqref{encounter:U} & v_0/20 & N^a\gtrsim N^{-v_0/20},\quad
                   N^{\max(a,b)}\gtrsim N^{v_0}/L^C \\
 \eqref{encounter:Pp} & a-\xtr & N^a\gtrsim N^{\xtr/2}\\
 \eqref{encounter:Pm} & a+4\xtr & N^a\gtrsim N^{-2\xtr},\qquad
                                     N^b\gtrsim N^{v_0}
 \end{array}
\end{equation}
These relations follow directly from~\eqref{encounter:nres} and~\eqref{encounter:physical}; note that the third row holds at a jump with no upper hypothesis on the product at that jump.

\subsubsection{Two useful forms of smooth comparison}\label{encounter:smoothcomp}

\paragraph{Ignoring the mutual forces.}
Let~\(N^x\) denote the maximum weight in~\(A\) (with lower cutoff~\(1\)), and set
\begin{equation}\label{encounter:Px}
 P_x=R_0 N^{x/2+v_0/10}.
\end{equation}
Whenever \(P_x=o(s_N)\), the unforced comparisons generated from true or representative pins have phase error \(o(P_x)\) and initial phases in the neighbourhood of Section~\ref{s:returns}: the largest incident primitive costs \(\app R_0 N^{x/2+\tau_*}\), and all bridge errors are at most~\(C P_0\) with \(d=b_+\). Both visits have tolerance~\(C P_x\), because \(1/Q_e\app N^{x-a}\) and \(j-a\le v_0/10+o(1)\) in~\eqref{encounter:table}. We may take \(q\lesssim Q_e+P_x\) as the speed scale of a comparison hit (all retained scales on the isolated edge being comparable to~\(Q_e\)). The parallel and omitted-edge bounds following Lemma~\ref{encounter:cycle} then yield cost \(\lesssim N^{o(1)} P_x^2\) for the hit, whether or not~\(e\) is measured (always referring to the pin and root integral before multiplying by inverse weights).

We also record an extra speed saving. Let \(g\ne e\) be any measured tree edge carrying pin speed scale~\(q_g\) in its upper density. If~\(e\) is measured, or if~\(g\) does not lie on the tree path joining the endpoints of an omitted~\(e\), pruning leaves multiplies the bound above by an extra factor~\(q_g^2\) (since a leaf kernel integrates to at most~\(C q_g^2\) at fixed time). In the remaining case, some edge other than~\(g\) is adjacent to~\(e\) on this cycle; selecting a visit of~\(e\) distant from that edge's time and invoking the additional assertion of Lemma~\ref{encounter:cycle} yields
\begin{equation}\label{encounter:slowgain}
 \near P_x^2\sqrt{q_g}.
\end{equation}
The same bounds apply with~\(P_x\) replaced by any smaller tolerance still dominating the comparison errors and both visit radii; for a measured~\(e\) whose tolerance satisfies \(\gtrsim Q_e\), we instead use the pin masses \(\app Q_e^2\) and \(\app q_g^2\) directly.

\paragraph{Keeping one force fixed.}
For unmarked return tests, we make the following selection on the original history prior to drawing times and before branching into trees versus cyclic specifications. If~\(A\) contains any edge other than~\(e\), pick~\(g\) of maximal physical weight among those edges (breaking ties by ordered labels) and prescribe \(t_g\in I_g^0\) whenever a physical pin on~\(g\) is retained. This interquartile interval has probability~\(1/2\) under \(\omega_g/w_g\), well above the \(1/20\) required by Lemma~\ref{l:goodtimes}, is compatible with synchronized paths, and adds at most one prescription to the bounded specification. When~\(e\) itself serves as the single heavy anchor, we prescribe its central interval as in Section~\ref{s:pairanchor} at the same stage; in branches where the restriction is unused it may simply be dropped. Dyadic indices are fixed along with the discrete choices, retaining their restrictions on the witnessing history.

In both applications below, \(g\) is isolated, unmarked, measured without restoration, and obeys \(\wt_g\ge N^{-1/10}\) and \(\hh_g\ge N^c\) for a fixed \(c>0\). Because \(I_g^0\subset I_g[1/10,9/10]\), \eqref{eq:centralspan} and~\eqref{pass:profile} give
\[
 \sigma_g=(t_g)_+,\qquad
 |\sigma_g-\tau_g|\le |t_g-\tau_g|\le C h_g,\qquad
 |y_g(\sigma_g)|\asymp p_g,
\]
where~\(p_g\) is the minimum distance and \(h_g=p_g/Q_g=1/\sqrt{\pair_g\hh_g}=o(1)\) with \(\pair_g=N Q_g^3\). After undoing any negative-time shear, the relative phase at~\(\sigma_g\) is known exactly, and the fixed constant in \(|\sigma_g-\tau_g|\le C h_g\) enters the radial lower bound below.

Let \(B_g=o(Q_g)\) bound the individual off-pair primitives, set \(H_g=\pair_g^{-1/4}\), and fix lower dyadic representatives \(\underline p_g,\underline Q_g\) for \(p_g,Q_g\). Starting from the measured relative phase at~\(\sigma_g\), construct the Kepler orbit~\(z\) of Section~\ref{encounter:jumpsec}, and prescribe opposite accelerations \(\pm K(z(t))/N\) (according to orientation) on the interval specified below. Writing~\(F_g\) for the acceleration on one member (which depends solely on the pin and the fixed representatives), we have
\begin{equation}\label{encounter:forceg}
 \|F_g\|_{L^1(0,T)}\lesssim Q_g\sqrt{\hh_g/\pair_g}
 \app R_0\sqrt{w_g}.
\end{equation}
Because a physical prefix may terminate inside a half-core, we avoid assumptions on any unobserved continuation of the Kepler minimum by retaining~\(F_g\) only on the connected component containing~\(\sigma_g\) of the closed set of \(t\in[0,T]\) satisfying
\begin{equation*}
 |z(t)|\ge c_1(\underline p_g+\underline Q_g|t-\sigma_g|),
\end{equation*}
and setting \(F_g=0\) elsewhere (including at negative times). Along the available core \(|t-\sigma_g|\le H_g\), the central time bound and~\eqref{pass:profile} yield \(|y_g(t)|\gtrsim p_g+Q_g|t-\sigma_g|\) (as \(H_g=o(1)\) by the unmarked speed cutoff and \(|\sigma_g-\tau_g|\lesssim p_g/Q_g\)). Since \((B_g+R_{Q_g})/Q_g=o(1)\), the bootstrap of~\eqref{encounter:Kerror} keeps \(|z-y_g|\le |y_g|/2\) up to each available endpoint, so for a fixed sufficiently small~\(c_1\) the entire available core lies in that component. Integrating over both sides gives
\[
 \frac{C}{N}\int_0^\infty\frac{\dd s}{(p_g+Q_g s)^2}
 =\frac{C}{N p_g Q_g}=C Q_g\sqrt{\hh_g/\pair_g},
\]
proving~\eqref{encounter:forceg}. Beyond~\(H_g\), the same tail integral costs at most \(C/(N Q_g^2 H_g)\lesssim R_{Q_g}\); for the true force, the local profile gives the same tail bound up to \(|t-\tau_g|=\ellb\), while farther out~\eqref{encounter:cellmass} with \(A=\ssw_g\) over boundedly many cells adds \(O(R_{Q_g}\sqrt{\ssw_g})=O(R_{Q_g})\) by~\eqref{encounter:unmarked}. Combining these bounds with the core error and smooth stability yields phase accuracy
\begin{equation}\label{encounter:pinforce}
 C(B_g+R_{Q_g})
\end{equation}
when initialized at the true phase. At fixed pin, every resulting flow map is volume-preserving and uniformly bi-Lipschitz (including after time reversal), errors propagate along the specified tree by ordinary stability together with vertex and bridge errors, and time-zero phases stay in the occupied neighbourhood whenever all errors and~\eqref{encounter:forceg} are sufficiently small, requiring no root change in the interacting flow.

For a distant encounter of tolerance~\(P\), applying~\eqref{integral:pin} with the restrictions of Section~\ref{s:preimage} shows that without an additional impulse, the pin time, absolute parent phase, and relative scale density together cost
\begin{equation}\label{encounter:simplepin}
 \near P^2 .
\end{equation}
In the presence of one prescribed impulse \(A=O(Q)\) fixed before the two time integrations, the same argument introduces the multiplier \((1+A/P)^{3/2}\) of~\eqref{integral:oneextra}.

\subsubsection{Trees}\label{encounter:tree}

On a tree there are no restored bridges; the inverse weight on~\(e\) contributes \(\app Q_e N^{-a}\), and the remaining inverses contribute at most \(C N^{-b}\). Set \(Q=Q_e\), \(\pair=NQ^3\), and \(B=R_0 N^{b/2+2\tau_*}\).

\paragraph{Height exponent \(a\ge\xtr/4\).}
Measure~\(e\) at its central physical pin using~\eqref{encounter:switch}. If \(B\ge Q N^{-\xtr/32}\), then \(Q^2\le N^{-1+b+4\tau_*+\xtr/16}\), so the total mass bound
\begin{equation*}
 \app Q^3 N^{-a-b}\le N^{-1-a+4\tau_*+\xtr/16} Q
\end{equation*}
already suffices. In test~\eqref{encounter:Pm}, if \(\pair\le N^{a+v_0/10}\), the same mass gives \(\app N^{-1-b+v_0/10}\), which suffices by~\eqref{encounter:table}. Outside these two cases, set \(P=C\ra N^{\max(0,j)/2}\). Since \(\pair>N^{3\Om}\) in~\eqref{encounter:U}, \(\pair\gtrsim N^a\) in~\eqref{encounter:Pp}, and \(\pair>N^{a+v_0/10}\) in~\eqref{encounter:Pm}, we have \(P=o(Q)\) in all three tests. One of the two visits lies at lag at least \(\ellb/3\) from the pin. Applying Lemma~\ref{encounter:jump}(iii) in its regime and Lemma~\ref{encounter:jump}(ii) otherwise, the latter yields
\begin{equation}\label{encounter:high}
 \near N^{-1-a-b+\max(0,\,j,\,b+4\tau_*)}.
\end{equation}
For the \(b+4\tau_*\) entry the saving is at least \(\xtr/4-4\tau_*\), giving a bound of at most \(N^{-1-\xtr/8}\) for large~\(N\) after absorbing the subpower loss. For the \(j\)-entry, the three rows of~\eqref{encounter:table} supply in turn \(\max(a,b)\ge v_0-o(1)\), \(a-j=\xtr\), and \(b\ge v_0-o(1)\) with \(j-a=4\xtr\) (covering the jump case of~\eqref{encounter:Pm} as well).

\paragraph{Height exponent \(a<\xtr/4\).}
Here~\eqref{encounter:Pp} cannot occur, \(a\ge -v_0/20-o(1)\), the preselected edge~\(g\) has weight~\(N^b\) up to fixed factors with \(b\ge v_0-o(1)\), and both visit radii are at most \(C\ra N^{v_0/40}\). Consider three potential extra savings: a third edge of weight at least~\(N^{v_0/4}\) (supplying its inverse), the speed regime \(Q\le N^{-v_0/10}\) (retained in the inverse on~\(e\)), or an isolated~\(g\) with \(Q_g\le N^{-v_0/10}\) (retaining its scale mass \(\app Q_g^2\)). We claim that any one of these three suffices.

Indeed, when \(b\ge 1-v_0/40\), total mass already suffices in each case. Otherwise we compare against unforced flights, whose errors and visit radii are bounded by a constant multiple of
\begin{equation*}
 P=B+\ra N^{v_0/40}=o(1),
\end{equation*}
using \(R_0\sqrt{w_e}\app\ra N^{a/2}\). Even for negative~\(a\) we have \(\pair N^a\gg 1\), so~\(e\) may still be measured via~\eqref{encounter:switch}, while a distant hit uses~\eqref{encounter:simplepin} (or the mass \(\app Q^2\)) and the pin on~\(g\) keeps its own scale restriction. Including the inverse weights, but prior to any of the three extra savings, the cost is therefore
\begin{equation}\label{encounter:lowtree}
 \near Q N^{-a-b} P^2
 \lesssim N^{-1-a}\bigl(Q N^{4\tau_*}+N^{-b+v_0/20}\bigr).
\end{equation}
The second term saves at least \(9v_0/10\) beyond~\(N^{-1}\) up to dyadic constants, while in the first term any one of the three savings gains at least~\(v_0/10\), leaving at least \(v_0/20-4\tau_*\) after the potential loss from~\(N^{-a}\). Both absorb \(10\tau_*\) and the arbitrarily small return loss.

It remains that \(Q>N^{-v_0/10}\) and every weight except \(w_e,w_g\) lies below~\(N^{v_0/4}\); in fact \(w_e\app N^{v_0/10+\xtr/4}<N^{v_0/4}\) as well. All individual off-pair primitives for~\(g\) are then bounded by \(R_0 N^{v_0/8+2\tau_*}=o(N^{-1/3})\), forcing~\(g\) to be isolated with \(Q_g>N^{-v_0/10}\) and \(\hh_g\gtrsim N^{b-v_0/10}/L^C\ge N^{4v_0/5}\). Since the tree has no restored edges and \(w_g\gtrsim N^b>N^{-1/10}\), the preassigned interval~\(I_g^0\) yields a central pin by~\eqref{eq:centralspan}. Applying the fixed-force comparison of Section~\ref{encounter:smoothcomp}, all comparison errors and both visit radii are bounded by
\begin{equation*}
 P=R_0 N^{v_0/5}.
\end{equation*}

\paragraph{One other large edge on a tree.}\label{E:extra}
Both speeds now exceed~\(N^{-v_0/10}\). Split at \(b=1-\eta/6\). When \(b\le 1-\eta/6\), the prescribed impulse \(A\app R_0 N^{b/2}\) satisfies \(A=o(Q)\), and because the tested tree is simple, at most one endpoint of~\(e\) feels the added force. Holding the pin on~\(g\) and the remaining measuring times fixed, shift the root phase to the parent of~\(e\) at its pin exactly as in~\eqref{encounter:simplepin} (the prescribed-force flow preserves volume), and integrate the measuring time of~\(e\) jointly with the second encounter time. By the convolution of Section~\ref{s:twoflight} and~\eqref{integral:oneextra}, \eqref{encounter:simplepin} is replaced by
\begin{equation}\label{cycle:oneextra}
 \near P^2(1+A/P)^{3/2}.
\end{equation}
Explicitly, at fixed spatial translation the pin density costs \(\app 1/Q\) in velocity after spatial integration and a visit lasts at least \(cP/Q\), using the two velocities of the absolute phase and relative translation while the remaining pins contribute their usual masses. Multiplying by \(Q N^{-a-b}\) yields
\begin{equation*}
 \near N^{-1-a-b/4+v_0/10}
 \le N^{-1-v_0/10+o(1)}.
\end{equation*}
Above the split \(b>1-\eta/6\), we apply the terminal-velocity bound of Section~\ref{launch:hardlocal}.

\subsubsection{Specifications with cycles}\label{encounter:cyclic}

Let~\(N^x\) denote the maximum weight in~\(A\) (with lower cutoff~\(1\) and bounded dyadic error), and set \(l=\delta_A+\psi\). All seed edges are present and ordinary, added edges have weight at least~\(N^{-4\alpha}\), no prescribed removal is used, and two distinct edges form a subgraph of rank~\(2\) by simplicity. The threshold property therefore gives
\begin{equation}\label{encounter:inverse}
 \begin{aligned}
  &\Lambda_A\le N^l,\qquad
     \Lambda_A\lesssim N^{-x+l} && (x\ge\mu_1),\\
  &\Lambda_A\lesssim N^{-x-\mu_1+l}
       && \text{if two distinct edges have weights at least }N^{\mu_1}.
 \end{aligned}
\end{equation}

\paragraph{Two weights at or above~\(N^{\mu_1}\).}
If \(x\ge 1-\mu_1/2\), \eqref{encounter:inverse} suffices directly. Otherwise we combine~\eqref{encounter:Px} and the hit bound \(\near P_x^2\) of Section~\ref{encounter:smoothcomp} with~\eqref{encounter:inverse} to obtain \(\near N^{-1-\mu_1+l+v_0/5}\), as required.

\paragraph{All weights at most~\(N^{\mu_0}\).}
Here \(Q_e\gtrsim N^{-2\mu_0}\) by~\eqref{encounter:physical} and~\eqref{encounter:table}, and we take \(P_s=R_0 N^{\mu_0}\) for the comparison errors and visit radii (justified as in~\eqref{encounter:Px} via the sharper relation \(1/Q_e\app N^{x-a}\)). By the initial restriction and phase stability, the unforced endpoint phases on~\(e\) maintain a gap of at least~\(c Q_e\) on the extended interval.

If \(e\in D_A\), shift the root to the comparison parent at the pin while keeping the translation. Lemma~\ref{l:onechord} supplies the fixed-pair chord saving~\(N^{-\eta/1000}\) (stronger than~\(N^{-d_0}\)), and keeping the pin time integrated in~\eqref{encounter:simplepin} at the distant visit yields, together with~\eqref{encounter:inverse}, a cost of at most \(N^{-1+2\mu_0+l-d_0+o(1)}\). If instead~\(e\) is omitted, we retain both endpoint visits at tolerance~\(P_s\), integrate the intervening path (which has at least two edges) with its two endpoints fixed, and then apply~\eqref{integral:twofree} to those endpoints; the estimate of Section~\ref{launch:sl:W} then supplies the first bound in~\eqref{launch:twocosts} with \(l=\delta_A+\psi\).

\paragraph{One edge~\(g\) with \(w_g\ge N^{\mu_0}\) and all others below~\(N^{\mu_1}\).}
By the threshold property and the weight cap on restored bridges, \(g\) lies in the forest and is isolated. If \(x\ge 1-d_0/4\), the local rough chord estimate on the specified tree (as in Section~\ref{encounter:count}) yields a saving \(\app N^{-d_0}\), which suffices directly. Assume hereafter that \(x<1-d_0/4\), so that \(P_x=o(1)\).

If \(g=e\), apply the fixed-pair initialization of Section~\ref{encounter:paircomp}. For every initialized absolute phase within~\(B_1\) and retained relative pin, Lemma~\ref{l:onechord} supplies a saving \(\app N^{-\eta/1000}\) on any chord uniformly over the initialization and pin. On the same projected section, the \emph{unforced} trajectories launched from that absolute phase and translation at the pin still achieve two hits at tolerance~\(C P_x\) by the crude bound~\eqref{encounter:Px} (their errors from the true trajectories being controlled by the primitives, the entire mutual impulse, and~\(B_1\), without needing to compare two nearby singular-force orbits). Integrating the six-dimensional initialization and retained pin via~\eqref{encounter:simplepin} (or the pin mass) after inserting the volume ratio of Lemma~\ref{l:anchorvolume} yields a total cost of \(\near N^{-x+l-\eta/1000}P_x^2\), which suffices.

Suppose now that \(g\ne e\). Then \(Q_e\gtrsim N^{-2\mu_1}\) and both visit radii are at most \(R_0 N^{2\mu_1}\) for large~\(N\). If any tree pin other than~\(e\) has speed scale \(q_i\le N^{-32\mu_1}\), applying~\eqref{encounter:slowgain} (or the off-path pruning factor of Section~\ref{encounter:smoothcomp}) together with~\eqref{encounter:inverse} gives cost at most \(\near N^{-1+l+v_0/5-16\mu_1}\), as required. We may therefore assume that every such scale exceeds~\(N^{-32\mu_1}\). In particular, \(Q_g\gtrsim N^{-32\mu_1}\) and \(\hh_g\gtrsim N^{x-32\mu_1}/L^C\); since \(x\ge\mu_0\) up to dyadic rounding and \(\mu_0=10^6\mu_1\), we have \(\hh_g>N^{\mu_0/2}\) for large~\(N\). This unique large edge~\(g\) is the preselected maximizer among edges other than~\(e\), is measured in the forest, and satisfies \(\wt_g\ge w_g\ge N^{\mu_0}\), so \(t_g\in I_g^0\) yields a central pin by~\eqref{eq:centralspan}. The off-pair primitive bound \(B_g=R_0 N^{2\mu_1}\) and~\eqref{encounter:pinforce} then give a comparison on the entire tree with error at most
\begin{equation}\label{encounter:fixedP}
 P_f=R_0 N^{24\mu_1},
\end{equation}
keeping all off-pair unforced vertices in the required neighbourhood. Treating the pin on~\(g\) as a fixed parameter, we shift the root at fixed times and translations to the phase of either member at its pin, which has unit absolute Jacobian for these prescribed-force comparisons.

If \(x\ge 1-\eta/6\), Section~\ref{launch:hardlocal} provides a saving~\(N^{-\eta/4}\) against \(\dd u/|u|\), which together with the inverse cost \(O(N^{-x+l})\) suffices. Otherwise \(x<1-\eta/6\), and the prescribed impulse \(A\app R_0 N^{x/2}\) satisfies \(A=o(Q_e)\). When~\(e\) is measured, applying~\eqref{cycle:oneextra} at tolerance~\(P_f\) (retaining its pin time in the integral) and multiplying by~\eqref{encounter:inverse} gives
\[
 \near N^{-x+l}P_f^2(1+A/P_f)^{3/2}
 \lesssim N^{-1-x/4+l+48\mu_1}.
\]
The same strict margin holds when~\(e\) is omitted, as we now show.

\paragraph{An omitted edge with a prescribed force on \(g\ne e\).}
Keep \(x<1-\eta/6\) and all speed lower bounds established above. Holding the measuring time and relative pin on~\(g\) fixed, contract~\(g\) into a single vertex of the comparison tree whose one free six-dimensional phase determines two trajectories; for either trajectory, the map sending this phase to its value at any fixed time preserves volume (including the fixed translation). Change all remaining tree translations to time-zero phases at fixed tree times, with unit absolute Jacobian. Up to logarithms, the product upper densities leave the kernels~\(\calW_i\) on the remaining tree edges, at scales \(p_i,q_i\) including any bridge enlargements. By simplicity, the two endpoints of~\(e\) stay distinct after contraction, and at most one endpoint carries the prescribed force. Their two visits therefore cost at most \(N^{3x/4+o(1)}P_f^4\) in the endpoint phases alone (using the contracted vertex's own phase in the volume calculation if it is an endpoint, with multiplier at most \(N^{3x/4+o(1)}\) from Section~\ref{s:twoflight}); to avoid double counting, we hold the endpoint phases fixed until the final integration.

Prune all off-path leaves (using whichever map applies at the contracted vertex), and choose one remaining edge~\(i\) on the nonempty tree path of~\(e\). We claim that on the projected integral,
\begin{equation}\label{encounter:oneW}
 \calW_i\app N^{1+200\mu_1},
\end{equation}
retaining inside the time integral a necessary velocity lower bound implied by the admitting histories when needed. To verify~\eqref{encounter:oneW}, observe that \(p_i\ge R_0 N^{-\mu_1}\) (by the physical trace bound at the pin) and \(q_i\ge N^{-32\mu_1}\). If \(p_i\ge c q_i\) for a small fixed constant~\(c\), the trivial bound \(C q_i^{-4}\) suffices. Otherwise the true speed gap at the pin is \(\gtrsim q_i\), since the potential term in~\(q\) is \(O(N^{-1/4+\mu_1/2})=o(q_i)\) by the same trace bound and the physical position term is small (the same holds at time~\(0\) under the negative-time shear). Because the representative and comparison velocity errors are \(o(q_i)\), we may retain \(|\Delta Z'(t_i)|\gtrsim q_i\) inside~\(\calW_i\).

Since the prescribed forces have bounded \(L^1\) mass by~\eqref{encounter:forceg} and all other forces are bounded, both comparison velocities have uniformly bounded variation over the entire extended interval. Partitioning the interval into \(O(1/q_i)\) subintervals on each of which the velocity oscillates by at most a small multiple of~\(q_i\), projection along the velocity difference at a tested point bounds the duration of the retained test by \(C p_i/q_i^2\). Hence
\begin{equation*}
 \calW_i\lesssim (p_i^2 q_i^3)^{-1}
 \le N^{1+98\mu_1},
\end{equation*}
proving~\eqref{encounter:oneW} with ample margin (crucially, after the phase substitution the comparison paths are independent of~\(t_i\), the only fixed translation and force being those of~\(g\)).

Finally, pruning the two remaining path segments to their fixed endpoints at bounded cost per step (up to logarithms), integrating the endpoints over their two visits, and integrating the pin of~\(g\), we multiply by~\eqref{encounter:inverse} to obtain
\begin{equation*}
 \lesssim N^{-x/4+l+o(1)} N^{1+200\mu_1} P_f^4
 =N^{-1-x/4+l+296\mu_1+o(1)}.
\end{equation*}
Since \(x\ge\mu_0=10^6\mu_1\), this verifies~\eqref{encounter:budget}.

\section{Graphs with two independent cycles}\label{s:twocycles}

We now close the cycle estimates and prove Proposition~\ref{p:cycles}. After eliminating distinguished edges, heavy large-angle edges, and the interval test, every remaining cycle occurrence has cycle rank at least two and falls into either the all-small-weight regime or the single-weak-deflection regime. We split the integral according to whether all fundamental cycles have small time diameter or at least one has a fixed positive span. The small-span part is reduced in Section~\ref{s:twomarks} to a model integral retaining two chord times, prepared via pointwise and two-edge kernel bounds in Section~\ref{s:twoest}, and evaluated on the two possible rank-two core topologies in Section~\ref{s:twocore}. The large-span part is bounded in Section~\ref{cycle:oldcycle} (small weights, and one large weight with either small remaining diameter or small speed) and Section~\ref{cycle:adjacent} (one large weight with large speed, via a smoothly truncated comparison force), and both parts are combined in Section~\ref{s:twoend}.

\paragraph{Which cycles remain.}
For a cycle occurrence in an unmarked specification \(A\), write \(D_A\) for the restored spanning tree; throughout this section \(A\) denotes the graph rather than a force or phase error. We first apply the outer-quantile rule of Section~\ref{s:pins} as in Section~\ref{s:spread}. Its direct bound operates on a fixed positive span, so the separated-cycle estimate below (with an arbitrarily small power loss) suffices. Whenever that rule makes a prescribed deletion and leaves a case for the ordinary reduction, the deleted weight is at most \(N^{2\lambda}\) and the cycle rank is at least two.

The proof of Proposition~\ref{p:twolarge} for rank one or two large weights uses the unforced separated-cycle lemma, whose hypotheses are preserved by \eqref{avg:pair}. To justify the neighbourhood restriction there, put \(P=\min(1,R_0 N^{M/2+\tau_*})\) in its notation: if \(P<c_1 s_N\) for a small fixed \(c_1\), the comparison phase at time \(0\) lies in the occupied neighbourhood; if \(P\ge c_1 s_N\), then \(N^{-M}\lesssim s_N^{-2} N^{-1+2\tau_*}\) already, so the second inverse gain of Proposition~\ref{p:twolarge} suffices together with the total mass. A maximum attained at a dyadic boundary changes only constants. For the one-chord exclusion in Proposition~\ref{p:nearanglecycle} and the interval test in Proposition~\ref{p:interval}, we use the pair comparison of Section~\ref{encounter:paircomp} and the fixed-pair estimate of Lemma~\ref{l:onechord}. Using \eqref{cut:constants} (and assigning any overlap to the first case), we are reduced to specifications of cycle rank at least two in one of two regimes:
\begin{enumerate}[label=(\roman*)]
\item all weights are at most \(N^{\mu_0}\), or
\item exactly one edge \(h\) has weight \(\ge N^{\mu_0}\), with \(w_h\asymp N^M\), \(M\ge\mu_0/2\), \(q_h^0\asymp Q\), and deflection parameter \(\theta_h\le N^{-2\iota}\), while all other weights are at most \(N^{\mu_1}\).
\end{enumerate}
In the second regime, \eqref{encounter:nrel} and the threshold and growth rules imply that \(h\) is a measured, nonrestored, isolated tree edge with inverse allowance \(\lesssim N^{-M+\delta_A}\); its height \(\hh_h\eqapp Q N^M\) and \(\theta_h=\sqrt{\hh_h/(N(q_h^0)^3)}\) yield
\begin{equation}\label{cycle:theta}
 R_0 N^{M/2}/Q\app N^{-2\iota}.
\end{equation}
All bounds below are established at fixed choices of scales, with the finite logarithmic sums understood.

We decompose the integral according to the time diameters of all fundamental cycles of \(A\). On a large span we retain both absolute times together with the initialization, the translation, and the time of \(h\) whenever the isolated-time estimate requires them; in particular, no supremum over these variables in Lemma~\ref{l:anchorvolume} or Lemma~\ref{l:twoint} is taken prior to this split. The frozen-trajectory estimates of Sections~\ref{s:twomarks}--\ref{s:twocore} apply to the small-span part.

\paragraph{Small spans only.}
For a chord \(f\) of \(D_A\), let \(C_f\) be its fundamental cycle together with the assigned times (including \(t_h\) when \(h\) is present). Suppose first that every fundamental cycle has time diameter strictly less than a small fixed constant \(c_0>0\). Keeping this restriction inside the projection of Lemma~\ref{l:twoint}, both retained cycles have diameter less than \(c_0\), so all tests in any connected union sharing an edge lie in a common interval of length at most \(2c_0\). The same holds if the two cycles share \(h\) and are viewed after contracting \(h\), since the assigned time of \(h\) was common prior to contraction.

Cover the time domain by finitely many fixed short intervals on which the short-lag Lemmas~\ref{l:two} and~\ref{l:path} apply. When two cycles meet only at a single vertex or through a connecting path, they may use different covering intervals, as they are integrated separately towards the common vertex or along the path (where free leaves cost only the one-test mass). In a three-arm core, the two generating cycles share a path of edges, so the original fundamental cycles either share a test edge or share \(h\) before contraction (contracting a tree edge commutes with taking fundamental paths, and shared test edges in the contracted graph were already shared before); hence the entire three-arm core fits inside a single short interval. The same holds after discarding a chord of a generating cycle in the low-weight argument.

Under these restrictions, Lemmas~\ref{l:pairkernel}--\ref{l:inthigh} rely only on local full-rank bounds at each free vertex where two or more observation times are compared. For pointwise kernel bounds we keep the completing prefix as in Section~\ref{s:treecompare} and intersect each integration interval with the chosen covering interval; occupation upper bounds on the prefix remain valid on subintervals. Once no endpoint restriction remains, we enlarge the interval only to the fixed short covering interval in the squared-kernel and mixed estimates. In the low-weight case, dyadic spans below \(c_0\) are handled by the short-span bound of Lemma~\ref{l:lag}, including its span factor. Since the finite covers cost a factor independent of \(N\), this establishes the required bounds in both regimes on the small-span part.

\subsection{Keeping two more times in the integral}\label{s:twomarks}

Having eliminated distinguished edges, heavy large-angle edges, and the interval test, we turn to the remaining cycle occurrences. By Propositions~\ref{p:twolarge} and~\ref{p:nearanglecycle}, every remaining graph \(A\) has cycle rank at least two, has no distinguished edges, and belongs to one of two regimes:
\begin{enumerate}[label=\textup{(\roman*)}]
 \item\label{it:twolow}
 All edges of \(A\) satisfy \(w_e\le N^{\mu_0}\). In this case we set \(\mu=\mu_0\).
 \item\label{it:twohigh}
 Exactly one edge \(h\) of \(A\) has \(w_h\ge N^{\mu_0}\), and it satisfies \(\theta_h\le N^{-2\iota}\), while all other edges in \(A\) satisfy \(w_e\le N^{\mu_1}\). In this case we set \(\mu=\mu_1\), and localize to dyadic ranges \(N^M\le w_h\le 2N^M\) (with \(M\ge\mu_0/2\) for large \(N\)) and \(Q/2<q_h^0\le Q\); here \(h\) is isolated (Proposition~\ref{p:local}\ref{it:large}) and unmarked by the case distinction in Section~\ref{s:marks}, so Section~\ref{s:pairanchor} applies.
\end{enumerate}
To exploit the rank-two structure, we retain the normalized time measures of two distinct chords \(f,g\) of \(D_A\) in \(A\) alongside the spanning tree \(D_A\), reducing the local integral \eqref{eq:localcost} to a model integral \(\mathcal I_2\) on the rank-two subgraph \(D'=D_A\cup\{f,g\}\).

Retaining the time choices of Section~\ref{s:spread}, choose two distinct chords \(f,g\) of \(D_A\) in \(A\) and set
\[
 D'=D_A\cup\{f,g\},\qquad
 B_3=R_0 N^{3\mu},\qquad b_\circ=R_0 N^{-\mu},\qquad b=R_0 N^{-5\mu}.
\]
In case~\ref{it:twolow}, we sum over choices such that \(f\) satisfies \eqref{eq:fundgap}, and accordingly impose
\begin{equation}\label{eq:laglow}
 D(f)\ge (3G)^{-1}N^{-\mu_0-2a'}.
\end{equation}
In case~\ref{it:twohigh} we take any two chords. In both regimes we retain the normalized time measures of \(f\) and \(g\) and bound all omitted probabilities by \(1\), permitting additional cycles.

\paragraph{An integral on \(D'\).}
In case~\ref{it:twohigh} we fix the comparison pair on \(h\) as in Section~\ref{s:pairanchor} and integrate every other vertex against bounded initial phase volume under the smooth field \(E\), with free continuation to negative times. In case~\ref{it:twolow} all vertices are free and \(h\) is absent. On each test edge \(e\in D'\setminus\{h\}\), let \(p_e,q_e\) be dyadic upper scales of \(\widehat r_e(t_e),\widehat q_e(t_e)\), writing \(p_e\) here for the radius. Accounting for chord errors and bridge cubes, we set
\[
 P_e=\begin{cases}
  \max(p_e,B_3), & e\in\{f,g\},\\
  p_e+P_0, & e\text{ a restored bridge},\\
  p_e, & \text{otherwise}.
 \end{cases}
\]
By \eqref{eq:trace} and \(w_e\le N^\mu\) on these test edges, we have \(p_e\ge b_\circ\) for large \(N\). Moreover, \(P_e\le C q_e\) and \(c N^{-1/3}\le q_e\) by \eqref{eq:markdensity}, \(q_e\le 1\) from the clipped definition \(\widehat q\le 1\) in Section~\ref{s:pulse}, and \(P_e<1\) (for large \(N\)) by \eqref{eq:pointscale} and \(w_e\ge N^{-4\alpha}\). Denoting the comparison position trajectories by \(Z_i\), we define
\begin{equation}\label{eq:twoint}
 \mathcal I_2
 =\int \prod_{e=ij\in D',\,e\ne h}
  \frac{\ind_{\{|Z_i-Z_j|(t_e)\le C P_e,\
                  |Z_i'-Z_j'|(t_e)\le C q_e\}}}{P_e^3 q_e}
                    \,\dd t_e\prod_{i\ {\rm free}}\dd Z_i(0)\,\dd Z_i'(0).
\end{equation}
The times lie in \([-\bar T,T]\), with \eqref{eq:laglow} enforced in case~\ref{it:twolow}, and each retained cycle is restricted to an interval of the short cover specified above, with \(4c_0\le d_{\rm loc}\) (including the assigned time of \(h\) before contraction). We further restrict to configurations admitting a true history at the indicated scales and times, with \(t_e\le s\) and phase errors at most \(C B_3\) on \([-\bar T,s]\). All estimates below are uniform over the compact restrictions of Proposition~\ref{p:vol}.

\begin{lemma}\label{l:twoint}
With \(B_0=1\) in Proposition~\ref{p:seedprob}, the integral \eqref{eq:localcost} satisfies
\begin{equation}\label{eq:twofactor}
 \int \bar F_A\,\dd z\prod_{e\in D_A}\dd\nu_e
 \preceq
 \begin{cases}
  N^{-2+24\mu_0+8\alpha+\delta_A}\sup\mathcal I_2,
    & \textup{in~\ref{it:twolow}},\\
  N^{-2+24\mu_1+8\alpha+\delta_A}\,N^{-M}Q^2\sup\mathcal I_2,
    & \textup{in~\ref{it:twohigh}},
 \end{cases}
\end{equation}
where the supremum runs over the fixed choices of scales, the fixed pair data (when present), and the compact restrictions described above.
\end{lemma}

\begin{proof}
\emph{Step 1: Weights and chord densities.}
We have \(\Lambda_A\le N^{\delta_A}\), together with an extra factor \(N^{-M}\) in case~\ref{it:twohigh}. By \eqref{eq:markdensity}, \(w_e\ge N^{-4\alpha}\), and \(P_e/p_e\le B_3/b_\circ=N^{4\mu}\), each chord \(e\in\{f,g\}\) contributes
\[
 \frac{\dd\omega_e}{w_e\,\dd t_e}
 \le \frac{C_TL^C}{N w_e p_e^3 q_e}
 \le \frac{C_TL^C N^{-1+12\mu+4\alpha}}{P_e^3 q_e},
\]
so the two chords together contribute a prefactor \(C_T L^C N^{-2+24\mu+8\alpha}\).

\emph{Step 2: Comparison errors and witness compatibility.}
The comparison phase errors are \(O(R_0 N^\mu+P_0)\) by Section~\ref{s:velocity} and rule~\ref{it:growone} in case~\ref{it:twolow}, and \(O(B_1)\) by Lemma~\ref{l:anchoraccurate} in case~\ref{it:twohigh}. Both are \(o(B_3)\) with \(B_3=o(q_e)\). Hence a single true history witnesses both chord tests for every bridge representative and admissible initialization, while tree differences agree with the chosen translations up to sign.

More explicitly, for either comparison write \(y\) for the fixed initialization, \(p\) for the retained data, and \(K'\) for the projection of the joint compact relation onto \((y,p,t_f,t_g)\), retaining both chord times and any required lag together. The factor multiplying the deterministic prefactors of Step~1 is dominated by
\[
 G(y,p)=\int\ind_{K'}(y,p,t_f,t_g)
 \prod_{a=ij\in\{f,g\}}
 \frac{\ind_{\{|Z_i-Z_j|(t_a)\le C P_a,\ |Z_i'-Z_j'|(t_a)\le C q_a\}}}{P_a^3 q_a}
 \,\dd t_f\,\dd t_g.
\]
This Borel function dominates the conditional integral after the density bounds for every admissible representative and initialization; in case~\ref{it:twohigh} it is the function averaged in Lemma~\ref{l:anchorvolume}. Note that two separate existential tests with unrelated histories would not justify preserving a joint lag constraint.

\emph{Step 3: Change of variables to free initial phases.}
In case~\ref{it:twolow}, because the chord pair \((f,g)\) realizing \eqref{eq:fundgap} may depend on the omitted times, we take a union bound over all \(d(A)(d(A)-1)<G^2\) ordered chord pairs \((f,g)\) before integrating out the omitted times. In case~\ref{it:twohigh}, we first fix the comparison pair on \(h\) via Lemma~\ref{l:anchorvolume} at a cost of \(Q^2\). Each remaining tree density is bounded by \(C_T L^C\) times its test integrand in \eqref{eq:twoint} by \eqref{eq:markdensity} and \eqref{eq:bridgealternative}, with the bridge powers accounted for in \eqref{eq:vol}.

At fixed times, change variables to the free initial phases as in Section~\ref{s:spread} (including the root in case~\ref{it:twolow}, and orienting outward along both connected components of \(D_A\setminus\{h\}\) from \((X_{h_1},X_{h_2})\) in case~\ref{it:twohigh}). By triangularity and Liouville's theorem, the absolute Jacobian is \(1\), and the free initial phases land in the \(O(B_3)\)-enlargement of \(K_N\) since the comparison error is \(O(B_3)=o(s_N)\). Applying Fubini's theorem and summing over the dyadic scales (at fixed logarithmic cost) yields \eqref{eq:twofactor}.
\end{proof}

\subsection{Bounds with the two fixed trajectories}\label{s:twoest}

To integrate \(\mathcal I_2\) in Section~\ref{s:twocore}, we establish pointwise bounds on the encounter kernels \(\cB_\lambda\) (Lemma~\ref{l:pairkernel}) and an improved two-edge bound (Lemma~\ref{l:improvedtwo}) that retains an extra speed factor \(\psi=\min(q,q')\) at any ordinary free vertex.

We use the kernels of Section~\ref{s:kernels} with the parameter \(b\) from Section~\ref{s:twomarks} and bounded free phase volumes. For \(b_\circ\le l\le 1\), the relation \(B_3/b_\circ=b_\circ/b\) gives
\[
 (b/b_\circ)\cB_l\le \cB_{\max(l,B_3)}.
\]
For pointwise bounds we take \(B_3\le\lambda\le 1\).

In case~\ref{it:twohigh} of Section~\ref{s:twomarks}, we distinguish the two weight ranges
\begin{equation}\label{eq:tworanges}
 M\le 1/2-\iota,\qquad M>1/2-\iota.
\end{equation}
A pair of distinct vertices of \(A\) other than \(h\) is called \emph{ordinary} in this section unless we are in the second range \(M>1/2-\iota\) and the pair contains an endpoint of \(h\). In particular, every pair in case~\ref{it:twolow} of Section~\ref{s:twomarks} is ordinary.

\begin{lemma}\label{l:pairkernel}
For all admitting configurations of \eqref{eq:twoint}, the following bounds hold on \(J=[-\bar T,s]\):
\begin{enumerate}[label=\textup{(\alph*)}]
\item\label{it:crudeB}
 For every pair of distinct vertices, \(\cB_\lambda(Z_i,Z_j)\le C N^{1/3}/b\).
\item\label{it:betterB}
 Every ordinary test edge satisfies \(P_e q_e\ge b_\circ\), \(\sup_J |Z_i'-Z_j'|\le C q_e\), and \(\cB_\lambda(Z_i,Z_j)\le C/(b q_e)\).
\item\label{it:highB}
 On \(h\), one has \(\cB_\lambda\le C/(b Q)\). Moreover, for any two test edges joining the endpoints of \(h\) to the same third vertex, at least one satisfies both \(P_e q_e\ge b_\circ\) and \(q_e\gtrsim Q\).
\end{enumerate}
\end{lemma}

\begin{proof}
\emph{Step 1: Initial phase equivalence \(r(0)+|v(0)|\asymp q^0\).}
For any pair other than \(h\), we have \(w\le N^\mu\) by rule~\ref{it:growone} and the hypotheses on \(A\). The initial term in \eqref{eq:w} therefore gives
\[
 (q^0)^2\gtrsim r(0)q^0\gtrsim R_0 N^{-\mu/2} L^{-1/2}\gg b_\circ,
\]
so \(N r(0)(q^0)^2\gtrsim N b_\circ^{3/2}\to\infty\). For \(h\) itself, the same divergence follows from \(\theta_h\le N^{-2\iota}\). Hence \(r(0)+|v(0)|\asymp q^0\) for every pair.

\emph{Step 2: General kernel bound \(b\,\cB_\lambda\lesssim q_*^{-1}\).}
Setting \(q_*=\min_{[0,s]} q\) (so \(q_*\le q^0\) since \(0\in[0,s]\)), we claim that
\[
 b\,\cB_\lambda\lesssim q_*^{-1}.
\]
Indeed, the added scale \(\lambda\ge B_3\) absorbs the witness error in \eqref{eq:Btest}. On positive times \([0,s]\) this follows from the proof of \eqref{eq:BXZ} and Proposition~\ref{p:bulk}; for an isolated pair, apply \eqref{pass:profile} on each cell with its own centre and sum over the at most \(J_0\) cells, noting that the occupation bounds are uniform in the centre. On negative times \([-\bar T,0]\) (where \(\bar T\le 1\) and the free velocity \(v(0)\) is constant), project along \(v(0)\) if \(|v(0)|>r(0)/2\), and use \(r(t)\ge r(0)-|t|\,|v(0)|\ge r(0)/2\) otherwise. Since \(q_*\gtrsim N^{-1/3}\), this gives~\ref{it:crudeB}, and together with \eqref{pass:profile} it yields \(\cB_\lambda\le C/(bQ)\) on \(h\) in~\ref{it:highB}.

\emph{Step 3: Isolation of ordinary and high-speed test edges.}
Every ordinary test edge is isolated at time \(0\) by \eqref{passage:eq:both}: all terms there are \(o(\sqrt{b_\circ})\) by rule~\ref{it:growone}, \eqref{eq:mus} (since \(\mu_1<\iota\)), and \eqref{eq:morepowers}, including the contribution \(L^C R_0 N^{M/2}\le L^C N^{-1/4-\iota/2}\ll\sqrt{b_\circ}\) from \(h\) when it can occur in the first range of \eqref{eq:tworanges}. In either range of \eqref{eq:tworanges}, the same isolation holds whenever \(q^0\gtrsim Q\), because \(\sqrt{w_h/N}\preceq \theta_h Q\le N^{-2\iota}Q\) by \eqref{encounter:physical}.

For every such isolated test edge, \eqref{pass:profile}--\eqref{encounter:physical} give
\[
 q_e\asymp q_*\asymp q^0,\qquad
 P_e q_e\gtrsim (\min r)q^0\gtrsim R_0 N^{-\mu/2} L^{-1/2}\gg b_\circ,
\]
so \(P_e q_e\ge b_\circ\) for large \(N\). The velocity bound transfers to the comparison trajectories since \(B_3=o(q_e)\), proving~\ref{it:betterB}. Finally, because the initial phase gap on \(h\) is \(\gtrsim Q\), the triangle inequality implies that at least one of the two test edges in~\ref{it:highB} satisfies \(q^0\gtrsim Q\), and thus enjoys both \(P_e q_e\ge b_\circ\) and \(q_e\gtrsim Q\).
\end{proof}

\paragraph{Restrictions during integration.}
We retain the joint projection of the compact restriction from Proposition~\ref{p:seedprob} (after adjoining the Borel prefix), including the prefix \(s\), the specified chord times, the scale bounds, and every required direct test. Fixing the endpoint paths, their comparison data, and the remaining parameter variables, let \(\bar s\) be the maximum of \(s\) taken \emph{jointly} over all still-varying times, variables, and completions; in particular, \(\bar s\) is independent of the time about to be integrated. Empty sections contribute zero, while nonempty sections are compact, so \(\bar s\) is upper semicontinuous on the parameter projection via closed superlevel sets.

Set \(J=I_{\mathrm{short}}\cap[-\bar T,\bar s]\). Every contributing time belongs to \(J\), and a single maximizing history supplies the endpoint bounds throughout \(J\) for the same fixed paths, so one occupation bound governs the union of admissible times without combining separate witnesses for different endpoint constraints. Where no endpoint bound is needed, we may enlarge \(J\) to the chosen short covering interval \(I_{\mathrm{short}}\), keeping that same interval for \eqref{eq:WB2}.

\begin{lemma}\label{l:improvedtwo}
Consider two ordinary test edges sharing a free vertex, with scales \((P,q)\) and \((P',q')\). Set \(l=\max(P,P')\) and \(\psi=\min(q,q')\). With the outer paths \(X,Z\) fixed, the integral over the common phase and both test times is bounded by
\begin{equation}\label{eq:improvedtwo}
 C\psi\,\cB_{\max(l,B_3)}(X,Z).
\end{equation}
For this estimate, it suffices to retain the velocity bound of Lemma~\ref{l:pairkernel}\ref{it:betterB} between the two test times for the edge with the smaller speed scale.
\end{lemma}

\begin{proof}
By symmetry, assume \(q'=\psi\) on the edge \(YZ\). At the time of the smaller radius, impose that position test together with \(|Y'-Z'|\lesssim\psi\), which holds throughout the intervening interval; the free phase volume is \(O(\min(P,P')^3\psi^3)\). After normalizing and combining with \eqref{eq:twotime}, the integral at fixed times is bounded by
\[
 \frac{C}{q q'}\min\bigl\{(\psi/l)^3,|t-t'|^{-3}\bigr\}.
\]
At the \(XY\) test time \(t\) we have \(|X(t)-Z(t)|\lesssim l+\psi|t-t'|\). Applying the calculation of \eqref{eq:WW} with \((a,v)=(l/\psi,\psi)\) therefore gives
\[
 C\frac{\psi^2}{q q'}\frac{b}{l}\,\cB_l(X,Z)
 \le C\psi\frac{b}{b_\circ}\,\cB_l(X,Z)
 \le C\psi\,\cB_{\max(l,B_3)}(X,Z),
\]
using \(\psi^2\le q q'\), \(l\psi\ge b_\circ\) on the slower ordinary edge, and the radius enlargement at the beginning of this subsection.
\end{proof}

\subsection{Integrating the two cycles}\label{s:twocore}

\begin{figure}[htbp]
\centering
\begin{tikzpicture}[>=Stealth, font=\footnotesize]
\begin{scope}[xshift=-0.20cm]
  \node[font=\footnotesize\bfseries] at (0,2.15) {(a) Two joined cycles};

  \coordinate (a1) at (-2.75,0.65);
  \coordinate (a2) at (-1.85,1.45);
  \coordinate (a3) at (-0.95,0.65);
  \coordinate (a4) at (-1.85,-0.15);
  \draw[figblue, line width=1.15pt] (a1) -- (a2) -- (a3) -- (a4) -- (a1);
  \node[figblue, font=\scriptsize] at (-1.85,0.65) {cycle~1};

  \coordinate (b1) at (0.95,0.65);
  \draw[figgray!90!black, line width=1.1pt] (a3) -- node[above=3pt, font=\scriptsize] {path (rule~\ref{it:leafrule})} (b1);

  \coordinate (b2) at (1.85,1.45);
  \coordinate (b3) at (2.75,0.65);
  \coordinate (b4) at (1.85,-0.15);
  \draw[figteal, line width=1.15pt] (b1) -- (b2) -- (b3) -- (b4) -- (b1);
  \node[figteal, font=\scriptsize] at (1.85,0.65) {cycle~2};

  \coordinate (lf) at (-2.75,-0.25);
  \draw[figgray!55, dashed, line width=0.9pt] (a1) -- (lf);
  \node[figgray!80, font=\scriptsize, below=1pt] at (lf) {leaf};

  \foreach \p in {a1,a2,a4,b2,b3,b4}{\fill[black] (\p) circle (2.0pt);}
  \draw[figgray!70, fill=white, line width=0.8pt] (lf) circle (1.8pt);
  \fill[figred] (a3) circle (2.5pt);
  \fill[figred] (b1) circle (2.5pt);
  \node[figred, font=\scriptsize, below=3pt] at (a3) {$o$};

  \node[font=\scriptsize, align=center, text=black!80] at (0,-1.18) {%
    Joined cycles, by~\ref{it:returnrule} and~\eqref{eq:throughh}\\
    $O(b^{-1}N^{\mu_0+2a'})$ (low) or $O((bQ)^{-2})$ (high)
  };
\end{scope}

\begin{scope}[xshift=7.35cm]
  \node[font=\footnotesize\bfseries] at (0,2.15) {(b) Three arms between junctions};

  \coordinate (u) at (-2.05,0.65);
  \coordinate (v) at (2.05,0.65);

  \coordinate (t1) at (-0.70,1.42);
  \coordinate (t2) at (0.70,1.42);
  \draw[figblue, line width=1.15pt] (u) -- (t1) -- node[above=1pt, font=\scriptsize] {long arm~1 ($\cB_\lambda$)} (t2) -- (v);

  \draw[figred, line width=1.25pt] (u) -- node[above=0pt, font=\scriptsize] {kept / direct arm} (v);

  \coordinate (m1) at (0,-0.15);
  \draw[figteal, line width=1.15pt] (u) -- (m1) -- (v);
  \node[figteal, font=\scriptsize, below=2pt] at (m1) {long arm~2 ($\cB_\lambda$)};

  \foreach \p in {t1,t2,m1}{\fill[black] (\p) circle (2.0pt);}
  \fill[figred] (u) circle (2.6pt);
  \fill[black] (v) circle (2.6pt);
  \node[figred, font=\scriptsize\bfseries, left=3pt] at (u) {$o$};
  \node[font=\scriptsize, right=3pt] at (v) {$v$};

  \node[font=\scriptsize, align=center, text=black!80] at (0,-1.18) {%
    Contract long arms by rule~\ref{it:pathrule}.\\
    High case via~\eqref{eq:WB2} or a speed gain, giving~\eqref{eq:hintegral}
  };
\end{scope}
\end{tikzpicture}
\caption{Rank-two core topologies in Section~\ref{s:twocore} (after pruning free leaves, \(\sum_v(\deg v-2)=2\)). In the low-weight case the joined cycles obey the displayed bound, while for three arms the complementary path may cost an additional factor \(N^{1/3}\) as in Lemma~\ref{l:intlow}. In case~\ref{it:twohigh}, the single heavy edge \(h\) is contracted into the marked vertex, whose root \(o\) on the core may lie at a junction (shown), inside a connecting bridge path, or in the interior of one arm while keeping the two physical trajectories of \(h\).}
\label{fig:twocore}
\end{figure}
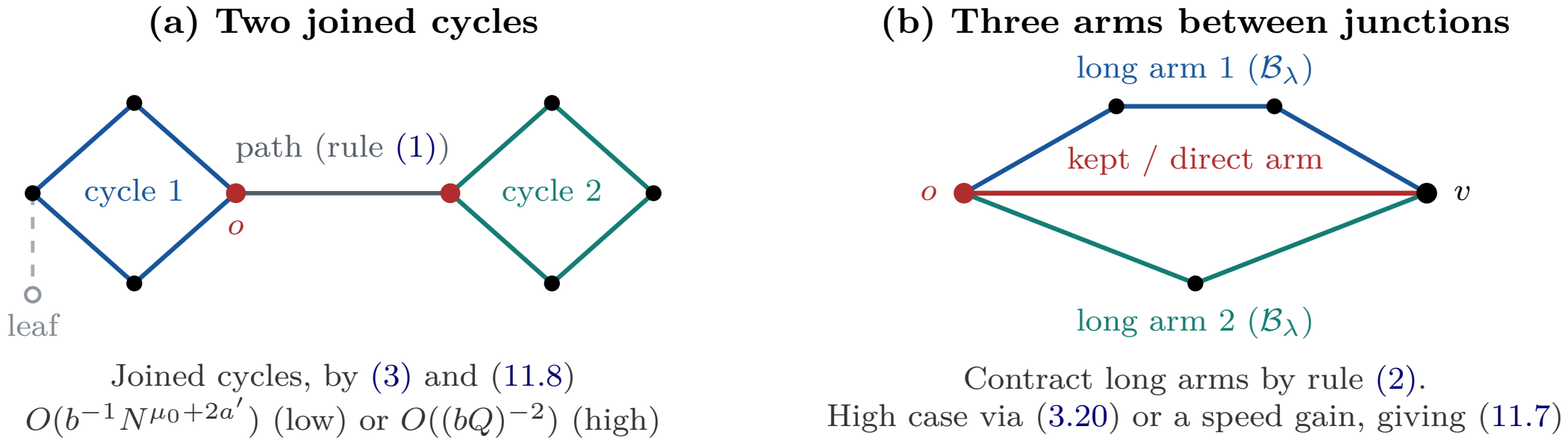

We now evaluate the model integral \(\mathcal I_2\) from \eqref{eq:twoint} in both regimes~\ref{it:twolow} and~\ref{it:twohigh}. After pruning free leaves, the rank-two core of \(D'\) has only two possible topologies (two joined cycles, or three arms between two junctions; see Figure~\ref{fig:twocore}), which we integrate using three elementary reduction rules derived from Section~\ref{s:twoest}.

Adopting the completion convention of Section~\ref{s:twoest}, we use three integration rules:
\begin{enumerate}[label=\textup{(\arabic*)}]
\item\label{it:leafrule} A test edge incident to a free leaf costs \(C\) by \eqref{eq:Wone}.
\item\label{it:pathrule} A simple path of at least two test edges with free internal vertices is bounded after integration by \(C\cB_\lambda\) on its endpoints, with \(\lambda\ge B_3\); if the path has at least three test edges, we may take \(\lambda=1\).
\item\label{it:returnrule} A simple cycle of test edges with one vertex prescribed and all other vertices free costs \(C/b\).
\end{enumerate}
Indeed, for any two successive test edges meeting at a free vertex, at least one satisfies \(P_e q_e\ge b_\circ\) by Lemma~\ref{l:pairkernel} (if neither is ordinary, the two edges join that vertex to opposite endpoints of \(h\)). Hence \eqref{eq:WW} produces a kernel of radius at least \(b_\circ\) with coefficient \(O(b/b_\circ)\), which enlarges to radius \(B_3\). Further integrations yield a radius-one kernel by the final estimate in the proof of Lemma~\ref{l:two}, and \(\cB_1\le |J|/b\). In the ordinary case one may start at any free internal vertex and retain the speed gain of Lemma~\ref{l:improvedtwo} throughout.

The core of a connected rank-two graph consists either of two cycles joined at a vertex or by a path, or of three internally disjoint paths (arms) between two junctions: after pruning leaves we have \(\sum_v(\deg v-2)=2\), so tracing chains of degree-two vertices leaves precisely these two structures. One-edge arms are called \emph{direct}.

\begin{lemma}\label{l:intlow}
In case~\ref{it:twolow} of Section~\ref{s:twomarks},
\[
 \mathcal I_2\preceq b^{-1}N^{1/3+\mu_0+2a'}.
\]
\end{lemma}

\begin{proof}
\emph{Step 1: Pruning leaves and selecting a wide-span cycle.}
Prune all leaves by rule~\ref{it:leafrule} and retain the fundamental cycle \(C_f\). Since the simple connected core has cycle rank \(2\), \(C_f\) has at most one chord (a direct arm, exhausting rank \(2\)); if such a direct arm cuts \(C_f\), replace \(C_f\) by whichever of the two resulting chordless subcycles (each of length at least \(3\)) has the larger time span, summing over the choices. Because their time intervals overlap at the direct edge, the retained cycle has span at least \(D(f)/2\), and its complement in the core has grounded cycle rank \(1\).

\emph{Step 2: Integrating the complement.}
Off the retained cycle, the remaining part of the core is either a second cycle (possibly attached by a connecting path), costing \(C/b\) by rules~\ref{it:returnrule} and~\ref{it:leafrule}, or a single arm of length at least two, costing \(C N^{1/3}/b\) by rule~\ref{it:pathrule} and Lemma~\ref{l:pairkernel}\ref{it:crudeB}.

\emph{Step 3: Summing over dyadic spans.}
By \eqref{eq:laglow}, the retained span lies between \(D_0/2\) and \(2c_0\), where \(D_0=(3G)^{-1}N^{-\mu_0-2a'}\). Partitioning into dyadic lower scales \(D_1=2^n D_0/2\le 2c_0\) (so \(2D_1\le 4c_0\le d_{\rm loc}\)), applying Lemma~\ref{l:lag} on each bin, and summing the geometric series \(C/D_1\) contributes \(\lesssim N^{\mu_0+2a'}\). Multiplying the two factors gives \(\mathcal I_2\preceq b^{-1}N^{1/3+\mu_0+2a'}\).
\end{proof}

\begin{lemma}\label{l:inthigh}
In case~\ref{it:twohigh} of Section~\ref{s:twomarks}, uniformly in the fixed pair,
\begin{equation}\label{eq:hintegral}
 \mathcal I_2\lesssim \frac{D_M}{(bQ)^2},\qquad
 D_M=\begin{cases}
  1, & M\le 1/2-\iota,\\
  N^{1/3}, & M>1/2-\iota.
 \end{cases}
\end{equation}
\end{lemma}

\begin{proof}
\emph{Step 1: Contracting \(h\) in the graph and rooting the core.}
Contract \(h\) solely at the graph level, retaining its two physical endpoint trajectories at their respective incidences. Parallel edges can then arise only at this marked vertex and must attach to opposite endpoints of \(h\). Root the core at \(o\), defined as the marked vertex if it lies on the core and as its attachment point on the core otherwise; in the latter case, hold \(o\) fixed and integrate the connecting path last by rule~\ref{it:leafrule}. Prune all other free leaves.

\emph{Step 2: Single cycles and joined cycles.}
We first show that any cycle with one prescribed vertex and all other vertices free costs
\begin{equation}\label{eq:throughh}
 \frac{C}{bQ}.
\end{equation}
Indeed, a return to the same physical trajectory costs \(C/b\lesssim C/(bQ)\) by rule~\ref{it:returnrule} (since the original graph is simple), whereas a path between the two endpoints of \(h\) (including a two-edge path) costs \(C\,\cB_\lambda(h)\le C/(bQ)\) by rule~\ref{it:pathrule} and Lemma~\ref{l:pairkernel}\ref{it:highB}. Furthermore, in the first range of \eqref{eq:tworanges}, specifying an edge of speed \(\psi\) on the cycle yields an extra factor \(C\psi\) in \eqref{eq:throughh}: integrate that edge with an adjacent edge at a free vertex via Lemma~\ref{l:improvedtwo} to obtain \(C\psi\,\cB_{\max(l,B_3)}\). If the cycle has length \(2\) between the endpoints of \(h\), Lemma~\ref{l:pairkernel}\ref{it:highB} gives \(C\psi/(bQ)\) directly; if its length is at least \(3\), collapsing \(\cB_{\max(l,B_3)}\) against one further incident edge at a free neighbour via the mixed bound of Lemma~\ref{l:two} (and \(\cB_1\le |J|/b\)) gives \(C\psi/b\lesssim C\psi/(bQ)\), after which the remaining free leaves peel off by rule~\ref{it:leafrule}.

If the core consists of two joined cycles (Figure~\ref{fig:twocore}(a)), integrating each cycle by \eqref{eq:throughh} and pruning any connecting path segments towards \(o\) by rule~\ref{it:leafrule} (including when \(o\) lies inside the connecting bridge, splitting it into two segments) yields \((C/(bQ))^2=C/(bQ)^2\), proving \eqref{eq:hintegral}.

\emph{Step 3: Three arms.}
Keep one arm containing \(o\) and let \(v\) denote a free junction. If \(o\) is a junction, keep a direct arm whenever one exists; if there are two direct arms, they attach to opposite members of \(h\), so keep the one opposite the attachment of the long arm. If \(o\) lies inside an arm, keep that arm, leaving both junctions free. In every case, simplicity of the original graph leaves two possibilities for the remaining two arms.

\emph{Two long arms.} Fix the opposite junction and integrate the interiors of both arms by rule~\ref{it:pathrule}, producing kernels \(\cB_1,\cB_2\) at \(v\). By the small-span argument at the start of this section, all three arms share one short covering interval; using the completion convention of Section~\ref{s:twoest}, enlarge to this interval once no endpoint restriction remains. Writing \(W\) for the incident test on the kept arm, Cauchy--Schwarz and \eqref{eq:WB2} give
\[
 \int W\,\cB_1 \cB_2\,\dd v_{\rm ph}
 \le \prod_{i=1}^2 \left(\int W\,\cB_i^2\,\dd v_{\rm ph}\right)^{1/2}
 \le \frac{C}{b^2}.
\]
Prune the remaining edges of the kept arm towards \(o\) by rule~\ref{it:leafrule}.

\emph{One direct and one long arm.} By construction these two arms share the same physical endpoints. Let \(\psi\) be the speed of the direct edge in the first range of \eqref{eq:tworanges}, and set \(\psi=1\) in the second. Contracting the long arm by rule~\ref{it:pathrule}, the resulting kernel on the direct test costs \(C D_M/(b\psi)\) by Lemma~\ref{l:pairkernel}\ref{it:betterB} and~\ref{it:crudeB}, respectively. The direct edge and the kept arm then form a cycle through \(o\) costing \(C\psi/(bQ)\) by \eqref{eq:throughh} (with its speed gain in the first range). Their product is \(O(D_M/(b^2 Q))\), which implies \eqref{eq:hintegral} since \(Q\) is bounded.
\end{proof}

\subsection{Large spans in a graph of rank two}\label{cycle:oldcycle}

\subsubsection{A large span with all weights small}

On the remaining part of the integral, some chord \(f\) satisfies \(\operatorname{span}(C_f)\ge c_0\). Retain \(t_f\) together with the time of any second chord \(g\) in Lemma~\ref{l:twoint}; there are boundedly many choices, even when \(f\) depends on the omitted times. The proof of Lemma~\ref{l:twoint} in case~\ref{it:twolow} uses the lower span bound only to restrict the domain of integration, and here we enforce the stronger fixed lower bound \(\operatorname{span}(C_f)\ge c_0\). Every test product satisfies \(p_i q_i\ge b_L\) by \eqref{cycle:lowb}.

Prune all free leaves. If a direct edge cuts \(C_f\), replace \(C_f\) by a chordless subcycle of span at least \(c_0/2\) as in Lemma~\ref{l:intlow}. The complement off the retained cycle is then either a second cycle (attached at a vertex or by a path) or a path between distinct vertices of the retained cycle. The path bounds are established next in Section~\ref{launch:sl:W}, and the second estimate in \eqref{launch:twocosts} then supplies the required bound including the bridge allowance.

\subsubsection{A path inside a low-weight specification}\label{launch:sl:W}

We use the notation \(W_{p_i,q_i}\) of Section~\ref{s:cycles}, with \(b_L=R_0 N^{-2\mu_0}\), \(p_i q_i\ge b_L\), and \(p_i\lesssim q_i\lesssim 1\). This estimate applies both to the omitted tested edge in the all-small case of Section~\ref{encounter:cyclic} and to the low-weight two-cycle argument just above. All comparison paths are unforced and the prescribed translation coordinates have already been converted to initial phases; their phase errors from the true histories on the prefix are \(o(\pp)\) (including bridge tolerances). We retain the admitting restrictions until the estimates below have been applied.

We claim a conditional cost
\begin{equation}\label{launch:W}
 \app b_L^{-2} N^{-\ud}
\end{equation}
for a path of bounded length \(m\ge 2\) between fixed endpoint phases, integrated over the edge times and all internal phases (for \(m=2\), we require distinct endpoints and the phase separation following \eqref{cycle:lowb}). If every consecutive time gap is sufficiently short that all times fall in a single local chart from a fixed finite cover, then Lemmas~\ref{l:two} and~\ref{l:path} give \(O(b_L^{-1})\) for \(m\ge 3\) (and for a cycle with one prescribed vertex); for \(m=2\), the endpoint separation allows us to integrate \(\calB_\lambda\) in dyadic shells, where the duration at radius \(r\) is \(O(N^{1/3} r)\), giving \(O(N^{1/3}/b_L)\) uniformly in \(\lambda\). Otherwise, we isolate a separated pair of consecutive tests at their common free vertex and integrate the remaining free ends at bounded cost.

For this separated pair, fix the first test time and integrate over the free phase there, paying spatial volume \(O(p_1^3)\) against the first test. At that spatial point, the set of velocities having phase difference at most \(C q\) from the second fixed outer path has volume at most \(C' q^3\) (valid at any time by bi-Lipschitz stability of unforced trajectories). On a dyadic phase shell of size \(q\), the second position test lasts at most \(C\min(1,p_2/q)\) on the whole time interval (including free shear), as in Section~\ref{s:cycles}, by the lower speed bound on the small position ball and bounded relative acceleration \(O(q)\). Since the second test requires \(q\lesssim q_2\), summing over shells costs \(C p_2 q_2^2\); including the test denominators yields
\begin{equation}\label{launch:crudeW}
 C p_2^{-2} q_2/q_1\le C b_L^{-2} q_2^3/q_1.
\end{equation}
Ordering the two edges so that \(q_2\le q_1\) handles \(q_2\le N^{-\ud}\). If both speeds exceed \(N^{-\ud}\) and \(\max(p_1,p_2)>\pz=N^{-4992/10000}\), placing the larger radius second in the first bound of \eqref{launch:crudeW} likewise proves \eqref{launch:W}.

There remains the case \(p_i\le\pz=o(\pp)\) and \(q_i>N^{-\ud}\) for \(i=1,2\). The portion where either time is negative is bounded by \eqref{launch:crudeW}, taking the negative time first and using its duration \(O(\pz N^{\ud})\) from Section~\ref{integral:negative}. For positive times, split according to whether the second phase difference satisfies \(q\le N^{-10\ud}\) or \(q>N^{-10\ud}\). The small shells give \(C p_2 N^{-20\ud}\) in place of \(C p_2 q_2^2\), proving \eqref{launch:W}. On the complement \(q>N^{-10\ud}\), the duration is \(O(p_2 N^{10\ud})\), and a necessary condition is that the varied flight launched from the first outer position with the same velocity hits within \(C\pz\) of the opposite path. Integrating over this velocity and the first time costs at most \(N^{-g_0'}\) by Section~\ref{launch:stops}. Indeed, at fixed outer paths, the longest admitting prefix for the first outer path supplies the comparison to the true label at every admissible first time; both outer paths are fixed unforced flights and the launch-point shift \(O(p_1)\) fits the tolerance. By Section~\ref{s:preimage}, the varied flight starts within \(o(s_N)\) of \(K_N\), so after shifting its preimage remains in \(\Uin\), and passing to the maximizing true parent costs only the gap to \(\Umid\). Integrating the first time and velocity jointly via \eqref{launch:launch} therefore gives
\[
 \app \frac{p_2 N^{10\ud-g_0'}}{p_2^3 q_1 q_2}
 \lesssim b_L^{-2} N^{11\ud-g_0'},
\]
which proves \eqref{launch:W}. Any chord integration over an enlarged time interval keeps its physical time restriction up to the prefix, as in Lemma~\ref{l:twoint}. If persistence enlarges a positive-time endpoint by \(O(p_i/q_i)\), we either retain the duration on the available side or pay the extra endpoint strip; in the final case above, that strip has length at most \(O(\pz N^{\ud})\) at the maximal prefix and is covered by \eqref{launch:crudeW}, with the bounded ordinary comparison extended smoothly past the prefix.

For the omitted repeated edge, multiply \eqref{launch:W} by the inverse allowance \(N^{\delta_A+\psi}\) and the two-visit factor \((R_0 N^{\mu_0})^4\) from \eqref{integral:twofree}. For the complementary path in the two-cycle integral, apply \eqref{launch:W} to the path or second cycle with its prescribed vertex held fixed; the chords and retained cycle cost \(N^{-2+24\mu_0+8\alpha+\delta_A}\) up to arbitrarily small losses by Lemmas~\ref{l:twoint} and~\ref{encounter:cycle}. Since \(b_L^{-2}=N^{1+4\mu_0}\), the two products are bounded, up to the same losses, by
\begin{equation}\label{launch:twocosts}
 \near N^{-1-\ud+8\mu_0+\delta_A+\psi},\qquad
 \near N^{-1-\ud+28\mu_0+8\alpha+\delta_A}.
\end{equation}
Both satisfy \eqref{launch:budget}, because \(\ud>28\mu_0+8\alpha+\delta_A+\psi+10\tau_*+12dG\) with strict slack for the loss in \(\near\).

\subsubsection{A large span with one large weight}

Retain one normalized chord time \(t_f\) with \(\operatorname{span}(C_f)\ge c_0\), summing over the boundedly many choices. By the selection in Proposition~\ref{p:selection}, every edge in the specification has weight at least \(N^{-4\alpha}\), so \(w_f^{-1}\le N^{4\alpha}\) whether or not \(f\) lies on the original seed cycle. Set
\begin{equation}\label{cycle:err0}
 P=R_0 N^{M/2+\tau_*},\qquad b_\circ=R_0 N^{-\mu_1}.
\end{equation}
Here \(P=o(Q)\) by \eqref{cycle:theta}. We divide into three cases.

\paragraph{Case 1. The cycle uses \(h\) and the other times have small diameter.}
Choose the diameter threshold smaller than both \(c_0/4\) and the constant \(D_*\) of Lemma~\ref{cycle:shortpath} (sufficiently small for all allowed path lengths); then \(t_h\) is separated from all other times by at least \(c_0/2\). Retain the fixed pair comparison and its initialization integral from Section~\ref{encounter:paircomp} and Lemma~\ref{l:anchorvolume}. With only one normalized chord, the calculation in Steps~1--3 of Lemma~\ref{l:twoint} yields the factors
\begin{equation}\label{cycle:chordone}
 C L^C N^{-1+12\mu_1+4\alpha},\qquad
 C N^{-M+\delta_A}.
\end{equation}
The first pays for the enlarged chord density of \(f\), using \(B_3=R_0 N^{3\mu_1}\) and \(p_f\ge b_\circ\) (so \(B_3/p_f\le N^{4\mu_1}\)); the second bounds the tree inverse. Instead of taking a supremum over the pair, we keep the integration over the pair initialization and the \(h\)-pin, and prune all remaining tree edges off the cycle by their masses. In deriving \eqref{cycle:chordone} after changing to comparison phases, we retain the common history restriction together with the single retained chord time; a projected necessity for the pair data, uniform on the initialization ball, can be applied before taking the volume ratio in Lemma~\ref{l:anchorvolume}.

Explicitly, after undoing any negative shear, the two phases at \((t_h)_+\) are the absolute initialization and its prescribed translate (equivalently, apply the unit-Jacobian free backward shear to both at \(t_h\)). At fixed time, the joint measure is dominated up to logarithms by a bounded absolute phase volume and the density of Lemma~\ref{cycle:isolated}, using the dyadic physical radius at the pin and \(\widehat q_h\asymp Q\) from isolation. Before undoing any shear, the spatial translation is \(O(p_h)\) (including at negative times), and no central-pin assertion is needed for this density. Actual negative-time pins satisfy \(|t_h|Q\lesssim p_h\) and \(|t_j|q_j\lesssim p_j\) by \eqref{integral:shear}, which persists under radius enlargement; we retain these restrictions when applying Lemma~\ref{cycle:isolated} and take \(\bar T<c/4\) for its fixed lag.

On the admitting set, the two ordinary flights through the initialization at \(t_h\) stay within \(C P\) in phase of the fixed comparison at its incident tests: the true impulse on \(h\) is \(\app R_0 N^{M/2}\) by the physical bounds, the other primitives are \(\app R_0 N^{\mu_1/2+\tau_*}\), and the comparison and initialization errors are \(O(R_0 N^{4\mu_1})\), so smooth stability (including on the negative shear) yields the claim. Moreover, the ordinary flights lie in the occupied neighbourhood at time \(0\) (verified on the witnessing prefix alone), and the indicator retained in Lemma~\ref{cycle:isolated} depends only on ordinary flights, which extend throughout \(J\).

All remaining path radii are at least \(b_\circ\), even in the high-weight range where some radius-speed products may be smaller. Substituting \(A=P\) and \(b_0=b_\circ\) into \eqref{cycle:nearstar} and using \eqref{cycle:theta} gives
\[
 \frac{P^3}{Q b_\circ^2}
 \app N^{M-2\iota+3\tau_*+2\mu_1}.
\]
Combining with \eqref{cycle:chordone}, the total contribution is at most
\begin{equation}\label{cycle:isocost}
 \near N^{-1+\delta_A+4\alpha+14\mu_1+3\tau_*}
 (N^{-M}+N^{-2\iota}),
\end{equation}
which yields the required saving (including for a triangle).

\paragraph{Case 2. The remaining times have a fixed spread and \(Q\le N^{-32\mu_1}\).}
If \(h\) lies off \(C_f\), the spread refers to the entire cycle. Apply the unforced comparison of Steps~2--4 of Proposition~\ref{p:twolarge} without the small-span parameter; the uniform error \(C P\) suffices. For true chord scales \(p,q\), set \(q'=q+P\) and enlarge the radius to \(\max(p,P)\) up to constants. By the same argument as in Proposition~\ref{p:twolarge}, the chord probability is bounded by the integral of its comparison test multiplied by
\begin{equation}\label{cycle:chb}
 C L^C\left(N^{-1+4\alpha}\frac{q'}{q}+(P q')^2\right).
\end{equation}
When \(p<P\), a single visit supplies a test interval of length \(c P/q'\) by stability of the unforced pair; choosing \(c\) small enough preserves both required fixed spreads (halving the thresholds if necessary), while the tree pins remain unchanged. After changing to the unforced comparison phases, apply Lemma~\ref{cycle:gain} to the second term if \(h\) lies on \(C_f\) (its pin speed is \(\asymp Q\) by isolation); if \(h\) lies off \(C_f\), pruning \(h\) yields its mass \(O(Q^2)\), which gives at least the same gain. On the first term, apply the separated-cycle bound without a speed gain. Including the tree inverse and using \(q\gtrsim N^{-1/3}\), we obtain at most
\[
 \near N^{-1+\delta_A+4\alpha+2\tau_*}
 \bigl(N^{-M}+N^{-1/6-M/2}+\sqrt{Q}\bigr).
\]
Since \(\sqrt{Q}\le N^{-16\mu_1}\), this suffices. Note that it was essential to apply the speed gain only to the term carrying \((q')^2\).

\paragraph{Case 3. The remaining times have a fixed spread and \(Q>N^{-32\mu_1}\).}
This case is treated at fixed observation times in Section~\ref{cycle:adjacent}, without any common-time shooting assertion across a velocity jump.

\subsection{Two neighbours of a weak deflection}\label{cycle:adjacent}

We now treat Case~3 of Section~\ref{cycle:oldcycle}, where
\[
 \hh_h\gtrsim N^{M-32\mu_1}/L^C,\qquad
 p_*\asymp\min r_h,\qquad
 \frac{1}{N p_* Q^2}\lesssim N^{-2\iota},\qquad
 \sigma=(t_h)_+.
\]
Here \(p_*\) is a fixed lower dyadic representative of the minimum distance on \(h\). We retain the time choice of Sections~\ref{s:spread} and~\ref{s:pairanchor} made prior to drawing the pins: if \(h\) was assigned the outer quantile, that interval still lies inside \(I_h[1/10,9/10]\) at this height; otherwise we use \(I_h^0\) or a subinterval of it. Hence \eqref{eq:centralspan} applies, giving \(|\sigma-\tau_h|\le C p_*/Q\) for the time \(\tau_h\) of minimum separation, and a pin radius \(\asymp p_*\). For negative \(t_h\), the initial time law gives \(|t_h|\lesssim p_*/Q\). The relative phase \((y,u)\) at \(\sigma\) is determined by the pin after undoing any negative shear.

\subsubsection{A prescribed force with a bounded velocity derivative}

Modify the Kepler comparison of \eqref{encounter:pinforce} smoothly outside the measured core: choose a smooth radial cutoff so that \(K_D(z)=K(z)\) for \(|z|\ge D\), \(K_D(z)=0\) for \(|z|\le D/2\), \(|K_D(z)|\le C D^{-2}\), and \(|\nabla K_D(z)|\le C D^{-3}\). For a sufficiently small fixed \(c>0\), define
\begin{equation}\label{cycle:clamp}
 D(t)=c(p_*+Q|t-\sigma|),\qquad
 z''=2K_{D(t)}(z)/N,\qquad
 (z,z')(\sigma)=(y,u).
\end{equation}
Set \(B_1(t)=-B_2(t)=K_{D(t)}(z(t))/N\) on positive times and \(0\) on negative times, ordered so that \(z''=B_1-B_2\) on positive times. This definition is independent of the completing prefix; only the comparison force is altered.

Put \(H=(N Q^3)^{-1/4}\). On the available part of \(|t-\sigma|\le H\), the short profile \eqref{pass:profile} and the central time bound give \(r_h(t)\ge c'(p_*+Q|t-\sigma|)\). Writing \(y_h\) for the true relative position, suppose \(|z-y_h|\le r_h/2\) on a segment starting at \(\sigma\). For \(c<c'/2\) the cutoff is inactive there; since the off-pair primitives are at most \(R_0 N^{2\mu_1}\), the proof of \eqref{encounter:Kerror} gives a velocity error \(O(R_0 N^{2\mu_1}+R_Q)=o(Q)\), and integrating from \(\sigma\) closes the position bootstrap. Beyond the core, within \(\ellb\) of \(\tau_h\), the profile bounds the true impulse by \(C/(N Q^2 H)\) since \(|\sigma-\tau_h|=O(p_*/Q)=o(H)\); farther out, \eqref{encounter:cellmass} and \eqref{encounter:unmarked} give \(C R_Q\sqrt{\ssw_h}\le C R_Q\). Meanwhile, the prescribed force beyond the core has mass at most \(C/(N Q^2 H)\lesssim R_Q\) by \eqref{cycle:clamp}. Consequently, the comparison under \(E+B_i\) from the measured phases, propagated across the other tree pins under \(E\), incurs phase errors at most
\begin{equation}\label{cycle:acc}
 P_c=R_0 N^{24\mu_1}.
\end{equation}
Indeed, \(R_Q\lesssim R_0 N^{16\mu_1}\), while the remaining primitive and bridge errors are smaller than \(P_c\) with room to sum over the bounded tree. The same propagation works from the original measured root: at a fixed \(h\)-pin the two forces \(B_i\) are prescribed independently of that root, so the comparison is defined by successive flow and translation along the tree, and its phase at time \(0\) at every vertex lies in the smaller neighbourhood on the admitting set.

For \(i=1,2\), the prescribed forces satisfy
\begin{equation}\label{cycle:force}
 \int_J |B_i|\,\ddt\lesssim \frac{1}{N p_* Q}\app R_0 N^{M/2},\qquad
 \int_J |t-\sigma|\,|B_i(t)|\,\ddt\lesssim \frac{L}{N Q^2},\qquad
 \int_J \norm{D_u B_i(t)}\,\ddt\lesssim \frac{1}{N p_* Q^2}.
\end{equation}
The first two bounds follow directly by integrating the cutoff estimate. For the third, the variation \(D_u z\) obeys \(|D_u z(t)|\le C|t-\sigma|\) uniformly over all pin parameters (not merely those admitted by the history): dividing the variational integral equation by \(|t-\sigma|\) and applying Gronwall's inequality in either time direction gives a total coefficient at most
\[
 \frac{C}{N}\int_0^\infty \frac{s}{(p_*+Q s)^3}\,\dds
 \lesssim (N p_* Q^2)^{-1},
\]
and the same integral yields the third bound in \eqref{cycle:force}. Keeping the derivative uniform across the entire velocity ball avoids any connectedness assumption on the admitted velocity set.

\subsubsection{Reduction of the cycle integral}

Retain the normalized chord time as in \eqref{cycle:chordone}, enlarging its radius to \(\max(p_f,P_c)\) for the comparison \eqref{cycle:acc}. Since \(p_f\ge b_\circ\), enlarging the density costs at most \(C N^{75\mu_1}\), while the speed tolerance is unchanged up to constants because \(P_c=o(N^{-1/3})\). Including the inverse factor, the prefactor is at most
\begin{equation}\label{cycle:preCost}
 \app N^{-1-M+\delta_A+4\alpha+75\mu_1}.
\end{equation}
At fixed times, hold the \(h\)-translation fixed and change the root variable to one member's comparison phase at \(\sigma\); since the forces \(B_i\) are prescribed once the translations are fixed, this map has unit absolute Jacobian. Orienting the two components of \(D_A\setminus\{h\}\) outward from the members of \(h\) and replacing each remaining translation in parent-first order by the child's phase at time \(0\) (as in Step~4 of Proposition~\ref{p:twolarge}), each diagonal block is a translation followed by volume-preserving transport up to an orientation sign, so the combined map is triangular with unit absolute Jacobian. Prune the off-cycle leaves. If \(h\) lies off the cycle, shift the phase variable of the contracted pair to its incidence towards the cycle; with the \(h\)-pin fixed, passing to either member at any fixed time preserves phase volume, and the relative pin has total mass \(\app Q^2\).

Suppose first that \(h\) lies off \(C_f\). Then at most one vertex on \(C_f\) carries a prescribed force. For the Hilbert--Schmidt bound \eqref{encounter:HS} at that vertex, measure its two copies at the first observation time (which is volume preserving). By \eqref{cycle:force}, the separation condition at the second time with tolerance \(r\) is controlled by the unforced condition with tolerance \(C(r+R_0 N^{M/2} L^C)\). The analogue of the integrated square bound \eqref{encounter:HSlong} therefore incurs at most an extra factor
\[
 \near (1+R_0 N^{M/2}/b_\circ)^3
\]
on separated lags, in either order of the two observations. On short lags the full-rank comparison with the same prescribed force in both copies is unchanged, and the operator-norm bound uses only phase volume. Because at most one Hilbert--Schmidt factor involves that vertex (and the pin and force remain fixed while integrating the cycle times), the separated-cycle estimate loses at most \(\near N^{3M/4+3\mu_1/2}\), which still suffices against \eqref{cycle:preCost}.

Suppose now that \(h\) lies on \(C_f\). After pruning leaves, each endpoint of \(h\) has exactly one other incident test on \(C_f\), at times \(s_1,s_2\). At fixed times, keep both positions at \(\sigma\) and set
\begin{equation}\label{cycle:eff}
 \widetilde v_i=v_i+\int_\sigma^{s_i} B_i(t)\,\ddt,
\end{equation}
where \(v_i\) is the comparison velocity at \(\sigma\). At fixed relative position we have \(u=v_1-v_2\), so by \eqref{cycle:force} the map \((v_1,v_2)\mapsto(\widetilde v_1,\widetilde v_2)\) differs from the identity by a map with Lipschitz constant at most \(C N^{-2\iota}\). For all large \(N\), it is therefore injective with absolute inverse Jacobian at most \(2\), uniformly over every pair of times \((s_1,s_2)\) (including when \(s_1\) and \(s_2\) lie on opposite sides of \(\sigma\)).

Consider the unforced flights launched from these modified phases at \(\sigma\). At time \(s_i\), their position and velocity differences from the prescribed flights are at most \(C L/(N Q^2)\): omitting the smooth field \(E\), the velocity difference at \(s_i\) vanishes by \eqref{cycle:eff}, and reversing the order of integration in the velocity tail bounds the position difference throughout the interval between \(\sigma\) and \(s_i\) by \(\int |t-\sigma|\,|B_i(t)|\,\ddt\); reinstating \(E\) adds at most a fixed multiple of this bound to both the position and terminal velocity differences via Gronwall's inequality. Since \(Q>N^{-32\mu_1}\), this discrepancy is \(o(b_\circ)\), so both other incident tests are preserved up to constants without further power loss. The position constraint on \(h\) is unchanged at \(\sigma\), while for negative \(t_h\) the shift after shear is \(O(|t_h|Q)\lesssim p_*\) and the velocity difference stays \(O(Q)\). Moreover, \eqref{cycle:force} and \(1/(N p_* Q^2)\lesssim N^{-2\iota}\) imply that the total impulse is \(O(Q N^{-2\iota})=o(s_N)\), so backward stability places the new initial phases in \(\Uout\) starting from the smaller neighbourhood above. Consequently, the old upper density for \(h\) (at most \(C L^C/(p_*^3 Q)\) at its scales) is dominated by the ordinary unforced test with enlarged constants; for negative \(t_h\) the two free shears have unit Jacobian, and no time derivatives are taken.

The resulting integrand is a product of unforced cycle tests on independent phases, integrated over the same times with fixed positive span. Even though the change of variables \eqref{cycle:eff} depends on \((s_1,s_2)\), the upper bound exhibits only the ordinary time dependence of the tests. The separated-cycle lemma therefore yields \(\near 1\), and \eqref{cycle:preCost} suffices, completing Case~3.

We verify that both regimes meet the budget \eqref{encounter:budget}. In the large-span estimates of Section~\ref{cycle:oldcycle}, the smallest positive gain before the small losses in \(\near\) is at least \(16\mu_1\) in the small-speed case, while the large-speed case just proved leaves at least \(M/4-77\mu_1\); for \eqref{cycle:isocost} we use \(2\iota>10^4\mu_1\). Together with \(\delta_A+12dG+20\tau_*+100G\vartheta<\mu_1/100\) and the remaining parameter inequalities of Section~\ref{encounter:tests}, every gain is strictly positive; after fixing all powers, the finitely many losses absorbed in \(\near\) (arising on bounded paths, specifications, or a fixed number of cut edges) are taken sufficiently small. The large-size estimates continue to use the original stamp masses, crude mark bounds, and the integral of Lemma~\ref{encounter:inflate} on enlarged weak edges.

\subsection{Conclusion for cycle tests}\label{s:twoend}

Combining the small-span reduction of Lemma~\ref{l:twoint} with Lemmas~\ref{l:intlow} and~\ref{l:inthigh}, together with the large-span bounds of Sections~\ref{cycle:oldcycle} and~\ref{cycle:adjacent}, completes the proof of the cycle bound.

\begin{proposition}\label{p:cycles}
On the initial events of Section~\ref{s:plain}, the probability of any cycle occurrence at \(s\) is \(O(N^{-c_{\rm cyc}})\) for some constant \(c_{\rm cyc}>0\).
\end{proposition}

\begin{proof}
The large-span contribution was bounded in Sections~\ref{cycle:oldcycle} and~\ref{cycle:adjacent}. For the small-span part, after Propositions~\ref{p:twolarge} and~\ref{p:nearanglecycle}, only cases~\ref{it:twolow} and~\ref{it:twohigh} of Section~\ref{s:twomarks} remain. Substituting Lemmas~\ref{l:intlow} and~\ref{l:inthigh} together with \(b^{-1}=R_0^{-1}N^{5\mu}=N^{1/2+5\mu}\) into \eqref{eq:twofactor} gives:
\begin{itemize}
 \item in case~\ref{it:twolow},
 \[
  N^{-2+24\mu_0+8\alpha+\delta_A}\cdot N^{1/2+5\mu_0}N^{1/3+\mu_0+2a'}
  = N^{-1+8\alpha+\delta_A-1/6+30\mu_0+2a'};
 \]
 \item in case~\ref{it:twohigh},
 \[
  N^{-2+24\mu_1+8\alpha+\delta_A}\cdot N^{-M}Q^2\cdot\frac{D_M}{(N^{-1/2-5\mu_1}Q)^2}
  = N^{-1+8\alpha+\delta_A+34\mu_1-M}D_M.
 \]
\end{itemize}
In case~\ref{it:twohigh}, we have \(N^{-M}D_M\le N^{-\mu_0/2}\) for large \(N\), since \(M\ge\mu_0/2\) in the first range of \eqref{eq:tworanges} (where \(D_M=1\)) and \(M-1/3>1/6-\iota>\mu_0/2\) in the second (where \(D_M=N^{1/3}\)). By \eqref{eq:mus} and \eqref{eq:morepowers} (using \(a'<\alpha\), \(100\lambda\le\lambda_*\), \(\delta_A=500(G+1)^3\alpha\), and \(d\le 2\lambda\)),
\[
 8\alpha+\delta_A+2a'+10\tau_*+12dG<\mu_1,
 \qquad
 30\mu_0+\mu_1<\frac{1}{6},
 \qquad
 35\mu_1<\frac{\mu_0}{2}.
\]
Hence both cases satisfy \eqref{eq:targetcost} (since \(n_A\le G\)). Applying Proposition~\ref{p:seedprob} and taking the finite union bound over the parameter list \((b',a',k')\) of Section~\ref{s:sync} gives the desired bound: by \eqref{eq:outsidepay} and Step~3 of Proposition~\ref{p:seedprob}, the total probability is \(O(L^C N^{-9\tau_*+\epsilon})\), so any fixed \(0<c_{\rm cyc}<9\tau_*-\epsilon\) suffices.
\end{proof}

\section{Convergence of the particle system}\label{sec:part4}

We now assemble the deterministic and probabilistic estimates of Sections~\ref{sec:part1}--\ref{s:twocycles} to complete the proof of Theorem~\ref{thm:main}. In Section~\ref{s:combine} we fix the parameter hierarchy, sum the exceptional probabilities of the initial, rank, and specified-graph events, and deduce the mean-squared trajectory bound with the original labels (Proposition~\ref{p:rates}). Section~\ref{s:limits} converts this trajectory estimate into sharp rates for the empirical measure in \(W_2\) and for both energies (Proposition~\ref{p:limits}). Section~\ref{s:tv} establishes the total-variation bound for \(k\)-particle marginals via a product comparison and block test (Proposition~\ref{p:tv}), after which we conclude the proof of Theorem~\ref{thm:main}.

\subsection{Convergence with the original labels}\label{s:combine}

Fix \(f_0\) as in Theorem~\ref{thm:main} and \(0<\varepsilon<1/12\), independent of the graph parameter \(\epsilon\). Assume \(0<T\le 1\), \eqref{eq:weightmass}, \eqref{eq:weightelastic}, \eqref{eq:weightreturn}, and the existence of a classical solution with the stated bounds and symmetric field derivative, as verified in Section~\ref{s:classical}.

\begin{proposition}\label{p:rates}
For this fixed interval there exist constants \(d_*>0\) and \(C<\infty\), independent of \(N\), such that with probability at least \(1-C N^{-d_*}\) under the unconditioned product law \(f_0^{\otimes N}\), the bounds \eqref{eq:truebounds} hold on \([0,T]\) and
\begin{align}
 \frac{1}{N}\sum_i e_i^2 &\le N^{-1+\varepsilon},\label{eq:strong}\\
 e_i &= \sup_{0\le t\le T}\left(
  |X_i(t)-Y_i(t)|+|V_i(t)-U_i(t)|+
  \left|\int_0^t \big(V_i'(u)-E(u,X_i(u))\big)\,\dd u\right|
 \right).\notag
\end{align}
\end{proposition}

\begin{proof}
We first fix the parameter hierarchy, then bound the exceptional probability of the stopping and graph-selection tests, and finally deduce the trajectory bound \eqref{eq:strong} on the complementary good event.

\medskip
\noindent\emph{Step 1: Parameter selection order.}
Fix the field and support bounds on \([0,T]\). Choose \(\ell_0\) with \(2L_0\ell_0^2\le 1/2\), then \(4\ellb\le\ell_0\) and \(J_0=\lceil T/\ellb\rceil+2\) as in Lemma~\ref{pass:short}. The ranks are chosen before the fine group size, and the graph weights before the counting cutoff:
\begin{enumerate}[label=\textup{(\arabic*)}]
\item \emph{Coarse exponents and rank cutoffs.} Choose the coarse exponents \(\gamma_0,\beta_0,\alpha_0\) from Section~\ref{s:paths}; the associated constant \(M_0\) depends only on the coarse group bounds and is therefore independent of \(C_*\) and \(A_0\). Setting \(d_0=10^{-6}\eta\), fix the global rank cutoffs \(r_*,K_h,K_*,G,R\) as in Section~\ref{s:count} (noting that \(G,R>K_*\) are independent of \(\delta\), and that Section~\ref{sec:part1} uses the distinct symbols \(G_0=1\) and \(R_{\mathrm{pr}}\)).
\item \emph{Graph weights and dominant-edge scales.} With \eqref{eq:mus} in place, set \(\lambda_*=100\lambda\) and \(\zeta=10\lambda\). Choose \(\lambda>0\) small enough for Sections~\ref{s:local} and~\ref{s:sync}, the first inequality of \eqref{eq:morepowers}, and \(G(\zeta+24\lambda)<d_0/200\); this fixes \(\rho_*,\sigma,\rho,a\). Choose \(\alpha\) subject to the uniform restriction of Section~\ref{s:dominant}, \eqref{eq:costsmall}, and \eqref{eq:morepowers}. Next take \(\psi\) small enough that \eqref{encounter:fine} and the per-mark inequality below hold, choose \(\delta_*,\delta\) as in Section~\ref{encounter:tests}, and then choose \(\nu_1\).
\item \emph{Coordinate lists and reduction thresholds.} Take \(\nu_1\) small enough that the same inequalities and the hypotheses of Sections~\ref{s:local} and~\ref{s:pins} hold. From each \(\nu\) select successively
\[
 b_j,\qquad k_j=\lceil 10^4(G+1)^2/b_j\rceil,\qquad
 a_j<\min(b_j,\alpha/k_j),\qquad b_{j+1}\ \text{(or finally \(\nu'\))},
\]
using \eqref{eq:coordpowers} with a factor of two to spare for \(\epsilon\) across all \(G+1\) lists; this fixes \(b_{\min},b_+,k_{\max}\). Then choose \(\tau_*\) followed by \(\eta_0\) according to \eqref{eq:morepowers}, and fix \(k_{\rm lim}\) as in Section~\ref{s:reduce}.
\item \emph{Fine group size and tree scales.} Choose \(\epsilon,\gamma,d_2>0\) satisfying \eqref{eq:morepowers}, the conditions of Sections~\ref{s:bulk}, \ref{s:local}, \ref{s:dominant}, \ref{s:reduce}, \ref{s:external}, \ref{s:pins}, and~\ref{s:restore}, and \(4\gamma<\varepsilon\). Set \(\beta=\gamma/2\), fixing the fine group size, and choose \(k_1\) in \eqref{eq:smalltree} large enough to cover \(k_{\rm lim}\), \eqref{eq:largertree}, and both applications of Proposition~\ref{p:bulk} (invoking Sections~\ref{s:weights}--\ref{s:net} with \(G_0=1\) in \eqref{eq:smallgroup}).

With both group bounds fixed, take the isolation threshold \(\epsilon_0\) small enough for Lemma~\ref{pass:short}. The speed and impulse constants of Section~\ref{s:pulse} are independent of \(A_0\) for large \(N\), and this choice leaves \(\ellb,J_0\) unchanged.
\item \emph{Graph constants and path lengths.} Take \(B\) large enough for the graph estimates, including Lemma~\ref{l:tails}, Proposition~\ref{p:terminal}, \eqref{eq:smalltree}, \eqref{eq:boundarysum}, \eqref{eq:seedlower}, Proposition~\ref{p:selection} with \(d_1=d_2\), and the support bounds of Sections~\ref{s:external} and~\ref{s:diagonal} (all lower thresholds on \(B\) are independent of \(c\) and \(C_*\)). Choose \(c\in(0,1)\) small enough for Proposition~\ref{p:selection}, determining \(C_*=5+4/c^2\). Choose \(C_{10}\) in Section~\ref{s:pins} to accommodate up to \(k_{\rm lim}\) prescribed sets, and take \(C_9\ge C_{10}+6\) large enough for all path lengths in Sections~\ref{s:jacobian} and~\ref{s:vol}.
\item \emph{Factorial control and final choice of \(N\).} Since the constants multiplying \(A_0 L\) per distinct exterior edge are independent of \(A_0\), choose \(A_0\) small enough that \eqref{eq:factorials} holds throughout Sections~\ref{s:external}--\ref{s:diagonal}. Apply the summation rule following \eqref{eq:bigtreetail} with \(\tau=\min(\delta/2,d_0/100,\tau_*)\), and finally take \(N\) sufficiently large.
\end{enumerate}

\paragraph{Compatibility with the launch tests.}\label{launch:end}
Choose the later powers so that each loss on an individual mark is smaller than \(\ud/10\); in particular require
\[
 \vartheta+12\brr+20\gapd+6\psi<\ud/10,
\]
which is compatible with the later-power choices of Section~\ref{encounter:tests}. Once the bounded graph sizes are fixed, take the common lower lag in \eqref{launch:launch} smaller than the finitely many fixed lag cutoffs needed above, permitting their stated reductions, and take the target bounds large enough for the comparisons on this list (they depend only on the group bounds, field bounds, and fixed graph parameters). Neither \(\eta\) nor any graph power depends on a constant from Section~\ref{sec:flights}, and we use the nested neighbourhoods of Section~\ref{weights:proof}.

\medskip
\noindent\emph{Step 2: Exceptional probability.}
Intersect the initial events with the two probe events and the mass restriction \eqref{weights:sn}; their combined failure probability is \(O(N^{-d_{\rm i}})\) for some \(d_{\rm i}>0\). Use the common first stopping occurrence of Section~\ref{s:plain}, including its separate date \(\ellb\). After the size summation of Section~\ref{s:count}, the three bounds for the rank sums in Proposition~\ref{p:plain} yield probability \(O(N^{-\min(\delta/2,d_0/4)})\) for a rank equality. For a specified test, the same summation uses a clipped charge on the large-size tail and the uniform section bound \eqref{eq:outsidepay} across all sizes.

For a specified occurrence we apply \eqref{encounter:budget} or \eqref{launch:budget}, which are uniform in the exterior; in particular, \eqref{launch:medium} and \eqref{launch:large} cover the two additional launch tests. For exterior rank \(j\), the exterior estimate \eqref{eq:outsidepay} follows by pruning when \(j=0\) and by the conditional mark or chord gain when \(j>0\), while the specified inverse cancels the internal bridge cost. Since \(n_b-n_A\le j<G\), after labelling the exponent of \(N\) in Step~3 of Proposition~\ref{p:seedprob} is at most
\[
 \epsilon+\tau_*+(\alpha+\zeta)j+12d(n_b-n_A)
 -\tfrac{1}{2}d_0\ind_{\{j>0\}}-10\tau_*
 \le \epsilon-9\tau_*<0,
\]
where \(d\) is the bridge exponent and \(\epsilon\) is the graph parameter. The losses from integrated returns are already absorbed in the strict margins of the internal bounds. Summing over the finitely many types and paying the fixed powers of \(1+L\) (including \((1+L)^{2G}\) from \eqref{eq:countchoices}) therefore leaves a fixed negative power of \(N\).

Combining these estimates with the initial events gives total failure probability \(O(N^{-d_*})\) for some \(d_*>0\). Choose \(d_*>0\) smaller than all the resulting exponents, including \(c_{\rm fan}\) and \(c_{\rm cyc}\) from Propositions~\ref{p:fan} and~\ref{p:cycles}, and require also \(d_*\le\min(\delta/4,1/3,\varepsilon)\) for Section~\ref{s:limits}; the strict margins absorb all fixed logarithmic factors. On the complementary good event, \(\wt_e\ge w_e\) holds up to \(T\) for every edge (including every marked edge).

\medskip
\noindent\emph{Step 3: Trajectory error.}
On the complementary good event (Borel measurable by Section~\ref{s:plain}), none of the stopping tests triggers, so \(s=T\) and \eqref{eq:rankcontrol} holds at \(s=T\). Section~\ref{s:dominant} then verifies hypotheses~\ref{it:tree}--\ref{it:arms} of Proposition~\ref{p:bulk} at \(s=T\), yielding the trajectory bounds \eqref{eq:truebounds} on \([0,T]\). Moreover, summing over all single-edge graphs (which have rank \(0\) or \(1\) and \(u=0\)) in \eqref{eq:rankcontrol} gives, for \(N\ge 3\) (so \(L\ge 1\)),
\[
 \sum_{i<j} w_{ij}(T)\le \sum_{i<j}\wt_{ij}(T)
 \le e^{1/(c^2 L)}\bigl(Z_0(T)+Z_1(T)\bigr)
 \lesssim N^{1+\delta}.
\]
In \eqref{eq:remainder}, we have \(C_1 L\sqrt{h}\,\rho(t)\le C_1 L^{3/5}\exp(L^{4/5})N^{-1/2+\gamma}\le N^{-1/2+2\gamma}\) for large \(N\) (since \(t\le T\le 1\) and \(L^{4/5}=o(L)\)). Restoring the at most \(K_0-1\) strong neighbours of \(i\) via Cauchy--Schwarz and \eqref{eq:trace} (using \(A_0\le 1\) and \(w_{ij}(T)\ge 0\)) yields
\[
 D_i^2:=\sup_{0\le t\le T}\left|\int_0^t\big(V_i'(u)-E(u,X_i(u))\big)\,\dd u\right|^2
 \lesssim N^{-1+4\gamma} + \frac{L}{N}\sum_{j\neq i} w_{ij}(T).
\]
Subtracting the characteristic equations (which share the same initial phase) bounds \(|X_i(t)-Y_i(t)|+|V_i(t)-U_i(t)|\) by \(D_i\) plus \((1+L_0)\) times its time integral over \([0,t]\), so Gronwall's inequality gives \(e_i\lesssim D_i\). Averaging over \(i\) therefore gives
\[
 \frac{1}{N}\sum_i e_i^2
 \lesssim N^{-1+4\gamma}+\frac{L}{N^2}\sum_{i<j} w_{ij}(T)
 \lesssim N^{-1+4\gamma}+L N^{-1+\delta}
 = o(N^{-1+\varepsilon}),
\]
which proves \eqref{eq:strong}. Increasing the constant \(C\) covers the finitely many remaining values of \(N\).
\end{proof}

\subsection{Empirical measures and both energies}\label{s:limits}

We work with the kinetic and potential energies per unit mass:
\begin{align*}
 \kin_N(t)&=\frac{1}{2N}\sum_i|V_i(t)|^2,&
 \pot_N(t)&=\frac{1}{N^2}\sum_{i<j}\frac{1}{|X_i(t)-X_j(t)|},\\
 \kin_f(t)&=\frac{1}{2}\iint |v|^2 f_t(x,v)\,\dd x\,\dd v,&
 \pot_f(t)&=\frac{1}{2}\iint\frac{\rho_t(x)\rho_t(y)}{|x-y|}\,\dd x\,\dd y,
 \qquad \rho_t(x)=\int f_t(x,v)\,\dd v.
\end{align*}

\begin{proposition}\label{p:limits}
With \(T,\varepsilon\) as in Proposition~\ref{p:rates} and decreasing \(d_*>0\) if necessary, there exist constants \(c_1>0\) and \(C<\infty\) such that with probability at least \(1-C N^{-d_*}\), for all \(0\le t\le T\),
\begin{align}
 c_1 N^{-1/6}\le W_2(\mu_N(t),f_t) &\le C N^{-1/6}, \label{eq:emprate}\\
 |\kin_N(t)-\kin_f(t)|+|\pot_N(t)-\pot_f(t)| &\le N^{-1/2+\varepsilon}. \label{eq:energyrate}
\end{align}
Moreover, the time supremum of \(W_2^2(\mu_N(t),f_t)+|\kin_N(t)-\kin_f(t)|+|\pot_N(t)-\pot_f(t)|\) converges to \(0\) in \(L^p\) for every \(1\le p<3\).
\end{proposition}

\begin{proof}
\emph{Transport.}
Balls of radius \(2c_1 N^{-1/6}\) centred at the \(N\) particles carry at most \(|B_1^6|(2c_1)^6\|f_0\|_\infty\) of the transported density \(f_t\), where \(B_1^6\) is the unit ball in \(\R^6\). Choosing \(c_1>0\) so that this mass is at most \(1/2\), the remaining mass travels at least \(2c_1 N^{-1/6}\) in every coupling, which yields the lower bound in \eqref{eq:emprate}.

For the upper bound, set \(D_N=W_2^2(\mu_N(0),f_0)\). Pushing an optimal initial coupling along the Vlasov flow and then coupling by label, uniform Lipschitz stability together with \eqref{eq:strong} bounds \(\sup_{0\le t\le T} W_2(\mu_N(t),f_t)\) by \(C\sqrt{D_N}+N^{(-1+\varepsilon)/2}\) on the event of Proposition~\ref{p:rates}. It therefore suffices to show
\begin{equation}\label{eq:partition}
 \E D_N\lesssim N^{-1/3},\qquad \operatorname{Var}(D_N)\lesssim N^{-1}.
\end{equation}
Partition a fixed cube containing \(\supp f_0\) dyadically down to level \(m\) with \(2^m\asymp N^{1/6}\); match mass within each smallest cube and then match excesses to deficits inside successive parent cubes. Because finer matches preserve signed discrepancies, the mass transferred between children at level \(j\) is at most half the sum of the absolute discrepancies at level \(j\), whose expectation is at most \((2^{6j}/N)^{1/2}\) by binomial variance and Cauchy--Schwarz. Multiplying by the squared parent diameters gives
\[
 \E D_N\lesssim 2^{-2m}+N^{-1/2}\sum_{j=1}^m 2^{-2j}2^{3j}
 \lesssim N^{-1/3}
\]
(see also \cite{fg,wb}). Replacing one initial sample redirects mass \(1/N\) at squared transport cost \(O(1/N)\) in either direction; the Doob martingale revealing the \(N\) samples has increments bounded by this oscillation, so summing their second moments yields \(\operatorname{Var}(D_N)\lesssim N^{-1}\) and proves \eqref{eq:partition}. By Chebyshev's inequality, \(D_N\le C N^{-1/3}\) holds outside an event of probability \(O(N^{-1/3})\).

\emph{Energy.}
Set \(B(t)=(2N)^{-1}\sum_i|U_i(t)|^2-\kin_f(t)\). Both \(B\) and \(B'\) are centred averages of bounded independent observables (with summands \(U_i\cdot E(t,Y_i)\) before centring for \(B'\)), so
\[
 \left\|\sup_{0\le t\le T}|B(t)|\right\|_2
 \le \|B(0)\|_2+\int_0^T\|B'(t)\|_2\,\dd t
 \lesssim N^{-1/2}.
\]
On the good event of Proposition~\ref{p:rates}, bounded speeds and \eqref{eq:strong} add at most \(C N^{(-1+\varepsilon)/2}\) to the kinetic energy error. For the potential energy, only the initial time is needed: draw a uniform random permutation of \(\{1,\dots,N\}\) independently of the sample and average \(|X_i(0)-X_j(0)|^{-1}\) over \(\lfloor N/2\rfloor\) disjoint consecutive pairs. For \(N\ge 2\), the conditional expectation of this average given the sample is \(2N\pot_N(0)/(N-1)\). Unconditionally, the summands are independent with mean \(2\pot_f(0)\) and bounded \(p'\)-th moments for every \(1\le p'<3\), by local integrability of \(|x|^{-p'}\) against the bounded spatial density. Conditional Jensen's inequality (absorbing the \(O(N^{-1})\) bias and using bounded initial speeds) therefore yields
\[
 \|\pot_N(0)-\pot_f(0)\|_2\lesssim N^{-1/2},\qquad
 \sup_N\|\mathcal M_0\|_{p'}<\infty,\qquad
 \mathcal M_0=1+\kin_N(0)+\pot_N(0).
\]

Both total energies are conserved: for the continuum system, the continuity equation and \(\nabla|x|^{-1}=-K(x)\) give \(\pot_f'=-\int E\cdot\bigl(\int v f_t\,\dd v\bigr)\,\dd x=-\kin_f'\). Consequently, \(\sup_{0\le t\le T}|\pot_N(t)-\pot_f(t)|\) is bounded by \(|\pot_N(0)-\pot_f(0)|+2\sup_{0\le t\le T}|\kin_N(t)-\kin_f(t)|\). Applying Chebyshev's inequality at scale \(N^{(-1+\varepsilon)/2}\) to the two random errors incurs probability \(O(N^{-\varepsilon})\), giving \eqref{eq:energyrate} for large \(N\) after absorbing fixed constants. Intersecting the good events, taking \(d_*\le\min(1/3,\varepsilon)\), and increasing \(C\) for smaller \(N\) proves \eqref{eq:emprate}--\eqref{eq:energyrate}.

\emph{Moments.}
Nonnegativity of the potential energy and energy conservation give \(N^{-1}\sum_i|V_i(t)|^2\le 2\mathcal M_0\); integrating in time and applying Cauchy--Schwarz yields the same bound up to a constant for the mean-squared positions. The product coupling therefore bounds \(W_2^2(\mu_N(t),f_t)\) by \(C\mathcal M_0\) uniformly on \([0,T]\). The time supremum in the proposition is measurable by continuity and dominated by \(C\mathcal M_0\); its convergence in probability together with the uniform \(L^{p'}\) bound for \(p<p'<3\) implies convergence in \(L^p\) by uniform integrability.
\end{proof}

\subsection{Total variation of the marginals}\label{s:tv}

We define \(d_{\rm TV}(P,Q)=\sup_{A\ \text{Borel}}|P(A)-Q(A)|\). For entropy methods in bounded-force dynamics and mean-field diffusions, see \cite{jw16,lacker}; here an elementary product comparison suffices.

\begin{proposition}\label{p:tv}
Under the hypotheses of Proposition~\ref{p:rates} (with \(d_*>0\) as there), there exists a constant \(C<\infty\), independent of \(N,k,t\), such that for every \(N\ge 1\) and \(1\le k\le N\),
\begin{equation}\label{eq:tv}
 \sup_{0\le t\le T} d_{\rm TV}\bigl(P_N^{(k)}(t),f_t^{\otimes k}\bigr)
 \le C N^{-d_*}+C\sqrt{k N^{-1/2+\varepsilon/2}}.
\end{equation}
Furthermore, for every fixed \(k\ge 1\), the trajectories of the first \(k\) labels converge in probability in the uniform norm under the original coupling to their corresponding independent Vlasov characteristics, and at single times their joint laws converge in quadratic Wasserstein distance uniformly in \(t\in[0,T]\).
\end{proposition}

\begin{proof}
Set \(\eta=N^{(-1+\varepsilon)/2}\), and let \(\cG\) be the symmetric event defined by \eqref{eq:truebounds} and \eqref{eq:strong} on collision-free samples from \(\supp f_0\); then \(\cG\) is Borel measurable by continuity and \(\pr(\cG^c)\lesssim N^{-d_*}\). At a fixed time \(t\), write \(z_i=(X_i,V_i)(t)\) and \(\bar z_i=(Y_i,U_i)(t)\). Fix a box \(D\) containing all \(z_i\) on \(\cG\) as well as \(\supp f_t\), and define the majorizing measure \(\nu(\dd z)=(f_t(z)+\eta\ind_D(z))\,\dd z\).

\emph{Product comparison.}
By nonnegativity of \(f_t\) and Taylor's bound with \(M=\sup_t\Lip(\nabla f_t)\), minimizing the quadratic upper bound yields \(|\nabla f_t|^2\le 2M f_t\). Setting \(c=\sqrt{M/2}\), integrating along the segment between \(z_i\) and \(\bar z_i\) and applying Cauchy--Schwarz gives
\[
 f_t(\bar z_i)\le \bigl(\sqrt{f_t(z_i)}+c e_i\bigr)^2
 \le \bigl(f_t(z_i)+\eta\bigr)\bigl(1+c^2 e_i^2/\eta\bigr).
\]
Since the Hamiltonian flow on collision-free phases is invertible and volume preserving, changing variables to the particle phases \(z_i\) transports the initial density to \(\prod_i f_t(\bar z_i)\) on the image of \(\cG\) by Vlasov transport along the independent characteristics. Because \(\sum_i e_i^2\le N\eta^2\) on \(\cG\), every nonnegative measurable test function \(H\) obeys
\[
 \E\bigl[\ind_{\cG} H(z)\bigr]
 \le e^{c^2 N\eta}\int H\,\dd\nu^{\otimes N}.
\]

\emph{Block test.}
For any Borel set \(A\subset(\R^6)^k\), set \(r=f_t^{\otimes k}(A)\) and \(a=P_N^{(k)}(t)(A)-r\). On each of \(m=\lfloor N/k\rfloor\) disjoint blocks of \(k\) particles define \(h=1+\tfrac{a}{2}(\ind_A-r)\), and let \(H\) be the product of \(h\) over the \(m\) blocks. Since \(\tfrac{1}{2}\le h\le\tfrac{3}{2}\) and \(\int h\,\dd f_t^{\otimes k}=1\), we have
\[
 \int h\,\dd\nu^{\otimes k}
 \le 1+\tfrac{3}{2}\bigl((1+\eta|D|)^k-1\bigr)
 \le (1+\eta|D|)^{2k}.
\]
The remaining \(N-mk\) coordinates contribute only their \(\nu\)-masses, whence \(\E[\ind_{\cG} H]\le e^{C N\eta}\). Under the particle law, exchangeability and the elementary bound \(\log(1+x)\ge x-x^2\) for \(|x|\le 1/2\) yield \(\E[\log H]\ge m a^2/4\), while on \(\cG^c\) we have \(\log H\le m|a|/2\). Applying Jensen's inequality to \(\ind_{\cG} H+\ind_{\cG^c}\) gives
\[
 \frac{m a^2}{4}
 \le \log\bigl(1+e^{C N\eta}\bigr)+\frac{m|a|}{2}\pr(\cG^c).
\]
Since \(m\ge N/(2k)\) and \(N\eta\ge 1\), solving this quadratic inequality gives \(|a|\lesssim\sqrt{k\eta}+\pr(\cG^c)\), and taking the supremum over \(A\) establishes \eqref{eq:tv} uniformly in \(t\).

\emph{Fixed labels.}
By symmetry, \(\E\bigl[\ind_{\cG}\sum_{i\le k} e_i^2\bigr]\le k\eta^2\), so Markov's inequality yields uniform path convergence in probability. At each fixed time \(t\), the expected squared cost of the original coupling on \(\cG^c\) is at most \(C k\,\E[\mathcal M_0\ind_{\cG^c}]\) by symmetry and the mean-squared bounds in the proof of Proposition~\ref{p:limits}; this tends to \(0\) uniformly in \(t\) by Cauchy--Schwarz and the uniform second-moment bound on \(\mathcal M_0\). On \(\cG\) the same coupling costs at most \(k\eta^2\) in expectation, proving uniform-in-time convergence in \(W_2\).
\end{proof}

\begin{proof}[Proof of Theorem~\ref{thm:main}]
Initial positions are distinct almost surely, so energy conservation (Section~\ref{s:bulk}) and time reversal yield almost-sure global collision-free motion. Passing to the rescaled units of Section~\ref{s:classical} with the transported weights and accuracy \(\varepsilon/2\), intersect the good events of Propositions~\ref{p:rates} and~\ref{p:limits} (with the smaller exponent \(d_*\)) to obtain conclusions~\textup{(i)}--\textup{(ii)}; Proposition~\ref{p:limits} also yields the \(L^p\) convergence, and Proposition~\ref{p:tv} yields~\textup{(iii)} under the original law. On returning to physical units, the slack in \(\varepsilon\) absorbs the fixed rescaling factors for all sufficiently large \(N\), and increasing the constants covers the remaining finitely many \(N\).
\end{proof}

\clearpage
\bookmarksetup{startatroot}
\phantomsection\label{sec:formalization}
\section*{Formal Verification in Lean 4}
\addcontentsline{toc}{section}{Formal Verification in Lean 4}

The complete proof of Theorem~\ref{thm:main} and all accompanying results in this manuscript have been formally verified in the Lean~4 proof assistant~\cite{coulomb-lean}; the full source repository, manuscript index (\texttt{paper-index.md}, \texttt{paper-index.tsv}), recorded verification logs (\texttt{evidence/}), reproducible audit scripts (\texttt{scripts/verify\_r12.py}), and standalone verification archive (\texttt{CoulombR12-checked.zip}) are publicly available in Release~2 (\texttt{v2.0.0}, commit \texttt{131683ed}, merged to \texttt{main} at \texttt{307b9ad0}) at \href{https://github.com/d3c9dent/coulomb-r3-lean-}{\texttt{https://github.com/d3c9dent/coulomb-r3-lean-}}\,.

\paragraph{Verification status and architecture.}
The formalization was developed and machine-checked in Lean~4 (\texttt{v4.37.0-rc2}, commit \texttt{97c12b4b}) on top of \texttt{mathlib4} (commit \texttt{9f5e3ee2}), together with eight pinned transitive dependencies recorded in \texttt{lake-manifest.json}. The Lake package retains the name \texttt{CoulombR3} for existing dependents, with default build target \texttt{CoulombR12}. The repository comprises \(5{,}904\) Lean modules and \(59{,}639\) local declarations, including \(43{,}735\) theorems: \(4{,}097\) modules in \texttt{CoulombR12/} (\(33{,}204\) declarations, \(23{,}827\) theorems, building with zero warnings) and \(1{,}807\) unchanged modules in \texttt{CoulombR3/} from revision \texttt{28eb53a2} (\(26{,}435\) declarations, \(19{,}908\) theorems). Within \texttt{CoulombR12/} (the root module \texttt{CoulombR12.lean}, \(6\) top-level files, and \(544\) thematic subdirectories), the development mirrors Parts~\ref{part:dynamics}--\ref{part:limit} of this manuscript:
\begingroup\sloppy
\begin{itemize}[itemsep=0.06em,topsep=0.18em]
 \item \emph{Introduction and Part~\ref{part:dynamics} (Sections~\ref{s:returns}--\ref{s:encounters})}: \texttt{Manuscript.lean}, \texttt{TheoremA.lean}, \texttt{GeometricCriteria/}, \texttt{NegativeExample.lean}, \texttt{Warm/}, \texttt{Hessian/}, \texttt{Classical/}, \texttt{SeparationDetails/}, \texttt{BlockSecants/}, \texttt{ImpulseDetails/}, \texttt{ProbeDetails/}, \texttt{BulkDetails/}, \texttt{ForceWindow/}, \texttt{RecordCover/}, \texttt{Exceptional/}, and \texttt{LaunchDetails/}.
 \item \emph{Part~\ref{part:graphs} (Sections~\ref{s:paths}--\ref{sec:part2})}: \texttt{FanDetail/}, \texttt{CoulombR3/\allowbreak Section2/\allowbreak RankPaper.lean}, \texttt{CoulombR3/\allowbreak Section2/\allowbreak Selection.lean}, \texttt{RankDetails/}, \texttt{SelectionDetails/}, \texttt{ScheduleDetails/}, and \texttt{ForestRules/}.
 \item \emph{Part~\ref{part:volume} (Sections~\ref{sec:part3}--\ref{sec:volume})}: \texttt{ExteriorDetails/}, \texttt{DiagonalDetails/}, \texttt{FixedCoordinates/}, \texttt{PrefixVolume/}, \texttt{CountEstimates/}, and \texttt{PinIntegrals/}.
 \item \emph{Part~\ref{part:limit} (Sections~\ref{s:pairtests}--\ref{sec:part4})}: \texttt{PairTest/}, \texttt{CycleEvents/}, \texttt{IntervalChord/}, \texttt{FreeFactor/}, \texttt{HeavyFactor/}, \texttt{PairKernel/}, \texttt{ShortTwo/}, \texttt{TwoIntegral/}, \texttt{CycleCost/}, \texttt{OriginalLabels/}, \texttt{Convergence/}, and \texttt{Consequences/}.
\end{itemize}
\endgroup

\paragraph{Axioms, kernel replay, and import verification.}
Every theorem is proved with no \texttt{sorry} placeholders, zero local/project axioms, and zero \texttt{unsafe} or \texttt{partial} dependencies in any theorem's proof closure. Across all \(26\) printed axiom checks (\texttt{audit/Axioms.lean}) and full dependency traversals, every theorem relies solely on Lean's three standard logical axioms (\texttt{propext}, \texttt{Classical.choice}, and \texttt{Quot.sound}). The verification driver \texttt{scripts/verify\_r12.py} checks input hashes (\texttt{r12-inputs.sha256}), import reachability, dependency revisions, clean build coverage, and nine Lean audits in \texttt{audit/}:
\begin{itemize}[itemsep=0.06em,topsep=0.18em]
 \item \emph{Main-theorem kernel replay} (\texttt{audit/\allowbreak DependencyReplay.lean}): replays the complete dependency closure of \texttt{CoulombR12.\allowbreak paper\_statement}, spanning \(35{,}196\) declarations (\(16{,}132\) in \texttt{CoulombR12} and \(19{,}064\) in \texttt{CoulombR3}) and \(26{,}989\) theorems across \(3{,}893\) project modules, with \(0\) skipped, \(0\) unsafe, and \(0\) partial dependencies.
 \item \emph{All-theorems and full-library replay} (\texttt{audit/\allowbreak AllTheorems.lean}, \texttt{audit/\allowbreak ReplayAll.lean}): replays the dependency closure of all \(43{,}735\) project theorems (\(55{,}793\) declarations across \(5{,}901\) modules, \(0\) skipped, \(0\) unsafe, \(0\) partial), as well as all \(59{,}639\) local declarations (\(59{,}588\) ordinary declarations plus \(51\) compiler-generated helpers, namely \(47\) \texttt{partial} \texttt{\_unsafe\_rec} and \(4\) \texttt{unsafe} \texttt{ctorIdx.\_impl} with zero incoming non-self edges from any safe declaration, checked separately), with \(0\) skipped.
 \item \emph{Import-order comparison} (\texttt{audit/\allowbreak CompareImports.lean}): confirms that the isolated \texttt{CoulombR12.\allowbreak Manuscript} import (\(3{,}893\) modules) and the full \texttt{CoulombR12} library (\(3{,}894\) modules) have identical dependency types (\(0\) type changes); for the single pre-existing \texttt{CoulombR3} theorem admitting two import-order proof variants (\texttt{CoulombR3.\allowbreak Section2.\allowbreak eventually\_\allowbreak const\_\allowbreak mul\_\allowbreak rpow\_\allowbreak le}), both proofs were independently rechecked in separate \texttt{Mathlib}-only kernel environments (\texttt{evidence/\allowbreak ImportDiagnosis.txt}).
\end{itemize}

\paragraph{Manuscript index and principal entry points.}
The repository's \texttt{paper-index.md} and \texttt{paper-index.tsv} link all \(78\) numbered statements across the Introduction and Sections~\ref{s:returns}--\ref{sec:part4} (together with \(33\) supplementary in-text results and comparisons; all statement numbers and labels coincide with the indexed revision \texttt{Coulomb\_R12.tex}) to their Lean~4 declarations. The principal entry points are summarized below:

\smallskip
\begingroup
\footnotesize
\renewcommand{\arraystretch}{1.12}
\noindent\begin{tabular}{@{} >{\raggedright\arraybackslash}p{0.27\textwidth} >{\raggedright\arraybackslash}p{0.43\textwidth} >{\raggedright\arraybackslash}p{\dimexpr 0.30\textwidth-4\tabcolsep\relax} @{}}
\toprule
\textbf{Manuscript Result} & \textbf{Lean~4 Declaration} & \textbf{File} \\
\midrule
Theorem~\ref{thm:main} (expanded \& bundled statements) &
  \texttt{CoulombR12.\allowbreak paper\_statement}, \texttt{CoulombR12.\allowbreak theorem\_A} &
  \texttt{CoulombR12/\allowbreak Manuscript.lean}, \texttt{TheoremA.lean} \\
Remarks~\ref{rem:D-endpoint} and~\ref{rem:S} (Conditions~(D), (S), (T)) &
  \texttt{CoulombR12.\allowbreak GeometricCriteria.\allowbreak remark\_D}, \texttt{remark\_S} &
  \texttt{CoulombR12/\allowbreak GeometricCriteria/\allowbreak Directional.lean}, \texttt{Shooting.lean} \\
Explicit window~\eqref{eq:window} (Lemma~\ref{l:window}) \& warm datum &
  \texttt{CoulombR12.\allowbreak Window.\allowbreak lemma\_1\_2\_window}, \texttt{CoulombR12.\allowbreak Warm.\allowbreak ellipsoid} &
  \texttt{CoulombR12/\allowbreak Classical/\allowbreak Window.lean}, \texttt{Warm/\allowbreak Ellipsoid.lean} \\
Example~\ref{ex:negative} (unit weights with \(c_S<0\)) &
  \texttt{CoulombR12.\allowbreak negative\_example} &
  \texttt{CoulombR12/\allowbreak NegativeExample.lean} \\
Theorems~\ref{thm:rank} and~\ref{thm:extract} (weighted graphs) &
  \texttt{CoulombR3.\allowbreak Section2.\allowbreak rank\_\allowbreak propagation\_\allowbreak uniform\_\allowbreak paper}, \texttt{selection\_\allowbreak by\_\allowbreak extension\_\allowbreak and\_\allowbreak deletion} &
  \texttt{CoulombR3/\allowbreak Section2/\allowbreak RankPaper.lean}, \texttt{Selection.lean} \\
Propositions~\ref{p:rates}, \ref{p:limits}, and~\ref{p:tv} (convergence \& marginals) &
  \texttt{CoulombR12.\allowbreak OriginalLabels.\allowbreak chapter}, \texttt{CoulombR12.\allowbreak Rates.\allowbreak normalizedWeighted} &
  \texttt{CoulombR12/\allowbreak OriginalLabels/\allowbreak Chapter.lean}, \texttt{Convergence/\allowbreak Full.lean} \\
\bottomrule
\end{tabular}
\endgroup

\smallskip
\noindent In \texttt{CoulombR12/Manuscript.lean}, \texttt{CoulombR12.paper\_statement} states the global almost-sure collision-free assertion together with hypotheses~\eqref{eq:weightmass}, \eqref{eq:weightelastic}, \eqref{eq:weightreturn} and all conclusions of Theorem~\ref{thm:main} explicitly, so that its quantifiers, constants, events, and normalizations can be inspected directly without unfolding intermediate abstractions (and \texttt{evidence/Theorem.log} prints the resulting Lean types and definitions). Kernel replay certifies the formal Lean~4 statements and proofs; the mathematical correspondence between these formal statements and the manuscript prose is documented in \texttt{paper-index.md} and requires human mathematical review.

\bookmarksetup{startatroot}
\phantomsection
\section*{Disclosure of AI-Assisted Mathematical Research}
\addcontentsline{toc}{section}{Disclosure of AI-Assisted Mathematical Research}

\paragraph{Research process.}
Artificial intelligence was used at various stages of the research presented in this paper. Its role extended beyond language editing and included the exploration of mathematical ideas, the development of proof strategies, and the construction, completion, and simplification of mathematical proofs. AI tools also assisted in checking proof dependencies, drafting revisions, and developing the Lean~4 formalization and verification scripts archived at \href{https://github.com/d3c9dent/coulomb-r3-lean-}{\texttt{https://github.com/d3c9dent/coulomb-r3-lean-}}~\cite{coulomb-lean}. The research team directed the mathematical investigation and formalization. While kernel replay verifies the formal Lean~4 statements and proofs, responsibility for mathematical verification, correspondence between the formalized statements and the manuscript, originality, and the decision to submit rests with the authors.

\clearpage
\appendix
\bookmarksetup{startatroot}
\section{Notation and Graph-Theoretic Glossary}\label{app:notation}

This appendix lists the notation used across sections. For the choice of parameters see Proposition~\ref{p:rates}. Locally reused symbols are listed in Appendix~\ref{app:disambig}.

\begingroup
\small
\renewcommand{\arraystretch}{1.14}
\setlength{\LTleft}{0pt}
\setlength{\LTright}{0pt plus 1fill}
\setlength{\LTpre}{6pt}
\setlength{\LTpost}{6pt}

\subsection{Global Parameters and Scales}
\begin{longtable}{@{} >{\raggedright\arraybackslash}p{0.22\textwidth} >{\raggedright\arraybackslash}p{0.60\textwidth} >{\raggedright\arraybackslash}p{\dimexpr 0.18\textwidth-4\tabcolsep\relax} @{}}
\toprule
\textbf{Symbol} & \textbf{Definition / Meaning} & \textbf{First}\newline\textbf{Appearance} \\
\midrule
\endfirsthead
\toprule
\textbf{Symbol} & \textbf{Definition / Meaning} & \textbf{First}\newline\textbf{Appearance} \\
\midrule
\endhead
\midrule
\multicolumn{3}{r@{}}{\footnotesize\itshape Continued on next page} \\
\endfoot
\bottomrule
\endlastfoot
\(N,\; L\) &
  Number of particles (\(N\ge 3\)) and logarithmic scale \(L=\log N\). &
  Intro; Sec.~\ref{s:weights} \\
\(T,\; T_0(f_0),\; \bar T\) &
  Fixed time horizon \(0<T\le1\) (explicit window \(T_0(f_0)\) in~\eqref{eq:window}) and negative-time shear horizon \(0<\bar T\le T\). &
  Intro; Sec.~\ref{s:kernels}, \ref{s:classical}, \ref{integral:negative} \\
\(\lesssim,\; \asymp,\; \preceq\) &
  \(a\lesssim b\): \(a\le C b\); \(a\asymp b\): \(a\lesssim b\) and \(b\lesssim a\); \(a\preceq b\): \(a\le C L^C b\), with \(C\) independent of \(N\). &
  Intro \\
\(\theta,\; \Gamma,\; s_N,\; K_N\) &
  Initial mass and return weights in Theorem~\ref{thm:main}. The estimates retain \(K_N=\supp f_0\cap\{\theta\ge s_N\}\), where \(s_N^{-1}=N^{o(1)}\). The encounter parameter \(\theta_e\) is distinct. &
  Intro, Sec.~\ref{weights:proof} \\
\(\near,\; \app\) &
  On bounded specifications these symbols allow an arbitrarily small fixed power of \(N\) and a fixed power of \(\log N\), respectively. &
  Sec.~\ref{weights:proof} \\
\(h,\; m,\; \ell,\; J_l,\; J_l^s\) &
  Short concentration window \(h=L^{-4/5}\); partition of \([0,T]\) into \(m=\lceil L\rceil\) equal time blocks \(J_l\) of length \(\ell=T/m\), with prefix pieces \(J_l^s=J_l\cap[0,s]\). &
  Sec.~\ref{s:weights}, \ref{s:probe} \\
\(\beta,\; \gamma,\; \varepsilon,\; d_*\) &
  Fine strong-edge exponent \(\beta=\gamma/2\), probe-scale exponent \(0<\gamma<1/20\), Theorem~\ref{thm:main} error exponent \(0<\varepsilon<1/12\), and polynomial failure-probability exponent \(d_*>0\). &
  Intro; Sec.~\ref{s:probe}, \ref{s:bulk}, \ref{s:combine} \\
\(K_0,\; k_*,\; \lfloor L\rfloor\) &
  Strong-component size cap \(K_0=\lceil 4/\beta\rceil\), test-group size cap \(k_*=2K_0\), and maximum number \(\lfloor L\rfloor\) of pairwise-disjoint arms in Section~\ref{s:bulk}\ref{it:arms}. &
  Sec.~\ref{s:occupation}, \ref{s:bulk} \\
\(\gamma_0,\; \beta_0,\; \alpha_0,\; M_0\) &
  Coarse path-counting exponents (\(\eta=10^{-18}\), \(\gamma_0=10^{-7}\eta\), \(\beta_0=\gamma_0/2\), \(\alpha_0=10^{-5}\beta_0\)) and uniform bound \(M_0\) on internally vertex-disjoint present paths of length \(2\)--\(300\). &
  Sec.~\ref{encounter:tests}, \ref{s:paths} \\
\(A_0,\; B,\; c,\; C_*\) &
  Weight normalization \(A_0\in(0,1]\) in~\eqref{eq:w}, graph-penalty constants \(B>1\) and \(c\in(0,1)\) in~\eqref{eq:sums}, and arm-sum exponent \(C_*=5+4/c^2\). &
  Sec.~\ref{s:weights}, \ref{s:bulk}, \ref{s:pressure}, \ref{s:dominant} \\
\(K_*,\; K_h,\; G,\; R,\; t_j\) &
  Global rank parameters (\(K_*\ge 10\), \(K_h=m_*+K(2r_*+3m_*,M_0)\), \(G>5K_*\) with \(t_G\le -30\), \(R>10G\) with \(t_R\le -64\)) and rank-threshold exponents \(t_j\) in~\eqref{eq:threshold}. \emph{(See Sec.~\ref{app:disambig} for other local reuses of \(R\).)} &
  Sec.~\ref{s:pressure}, \ref{s:count} \\
\(\lambda,\; \lambda_*,\; \zeta,\; \rho,\; \rho_*,\; \sigma,\; a\) &
  Small local-test and cycle-capping exponents (\(\lambda_*=100\lambda\), \(\zeta=10\lambda<1/100\); \(\rho_*,\sigma,\rho,a\) governing~\eqref{eq:Wtestloc}--\eqref{eq:Ptestloc}). &
  Sec.~\ref{s:local}, \ref{s:pressure}, \ref{s:sync}, \ref{s:combine} \\
\(\delta,\; \delta_*,\; \alpha,\; \epsilon,\; \tau_*,\; \eta_0\) &
  Rank-zero excess \(\delta\), small-tree excess \(\delta_*>\delta\), rank-tilt exponent \(\alpha\), selection-loss exponent \(\epsilon\), specified-event decay \(\tau_*\), and heavy-attachment threshold \(\eta_0\). &
  Sec.~\ref{s:pressure}, \ref{s:dominant}, \ref{s:reduce}, \ref{s:specified} \\
\(\nu_1>\dots>\nu_{G+2},\; \chi,\) \((b_j,a_j,k_j)\) &
  Decreasing height and deflection scale list (with \(\chi=\nu/1000\) and window \(H_\nu=N^{-\nu}\)) and intervening cycle-test lists \((b_j,a_j,k_j)_{1\le j\le J_*}\) determining \(b_{\min},b_+,k_{\max},k_{\rm lim}\). &
  Sec.~\ref{s:local}, \ref{s:sync}, \ref{s:reduce}, \ref{s:pins} \\
\end{longtable}

\newpage
\subsection{Particle Systems and Macroscopic Fields}
\begin{longtable}{@{} >{\raggedright\arraybackslash}p{0.22\textwidth} >{\raggedright\arraybackslash}p{0.60\textwidth} >{\raggedright\arraybackslash}p{\dimexpr 0.18\textwidth-4\tabcolsep\relax} @{}}
\toprule
\textbf{Symbol} & \textbf{Definition / Meaning} & \textbf{First}\newline\textbf{Appearance} \\
\midrule
\endfirsthead
\toprule
\textbf{Symbol} & \textbf{Definition / Meaning} & \textbf{First}\newline\textbf{Appearance} \\
\midrule
\endhead
\midrule
\multicolumn{3}{r@{}}{\footnotesize\itshape Continued on next page} \\
\endfoot
\bottomrule
\endlastfoot
\(K(x),\; F_{ij}\) &
  Repulsive 3D Coulomb kernel \(K(x)=x/|x|^3\) (\(x\ne 0\)) and pairwise force \(F_{ij}=N^{-1}K(X_i-X_j)\). &
  Intro; Sec.~\ref{s:bulk} \\
\((X_i, V_i),\; r_{ij}\) &
  Exact \(N\)-particle Coulomb trajectories solving~\eqref{eq:introN}/\eqref{eq:physical}, with pairwise distance \(r_{ij}=|X_i-X_j|\). &
  Intro; Sec.~\ref{s:bulk} \\
\((Y_i, U_i)\) &
  Independent Vlasov--Poisson characteristics solving \(Y_i'=U_i\), \(U_i'=E(t,Y_i)\) with \((Y_i,U_i)(0)=(X_i,V_i)(0)\). &
  Intro; Sec.~\ref{s:probe} \\
\(f_t,\; \rho_t,\; E(t,x),\; D_0(t)\) &
  Classical Vlasov--Poisson density \(f_t\) solving~\eqref{eq:introVP}, spatial density \(\rho_t(x)=\int_{\R^3}f_t(x,v)\dd v\), macroscopic mean electric field \(E=K*\rho_t\) (spatial Lipschitz constant \(L_0\)), and \(D_0(t)=\|\nabla_x E(t)\|_\infty\). &
  Intro; Sec.~\ref{s:occupation}, \ref{s:kernels} \\
\(\mu_N(t),\; P_N^{(k)}(t)\) &
  Empirical measure \(\mu_N(t)=N^{-1}\sum_{i=1}^N \delta_{(X_i(t),V_i(t))}\) and \(k\)-particle marginal law of~\eqref{eq:introN} at time \(t\). &
  Intro \\
\(W_2,\; d_{\rm TV}\) &
  Quadratic Euclidean Wasserstein distance on \(\R^6\) and total variation distance normalized to \([0,1]\). &
  Intro \\
\(\kin_N,\; \pot_N,\; \kin_f,\; \pot_f\) &
  Kinetic and potential energies per unit mass for the \(N\)-particle system and for the limiting density \(f_t\). &
  Intro; Sec.~\ref{s:limits} \\
Test group,\; \(u_i,\; g_i(t),\; G_0,\; \mathcal{H}\) &
  Finite interacting group (\(1\le k\le k_*\)) solving~\eqref{eq:modified}--\eqref{eq:smallgroup}: \(v_i=u_i+g_i\), \(u_i'=N^{-1}\sum_{j\sim i}K(x_i-x_j)+E(t,x_i)\), with relative energy \(\mathcal{H}\) (Sec.~\ref{s:occupation}). In the full system, \(g_i(t)=\int_0^t\bigl(\sum_{j\notin U}F_{ij}(s)-E(s,X_i(s))\bigr)\dd s\) is the accumulated exterior plasma-microfield impulse (\(|g_i|\le G_0 N^{-1/3}\), taken with \(G_0=1\) in Sec.~\ref{s:probe}--\ref{s:net}). &
  Sec.~\ref{s:occupation}, \ref{s:weights}, \ref{s:bulk} \\
\(q,\; I(J'),\; \mathcal{D}(J'),\; W(J')\) &
  Effective pair speed scale \(q=\min\{1,r+|v|+(Nr)^{-1/2}\}\), impulse \(I(J')=N^{-1}\int_{J'}r^{-2}\dd t\), singular derivative integral \(\mathcal{D}(J')=N^{-1}\int_{J'}r^{-3}\dd t\), and encounter weight \(W(J')\) in~\eqref{eq:bweight}. &
  Sec.~\ref{s:weights} \\
\(\rho(t),\; e_i\) &
  Exponential exterior-remainder error scale \(\rho(t)=N^{-1/2+\gamma}\exp(t/h)\) in~\eqref{eq:remainder}, and per-particle uniform trajectory/impulse error \(e_i\) in~\eqref{eq:strong}. &
  Sec.~\ref{s:bulk}, \ref{s:combine} \\
\(\omega_e,\; D_e^*,\; \tau_e,\; h_e,\; \theta_e,\; q_e^0\) &
  Extended encounter time measure \(\omega_e\) on \([-\bar T,s]\) (total mass \(w_e(s)\), initial shear \(b_0=\min(\bar T,r(0)/q^0)\)), extended cubic integral \(D_e^*\) in~\eqref{eq:Dstar}, encounter centre \(\tau_e\), duration \(h_e=p/Q\), deflection parameter \(\theta_e=(NpQ^2)^{-1}\), and initial speed \(q_e^0=q_e(0)\). &
  Sec.~\ref{s:pulse}, \ref{s:local} \\
\end{longtable}

\newpage
\subsection{Combinatorial and Graph-Theoretic Notation}
\renewcommand{\arraystretch}{1.08}
\begin{longtable}{@{} >{\raggedright\arraybackslash}p{0.22\textwidth} >{\raggedright\arraybackslash}p{0.60\textwidth} >{\raggedright\arraybackslash}p{\dimexpr 0.18\textwidth-4\tabcolsep\relax} @{}}
\toprule
\textbf{Symbol} & \textbf{Definition / Meaning} & \textbf{First}\newline\textbf{Appearance} \\
\midrule
\endfirsthead
\toprule
\textbf{Symbol} & \textbf{Definition / Meaning} & \textbf{First}\newline\textbf{Appearance} \\
\midrule
\endhead
\midrule
\multicolumn{3}{r@{}}{\footnotesize\itshape Continued on next page} \\
\endfoot
\bottomrule
\endlastfoot
\(\#S,\; |V(H)|,\; k(H)\) &
  Cardinality \(\#S\) of a finite index or event set (distinguished from Euclidean norm \(|x|\) and interval length \(|J|\)); for a graph \(H\), vertex count \(|V(H)|\) and edge count \(k(H)=|E(H)|\). &
  Intro; Sec.~\ref{s:probe}, \ref{s:weightedgraphs} \\
\(w_{ij}(s),\; w_e,\; w_{e,l}\) &
  Physical mass \(w_e=w_{ij}(s)=\sum_l w_{e,l}\) and its contributions on the time blocks \(J_l\) in~\eqref{eq:w}. &
  Sec.~\ref{s:weights}, \ref{s:bulk}, \ref{s:pressure} \\
\(\hh_e,\; \ssw_e\) &
  Peak of \(h(t)=1/(NQr(t)^2)\) and maximum of \(\min(h(t),h(u))\) for \(|t-u|\ge\ellb\), as in~\eqref{encounter:nres}. &
  Sec.~\ref{s:pulse} \\
\(\wt_e,\;\wt_{e,l},\;\Omega_e\) &
  Graph mass, mass in stamp \(l\) and time measure in~\eqref{encounter:marked}--\eqref{encounter:boost}. Stamp 1 includes negative times. &
  Sec.~\ref{encounter:tests}, \ref{s:pressure} \\
Strong / present edge;\; arm &
  Edge \(ij\) is \emph{strong} if \(w_{ij}(s)>N^\beta\) (Sec.~\ref{s:bulk}) and \emph{present} if marked or if \(w_{ij}(s)\ge N^{-\alpha_0}\) (Sec.~\ref{s:paths}); an \emph{arm} from \(i\) is a length-\(1\) or -\(2\) path \(ij\) or \(ijk\) on distinct vertices. &
  Sec.~\ref{s:bulk}, \ref{s:paths} \\
\(H,\; V(H),\; E(H),\; l_e\) &
  Connected labelled simple subgraph \(H\) on \(\{1,\dots,N\}\) with time-block stamps \(l_e\in\{1,\dots,m\}\) attached to edges \(e\in E(H)\). &
  Sec.~\ref{s:weightedgraphs}, \ref{s:pressure} \\
\(\mathcal F\) &
  Pairs marked by a small initial scale \(Q\) or a repeated approach of their independent flights; they form a matching on the initial good event of Proposition~\ref{p:start}. &
  Sec.~\ref{encounter:tests}, \ref{launch:marks} \\
\(g(H)\),\; cycle rank &
  Generalized rank \(g(H)=d(H)+|E(H)\cap\mathcal F|\) in \eqref{eq:abstractrank}, where \(d(H)=k(H)-|V(H)|+1\) is the cycle rank of a connected graph. &
  Sec.~\ref{s:weightedgraphs}, \ref{s:reduce} \\
Bridge, block \(B_a\) &
  Deleting all bridges (disconnecting edges) gives the blocks \(B_a\), including isolated vertices. Then \(\sum_a g(B_a)+|\{\text{bridges}\}\cap\mathcal F|=g(H)\). &
  Sec.~\ref{s:weightedgraphs} \\
Paired block &
  Marks initially use artificial stamps. At measurement, a mark with \(\hh_e\le N^{4\nu'}\) on the selected list is contracted to one vertex and uses the block anchor; separate marks use central physical pins. &
  Sec.~\ref{s:reduce}, \ref{s:pins} \\
\(H^{(2)},\; u(H)\) &
  \emph{Double-pruned core} \(H^{(2)}\) obtained from \(H\) by twice simultaneously deleting all vertices of degree \(\le 1\), and its \emph{stamp variation} \(u(H)=\sum_{v\in H^{(2)}}\bigl((d_v-2)_++\ind_{\{d_v=2\}}|l_e-l_f|/m\bigr)\) in~\eqref{eq:complex}. &
  Sec.~\ref{s:pressure} \\
\(b(H),\; r_x(H)\) &
  \emph{Cycle-capping factor} \(b(H)=\prod_{e\in E(H)\setminus D}\min(1,N^\zeta/\wt_e)\) over chords of a maximum spanning tree \(D\) in~\eqref{eq:cap}, obeying \(-\log b(H)=\int_{N^\zeta}^\infty r_x(H)\frac{\dd x}{x}\) where \(r_x(H)\) is the cycle rank of \(\{\wt_e>x\}\). &
  Sec.~\ref{s:pressure} \\
\(S(H),\, P(H),\, Z_g,\)\newline \(d_{\rm size}(H)\) &
  Penalty \(S(H)=\frac{k(H)^2}{c^2 L}+\frac{L u(H)^2}{B^2}\), penalized graph weight \(P(H)=e^{-S(H)}b(H)\prod_{e\in E(H)}\wt_{e,l_e}\), rank-\(g\) sum \(Z_g=\sum_{g(H)=g}P(H)\) in~\eqref{eq:sums}, and normalized complexity \(d_{\rm size}(H)=\max\bigl(\frac{k(H)}{cL},\frac{u(H)}{B}\bigr)\)  (distinct from the cycle rank \(d(H)\)). &
  Sec.~\ref{s:pressure}, \ref{s:reduce} \\
\(I_e^0,\; \Delta(C),\; m(C)\) &
  Interquartile time interval \(I_e^0=I_e[1/4,3/4]\) of \(\Omega_e/\wt_e\); for a simple cycle \(C\), temporal span \(\Delta(C)=\diam\bigcup_{e\in C}I_e^0\) and minimum edge weight \(m(C)=\min_{e\in C}\wt_e\) in~\eqref{eq:span}. &
  Sec.~\ref{s:sync} \\
\(A_0',\; A,\; D,\; D_A\) &
  Seed subgraph \(A_0'\) of a stopping test, bounded enlarged \emph{specified subgraph} \(A\) (\(k(A)\le k_{\rm lim}\), \(g(A)<G\)), restored spanning tree \(D\) of \(H\) after forest reduction, and restriction \(D_A=D\cap A\). &
  Sec.~\ref{s:dominant}, \ref{s:reduce}, \ref{s:specified} \\
\end{longtable}

\newpage
\subsection{Nets and Phase-Space Estimates}
\renewcommand{\arraystretch}{1.14}
\begin{longtable}{@{} >{\raggedright\arraybackslash}p{0.22\textwidth} >{\raggedright\arraybackslash}p{0.60\textwidth} >{\raggedright\arraybackslash}p{\dimexpr 0.18\textwidth-4\tabcolsep\relax} @{}}
\toprule
\textbf{Symbol} & \textbf{Definition / Meaning} & \textbf{First}\newline\textbf{Appearance} \\
\midrule
\endfirsthead
\toprule
\textbf{Symbol} & \textbf{Definition / Meaning} & \textbf{First}\newline\textbf{Appearance} \\
\midrule
\endhead
\midrule
\multicolumn{3}{r@{}}{\footnotesize\itshape Continued on next page} \\
\endfoot
\bottomrule
\endlastfoot
Representative net (Lemma~\ref{l:poly}) &
  Adaptive dyadic time-partition net of \(\le\exp(C(L+\delta^{-1}))\) deterministic test groups approximating any test group within \(C\delta b\) in position and \(Cb\) in velocity (applied at \(b_{\mathrm{net}}=R_{\mathrm{pr}}L^2\), \(\delta=c_0 L^{-2}\) in Sec.~\ref{s:probe}). &
  Sec.~\ref{s:probe}, \ref{s:net} \\
Probe \(X,\; R_{\mathrm{pr}},\; b_j,\; d_j,\; \cA\) &
  Sample-dependent test-group path \(X\) at dyadic probe scale \(R_{\mathrm{pr}}\) in~\eqref{eq:scale}--\eqref{eq:gscale}, relative speed/radius cutoffs \(b_j=\min(1,\max(\sqrt{R_{\mathrm{pr}}},|X'-U_j|))\), \(d_j=R_{\mathrm{pr}}/b_j\), and close-characteristic set \(\cA=\{j:\exists t\in J',\, r_j(t)\le 10d_j(t)\}\). &
  Sec.~\ref{s:probe} \\
\(\cB,\; \cW\) &
  Test-function classes used to integrate out intermediate vertices along paths of independent characteristics. &
  Sec.~\ref{s:kernels} \\
Pin,\; \(t_e,\; p_e,\; \mathcal M\) &
  Relative-phase measurement \((t_e,y(t_e),v(t_e))\) at \(t_e\in[-\bar T,s]\), nonnegative anchor time \(p_e=(t_e)_+\) in the measurement convention (distinct from a minimum radius in the passage estimates), and isolated-encounter matching \(\mathcal M=\{e:e\text{ isolated and }\theta_e\ge N^{-\chi}\}\). &
  Sec.~\ref{s:pulse}, \ref{s:pins}, \ref{s:pinmoments} \\
\(D_r,\; D_{\rm ref},\; \cG_r,\; \cG_{\rm ref},\) \(Z_r(t,u)\) &
  Homotoped multi-time linear measurement matrix \(D_r\) (\(|\det D_{\rm ref}|=1\), \(|\det D|\ge 1/2\)), zero-measurement impulse-response matrix \(\cG_r\), and its position rows \(Z_r(t,u)\) entering Jacobi's formula~\eqref{eq:detformula}. &
  Sec.~\ref{s:jacobian} \\
\(R_0,\; P_0,\; \dd\nu_e\) &
  Base scale \(R_0=N^{-1/2}\), bridge scale \(P_0=R_0 N^{3d}\), and majorizing pin measures in Section~\ref{s:vol}. &
  Sec.~\ref{s:pulse}, \ref{s:restore}, \ref{s:vol} \\
\(\mathcal E,\; s,\; \Lambda_A,\; n_A,\; \mathcal I_2\) &
  High-probability initial event \(\mathcal E\) (Prop.~\ref{p:start}), first stopping time \(s\in[0,T]\) of the rank, local, cycle, pair, and launch tests, reciprocal tree weight \(\Lambda_A=\prod_{e\in D_A}\wt_e^{-1}\), restored-bridge count \(n_A\) in \(A\), and rank-two chord integral \(\mathcal I_2\). &
  Sec.~\ref{s:count}, \ref{s:plain}, \ref{s:specified}, \ref{s:twoest} \\
\(\cG,\; \nu,\; \eta\) &
  Symmetric good event from Proposition~\ref{p:rates}, comparison measure \(\nu(\dd z)=(f_t(z)+\eta\ind_D(z))\,\dd z\), and local scale \(\eta=N^{(-1+\varepsilon)/2}\) for the marginal distributions. &
  Sec.~\ref{s:combine}, \ref{s:tv} \\
\end{longtable}

\vspace{-0.4em}
\subsection{Disambiguation of Locally Reused Symbols}\label{app:disambig}
\begin{itemize}[leftmargin=1.6em,itemsep=0.06em,topsep=0.16em]
 \item Section~\ref{sec:part1} requires \(|g_i|\le G_0N^{-1/3}\), with \(G_0=1\) in Sections~\ref{s:probe}--\ref{s:net}. For a group \(U\) in Section~\ref{s:bulk}, \(g_i\) is the external impulse error in \eqref{eq:remainder} with \(A=U\setminus\{i\}\). Sections~\ref{sec:part2}--\ref{sec:part4} use the rank window \(G\) (\(t_G\le -30\)), distinct from \(G_{\rm flow}\) in Section~\ref{s:kernels}.
 \item \(R\) denotes spatial dilation in the Introduction, the dyadic probe scale \(R_{\mathrm{pr}}\) in the proofs of Propositions~\ref{p:test} and~\ref{p:bulk}, and the rank cutoff (\(t_R\le -64\)) in Sections~\ref{sec:part2}--\ref{sec:part4}.
 \item \(Q\) denotes a speed threshold in Section~\ref{sec:part1}, a weight in Theorem~\ref{thm:rank}, and a dyadic speed scale in Sections~\ref{sec:part2}--\ref{sec:part3}.
 \item Section~\ref{sec:part1} uses \(\mathcal D(J')=N^{-1}\int_{J'}r^{-3}\,\dd t\) and diameter \(D_{\max}\). \(D\) denotes a spanning tree or time span in Sections~\ref{sec:part2}--\ref{sec:part3}, \(\|\nabla_{x,v}f_0\|_\infty\) in \eqref{eq:window}, a matrix in Section~\ref{s:jacobian}, and a box in Section~\ref{s:tv}.
 \item Section~\ref{sec:part1} uses relative energy \(\mathcal H\) with threshold \(\mathcal H_0\). \(H\) denotes a connected labelled subgraph in Sections~\ref{sec:part2}--\ref{sec:part3}, the field constant in \eqref{eq:window}, and the core half-width \(N^{-1/4}\) in Lemma~\ref{l:hardpredict}.
 \item \(h\) denotes \(L^{-4/5}\) in Sections~\ref{s:probe}--\ref{s:bulk} and~\ref{s:combine}, a marked heavy edge in Section~\ref{sec:part3}, a heavy-edge count in Section~\ref{s:count}, and a block rank in Theorem~\ref{thm:rank}.
\end{itemize}

\endgroup

\vspace{1.5em}
\begingroup
\small
\noindent (Z.~He) \textsc{School of Mathematical Sciences, Fudan University, Shanghai 200433, China}\\
\textit{Email address:} \href{mailto:he_zhen@fudan.edu.cn}{\texttt{he\_zhen@fudan.edu.cn}}

\medskip
\noindent (Z.~Lin) \textsc{School of Mathematical Sciences, Fudan University, Shanghai 200433, China}\\
\textit{Email address:} \href{mailto:zwlin@fudan.edu.cn}{\texttt{zwlin@fudan.edu.cn}}
\endgroup

\end{document}